\documentclass[10pt,a4paper]{article}

\usepackage[a4paper,textwidth=153mm,textheight=244mm,centering,headheight=14pt,headsep=7mm,footskip=11mm]{geometry}
\usepackage{lmodern}
\usepackage{fancyhdr}
\raggedright
\usepackage{mathtools}
\usepackage{amssymb}
\usepackage{graphicx}
\usepackage{xcolor}
\usepackage{booktabs}
\usepackage{array}
\usepackage{enumerate}
\usepackage{url}
\usepackage{hyperref}
\hypersetup{hidelinks,
  pdftitle={A formula for determining where chaotic trajectories rarely visit: theory and examples},
  pdfauthor={Yoshitaka Saiki and James A. Yorke}}

\makeatletter
\renewcommand\section{\@startsection{section}{1}{\z@}%
  {-3.25ex\@plus -1ex \@minus -.2ex}{1sp}{\reset@font\normalsize\bfseries\raggedright}}
\renewcommand\subsection{\@startsection{subsection}{2}{\z@}%
  {-3.25ex\@plus -1ex \@minus -.2ex}{1sp}{\reset@font\normalsize\itshape\raggedright}}
\renewcommand\subsubsection{\@startsection{subsubsection}{3}{\z@}%
  {-3.25ex\@plus -1ex \@minus -.2ex}{-1em \@plus .2em}{\reset@font\normalsize\itshape}}
\renewcommand{\@makecaption}[2]{\vskip\abovecaptionskip
  \sbox\@tempboxa{\fontsize{8}{10}\selectfont{\bfseries #1.} #2}%
  \ifdim\wd\@tempboxa>\hsize
    \raggedright\fontsize{8}{10}\selectfont{\bfseries #1.} #2\par
  \else
    \global\@minipagefalse
    \hb@xt@\hsize{\hfil\box\@tempboxa\hfil}%
  \fi
  \vskip\belowcaptionskip}
\makeatother
\let\oldtabular\tabular
\renewcommand{\tabular}{\fontsize{8}{10}\selectfont\oldtabular}

\newtheorem{defn}{Definition}[section]
\newtheorem{theorem}[defn]{Theorem}
\newtheorem{lem}[defn]{Lemma}
\newtheorem{rem}[defn]{Remark}
\newtheorem{proposition}[defn]{Proposition}
\newtheorem{corollary}[defn]{Corollary}
\newtheorem{assumption}[defn]{Assumption}
\newtheorem{conjecture}[defn]{Conjecture}
\newtheorem{definition}[defn]{Definition}
\newtheorem{example}[defn]{Example}

\newenvironment{proof}[1][Proof]{\noindent\textit{#1.}\enspace}{\hfill$\square$\medskip}
\newcommand{\qed}{\hfill$\square$\medskip}

\newcommand{\BF}{\bf\boldmath}
\newcommand{\ie}{{\it{i.e.}}}
\newcommand{\eps}{\varepsilon}
\newcommand{\R}{{\mathbb{R}}}
\newcommand{\Dim}{\mathrm{Dim}}
\newcommand{\SIM}{\mathrel{\overset{\log}{\sim}}}
\newcommand{\PWD}{\text{PWD}}
\newcommand{\rat}{{\text{rat}}}
\newcommand{\Act}{\mathrm{Act}}
\def\Pmin{{\Dim_\text{min}}}
\newcommand{\ACTIVE}{active-minimal}
\newcommand{\note}{\par\medskip\noindent\emph{Note:}\ }
\def\JKY{{J_\text{KY}}}
\def\Pallmin{{\Dim_{\JKY}}}
\def\cB{{\cal B}}
\def\cD{{\cal D}}
\def\cG{{\cal G}}
\def\cL{{\cal L}}
\def\cP{{\cal P}}
\def\cN{{\cal N}}
\def\cA{{\cal A}}
\def\cGone{{\cal G}^{1}}
\def\cJ{{J_*}}
\def\cT{{\cal T}}
\def\Leb{{\rm Leb}}
\def\LD{{\text{LDim}}}
\newcommand{\area}{\mathrm{Area}}
\newcommand{\Shat}{\widehat{S}_{K+1}}
\newcommand{\Arr}[1]{\widehat{S}_{#1}}
\newcommand{\Shattwo}{\widehat{S}_2}
\newcommand{\Up}{\mathrm{Up}}
\newcommand{\Face}{\mathcal{F}}
\DeclareRobustCommand{\xx}{\mathsf{x}}
\DeclareRobustCommand{\yy}{\mathsf{y}}
\DeclareRobustCommand{\zz}{\mathsf{z}}
\newcommand{\panel}[1]{\textbf{(#1):}}

\begin{document}

\thispagestyle{plain}
\begin{center}
{\Large\bfseries A formula for determining where chaotic trajectories\\[0.5ex] rarely visit: theory and examples\par}
\vspace{5mm}
{\large Yoshitaka Saiki$^{1,*}$ and James A. Yorke$^{2}$\par}
\vspace{4mm}
{\small
$^1$Graduate School of Business Administration, Hitotsubashi University, Tokyo 186-8601, Japan\\[1mm]
$^2$Institute for Physical Science and Technology and the Departments of Mathematics and Physics,\\ University of Maryland, College Park, MD 20742, USA\\[1mm]
$^*$Corresponding author: yoshi.saiki@r.hit-u.ac.jp\par}
\end{center}
\vspace{3mm}
\begin{center}\textbf{Abstract}\end{center}
\begin{quote}
\setlength{\parindent}{0pt}\setlength{\parskip}{1.5mm}%
Some regions of chaotic attractors are visited so rarely that simulations greatly underestimate their extent. The pointwise dimension (PWD) of a point describes how the fraction of time spent near the point scales as its neighborhood shrinks. We explain the rarity through ``cold'' points, fixed points whose PWD exceeds the PWD at typical points.  We give a formula predicting PWD.
We prove the formula in several cases, including the classical Lorenz attractor; its PWD at the origin is about 5.435
 (which exceeds the dimension 3 of phase space).

In comparison, the pointwise dimension of typical attractor points is about 2.06.
Our new formula uses the exponents of a steady state or fixed point. They are easily determined from the Jacobian matrix at that point. We introduce the concept of active and passive exponents and apply the formula only using the active exponents. Under extra hypotheses, we prove a PWD formula that holds for every saddle steady state or fixed point $q$ in terms of the exponents of $q$. The stable exponents used in the formula are only those we call ``active.'' The formula holds for flows and maps, and the PWD it gives can be checked experimentally even where its hypotheses are not proved rigorously.

\end{quote}

\tableofcontents
\listoffigures
\clearpage
\section{Introduction}
\label{sec:introduction}
\begin{figure}[!tp]%
\centering
\begin{tabular}{@{}cc@{}}
\includegraphics[width=0.47\textwidth]{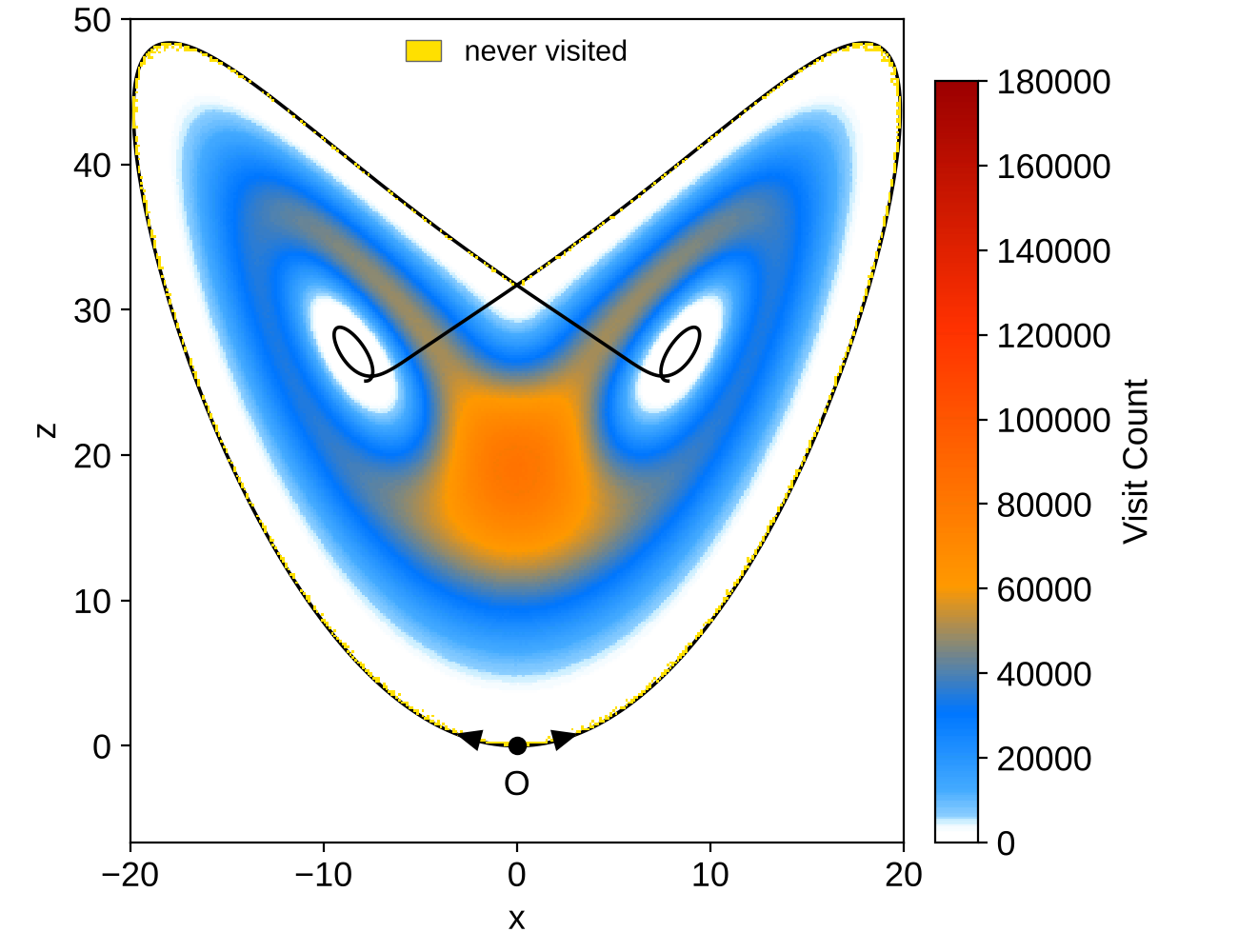} &
\includegraphics[width=0.47\textwidth]{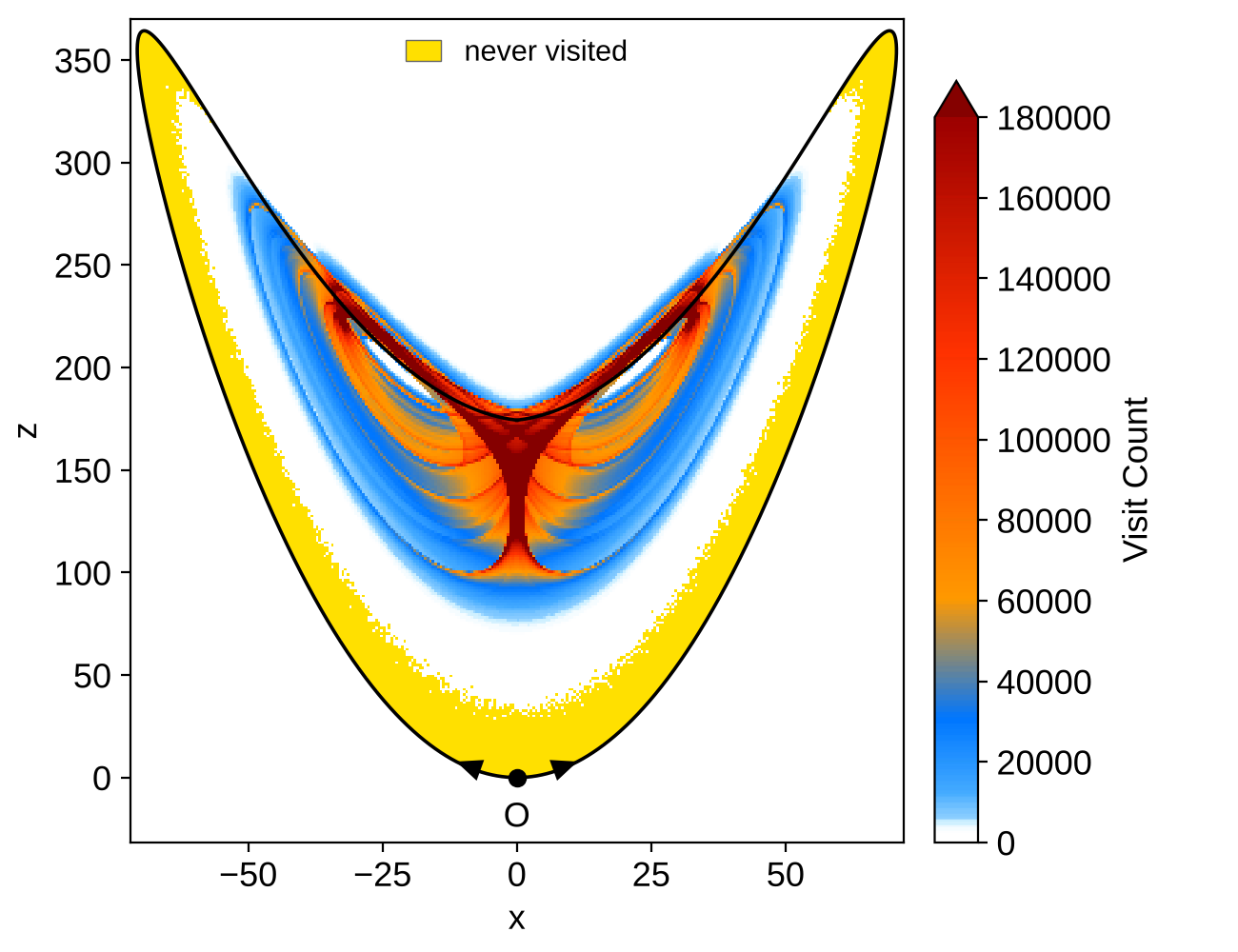}
\\[0.5em]
\parbox{0.47\textwidth}{\centering(a) $\rho=28$} &
\parbox{0.47\textwidth}{\centering(b) $\rho=190$}
\end{tabular}
\\[0.6em]
\includegraphics[width=0.9\textwidth]{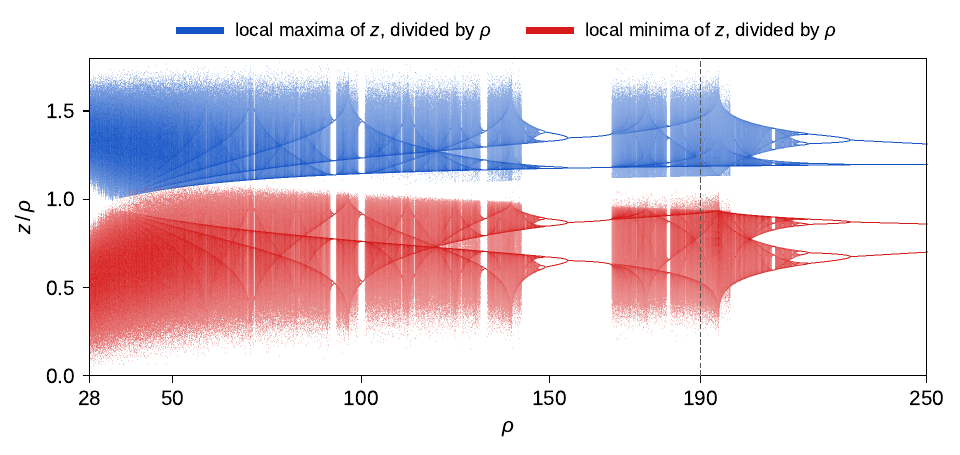}
\\[0.2em]
\parbox{0.9\textwidth}{\centering(c) $\rho$ from $28$ to $250$}
\caption[The Lorenz attractor and the unstable manifold of the origin]{{\bf\BF A figure that motivated our investigation of the existence of cold points: the Lorenz attractor and the unstable manifold of the origin.} Density maps of the Lorenz attractor projected to the $(\xx,\zz)$ plane. Red and orange: frequently visited; blue: rarely visited; white: very rarely visited; yellow: cells inside the black curve, apart from the two eyes, that no trajectory point visits. The black curve consists of the two branches of the unstable manifold of the origin $O$ as they leave $O$; it marks the outer edge of the attractor for $\rho=28$ (for $\rho=190$, see (b)), and points near it are visited too rarely to be seen. \panel{a}~$\rho=28$, from $10^9$ trajectory points (one every $0.01$ time units for $10^7$ time units; $300\times300$ grid). There are very few yellow cells, and they lie just along the unstable manifold of $O$. The $\zz$-axis is contained in the stable manifold of $O$, and points near the $\zz$-axis are slowly attracted toward $O$ vertically while being strongly repelled horizontally. Each branch of the black curve is shown for one loop around the steady state at the center of the opposite eye. \panel{b}~$\rho=190$, from $10^9$ trajectory points (one every $0.01$ time units for $10^7$ time units). The origin $O$ (black dot) lies far below the part of the attractor that is visible, and the gap is much larger than for $\rho=28$: no point of the trajectory came closer to $O$ than $31$. Each branch of the black curve is shown until it first crosses $\xx=0$. Unlike for $\rho=28$, the black curve is not the outer edge of the visible attractor: $22\%$ of the visits lie above its upper part, outside the region it encloses. Counting as white the cells with fewer than $1800$ visits ($1\%$ of the top of the color scale), about half ($52\%$) of the region inside the black curve is white or yellow, but it holds only $1/400$ of the $10^9$ points; the yellow cells, about a quarter of the region, hold none of them (a run ten times longer reaches only $16\%$ of them), and they presumably belong to the attractor too, so long enough trajectories will visit them.  For $\rho=190$ our formula predicts $\PWD(O)=\Dim_2=1+\beta_1/|\beta_2|\approx\,15.37$, compared with $5.435$ for $\rho=28$ ($\beta_3$ is passive, Proposition~\ref{prop:lorenz_passive}). In simulations the motion at $\rho=190$ is chaotic: the largest Lyapunov exponent of the attractor is about $2.12$. \panel{c}~The local maxima (blue) and minima (red) of $\zz$, divided by $\rho$, while $\rho$ is increased slowly from $28$ to $250$, at $10^{-4}$ per time unit. Dashed line: $\rho=190$, as in panel~(b). Where the bands shrink to a few curves the motion is periodic, for example for $146.8<\rho<166.06$ and for $\rho>215.36$. A minimum of $\zz$ near $0$ requires a passage close to $O$, and the lowest minima rise with $\rho$.}
\label{fig:lorenz-1}
\end{figure}

A chaotic attractor of a differential equation or a map can have
``cold'' points, whose neighborhoods typical trajectories rarely visit. The
outer envelope of the attractor of the Lorenz system is such a set (Fig.~\ref{fig:lorenz-1}); this
feature of the Lorenz attractor has not been explained. We explain this feature here and use
this example to understand cold regions in a broad class of flows and invertible maps.

Several terms are used in this Introduction before they are defined precisely.
Table~\ref{tab:terms} lists them, with a short description of each and the place where it is defined.

\begin{table}[htbp]
\caption{{\bf\BF Terms used in the Introduction before their precise definitions.}}
\label{tab:terms}
\centering
\renewcommand{\arraystretch}{1.25}
\begin{tabular}{@{}>{\raggedright\arraybackslash}p{0.22\textwidth}>{\raggedright\arraybackslash}p{0.50\textwidth}>{\raggedright\arraybackslash}p{0.23\textwidth}@{}}
\toprule
Term & In brief & Defined in \\
\midrule
steady state; saddle; stable manifold $W^s$; unstable manifold $W^u$ & a point where the right-hand side vanishes; a steady state that some nearby trajectories approach and others leave; the points whose trajectories tend to it as $t\to\infty$; as $t\to-\infty$ & ``The Lorenz system''; Section~\ref{sec:setup} \\
physical measure $\mu$ & $\mu(S)$ is the long-run fraction of time a typical trajectory spends in the set $S$ & ``Pointwise dimension and cold points''; Assumption~\ref{assum:P} \\
pointwise dimension $\PWD(p)$ & the exponent $d$ for which $\mu(B(\eps,p))$ shrinks like $\eps^d$ & Eq.~\eqref{eq:pwd_intro}; Section~\ref{sec:setup} \\
cold point & a steady state or fixed point $q$ at which $\PWD(q)$ is larger than the dimension of the attractor & ``Pointwise dimension and cold points'' \\
Lyapunov exponents $\beta_j$ of $q$ & the real parts of the eigenvalues of the linearization at $q$, in decreasing order & ``The steady state $q$''; Eq.~\eqref{eq:exponents} \\
candidate dimensions $\Dim_i$ & one number for each stable exponent $\beta_i$ & Eq.~\eqref{eq:candidates_intro} \\
active, passive & $\beta_i$ is active if some point of the attractor other than $q$ approaches $q$ at exactly the exponential rate $\beta_i$; otherwise it is passive & ``Active and passive exponents''; Definition~\ref{defn:active_passive} \\
\ACTIVE{} & $\PWD(q)$ is the smallest candidate dimension of an active exponent & ``Active-minimal points''; Eq.~\eqref{eq:conj_intro} \\
Kaplan--Yorke formula; Lyapunov exponents $\beta_j$ of the attractor & a formula for the dimension of an attractor in terms of the average exponential rates at which nearby trajectories separate or approach & ``What is new'' \\
linearized coordinates; boxes $B(1)$, $B(\eps)$ & coordinates near $q$ in which the flow is linear; the cubes $|x_j|\le1$ and $|x_j|\le\eps$ in those coordinates & Section~\ref{subsec:linearization} \\
entry set $S_i(\eps)$ & the points where trajectories enter $B(1)$ through its $i$-th faces and go on to enter $B(\eps)$ through its $i$-th faces & Definition~\ref{def:core} \\
flux; flux measure $\gamma$ & $\gamma(S)$ is how often typical trajectories enter $B(1)$ through the set $S$ of its boundary & Section~\ref{sec:theorem}, Eq.~\eqref{eq:flux_measure} \\
Poincar\'e section & the points where trajectories cross a chosen surface in a chosen direction & with Fig.~\ref{fig:lorenz-poincare} \\
Assumptions $\cP$, $\cL$, $\cA$, $\cG$, $\cG^{\rm UpBnd}$ & $\cP$: the physical measure exists; $\cL$: near $q$ the flow is linear in suitable coordinates, with real, distinct exponents; $\cA$: exactly one stable exponent is active; $\cG$: the flux hypothesis; $\cG^{\rm UpBnd}$: an upper bound on the flux, needed when several exponents are active & Assumptions~\ref{assum:P}, \ref{assum:L}, \ref{assum:A}, \ref{assum:G}, \ref{assum:GUp} \\
\bottomrule
\end{tabular}
\end{table}

{\bf\BF Simulations and rigorous computations.} In this paper a \textbf{simulation} is a numerical computation that is not rigorous: for example, a trajectory computed in floating-point arithmetic, with no bound on its error. Simulations give motivation and evidence, never proof. A \textbf{rigorous computation} is one in which every error is bounded, as in interval arithmetic; what it establishes is proved. For the Lorenz system we rely on the rigorous computations of Tucker~\cite{tucker2002focm} and Immler~\cite{Immler2018}. The proofs in this paper use no rigorous computation of our own.

\medskip\noindent{\bf\BF Pointwise dimension and cold points.}
We will often put terminology and symbols in bold when they are first defined.
The dimension of a chaotic attractor $X$ can be defined in a number of
ways~\cite{Farmer1983,GrassbergerProcaccia1983}, often using the
\textbf{physical measure} $\mu$ of the attractor. The attractor attracts
nearby points: almost every trajectory that starts near $X$ spends, in the
long run, almost all of its time close to $X$. The attractor lies in
$N$-dimensional space $\R^N$, with $N=3$ for the Lorenz system. For a region
$S$ of $\R^N$, $\mu(S)$ is the long-run fraction of time such a trajectory
spends in $S$; we assume this fraction is the same for almost every starting
point near $X$. Thus $\mu(S)=1$ for every open region $S$ containing $X$, and
$\mu(S)=0$ for every $S$ whose closure does not intersect $X$. Let
$B(\eps,p)$ be a ball of radius $\eps$ about $p$; then $\mu(B(\eps,p))$ is the
probability of finding a trajectory point within $\eps$ of $p$. The
\textbf{pointwise dimension}~\cite{Young1982,Farmer1983} at a point $p$ of the
attractor, written $\PWD(p)$, is the exponent $d$ for which

\begin{equation}
\label{eq:pwd_intro}
\mu\bigl(B(\eps,p)\bigr)\SIM\eps^{d},
\text{ meaning}\ 
\lim_{\eps\to0}\frac{\log\mu(B(\eps,p))}{\log\eps}=d.
\end{equation}
Throughout, the symbol ``$\SIM$'' between two quantities means that they have the same exponent: $f\SIM g$ means that, as $\eps\to0$, $\log f/\log g\to1$, not $f/g\to1$. For example, $2\eps^d\SIM\eps^d$. The higher $\PWD(p)$ is, the
less frequently trajectories come close to $p$. For large classes of attractors, it has been proved~\cite{Young1982,ledrappieryoung1985b,barreiraPesinSchmeling1999} that $\PWD(p)$ has the same value at almost every point $p$ of the attractor (with respect to $\mu$); see Section~\ref{sec:ae}. We call the value, when it exists, the \textbf{dimension of the attractor},
written $\dim X$; $\dim X$ is the pointwise dimension of typical points. A steady state or fixed point is not one of the typical points, and its pointwise dimension usually differs from $\dim X$~\cite{Halsey1986}. At the origin of the Lorenz
system $\PWD(O)$ is about $5.435$ (Corollary~\ref{cor:lorenz}), larger than $3$, the dimension of
the phase space. This excess is not a contradiction: $\PWD(q)$ measures how fast the
measure of a small ball shrinks, not the dimension of a set, and at an
exceptional point it can exceed the dimension of the phase space. The
dimension of the Lorenz attractor, in the sense just defined, is about $2.06$,
as estimated by the K-Y formula. We define the \textbf{coldness} of a point $p$ of the attractor to be $\Delta(p)=\PWD(p)-\dim X$. We call $p$ a \textbf{cold point} if $\Delta(p)>0$; a cold point is \textbf{very cold} if $\Delta(p)>1$, and \textbf{slightly cold} otherwise.

{\bf\BF Coldness distinguishes Lorenz from H\'enon.} Both attractors contain a cold saddle: the origin $O$ of the Lorenz system and a fixed point of the H\'enon map. What distinguishes them is the coldness of that saddle. The Lorenz origin is very cold, $\Delta\approx3.4$ at $\rho=28$ and $\Delta\approx13.2$ at $\rho=190$ (the K-Y dimensions of the attractors are $2.06$ and $2.13$), while the H\'enon fixed point is only slightly cold, $\Delta\approx0.1$. The two are examples of opposite types of attractor: near the Lorenz origin the depletion is plainly visible in simulations (Fig.~\ref{fig:lorenz-1}(a,\,b)), while near the H\'enon fixed point it cannot be seen (Section~\ref{subsec:henon}).

{\bf\BF  The steady state $q$, ``Exponents'' of $q$ for a ``flow''.} 
Throughout this paper, {\BF$q$} is a steady state of {\bf\BF a flow}, \ie, an autonomous differential equation  $dx/dt =F(x)$, so $F(q)=0$. 
Let $q$ be a saddle steady state. Some trajectories approach $q$ as
$t\to+\infty$ and others as $t\to-\infty$, each at some exponential rate $\beta$, \ie,
$\|x(t)-q\|\SIM e^{\beta t}$ as $t\to+\infty$ when $\beta<0$ or
as $t\to-\infty$ when $\beta>0$. In other words, $\frac1t\log\|x(t)-q\|\to\beta$. Furthermore, each such $\beta$ is the real part of an eigenvalue of the
Jacobian matrix $DF(q)$, counted with multiplicity (as in Eq.~\eqref{eq:lorenz_eig_vals} below). We say that such a $\beta$ is an {\bf\BF exponent of $q$}. 

Throughout, the exponents are numbered in decreasing order,
\[
\beta_1 \ge \cdots \ge \beta_K \;>\; 0 \;>\; \beta_{K+1} \ge \cdots \ge \beta_N ,
\]
so that $q$ has $K$ unstable and $N-K$ stable exponents; this notation is repeated
with the rest of the notation in Section~\ref{sec:setup}.
An exponent {\bf\BF $\beta_i$, or its index $i$, is unstable} if
$\beta_i>0$ and \textbf{stable} if $\beta_i<0$. The $\beta_i$ are often
called the Lyapunov exponents of the saddle $q$. For the Lorenz system, the eigenvalues are
real, so each exponent is an eigenvalue.

{\bf\BF Invertible maps.}
For a fixed point $q$ of a map $F$, the exponents are
$\beta_i=\log|\lambda_i|$, where the $\lambda_i$ are the eigenvalues of
$DF(q)$. 

Corresponding to each stable exponent $\beta_i$ (\ie, $\beta_i<0$), the
saddle $q$ has a \textbf{candidate pointwise dimension}
\begin{equation}
\label{eq:candidates_intro}
\Dim_i := (i-1) + \frac{\beta_1 + \cdots + \beta_{i-1}}{|\beta_i|}.
\end{equation}
Each $\Dim_i$ is the K-Y expression, formed from the first $i-1$
exponents and divided by the $i$-th; we call the resulting numbers the
\textbf{candidate dimensions}, and we conjecture that the pointwise dimension of $q$ is always one of them.

{\medskip\noindent{\bf\BF Active and passive exponents.} A stable exponent of $q$ need not be the exponential rate at which any trajectory in the attractor approaches $q$. Call a stable exponent $\beta_i$ \textbf{active} if some point of the attractor other than $q$ approaches $q$ at exactly the exponential rate $\beta_i$, and \textbf{passive} otherwise (made precise in Definition~\ref{defn:active_passive}). At least one stable exponent is active.}

{\medskip\noindent{\bf\BF Active-minimal points.} We call $q$ \textbf{\ACTIVE} if
\begin{equation}
\label{eq:conj_intro}
\PWD(q)\;=\;\min\,\{\Dim_i:\ \beta_i\ \text{is active}\}.
\end{equation}
In other words, $\PWD(q)$ is the smallest candidate dimension of an active exponent. When $\beta_{K+1}$ is the only active exponent, $q$ is \ACTIVE{} precisely when
\begin{equation}
\label{eq:main_intro}
\PWD(q)\;=\;\Dim_{K+1}\;=\;K+\frac{\beta_1+\cdots+\beta_K}{|\beta_{K+1}|}.
\end{equation}
A flow and its time-one map have the same exponents, so Eq.~\eqref{eq:main_intro} applies to maps and flows alike. A periodic point of period $n$ is a fixed point of $F^n$, and Eq.~\eqref{eq:main_intro} is applied to $F^n$.}

\begin{figure}[!tbp]
\centering
\includegraphics[width=0.8\textwidth]{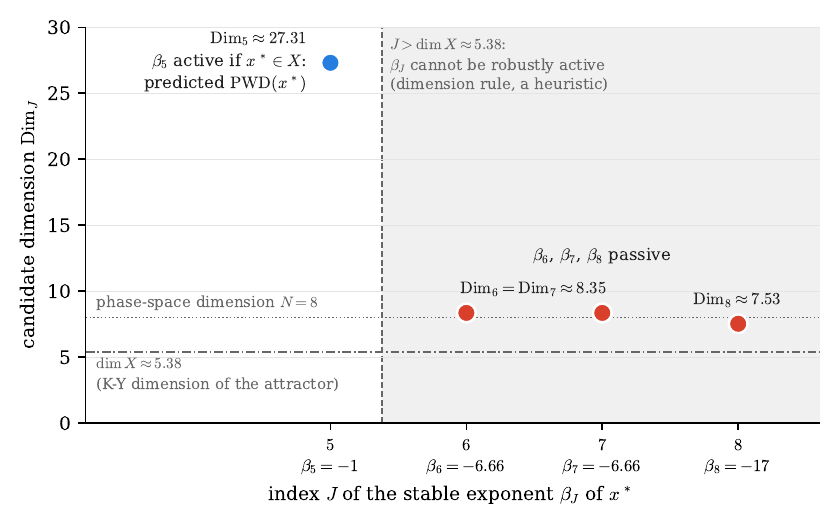}
\caption[Candidate dimensions of a steady state of the Lorenz 1996 system]{\label{fig:l96_candidates}{\bf\BF Taking the minimum in Eq.~\eqref{eq:conj_intro}: the candidate dimensions of a steady state of the Lorenz 1996 system} ($N=8$, $F=8$; Section~\ref{sec:lorenz96}). The steady state $x^*=(8,\dots,8)$ has four unstable exponents, $\beta_1=\beta_2=7$ and $\beta_3=\beta_4\approx4.66$, and four stable ones; for each stable exponent $\beta_J$ the figure shows its candidate dimension $\Dim_J$. Eq.~\eqref{eq:conj_intro} takes the minimum over the active exponents only. Blue: $\Dim_5\approx27.3$. The exponent $\beta_5$ is the only one that can be active, so if $x^*$ lies in the attractor $X$, Eq.~\eqref{eq:conj_intro} predicts $\PWD(x^*)=\Dim_5$. Red: the candidate dimensions of $\beta_6$, $\beta_7$ and $\beta_8$, which are passive; they are much smaller than $\Dim_5$, but they do not enter the minimum. $\Dim_6=\Dim_7$ because $\beta_6$ and $\beta_7$ are the real parts of a complex pair of eigenvalues. In the gray region, $J>\dim X\approx5.38$, the dimension rule~\eqref{eq:dimrule} of Section~\ref{sec:robust_dim}, a heuristic, says that $\beta_J$ cannot be robustly active. Horizontal lines: $\dim X$, the K-Y dimension of $X$, and the dimension $N=8$ of phase space. Whether $x^*$ lies in $X$ is not known; Section~\ref{sec:lorenz96} gives simulations.}
\end{figure}

{Only active exponents enter the minimum. Figure~\ref{fig:l96_candidates} illustrates this restriction for the steady state $x^*$ of an eight-dimensional system, the Lorenz 1996 system (Section~\ref{sec:lorenz96}). Only its weakest stable exponent, $\beta_5$, can be active (Proposition~\ref{prop:l96_passive}). So if $x^*$ lies in the attractor, Eq.~\eqref{eq:conj_intro} predicts $\PWD(x^*)=\Dim_5\approx27.3$, although the three passive exponents have much smaller candidate dimensions, between $7.5$ and $8.4$.}

{\medskip\noindent{\bf\BF The conjecture.} Our central conjecture is the following.}

\begin{conjecture}
\label{conj:main}
{For almost every chaotic attractor, in the sense of prevalence (a notion of ``almost every'' for systems rather than for points; Section~\ref{sec:setup}), every saddle steady state or fixed point of the attractor is \ACTIVE, \ie, $\PWD(q)$ satisfies Eq.~\eqref{eq:conj_intro}.}
\end{conjecture}

{The origin of the Lorenz system is \ACTIVE{} (result~1 below).}

{\medskip\noindent{\bf\BF What we prove.} We prove that $q$ is \ACTIVE{} in the cases below. Results 1--3 and~10 are about specific systems and have no hypotheses. A short account of these results is given in the Letter~\cite{SY_letter}.

\smallskip\noindent\emph{One active exponent}.
\begin{enumerate}[\rm 1.]
\item For the Lorenz system, Eq.~\eqref{eq:lorenz} below, with $\rho=28$, the origin $O$ is \ACTIVE\ (Corollary~\ref{cor:lorenz}).
\note $\beta_2$ is active and $\beta_3$ is passive (Proposition~\ref{prop:lorenz_passive}). The attractor lies in $\R^3$, so its dimension is at most $3$, and $O$ is a very cold point.
\item Again, for the Lorenz system with $\rho=28$, every point of the unstable manifold $W^u(O)$ has the same pointwise dimension as $O$ (Theorem~\ref{thm:wu_pwd}).
\note in the Lorenz attractor the whole outer edge is therefore very cold.
\item For a tunable solenoid, the fixed point $q$ is \ACTIVE{} (Proposition~\ref{prop:solenoid}).
\item For a saddle fixed point $q$ of a uniformly hyperbolic attractor of an invertible map: if exactly one stable exponent is active, then $q$ is \ACTIVE\ (Theorem~\ref{thm:uh-one}).
\note the tunable solenoids are examples.
\note with several active exponents, $\PWD(q)$, when it exists, lies between two bounds set by the slowest and the fastest exponential rates at which points of the attractor approach $q$ (Lemma~\ref{lem:uh-bounds}).
\item For general flows we use two assumptions, stated in Sections~\ref{sec:setup} and~\ref{sec:theorem}: near $q$ the flow becomes linear after a smooth change of coordinates, and the exponents at $q$ are real and distinct, $\beta_1>\cdots>\beta_K>0>\beta_{K+1}>\cdots>\beta_N$ (Assumption~$\cL$); and the flux hypothesis (Assumption~$\cG$) on how often typical trajectories enter a small box about $q$ near its stable manifold.
\par\bigskip\noindent Assume that a saddle steady state $q$ of a flow satisfies $\cL$ and $\cG$, and that $\beta_{K+1}$ is its only active exponent. Then $q$ is \ACTIVE\ (Corollary~\ref{cor:1active}).
\note so $\PWD(q)=\Dim_{K+1}$, as in Eq.~\eqref{eq:main_intro}.
\item For a flow, under the assumptions of result~5: the average frequency $\Gamma_\eps$ with which a typical trajectory enters $B(\eps)$ satisfies $\Gamma_\eps\SIM\eps^{\Dim_{K+1}}$ (Corollary~\ref{thm:frequency}), and the mean duration of a visit stays between two positive constants as $\eps\to0$ (Theorem~\ref{thm:avg_transit_nd}).
\note $\Gamma_\eps$ is directly measurable from a typical long trajectory and has the same exponent as $\mu(B(\eps))$. This equality of exponents makes a cold point's $\PWD$ observable without resolving the measure: one counts approaches rather than measuring volumes.
\note for the trajectories that enter $B(\eps)$, the mean duration of a visit is essentially constant: it lies between two positive constants that do not depend on $\eps$, so it neither grows nor shrinks as $\eps\to0$. In general we prove only these bounds. If $K=1$, then we prove that the mean duration tends to $1/\beta_1$ as $\eps\to0$ (Proposition~\ref{thm:transit_shell}).
\note at the Lorenz origin for $\rho=28$, visits to $B(\eps)$ last about $1/\beta_1\approx0.085$ time units on average when $\eps$ is small.
\end{enumerate}
\noindent\emph{Several active exponents.}
\begin{enumerate}[\rm 1.]\setcounter{enumi}{6}
\item Under Assumptions~$\cL$ and~$\cG$ and one further hypothesis, an upper bound on the flux at each active exponent (Assumption~\ref{assum:GUp}), $q$ is \ACTIVE, and $\Gamma_\eps\SIM\eps^{\PWD(q)}$ (Theorem~\ref{thm:several}).
\item Under the hypotheses of result~7, if only one active exponent $\beta_i$ has $\Dim_i=\PWD(q)$, then the mean duration of a visit stays between two positive constants as $\eps\to0$ (Theorem~\ref{thm:several_duration}).
\note two active exponents can have the same, smallest, candidate dimension only if $\beta_1+\cdots+\beta_J=0$ for some $J$, presumably an event of probability zero, and we do not treat that case.
\item For skew product systems, a class of maps that contains the tunable solenoids, under two hypotheses on explicit measures that take the place of the flux hypotheses, $q$ is \ACTIVE, with any number of active exponents (Theorem~\ref{thm:affine}).
\note Proposition~\ref{prop:three_card} checks these hypotheses for the tunable solenoid of result~10; its map is Lipschitz but not differentiable, which the proof of Theorem~\ref{thm:affine} allows.
\item There is a tunable solenoid for which the exponents $\beta_2$ and $\beta_3$ of the fixed point $q$ are both active, and $q$ is \ACTIVE, with $\PWD(q)=\Dim_3=5/2$ (Proposition~\ref{prop:three_card}).
\note the strongest contracting exponent, $\beta_3$, determines $\PWD(q)$. We also prove that $q$ is slightly cold: the pointwise dimension at typical points lies between $2$ and the Kaplan--Yorke dimension of the attractor, about $2.28$ (Proposition~\ref{prop:three_card_cold}). The map is linear near $q$; elsewhere it is Lipschitz but not differentiable: its radial maps have corners (Section~\ref{subsec:skew}).
\item For a rectangle map, a piecewise affine map that stretches each of finitely many boxes of a cube over the whole cube in $K$ directions and squeezes it in the other $N-K$ directions (Section~\ref{subsec:rect}): if an explicit measure, the rest measure, has a density in the weaker contracting coordinates that is bounded above and positive near $q$, then $q$ is \ACTIVE, with any number of active exponents (Theorem~\ref{thm:rect}).
\note there are rectangle maps in which $\beta_2$ and $\beta_3$ are active and $\PWD(q)=\Dim_3=8/3$; in which $\beta_2$, $\beta_3$ and $\beta_4$ are all active and $\PWD(q)=\Dim_4=7/2$; and in which $\beta_2$ and $\beta_3$ are active and $\beta_4$ is passive, so that $\PWD(q)=\Dim_3=4$ although $\Dim_4=3.25$ is smaller (Examples~\ref{ex:rect_five}, \ref{ex:rect_nine} and~\ref{ex:rect_beta4}). In the first two, $q$ is slightly cold (Proposition~\ref{prop:rect_cold}). The maps are discontinuous across the boundaries of the boxes.
\end{enumerate}
Maps, and repeated and complex exponents, add only notation (blocks in place of single coordinates, and a norm that is a disk on each complex pair); Appendix~\ref{app:general} says how every proof changes for them, and proves for them that $q$ is \ACTIVE\ under the hypotheses of results~5 and~7 (Theorem~\ref{thm:gen}) and the bounds on the mean duration of a visit of results~6 and~8 (Theorem~\ref{thm:gen_duration}; for a map, on the mean number of iterates per visit). Where the exposition is easier to follow in three dimensions we say so and work there, taking the Lorenz origin as the running example.}

{\medskip\noindent{\bf\BF What we do not prove.} Conjecture~\ref{conj:main} itself, for almost every chaotic attractor; the case in which a passive exponent is weaker than an active one, which we exclude throughout (the generic ordering stated after Definition~\ref{defn:active_passive}); Theorem~\ref{thm:wu_pwd} when $W^u(q)$ has dimension two or more (Conjecture~\ref{conj:wu_K}); for rectangle maps whose strips are stretched into, not onto, the interval, with images that overlap without forming a partition, the value of $\PWD(q)$: there hypothesis~(A) can fail, and we prove only lower and upper bounds (Appendix~\ref{app:rect:into}); and the dimension rule of Section~\ref{sec:robust_dim}, which is a heuristic. For the Lorenz system at $\rho=190$, the H\'enon map and the Lorenz 1996 system, our values come from simulations (the subsection on $\rho=190$ at the end of Section~\ref{sec:theorem}, and Section~\ref{sec:numerics}). For the H\'enon map the formula $\PWD(q_H)=\Dim_2$ itself rests on a heuristic argument~\cite{grebogi1988}, not a proof, and there is no proof that the chaotic attractor seen in simulations of the H\'enon map exists~\cite{galias2015henon}.}

{\bf\BF The Lorenz system.} Our principal example is the Lorenz
system, written with the standard parameter values Lorenz used (he called them $\sigma=10$ and $b=8/3$; in Eq.~\eqref{eq:lorenz} they appear as numbers), leaving only
$\rho$ as a symbol since we vary it ($\rho=28$ throughout, except where we say otherwise):
\begin{equation}
\label{eq:lorenz}
\left\{
\begin{aligned}
\dot{\xx} &= 10\,(\yy-\xx),\\
\dot{\yy} &= \xx(\rho-\zz)-\yy,\\
\dot{\zz} &= \xx\yy - \tfrac83 \zz.
\end{aligned}
\right.
\end{equation}
The origin $O=(0,0,0)$ is a steady state (the right-hand sides of Eq.~\eqref{eq:lorenz} vanish there) on the boundary of the
chaotic attractor, whose existence was established rigorously by
Tucker~\cite{tucker2002focm}. $O$ is a \textbf{saddle}: some nearby trajectories approach $O$ and others move away from $O$. The Jacobian at $O$ has eigenvalues
\begin{equation}
\label{eq:lorenz_eig_vals}
\beta_1 \approx 11.8277 > 0 > \beta_2 \approx -2.6667 > \beta_3
\approx -22.8277.
\end{equation}
The \textbf{stable manifold} $W^s(O)$ is the set of points whose trajectories tend to $O$ as $t\to\infty$.
The \textbf{unstable manifold} $W^u(O)$ is the set of points whose trajectories emerge from $O$, \ie, tend to $O$ as $t\to-\infty$.
The eigenvectors of $\beta_1$ and $\beta_3$ lie in the $\xx\yy$-plane; the
unstable manifold is one-dimensional. The $\zz$-axis is invariant and lies in
the two-dimensional stable manifold; points on it tend to $O$ at the exponential rate
$\beta_2$.

\begin{figure}
\centering
\includegraphics[width=0.6\textwidth]{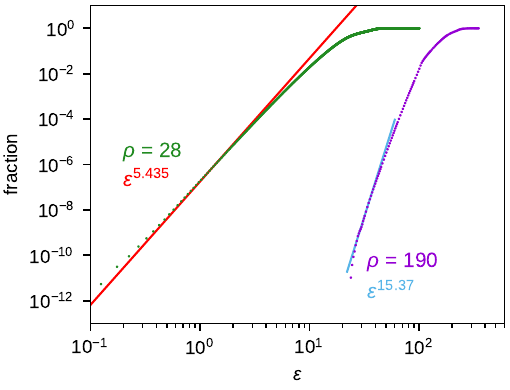}
\caption[PWD of $O$ for the Lorenz system, estimated from simulations]{{\bf\BF PWD of $O$ for the Lorenz system, estimated from simulations.}
For $\rho=28$ from a trajectory of length
$T=10^{11}$ ($10^{13}$ integration steps of
size $0.01$), and for $\rho=190$ from four trajectories of total length $9.6\times10^{8}$ ($4.8\times10^{11}$ steps of size $0.002$).
The fraction of points that lie within a distance $\eps$ of $O$ is plotted
on a log-log scale.
The straight lines have the slopes that our formula, Eq.~\eqref{eq:PWD_formula_intro}, predicts, $\Dim_2=5.435$
for $\rho=28$ and $15.37$ for $\rho=190$; they are
drawn for comparison, not fitted.
The $\rho=28$ data are what led us to conjecture the formula, and we claim nothing more for them; the $\rho=190$ data were computed afterwards. For $\rho=190$ no point of these trajectories came closer to $O$ than $23.8$, so the data begin at $\eps\approx24$. The local slope of these data is about $15$ for $30\le\eps\le40$, smaller for larger $\eps$ (about $12$ near $\eps=70$), and larger below $\eps=30$, where fewer than $500$ points are counted. Successive data points along a trajectory are not
statistically independent and we offer no significance estimates, so the
agreement is motivation, not evidence. The formula is proved here
under the hypotheses of Section~\ref{sec:theorem}, which hold at $\rho=28$ (Corollary~\ref{cor:lorenz}), not by this plot.}
\label{fig:lorenz-3}
\end{figure}

\begin{figure}
\centering
\includegraphics[width=0.95\textwidth]{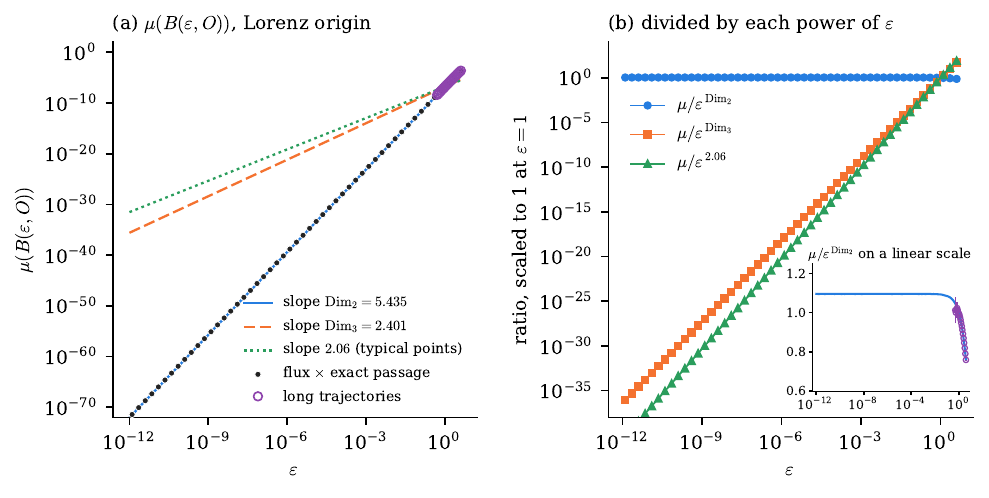}
\caption[$\mu(B(\eps,O))$ at the Lorenz origin down to $\eps=10^{-12}$]{\label{fig:lorenz_ratio}{\bf\BF $\mu(B(\eps,O))$ at the Lorenz origin down to $\eps=10^{-12}$ ($\rho=28$, round balls).} {\panel{a}~$\mu(B(\eps,O))$ on log--log axes. Black dots: the measured flux of trajectories past the stable manifold of $O$, times the time each trajectory spends in $B(\eps,O)$, computed from the Lorenz equations (Section~\ref{subsec:lorenz_sims}); no constant is fitted. Purple circles: long trajectories, $1.2\times10^{10}$ time units in all, where their standard error is below $10\%$. The lines have the slopes $\Dim_2\approx5.435$, $\Dim_3\approx2.401$ and $2.06$, the dimension at typical points, and pass through the value at $\eps=1$. \panel{b}~$\mu(B(\eps,O))$ divided by $\eps^{\Dim_2}$, by $\eps^{\Dim_3}$ and by $\eps^{2.06}$, each scaled to $1$ at $\eps=1$. Only the first ratio stays constant: from $\eps=10^{-2}$ down to $10^{-12}$ it varies by less than $0.2\%$. Inset: $\mu(B(\eps,O))/\eps^{\Dim_2}$ on a linear scale, with the long-trajectory values and their standard errors. Direct sampling (Fig.~\ref{fig:lorenz-3}) cannot reach such small $\eps$.}}
\end{figure}

{\bf Rarely visited neighborhoods.} Studying simulations of the Lorenz system suggested that there are points of the attractor whose neighborhoods are rarely visited.
See Fig.~\ref{fig:lorenz-1} (panel (b) has $\rho=190$). Panel~(c) follows the local maxima and minima of $\zz$ as $\rho$ grows from $28$ to $250$.
We have created a formula that can be applied to steady states of flows and to
fixed points of invertible maps. A map $F$ is invertible if it has an inverse: if
$F(x)=y$, then $F^{-1}(y)=x$. The formula was suggested by a
simulation, Fig.~\ref{fig:lorenz-3}: for the standard Lorenz system
we measured how often a typical trajectory is within a distance $\eps$ of
$O$, and the time fraction appeared to scale as $\eps^{5.435}$.
A later computation follows $\mu(B(\eps,O))$ much further, down to $\eps=10^{-12}$, where $\mu(B(\eps,O))$ is about $10^{-70}$: it multiplies the measured rate at which trajectories pass close to the stable manifold of $O$ by the time each of them spends in $B(\eps,O)$, which is computed from the Lorenz equations (Fig.~\ref{fig:lorenz_ratio} and Section~\ref{subsec:lorenz_sims}). Divided by $\eps^{\Dim_2}$, $\Dim_2\approx5.435$, the result is constant to within $0.2\%$ for every $\eps$ from $10^{-2}$ down to $10^{-12}$.

\begin{figure}
\centering
\includegraphics[width=0.55\textwidth]{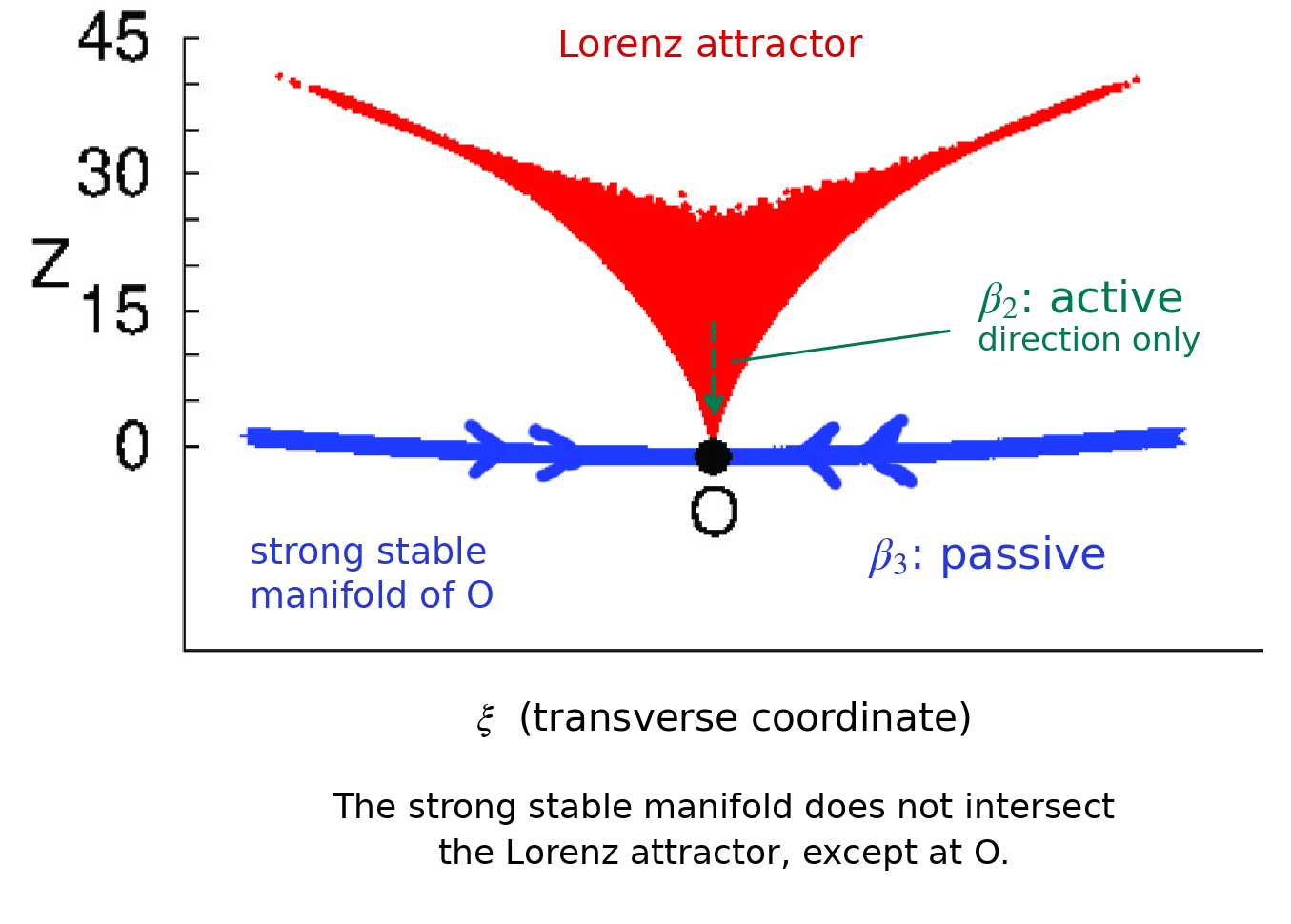}

\includegraphics[width=0.95\textwidth,height=0.4\textwidth]{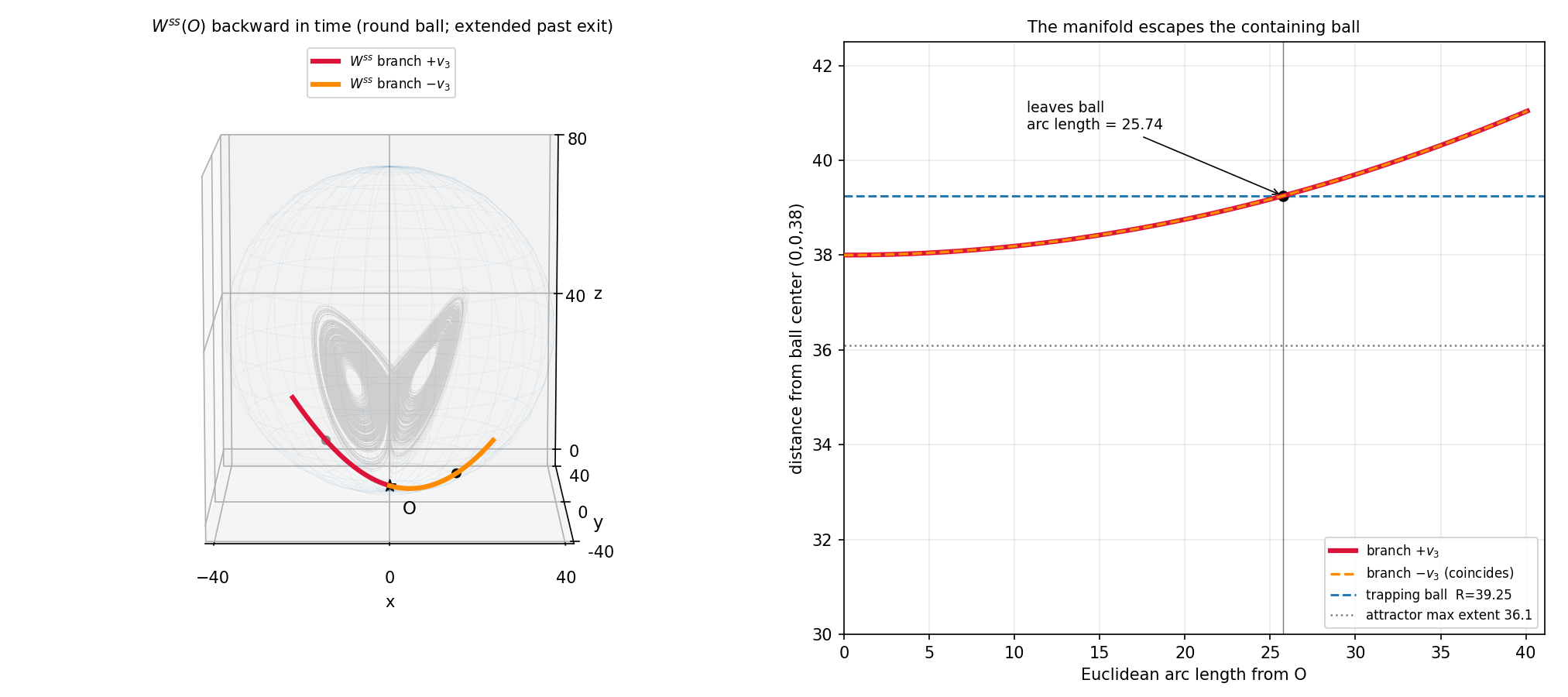}

\caption[Why $\beta_3$ is passive at the Lorenz origin]{{\bf\BF Why $\beta_3$ is passive at the Lorenz origin ($\rho=28$): the strong stable manifold intersects the attractor only at $O$.}
{\bf Top:} the Lorenz attractor seen along the unstable eigenvector of
$O$, which is perpendicular to the page. The red set is the attractor (labeled ``Lorenz attractor'') and
the blue curve is the strong stable manifold $W^{ss}(O)$, along which points approach $O$ at the exponential rate $\beta_3$ (arrows); the horizontal coordinate $\xi$ is transverse to the unstable direction, and the vertical one is $\zz$. In this
projection the two intersect only at $O$, and they intersect orthogonally. The strong stable manifold does not intersect the attractor, except at $O$, so $\beta_3$ is passive. The green dashed arrow marks the only direction in which points of the attractor approach $O$, the direction of the active exponent $\beta_2$.
{\bf Bottom:} $W^{ss}(O)$ followed backward in time (a simulation). {\bf Left:} its two branches
and the ball $B_R$ of radius $39.25$ about $(0,0,38)$. Outside $B_R$ the distance from the center decreases along every trajectory~\cite{l1963,leonov1987}, so $B_R$ contains the attractor. {\bf Right:} the
distance from the center of $B_R$ against arc length from $O$;
the two curves coincide by the symmetry $(\xx,\yy,\zz)\mapsto(-\xx,-\yy,\zz)$. The
branches leave $B_R$ at arc length $\approx26$ and never return. Every point of the attractor has its whole
backward orbit in $B_R$, so no point of $W^{ss}(O)$ other than $O$ lies in
the attractor: $\beta_3$ is passive (Definition~\ref{defn:active_passive}). Proposition~\ref{prop:lorenz_passive} proves, without a computer, that the two branches leave every bounded region.}
\label{fig:lorenz-4}
\end{figure}

\begin{figure}[!tbp]
\centering
\includegraphics[width=0.78\textwidth]{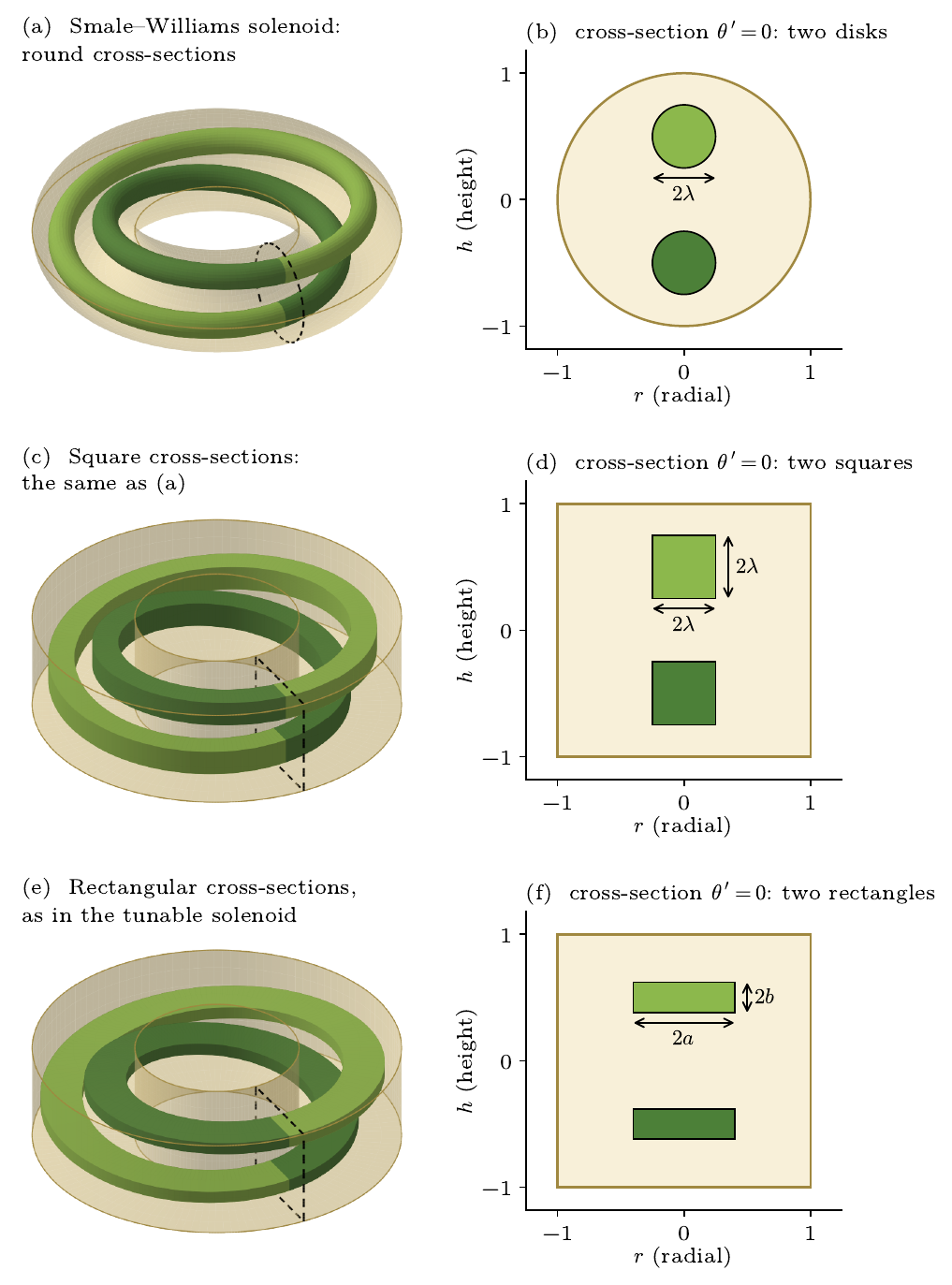}
\caption[The Smale--Williams solenoid and solenoids with square and rectangular cross-sections]{\label{fig:sw_vs_square}{\bf\BF The Smale--Williams solenoid, the same map with square cross-sections, and a solenoid with rectangular cross-sections.} {Each map takes the solid torus $T$ into itself: it doubles the angle $\theta$ around the torus and maps the cross-section of $T$ at angle $\theta$ into the cross-section at angle $\theta'=2\theta$; $r$ is the radial coordinate and $h$ the height. The image $f(T)$ (green) is a tube that winds twice around inside $T$ (yellow). Light and dark green are the images of the halves $0\le\theta<\pi$ and $\pi\le\theta<2\pi$ of $T$. On the right are the cross-sections $\theta'=0$ of $T$ and of $f(T)$. \panel{a,\,b}~The Smale--Williams solenoid~\cite{smale1967,williams1974}: $T$ has round cross-sections, and the map shrinks each of them by the same factor $\lambda$ in every direction (here $\lambda=1/4$), so $f(T)$ is a round tube, and its cross-section is two disks of diameter $2\lambda$. \panel{c,\,d}~The same map on a torus with square cross-sections: it shrinks $r$ and $h$ by the same factor $\lambda$, and it does exactly what the map of (a) does. \panel{e,\,f}~Rectangular cross-sections: the map shrinks $r$ by a factor $a$ and $h$ by a smaller factor $b$ (here $a=0.4$ and $b=0.12$), so the cross-section of $f(T)$ is two rectangles of width $2a$ and height $2b$. At the fixed point $q$ of the maps of (a) and (c) the two contracting exponents are equal, $\beta_2=\beta_3=\ln\lambda$; in (e) they are $\beta_2=\ln a$ and $\beta_3=\ln b$, and they can be chosen separately. The tunable solenoids of this paper have rectangular cross-sections, and in addition their rectangles change width as they go around $T$ (Figs.~\ref{fig:solenoid100} and~\ref{fig:solenoid}), which lets $\PWD(q)$ and the dimension of the attractor be set separately (Section~\ref{sec:solenoid}).}}
\end{figure}

\begin{figure}[!tbp]
\centering
\includegraphics[width=0.72\textwidth]{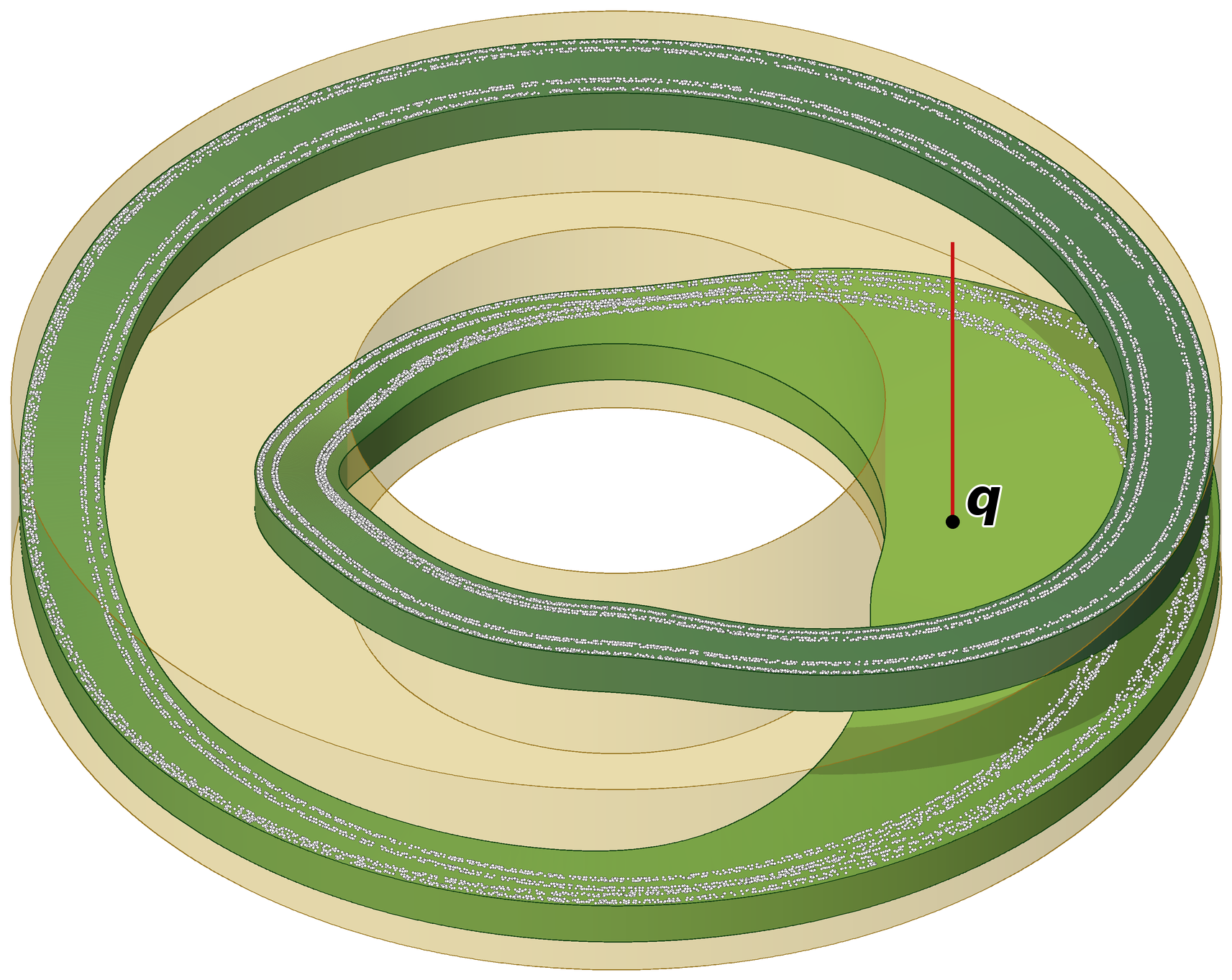}
\caption[A tunable solenoid with $\PWD(q)=100$]{\label{fig:solenoid100}{\bf\BF A tunable solenoid with $\PWD(q)=100$.} The solid torus $T$ (yellow) and its image $f(T)$ (green), a tube that wraps twice around inside $T$, drawn to scale for the map of Section~\ref{sec:solenoid100} with $a_0=2^{-1/99}$ and $b=1/5$. Both $T$ and $f(T)$ have rectangular cross-sections. The attractor is the intersection of the images $f^{n}(T)$, $n\ge0$; $q$ is its fixed point. The green is lighter where the tube is the image of the part of $T$ near the cross-section through $q$, and darker for the image of the opposite part, which returns to the cross-section through $q$ narrow and near the outer wall of $T$, far from $q$. White dots: $20\,000$ points of one trajectory, each drawn on the top face of the tube above the point. None is near $q$. The red vertical line rises from $q$. Its part inside $T$ belongs to the strong stable manifold of $q$ (the points that approach $q$ at the fastest exponential rate, $\ln b$), which intersects the attractor only at $q$; the line is continued above $T$ to make it visible.}
\end{figure}

\begin{figure*}[!tbp]
\centering
\includegraphics[width=0.95\textwidth]{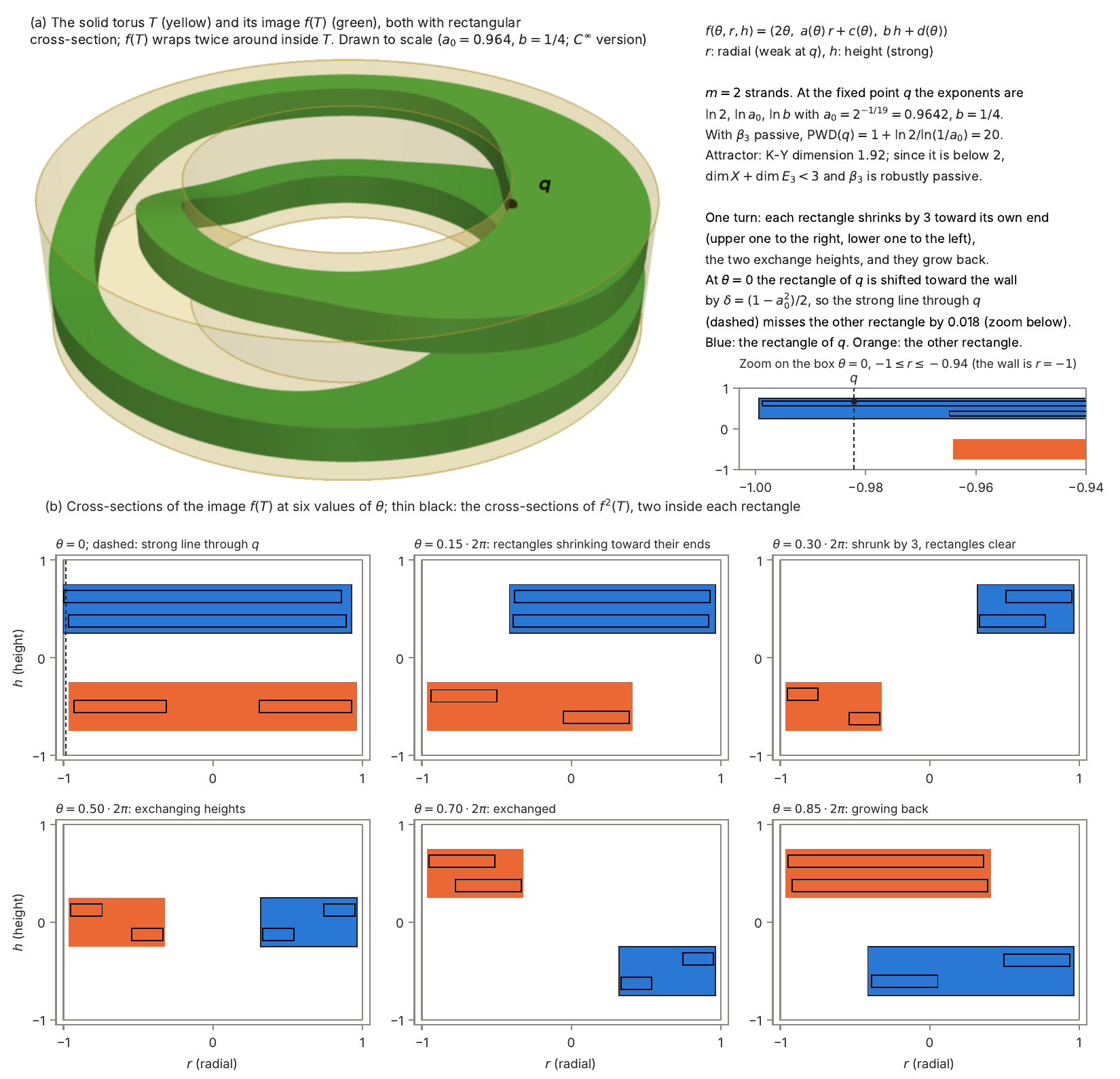}
\caption[The tunable solenoid with $\PWD(q)=20$ and its cross-sections]{\label{fig:solenoid}{\bf\BF The tunable solenoid ($C^\infty$ version) of Section~\ref{sec:solenoid}, with $\PWD(q)=20$, for $m=2$, $a_0=2^{-1/19}$,
$b=1/4$.} Unlike the Smale--Williams solenoid (Fig.~\ref{fig:sw_vs_square}), both $T$ and $f(T)$ have
rectangular cross-sections; $r$ is radial and $h$ is height. \panel{a}~The solid torus $T$, with rectangular cross-section, and
its image
$f(T)$, a tube wrapping twice around inside $T$, drawn to scale.
\panel{b}~Cross-sections of $f(T)$ at six values of $\theta$; blue is the
rectangle of $q$. The thin black rectangles are the cross-sections of $f^2(T)$: each rectangle of $f(T)$ over $\theta$ contains two of them, the images of the two rectangles over the preimage angle of $\theta$ that carries it. The fixed point is $q=(0,-0.9821,2/3)$; its strong
stable line (dashed) misses the other rectangle by $0.018$ (zoom). \emph{Comparison with Fig.~\ref{fig:solenoid100}.} The two maps have the same form. In both, the image $f(T)$ winds twice around inside $T$, the rectangles narrow, exchange heights and widen again during a turn, $\beta_3$ is passive, and $\PWD(q)=1+\ln2/\ln(1/a_0)$: $100$ in Fig.~\ref{fig:solenoid100} and $20$ here. The two maps differ at the cross-section through $q$. In Fig.~\ref{fig:solenoid100} the other rectangle there is narrow and lies near the outer wall of $T$, far from $q$, so that the coldness of $q$ can be seen. Here both rectangles there span almost the whole width, and the strong stable line of $q$ misses the other rectangle only narrowly. For the map drawn here, every hypothesis of Theorem~\ref{thm:general}, including the flux hypothesis, is verified (Appendix~\ref{app:solenoid_proofs}).}
\end{figure*}

\begin{figure*}[!htbp]
\centering
\includegraphics[width=0.95\textwidth]{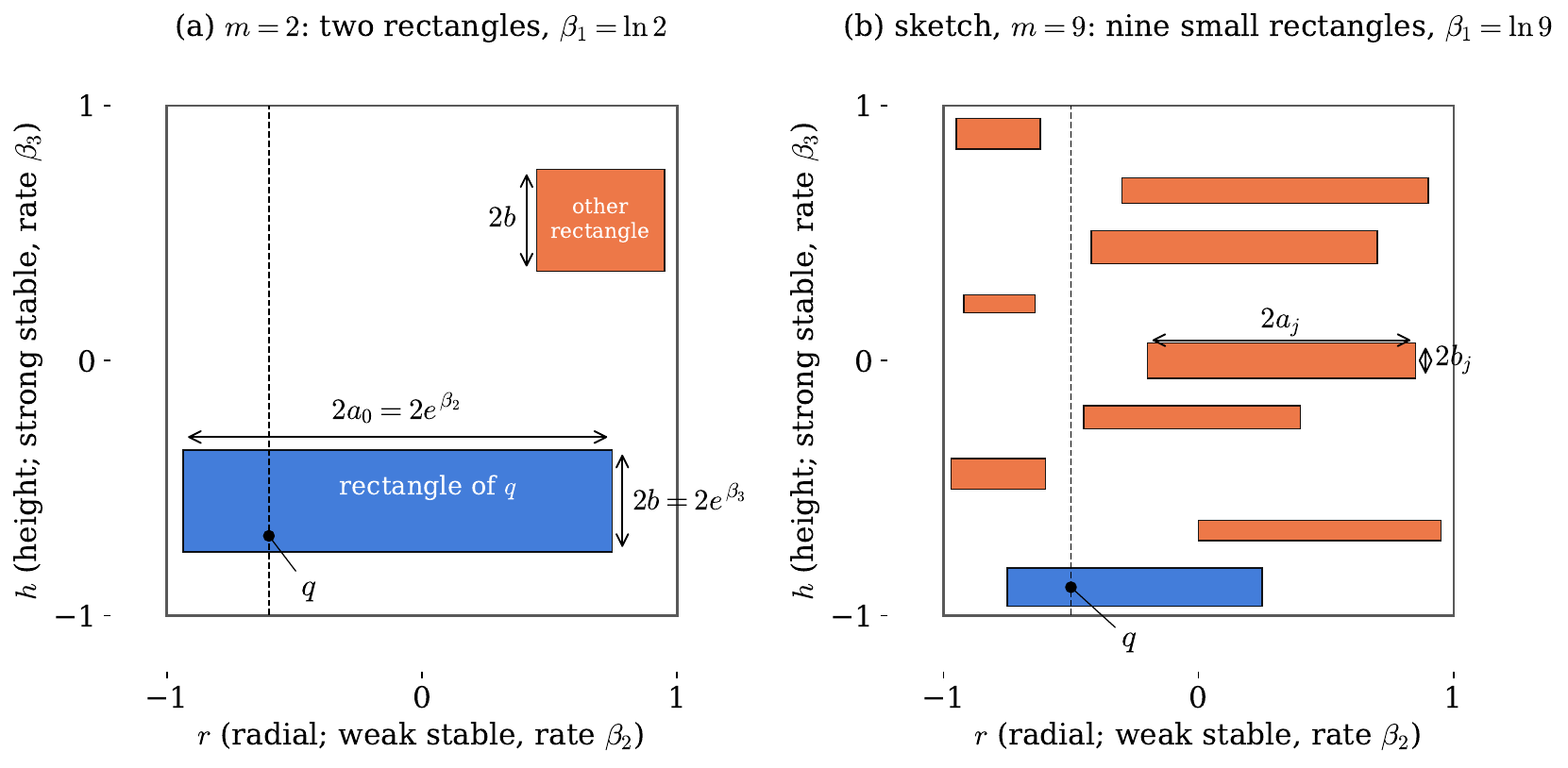}
\caption[The cross-section $\theta=0$ of a tunable solenoid]{\label{fig:solenoid_cross}{\bf\BF The cross-section $\theta=0$ of a tunable solenoid.} The square $|r|,|h|\le1$ is the cross-section of the solid torus $T$; the rectangles are where the image $f(T)$ crosses the plane $\theta=0$. \panel{a}~Two windings, $m=2$, drawn to scale for the map of Section~\ref{sec:solenoid100} (the map of Fig.~\ref{fig:solenoid100}) with $a_0=2^{-1/4}\approx0.841$ and $b=1/5$. Blue: the rectangle of the fixed point $q=(0,-0.6,-0.6875)$, low, which is the image of the cross-section $\theta=0$ itself; its width is $2a_0=2e^{\beta_2}$ in the radial coordinate $r$. Orange: the other rectangle, high, the image of the cross-section $\theta=\pi$, squeezed radially to a quarter and lying on the outer side, $0.45\le r\le0.95$. Both rectangles have height $2b=2e^{\beta_3}$ in the height coordinate $h$, and the number of rectangles gives $\beta_1=\ln2$.  Dashed: the strong stable line $\{\theta=0,\ r=r_q\}$ of $q$, which misses the orange rectangle. Here $\PWD(q)=1+\ln2/\ln(1/a_0)=5$. \panel{b}~A sketch, not drawn from a specific map, of the cross-section for $m=9$ windings, with $\beta_1=\ln9$: the image crosses the plane in nine small rectangles, and the width $2a_j$ and height $2b_j$ of each rectangle can be adjusted. The dashed strong stable line of $q$ again misses every rectangle except the rectangle of $q$, although some orange rectangles extend beyond the blue rectangle on either side.}
\end{figure*}

\medskip\noindent{\bf\BF Where the candidate dimensions come from.} The candidate dimensions are not pulled out of the air. 
Each candidate is the exponent $d$ for which an area shrinks like $\eps^d$; the terms are made precise in Sections~\ref{sec:setup} and~\ref{sec:theorem}.
Surround $q$ by a box $B(1)$ (a cube in the coordinates of Section~\ref{subsec:linearization}, in which the flow is linear), and inside it place a much smaller box $B(\eps)$ of the same shape, with sides $\eps$ times as long.
Most trajectories that enter $B(1)$ leave again without reaching $B(\eps)$.
For each stable direction $i$, the \textbf{entry set} $S_i(\eps)$ is the set of points on the two faces of $B(1)$ perpendicular to the $i$-th direction (the $i$-th faces of $B(1)$) whose trajectories go on to enter $B(\eps)$ through the $i$-th faces of $B(\eps)$.
The entry set $S_i(\eps)$ is a rectangle, and Lemma~\ref{lem:core_areas} shows that its area is a constant times $\eps^{\Dim_i}$.
So $\Dim_i$ says how fast the area of the $i$-th entry set shrinks as $\eps\to0$.

\medskip\noindent{\bf\BF Area, measure and flux.} Area is one \textbf{measure} of the size of an entry set.
A measure assigns a number $\ge0$ to each set, and to a union of disjoint sets it assigns the sum of their numbers.
This paper uses three. The first is area, on the boundary of $B(1)$.
The second is the physical measure $\mu$: $\mu(S)$ is the fraction of time a typical trajectory spends in $S$.
The third is the \textbf{flux} $\gamma$: for a set $S$ of the boundary of $B(1)$, $\gamma(S)$ is the number of times per unit time, in the long run, that a typical trajectory enters $B(1)$ through $S$.
Area knows nothing about the attractor. Flux does: for the Lorenz system the trajectories of the attractor enter $B(1)$ only through a set of zero area (Section~\ref{sec:theorem}), so most sets of positive area have zero flux.
The pointwise dimension is determined by the flux through the entry sets, not by their area, because $\mu(B(\eps))$ is the flux into $B(\eps)$ times the average length of a visit, and that average stays bounded (Section~\ref{sec:conditional}).
Which candidate the pointwise dimension equals is therefore decided by the attractor, through the flux.

\medskip\noindent{\bf\BF What is new.} The Kaplan--Yorke formula~\cite{kaplan1979,frederickson1983}
predicts the dimension of an attractor from the attractor's Lyapunov exponents. These exponents are numbers $\beta_1\ge\beta_2\ge\cdots\ge\beta_N$ (here the Lyapunov exponents of the attractor, not of $q$), one for each of the $N$ directions:
the average exponential rates at which nearby trajectories of the attractor separate (positive exponents) or approach each other (negative exponents).
Let $j$ be the largest index for which $\beta_1+\cdots+\beta_j\ge0$. The \textbf{Kaplan--Yorke (K-Y) dimension} of the attractor is
\[
 j+\frac{\beta_1+\cdots+\beta_j}{|\beta_{j+1}|}.
\]
Equivalently, each
contracting direction $i$ (one with $\beta_i<0$) gives a candidate K-Y expression, $(i-1)+(\beta_1+\cdots+\beta_{i-1})/|\beta_i|$, and the K-Y
dimension is the smallest candidate. For two-dimensional maps a formula for
the pointwise dimension at a periodic point is known~\cite{grebogi1987,grebogi1988};
in higher dimensions we know of no suggestion that a correct formula exists.
The K-Y expression in the exponents of $q$ has been tried as a possible
approximation~\cite{grebogi1988,SaikiSanjuanYorke2018}, but that approach fails, since K-Y gives $2.401$ at the Lorenz origin, instead of our result, $5.435$. Under the hypotheses of Section~\ref{sec:theorem} we prove that $\PWD(q)$ is again a
K-Y expression in the exponents of $q$, minimized only over the active
stable exponents. Which exponents are active is a property of the
attractor, not of the linearization at $q$: two systems whose steady states
have the same eigenvalues can have different pointwise dimensions there. In
two dimensions there is only one stable exponent, and it is always active;
the distinction first matters with two stable directions, as at the Lorenz
origin, where the strong stable manifold $W^{ss}(O)$, the curve of points that approach $O$ at the fastest exponential rate, the exponent $\beta_3$ of $O$, intersects the attractor only at $O$
(Fig.~\ref{fig:lorenz-4}). When the unstable manifold of $q$ is one-dimensional, every point of
$W^u(q)$ has the same pointwise dimension as $q$ (Theorem~\ref{thm:wu_pwd}), so in
the Lorenz attractor the whole outer edge is very cold.

\medskip\noindent{\bf\BF A second example.} Our second example is a \textbf{tunable solenoid}: the attractor of a map that stretches a solid torus and wraps it twice around inside itself, like the Smale--Williams solenoid~\cite{smale1967,williams1974}
(Section~\ref{sec:solenoid}, Figs.~\ref{fig:sw_vs_square} and~\ref{fig:solenoid100}). Figure~\ref{fig:sw_vs_square} shows how the two differ. The Smale--Williams solenoid has round cross-sections, and its map shrinks each of them by the same factor in every direction. Nothing requires a round cross-section: the same map on a torus with square cross-sections does exactly what the Smale--Williams map does (Fig.~\ref{fig:sw_vs_square}(c,\,d)). A round cross-section suits a map that shrinks every direction by the same factor; we want the two directions of the cross-section to shrink by different factors, and for that a square cross-section is the natural one. The tunable solenoid has square cross-sections, and its map shrinks the radial direction and the height by different factors, so the image crosses each cross-section in rectangles; the two contracting exponents of the fixed point then differ, and both can be chosen. The tunable solenoid attractor is \textbf{uniformly hyperbolic}. Uniform hyperbolicity means: at every point of the attractor,
every direction is a combination of directions that the map expands and directions that it contracts, and the factors of expansion and
contraction stay away from $1$, with the same bounds at every point of the attractor. For this map the pointwise dimension at a fixed point can be made as large as we like. In
Fig.~\ref{fig:solenoid100}, $\PWD(q)$ is $100$, while the Kaplan--Yorke dimension of the
attractor is about $1.60$. For every $a_0>1/4$ we prove that $q$ is cold, slightly cold for $a_0\le1/2$, and very cold for $a_0>0.642$, as in Fig.~\ref{fig:solenoid100}: the pointwise dimension at typical points lies between $1$ and the Kaplan--Yorke dimension of the attractor, which is less than $\PWD(q)=1+\ln2/\ln(1/a_0)$ (Proposition~\ref{prop:sol100_cold}).

In that figure the strong stable line of the fixed point $q$, drawn in red,
misses the other strand of the image: in the cross-section of $T$ through $q$, the other strand is narrow and lies near the outer wall of $T$, far from the red line (Fig.~\ref{fig:solenoid_cross}(a) draws this cross-section for the same map, with $a_0$ chosen so that $\PWD(q)=5$), so no point of the attractor
approaches $q$ at the strongest exponential rate: $\beta_3$ is not active. For this map the formula is proved directly, without the flux
hypothesis (Proposition~\ref{prop:solenoid}, proved in Section~\ref{sec:solenoid}). Figure~\ref{fig:solenoid} draws another tunable solenoid, with $\PWD(q)=20$, for comparison; its caption says how the two differ.

\begin{figure}
\centering
\begin{tabular}{cc}
\includegraphics[width=0.96\textwidth]{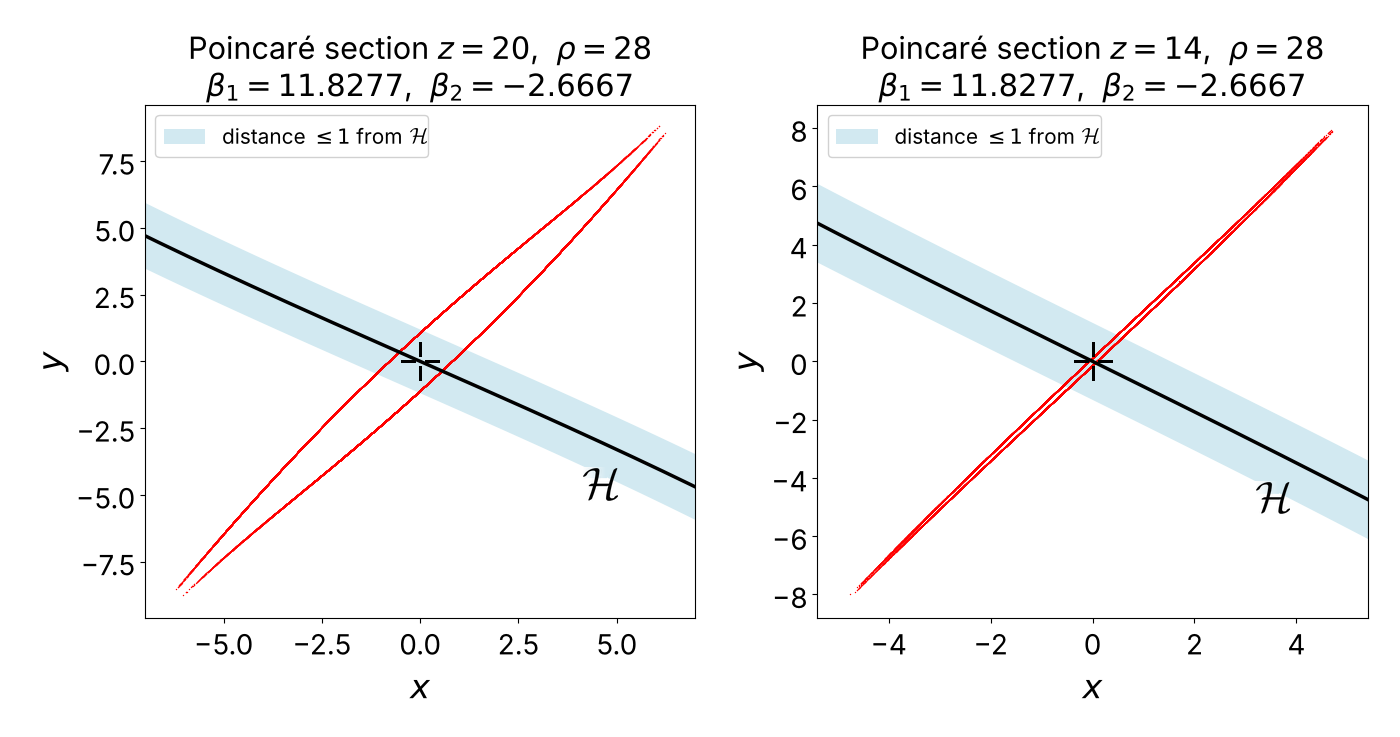}
\end{tabular}
\caption[Poincar\'e sections of the Lorenz attractor at $\zz=20$ and $\zz=14$]{{\bf\BF Poincar\'e sections of the Lorenz attractor at
$\zz=20$ (left) and $\zz=14$ (right) showing the attractor crossing
the stable manifold $W^s(O)$; the crossing is along the direction
of the exponent $\beta_2$.}
The strong stable manifold $W^{ss}(O)$ (\emph{passive} by
Assumption~$\cA$, proved in
Proposition~\ref{prop:lorenz_passive})
does not cross the attractor away from $O$.
The coordinates are the Lorenz $\xx$ and $\yy$. The black
curve $\mathcal{H}$ consists of the points of the Poincar\'e section whose
trajectories reach the local stable manifold of $O$ without crossing the
section again. It passes
through $\xx=\yy=0$, since the $\zz$-axis lies in $W^s(O)$, and it was computed as
the boundary between the points whose trajectories next loop around the right
wing of the attractor and those that next loop around the left. ($W^s(O)$
also intersects the section in infinitely many other curves, the preimages of $\mathcal{H}$ under the return map; they are not drawn.) The light blue band marks the
points within distance $1$ of $\mathcal{H}$. 
The black plus marks the point $\xx=\yy=0$, where the $\zz$-axis crosses the plane. The red curves cross $\mathcal{H}$, so the attractor meets the stable manifold of $O$, but not on the $\zz$-axis. The attractor appears as two thin red curves (each a Cantor set of curves),
showing that entry points into any small neighborhood of $O$ are
concentrated on a low-dimensional subset of the boundary.
The sectional attractor accumulates on $W^s(O)$ from both sides, as
it must: $O$ lies in the attractor and $\beta_3$ is passive, so $\beta_2$ is active.
From a trajectory of $5{,}000{,}000$ integration steps ($\Delta t=0.01$, RK4),
giving $61{,}594$ downward Poincar\'e crossings at $\zz=20$ and $28{,}809$ at $\zz=14$.
}
\label{fig:lorenz-poincare}
\end{figure}

\begin{figure}
\centering
\includegraphics[width=\textwidth]{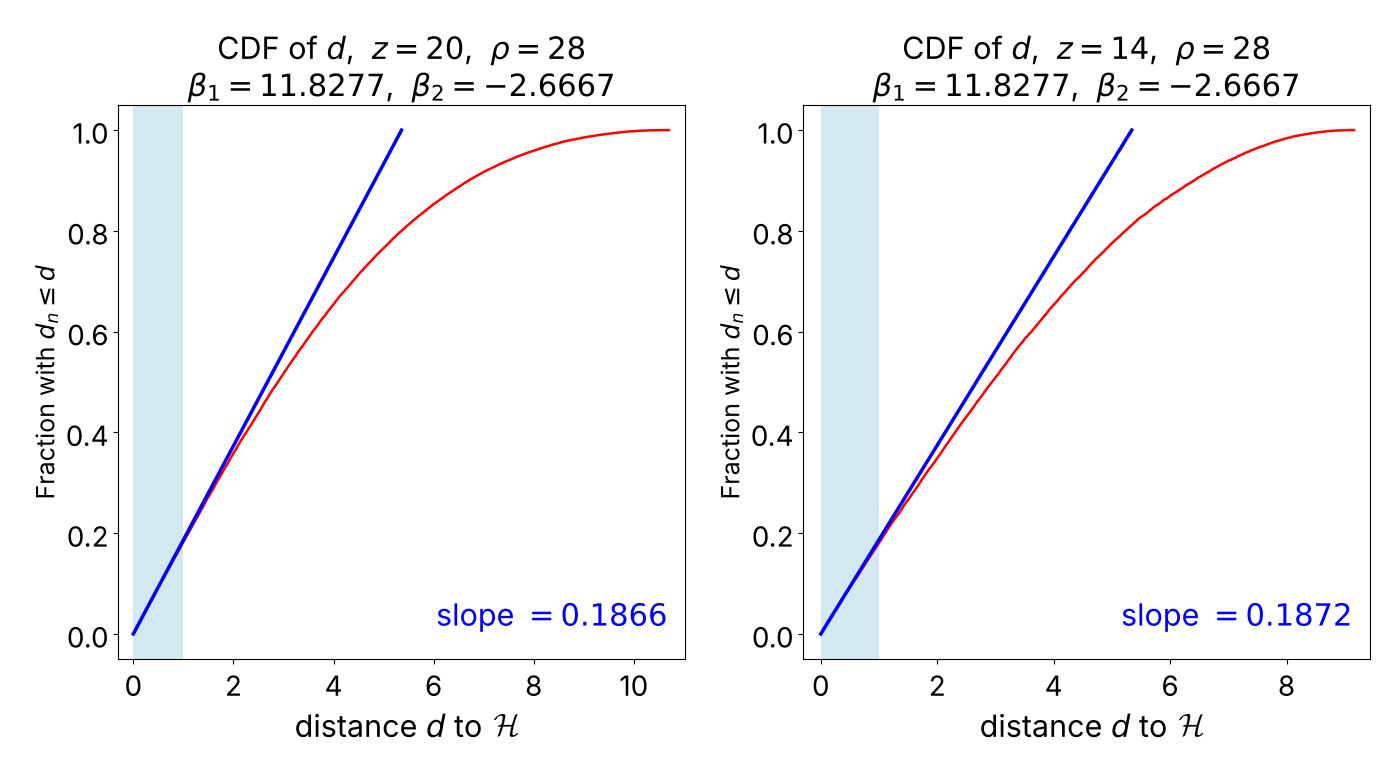}
\caption[The simulation that motivated the flux hypothesis: distribution of crossings near the stable manifold of $O$]{{\bf\BF Cumulative Distribution Function (CDF): the simulation that motivated Assumption~$\mathcal{G}$,
at the Lorenz origin ($\rho=28$).}
Poincar\'e sections at $\zz=20$ (left, $61{,}594$ crossings)
and $\zz=14$ (right, $28{,}809$ crossings),
from a trajectory of $5{,}000{,}000$ integration steps
($dt=0.01$, RK4).
These points are the same Poincar\'e crossings (red) in Fig.~\ref {fig:lorenz-poincare}. See also Fig.~\ref{fig:cube_uv}.
Horizontal axis: $d$, the distance in the plane of the Poincar\'e section
from a downward crossing to the curve $\mathcal{H}$ of
Fig.~\ref{fig:lorenz-poincare}. (The
unstable coordinate $u$ is defined only near $O$. Near $\mathcal{H}$, the value
of $|u|$ with which the trajectory later enters $B(1)$ is, to first order, a
positive multiple of $d$; the multiple varies along $\mathcal{H}$.)
Vertical axis: fraction of crossings with $d_n\le d$.
The red curve is the empirical CDF $\phi(d)$.
The blue line is the tangent at the origin,
with slope $s$ ({proportional to $\Lambda$}) estimated by fitting
$\phi(d)\approx s\,d+c_2\,d^{2}$ on $[0,2]$; $s=0.1866$ at $\zz=20$ and
$s=0.1872$ at $\zz=14$.
The positive slope, and the second-order smallness of the
deviation from linearity, are consistent with Assumption~$\mathcal{G}$: the
transverse flux is, to leading order, proportional to the width of a band about $\mathcal{H}$,
with a positive constant.
The light blue strip marks $d\le1$.
Eigenvalues: $\beta_1 \approx 11.83$, $\beta_2 \approx -2.67$.}
\label{fig:poincare_cdf}
\end{figure}

\begin{figure}[!tbp]
\centering
\includegraphics[width=0.8\columnwidth]{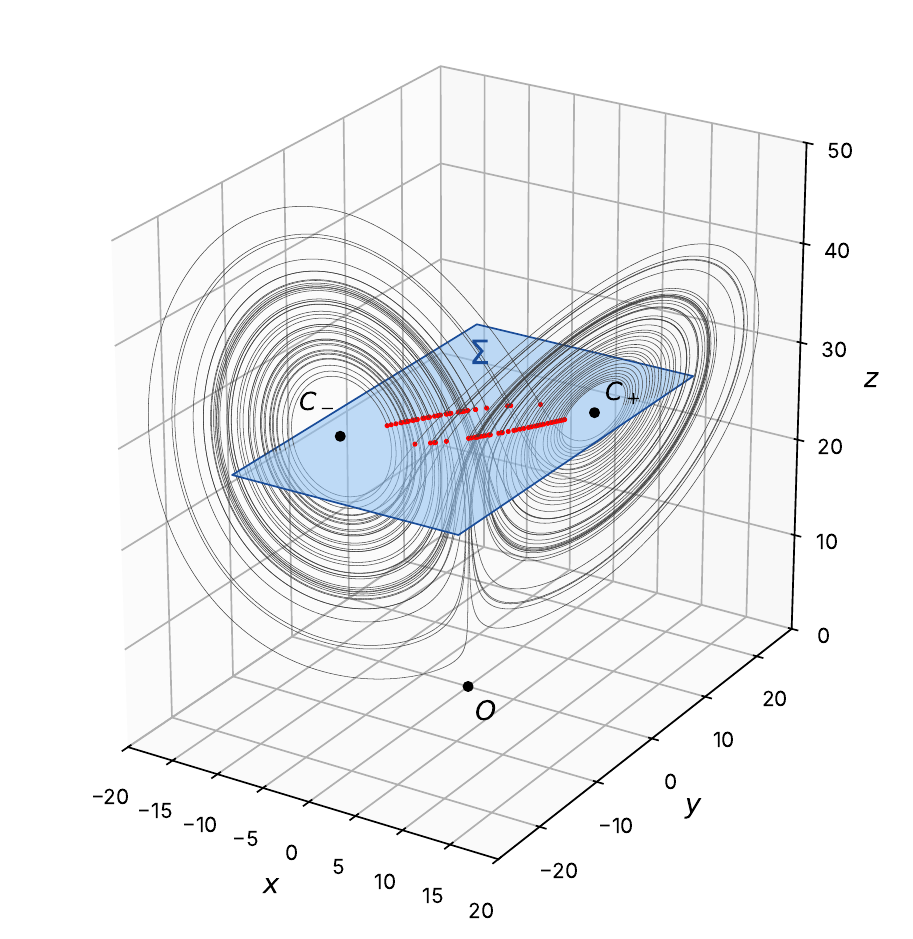}
\caption[Upward and downward crossings of the plane $\zz=27$]{{\bf\BF Orange upward crossings and red downward crossings of the plane $\zz=27$.}
 One trajectory
(gray; $60$ time units after a transient, fourth-order Runge--Kutta with step
$0.002$) crosses the plane $\zz=27$ alternately downward (red) and upward (orange).
On the plane, $\dot \zz=\xx\yy-72$, so the flow crosses it downward between the two
branches of the hyperbola $\xx\yy=72$ (green), on which $\dot \zz=0$, and upward outside
them. The hyperbola passes through the steady states
$C_\pm=(\pm6\sqrt2,\pm6\sqrt2,27)$, which lie in the plane. The return map of
Tucker's proof considers only the downward crossings: it takes each red point to
the next red point, and the orange crossings play no role. The red points appear to lie on
two thin curves in Tucker's Poincar\'e section $\Sigma=\{\zz=27,\ |x_1|,|x_2|\le6\}$
(blue). Here $x_1,x_2$ are Tucker's
coordinates, in which the linear part at $O$ is diagonal: $\xx=x_1+x_2$ and
$\yy=k_2x_1+k_3x_2$, with $k_2=1+\beta_1/10$ and $k_3=1+\beta_3/10$.  Black: the origin $O$ and $C_\pm$. $\Sigma$, a square in Tucker's coordinates, is a parallelogram inside the blue rectangle.}
\label{fig:sigma3d}
\end{figure}

\begin{figure}[!tbp]
\centering
\includegraphics[width=0.9\textwidth]{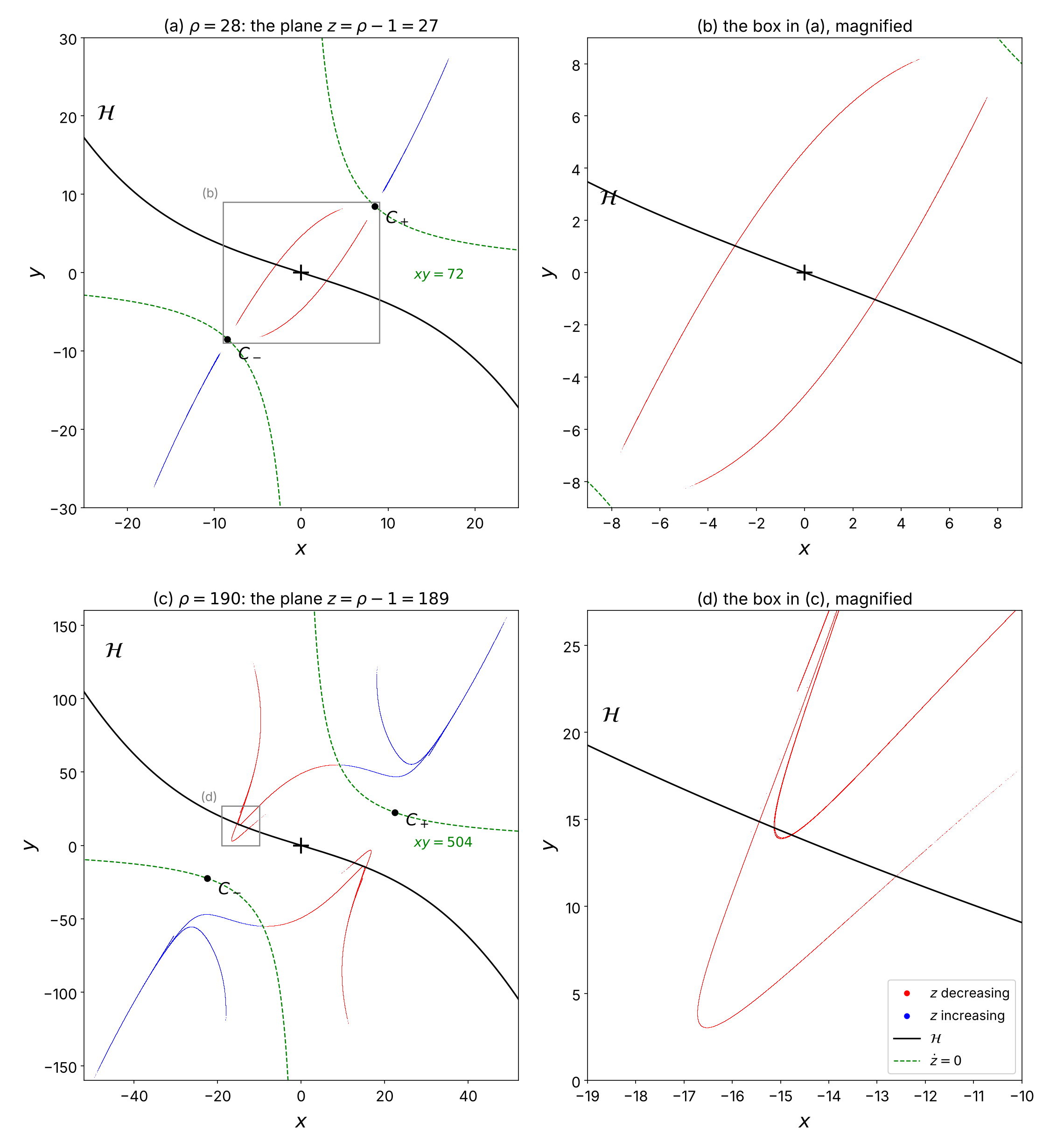}
\caption[Poincar\'e sections $\zz=\rho-1$ at $\rho=28$ and $\rho=190$]{{\bf\BF Poincar\'e sections $\zz=\rho-1$ at $\rho=28$ and $\rho=190$, crossed in both directions (simulation).}
(a) $\rho=28$, the plane $\zz=27$ of Tucker's section $\Sigma$ (Fig.~\ref{fig:sigma3d}); (c) $\rho=190$, the plane $\zz=189$.
Red: crossings with $\zz$ decreasing; blue: crossings with $\zz$ increasing.
Green dashed: the hyperbola $\xx\yy=b(\rho-1)$, on which $\dot\zz=0$; it passes through $C_\pm$ (black dots) and separates the downward crossings from the upward ones.
Black curve: $\mathcal{H}$, as in Fig.~\ref{fig:lorenz-poincare}. Black plus: $\xx=\yy=0$. The $\xx$ and $\yy$ scales differ.
(b), (d): the gray boxes of (a) and (c), magnified. At both values of $\rho$ the red curves cross $\mathcal{H}$; at $\rho=190$ they are folded.
The fraction of downward crossings within distance $d$ of $\mathcal{H}$ is about $0.24\,d$ at $\rho=28$ and $0.22\,d$ at $\rho=190$, for $d$ from $10^{-1}$ down to $10^{-4}$.
Four trajectories of $10^6$ time units each (fourth-order Runge--Kutta, step $0.002$); (a) and (c) show one of them.}
\label{fig:sections_rho28_190}
\end{figure}

Figure~\ref{fig:lorenz-poincare} shows Poincar\'e sections of the attractor. A \textbf{Poincar\'e section} is the set of points where trajectories cross a chosen surface in a chosen direction; here the surface is the plane $\zz=20$ or the plane $\zz=14$, crossed downward.
The attractor (shown as red dots) crosses the stable manifold, denoted by
$W^s(O)$; the crossing points lie in both the attractor and the stable
manifold of $O$, and their trajectories approach $O$ at the exponential
rate $\beta_2$ (the crossing is along the direction associated with the
active exponent $\beta_2$, not along the strong stable manifold
$W^{ss}(O)$ of Fig.~\ref{fig:lorenz-4}). Figure~\ref{fig:poincare_cdf} shows how the crossings
are spread across $W^s(O)$: the fraction of them within distance $d$ of the
curve $\mathcal{H}$ of Fig.~\ref{fig:lorenz-poincare} grows linearly in $d$. This observation is what motivated the flux hypothesis~$\cG$ of Section~\ref{sec:theorem}, which Appendix~\ref{app:G} proves for the Lorenz origin. Figure~\ref{fig:sigma3d} shows the
attractor in three dimensions, with the Poincar\'e section $\Sigma$ at $\zz=27$ used
in Tucker's proof~\cite{tucker2002focm}; the trajectory crosses $\Sigma$
downward on what appear to be two thin curves, like those of Fig.~\ref{fig:lorenz-poincare} at
$\zz=20$ and $\zz=14$.
Figure~\ref{fig:sections_rho28_190} shows the plane $\zz=\rho-1$, which contains $C_\pm$, crossed in both directions, for $\rho=28$ and for $\rho=190$. At both values of $\rho$ the downward crossings lie on thin curves that cross $\mathcal{H}$, and the fraction of downward crossings within distance $d$ of $\mathcal{H}$ is proportional to $d$, as in Fig.~\ref{fig:poincare_cdf}.

The exponent $5.435$ of that simulation (Fig.~\ref{fig:lorenz-3}) is larger than the phase-space dimension $N=3$: a
pointwise dimension is under no obligation to respect $N$.

At almost every point of the Lorenz attractor the pointwise dimension is the same number, about $2.06$.
(``Almost every'' refers to $\mu$: the remaining points form a set in which typical trajectories spend a fraction zero of their time.)
For the geometric Lorenz model a single value is proved to be attained almost everywhere (Section~\ref{sec:ae}); we estimate that value by the K-Y formula~\cite{kaplan1979,frederickson1983} applied to the Lyapunov exponents of the attractor,
$\approx(0.9056,\,0,\,-14.5723)$: $2+0.9056/14.5723\approx2.062$. (These exponents sum, as they must, to $-(10+1+\tfrac83)=-13.6667$.)
The remaining points include $O$, where $\PWD(O)\approx5.435$, and every point of the unstable manifold of $O$
(Theorem~\ref{thm:wu_pwd}); see also~\cite{Halsey1986}.

\begin{figure}
\centering
\includegraphics[width=0.6\linewidth]{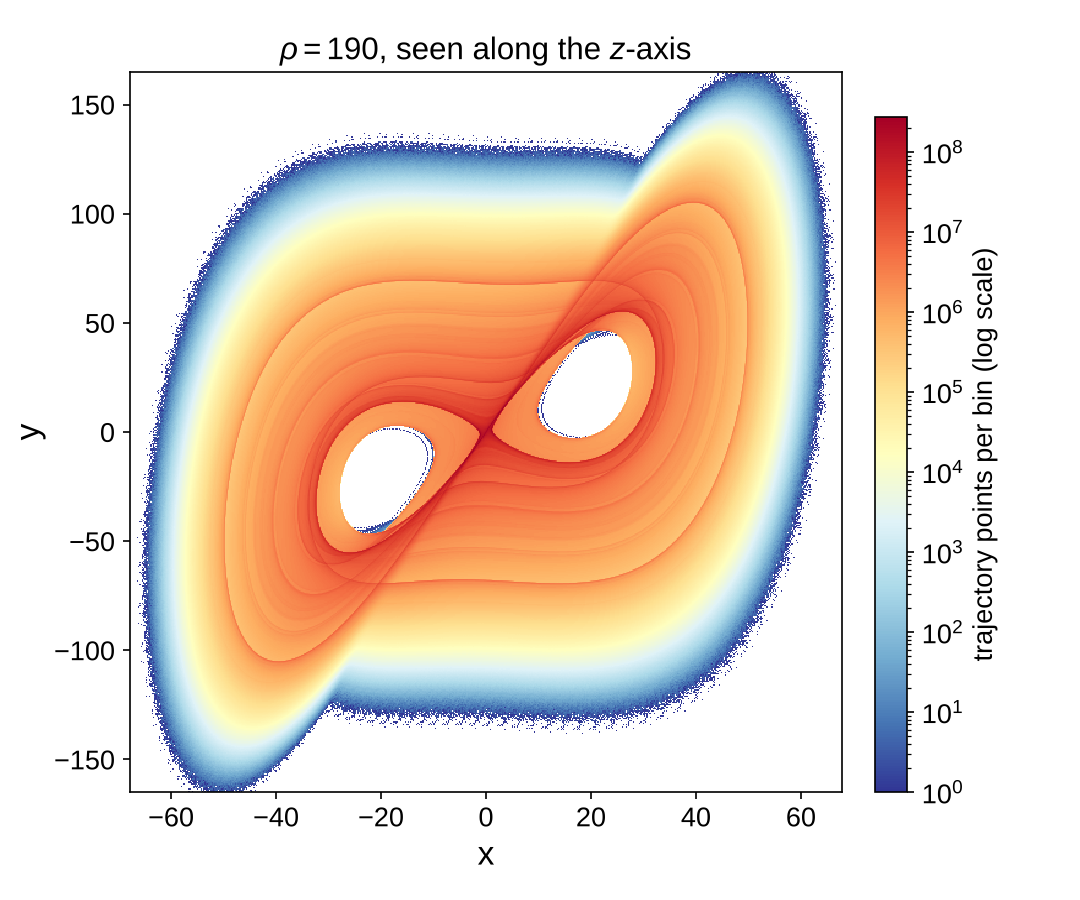}
\caption[The Lorenz system for $\rho=190$ seen along the $\zz$-axis]{{\bf\BF The Lorenz system for $\rho=190$ seen along the $\zz$-axis (simulation).}
 Density map of four trajectories of $1.2\times10^{11}$ steps each, projected to the $(\xx,\yy)$ plane. The color gives the number of trajectory points per bin on a logarithmic scale; white bins were not visited. The $\zz$-axis, which lies in the stable manifold of $O$, projects to $(0,0)$.
}
\label{fig:rho190xy}
\end{figure}

We found we could get the exponent $5.435$ from 
 the formula
\begin{equation}
\label{eq:PWD_formula_intro}
     1 + \frac{\beta_1}{|\beta_2|} 
     \approx 1 + \frac{11.8277}{2.6667} \approx 5.435,
\end{equation}
where $\beta_1$ and $\beta_2$ are two of the three eigenvalues of the Lorenz linearization at $O$.
The measured exponent was consistent with the formula.
With $\sigma=10$ and $b=8/3$ the formula reads
$1+\beta_1/|\beta_2|=\tfrac{3}{16}\sqrt{40\rho+81}-\tfrac{17}{16}$, which
grows like $\sqrt{\rho}$. For $\rho=190$ the formula gives
$\PWD(O)=1+\beta_1/|\beta_2|\approx\,15.37$. There the Lyapunov exponents of the attractor are about $(2.119,\,0,\,-15.785)$, so its K-Y dimension is $2+2.119/15.785\approx2.134$, and the coldness of $O$ is $\Delta\approx15.37-2.13\approx13.2$. There $\beta_3$ is again
passive (Proposition~\ref{prop:lorenz_passive}) and the flux hypothesis is assumed;
Appendix~\ref{app:G} proves it at $\rho=28$. Visits to a small
neighborhood of $O$ are then so rare that a direct estimate needs very
long runs: Fig.~\ref{fig:lorenz-3} reaches fractions of about $10^{-11}$ for $\rho=190$ with $4.8\times10^{11}$ points, and only down to $\eps\approx24$, and each further factor of $10$ in $\eps$ would cost a
factor of $10^{15}$. The
coldness that the formula quantifies also makes it hard to measure.
The more pronounced gap near $O$ is visible in
Fig.~\ref{fig:lorenz-1}(b), for $\rho=190$. The gap widens as $\rho$ grows (Fig.~\ref{fig:lorenz-1}(c)).
What is rigorous for $\rho=190$ and what comes only from simulations is set out at the end of Section~\ref{sec:theorem}, with a view of the attractor along the $\zz$-axis (Fig.~\ref{fig:rho190xy}).

\begin{figure}[htbp]
\centering
\begin{tabular}{@{}cc@{}}
\includegraphics[width=0.47\textwidth]{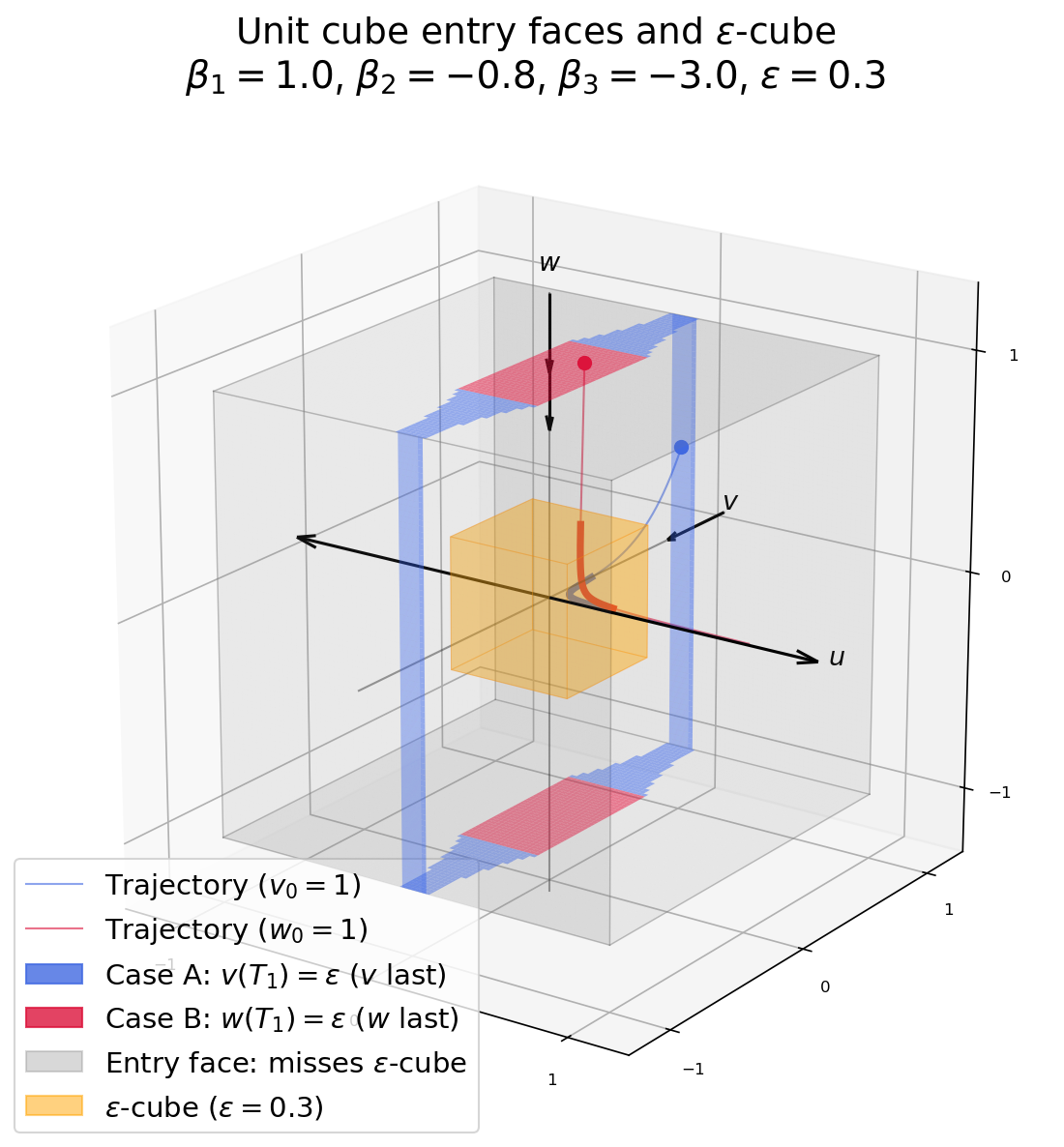} &
\includegraphics[width=0.47\textwidth]{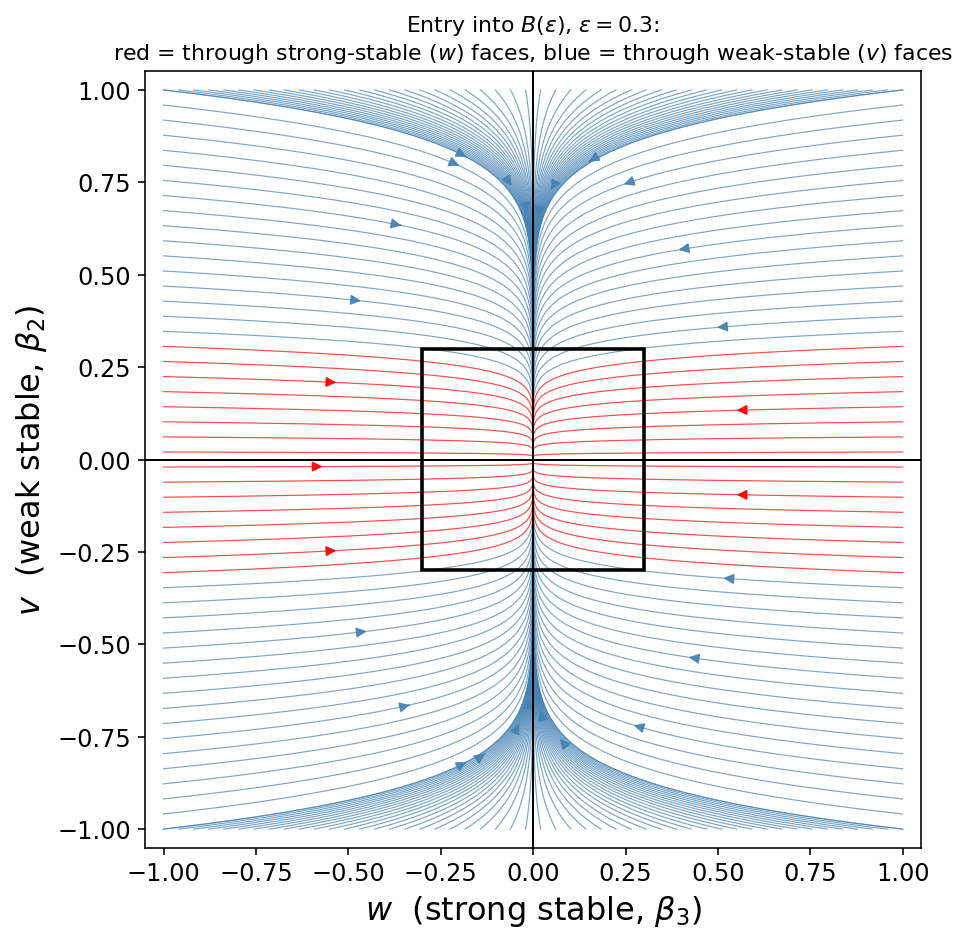}
\\[0.5em]
\parbox{0.5\textwidth}{\centering (a) The boxes in $\R^3$} &
\parbox{0.47\textwidth}{\centering (b) Lorenz 
stable $vw$-plane}
\end{tabular}
\caption[The sets $\Up(\eps)$ and $B(\eps)$]{{\bf\BF $\Up(\eps)$ and $B(\eps)$.} \panel{a} 
Blue and red colored regions that are shown for exponents
$(\beta_1,\beta_2,\beta_3)=(1,\,-0.8,\,-3.0)$ are the initial points ($\Up(\eps)$, the up-stream set of Definition~\ref{def:Up}) on $\partial B(1)$
whose trajectories hit $B(\eps)$ before leaving $B(1)$.
Blue: the arrival set $\Shattwo(\eps)$, whose trajectories enter $B(\eps)$ through $|v|=\eps$;
the rectangle it contains on the face $v=1$ is the entry set $S_2(\eps)$
(Definition~\ref{def:core}).
Red: the arrival set $S_3(\eps)$, entering through
$|w|=\eps$, which is also the entry set of the faces $|w|=1$. See Eq.~\eqref{eq:S2_shape_area} for the shapes of $S_2(\eps)$ and $S_3(\eps)$.
\panel{b} the diagonal linear flow $\dot v=\beta_2 v$, $\dot w=\beta_3 w$
in the Lorenz stable plane ($\beta_2=-8/3$,
$\beta_3\approx-22.83$; $w$ on the horizontal axis, $v$ on the
vertical axis), with $50$ initial conditions on each side
of the square; all trajectories go to $O$.
Because $|\beta_3|\gg|\beta_2|$ the strong-stable coordinate $w$
contracts much faster, so almost every trajectory comes in tangent
to the weak-stable ($v$) axis.
Trajectories are colored by which face of $B(\eps)$ they enter:
red through the strong-stable ($w$) faces, blue through the
weak-stable ($v$) faces; arrows show the flow direction.
}
\label{fig:cube_uv}
\end{figure}

\medskip\noindent{\bf\BF Why only two of the three exponents of $O$ enter the formula.} Formula~\eqref{eq:PWD_formula_intro} is the K-Y formula~\cite{kaplan1979,frederickson1983} for an attractor in two dimensions, evaluated on the exponents of the steady state $O$ instead of on the attractor's Lyapunov exponents; why the same expression governs both remains, to our knowledge, unexplained. But $O$ has three exponents, $\beta_1>\beta_2>\beta_3$ with $\beta_3\approx-22.83$, and the third gives a smaller candidate, $\Dim_3=2+(\beta_1+\beta_2)/|\beta_3|\approx2.401$; the simulations choose $\Dim_2\approx5.435$. The eigenvalues provide a short list of possible values, and the attractor tells which value to pick. In the linearized coordinates of Section~\ref{sec:setup}, let $v$ and $w$ be the coordinates that contract at the exponential rates $\beta_2$ and $\beta_3$. In the $vw$-plane almost every trajectory approaches $O$ along the $v$-axis (Fig.~\ref{fig:cube_uv}(b)), and the curve $W^{ss}(O)$ of points that approach $O$ along the $w$-axis meets the attractor only at $O$ (Fig.~\ref{fig:lorenz-4}; proved in Proposition~\ref{prop:lorenz_passive}). Hence $\beta_3$ is \emph{passive} (Definition~\ref{defn:active_passive}), and passive exponents cannot enter the formula. The attractor contributes one more requirement, Assumption~$\cG$ of Section~\ref{sec:theorem}: the flux of trajectories through a thin band about the curve where the stable manifold of $O$ meets the boundary of $B(1)$, divided by the width of the band, tends to a positive number as the width tends to zero (Fig.~\ref{fig:cube_uv}(a) shows the entry sets on that boundary). A cold point arises when the expansion at $q$ is strong relative to the contraction given by the active stable exponent: the set of entry points whose trajectories reach $B(\eps)$ is then exceptionally narrow, so visits are rare, while the time per visit stays bounded (Section~\ref{sec:conditional}).

\section{Setup and notation}
\label{sec:setup}

{\bf\BF Pointwise dimension.}
Let $\mu$ be the \textbf{physical measure} of Assumption~$\cP$ below:
for an open region $S$ whose boundary carries no $\mu$-mass, $\mu(S)$ is the long-term fraction of time a typical
trajectory spends in $S$ (for the boxes $B(\eps)$ the boundary carries no $\mu$-mass for all but countably many $\eps$, since their boundaries are disjoint, which is enough
for every scaling statement below), and $\mu(S)=1$ for every open $S$ containing the
attractor $X$. (A trajectory starting off $X$ spends no time in $X$ itself,
so $\mu(X)=1$ is a statement about the measure, not a time fraction.)

We apply this description of $\mu$ to $S=B(\eps)$, the $\eps$-cube centered at $q$
(here, and throughout, we write $:=$ for an equality that defines
the quantity on its left):
{\BF $B(\eps)$} $ := \{x=(x_1,\dots,x_N): |x_j - q_j|\le \eps \text{ for all }j\}$ for $\eps>0$; $N$ is $3$ for the Lorenz system.
When this fraction scales as $\eps^d$, \ie,
\begin{equation}
\label{eq:PWD_def}
\mu(B(\eps)) \mathrel{\SIM} \eps^d \quad\text{as } \eps \to 0,
\end{equation}
meaning $\log\mu(B(\eps))/\log\eps\to d$ (we write this limit as $\mu(B(\eps))\SIM\eps^d$; the sign $\SIM$ is discussed a few lines below), we call {\bf\BF $d = \PWD(q)$ the pointwise dimension}~\cite{Young1982,Farmer1983}.

Why the exponent $d$ deserves the name ``dimension'': if $\mu$ were
spread uniformly over a smooth $d$-dimensional surface through $q$, the piece
of that surface inside $B(\eps)$ would have measure proportional to $\eps^d$,
so reading off the exponent in Eq.~\eqref{eq:PWD_def} would return the ordinary
dimension of the surface. Equation~\eqref{eq:PWD_def} keeps the exponent and
discards the surface, so it continues to make sense for the fractal measures
carried by chaotic attractors, whose dimension can be defined in
several ways~\cite{Farmer1983,GrassbergerProcaccia1983} --- and, as we will see, it can then return
values larger than the dimension $N$ of the phase space. $\PWD(q)$ is the quantity of
interest here because it is precisely the power-law rate at which visits to a shrinking
neighborhood of $q$ become rare.
When $\PWD(q)$ exceeds the dimension of the attractor we call $q$ a
{\bf cold point}, and when the excess is more than $1$, {\bf very cold}, and otherwise {\bf slightly cold}.
$\PWD(q)$ must be much larger than the attractor's dimension for the
depletion near $q$ to be visible.

Throughout, $f(\eps)\mathrel{\SIM} g(\eps)$ means that $f$ and $g$ have the
\emph{same $\eps$-exponent},
\[
\lim_{\eps\to0}\frac{\log f(\eps)}{\log\eps}
=\lim_{\eps\to0}\frac{\log g(\eps)}{\log\eps},
\]
and \emph{not} the frequently used meaning that the ratio $f/g$ tends to $1$.
So $\eps^p$, $100\,\eps^p$ and $\eps^p\log(1/\eps)$ are all $\mathrel{\SIM}\eps^p$:
constant factors and logarithms are invisible to $\mathrel{\SIM}$.

A key property of exponents and $\mathrel{\SIM}$ is that for any numbers
$p_1,\ldots,p_m>0$,
\begin{align}\label{eq:sim_plus}
    \eps^{p_1}+\cdots+\eps^{p_m} \mathrel{\SIM} \eps^{\min\{p_1,\ldots,p_m\}} \quad\text{as } \eps \to 0.
\end{align}

{\bf\BF Notation: $O(\eps^p), o(\eps^p)$.}
These two symbols, read ``big O'' and ``little o'', are shorthand for error terms whose size we bound without computing them exactly. We write $f(\eps) = O(\eps^p)$ if $|f(\eps)| \le C\eps^p$ for
some constant $C>0$ and all sufficiently small $\eps$: $f$ is at most a fixed multiple of $\eps^p$. We write
$f(\eps) = o(\eps^p)$ if $f(\eps)/\eps^p \to 0$ as $\eps\to0$: $f$ becomes negligible compared with $\eps^p$. For example, $3\eps^2+\eps^3=O(\eps^2)$ and $\eps^3=o(\eps^2)$, while $\eps^2\log(1/\eps)$ is $o(\eps)$ but not $O(\eps^2)$. A formula such as $g(\eps)=A\eps^p+o(\eps^p)$ says that $g(\eps)/\eps^p\to A$ as $\eps\to0$, and a factor $1+O(\eps)$ is a number between $1-C\eps$ and $1+C\eps$. The same notation is used with other small quantities in place of $\eps$, such as $\delta$, $s$ or $x$ tending to $0$. Finally, $O(1)$ is a quantity that stays bounded, and $O(1/n)$ is at most a constant times $1/n$ as $n\to\infty$ (likewise $O(1/t)$ as $t\to\infty$).

We will say the objects below form a ``chaotic system''.
Assume there is a $C^\infty$ dynamical system on an open subset of $\R^N$ that is either a flow or an invertible map. Here $C^\infty$ means that derivatives of all orders exist and are continuous.

Let $X$ be a closed bounded attractor in $\R^N$. We say that $X$ \textbf{has a physical measure} $\mu$ if $\mu$ is as in Assumption~\ref{assum:P} and $X=\operatorname{supp}\mu$.

Define $X$ to be a {\bf chaotic set} if it has a physical measure $\mu$ and contains a ``hyperbolic'' steady state or fixed point $q$ that is a \textbf{saddle}, where every neighborhood of $q$ has positive $\mu$-measure but $q$ itself has $\mu$-measure zero; these conditions are stated precisely in Assumption~\ref{assum:P}. A steady state of a flow is {\bf hyperbolic} if $DF(q)$ has no 
eigenvalue whose real part is 0. A fixed point of a map is {\bf hyperbolic} if $DF(q)$ has no 
eigenvalue whose norm is 1; so every direction at $q$ either expands or
contracts. The fixed point is a \textbf{saddle} if it has at least one eigenvalue of each kind, expanding and contracting.

Every trajectory that converges to $q$ does so at a definite
exponential rate, and that rate is always one of the exponents of $q$. For
every $x_0\ne q$ whose forward trajectory converges to $q$,
\[
\lim_{t\to\infty}\frac{1}{t}\log\|x(t)-q\| \;=\; \beta_m
\qquad\text{for some stable index } m .
\]
Under Assumption~$\cL$ (stated in Section~\ref{subsec:inout}) the reason is visible in the linearized coordinates of Section~\ref{subsec:linearization}, below: once the trajectory has entered the box $B(1)$ of that section for the last time, at a point with coordinates $x_{j,0}$, its $j$-th
coordinate is $x_{j,0}e^{\beta_jt}$: the slowest surviving term dominates,
so $m$ is the smallest index with $x_{m,0}\ne0$. Convergence forces the
unstable coordinates to vanish, so $m>K$. The limit does not depend on the
coordinates used, since the linearizing chart is a $C^2$ map with a $C^2$
inverse, which distorts distances by at most a bounded factor, and a bounded
factor contributes $O(1/t)$ to the limit.

These rates are all one needs. In these terms $\beta_j$ is
{\bf active} (Definition~\ref{defn:active_passive} below) exactly when some
$x_0\ne q$ in the attractor $X$ approaches $q$ at exactly the exponential rate $\beta_j$. And the sets $E_j$ of Section~\ref{subsec:active_eigenvectors} are the rate classes: $E_j$
consists of $q$ together with the points approaching at the exponential rate $\beta_j$ or
faster. In particular the local stable manifold is $E_{K+1}$, the points
that approach $q$ at all, and the strong stable manifold is $E_N$, the
fastest class of all.
{The boundary of $E_{K+1}$, $\partial E_{K+1}=E_{K+1}\cap\partial B(1)$, is the
boundary of the local stable manifold. In the case treated in
Section~\ref{sec:theorem}, where only the weakest stable exponent is active,
it is also the boundary of the active stable subspace.}

Together, a $C^\infty$ flow or invertible map, a compact invariant set $X$
that is chaotic, and a hyperbolic steady state or fixed point $q\in X$ constitute a
{\bf chaotic system}. A chaotic system is all Conjecture~\ref{conj:main} of the Introduction needs; the
theorems later in the paper carry further hypotheses, which is why they
prove less than the conjecture asserts.

In the notation of this section, Conjecture~\ref{conj:main} says that for  almost every chaotic system, the pointwise dimension
$\PWD(q)$ at the hyperbolic steady state or fixed point $q\in X$ is the
minimum of the $\Dim_i$ over the \emph{active} indices, \ie,
\begin{equation}\label{eq:min_Pj}
\mu\bigl(B(\eps)\bigr) \mathrel{\SIM} \eps^\Pmin,
\qquad\text{where}\qquad
\Pmin \;=\; \min_{{\mathrm{active}}\ i}\;
\Bigl[(i-1) + \frac{\beta_1 + \cdots + \beta_{i-1}}{|\beta_i|}\Bigr].
\end{equation}
The above conclusion is restated  in our main theorem, Theorem~\ref{thm:general}, which has additional requirements.  
``Almost every'' in the conjecture means almost every in the sense of prevalence, defined as follows.

{{\bf Prevalence.} Fubini's theorem motivates the definition. \emph{Fubini's theorem:} write $\R^n=X\oplus P$, with $P$ a subspace of dimension $k$. If a Borel set $S\subset\R^n$ has full Lebesgue measure, then for almost every $x\in X$, the point $x+p$ lies in $S$ for almost every $p\in P$. \emph{Prevalence:} let $V$ be a space of dynamical systems, for example the $C^\infty$ vector fields on $\R^N$. A Borel set $S\subset V$ is \emph{prevalent} if there is a subspace $P\subset V$ of finite dimension $k$ such that for every $v\in V$, the system $v+p$ lies in $S$ for almost every $p\in P$. The only change is from ``almost every $x$'' to ``every $v$'': there is no Lebesgue measure on an infinite-dimensional space, so ``almost every $v$'' has no meaning there. A property holds for \emph{almost every} system if the set of systems that have it is prevalent. Our definition is the definition of Ref.~\cite{sauer1991embedology}, which is the form of the definition of Ref.~\cite{hunt1992prevalence} that we need; there a measure with compact support may take the place of Lebesgue measure on $P$, and our form implies prevalence in that more general sense.}

{\bf Scaling exponents are independent of the choice of norm.} For any two
norms on $\R^N$ there are constants $0<c<C$ with
$B_a(c\eps)\subset B_b(\eps)\subset B_a(C\eps)$ for the corresponding
neighborhoods, so it follows that both give the same scaling exponent. Indeed $\mu(B_a(c\eps))\le\mu(B_b(\eps))\le\mu(B_a(C\eps))$, and $\log\mu(B_a(c\eps))/\log\eps=\bigl[\log\mu(B_a(c\eps))/\log(c\eps)\bigr]\cdot\bigl[\log(c\eps)/\log\eps\bigr]$, where the second factor tends to $1$. The same argument applies to a change of coordinates that is $C^1$ with a $C^1$ inverse near $q$.
We use the \textbf{sup norm} $\|x\|_\infty := \max_{1\le j\le N}|x_j|$, the
largest coordinate in absolute value,
for which $B(\eps)$ is a cube;
Section~\ref{subsec:inout} explains why this choice makes the analysis
transparent.

{\bf\BF The physical measure $\mu$.}
We study a smooth dynamical system in $\R^N$ with a saddle steady state $q$
in a chaotic attractor $X$.

\begin{assumption}[$\cP$: space averages $=$ time averages]
\label{assum:P}
There is an invariant probability measure $\mu$ with bounded support (\textbf{invariant} means that $\mu(\pi(t,S))=\mu(S)$ for every Borel set $S$ and every time $t$, where $\pi(t,x_0)$ is the solution at time $t$ that starts at $x_0$ and $\pi(t,S)$ is the image of $S$; a set $S$ is invariant if $\pi(t,S)=S$ for every $t$)
such that for almost every initial point $x$ (all but a set of zero
volume) in a neighborhood of
$\operatorname{supp}\mu$, and every continuous $f$,
\begin{equation}
\label{eq:space_eq_time}
\lim_{T\to\infty}\frac1T\int_0^{T} f\bigl(x(t)\bigr)\,dt
\;=\; \int f\,d\mu ,
\end{equation}
\ie, \textbf{time averages along typical trajectories equal space
averages against $\mu$}. Such a $\mu$ is called a \textbf{physical
measure}. The \textbf{attractor} is $X \,=\, \operatorname{supp}\mu$, \ie,
the set of points every neighborhood of which has positive $\mu$-measure,
which is then compact and invariant. A single point $p$ with
$\mu(\{p\})>0$ is called an \textbf{atom} of $\mu$. We assume that $\mu$
has no atoms, and that $X$ contains a steady state $q$ that is a
hyperbolic \textbf{saddle}, \ie, $1\le K<N$. In particular
$\mu(\{q\})=0$, equivalently $\mu(B(\eps))\to0$ as $\eps\to0$.
\end{assumption}
Assumption~$\cP$ is in force throughout the paper; the results below do not repeat it.

The last two requirements of Assumption~$\cP$, that $\mu$ has no atoms and that $X$ contains a saddle steady state $q$, describe the object of study. Requiring $q\in X$ with $\mu(\{q\})=0$ already excludes the two degenerate
positions for $q$. If $q$ were attracting, Lebesgue-typical nearby
trajectories would converge to it, forcing $\mu=\delta_q$, so
$\mu(\{q\})=1$. If $q$ were repelling, then there is a norm (an \emph{adapted} norm) in which $\|x(t)-q\|$
increases along every orbit near $q$, so no trajectory can \emph{enter} a
small ball about $q$; then $\mu(B(\eps))=0$ for small $\eps$ and $q$ would
not lie in $X$ at all. We nonetheless assume the
saddle condition outright rather than derive it, to keep those arguments out of the way and to make the object of study explicit: a steady state with expanding and contracting directions both present, sitting
inside a chaotic attractor that is larger than the steady state itself.
A saddle can carry an atom too: in the figure-8 attractor of Ott and
Yorke~\cite{ott2008lyapunov}, trajectories linger ever longer near a saddle
whose homoclinic loops form the figure 8, and the physical measure is
concentrated at that saddle. Assumption~$\cP$ excludes such examples.

Taking $f$ to approximate the indicator of a ball $B$ whose boundary
carries no $\mu$-mass turns
Eq.~\eqref{eq:space_eq_time} into the statement that $\mu(B)$ is the
long-run fraction of time a typical trajectory spends in $B$. This statement is the only property of $\mu$ the geometry uses, and it is what makes the two
descriptions of $\mu$ in this paper --- a measure on the one hand, a
residence-time frequency on the other --- descriptions of the same object.
We do not assume that $\mu$ is ergodic. (No result of this paper assumes it.) Ergodicity is the same
equality with ``Lebesgue-almost every'' replaced by ``$\mu$-almost every'',
by the Birkhoff theorem, and for a singular $\mu$ it does not follow from
Eq.~\eqref{eq:space_eq_time}: $\mu$ can give measure zero to the entire set
of Lebesgue-typical points that Eq.~\eqref{eq:space_eq_time} speaks about.

What the results below use is that
$\mu(W^{s}(q))=\mu(W^{u}(q))=0$, and this equality needs only $\mu(\{q\})=0$. Put $h(x):=\min\{1,\|x-q\|\}$ and $W:=W^{s}(q)$. The set $W$ is invariant and $\mu$ is invariant, so $\int_W h(\pi(t,x))\,d\mu(x)=\int_W h\,d\mu$ for every $t$. For $x\in W$, $h(\pi(t,x))\to0$ as $t\to\infty$, and $0\le h\le1$, so the left side tends to $0$ (dominated convergence). Hence $\int_W h\,d\mu=0$. Since $h>0$ except at $q$, it follows that $\mu(W^{s}(q)\setminus\{q\})=0$. The same argument with $t\to-\infty$ gives $\mu(W^{u}(q)\setminus\{q\})=0$, and the assumption $\mu(\{q\})=0$ removes the point itself. That assumption is not a
technicality. An atom of mass $c>0$ at $q$ would give $\mu(B(\eps))\ge c$
for every $\eps$, hence $\PWD(q)=0$, while $\Pmin>K\ge1$ (each candidate $\Dim_i$ is $K$ plus positive terms: $\Dim_i=K+\sigma_0/|\beta_i|+\sum_{K<j<i}(1-|\beta_j|/|\beta_i|)$, where $\sigma_0=\beta_1+\cdots+\beta_K>0$); the formula
this paper proves would be false.

\medskip\noindent {\bf\BF The steady state and its exponents}

The Lyapunov exponents of $q$ (Section~1) are written in decreasing order:
\begin{equation}
\label{eq:exponents}
\beta_1 \ge \cdots \ge \beta_K > 0 > \beta_{K+1} \ge \cdots \ge
\beta_N.
\end{equation}
There are $K$ unstable and $N-K$ stable exponents. For a flow, $\beta_j$
is the real part of the $j$-th eigenvalue of $DF(q)$. For a map,
$\beta_j:=\log|\lambda_j|$, where the $\lambda_j$ are the eigenvalues of the
derivative at the fixed point; for a periodic orbit of period $n$ we use
exponents per iterate, $\beta_j:=\frac1n\log|\lambda_j|$, with the $\lambda_j$
the eigenvalues of the derivative of the $n$-th iterate. This choice gives the normalization behind the H\'enon relation $\beta_1+\beta_2=\log b$ of
Section~\ref{sec:numerics}. Two things change for a map. The non-resonance
condition for $C^2$ linearization of a map is multiplicative,
$\lambda_j\ne\lambda_1^{m_1}\cdots\lambda_N^{m_N}$~\cite{Sternberg1958,belitskii1973};
checking Eq.~\eqref{eq:sternberg} below with $\beta_j=\log|\lambda_j|$ suffices,
since such a relation requires equal moduli. And an orbit of a map can jump into
$B(1)$ without landing on $\partial B(1)$; Appendix~\ref{app:general}
handles this difficulty by turning the map into a flow.
We use coordinates $x=(x_1,\dots,x_N)$ aligned with the real
eigenvectors of $DF(q)$: $x_1,\dots,x_K$ are the unstable coordinates,
$x_{K+1}$ is the weak stable coordinate, and $x_j$ for $j>K+1$ are the more
strongly contracting ones. Where a computation is easier to follow in three
dimensions we use the shorthand of the next sentence, and say so.
For $\R^3$ with $K=1$ we write $(u,v,w)$ where $v$ corresponds
to $\beta_2$ and $w$ to $\beta_3$.

\subsection{Linearized coordinates}
\label{subsec:linearization}
(Recall we write $:=$ for an equality that defines the quantity on
its left.)

We do not assume the system is linear near $q$.
Instead, we rely on the following classical theorems.

As in Theorem~\ref{thm:up_geometric} below, let $\alpha_i$ be the eigenvalues of $DF(q)$.
Sternberg's theorems~\cite{Sternberg1957,Sternberg1958} say: 
if there is no choice of nonnegative integers $m_1,\dots,m_N$
with $\sum_i m_i \ge 2$ for which
\begin{equation}
\label{eq:sternberg}
\alpha_j = \sum_{i} m_i\alpha_{i}
\end{equation}
for some $j$ (the \textbf{non-resonance condition}),
then a sufficiently smooth vector field can be linearized near $q$ by
a smooth local change of variables; the smoothness required of $F$
grows with the spread of the eigenvalues.
The non-resonance condition holds for almost every matrix and
is therefore satisfied (probabilistically) generically, namely, the cases where it fails are a set of matrices of measure zero.
{We} take the existence of $C^2$ linearizing
coordinates as part of Assumption~$\cL$ below.
We also assume $DF(q)$ is diagonalizable (and is diagonalized) over $\mathbb{C}$
(a condition that is also (probabilistically) generic): each real eigenvalue appears on the diagonal in $DF(q)$, and each
complex conjugate pair $a \pm ib$ appears in $DF(q)$ as a $2\times 2$ block
$\bigl(\begin{smallmatrix} a & b \\ -b & a \end{smallmatrix}\bigr)$, and there are no off-diagonal terms other than the $b$'s.

We therefore have \textbf{linearized coordinates} in some open neighborhood $\cN$ of $q$ in which the flow is
exactly
\[
\frac{d}{dt}x(t) = DF(q)\, x(t) \text{ for }x\in\cN,
\]
where $q$ becomes the origin. We then choose the scaling of the coordinates so that 
the unit box $B(1) := \{x : |x_j| \le 1\}$ lies within $\cN$.
For $0 < \eps \le 1$, define the $\eps$-box
$B(\eps) := \{x : |x_j| \le \eps\}$. From here on $B(\eps)$ denotes this box in the linearized coordinates. It replaces the cube of the beginning of Section~\ref{sec:setup} and gives the same $\PWD(q)$, by the remark on norms and changes of coordinates there.
This coordinate-wise definition presumes every eigenvalue is real, so
that each $x_j$ is a genuine one-dimensional coordinate; it is the
case treated in this paper. When $DF(q)$ has complex eigenvalues,
$B(1)$ and $B(\eps)$ are instead defined via an \emph{adapted norm}
that is a disk (not an interval) on each complex-conjugate block;
see Appendix~\ref{app:general} for the general definition and
the resulting cylindrical geometry.

\medskip\noindent{\bf\BF Convention: $B(1)$ is chosen small.}
The scale of $B(1)$ is ours to choose: replacing $B(1)$ by $B(r)$ for a
small $r>0$, and renaming the norm so that $B(r)$ becomes the new unit
box, leaves the linearized flow diagonal with the same exponents
$\beta_1,\dots,\beta_N$ and leaves every formula in this paper as it
stands. Nothing is distorted, because the box is not reshaped --- only
made smaller.

(This paragraph uses terms defined later: the in-surface $\partial_{\rm in}B(1)$ in Section~\ref{subsec:inout}, active and passive in Definition~\ref{defn:active_passive}, Assumption~$\cA$, the flux measure $\gamma$ in Eq.~\eqref{eq:flux_measure}, and the sets $\Up(\eps)$ and $S_{K+1}(\eps)$ in Definitions~\ref{def:Up} and~\ref{def:core}. The paragraph may be skipped at a first reading; it is recalled where it is used.) We use that freedom once, and only under Assumption~$\cA$ of
Section~\ref{sec:theorem}: $\beta_{K+1}$ is active and
$\beta_{K+2},\dots,\beta_N$ are passive
(Definition~\ref{defn:active_passive}). Call the faces $|x_j|=1$ with
$j > K+1$ the \emph{passive faces} --- under $\cA$ their exponents are
passive --- and the two faces $|x_{K+1}|=1$ the \emph{active faces}.
We choose $r$ so that
\begin{equation}
\label{eq:box_convention}
X \cap \partial_{\rm in} B(1) \ \text{ lies in the faces }
|x_{K+1}| = 1 \text{ and misses a neighborhood of the passive faces} .
\end{equation}

Such an $r$ exists; the proof is given once, in
Remark~\ref{rem:passive_vanishes} (Eq.~\eqref{eq:gamma_active_faces}).

Two consequences are used repeatedly below. First, the flux measure
$\gamma$ vanishes identically on a neighborhood of every passive face, so nothing
needs to be excised to dispose of them: they carry no
flux at all, rather than asymptotically negligible flux. Second, for all
small $\eps$ the up-stream set $\Up(\eps)$ is carried by the active face alone as far as
$\gamma$ can see:
\[
\gamma\bigl(\Up(\eps)\bigr) \;=\; \gamma\bigl(S_{K+1}(\eps)\bigr).
\]
(The two sets are not equal --- $\Up(\eps)$ is defined geometrically in
Definition~\ref{def:Up}, without reference to $X$, so it still contains
points of the passive faces. What the convention gives is that those points
carry no flux.)

\subsection{In-surfaces, out-surfaces, and why our norm works}
\label{subsec:inout}

The pointwise dimension $\PWD$ is independent of the norm used to define the
neighborhoods $B(\eps)$, so we can choose any norm we like when computing it. This subsection explains why the sup-norm box is the right choice: its boundary splits into an entry part and an exit part, on each of which a single coordinate is monotone.

In the linearized coordinates, each coordinate of a trajectory evolves
independently and monotonically:
$|x_j(t)| = |x^0_j|\,e^{\beta_j t}$ is strictly increasing for $j\le K$
(since $\beta_j > 0$) and strictly decreasing for $j>K$ (since
$\beta_j < 0$), whenever the coordinate is nonzero.

The boundary of the box $B(1)$ is a union of faces, one pair
$\{|x_j| = 1\}$ for each coordinate, and the monotonicity splits the faces
into two classes.
On a stable face $|x_i| = 1$, $i>K$, the normal velocity is
$\frac{d}{dt}|x_i| = \beta_i |x_i| = -|\beta_i| < 0$: the flow crosses the
face strictly inward.
We call the union of the stable faces the \textbf{in-surface},
\[
\partial_{\rm in}B(1) := \bigl\{x \in \partial B(1) : |x_i| = 1
\text{ for some stable index } i\bigr\},
\]
and, since on an unstable face $|x_j| = 1$, $j\le K$, the flow crosses strictly
outward, we call the union of the unstable faces the \textbf{out-surface}
$\partial_{\rm out}B(1)$.

{\emph{During a single passage, a trajectory enters exactly once, through $\partial_{\rm in}B(1)$, and exits exactly once, through $\partial_{\rm out}B(1)$.} Indeed, while a trajectory stays where the coordinates are linear, $s(t):=\max_{i>K}|x_i(t)|$ decreases and $m(t):=\max_{j\le K}|x_j(t)|$ increases, and the trajectory is in $B(1)$ exactly when $s(t)\le1$ and $m(t)\le1$. So the times it spends in $B(1)$ form one interval $[t_{\rm in},t_{\rm out}]$, with $s(t_{\rm in})=1$, a point of $\partial_{\rm in}B(1)$, and $m(t_{\rm out})=1$, a point of $\partial_{\rm out}B(1)$. (If all unstable coordinates vanish, $t_{\rm out}=\infty$; if all stable ones vanish, $t_{\rm in}=-\infty$.) The exceptional trajectories, those through an edge where a stable and an unstable coordinate both have absolute value $1$ and those on the stable or the unstable subspace, are dealt with in the proof of Lemma~\ref{lem:flux_residence}.}
The same dichotomy holds verbatim for every box $B(\eps)$,
$0 < \eps \le 1$.

\begin{assumption}[$\cL$: Linearization and exponents]
\label{assum:L}
\leavevmode
\begin{enumerate}[\rm(L1)]
\item {\bf\BF Linearizability.}  Let $q$ be a steady state, \ie, $F(q)=0$.
The matrix $DF(q)$ is diagonalizable over the complex numbers $\mathbb{C}$,
and there exist $C^2$ linearizing coordinates in which the flow is exactly
linear with $DF(q)$ in real canonical form.
\item {\bf\BF Exponents.}
The eigenvalues of $DF(q)$ are real and distinct, and the
exponents $\beta_j = \mathrm{Re}(\alpha_j)$ are ordered
as in Eq.~\eqref{eq:exponents}, the inequalities being strict:
$\beta_1 > \cdots > \beta_K > 0 > \beta_{K+1} > \cdots >
\beta_N$.
\end{enumerate}
\end{assumption}

\noindent We work in these coordinates throughout, and choose the norm
so that $B(1)$ lies in the linearized region --- restricted, as noted above,
to the case of real eigenvalues; see Section~\ref{subsec:linearization}
and Appendix~\ref{app:general} for the general complex-eigenvalue definition of the
cube. By Sternberg's theorems (L1) holds generically: it requires the
non-resonance condition~\eqref{eq:sternberg} together with sufficient
smoothness of $F$, which the $C^\infty$ hypothesis supplies.
The chart is a $C^2$ map with a $C^2$ inverse, so it distorts distances
near $q$ by at most a bounded factor and preserves the pointwise dimension.
Distinctness and reality are assumed once, here, and are in force
wherever $\cL$ is; the results below do not restate them. {The
general case (maps, complex eigenvalues, repeated exponents) is
developed in Appendix~\ref{app:general}, which
needs no non-degeneracy condition at all: there, repeated exponents and
vanishing partial sums are both allowed.}

\subsection{Active and passive exponents}
\label{subsec:active_eigenvectors}

\medskip\noindent\refstepcounter{defn}%
{\bf\BF Definition~\thedefn\ (Weight).}
\label{def:charge}
A measure $\nu$ \textbf{gives weight} to a set $A$ if it gives that set positive mass, $\nu(A)>0$.
This earns a
definition here because the whole paper turns on \emph{which} sets receive
weight, and it is worth being explicit about the two measures
involved.

The physical measure $\mu$ lives on the attractor $X$, and $\mu$ gives weight to a
set whose boundary carries no $\mu$-mass exactly when a typical trajectory spends a positive fraction of its time there.
The flux measure $\gamma$ lives on the entering part of the boundary
$\partial B(1)$, and $\gamma$ gives weight to a set of entry points when
trajectories cross into $B(1)$ through that set at a positive rate; we
then say the set \textbf{receives flux}. Neither
measure gives weight to every set. For the Lorenz system both are \textbf{singular}, \ie,
concentrated on a set of zero volume, respectively zero area --- the thin fractal
sheets of the attractor --- (for $\gamma$ this singularity is proved after
Assumption~\ref{assum:G}, from the contraction of volume), so most sets --- including most sets of positive
area --- get nothing.

Two refinements are used throughout, and the difference between them
matters.
\begin{itemize}
\item[--] To give weight to a set at all is a \emph{qualitative} statement:
positive mass, no matter how little. Activity is qualitative
too, but it is a condition on the attractor, not on a measure. The exponent
$\beta_i$ is active exactly when the attractor reaches the subspace $E_i$
away from $q$ (Definition~\ref{defn:active_passive}, with the generic ordering stated after it). Activity does not require $E_i$ to carry mass or $\partial E_i$ to receive flux: under~$\cP$,
$\mu(E_i)=0$ even when $\beta_i$ is active, since the points of $E_i$ other
than $q$ converge to $q$ and so, by Poincar\'e recurrence, carry no mass. Passivity has a consequence for the
flux: if $\beta_i$ is passive, then some neighborhood of $\partial E_i$ in
$\partial B(1)$ receives no flux --- not a little, but nothing at all (Remark~\ref{rem:passive_vanishes}).
\item[--] To give weight to a family of shrinking sets \emph{in proportion to
area} is a \emph{quantitative} statement: the mass is not merely positive but
comparable to the area, in the limit. This quantitative statement is Assumption~$\cG$, and it is
the substantive hypothesis of the paper. A measure can give weight to every one of
a shrinking family and still fail it, if the masses shrink faster than the
areas.
\end{itemize}

The distinction is the reason a passive face can be geometrically large and
dynamically irrelevant at the same time. The entry set of a passive face has the bigger area
--- for the Lorenz origin that area dominates, $\Dim_3\approx2.401$ against
$\Dim_2\approx5.435$ --- and yet no part of that entry set receives flux, so the passive face
contributes nothing to the pointwise dimension.

\medskip
For a saddle steady state $q$ in a chaotic attractor, the stable
manifold of $q$ must intersect the attractor; otherwise
trajectories could not approach $q$.

For each stable index $i$ ($\beta_i < 0$), let $V_i$ be the
subspace on which $x_j=0$ for all $j<i$ (the first $i-1$ coordinates set to
zero), of dimension $N+1-i$, and let $E_i:=V_i\cap B(1)$, with the nesting
$E_N \subset \cdots \subset E_{K+1}$.
{Throughout, every $E_i$ is a subset of $B(1)$: we keep only the
part of the subspace inside the box. Each $E_i$ is then itself a box, and
$\partial E_i$ denotes its boundary within $E_i$, which is the same thing
as $E_i\cap\partial B(1)$.

\medskip\noindent{\bf\BF Two of these have familiar names.} Under
$\cL$, $E_{K+1}$ is the \textbf{local stable manifold} of $q$ (often written
$W^{s}_{\mathrm{loc}}(q)$): the set of points of $B(1)$ whose forward
trajectories never leave $B(1)$ and converge to $q$. $E_N$ is the
\textbf{local strong stable manifold}: those that converge at the fastest
exponential rate, $\frac1t\log\|x(t)-q\|\to\beta_N$, together with $q$ itself. We use the
$E$-names throughout, because the index names the rate class. $E_N$ is
\emph{not} $W^{ss}(q)\cap B(1)$: the global strong stable manifold may leave
$B(1)$ and return, and those returning pieces do not converge to $q$ without
leaving. The $W$-names are kept only for the global manifolds:
$W^{ss}(q)$ in Proposition~\ref{prop:lorenz_passive} and the figure captions, and
$W^{s}(O)$ where a cross-section lies outside $B(1)$. There is no
$E$-name for the unstable manifold, the $E_i$ being indexed by stable
directions alone; its counterpart here is the unstable subspace
$\operatorname{span}(e_1,\dots,e_K)$.}
In particular $E_{K+1}$ (the first $K$, unstable, coordinates set to
zero) is the stable manifold inside $B(1)$, and $E_N$ is the single
strongest stable direction.

\begin{defn}[Active and passive exponents]
\label{defn:active_passive}
We say $\beta_i$ is \textbf{active} if $E_i$ contains a point of the attractor that is not in $E_{i+1}$, where $E_{N+1}=\{q\}$; equivalently, if some point of the attractor other than $q$ approaches $q$ at exactly the exponential rate $\beta_i$; otherwise $\beta_i$ is
\textbf{passive}.
\end{defn}

{\bf The generic ordering.} Throughout this paper we consider only the case, which we expect to be generic, in which no passive exponent is weaker than an active one: if $\beta_{i+1}$ is active, so is $\beta_i$. Then, because the sets $E_i$ are nested, $\beta_i$ is active exactly when $E_i$ contains points of the attractor other than $q$; the proofs use the definition in this form. We do not count the generic ordering as an extra hypothesis, and our results do not list it. The ordering holds at the Lorenz origin and for the solenoid of Section~\ref{sec:solenoid}, where $\beta_{K+1}$ is the only active exponent. A passive exponent weaker than an active one can occur, but we believe such an ordering occurs only in exceptional cases, which arbitrarily small perturbations destroy. We do not treat that case. The same happens for the dimension of an attractor: for the product of a hyperbolic torus map with a contraction, an arbitrarily small perturbation changes the dimension by a jump~\cite{kaplan1984lyapunov}. A product system is not typical of the systems near it.

This definition is a genuinely new ingredient in what
follows, and everything else in the paper is organized around it. It is a
condition on the attractor, not on the linearization: two systems with the
same eigenvalues at $q$ can differ in which of their stable exponents are
active. This dependence on the attractor is why $\PWD$ is not a function of the exponents alone, and
why Assumption~$\cA$ --- the case in which exactly one stable exponent is
active --- is a hypothesis about the system rather than an arithmetic
condition on the $\beta_i$.

At least one stable exponent is active.
The reason is short. If $E_{K+1}$ contained no point of the attractor other
than $q$, then $X$, being closed, would miss a neighborhood of
$E_{K+1}\cap\partial B(1)$. A trajectory entering $B(1)$ outside that
neighborhood has its unstable coordinates bounded below, so for small $\eps$
it leaves $B(1)$ without reaching $B(\eps)$. Now let $x\in X\cap B(\eps)$ for such an $\eps$. If some stable coordinate of $x$ were not zero, the trajectory of $x$, followed backward, would leave $B(1)$ through $\partial_{\rm in}B(1)$ at a point of $X$ (because $X$ is invariant) whose trajectory reaches $B(\eps)$, which we have just excluded. So all stable coordinates of $x$ vanish, and $x\in W^{u}(q)$. Hence $\mu(B(\eps))\le\mu(W^{u}(q))=0$ (Section~\ref{sec:setup}), and $q$ would not be in $X=\operatorname{supp}\mu$. So $E_{K+1}$ contains a point of the attractor other than $q$. This point approaches $q$ at exactly one of the exponential rates $\beta_i$, and that $\beta_i$ is active. By the generic ordering the weakest stable exponent $\beta_{K+1}$ is then active.
There is a last active index $M \le N$; all $\beta_i$ with
$i > M$ are passive.

Recall the \textbf{candidate pointwise dimensions} of
Eq.~\eqref{eq:candidates_intro}, defined for \emph{every} stable
index:
\begin{equation}
\label{eq:candidates}
\Dim_i := (i-1) + \frac{\beta_1 + \cdots + \beta_{i-1}}{|\beta_i|},
\quad i = K+1, \dots, N.
\end{equation}
Every stable index has a candidate; which of them are eligible is a
separate question, settled by activity. Two minima are taken from this one
family and they must not be confused: $\Pmin := \min\{\Dim_i : i \text{
active}\}$, which equals the pointwise dimension under the
hypotheses of Corollary~\ref{cor:1active} and Theorem~\ref{thm:several} (and, we conjecture, in general:
Conjecture~\ref{conj:main}), and
$\Pallmin := \min\{\Dim_i : i = K+1,\dots,N\}$ over all stable indices, which
is the purely geometric exponent of Theorem~\ref{thm:up_geometric}. For
the Lorenz origin $\Pmin = \Dim_2 \approx 5.435$ and
$\Pallmin = \Dim_3 \approx 2.401$.

\begin{proposition}[Ordering of candidate dimensions]
\label{prop:ordering}
Under $\cL$, 
$\Dim_{i+1} < \Dim_i$ iff $\beta_1 + \cdots + \beta_i > 0$.
The minimum over the active range $i=K+1,\dots,M$, namely $\Pmin$,
is $\Dim_J$, where $J$ is the smallest index for which
$\sum_{j=1}^J \beta_j \le 0$, with $J=M$ if
$\sum_{j=1}^M \beta_j > 0$.

\end{proposition}

{\begin{proof}
Write $s_i:=\beta_1+\cdots+\beta_i$. For a stable index $i$, $s_{i-1}=s_i+|\beta_i|$, so $\Dim_i=(i-1)+s_{i-1}/|\beta_i|=i+s_i/|\beta_i|$, while $\Dim_{i+1}=i+s_i/|\beta_{i+1}|$. Hence $\Dim_{i+1}-\Dim_i=s_i\,(1/|\beta_{i+1}|-1/|\beta_i|)$, and the bracket is negative because $|\beta_{i+1}|>|\beta_i|$. So $\Dim_{i+1}<\Dim_i$ iff $s_i>0$. For $i\ge K$ the sums $s_i$ decrease, and $s_K>0$. So the candidate dimensions decrease as long as $s_i>0$ and do not decrease afterwards: over $i=K+1,\dots,M$ the minimum is at the first $i$ with $s_i\le0$, or at $i=M$ if there is none.
\end{proof}}

\noindent {(When two consecutive exponents coincide in absolute value,
$|\beta_{i+1}|=|\beta_i|$ --- as happens for a complex conjugate
pair --- the candidate dimensions instead tie, $\Dim_{i+1}=\Dim_i$, regardless of
the sign of $\beta_1+\cdots+\beta_i$; see the full three-case
statement in Lemma~\ref{lem:gen_ordering}.)}

Which stable exponents can be robustly active is discussed, heuristically, in Section~\ref{sec:robust_dim}.

{\medskip\noindent{\bf\BF Notation guide.} The symbols used most below, and
where they are defined:
\begin{itemize}
\item[--] $\mu$, the physical measure (Assumption~$\cP$);
\item[--] $\gamma$, the flux measure on $\partial_{\rm in}B(1)$ induced by $\mu$,
  and $g$, its transverse part, the transverse flux
  (Eq.~\eqref{eq:transverse_flux});
\item[--] $\Dim_i$, the candidate for the stable index $i$
  (Eq.~\eqref{eq:candidates}); $\Pmin$, their minimum over the active $i$;
  $\Pallmin$, their minimum over all stable $i$;
\item[--] $\Lambda$, the limiting ratio of Assumption~$\cG$, and
  $\lambda=\Lambda/2^{\,N-K}$, the constant of Eq.~\eqref{eq:G_1active}, which
  is $\Lambda/4$ for the Lorenz origin.
\end{itemize}}

\section{Main results}
\label{sec:theorem}

{\bf\BF Overview of this section.} This section proves the formula for $\PWD(q)$ at a saddle steady state and applies it to the Lorenz origin, in four steps. (1)~Geometry: the up-stream set $\Up(\eps)$, the points on the boundary of a small cube about $q$ whose trajectories pass within $\eps$ of $q$, has area $\SIM\eps^{\min_j\Dim_j}$ (Theorem~\ref{thm:up_geometric}); it is made of entry sets whose areas are exact powers of $\eps$ (Definition~\ref{def:core} and Lemma~\ref{lem:core_areas}). (2)~Flux: $\mu$ near $q$ is computed from the flux $\gamma$ of trajectories through that boundary (Lemmas~\ref{lem:flux_residence} and~\ref{lem:flux_section}, Corollary~\ref{cor:flow_point}). (3)~Hypotheses: $\cA$, exactly one active exponent (Assumption~\ref{assum:A}), and $\cG$, the flux into the cube is asymptotically uniform (Assumption~\ref{assum:G}; its one-active form is Definition~\ref{assum:G1} and Proposition~\ref{prop:G_from_rat}). (4)~Results: Theorem~\ref{thm:general} gives $\PWD(q)$ under $\cG$ and an upper bound on the flux (Assumption~\ref{assum:GUp}); Corollary~\ref{cor:1active} is the one-active case, $\PWD(q)=\Dim_{K+1}$; Corollary~\ref{cor:lorenz} is the Lorenz origin, $\PWD(O)\approx5.435$, where $\beta_3$ is passive by Proposition~\ref{prop:lorenz_passive}; Theorem~\ref{thm:wu_pwd} gives the same value at every point of $W^u(O)$; and Corollary~\ref{thm:frequency} gives the frequency of visits to $B(\eps)$. A reader who wants only the results can go directly to Theorem~\ref{thm:general}.

Our starting point is a purely
geometric fact. This result makes no assumptions about the dynamics outside of a small ball $\cB$.

\medskip\noindent{\bf\BF Preamble.}
Everything the theorem needs is fixed here.

{\bf\BF The ball and the set.} For the norm $\|\cdot\|$ fixed below, let
$\cB(r) := \{x : \|x-q\| \le r\}$ be its ball of radius $r$ about the
hyperbolic saddle steady state $q$, writing $\cB := \cB(1)$. The
\textbf{up-stream set} $\Up(\eps)$, for $\eps<1$, is the set of points on
$\partial\cB$ whose forward trajectories enter $\cB$ and pass within $\eps$
of $q$ before leaving it.

{\bf\BF The flow.} $F$ is a $C^\infty$ vector field, $dx/dt = F(x)$, and the
eigenvalues $\alpha_j$ of $DF(q)$ have nonzero real part and satisfy the
\textbf{non-resonance condition}~\eqref{eq:sternberg} of Section~\ref{subsec:linearization}. This condition is what Sternberg's theorem needs to linearize the flow
near $q$.

{\bf\BF The norm.} We use the \textbf{sup norm}
$\|x\|_\infty := \max_{1\le j\le N}|x_j|$ in the linearizing coordinates,
so that $\cB(r)$ is a cube, the box $B(r)$ of Section~\ref{subsec:linearization}, and $\partial\cB$ is a union of faces on which a
single coordinate is constant.  {We write $E_{K+1}$ for the \textbf{local stable
manifold}: the set of points of $\cB$ whose forward trajectories never
leave $\cB$ and converge to $q$; in these coordinates it is the
part of $\cB$ where the $K$ unstable coordinates vanish. Since it is taken inside $\cB$, its
boundary $\partial E_{K+1}$ --- the boundary within the
manifold itself --- is $E_{K+1}\cap\partial\cB$. $\partial E_{K+1}$ is the set the
entry sets shrink onto as $\eps\to0$.}

{\bf\BF The K-Y expression in the exponents of $q$.} Let $\JKY$ be a stable index attaining
$\min_j \Dim_j$, the minimum of the candidate dimensions of
Eq.~\eqref{eq:candidates_intro} over \emph{all} the stable indices $j$,
and write $\Pallmin$ for that minimum. It is the K-Y formula
applied to the Lyapunov exponents of $q$, which is the reason for the
name. It is a purely geometric quantity, and the index $\JKY$
keeps it apart from the active minimum $\Pmin$ of
Eq.~\eqref{eq:PWD_choosing_J} --- the minimum of the same candidate dimensions taken
over the \emph{active} stable indices only, defined below --- which is the
one that equals the pointwise dimension. The two differ whenever a passive exponent has the smaller
candidate, as happens at the Lorenz origin.

\begin{theorem}[Geometry of the up-stream set]
\label{thm:up_geometric}
Let $q$, $F$, $\cB$ and $\Up(\eps)$ be as in the Preamble. Then
\begin{align}
\label{eq:up_geometric}
\area\bigl(\Up(\eps)\bigr) \mathrel{\SIM} \eps^{\,\Pallmin}
\quad (\eps\to0)\text{ where }\Pallmin := \min_j \Dim_j.
\end{align}
\end{theorem}
$\Pallmin$ is the minimum over \emph{all} the stable indices.
{Here and throughout, ``{\bf Area}'' means $(N-1)$-dimensional area on
the hypersurface $\partial B(1)$: in the $N=3$ setting,
area is ordinary surface area on the faces of the box.}

A property of exponents: $\eps^2+\eps^3\mathrel{\SIM}\eps^2$. More generally, for any $\Dim_1,\Dim_2,\ldots$,
$\sum_j\eps^{\Dim_j}\mathrel{\SIM} \eps^{\Dim_J}$ where $\Dim_J\,=\,\min_j \Dim_j.$
 Unlike the usual K-Y dimension, these candidate dimensions can be larger than the phase-space dimension~$N$. 
 
 \bigskip
 {The theorem is proved in Appendix~\ref{app:areas}:
Lemma~\ref{lem:areas_linear} gives, on every stable face, the area of
the points whose trajectories reach $B(\eps)$, in every dimension, for the linear flow, and
Corollary~\ref{cor:areas_nonlinear} carries the area formula to the nonlinear flow under
Assumption~$\cL$. The weak stable face is the case in which the area is
exact rather than asymptotic, Lemma~\ref{lem:core_areas}.

Those areas are computed in the linearizing coordinates, where the
entry sets are exact rectangles on the faces of the box; these coordinates are the setting of the theorem, and no comparison between surfaces is needed.
}

Thus pure geometry produces the full K-Y minimum over all
candidate dimensions. If there is an attractor $X$, its trajectories might all stay away from $q$ (so that $q$ would not be in $X$), or they might only approach $q$ from certain directions. These possibilities can determine which candidate the pointwise
dimension actually uses.

{
\begin{definition}[Up-stream set]
\label{def:Up}
The \textbf{up-stream set \BF $\Up(\eps)$} --- also called the
\textbf{hitting set} --- is the set of entry points on
$\partial_{\rm in}B(1)$ whose trajectories reach $B(\eps)$ before
leaving $B(1)$. 
$\Up(\eps)$ is nested: $\Up(\eps')\subset \Up(\eps)$ for $\eps'<\eps$.
\end{definition}}

\noindent {$\Up(\eps)$ is the set already described in the Preamble
to Theorem~\ref{thm:up_geometric}; there it was taken over all of
$\partial B(1)$, which gives the same set, since a point of the
out-surface does not enter $B(1)$ at all.}

{Recall from the Preamble the boundary of the local stable
manifold, $\partial E_{K+1} = E_{K+1}\cap\partial
B(1)$; the trajectories of such points are attracted to $q$.}
{Trajectories starting on $\partial E_{K+1}$ never
leave $B(1)$ and converge to $q$, so
$\partial E_{K+1}\subset\Up(\eps)$ for every $\eps>0$; in
fact $\bigcap_{\eps>0}\Up(\eps) = \partial E_{K+1}$, and
as $\eps\to0$ the up-stream sets shrink down to it.}
In Fig.~\ref{fig:cube_uv}(a), $\Up(\eps)$ is the region colored blue
and red.

All the sets of this section --- the up-stream set, the arrival sets, the
entry sets and the slivers --- are sets of \emph{starting} points on the entry
surface $\partial_{\rm in}B(1)$, sorted by how their trajectories later
reach $B(\eps)$; none of them is a set of arrival points on $\partial B(\eps)$.

Since a trajectory reaching $B(\eps)$ must cross into it through
exactly one stable face, $\Up(\eps)$ splits into one piece per stable
direction:
\begin{equation}
\label{eq:up_def}
\Up(\eps) \;=\; \Arr{K+1}(\eps)\;\sqcup\;\Arr{K+2}(\eps)
\;\sqcup\;\cdots\;\sqcup\;\Arr{N}(\eps)
\;\subset\; \partial_{\rm in}B(1),
\end{equation}
where $\sqcup$ denotes a union of sets that are pairwise disjoint;
writing it rather than $\cup$ records the fact that no entry point belongs
to two of the pieces once a point that arrives through two faces of $B(\eps)$ at the same moment is assigned to the face of smaller index (the convention stated after Eq.~\eqref{eq:core_def}), so that areas and fluxes simply add. {Here $\Arr{i}(\eps)$ is the \textbf{arrival set}: the points
arriving through the face $|x_i|=\eps$ of the smaller box, whichever face
of $B(1)$ they start on. The index labels the face of $B(\eps)$ crossed on
arrival, not the face of $B(1)$ the point starts on; labeling by arrival face and labeling by starting face give two different partitions of $\Up(\eps)$, and the one used here is by arrival.}

Consult Fig.~\ref{fig:cube_uv}. For $K=1$, $N=3$ there are two arrival sets, according to how the trajectories enter $B(\eps)$: $\Shattwo(\eps)$, shown \emph{blue} in the figures, whose trajectories enter $B(\eps)$ through its surfaces $|v|=\eps$, and $S_3(\eps)$, shown \emph{red}, whose trajectories enter $B(\eps)$ through $|w|=\eps$.
Within $\Shattwo(\eps)$ we single out the \textbf{entry set} $S_2(\eps)$, a rectangle, the
part lying on the faces $|v_0|=1$; the set $S_3(\eps)$ is itself a rectangle, and is both an arrival set and an entry set.
Explicitly, with
$v_{\min} := \eps^{(|\beta_3|-|\beta_2|)/|\beta_3|}$,
\begin{align}\label{eq:S2_shape_area}
S_2(\eps) &:= \bigl\{(u_0,v_0,w_0)\in\partial B(1) :
|u_0|<\eps^{1+\beta_1/|\beta_2|},\; |v_0|=1,\; |w_0|\le 1\bigr\},\\
S_3(\eps) &:= \bigl\{(u_0,v_0,w_0)\in\partial B(1) :
|u_0|<\eps^{1+\beta_1/|\beta_3|},\; |v_0|<v_{\min},\;
|w_0|=1\bigr\}.\notag
\end{align}
\medskip\noindent\refstepcounter{defn}%
{\bf\BF Definition~\thedefn\ (Entry set).}
\label{def:core}
An entry point carries two face labels, and the distinction between them
organizes the whole paper. Such a point \emph{starts} on exactly one face of the big
box $B(1)$ --- necessarily a stable face, since the flow leaves through the
unstable ones --- and, if its trajectory reaches the small box $B(\eps)$,
it \emph{arrives} through exactly one face of $B(\eps)$. The two labels
need not agree. The \textbf{entry set} of the face $J$ is the set of entry
points for which they do:
\begin{equation}
\label{eq:core_def}
S_J(\eps) := \Bigl\{\,x_0\in\partial B(1) \;:\;
\begin{minipage}{0.52\textwidth}
$|x_{J,0}|=1$, and the trajectory of $x_0$ reaches $B(\eps)$, arriving
through the face $|x_J|=\eps$
\end{minipage}\Bigr\},
\end{equation}
one entry set for each stable index $J = K+1,\dots,N$. Equivalently: the
coordinate $x_J$ is the last to fall below $\eps$, having started at its
largest possible value $1$. Two
conventions make every decomposition below exact, for flux as well as for
area. A trajectory \textbf{reaches} $B(\eps)$ if it enters the interior of
$B(\eps)$, \ie, spends positive time in it; and a point whose trajectory
arrives through two faces of $B(\eps)$ at the same moment is assigned to the
face of smaller index. The points these conventions decide form a set of
zero area, so no area depends on them. The conventions are needed for the flux,
because $\gamma$ is singular and could charge a set of zero area.

The points of the face $J$ that reach $B(\eps)$ but arrive
through some other face form  the \textbf{sliver} attached to that face.
That other face is always more weakly contracting, with index $i<J$: a
coordinate $x_i$ with $i>J$ starts with $|x_{i,0}|\le1$ and contracts faster
than $x_J$, so it falls below $\eps$ first. Entry sets and
slivers together make up $\Up(\eps)$, so the entry sets alone do not cover it.
For the Lorenz origin ($K=1$, $N=3$; Fig.~\ref{fig:cube_uv}) there are three
cases, which is why three names are needed:
{\begin{center}
\begin{tabular}{@{}lll@{}}
starts on & arrives through & set\\ \hline
$|v_0|=1$ & $|v|=\eps$ & entry set $S_2(\eps)$\\
$|w_0|=1$ & $|v|=\eps$ & sliver of the faces $|w_0|=1$: $\Shattwo(\eps)\setminus S_2(\eps)$\\
$|w_0|=1$ & $|w|=\eps$ & entry set $S_3(\eps)$, which is the whole arrival set
\end{tabular}
\end{center}
No point that starts on $|v_0|=1$ arrives through $|w|=\eps$, since $w$
contracts faster than $v$.}

{The arrival set contains the entry set, $S_i(\eps)\subseteq\Arr{i}(\eps)$, and
the two agree only at the extreme index. They agree at $i=N$: a point
starting on a face $j<N$ has
$t_j=\log(|x_{j,0}|/\eps)/|\beta_j| \ge \log(1/\eps)/|\beta_j| > t_N$
when $|x_{j,0}|=1$, so it never arrives last through face $N$, giving
$\Arr{N}=S_N$. They differ at $i=K+1$, where the extra material is the
sliver. They also differ, strictly, for every $K+1<i<N$, which needs
$N\ge4$ to occur: in $N=4$, $K=1$, take $0<\delta\le\tfrac12$ and a point with $|x_{4,0}|=1$, $|x_{3,0}|=1-\delta$, $|x_{2,0}|\le\tfrac12\eps^{\,1-|\beta_2|/|\beta_3|}$ and $|x_{1,0}|<\eps^{\,1+\beta_1/|\beta_3|}$. Then $t_3=\log((1-\delta)/\eps)/|\beta_3|$ exceeds $t_4=\log(1/\eps)/|\beta_4|$ for small $\eps$, and $t_2\le\log(1/\eps)/|\beta_3|-\log2/|\beta_2|<t_3$. At time $t_3$ the unstable coordinate is $|x_{1,0}|e^{\beta_1t_3}<\eps$, and the trajectory then enters the interior of $B(\eps)$. So the point starts on
face~$4$ and arrives through face~$3$. Such points form a set of positive
area in $\Arr{3}\setminus S_3$. For $N=3$ the only index above $K+1$ is
$N$ itself, which is why the distinction is invisible in the Lorenz
geometry.}
{In the Lorenz case $K=1$, $N=3$
there are just two pieces, $\Shattwo(\eps)\sqcup S_3(\eps)$, the two
arrival sets named above} {(the second equals the entry set of
its face, by the $i=N$ case above).}
{This decomposition is a statement,
not a definition --- $\Up(\eps)$ and the individual arrival sets have each
been defined on their own.
The arrival set
$\Shattwo(\eps)$ is \emph{not} nested, unlike $\Up(\eps)$
itself: a trajectory can enter $B(\eps)$ through $|w|=\eps$ yet enter the
smaller box $B(\eps')$ through $|v|=\eps'$, since the weak coordinate is
always the last to reach sufficiently small scales. The other arrival set, $S_3(\eps)$, is nested,
and so is every entry set $S_J(\eps)$: each condition defining it bounds a
coordinate by a positive power of $\eps$ (proof of
Lemma~\ref{lem:core_areas}).}

Three facts about entry sets, which are why the paper is written in terms of
them rather than of the arrival sets. First, an entry set is a box: the
arrival time is the same for all its points, so the conditions defining it
are one interval per coordinate. Second, its area is exactly
$2^N\eps^{\Dim_J}$ --- no error term, no small-$\eps$ restriction, no
dependence on $N$ or $K$ beyond the formula
(Lemma~\ref{lem:core_areas}). Third, an entry set contains no sliver. A sliver --- the points
that start on one face and arrive through a more weakly contracting one --- hugs the entry set of
its starting face and can dominate the area of the arrival set
containing it; an entry set excludes it by construction. (Lemma~\ref{lem:areas_linear} gives the exponent of the area of a whole face, slivers included.)

For $N=3$ and $K=1$ the two entry sets are the rectangles displayed above:
$S_2(\eps)$ on the weak stable faces $|v_0|=1$, and $S_3(\eps)$ on the
strong stable faces $|w_0|=1$, where the condition $|v_0|<v_{\min}$ is
exactly the requirement that $w$, not $v$, be the last coordinate to reach
$\eps$. The sliver attached to the face $|w_0|=1$ is the curved part of
$\Shattwo(\eps)$, drawn blue in Fig.~\ref{fig:cube_uv}; the face $|v_0|=1$
carries no sliver, since a point starting there always arrives through
$|v|=\eps$.

The whole section is built from three objects, so it is worth fixing
them in one line. $S_2(\eps)$ is a rectangle on the weak-stable faces
$|v_0|=1$, spanning those faces in $w_0$ and pinched to half-width $\eps^{\Dim_2}$ in
$u_0$. $S_3(\eps)$ is a rectangle on the strong-stable faces $|w_0|=1$,
shrinking in \emph{both} of its directions and collapsing onto the two points
$(0,0,\pm1)$. $\Shattwo(\eps)$ is $S_2(\eps)$ together with a curved sliver that
also lies on the faces $|w_0|=1$, immediately outside $S_3(\eps)$ and widest
where it touches it.
In the Lorenz geometry $K=1$, $N=3$, $S_3(\eps)$ and the
sliver of $\Shattwo(\eps)$ live on the $|w_0|=1$ face, while $S_2(\eps)$
lives on the other pair of faces.
\begin{lem}[Area of every entry set]\label{lem:core_areas}
Assume~$\cL$ (Assumption~\ref{assum:L}). Then every entry set is a box, and its area is exact: for each
stable index $J$,
\begin{equation}
\label{eq:area_active_face}
\area\bigl(S_{J}(\eps)\bigr) \;=\; 2^{N}\,\eps^{\Dim_{J}} ,
\qquad 0<\eps\le 1 .
\end{equation}
In particular $\area(S_{K+1}(\eps)) = 2^{N}\eps^{\Dim_{K+1}}$ on the
weak stable face, and, for $N=3$ and $K=1$,
$\area(S_3(\eps)) = 8\eps^{\Dim_3}$.
\end{lem}

The last formula matches Eq.~\eqref{eq:S2_shape_area}. No error term and no restriction to
small $\eps$: the formula holds on the whole range, and it is proved immediately below.

Two warnings. The entry sets do not exhaust $\Up(\eps)$ --- the leftover
material is the slivers, points that start on one face and arrive through
another --- so the areas above may not be added to obtain
$\area(\Up(\eps))$; the area of $\Up(\eps)$ is the subject of Theorem~\ref{thm:up_geometric}, which needs
Lemma~\ref{lem:areas_linear}. And $\area(S_J(\eps))$ is exactly
$2^N\eps^{\Dim_J}$ for \emph{every} stable $J$, whether $\beta_J$ is active
or passive: activity governs the flux $\gamma$, never the area.

\begin{proof}
Take the face $x_{J}=1$; the face $x_J=-1$ is its mirror image and doubles
the answer. Since $|x_{J,0}|=1$, the coordinate $x_J$ reaches $\eps$ at
\[
T \;=\; \frac{\log(1/\eps)}{|\beta_J|},
\]
the same time for every point of the face. Arriving through the face $J$ of
$B(\eps)$ means that at time $T$ every other coordinate is already below
$\eps$ (a stable coordinate equal to $\eps$ at time $T$ is a tie, which goes to
the smaller index; an unstable one keeps the trajectory out of the interior
of $B(\eps)$):
\begin{itemize}
\item[--] for stable $j<J$ (weaker contraction, $|\beta_j|<|\beta_J|$):
$|x_{j,0}|e^{-|\beta_j|T}<\eps$, \ie,
$|x_{j,0}| < \eps^{\,1-|\beta_j|/|\beta_J|}$, a genuine restriction since
the exponent is positive;
\item[--] for stable $j>J$ (stronger contraction): the same computation
gives $|x_{j,0}| \le \eps^{\,1-|\beta_j|/|\beta_J|}$ with a negative
exponent, so the bound exceeds $1$ and the constraint is vacuous ---
$x_{j,0}$ ranges over all of $[-1,1]$;
\item[--] for unstable $i\le K$: $|x_{i,0}|e^{\beta_iT}<\eps$, \ie,
$|x_{i,0}| < \eps^{\,1+\beta_i/|\beta_J|}$.
\end{itemize}
Nothing else is required. The trajectory stays in $B(1)$ up to time $T$,
because the stable coordinates only shrink while each unstable one is
bounded by $\eps\le1$ throughout $[0,T]$; and $T$ is the \emph{first} entry
time, because $|x_J|>\eps$ before it. So $S_J(\eps)$ is the box cut out by
the displayed inequalities, and
\[
\area\bigl(S_J(\eps)\bigr)
= 2\cdot\!\!\prod_{i\le K}\!2\eps^{1+\beta_i/|\beta_J|}
\cdot\!\!\prod_{K+1\le j<J}\!\!2\eps^{1-|\beta_j|/|\beta_J|}
\cdot\!\!\prod_{j>J}\!2 .
\]
The factors of $2$ number $1+K+(J-1-K)+(N-J)=N$. The exponents sum to
\[
K + \frac{\beta_1+\cdots+\beta_K}{|\beta_J|}
+ (J-1-K) - \frac{|\beta_{K+1}|+\cdots+|\beta_{J-1}|}{|\beta_J|}
= (J-1) + \frac{\beta_1+\cdots+\beta_{J-1}}{|\beta_J|} = \Dim_J .
\]
\end{proof}

\medskip\noindent
Note what the proof did \emph{not} use: nothing about which $\beta_j$ are
active, and no smallness of $\eps$. Note also which set it did not compute.
$S_J(\eps)$ consists of the points that start on face $J$ \emph{and} arrive
through face $J$; the points that start on face $J$ and arrive through some
other face are the slivers, and it is the slivers that make the area of a
whole face asymptotic rather than exact
(Lemma~\ref{lem:areas_linear}, Appendix~\ref{app:areas}).

No dimension is
privileged and no limit is taken: for every $\eps$ in $(0,1]$ the area is
$2^{N}$ times $\eps$ raised to the candidate exponent of that face.

\begin{rem}[What the flux measure sees]
\label{rem:flux_active_face}
Under Assumption~$\cA$ the area above is the whole story, because by the
convention of Section~\ref{subsec:linearization} the passive faces carry no
flux:
\begin{equation}
\label{eq:flux_active_face}
\gamma\bigl(\Up(\eps)\bigr) \;=\; \gamma\bigl(S_{K+1}(\eps)\bigr).
\end{equation}
The areas of the faces $|x_j|=1$ with $j>K+1$ are therefore not needed
here; they matter only when some $\beta_j$ with $j>K+1$ is
active, which is the case of Section~\ref{sec:several}.
\end{rem}

Why the sliver can carry the exponent of $S_3(\eps)$ rather than the exponent of the rectangle: the sliver and $S_3(\eps)$ share a boundary, the line
$|v_0| = v_{\min}(\eps)$ on the faces $|w_0|=1$, and the sliver is
\emph{widest} exactly there, where its $u_0$-width equals the $u_0$-width of
$S_3(\eps)$. The sliver's lower endpoint therefore drifts down with
$v_{\min}(\eps)=\eps^{(|\beta_3|-|\beta_2|)/|\beta_3|}\to0$, and a strip of
$v_0$-extent $v_{\min}$ at that width already has area of order
$\eps^{1+\beta_1/|\beta_3|}\cdot v_{\min} = \eps^{\Dim_3} =
\tfrac18\area(S_3(\eps))$. When $\beta_1>|\beta_2|$ this endpoint
contribution beats the rest of the sliver, and $\eps^{\Dim_3}$ wins.
What enters the proofs is $\gamma$ on the rectangles
$S_2(\eps)$, $S_3(\eps)$, whose areas are exact; the hypothesis $\cG$
itself is stated on the boxes of Eq.~\eqref{eq:G_boxes}.

The role of $\gamma$ on the rectangles has a direct physical interpretation.
If $\beta_3$ is passive, then by Remark~\ref{rem:passive_vanishes}
the measure $\gamma(S_3(\eps))$ is $0$ for sufficiently small $\eps$,
independent of the size of $\beta_1+\beta_2$, so the region $S_3(\eps)$
contributes nothing and $\PWD(q) = \Dim_2$: the Lorenz origin is such a case.
(The active case, which we do not expect robustly ---
Remark~\ref{rem:passive_justification} --- is covered by Theorem~\ref{thm:several}.)
We will meet the condition $\beta_1+\cdots+\beta_{K+1}>0$
repeatedly; for $K=1$, $N=3$ it reads $\beta_1+\beta_2>0$, which holds at
the Lorenz origin.

Every ratio of flux to area in the main text is taken on an
entry set $S_J(\eps)$ or on a box of Eq.~\eqref{eq:G_boxes}, and the
entry sets have areas exactly $2^{N}\eps^{\Dim_J}$ in every dimension
(Lemma~\ref{lem:core_areas}), so nothing has to be removed from these sets.

{\bf\BF $\partial B(1)$, where the exterior global dynamics meets the interior linear dynamics.} The surface $\partial B(1)$ can be thought of as the interface between the chaotic dynamics outside $B(1)$, and the linearized dynamics inside. Imagine we have a probability distribution of impacts of trajectories from the outside that is perhaps unrelated to the linearized dynamics inside.

\medskip\noindent {\bf\BF The flux measure and the flux--transit identity}

Trajectories enter $B(1)$ through the stable faces and leave
through the unstable faces.
The physical measure $\mu$ of the attractor induces a
measure $\gamma$ on the entry part of $\partial B(1)$,
which is typically singular --- supported on a fractal set rather
than spread across a smooth density.

Write $\pi(t,x_0)$ for the solution at time $t$ with initial condition
$x_0$, so $\pi(0,x_0)=x_0$.
Recall from Section~\ref{subsec:inout} that $\partial_{\rm in}B(1)$, the
in-surface, is the union of the stable faces, crossed strictly inward;
on the face $|x_j|=1$, $j>K$, the inward normal velocity is
$|\dot x_j|=|\beta_j x_j|=|\beta_j|$.

Equivalently, and invariantly, for a set
$S\subset \partial_{\rm in}B(1)$ define
$\pi([-T,0],S):=\{\pi(t,x_0): -T\le t\le 0,\ x_0\in S\}$.  $\pi([-T,0],S)$ is the set of points whose trajectories will pass through $S$ within time
$T$.  
{Since $\mu$ is invariant, the ratio $\mu(\pi([-T,0],S))/T$ does not depend on $T$, as long as $T$ is small enough for the map $(t,x_0)\mapsto\pi(t,x_0)$ to be one-to-one. Here is how small. Let $\eta>0$ be such that the linearized coordinates are defined on the box $B(1+\eta)$; such an $\eta$ exists because $\cN$ is open and $B(1)$ is compact. A trajectory that leaves $B(1)$ cannot come back before it has left $B(1+\eta)$: inside $B(1+\eta)$ the flow is linear, so its largest unstable coordinate $\max_{j\le K}|x_j|$, which is $1$ at the exit, keeps increasing. That coordinate grows at most by the factor $e^{\beta_1t}$ in time $t$, so the trajectory needs a time at least $T_0:=\log(1+\eta)/\beta_1$ to leave $B(1+\eta)$. Hence two inward crossings of $\partial B(1)$ by one trajectory are at least $T_0$ apart, and the map $(t,x_0)\mapsto\pi(t,x_0)$ is one-to-one on $(-T_0/2,T_0/2)\times\partial_{\rm in}B(1)$. We define the \textbf{flux measure} by
\begin{align}
    \gamma(S):=\frac1T\,\mu(\pi([-T,0],S)),
    \qquad S\subset \partial_{\rm in}B(1),\quad 0<T<T_0/2 .
    \label{eq:flux_measure}
\end{align}
By Lemma~\ref{lem:flux_section}(a) below, the value does not depend on $T$. If a trajectory crosses $S$ at the time $c$, it is in the slab $\pi([-T,0],S)$ exactly during $[c-T,c]$, and these intervals are disjoint for different crossings. So the fraction of time a trajectory spends in the slab is $T$ times the number of its crossings of $S$ per unit time. By Assumption~$\cP$ that fraction is $\mu$ of the slab for a typical trajectory, provided the boundary of the slab has $\mu$-measure $0$. For such $S$, $\gamma(S)$ is therefore the \emph{frequency} at which a typical trajectory crosses $S$: the number of crossings per unit time. Ergodicity is not needed. How fast a trajectory crosses does not enter.}

\begin{lem}[Flux--transit identity]
\label{lem:flux_residence}
Let $T_\eps(x_0)$ be the time that the trajectory entering $B(1)$ at
$x_0\in\partial_{\rm in}B(1)$ spends in $B(\eps)$ before leaving
$B(1)$.  Then
\[
\int_{\partial_{\rm in}B(1)}T_\eps(x_0)\,d\gamma(x_0)
=\mu(B(\eps)).
\]
\end{lem}

{\noindent The proof rests on the product structure of $\mu$ near a cross-section, Lemma~\ref{lem:flux_section}(b) below, and is given after that lemma.}

{\medskip\noindent {\bf\BF Any cross-section, and periodic orbits of flows.}
The passage from $\mu$ to $\gamma$ does not use that the surface is the boundary of $B(1)$. We state this passage for any surface that the flow crosses, because the same step is needed whenever a flow is replaced by a return map.

\begin{lem}[Flux measure of a cross-section]
\label{lem:flux_section}
Let $\Sigma$ be a finite union of pieces of $C^1$ surfaces of dimension $N-1$, to none of which the vector field is tangent, and let $T>0$ be such that $(t,x_0)\mapsto\pi(t,x_0)$ is one-to-one on $(-T,T)\times\Sigma$. For a Borel set $S\subset\Sigma$ define
\[
\gamma_\Sigma(S):=\frac1{T'}\,\mu\bigl(\pi([-T',0],S)\bigr),\qquad 0<T'<T .
\]
Then:
\begin{enumerate}
\item[(a)] $\gamma_\Sigma(S)$ does not depend on $T'$, and $\gamma_\Sigma$ is a measure on $\Sigma$.
\item[(b)] Let $\tau:\Sigma\to(0,\infty]$ be measurable and such that $(t,x_0)\mapsto\pi(t,x_0)$ is one-to-one on $\{(t,x_0): x_0\in\Sigma,\ 0\le t<\tau(x_0)\}$. Then for every nonnegative measurable function $f$ that vanishes outside the image of that set,
\[
\int f\,d\mu=\int_\Sigma\int_0^{\tau(x_0)}f(\pi(t,x_0))\,dt\,d\gamma_\Sigma(x_0).
\]
\item[(c)] If $R$ is the first-return map of $\Sigma$, defined on a subset of $\Sigma$, then $\gamma_\Sigma(R(S))=\gamma_\Sigma(S)$ for every Borel set $S$ in the domain of $R$.
\end{enumerate}
\end{lem}

\begin{proof}

{(a) Fix $S$. For a Borel set $I\subset(-T,T)$ put $\pi(I,S):=\{\pi(t,x_0):t\in I,\ x_0\in S\}$ and $\lambda_S(I):=\mu(\pi(I,S))$. The map $(t,x_0)\mapsto\pi(t,x_0)$ is one-to-one, so disjoint sets $I$ have disjoint images; hence $\lambda_S$ is a measure, and $\lambda_S((-T,T))\le1$. (The images are Borel sets: by the inverse function theorem the map is a $C^1$ diffeomorphism near each point, because the vector field is not tangent to $\Sigma$.) The flow for time $u$ carries $\pi(I,S)$ onto $\pi(I+u,S)$, and $\mu$ is invariant, so $\lambda_S(I+u)=\lambda_S(I)$ whenever $I$ and $I+u$ lie in $(-T,T)$. Hence all intervals $(c,c+\ell]\subset(-T,T)$ of one length $\ell$ have the same measure $m(\ell)$. Cutting an interval in two gives $m(\ell_1+\ell_2)=m(\ell_1)+m(\ell_2)$, and $m$ is increasing; so $m(\ell)=c_S\,\ell$ for a constant $c_S\ge0$ (first for rational multiples of a fixed length, then for all $\ell$ because $m$ is increasing). Two finite measures that agree on all intervals $(c,d]$ agree on all Borel sets, so
\begin{equation}
\label{eq:slab}
\mu(\pi(I,S))=c_S\,|I| \qquad\text{for all Borel } I\subset(-T,T).
\end{equation}
With $I=[-T',0]$ we get $c_S=\gamma_\Sigma(S)$ for every $T'<T$: so $\gamma_\Sigma(S)$ does not depend on $T'$. If $S_1,S_2,\dots$ are disjoint, so are the sets $\pi([-T',0],S_n)$; hence $\gamma_\Sigma$ is a measure. Finally define a measure $\nu$ on $(-T,T)\times\Sigma$ by $\nu(E):=\mu(\pi(E))$. By Eq.~\eqref{eq:slab} it agrees with the product of Lebesgue measure and $\gamma_\Sigma$ on all sets $I\times S$, hence on all Borel sets. So for every nonnegative measurable $f$ that vanishes outside $\pi((-T,T)\times\Sigma)$,
\begin{equation}
\label{eq:product_formula}
\int f\,d\mu=\int_\Sigma\int_{-T}^{T}f(\pi(t,x_0))\,dt\,d\gamma_\Sigma(x_0).
\end{equation}
We call Eq.~\eqref{eq:product_formula} the \emph{product formula}: in the coordinates $(t,x_0)$, $\mu$ is the product of Lebesgue measure in $t$ and $\gamma_\Sigma$.}

{(b) Put $D:=\{(t,x_0):x_0\in\Sigma,\ 0\le t<\tau(x_0)\}$ and, for $k=0,1,\dots$, $D_k:=\{(t,x_0)\in D:kT/2\le t<(k+1)T/2\}$. The sets $\pi(D_k)$ are pairwise disjoint, because the map is one-to-one on $D$, and their union is $\pi(D)$. So it is enough to prove the formula for $f$ vanishing outside one $\pi(D_k)$. Fix $k$, put $s:=kT/2$ and $f_s(x):=f(\pi(s,x))$. Then $\int f\,d\mu=\int f_s\,d\mu$, because $\mu$ is invariant. The function $f_s$ vanishes outside $\pi(D_k')$, where $D_k':=\{(t-s,x_0):(t,x_0)\in D_k\}\subset[0,T/2)\times\Sigma$; and since the map is one-to-one on $(-T,T)\times\Sigma$, $f_s(\pi(t,x_0))=0$ for every $(t,x_0)$ in $(-T,T)\times\Sigma$ outside $D_k'$. Eq.~\eqref{eq:product_formula} gives
\[
\int f_s\,d\mu=\int_\Sigma\!\int\mathbf 1_{D_k'}(t,x_0)\,f(\pi(t+s,x_0))\,dt\,d\gamma_\Sigma(x_0)
=\int_\Sigma\!\int\mathbf 1_{D_k}(t,x_0)\,f(\pi(t,x_0))\,dt\,d\gamma_\Sigma(x_0).
\]
Summing over $k$ gives the formula.}

(c) For $x_0\in\Sigma$ let $r(x_0)$ be the smallest $t>0$ with $\pi(t,x_0)\in\Sigma$, if there is one; the \textbf{first-return map} is $R(x_0):=\pi(r(x_0),x_0)$. It is one-to-one: if $R(x_0)=R(x_0')$ and $r(x_0)<r(x_0')$, then $x_0=\pi(r(x_0')-r(x_0),x_0')$ is a point of $\Sigma$ that the trajectory of $x_0'$ reaches before its first return, which is impossible; and if $r(x_0)=r(x_0')$ then $x_0=x_0'$. It is enough to treat a set $S$ on which $r_0\le r<r_0+T/2$ for some $r_0$, since the domain of $R$ is a countable union of such sets. Let $A:=\pi([-T/4,0],S)$, so $\mu(A)=\tfrac T4\gamma_\Sigma(S)$. The flow for time $r_0$ carries $A$ onto the set of points $\pi(u,y)$ with $y\in R(S)$ and $u$ in an interval of length $T/4$ inside $(-T,T)$ that depends on $y$. By Eq.~\eqref{eq:product_formula} and Fubini's theorem that set has measure $\int_{R(S)}\tfrac T4\,d\gamma_\Sigma=\tfrac T4\gamma_\Sigma(R(S))$, and by invariance it has measure $\mu(A)$.
\end{proof}

The flux measure $\gamma$ of Eq.~\eqref{eq:flux_measure} is $\gamma_\Sigma$ for $\Sigma=\partial_{\rm in}B(1)$, with $T_0/2$ in the place of $T$: the faces of $\partial_{\rm in}B(1)$ are pieces of hyperplanes, and on the face $|x_i|=1$, $i>K$, the normal velocity is $-|\beta_i|\ne0$. As there, for a set $S$ whose slab has a boundary of $\mu$-measure $0$, $\gamma_\Sigma(S)$ is the number of crossings of $S$ per unit time by a typical trajectory.

\begin{proof}[Proof of Lemma~\ref{lem:flux_residence}]
Let $W$ be the set of points of $B(1)$ all of whose stable coordinates vanish, and let $\Sigma$ be $\partial_{\rm in}B(1)$ without the points at which some unstable coordinate has absolute value $1$. By the remark just made, Lemma~\ref{lem:flux_section} applies to $\Sigma$ with $T_0/2$ in the place of $T$, and $\gamma_\Sigma$ is the restriction of $\gamma$ to $\Sigma$. For $x_0\in\Sigma$ let $\tau(x_0)$ be the time at which the trajectory of $x_0$ leaves $B(1)$; it is positive, because the unstable coordinates of $x_0$ have absolute value less than $1$, and it is $\infty$ if the trajectory converges to $q$. Put $D:=\{(t,x_0):x_0\in\Sigma,\ 0\le t<\tau(x_0)\}$. We apply Lemma~\ref{lem:flux_section}(b) to the function $f:=\mathbf 1_{B(\eps)\setminus W}$, which is $1$ at the points of $B(\eps)$ that have a nonzero stable coordinate and $0$ elsewhere.

\emph{The map $(t,x_0)\mapsto\pi(t,x_0)$ is one-to-one on $D$.} Inside $B(1)$ the stable coordinates of a trajectory decrease in absolute value and the unstable ones increase (Section~\ref{subsec:inout}). So a trajectory that is in $B(1)$ at some time, at a point with a nonzero stable coordinate, was in $B(1)$ at all earlier times back to the moment at which one of its stable coordinates had absolute value $1$, and just before that moment it was outside $B(1)$. Hence a point $\pi(t,x_0)$ with $(t,x_0)\in D$ determines $x_0$, the point of $\partial_{\rm in}B(1)$ at which its passage through $B(1)$ began, and $t$, the time since then.

\emph{The function $f$ vanishes outside $\pi(D)$.} Let $x\in B(\eps)\setminus W$. Followed backward in time, its stable coordinates grow, and at least one of them is not zero; its unstable coordinates shrink, and they are at most $\eps<1$. So the backward trajectory of $x$ reaches $\partial_{\rm in}B(1)$ at a point $x_0$ of $\Sigma$, and $x=\pi(t,x_0)$ with $0\le t<\tau(x_0)$.

\emph{The integral of $f$.} We have $\int f\,d\mu=\mu(B(\eps))$, because $W\subset W^{u}(q)$ and $\mu(W^{u}(q))=0$ (Section~\ref{sec:setup}).

Lemma~\ref{lem:flux_section}(b) now gives
\[
\mu(B(\eps))=\int_{\Sigma}\int_0^{\tau(x_0)}
\mathbf 1_{B(\eps)}(\pi(t,x_0))\,dt\,d\gamma(x_0);
\]
here $\mathbf 1_{B(\eps)\setminus W}$ has been replaced by $\mathbf 1_{B(\eps)}$, because a trajectory that starts on $\Sigma$ never reaches $W$: its stable coordinates do not vanish in finite time. The inner integral is $T_\eps(x_0)$. The points of $\partial_{\rm in}B(1)$ left out of $\Sigma$ do not matter: there $T_\eps=0$, since such a trajectory leaves $B(1)$ at the moment it arrives.
\end{proof}

\begin{corollary}[Flows and their return maps]
\label{cor:flow_point}
Let $p$ be a point of the attractor that is not a steady state, let $\Sigma$ be a small $C^1$ disk through $p$ to which the vector field is nowhere tangent, so small that the map $(t,x_0)\mapsto\pi(t,x_0)$ is one-to-one on $(-T,T)\times\Sigma$ for some $T>0$, and write $B_\Sigma(\eps)$ for the set of points of $\Sigma$ within $\eps$ of $p$. Then the pointwise dimension of $\mu$ at $p$ is $1$ plus the pointwise dimension of $\gamma_\Sigma$ at $p$; the same holds for the lower and for the upper pointwise dimensions separately. Here the pointwise dimension of $\gamma_\Sigma$ at $p$ is $\lim_{\eps\to0}\log\gamma_\Sigma(B_\Sigma(\eps))/\log\eps$, and the \textbf{lower} and \textbf{upper} pointwise dimensions of a measure are the $\liminf$ and the $\limsup$ of the same quotient. If $p$ lies on a periodic orbit, it is a fixed point of the first-return map $R$ of $\Sigma$ (the Poincar\'e return map), and $\gamma_\Sigma$ is invariant under $R$ near $p$ in the sense of Lemma~\ref{lem:flux_section}(c).
\end{corollary}

\begin{proof}
By the inverse function theorem, because the vector field at $p$ is not zero and not tangent to $\Sigma$, the map $(t,x_0)\mapsto\pi(t,x_0)$ is a $C^1$ diffeomorphism from a neighborhood of $(0,p)$ in $\R\times\Sigma$ onto a neighborhood of $p$; so it and its inverse are Lipschitz there, with some constant $C$ $\ge1$, for the distance $\max\{|t-t'|,\|x_0-x_0'\|\}$ on $\R\times\Sigma$. Therefore, for all small $\eps$,
$\pi\bigl((-\eps/C,\eps/C)\times B_\Sigma(\eps/C)\bigr)\subset B(\eps,p)\subset\pi\bigl((-C\eps,C\eps)\times B_\Sigma(C\eps)\bigr)$,
and by Lemma~\ref{lem:flux_section}(a) the two outer sets have measures $(2\eps/C)\gamma_\Sigma(B_\Sigma(\eps/C))$ and $2C\eps\,\gamma_\Sigma(B_\Sigma(C\eps))$. So $\mu(B(\eps,p))$ lies between these two numbers. Taking logarithms and dividing by $\log\eps$ gives the statement about dimensions.
\end{proof}

So a result that gives the pointwise dimension at a fixed point of a map applies to a periodic orbit of a flow once its hypotheses are verified for the pair $(R,\gamma_\Sigma)$, and the value for the flow is larger by $1$. In terms of the exponents of the periodic orbit per unit time, which include the exponent $0$ of the flow direction, the candidate dimensions keep their form: in $\Dim_i=(i-1)+(\beta_1+\cdots+\beta_{i-1})/|\beta_i|$ the zero exponent adds $1$ to the count and nothing to the sum. For points that are not steady states this zero exponent is the reason for the exponent $d-1$ in the logarithm law quoted in Section~\ref{sec:L}; see also Ref.~\cite{CabyGianfelice2025}.

}

In the $K=1$, $N=3$ case the two stable faces give the two rectangles
$S_2(\eps)$ and $S_3(\eps)$ of Eq.~\eqref{eq:S2_shape_area},
with areas $8\eps^{\Dim_2}$ and $8\eps^{\Dim_3}$
(Lemma~\ref{lem:core_areas}).
The assumptions on the flux measure $\gamma$ are given in  
Assumption~${\cG}$ below.

\medskip\noindent\textbf{\BF{The 1-active hypothesis.}}
The results proved in this paper carry one further hypothesis.
Like $\cL$, and unlike the flux hypotheses that follow, it can be verified
for a given system: for the standard Lorenz origin it is not an assumption
at all but a theorem, Proposition~\ref{prop:lorenz_passive} (stated after
Corollary~\ref{cor:lorenz}).

\begin{assumption}[${\cA}$: exactly one active exponent
(\emph{1-active})]
\label{assum:A}

{The weak stable exponent $\beta_{K+1}$ is active at $q$ and, when $N\ge K+2$, $E_{K+2}$ contains no point of the attractor other than $q$; equivalently (Definition~\ref{defn:active_passive} and the nesting of the $E_i$), all of $\beta_{K+2},\dots,\beta_N$ are passive.}
\end{assumption}

For Lorenz, $E_3$ is the local strong stable manifold, and
Proposition~\ref{prop:lorenz_passive} proves the stronger global statement
that $W^{ss}(O)$ intersects the attractor only at $O$.

When $N=K+1$ there are no stable directions beyond $\beta_{K+1}$
and $\cA$ asks only
that $\beta_{K+1}$ be active; in particular every saddle with a single
stable direction is 1-active. The first case with real content is
$N=K+2$, of which the Lorenz origin ($K=1$, $N=3$) is the instance we
carry through the paper.

\medskip\noindent{\bf\BF Standing conventions.}
Before stating the hypothesis we fix, once, the objects it refers to;
fixing these objects assumes nothing about the system beyond Assumption~$\cP$.
Let $\mu$ be the physical measure of Assumption~$\cP$, so that $\mu(S)$ is
the long-run fraction of time a typical trajectory spends in $S$ when
$\mu(\partial S)=0$, and let $\gamma$ be the flux measure on
$\partial_{\rm in}B(1)$ induced by $\mu$, and recall from
Eq.~\eqref{eq:core_def} the entry sets $S_J(\eps)$: the points
that start on the face $J$ of $B(1)$ and arrive through the face $J$ of
$B(\eps)$. ``Area'' means $(N-1)$-dimensional area
on $\partial B(1)$.

{\medskip\noindent{\bf\BF Coordinates adapted to $\cJ$.}
Write $\cJ$ for an index attaining the minimum
$\Pmin$ of Eq.~\eqref{eq:PWD_choosing_J} over the \emph{active} indices. Everything
below is stated at that one index. Split the linearized space along it,
\[
   \R^{N} \;=\; Y\oplus Z,\qquad
   Y=\operatorname{span}(e_1,\dots,e_{\cJ-1}),\qquad
   Z=V_\cJ=\operatorname{span}(e_\cJ,\dots,e_N),
\]
so that $Y$ holds the $\cJ-1$ directions less stable than $\beta_\cJ$ and
$Z$ holds the rest. Write a point as $x=(y,z)$. Because $B(1)$ is a box in
the maximum norm it is a product, $B(1)=B_Y\times B_Z$ ($B_Y$ and $B_Z$ are the unit boxes of $Y$ and $Z$ in the maximum norm), with
$E_\cJ=V_\cJ\cap B(1)=\{0\}\times B_Z$, and its boundary
splits accordingly:
\begin{equation}
\label{eq:bdry_split}
   \partial B(1)\;=\;\bigl(\partial B_Y\times B_Z\bigr)\;\cup\;
                     \bigl(B_Y\times\partial B_Z\bigr).
\end{equation}
The boundary $\partial E_\cJ$ consists of the points with $y=0$, and since $0$ is
interior to $B_Y$ those lie only in the second piece:
\[
   \partial E_\cJ \;=\; E_\cJ\cap\partial B(1)\;=\;\{0\}\times\partial B_Z ,
\]
no separate symbol being needed for it: since $E_\cJ$ is taken restricted
to $B(1)$, its boundary relative to $E_\cJ$ is exactly that set. We
identify $(0,z)$ with $z$ throughout and write $\partial E_\cJ$ for either,
so $\partial E_\cJ$ is the boundary of the unit box of $Z$, of dimension
$N-\cJ$ and total area $(N-\cJ+1)2^{\,N-\cJ+1}$. Dimensions check:
$(\cJ-1)+(N-\cJ)=N-1$. Under Assumption~$\cA$ the splitting is the
hyperbolic one: $\cJ=K+1$, so $Y$ is the unstable space, $Z$ the stable
one, and locally $\{y=0\}=W^{s}(q)$ while $\{z=0\}=W^{u}(q)$.

One caution about $Y$. It carries not only the transverse coordinates but
the rates at which they are scaled, below; it is a coordinate space and not
a Euclidean one, and $|y|$ plays no role anywhere.

\medskip\noindent{\bf\BF The tube around $\partial E_\cJ$.}
The hypothesis is stated on a shrinking neighborhood of $\partial E_\cJ$, and
its shape is not a matter of taste: it must be the shape in which the entry
sets actually shrink. A trajectory entering through the face $\cJ$ and
reaching $B(\eps)$ must have $|x_{i,0}|\le\eps^{\,1+\beta_i/|\beta_\cJ|}$
for every $i<\cJ$, the deeper coordinates being unconstrained
(Eq.~\eqref{eq:core_def}). Those $\cJ-1$ exponents differ from one another,
so the entry set shrinks at a different rate in each direction. Tying them
to one parameter by $\delta:=\eps^{\,1+\beta_1/|\beta_\cJ|}$, the narrowest of
them (its exponent is the largest, and $\eps<1$), put
\begin{equation}
\label{eq:tube_def}
   Q_\delta \;:=\;\bigl\{\,y\in Y:|y_i|\le\delta^{\,\theta_i}
   \ \text{ for } i=1,\dots,\cJ-1\,\bigr\},
   \qquad
   \theta_i \;=\; \frac{1+\beta_i/|\beta_\cJ|}{1+\beta_1/|\beta_\cJ|},
\end{equation}
so $\theta_1=1\ge\theta_2\ge\cdots\ge\theta_{\cJ-1}>0$ and the half-width in
direction $i$ is $\delta^{\theta_i}=\eps^{\,1+\beta_i/|\beta_\cJ|}$, the
entry width itself. The exponents sum correctly:
$\sum_{i<\cJ}\theta_i\cdot(1+\beta_1/|\beta_\cJ|)=\Dim_\cJ=\Pmin$, so
$\operatorname{Leb}(Q_\delta)=2^{\,\cJ-1}\eps^{\Pmin}$. 
{Define the \textbf{tube} $T_\delta:=\{(y,z)\in\partial B(1):y\in Q_\delta\}$. Since $\delta<1$, $Q_\delta\subset\operatorname{int}B_Y$; so a point $(y,z)$ of $\partial B(1)$ with $y\in Q_\delta$ lies in the second piece of Eq.~\eqref{eq:bdry_split}, \ie, $z\in\partial B_Z$. Hence the tube is an exact product,
\begin{equation}
\label{eq:tube_product}
   T_\delta \;=\; Q_\delta\times\partial B_Z\;=\; Q_\delta\times\partial E_\cJ ,
\end{equation}}
uniformly across every face of $\partial B(1)$ that $\partial E_\cJ$ intersects.

Two cases are worth separating. When $\cJ-1=1$ --- one transverse
direction, which is the Lorenz case, $K=1$ and $\cJ=2$ --- we have
$\theta_1=1$ and $Q_\delta$ is an interval of half-width $\delta$, so
$T_\delta$ is an ordinary $\delta$-neighborhood in $\partial B(1)$ of
$\partial E_\cJ$, a tube of uniform width. The same holds whenever the transverse exponents are equal.
When there are several transverse directions with unequal exponents,
$Q_\delta$ is no ball of any radius: the ratio of its narrowest to its
widest half-width is $\delta^{\,1-\theta_{\cJ-1}}\to0$, so it becomes
infinitely eccentric. A hypothesis stated on round balls would then be a
hypothesis about the wrong sets. 

\medskip\noindent{\bf\BF The transverse flux.}
For a Borel set $S\subseteq\operatorname{int}B_Y$ let
\begin{equation}
\label{eq:transverse_flux}
   g(S)\;:=\;\gamma\bigl(S\times\partial E_\cJ\bigr),
\end{equation}
the flux entering with transverse coordinate in $S$, wherever along
$\partial E_\cJ$ it enters. We call $g$ the \textbf{transverse flux}. Note what is
\emph{not} assumed: $g$ integrates the $z$-coordinate out entirely, so no
hypothesis whatever is placed on how the flux is distributed along
$\partial E_\cJ$. Finally write $\delta\!\cdot\!A$ for the anisotropic dilation of a
set $A\subseteq Y$,
\[
   \delta\!\cdot\!A \;=\;
   \bigl\{\,y:\bigl(y_1/\delta^{\theta_1},\dots,
   y_{\cJ-1}/\delta^{\theta_{\cJ-1}}\bigr)\in A\,\bigr\},
   \qquad\text{so that } Q_\delta=\delta\!\cdot\!B_Y .
\]}

\begin{assumption}[${\cG}$: the transverse flux is asymptotically uniform]
\label{assum:G}\label{assum:Gshell}
Assume $\cL$, and let $\mu$, $\gamma$ be as above. {With $\cJ$,
$Q_\delta$ and $g$ as in Eqs.~\eqref{eq:tube_def}--\eqref{eq:transverse_flux},
we assume that for every box $A\subseteq B_Y$ of positive volume (a box is a product $\prod_{i<\cJ}I_i$ of intervals, each open, closed or half-open),
\begin{equation}
\label{eq:G_boxes}
   \frac{g\bigl(\delta\!\cdot\!A\bigr)}
        {\operatorname{Leb}\bigl(\delta\!\cdot\!A\bigr)}
   \;\xrightarrow[\ \delta\to0^{+}\ ]{}\;\Lambda,
\end{equation}
with one and the same $\Lambda\in(0,\infty)$ for every such $A$.}
\end{assumption}

{Equivalently: under the anisotropic rescaling, $g$ looks more and
more like $\Lambda$ times Lebesgue measure on $Y$. The measure $g$ itself is
not assumed absolutely continuous, \ie, given by a density. It may well be: $g$ is a marginal of $\gamma$ on $Y$ (the image of $\gamma$ under the projection $(y,z)\mapsto y$), a line when $K=1$, and Fig.~\ref{fig:poincare_cdf} shows a smooth
cumulative with positive slope at the origin, which is what an absolutely
continuous $g$ looks like. What is \emph{not} absolutely continuous is
$\gamma$ itself: Fig.~\ref{fig:lorenz-poincare} shows it concentrated near two thin curves. That $\gamma$ is singular can be proved. A flow whose vector field has constant divergence $c$ multiplies volumes by $e^{ct}$ in time $t$ (Liouville's formula); for the Lorenz system $c=-10-1-\tfrac83=-\tfrac{41}3$. The attractor $X$ is invariant and bounded, so $\mathrm{vol}(X)=e^{ct}\,\mathrm{vol}(X)$ for all $t$, and $\mathrm{vol}(X)=0$. Let $S:=X\cap\partial_{\rm in}B(1)$ and let $T$ be as in Eq.~\eqref{eq:flux_measure}. The set $\pi([-T,0],S)$ lies in $X$, so it has volume $0$, also in the linearized coordinates. The flow crosses each face of $\partial_{\rm in}B(1)$ at the nonzero normal speed $|\beta_j|$, so the volume of $\pi([-T,0],S)$ is at least a positive constant times the area of $S$; hence $\area(S)=0$. Finally $\gamma(\partial_{\rm in}B(1)\setminus S)=0$, because the set $\pi([-T,0],S')$ over a set $S'$ disjoint from $X$ is disjoint from $X$, and $\mu$ is carried by $X$. So $\gamma$ is carried by $S$, a set of zero area. Assumption~$\cG$ asks less than
a density in any case --- absolute continuity of $g$ would give a density
almost everywhere, whereas Eq.~\eqref{eq:G_boxes} asks for the limiting
ratio at one place, $\partial E_\cJ$. Taking $A=B_Y$ recovers the ratio there,
\[
   \mathrm{rat}(\delta)\;:=\;
   \frac{\gamma\bigl(T_\delta\bigr)}{\area\bigl(T_\delta\bigr)}
   \;\longrightarrow\;\frac{\Lambda}{|\partial E_\cJ|},
\]
by Eq.~\eqref{eq:tube_product}; here $|\partial E_\cJ|=(N-\cJ+1)2^{\,N-\cJ+1}$ is the total area of $\partial E_\cJ$, so that $\area(T_\delta)=\Leb(Q_\delta)\,|\partial E_\cJ|$. That special case is all the
pointwise-dimension results at $q$ consume. Under $\cA$ $\Lambda$ is related to
the constant $\lambda$ of Eq.~\eqref{eq:G_1active} by
$\lambda=\Lambda/2^{\,N-K}$; for the Lorenz origin, $\lambda=\Lambda/4$. The other choices of $A$ are
used only in ``The unstable manifold of $q$'' in Section~\ref{sec:theorem}, where a half of $B_Y$ gives the
limit on one side of $\partial E_\cJ$.}

{Two words of warning about how to read Assumption~$\cG$. First, the ratio is of
two quantities that both tend to zero, and it is the ratio alone that is
assumed to converge. Assumption~$\cG$ does \emph{not} say that $\gamma$ has
a density with respect to area, and for the Lorenz system it does not:
Fig.~\ref{fig:lorenz-poincare} shows the Poincar\'e crossings concentrated near two thin curves, and $\gamma$ is carried by a set of zero area (as shown just above, since the flow contracts volume), so no such density exists. What the boxes $\delta\!\cdot\!A$ of
Eq.~\eqref{eq:G_boxes} do is shrink in the transverse directions only,
leaving the position along $\partial E_\cJ$ unconstrained, so that both
numerator and denominator vanish at the same rate, and the quotient can converge although $\gamma$ is singular
throughout. Second, the convergence of a ratio, not of a density, is why the evidence from simulations is presented as a
cumulative distribution (Fig.~\ref{fig:poincare_cdf}) rather than as a
histogram: the cumulative is the object the hypothesis is about, and a
histogram of a singular measure has no limiting density as its bins shrink. The two figures are a
pair --- the first shows why no density exists, the second that the
cumulative behaves as though one did.}

The face-by-face ratios below are taken on the entry sets
$S_J(\eps)$ of Eq.~\eqref{eq:core_def}, rather than on the arrival sets, for the following reason. The arrival set $\Shat(\eps)$ contains,
besides its entry set, a sliver of points that start on one face and arrive
through another, and the sliver can have the larger area (Lemma~\ref{lem:areas_linear}):
$\area(\Shat(\eps)) \mathrel{\SIM} \eps^{\min\{\Dim_j:\ j>K\}}$, which for the Lorenz
exponents is $\eps^{\Dim_3}$ and not $\eps^{\Dim_{K+1}}$. A density taken against
that inflated area would be zero, so the sliver has to go. The
entry set removes it exactly, and has the exact area $2^N\eps^{\Dim_J}$ in every
dimension.

One limitation should be stated rather than left implicit. The entry sets do not
cover $\Up(\eps)$: a point that starts on face $j$ and arrives through face
$i\ne j$ belongs to no entry set. When more than one exponent is active such a
sliver can carry flux that no ratio taken on an entry set accounts for, and
a hypothesis stated face by face on the entry sets would then be about the
entry sets alone rather than about all of the flux --- the reason Theorem~\ref{thm:several} needs the further hypothesis $\cG^{\rm UpBnd}$. Under $\cA$ the
difficulty is absent: every sliver lies on a passive face and carries no
flux at all, by the convention of Section~\ref{subsec:linearization}.

\begin{defn}[The constant $\lambda$: the 1-active form of $\cG$]
\label{assum:G1}
Assume $\cL$, $\cA$ and $\cG$, and let $\mu$, $\gamma$ be as above. Then the limit
\begin{equation}
\label{eq:G_1active}
\lambda \;:=\; \lim_{\eps\to0}
\frac{\gamma\bigl(S_{K+1}(\eps)\bigr)}{\area\bigl(S_{K+1}(\eps)\bigr)}
\;=\; \lim_{\eps\to0}
\frac{\gamma\bigl(S_{K+1}(\eps)\bigr)}{2^{N}\eps^{\Dim_{K+1}}}
\end{equation}
exists and satisfies $0<\lambda<\infty$, by
Proposition~\ref{prop:G_from_rat}. We write $\cGone$ for this statement.
\end{defn}

{$\cGone$ is a consequence of $\cG$, not an additional hypothesis,
with $\lambda=\Lambda/2^{\,N-K}$. It is named because the results below are
easier to read in terms of a ratio on one face than in terms of the boxes of
Eq.~\eqref{eq:G_boxes}.}

{\begin{proposition}[$\cGone$ follows from $\cG$ under $\cA$]
\label{prop:G_from_rat}
Assume $\cL$ with $K$ unstable and distinct real exponents, $\cA$, and
$\cG$. Under $\cA$ the only active index is $K+1$, so $\cJ=K+1$ and $Y$ is
the $K$-dimensional unstable space. Tie $\delta$ to $\eps$ by
\begin{equation}
\label{eq:delta_eps}
   \delta \;=\; \eps^{\,1+\beta_1/|\beta_{K+1}|},
   \qquad\text{so that } \delta^{\theta_i}=\eps^{\,1+\beta_i/|\beta_{K+1}|}.
\end{equation}
Then $\gamma\bigl(S_{K+1}(\eps)\bigr)/g(Q_\delta)\to1$ as $\eps\to0$, and
the limit in Eq.~\eqref{eq:G_1active} exists and equals
\begin{equation}
\label{eq:lambda_bridge}
   \lambda \;=\; \frac{\Lambda}{2^{\,N-K}} .
\end{equation}
Hence $\cGone$ is not an additional hypothesis: it is $\cG$ rewritten on one
face.
\end{proposition}

\noindent\emph{Proof.}
By Eq.~\eqref{eq:tube_product} and the definition of $g$,
$g(Q_\delta)=\gamma(T_\delta)$, and $T_\delta$ is the part of $\partial B(1)$
on which $|x_i|\le\eps^{1+\beta_i/|\beta_{K+1}|}$ for every $i\le K$. On the
two active faces $|x_{K+1}|=1$ this inequality is the condition that the unstable
coordinates are still at most $\eps$ when $|x_{K+1}|$ reaches $\eps$, the
deeper coordinates being smaller by then; so the part of $T_\delta$ on the
active faces is the entry set $S_{K+1}(\eps)$ of Eq.~\eqref{eq:core_def}, apart
from the points where some $|x_i|$, $i\le K$, equals its bound; their trajectories touch $B(\eps)$ without entering its interior, so they are not in $S_{K+1}(\eps)$. The rest of $T_\delta$ lies on the passive faces $|x_j|=1$,
$j>K+1$, where $\gamma$ vanishes by the convention
\eqref{eq:box_convention}. Hence
\[
   g\bigl(\operatorname{int}Q_\delta\bigr)\;\le\;
   \gamma\bigl(S_{K+1}(\eps)\bigr)\;\le\; g(Q_\delta).
\]
Next, $Q_\delta=\delta\!\cdot\!B_Y$ and
$\Leb(Q_\delta)=\prod_{i\le K}2\delta^{\theta_i}=2^{K}\eps^{\Dim_{K+1}}$, since
$\Dim_{K+1}=K+\sum_{i\le K}\beta_i/|\beta_{K+1}|$. Eq.~\eqref{eq:G_boxes} with
$A=B_Y$ gives $g(Q_\delta)/(2^K\eps^{\Dim_{K+1}})\to\Lambda$, and the same
holds with $\operatorname{int}Q_\delta$ in place of $Q_\delta$. Indeed, for $0<c<1$ we have $Q_{c\delta}\subset\operatorname{int}Q_\delta\subset Q_\delta$ and $\Leb(Q_{c\delta})=c^{\,\theta_1+\cdots+\theta_K}\Leb(Q_\delta)$. So $\liminf_{\delta\to0}g(\operatorname{int}Q_\delta)/\Leb(Q_\delta)\ge c^{\,\theta_1+\cdots+\theta_K}\Lambda$ for every $c<1$, hence $\ge\Lambda$; and the $\limsup$ is at most $\Lambda$ because $g(\operatorname{int}Q_\delta)\le g(Q_\delta)$. Dividing by $2^{N-K}$ and
using $\area(S_{K+1}(\eps))=2^N\eps^{\Dim_{K+1}}$ from
Lemma~\ref{lem:core_areas} gives Eq.~\eqref{eq:lambda_bridge}.
\hfill$\square$

\medskip
For Lorenz, $N=3$ and $K=1$, so $\lambda=\Lambda/4$.}

\begin{rem}[Reading $\cGone$, and how it relates to $\cG$]
\label{rem:G_1active}
$\cGone$ is $\cG$ read on one face: under $\cA$ the index $K+1$ is the only active one, and by Proposition~\ref{prop:G_from_rat} the case $A=B_Y$ of $\cG$ becomes Eq.~\eqref{eq:G_1active}. In words, the flux received by the shrinking entry set on the weak stable face is asymptotically proportional to its area. The entry set cannot be replaced by the whole arrival set $\Shat(\eps)$: the sliver of $\Shat(\eps)$ has the area of the deeper exponent whether or not that exponent is active. For the Lorenz exponents the area of $\Shat(\eps)$ is of order $\eps^{\Dim_3}$ with $\Dim_3\approx2.401$, while its flux is of order $\eps^{\Dim_2}$ with $\Dim_2\approx5.435$, so the ratio would tend to $0$.

\end{rem}

A stable direction either does or does not intersect the attractor away from
$q$, so there is no third, intermediate case: each $\beta_j$ with $j>K+1$
is active or passive, and $\cA$ says they are all passive.

\begin{rem}[the limit, and whether inequalities would do]
\label{rem:G_limit_vs_bounds}
Every result below that asserts only an $\eps$-exponent also holds when the limit in $\cG$ is replaced by two-sided bounds: the $\liminf$ and the $\limsup$ of the same ratios lie between two positive constants. Only the sharp constants need the limit: Eq.~\eqref{eq:frequency_sharp}, the constant in the proof of Theorem~\ref{thm:wu_pwd}, and the transit-time limit of Proposition~\ref{thm:transit_shell}. At the Lorenz origin Appendix~\ref{app:G} proves the limit itself (Theorem~\ref{thm:G:lorenz-G}).
\end{rem}

In words, $\cG$ says at $q$ the following: the flux that the shrinking
entry set $S_{K+1}(\eps)$ receives is asymptotically proportional to its area
(Proposition~\ref{prop:G_from_rat}), with a finite, nonzero constant of
proportionality --- the behavior seen in the simulations of
Fig.~\ref{fig:poincare_cdf}.

For the standard Lorenz system, Assumption~$\cA$ is a theorem:
Proposition~\ref{prop:lorenz_passive}, stated with
Corollary~\ref{cor:lorenz} below. The
geometry is
displayed in Fig.~\ref{fig:lorenz-4}, where the attractor and $W^{ss}(O)$
intersect orthogonally at $O$ and the backward escape of $W^{ss}(O)$ from the
trapping region is plotted. For a general system it remains a hypothesis,
and Remark~\ref{rem:passive_justification} explains why the alternative
should not be expected to occur robustly --- that argument is a heuristic
and is not offered as a proof.
Everything in this paper that depends on $\cA$ says so in its hypotheses.
What does \emph{not} depend on Assumption~$\cA$ is Theorem~\ref{thm:general} itself, which this paper proves for flows with real, distinct exponents (Theorem~\ref{thm:several}): the pointwise
dimension is the minimum of the candidate dimensions over the active exponents
whether or not the $\beta_j$ with $j>K+1$ happen to be among
them. Assumption~$\cA$ is
what converts that statement into the value $5.435$ for the
Lorenz origin, and it is also what lets the proofs here work with a single
active face. Section~\ref{sec:several} treats the case of several active exponents.

Under $\cA$, $J=K+1$ is the only active index, and the results
at $q$ use $\cG$ only through its consequence $\cGone$, $0<\lambda<\infty$. No part of the arrival sets has to be removed anywhere in the main text: the
entry set $S_{K+1}(\eps)$ contains no sliver.

{
\begin{rem}[Why a flow should be expected to have a passive
exponent; a heuristic]
\label{rem:passive_justification}
 For the classical Lorenz parameters passivity of $\beta_3$ is proved (Proposition~\ref{prop:lorenz_passive}). For a general flow, suppose that the strongest exponent $\beta_N$ is active. Then the attractor contains a point $p\ne q$ of the curve $E_N$. The attractor and $E_N$ are both invariant, so the whole trajectory through $p$ lies in both; and since $E_N\setminus\{q\}$ consists of two trajectories, a whole half of $E_N$ lies in the attractor. We do not expect so degenerate a configuration to occur robustly. The argument is for flows (for a map the orbit of $p$ is a discrete set) and for $\beta_N$ only (for $i<N$ the set $E_i$ has dimension $N-i+1>1$). At the Lorenz origin $N=3$ and $K=1$, so passivity of $\beta_N$ is Assumption~$\cA$; for $N>3$, $\cA$ also asks for passivity of $\beta_{K+2},\dots,\beta_{N-1}$, and we adopt it as a hypothesis. The argument is a heuristic and proves nothing; Theorem~\ref{thm:several} covers the active case.
\end{rem}
}

\noindent

{}

{The limit in Eq.~\eqref{eq:G_boxes} is a derivative of $g$ at the single point $y=0$, taken along
the boxes $\delta\!\cdot\!A$. The \emph{strict positivity} of the limit is the substantive condition and cannot be proved in general. The transverse flux $g$ may well be absolutely continuous,
since $g$ integrates $\gamma$ along $\partial E_\cJ$, and the projection of a singular
measure onto fewer coordinates is often absolutely continuous; for the solenoid of
Section~\ref{sec:solenoid} the flux $g$ is absolutely continuous near $y=0$ (Proposition~\ref{prop:solenoid_hyp}). } 
The Conjecture below expresses our expectation --- a hope, not an
assertion --- that ${\cG}$ holds for a prevalent set of systems.

\begin{rem}[Passive directions: $\gamma$ vanishes near $E_J$]
\label{rem:passive_vanishes}
Assumption~${\cG}$ constrains only the active faces.
The passive faces need no assumption, because passivity already
forces $\gamma$ to vanish there.
If $\beta_J$ is passive, then so is every $\beta_j$ with $j>J$ (generic ordering stated after Definition~\ref{defn:active_passive}), so the closed subspace $E_J$
intersects the attractor only at $q$.
Since the attractor is compact and $E_J$ is closed, there is a
neighborhood $U$ on $\partial B(1)$ of $\partial E_J$
(in the Lorenz case, $J=3=N$, this boundary is the pair of points
$(0,0,\pm1)$) that contains no attractor
points at all: otherwise a sequence of attractor
points approaching $E_J$ would have, by compactness, a limit point
in $E_J$ distinct from $q$, contradicting passivity.

{Under $\cA$ more is true, and it is worth building into the setup
rather than recovering each time it is needed. Assumption~$\cL$ fixes a
maximal neighborhood on which the system is linear; $B(1)$ is any box inside
it, and shrinking $B(1)$ radially keeps it there. We shrink once, at the
outset, and may therefore assume
\begin{equation}
\label{eq:gamma_active_faces}
   \operatorname{supp}\gamma \;\subseteq\; \{\,|x_\cJ|=1\,\},
\end{equation}
\ie, $\gamma$ is carried on the active faces alone.

The proof is in the paragraph that begins `To see that a single radius serves', below. The idea is that the passive coordinates of an approaching trajectory die
away faster than the active one. Under $\cA$ every point of the attractor
that approaches $q$ does so at the exponential rate $\beta_\cJ$: approach at any deeper
rate would place the point in some $E_j$ with $j>\cJ$, which passivity
forbids. So along such a trajectory $|x_j(t)|/|x_\cJ(t)|\to0$ for every
$j>\cJ$, and the active coordinate eventually dominates. This suggests that, once $B(1)$ is
small enough, the attractor intersects $\partial B(1)$ only where
$|x_\cJ|$ is the largest coordinate --- on the active faces. Since $\gamma$
is induced by $\mu$ and $\mu$ lives on the attractor, $\gamma$ vanishes
elsewhere.

The consequences are listed after
Eq.~\eqref{eq:box_convention}.}

{To see that a single radius serves, note first that one
neighborhood suffices for all the passive directions at once: the
subspaces are nested, $E_N\subset\cdots\subset E_{\cJ+1}$, so a
neighborhood of $\partial E_{\cJ+1}$ contains the deeper boundaries too. Let
$U\subseteq\partial B(1)$ be such a neighborhood, with $\gamma(U)=0$: the set $\pi([-T,0],U)$ of Eq.~\eqref{eq:flux_measure} contains no point of $X$, because $X$ is invariant and $U\cap X=\emptyset$, and $\mu$ is carried by $X$. Then
\[
   \operatorname{supp}\gamma\;\subseteq\;\partial B(1)\setminus U ,
\]
a compact set bounded away from $\partial E_{\cJ+1}$: there is $d>0$ with
$\max_{i\le\cJ}|x_i|\ge d$ at every point of it, since $E_{\cJ+1}$ is
where all of $x_1,\dots,x_\cJ$ vanish.

Now take a point $x^0$ of that set whose trajectory reaches $B(\eta)$
without first leaving $B(1)$. Its unstable coordinates must be small:
it starts on a stable face, where $|x^0_j|=1$ for some $j>K$, so it needs a
time $t\ge\log(1/\eta)/|\beta_j|\ge\log(1/\eta)/|\beta_N|$ to reach
$B(\eta)$, and $|x^0_i|e^{\beta_it}\le\eta$ then gives
$|x^0_i|\le\eta^{\,1+\beta_i/|\beta_N|}$ for $i\le K$; so once
$\eta$ is small enough they are all below $d$, and the bound
$\max_{i\le\cJ}|x^0_i|\ge d$ must be met by the active coordinate itself:
$|x^0_\cJ|\ge d$. For the passive ones $|x^0_j|\le1$ trivially. Hence for
every $j>\cJ$ and every such starting point,
\[
   \frac{|x_j(t)|}{|x_\cJ(t)|}
   \;=\;\frac{|x^0_j|}{|x^0_\cJ|}\,e^{(\beta_j-\beta_\cJ)t}
   \;\le\;\frac{1}{d}\,e^{(\beta_j-\beta_\cJ)t}
   \;\xrightarrow[\ t\to\infty\ ]{}\;0 ,
\]
and the bound on the right does not depend on $x^0$. This uniform bound is what compactness buys: one time $T$ makes the ratio less than $1$ for every
trajectory at once. Choosing $\eta\le d\,e^{\beta_\cJ T}$, so that $|x_\cJ(t)|\ge d\,e^{\beta_\cJ t}>\eta$ for $t<T$, every trajectory
entering $B(\eta)$ does so with $|x_\cJ|$ the largest coordinate, which is
to say through an active face.}

Now let $p$ be a point of $X$ on $\partial_{\rm in}B(\eta)$. Followed backward in time inside $B(1)$, its stable coordinates grow and its unstable ones shrink, so its trajectory comes from a point $x^0$ of $\partial_{\rm in}B(1)$. Since $X$ is invariant, $x^0\in X$, so $x^0\notin U$; and $p$ is the point at which the trajectory of $x^0$ enters $B(\eta)$. By the above, $|p_\cJ|=\eta$ and $|p_j|\le\theta\eta$ for every $j>\cJ$, where $\theta:=\max_{j>\cJ}d^{-1}e^{(\beta_j-\beta_\cJ)T}<1$. Renaming $B(\eta)$ as $B(1)$ gives Eq.~\eqref{eq:box_convention}: $X\cap\partial_{\rm in}B(1)$ lies in the active faces, at distance at least $1-\theta$ from the passive faces.

The flux measure $\gamma$ is induced from the physical measure
$\mu$, which is supported on the attractor, so $\gamma(U) = 0$.
As $\eps\to0$ the set $S_J(\eps)$ shrinks into $U$, giving
$\gamma(S_J(\eps)) = 0$ for all sufficiently small $\eps$.
Thus a passive face contributes nothing, and the only genuine
assumption is {the positivity of the single constant $\Lambda$ at
$\partial E_\cJ$.}
\end{rem}

\begin{rem}[The Lorenz geometry]
\label{rem:G_3D}
For $K=1$, $N=3$ there are two stable faces, with centers
$c_2 = (0,\pm1,0)$ (the V-Face, weak stable) and $c_3 = (0,0,\pm1)$ (the
W-Face, strong stable). The V-Face is always active, and $\cG$ is
imposed there ($\cJ=2$). At the Lorenz origin the W-Face is passive
(Proposition~\ref{prop:lorenz_passive}), so $\cA$ holds with $K+1=2$ and
Eq.~\eqref{eq:G_1active} reads
$\lambda = \lim \gamma(S_2(\eps))/8\eps^{\Dim_2}$.
\end{rem}

\begin{theorem}[PWD of a hyperbolic steady state or fixed point]
\label{thm:general}
Let $q$ be a hyperbolic saddle steady state or fixed point of a
flow or map with $K$ unstable directions, $1\le K<N$, with
$DF(q)$ diagonalizable over the complex numbers and smoothly linearizable
near $q$, and satisfying Assumption~$\cG$ and, if more than one exponent is active, the upper bound
$\cG^{\rm UpBnd}$ (Assumption~\ref{assum:GUp}) at each active exponent.
Then
\begin{equation}
\label{eq:PWD_choosing_J}
\mu\bigl(B(\eps)\bigr) \mathrel{\SIM} \eps^{\Dim_J},
\qquad\text{where}\qquad
\Dim_J \;=\; \min_{{\mathrm{active}}\ i}\;
\Bigl[(i-1) + \frac{\beta_1 + \cdots + \beta_{i-1}}{|\beta_i|}\Bigr]
= \Pmin
\end{equation}
\end{theorem}

{This paper proves the theorem for flows with real, distinct exponents: with several active exponents in Theorem~\ref{thm:several}, and with one active exponent, where $\cG^{\rm UpBnd}$ is not needed, in Corollary~\ref{cor:1active}.} Assumption~$\cG^{\rm UpBnd}$ asks, for each active exponent, that the transverse flux of each small centered box be at most a constant times its Lebesgue measure. When the exponents are not real and distinct, $\cG$ and the candidate dimensions are meant as stated there, with equal exponents grouped into one rate level.

\bigskip
Hence $\PWD(q)=\Dim_J= \Pmin$.
Notice that if $\beta_1 + \cdots + \beta_M > 0$, then $J = M$, the last active index.  

\noindent
{The entry sets whose areas the proofs use are made
explicit in Eq.~\eqref{eq:S2_shape_area},
Section~\ref{sec:derivation},
and Appendix~\ref{app:areas}.}

\begin{proof}[Proof for flows with real, distinct exponents]
{{The statement is Theorem~\ref{thm:several}, proved in Section~\ref{sec:several}. When exactly one exponent is active (Assumption~$\cA$), Corollary~\ref{cor:1active} is the statement; its proof is the chain assembled in Corollary~\ref{cor:PWD_shell}.}
By Proposition~\ref{prop:ordering},
$\Pmin = \Dim_J$ with $J$ the index named in that proposition.}
\end{proof}

\medskip\noindent{\bf\BF Scope of the statement, and of the proof.}
Theorem~\ref{thm:general} is stated in full generality; this paper proves it for flows with real, distinct exponents, in any dimension and with any number of active exponents (Theorem~\ref{thm:several} and Corollary~\ref{cor:1active}). Theorem~\ref{thm:gen} in Appendix~\ref{app:general} proves the rest: maps, complex and repeated exponents (equal exponents are grouped into one rate level).

\begin{corollary}[Special case of Theorem~\ref{thm:general}: one active exponent]
\label{cor:1active}
Let $q$ be a hyperbolic saddle steady state of a flow on
$\mathbb{R}^N$ with $K$ unstable directions, $1 \le K < N$, and exponents
$\beta_1 > \cdots > \beta_K > 0 > \beta_{K+1} > \cdots > \beta_N$ distinct
and real. Assume $\cL$, ${\cA}$ and ${\cG}$
(Assumptions~\ref{assum:L}, \ref{assum:A} and~\ref{assum:G}). Then
\begin{equation}
\label{eq:PWD_1active}
\PWD(q) \;=\; \Pmin \;=\; \Dim_{K+1}
\;=\; K + \frac{\beta_1+\cdots+\beta_K}{|\beta_{K+1}|}.
\end{equation}
\end{corollary}

\begin{proof}

{The proof is completed in Section~\ref{sec:conditional} (Corollary~\ref{cor:PWD_shell}); here is the chain. (1)~By the flux--transit identity (Lemma~\ref{lem:flux_residence}), $\mu(B(\eps))=\int T_\eps\,d\gamma$, where $T_\eps(x_0)$ is the time that the trajectory entering $B(1)$ at $x_0$ spends in $B(\eps)$. (2)~$T_\eps>0$ exactly on the up-stream set $\Up(\eps)$ (Definition~\ref{def:Up}). So with $\Gamma_\eps:=\gamma(\Up(\eps))$ and $\cT(\eps)$ the $\gamma$-average of $T_\eps$ over $\Up(\eps)$ (Eq.~\eqref{eq:conditional_avg}), $\mu(B(\eps))=\Gamma_\eps\,\cT(\eps)$. (3)~Under $\cA$, $\gamma$ is carried by the active faces (Eq.~\eqref{eq:box_convention}), so $\Gamma_\eps=\gamma(S_{K+1}(\eps))$; then $\cG$, in the form $\cGone$ that it takes on one face (Proposition~\ref{prop:G_from_rat}), and the area of the entry set (Lemma~\ref{lem:core_areas}, Eq.~\eqref{eq:area_active_face}) give $\Gamma_\eps\mathrel{\SIM}\eps^{\Dim_{K+1}}$ (Corollary~\ref{thm:frequency}). (4)~$\cT(\eps)$ stays between two positive constants (Theorem~\ref{thm:avg_transit_nd}). Hence $\log\mu(B(\eps))/\log\eps\to \Dim_{K+1}$. Under $\cA$ the only active index is $K+1$, so $\Pmin=\Dim_{K+1}$, which is the displayed expression by the definition of $\Dim_i$.}
\end{proof}

\medskip\noindent
Two special cases are worth naming. When $N = K+1$ there are no stable
directions beyond $\beta_{K+1}$ at all, $\cA$ is automatic once $\beta_{K+1}$ is active, and
Eq.~\eqref{eq:PWD_1active} holds under $\cL$ and $\cG$ alone. When $K=1$
and $N=3$ it reads $\PWD(q) = 1 + \beta_1/|\beta_2|$, which is the case we
carry through the paper and apply to the Lorenz origin in
Corollary~\ref{cor:lorenz}.

\medskip\noindent
$\cA$ appears here because it makes $\cG^{\rm UpBnd}$ unnecessary: the frequency
result, Corollary~\ref{thm:frequency} below, uses
$\Gamma_\eps=\gamma(S_{K+1}(\eps))$, and passivity of the exponents
$\beta_j$, $j>K+1$, is what makes that one entry set carry all the flux.
With such an exponent active, the flux arriving through the other active
faces, slivers included, must be controlled as well; that case is Theorem~\ref{thm:several}, which uses $\cG^{\rm UpBnd}$ for that purpose.

\begin{corollary}[The classical Lorenz system]
\label{cor:lorenz}
Let $O$ be the origin of the Lorenz system at the classical parameter
values $\sigma=10$, $\rho=28$, $b=8/3$, with $\mu$ the physical measure on
the Lorenz attractor, so that
\[
\beta_1 = \tfrac12\bigl(-11+\sqrt{1201}\bigr) \approx 11.8277,
\quad \beta_2 = -\tfrac83, \quad
\beta_3 = \tfrac12\bigl(-11-\sqrt{1201}\bigr) \approx -22.8277 .
\]
Then
\[
\PWD(O) \;=\; \Dim_2 \;=\; 1 + \frac{\beta_1}{|\beta_2|}
\;\approx\; 5.435 .
\]
\end{corollary}

\begin{proof}
All the hypotheses of Corollary~\ref{cor:1active} hold.
Assumption~$\cG$ holds at $O$ by Theorem~\ref{thm:G:lorenz-G} of Appendix~\ref{app:G}. The eigenvalues are real, distinct and
ordered $\beta_1>0>\beta_2>\beta_3$, and $\cL$ holds at $O$ by
Remark~\ref{rem:L_lorenz} below. The exponent $\beta_2$ is
the only active one: $\beta_3$ is passive by
Proposition~\ref{prop:lorenz_passive} below, so ${\cA}$ holds at $O$. Hence
Corollary~\ref{cor:1active} applies, with $\Pmin = \Dim_{K+1} = \Dim_2$
since $K=1$ here.
\end{proof}

\begin{figure}[!tbp]
\centering
{\setlength{\unitlength}{\columnwidth}%
\begin{picture}(1,0.6212)%
\put(0,0){\includegraphics[width=\columnwidth]{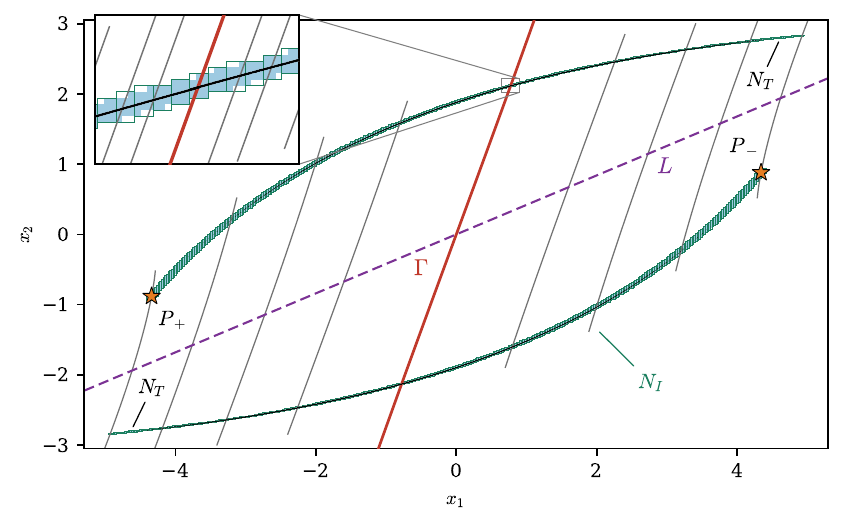}}%
\put(0.4902,0.2940){\textcolor{white}{\rule{0.0172\unitlength}{0.0213\unitlength}}}%
\put(0.4988,0.3047){\makebox(0,0){\textcolor[RGB]{192,57,43}{\resizebox{!}{0.0178\unitlength}{$\mathcal{H}$}}}}%
\end{picture}}
\caption[The section $\Sigma$ in Tucker's coordinates]{{\bf\BF The section $\Sigma$ in Tucker's coordinates
$(x_1,x_2)$, as in Fig.~\ref{fig:sigma3d}.} Blue: Tucker's trapping region
$N_T$, the $7259$ squares of side $1/128$ of his data file~\cite{TuckerData} and
their images under $S(x_1,x_2)=(-x_1,-x_2)$; it consists of two thin curved
strips, the two components of $N_T$. Green outlines: the $800$ rectangles of
Immler's trapping region $N_I$, his $400$~\cite{ImmlerData} and their images
under $S$. Black: $50{,}000$ crossings of
$\Sigma$ by one long orbit, an approximation of the set where the attractor crosses $\Sigma$. Red: $\mathcal{H}$,
the curve where $W^{s}(O)$ crosses $\Sigma$, computed as the curve across which the next crossing jumps from one strip to
the other. Gray: some stable leaves of the return map $R$ and their images under $S$,
computed as integral curves of the most contracted direction of $DR$; each
crosses both strips. Dashed: a line $L$, $x_2=0.42\,x_1$, which cuts through all of the
stable leaves; Fig.~\ref{fig:G:f}(b) labels each leaf by the value of $x_1$ where it intersects $L$.
Stars: $P_\pm$, the first crossings of $\Sigma$ by the two branches of $W^{u}(O)$. Inset: the neighborhood of the point
where $\mathcal{H}$ crosses the upper strip, with the squares, rectangles and leaves there.
Apart from the squares and rectangles, which are Tucker's and Immler's data, everything in this
figure is an ordinary computation, not a rigorous one.}
\label{fig:G:sigma}
\par
\end{figure}

\begin{figure}[!tbp]
\centering
\includegraphics[width=\textwidth]{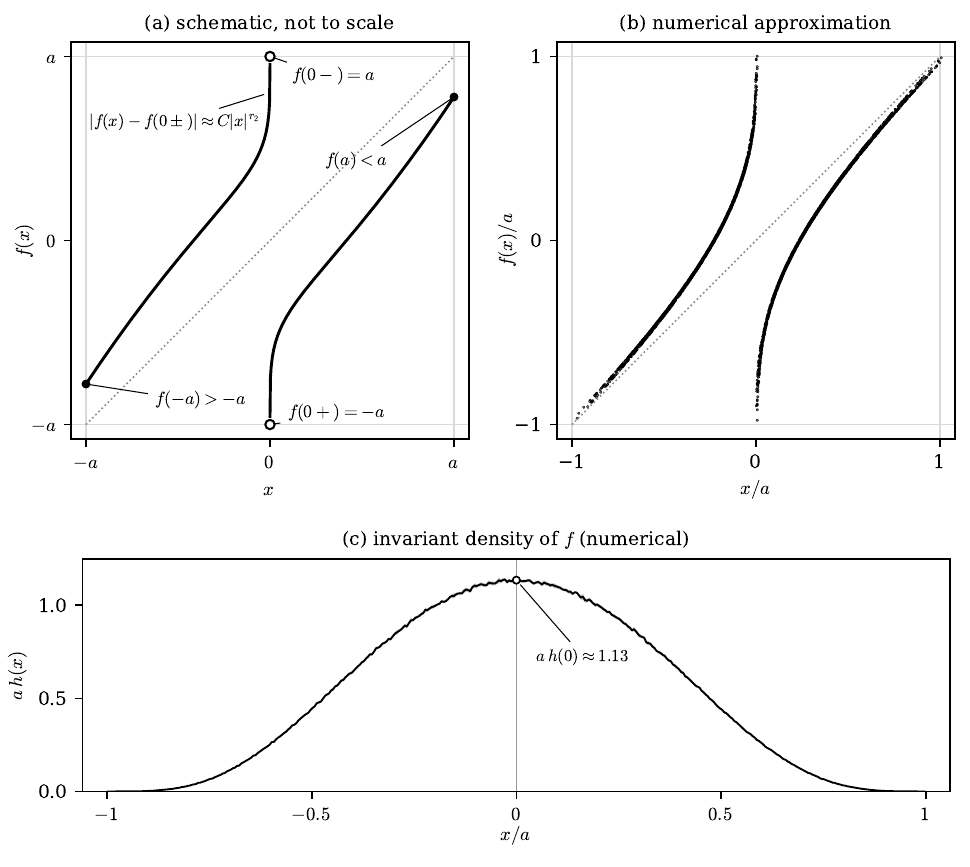}
\caption[Tucker's interval map $f$]{{\bf\BF Tucker's interval map $f$ on $I=[-a,a]$.} \panel{a} A schematic, drawn
after the computation in (b) but not to scale. $f$ is increasing on $[-a,0)$
and on $(0,a]$, and $C^{1+\alpha}$ there with $f'$ bounded away from $0$; it is
eventually expanding and locally eventually onto~\cite{tucker2002focm}. It has no value
at $0$: $f(0-)=a$ and $f(0+)=-a$ are one-sided limits (open circles). Near
$0$, $|f(x)-f(0\pm)|$ is of order $|x|^{r_2}$, $r_2=|\beta_2|/\beta_1\approx
0.2255$, so $f'(x)\to\infty$ as $x\to0$.  \panel{b} An approximation from $3{,}949$ successive
crossings of $\Sigma$ by one orbit, plotted as the leaf coordinate of each
crossing against the leaf coordinate of the next. \protect{} The leaf coordinate of a point is the value of $x_1$
where its stable leaf, followed along the most-contracted
direction of $DR$, intersects the line $x_2=0.42\,x_1$ (the line $L$ of Fig.~\ref{fig:G:sigma}); it is divided by its value
$a\approx4.62$ at $P_\pm$. Two points, one in each strip of $N_T$, have the same
coordinate exactly when they lie on one stable leaf.  Crossings near the ends $\pm a$ of $I$ are very rare: those beyond
$\pm f(a)$ come only from orbits that pass very close to $O$.  The dots at $x=\pm a$ are $f(\pm a)\approx\pm0.99a$, from
the second crossing of $W^{u}(O)$. This computation is not validated. At $\rho\approx24.06$ the
corresponding map has $f(a)=a$, and each branch of $W^{u}(O)$ tends to a periodic orbit
that loops once around one of the steady states $C_\pm$~\cite{yorkeyorke1979}. \panel{c} The invariant density $h$ of $f$, estimated as a histogram, with $400$ bins, of the leaf coordinates of
$10^{7}$ successive crossings of $\Sigma$ by one orbit; the coordinate is the leaf coordinate of (b). Plotted is $a\,h(x)$ against $x/a$, so that the area under the curve is $1$.
The gray band, barely wider than the curve, is two standard errors either way, from ten parts of the run. In the computation $h$ is continuous, tends to $0$ at the ends $\pm a$ of $I$, and is positive at $0$, as Lemma~\ref{lem:G:cont} proves for the interval map of Appendix~\ref{app:G}: $a\,h(0)\approx1.13$.  Like (b), this computation is not validated.}
\label{fig:G:f}
\end{figure}

{\subsection*{Tucker's interval map}
\label{subsec:lorenz_f}

In a section, the Lorenz attractor looks two-dimensional, but its long-run
behavior is governed by a map of an interval, and that map is what makes $\cG$
hold at the origin. Tucker's section $\Sigma$ (Fig.~\ref{fig:sigma3d}) is the
square $|x_1|,|x_2|\le6$ of the plane $\zz=27$, in his coordinates $(x_1,x_2)$,
and $R$ is the return map, which takes each downward crossing of $\Sigma$ to
the next. The attractor crosses $\Sigma$ downward in two thin curved strips
(Fig.~\ref{fig:G:sigma}).
The present subsection explains the idea and shows what our simulations give for Tucker's section. The proof of $\cG$ is in Appendix~\ref{app:G}. It follows the same idea, for a different section, and uses nothing from this subsection.

\emph{Stable leaves.} The stable manifold of a point of the flow is a surface:
the points whose trajectories approach its trajectory. That surface cuts
$\Sigma$ in many curves. The curve through a point $p$ is the stable leaf of
$p$~\cite{tucker2002focm,AraujoMelbourne2017}. Points of one leaf have the
same future: the distance between their images under $R^n$ tends to $0$. $R$
maps each leaf into a leaf~\cite{tucker2002focm}. Different curves of one
surface can also have the same future: $R$ maps some pairs of leaves, one on
each side of $\mathcal{H}$, into one leaf, which is why $f$ below is two-to-one. The leaves are nearly straight, and each crosses both strips
(Fig.~\ref{fig:G:sigma}, gray). The leaf of the points that fall into $O$ is
the curve $\mathcal{H}$ where $W^{s}(O)$ crosses $\Sigma$.

\emph{The map $f$, read off along a line.} The dashed line $L$ of
Fig.~\ref{fig:G:sigma} passes through the origin of $\Sigma$: its points are
$(x,sx)$, with slope $s=0.42$. Every leaf crosses the gap between the two
strips and intersects $L$ there, once (Fig.~\ref{fig:G:sigma}). For a point $p$
of either strip, let $\pi(p)$ be the value of $x_1$ where the leaf of $p$ intersects
$L$: so $p$ lies on the same leaf as the point $(\pi(p),s\,\pi(p))$ of $L$, and
all points of one leaf get the same label. (In this subsection and in Appendix~\ref{app:G}, $\pi$ denotes this label, not the flow $\pi(t,x_0)$ of Lemma~\ref{lem:flux_section}.) Then $f$ is $R$ read on labels.
Start at the point of $L$ with label $x$, follow its trajectory to its next
downward crossing of $\Sigma$, and follow the leaf through that crossing back
to $L$. The label of the point reached is $f(x)$. Since $R$ maps each leaf
into a leaf, it does not matter which point of a leaf we start from:
$\pi(R(p))=f(\pi(p))$ for every point $p$ of the strips. The labels of the leaves that intersect the attractor fill an
interval $I=[-a,a]$ (Fig.~\ref{fig:G:f}). $\mathcal{H}$ has label $0$, and the
leaves of $P_+$ and $P_-$, the first crossings of $\Sigma$ by the two branches of
$W^{u}(O)$, are the two ends of $I$. Any other smooth curve that crosses each
leaf once would do as well as $L$: it changes the labels by a smooth change of
variable, which does not affect the properties of $f$ used below.

\emph{The cusp.} A point with label $x$ near $0$ passes close to $O$ and next
crosses $\Sigma$ at a distance of order $|x|^{r_2}$ from $P_+$ or $P_-$, where
$r_2=|\beta_2|/\beta_1\approx0.2255$. (Inside $B(1)$ the trajectory enters with unstable coordinate $u_0$ proportional to $x$ and leaves when $|u|=1$, after the time $t=\log(1/|u_0|)/\beta_1$; its weak stable coordinate is then $e^{-|\beta_2|t}=|u_0|^{|\beta_2|/\beta_1}$.) So $f$ has a cusp at $0$, with
$f'=\infty$ there (Fig.~\ref{fig:G:f}(a)). Away from $0$, $f$ is smooth and
eventually expanding (there are $C>0$ and $\lambda>1$ with $(f^n)'\ge C\lambda^n$ wherever $f^n$ is defined), and it maps every interval eventually onto
$I$~\cite{tucker2002focm}.

\emph{From $f$ to $\cG$.} An \textbf{invariant measure} of $f$ is a probability measure $m$ on $I$ with $m(f^{-1}(S))=m(S)$ for every Borel set $S$; its \textbf{density} is a function $h\ge0$ with $m(S)=\int_Sh\,dx$. Tucker proves that $f$ has a unique invariant measure
describing typical trajectories, and that its support is all of $I$. Because
$f'=\infty$ at $0$, its density $h$ is continuous at $0$, and it is positive there
because $f$ maps every interval eventually onto $I$
(Lemma~\ref{lem:G:cont} proves both statements for the interval map of Appendix~\ref{app:G}). Figure~\ref{fig:G:f}(c) shows an estimate of $h$. The density $h$ answers the question of how the crossings of the plane $z=27$ are distributed.
On the plane itself the crossings have no density. They appear to lie on two thin curves (Fig.~\ref{fig:G:sigma}).
Each of these curves is actually a Cantor set of curves, so highly compressed that it appears as a single curve; together they form a set of zero area.
Sorted by the leaf they lie on, \ie, by their label $x=\pi(p)$, they do have a density, and it is $h$: the fraction of the crossings whose labels lie in a short interval of length $dx$ about $x$ is $h(x)\,dx$.
In particular the crossings do not avoid $\mathcal{H}$, the leaf with label $0$: $h(0)>0$, and in the computation $h$ is largest near $0$. Typical trajectories therefore
cross $\Sigma$ within a distance $\delta$ of $\mathcal{H}$ at a rate proportional
to $h(0)\,\delta$, and they enter $B(1)$ next to its stable manifold at a rate
proportional to the width of the strip they enter through. This proportionality is Assumption~$\cG$ at $O$ (Theorem~\ref{thm:G:lorenz-G} in Appendix~\ref{app:G}),
and it is what the straight start of the curve in Fig.~\ref{fig:poincare_cdf}
shows.

\emph{The proof.} Appendix~\ref{app:G} proves $\cG$ at $O$ (Theorem~\ref{thm:G:lorenz-G}); so $\PWD(O)=\Dim_2\approx5.435$, and by Theorem~\ref{thm:wu_pwd} every point of $W^{u}(O)$ has the same pointwise dimension. The proof follows the steps above for a section $\Sigma_0$ close to $O$ instead of Tucker's $\Sigma$. Published theorems describe the return map of $\Sigma_0$, its stable leaves, its interval map $f$ and the invariant density $h$~\cite{BMR2020,AraujoMelbourne2017}, and the physical measure~\cite{APPV2009}. All of these theorems rest on Tucker's computer-assisted proof~\cite{tucker2002focm}, whose computational part Immler has formally verified~\cite{Immler2018}. We prove three facts by hand. (1)~The density $h$ is continuous, and $h(0)>0$. (2)~The crossings of $\Sigma_0$ by the trajectories of the attractor, sorted by their labels, have a density proportional to $h$. (3)~A trajectory that crosses $\Sigma_0$ on the leaf with label $x$ enters $B(1)$ with unstable coordinate $\kappa x+o(|x|)$, and the number $\kappa$ is the same for all points of the leaf. Together the three facts give the limit in $\cG$, the same limit on both sides of $W^{s}(O)$. At the ends of $I$, the leaves of $P_\pm$, the density $h$ goes to $0$ like $(a-|x|)^{1/r_2-1}$; this decrease is how the coldness of $W^{u}(O)$ shows itself on the interval (Remark~\ref{rem:G:ends}).
}

\subsection*{The unstable manifold of $q$}
\label{sec:wu}

{The pointwise dimension is defined at a point, but
Figure~\ref{fig:lorenz-1} shows a rarely visited \emph{set}: the outer
envelope of the attractor, which is traced by the unstable manifold $W^{u}(O)$. A
single point carries no measure, so Corollary~\ref{cor:lorenz} by itself
cannot account for a visible feature. The following theorem closes that gap.
It says the depletion at $q$ is not local to $q$: every point of the local
unstable manifold inherits it.

\begin{theorem}[Pointwise dimension along $W^{u}(q)$]
\label{thm:wu_pwd}
Assume $\cL$, $\cA$ and $\cG$, with $K=1$, and let $p$ be any point of $W^{u}(q)$ other
than $q$. Then
\begin{equation}
\label{eq:wu_pwd}
   \PWD(p) \;=\; \PWD(q) \;=\; \Pmin .
\end{equation}
\end{theorem}

\begin{proof}
The pointwise dimension is constant along a trajectory: the time-$t$ map is
a $C^2$ map with a $C^2$ inverse, with bounded distortion on compact sets, so it changes
$\eps$ by a bounded factor; since $\mu$ is invariant, the exponent is unchanged. Every point of
$W^{u}(q)\setminus\{q\}$ is backward-asymptotic to $q$, so its backward
orbit eventually lies in the linearizing neighborhood, and it is enough to
prove Eq.~\eqref{eq:wu_pwd} there. So we may assume that $p$ lies in $B(1)$; in the linearized coordinates it is the point with unstable coordinate $u_p$, $0<|u_p|<1$, and all stable coordinates $0$.

Take $u_p>0$; the branch $u_p<0$ is the same computation with
$A=[-1,0)$ in place of $A=(0,1]$ below. With $K=1$ the space $Y$ is the
line of the unstable coordinate $u$, and $\theta_1=1$, so the box
$\delta\!\cdot\!(0,1]$ of Eq.~\eqref{eq:G_boxes} is the interval $(0,\delta]$.
Write $a=\beta_1/|\beta_{2}|$, so $\Pmin=1+a$ (this $a$ is not the end point of Tucker's interval $I=[-a,a]$), and let
$G_{+}(r):=g\bigl((0,r]\bigr)$, the flux entering with $0<u_0\le r$. Then
Eq.~\eqref{eq:G_boxes} with $A=(0,1]$ is exactly $G_{+}(r)/r\to\Lambda$.

{Here $B(\eps,p)$ is the cube $\{|u-u_p|\le\eps,\ |x_j|\le\eps\ \text{for }j\ge2\}$ in the linearized coordinates; the exponent does not depend on this choice (Section~\ref{subsec:inout}). Take $\eps<\min\{u_p,1-u_p\}$, so that $B(\eps,p)\subset B(1)$ and $u_p-\eps>0$. Let $T(x_0)$ be the time that the trajectory entering $B(1)$ at $x_0$ spends in $B(\eps,p)$. Lemma~\ref{lem:flux_section}(b), used as in the proof of Lemma~\ref{lem:flux_residence} with $B(\eps,p)$ in place of $B(\eps)$, gives $\mu(B(\eps,p))=\int T\,d\gamma$. By the convention~\eqref{eq:gamma_active_faces}, $\gamma$ is carried by the active faces $|x_2|=1$, so only entry points with $|x_{2,0}|=1$ count. For such a point $T(x_0)$ depends only on its unstable coordinate $u_0$, as computed next, and it is $0$ unless $u_0>0$; and $g$ is the image of $\gamma$ under $x_0\mapsto u_0$ (Eq.~\eqref{eq:transverse_flux}). Hence $\mu(B(\eps,p))=\int T(u_0)\,dg(u_0)$. Below, $dG_+(r)$ denotes integration with respect to $g$ on $(0,\infty)$.}

A trajectory entering at $u_0$ has unstable coordinate $u_0e^{\beta_1t}$ and
entry-face coordinate $\pm e^{\beta_{2}t}$, the deeper stable
coordinates being smaller. It lies in $B(\eps,p)$ when $e^{\beta_2 t}\le\eps$,
\ie, $t\ge t_\eps:=\log(1/\eps)/|\beta_2|$, and when its unstable
coordinate lies in the window $[u_p-\eps,\,u_p+\eps]$. At $t=t_\eps$ that
coordinate is $u_0\eps^{-a}$, so the trajectory crosses the whole window
after $t_\eps$ exactly when $u_0\le w_-:=(u_p-\eps)\eps^{a}$, and crosses
part of it when $w_-<u_0\le w_+:=(u_p+\eps)\eps^{a}$. 
The window is crossed at the exponential rate $\beta_1$, so for $0<r\le w_+$ the time spent in $B(\eps,p)$ by a trajectory that enters with $u_0=r$ is $\frac1{\beta_1}\int_{\max\{r,w_-\}}^{w_+}\frac{ds}{s}$. Write $\vartheta(s):=G_{+}(s)/s-\Lambda$, so that $\vartheta(s)\to0$, and note that $w_+-w_-=2\eps^{1+a}$. By Fubini's theorem
\[
\mu\bigl(B(\eps,p)\bigr)=\frac1{\beta_1}\int_{w_-}^{w_+}\frac{G_+(s)}{s}\,ds
=\frac{2\Lambda}{\beta_1}\,\eps^{1+a}+\frac1{\beta_1}\int_{w_-}^{w_+}\vartheta(s)\,ds ,
\]
and the last term is at most $\frac2{\beta_1}\,\eps^{1+a}\sup_{s\le w_+}|\vartheta(s)|=o(\eps^{1+a})$. Since $1+a=\Pmin$, Eq.~\eqref{eq:wu_pwd} follows.
\end{proof}

Only the case $A=(0,1]$ of Eq.~\eqref{eq:G_boxes} is used (or $A=[-1,0)$ for the other branch). The leading term does not depend on where $p$ sits: the window transit time $\approx2\eps/(\beta_1u_p)$ multiplies a flux $\approx\Lambda u_p\eps^{a}$, and $u_p$ cancels. Figure~\ref{fig:lorenz-1} shows the result: a band of depletion along the whole manifold rather than a spot at $q$.}

\medskip\noindent{\bf\BF Maps of the plane.} Theorem~\ref{thm:wu_pwd} also holds for an invertible map $F$ of the plane with a saddle fixed point $q$, one unstable and one stable exponent, such as the H\'enon map, under one condition more than for a flow. For a flow, every trajectory that enters near $W^u(q)$ flows through the window $|u-u_p|\le\eps$ about $p$; an orbit of a map jumps by the factor $e^{\beta_1}$ in $u$, and whether it lands in the window depends on how the orbits are spread in $u$ at scales much finer than the boxes of Assumption~$\cG$. Use the linearizing coordinates $(u,s)$ and the layer $\Lambda_1$ of Section~\ref{app:gen:maps}, with $F^2$ in place of $F$ if an eigenvalue of $DF(q)$ is negative, so that $F(u,s)=(e^{\beta_1}u,e^{\beta_2}s)$ near $q$. A point of $\Lambda_1$ has coordinates $(v,\sigma)$ with $e^{\beta_2}<|\sigma|\le1$. The \emph{density condition} is: near $v=0$, on each side of $0$, the measure $\mu$ restricted to $\Lambda_1$ and projected to the coordinate $v$ has a density bounded above and below by positive constants. Under the hypotheses of Theorem~\ref{thm:gen} for maps (Section~\ref{app:gen:maps}) and the density condition, $\PWD(p)=\PWD(q)=\Dim_2$ for every $p\in W^u(q)\setminus\{q\}$.

\emph{Proof.} As in the proof of Theorem~\ref{thm:wu_pwd}, we may take $p=(u_p,0)$ with $0<u_p<1$, and $\eps<\min\{u_p,1-u_p\}$. As in the proof of Eq.~\eqref{eq:gen_flux_residence_maps}, every point of $B(\eps,p)$ off $W^u(q)$ is $F^n(z)$ for exactly one $n\ge0$ and one $z\in\Lambda_1$, and $F^n(v,\sigma)=(e^{n\beta_1}v,\,e^{n\beta_2}\sigma)$. Hence
\[
\mu\bigl(B(\eps,p)\bigr)=\sum_{n\ge0}\mu\bigl(\{(v,\sigma)\in\Lambda_1:\ e^{n\beta_2}|\sigma|\le\eps,\ |e^{n\beta_1}v-u_p|\le\eps\}\bigr).
\]
Let $n_\eps$ be the least integer with $e^{n_\eps\beta_2}\le\eps$. The condition on $\sigma$ holds at every point of $\Lambda_1$ when $n\ge n_\eps$, and at none when $n\le n_\eps-2$, since $|\sigma|>e^{\beta_2}$. The condition on $v$ asks that $v$ lie in an interval of length $2\eps e^{-n\beta_1}$ near $u_pe^{-n\beta_1}$, so by the density condition each term with $n\ge n_\eps$ is at least $c\,\eps e^{-n\beta_1}$, and each term with $n\ge n_\eps-1$ is at most $C\,\eps e^{-n\beta_1}$, with $c,C>0$ independent of $\eps$ and $n$. Summing the geometric series, $\mu(B(\eps,p))$ lies between two constant multiples of $\eps e^{-n_\eps\beta_1}$, and $e^{-n_\eps\beta_1}$ lies between $e^{-\beta_1}\eps^{\beta_1/|\beta_2|}$ and $\eps^{\beta_1/|\beta_2|}$. So $\mu(B(\eps,p))\SIM\eps^{1+\beta_1/|\beta_2|}=\eps^{\Dim_2}$, and $\PWD(p)=\Dim_2$, which equals $\PWD(q)$ by Theorem~\ref{thm:gen}. \qed

Assumption~$\cG$ alone is not enough here: it controls $\gamma$ only on the boxes $(0,\delta]$, and a flux that satisfies it can still put no mass on the thin intervals of $v$ that land in the window, for a sequence of $\eps\to0$. The density condition rules that out. For the H\'enon fixed point $q_H$ our data are consistent with it: the trajectory points near $W^u(q_H)$ are spread uniformly along it (Section~\ref{subsec:henon}).

{\begin{conjecture}[Several unstable directions]
\label{conj:wu_K}
Assume $\cL$, $\cA$ and $\cG$ with $K\ge2$. Then $\PWD(p)=\PWD(q)$ for
every $p\in W^{u}(q)\setminus\{q\}$.
\end{conjecture}
The reduction to the linear region in the proof above works for every $K$;
what does not carry over is the estimate. The entry points whose
trajectories pass within $\eps$ of $p$ have unstable coordinates of order
$u_{p,i}\,\eps^{\beta_i/|\beta_{K+1}|}$ in each direction where $p$ is
nonzero, while Eq.~\eqref{eq:G_boxes} controls $g$ only on boxes with sides
of order $\eps^{1+\beta_i/|\beta_{K+1}|}$. For $K=1$ the mismatch is
harmless, since $\delta$ is free and a half-interval at another $\delta$ is
still in the family; for $K\ge2$ no single $\delta$ fits every direction,
and when $p$ has two or more nonzero coordinates those entry points fill a
thin neighborhood of the backward orbit of $p$, a set that convergence on
fixed boxes does not control. A proof may need, in addition, the analogue of
Eq.~\eqref{eq:G_boxes} on the boxes $e^{-Bt}A$ pulled back by the linear
unstable flow.}

\subsection*{Why the Lorenz origin has only one active exponent}
\label{subsec:lorenz_one_active}

Corollary~\ref{cor:lorenz} uses two facts about the classical
Lorenz origin and nothing else about the system: that $\cL$ holds there,
and that $\beta_2$ is the only active exponent. We establish both here.
Assumption~$\cG$ at $O$ is proved in Appendix~\ref{app:G} (Theorem~\ref{thm:G:lorenz-G}).

\medskip\noindent{\bf\BF Assumption~$\cL$ at the Lorenz origin.}

\begin{rem}[Non-resonance at $O$, and $\cL$]
\label{rem:L_lorenz}
At the classical parameter values the $\xx$-$\yy$ block of $DF(O)$ has
characteristic polynomial $\lambda^2+11\lambda-270$, so the eigenvalues at
$O$ are
\[
\beta_1 = \tfrac12(-11+s), \qquad \beta_2 = -\tfrac83, \qquad
\beta_3 = \tfrac12(-11-s), \qquad s := \sqrt{1201},
\]
with $s$ irrational ($34^2 = 1156 < 1201 < 1225 = 35^2$, so $1201$ is not
a square; it is in fact prime).
Irrationality of $\beta_1$ and $\beta_3$ is \emph{not} by itself enough.
The two are conjugate, so their sum $\beta_1+\beta_3 = -11$ is rational,
and any combination taking them equally often is rational as well; the
non-resonance condition~\eqref{eq:sternberg} has to be checked directly.
A resonance is a relation
$\beta_j = m_1\beta_1 + m_2\beta_2 + m_3\beta_3$ with $m_i$ nonnegative
integers and $m_1+m_2+m_3 \ge 2$. Substituting,
\[
m_1\beta_1 + m_2\beta_2 + m_3\beta_3
= -\frac{11(m_1+m_3)}{2} - \frac{8m_2}{3}
+ \frac{s}{2}\,(m_1-m_3),
\]
so the irrational part of the right-hand side is
$\tfrac{s}{2}(m_1-m_3)$. Matching irrational parts with $\beta_j$ and then
rational parts, there is exactly one surviving candidate for each of the
three choices of $j$:
\begin{itemize}
\item $j=2$: the irrational parts force $m_1 = m_3 =: m$ --- $m_1=m_3$ is the case the rational sum $\beta_1+\beta_3$ leaves open --- and the rational
parts then give $-\tfrac83 = -11m - \tfrac83 m_2$, i.e.
$33m + 8m_2 = 8$. For $m\ge1$ the left side already exceeds $8$, so $m=0$
and $m_2=1$: the trivial relation $\beta_2=\beta_2$, {with
$m_1+m_2+m_3 = 1$, so it is not a resonance.}
\item $j=1$: the irrational parts force $m_1-m_3 = 1$, and the rational
parts give $33(m_1+m_3) + 16m_2 = 33$. Writing $m_1 = m_3+1$ the second equation becomes
$66m_3 + 16m_2 = 0$, so $m_3 = m_2 = 0$ and $m_1 = 1$: {the trivial
relation $\beta_1=\beta_1$, again with $m_1+m_2+m_3 = 1$, so it is not a
resonance.}
\item $j=3$: the same computation with $m_3-m_1 = 1$ gives $m_1=m_2=0$,
$m_3=1$: {the trivial relation $\beta_3=\beta_3$, once more of order
$1$ and not a resonance.}
\end{itemize}
Hence Eq.~\eqref{eq:sternberg} has no solution at $O$ at any order
$\ge2$. The Lorenz vector field is polynomial, hence $C^\infty$, so
Sternberg's theorem applies and (L1) holds; (L2) is the ordering
$\beta_1 > 0 > \beta_2 > \beta_3$ recorded above. Thus Assumption~$\cL$
holds at the Lorenz origin.
\end{rem}

\medskip\noindent{\bf\BF Only $\beta_2$ is active.}
Equivalently, Assumption~$\cA$ holds at $O$: the strong stable manifold
$W^{ss}(O)$ intersects the attractor only at $O$, so the W-Face is passive and
$\Dim_3$ is not a candidate.

{%
\begin{proposition}[$\beta_3$ is passive at the Lorenz origin]
\label{prop:lorenz_passive}
Consider the Lorenz system~\eqref{eq:lorenz} with $\sigma=10$, $b=8/3$ and any $\rho>1$. Except for $O$, every attractor, and more generally every bounded invariant set, lies above the surface $\zz=\xx^2/20$, while the strong stable manifold $W^{ss}(O)$ lies below the surface. Hence $\beta_3$ is passive for every attractor that contains $O$, and Assumption~$\cA$ holds at $O$ for $\rho=28$. Furthermore, every trajectory on $W^{ss}(O)$, other than $O$ itself, is unbounded in backward time.
\end{proposition}

\noindent The proof is in Appendix~\ref{app:passive:lorenz}. Its idea is that $M=\zz-\xx^2/20$ is the height above the surface and that $e^{bt}M$ never decreases along a solution. On $W^{ss}(O)$ the product $e^{bt}M$ tends to $0$ as $t\to\infty$, so $M<0$; on a bounded invariant set the product tends to $0$ as $t\to-\infty$, so $M>0$ (in both cases except at $O$).

}
{\medskip\noindent{\bf\BF Relation to known results.}
At $\rho=28$ Proposition~\ref{prop:lorenz_passive} can also be obtained from the literature, by way of Tucker's theorem~\cite{tucker2002focm}.
Morales, Pacifico and Pujals proved two theorems for flows in dimension three.
The first~\cite[Theorem~A]{MPP1999}: if an invariant set is singular-hyperbolic and not hyperbolic, then (after reversing time if necessary) every steady state in it that is a limit of periodic orbits of the set is of Lorenz type, and its strong stable manifold intersects the set only at the steady state.
The second~\cite[Theorem~B]{MPP2004}: the same holds for every steady state of a transitive invariant set that remains transitive under every $C^{1}$-small perturbation of the vector field; they note that, in view of Tucker's theorem, the result applies to the attractor of the Lorenz equations.
Ara\'ujo, Pacifico, Pujals and Viana~\cite[\S2.4]{APPV2009} quote the first for singular-hyperbolic attractors.
(The theorems are stated for flows on compact manifolds; they concern only a neighborhood of the set, and in~\cite{MPP2004,APPV2009} the theory is applied to the Lorenz equations.) The terms singular-hyperbolic, transitive and of Lorenz type are those of the papers cited; our arguments do not use them.
The reason given in~\cite{MPP1999} is short: the tangent spaces over the set split continuously and invariantly as $E^{s}\oplus E^{cu}$, and $E^{cu}$ contains the direction of the flow; along a trajectory of the set inside the strong stable manifold that direction would tend to the strong stable eigendirection, which is $E^{s}$ at the steady state and is not contained in $E^{cu}$ there.
In~\cite{APPV2009} and~\cite{MPP2004} the fact is used as we use it: it ensures that every trajectory of the attractor that passes near the
steady state arrives along the weak stable direction, through cross-sections placed off the strong stable manifold.

\medskip\noindent{\bf\BF What the direct proof offers.}
The proof in Appendix~\ref{app:passive:lorenz} needs only calculus. It uses no computer and no hyperbolicity or transitivity of the attractor, and it works for every $\rho>1$, in particular at $\rho=190$. The theorems quoted above do not give the result at $\rho=190$: to our knowledge, for the Lorenz system their hypotheses have been verified only near the classical parameter values, by Tucker's computer-assisted proof. The direct proof also gives more than a statement about the attractor: $W^{ss}(O)$ intersects every bounded invariant set only at $O$, if at all, so it contains no point of any periodic orbit or of the other two steady states.

\begin{rem}[Systems without such a function $M$]
\label{rem:lorenz_passive_status}
The function $M$ is special to the Lorenz equations. For another system there may be no such function, or we may not know one. Then a computer can help. Find a bounded region that contains the attractor, and that a trajectory followed backward in time never enters again once it has left. For the Lorenz system the ball $B_R$ of Fig.~\ref{fig:lorenz-4} is such a region. Follow the two branches of the strong stable manifold backward in time until both have left the region. They never return, so they contain no point of the attractor other than the steady state. Figure~\ref{fig:lorenz-4} shows a simulation. If the branches are computed in interval arithmetic, with every error bounded, the computation is a proof.
\end{rem}

}

{
The frequency of encounters with $B(\eps)$ follows from
Assumption~${\cG}$ directly, with no transit-time machinery.
Under Assumption~$\cA$ the passive faces need no separate
treatment: by the convention of Section~\ref{subsec:linearization},
$\gamma$ vanishes on a neighborhood of each of them, so every term below
supported near a passive face is zero rather than small.

\medskip\noindent{\bf\BF The active-candidate dimensions minimum.}
Recall
\[
\Pmin \,=\, \min\{\Dim_J : J\ \text{active}\};
\]
under Assumption~$\cA$, $\Pmin = \Dim_{K+1}$ (which is $\Dim_2$ at the
Lorenz origin, where $K=1$).
$\Pmin$ is the number the paper is ultimately about: the pointwise
dimension turns out to equal $\Pmin$, and every result from here on is
stated in terms of it. It differs from the minimum $\Pallmin$ over all
stable indices of Theorem~\ref{thm:up_geometric} ($\min\{\Dim_2,\Dim_3\}$ for
Lorenz) precisely by ignoring
the passive candidate dimensions --- which is why the geometry alone gives the
K-Y value $2.401$ for the Lorenz origin while the measure
gives $5.435$.

\medskip\noindent{\bf\BF The frequency of encounters.}
The result below is the counterpart, under Assumption~$\cA$, of
the estimate $\Gamma_\eps\SIM\eps^{\Pmin}$ of Theorem~\ref{thm:several} (and, for maps and for complex and repeated exponents, of Theorem~\ref{thm:gen}); it is stated and proved for
general $N$ and $K$, and it follows in two lines from the definition
of $\lambda$.
The quantity in question is $\Gamma_\eps := \gamma\bigl(\Up(\eps)\bigr)$:
since $\gamma$ is a per-unit-time flux measure, $\Gamma_\eps$ \emph{is} the
frequency of encounters --- the number of entries into $B(\eps)$ per unit
time.

\begin{corollary}[\BF Frequency of encounters with $B(\eps)$]
\label{thm:frequency}
Assume $\cL$, ${\cA}$
(exactly one active exponent) and ${\cG}$
(Assumption~\ref{assum:G}).
Then the hitting rate satisfies
\[
\Gamma_\eps := \gamma\bigl(\Up(\eps)\bigr) \mathrel{\SIM} \eps^{\Dim_{K+1}}
\qquad (\eps\to0),
\]
which for $K=1$, $N=3$ reads $\Gamma_\eps \mathrel{\SIM} \eps^{\Dim_2}$.
\end{corollary}

\medskip\noindent
$\PWD$-type information follows with no reference to transit times: the
frequency exponent is the exponent of the dominant \emph{active} entry
set.

\begin{proof}
{What we actually prove is the stronger, quantitative statement:
with $\Pmin = \Dim_{K+1}$ --- the active-candidate dimensions minimum, which for Lorenz
($\Dim_2 \approx 5.435$) exceeds the K-Y minimum
$\Pallmin = \Dim_3 \approx 2.401$ of Theorem~\ref{thm:up_geometric} ---
\begin{equation}
\label{eq:frequency_sharp}
\lim_{\eps\to0}\frac{\Gamma_\eps}{\eps^{\Pmin}}
= 2^{N}\lambda \;\in\;(0,\infty);
\end{equation}
the $\mathrel{\SIM}$ statement follows.

By the convention \eqref{eq:gamma_active_faces}, $\gamma$ is carried
on the active faces $|x_{K+1}|=1$, and a point of such a face that reaches
$B(\eps)$ arrives through the face $|x_{K+1}|=\eps$; so
$\Gamma_\eps=\gamma(\Up(\eps))=\gamma(S_{K+1}(\eps))$ exactly
(Eq.~\eqref{eq:flux_active_face}). By Definition~\ref{assum:G1} and
Lemma~\ref{lem:core_areas},
$\gamma(S_{K+1}(\eps))/(2^N\eps^{\Dim_{K+1}})\to\lambda$, which is
Eq.~\eqref{eq:frequency_sharp}.}
\end{proof}

\begin{rem}[Consistency]
\label{rem:frequency_consistency}
Corollary~\ref{thm:frequency} involves no $\delta$ at all, and the
constant $2^{N}\lambda$ of Eq.~\eqref{eq:frequency_sharp} is intrinsic.
The frequency is obtained here from ${\cG}$ and the
entry-set geometry alone --- no transit-time machinery is used.
The ratios in ${\cG}$ can be estimated from a simulated
trajectory, though such an estimate is motivation, not verification; Fig.~\ref{fig:poincare_cdf} shows a proxy for
the transverse flux $g$ at the V-Face --- the cumulative distribution on a Poincar\'e section of the distance to the curve $\mathcal{H}$ of Fig.~\ref{fig:lorenz-poincare} --- the essential ingredient.
The same assumption also yields the pointwise dimension and the mean
transit time: Corollary~\ref{cor:PWD_shell} and
Proposition~\ref{thm:transit_shell} in Section~\ref{sec:conditional}.
\end{rem}
}

\begin{conjecture}[Prevalence of Assumption~${\cG}$]
\label{conj:G}
For a prevalent set of {$C^\infty$} chaotic flows in any
dimension $N$, Assumption~${\cG}$ holds at each hyperbolic saddle
steady state.
\end{conjecture}

\noindent{We state it in this
generality because nothing in the evidence for it is special to three
dimensions; the evidence from the simulations of Figs.~\ref{fig:lorenz-poincare}
and~\ref{fig:poincare_cdf}, and the
argument of Appendix~\ref{app:G}, concern the case $K=1$, $N=3$.}

\medskip\noindent
This conjecture is genuinely open.
When $\gamma$ is absolutely continuous\ with a density positive
and continuous at $\partial E_\cJ$, Assumption~${\cG}$ follows
directly; but for the Lorenz
attractor $\gamma$ is singular (supported on a Cantor-like set),
and the condition must be verified separately for each system.
The simulations below are what persuaded us to adopt the assumption; like
the other simulations in this paper they carry no significance
estimates. For the
Lorenz origin, Appendix~\ref{app:G} proves Assumption~$\cG$.
The upper bound $\cG^{\rm UpBnd}$ that the case of several active
exponents needs is Assumption~\ref{assum:GUp}.

\medskip\noindent
\textbf{The simulation that motivated Assumption~$\mathcal{G}$.}
Two simulations motivated this paper. The first, Fig.~\ref{fig:lorenz-3}, gave the exponent $5.435$
and led us to the formula; at that time we did not have Assumption~$\cG$. The second, described here,
motivated Assumption~$\cG$. At the Lorenz origin $\cG$ is now a theorem (Theorem~\ref{thm:G:lorenz-G});
the computation below is not part of its proof.
Assumption~${\cG}$ requires that the flux through the anisotropic
boxes at $\partial E_\cJ$ be, in the limit, proportional to their area.
The essential measurable ingredient is the distribution of the
unstable coordinate near the entry structures: the entry sets and
the trimmed sets (Definition~\ref{def:trimmed}) are cut out by conditions
on $|u_0|$ alone, so their $\gamma$-masses are
determined by how the crossings are distributed in $|u|$.
We measure this as follows.
Figure~\ref{fig:poincare_cdf} shows Poincar\'e sections of the
Lorenz attractor at $\zz=20$ and $\zz=14$, recording the distance $d_n$ from the curve $\mathcal{H}$ (Fig.~\ref{fig:lorenz-poincare}) at each downward crossing.
The coordinate $u$ is defined only near $O$; near $\mathcal{H}$, the value of
$|u|$ with which the trajectory later enters $B(1)$ is, to first order, a
positive multiple of $d_n$.
For each section we plot the empirical cumulative distribution
function (CDF) $\phi(d):=\#\{n: d_n\le d\}/N_{\rm total}$.
Two features of this CDF are exactly what ${\cG}$ and the
transit-time law need.
First, \emph{positivity}: $\phi(d)/d$ should tend to a
positive limit as $d\to0$, so that the mass near $\mathcal{H}$ is
proportional to the width of a band about it --- the positivity of
$\Lambda$.
Second, \emph{linearity}: $\phi$ should be approximately linear
in $d$ near $0$, i.e., the mass should be asymptotically uniform
across $\mathcal{H}$ --- the mechanism behind the
exponential transit-time law (the trim identity of
Lemma~\ref{lem:transit_exact}).
The blue tangent lines, fitted by a quadratic approximation
$\phi(d)\approx s\,d+c_2\,d^{2}$ on $[0,2]$,
are consistent with both features: $\phi(d)/d$ appears to tend to a positive
limit as $d\to0$, and the deviation from linearity is
second order.

{\subsection*{The Lorenz system for $\rho=190$: what is rigorous and what comes from simulations}
\label{sec:rho190}

For $\rho=190$ we cannot prove that the Lorenz system has a chaotic attractor. Without that, there is little we can prove about a pointwise dimension, and what we say about an attractor for $\rho=190$ comes from simulations. We separate the two kinds of statement.

\medskip\noindent{\bf\BF Rigorous.}
The origin $O$ is a saddle steady state with exponents $\beta_1\approx38.32$, $\beta_2=-8/3$ and $\beta_3\approx-49.32$, so $\Dim_2\approx15.37$.
Assumption~$\cL$ holds at $O$: the exponents are real and distinct, and the computation of Remark~\ref{rem:L_lorenz} applies unchanged, because it uses only $\beta_1+\beta_3=-11$, $\beta_2=-\tfrac83$ and the irrationality of $\beta_1-\beta_3$, which here is $\sqrt{7681}$, and $7681$ is prime.
The $\zz$-axis is invariant: where $\xx=\yy=0$ the equations give $\dot \xx=\dot \yy=0$ and $\dot \zz=-\frac83\zz$. So the $\zz$-axis lies in the stable manifold of $O$; its direction is the direction of the weak stable exponent $\beta_2$.
Every trajectory on the strong stable manifold $W^{ss}(O)$, other than $O$ itself, is unbounded in backward time (Proposition~\ref{prop:lorenz_passive}). Hence \emph{if} there is an attractor that contains $O$, then $\beta_3$ is passive for it.

\medskip\noindent{\bf\BF From simulations only.}
That there is a chaotic attractor; that it has a physical measure $\mu$; that it contains $O$; and that Assumption~$\cG$ holds at $O$. If all of these four statements are true, Corollary~\ref{cor:1active} gives $\PWD(O)=\Dim_2\approx15.37$. Figure~\ref{fig:lorenz-3} compares that slope with a simulation. The white region of Fig.~\ref{fig:lorenz-1}(b) and the large value of $\PWD(O)$ explain each other: in Fig.~\ref{fig:lorenz-3}, simulated trajectories spend only about $10^{-11}$ of their time within $24$ of $O$, so Fig.~\ref{fig:lorenz-1}(b) shows nothing near $O$.

Figure~\ref{fig:rho190xy} shows the simulated attractor seen along the $\zz$-axis, \ie, projected to the $(\xx,\yy)$ plane, where the whole $\zz$-axis projects to the point $(0,0)$. The figure is made from four trajectories of $1.2\times10^{11}$ steps each (fourth-order Runge--Kutta, step $0.002$).

In this projection the neighborhood of $(0,0)$ is among the most visited parts of the picture, although $O$ is predicted to be very cold. There is no conflict. A trajectory descending near the $\zz$-axis stays above the same point of the $(\xx,\yy)$ plane for a long time, at heights far from $O$.

}

\section{Derivation in three dimensions: the Lorenz geometry}
\label{sec:derivation}

We now make explicit the entry-set geometry behind the results built on
Assumption~${\cG}$
(Corollary~\ref{thm:frequency} and Proposition~\ref{thm:transit_shell},
and Theorem~\ref{thm:general}), for the case where the eigenvalues are
real and distinct and
\[
\beta_1 > 0 > \beta_2 > \beta_3,
\quad \text{all real}.
\]
There can be either one active exponent or two.
Working in linearizing coordinates, the flow is
$\dot{u}=\beta_1 u$, $\dot{v}=\beta_2 v$, $\dot{w}=\beta_3 w$,
with solutions
$u(t) = u_0 e^{\beta_1 t}$,
$v(t) = v_0 e^{\beta_2 t}$,
$w(t) = w_0 e^{\beta_3 t}$.
The two candidate pointwise dimensions are
\[
\Dim_2 = 1 + \frac{\beta_1}{|\beta_2|}, \qquad
\Dim_3 = 2 + \frac{\beta_1+\beta_2}{|\beta_3|},
\]
When $\beta_1+\beta_2>0$, Proposition~\ref{prop:ordering} (case $i=2$) gives $\Dim_3 < \Dim_2$; under Assumption~$\cA$, $\PWD = \Dim_2$ regardless.

{The flux ratio of Assumption~$\cG$ is taken at $\partial E_2$, the boundary of the square $\{u=0\}\cap B(1)$; two of its sides lie on the V-Faces and two on the W-Faces. The exponent $\beta_2$ is always active (Section~\ref{subsec:active_eigenvectors}). The exponent $\beta_3$ is either passive, and then by the choice of $B(1)$ in Eq.~\eqref{eq:box_convention} the W-Faces receive no flux (Remark~\ref{rem:passive_vanishes}), or active, which is the case of Section~\ref{sec:several}.}

\subsection*{The two entry faces: $|v_0|=1$ and $|w_0|=1$ (Fig.~\ref{fig:cube_uv})}

A trajectory entering $B(1)$ must cross one of the two stable
faces (the unstable face $|u_0|=1$ is an exit face).
Figure~\ref{fig:cube_uv} shows the two entry regions in color, coloring initial points whose trajectories go through $B(\eps)$.

\medskip
\noindent{\bf\BF V-Face ($|v_0|=1$)}: entry through the
\emph{weaker} stable direction.
Trajectories have $|v_0|=1$, $|w_0|\le 1$.

\medskip
\noindent{\bf\BF W-Face ($|w_0|=1$)}: entry through the
\emph{stronger} stable direction.
Trajectories have $|w_0|=1$, $|v_0|\le 1$.

\medskip
\noindent
{The up-stream set decomposes correspondingly
(Eq.~\eqref{eq:up_def}): $\Up(\eps) = \Shattwo(\eps)\sqcup
S_3(\eps)$, with $\Shattwo(\eps)$ intersecting both faces (its rectangle
$S_2(\eps)$ on the V-Face, its curved sliver on the W-Face) and
$S_3(\eps)$ on the W-Face.}

\subsection*{Entry and exit times}

{A trajectory is in $B(\eps)$ exactly while $|u|$, $|v|$ and $|w|$ are all at most $\eps$. The stable coordinates decrease: solving $|v_0|e^{-|\beta_2|t}=\eps$ and $|w_0|e^{-|\beta_3|t}=\eps$, we find $|v(t)|\le\eps$ for $t\ge\log(|v_0|/\eps)/|\beta_2|$ and $|w(t)|\le\eps$ for $t\ge\log(|w_0|/\eps)/|\beta_3|$. The unstable coordinate increases: solving $|u_0|e^{\beta_1t}=\eps$, we find $|u(t)|\le\eps$ for $t\le\frac1{\beta_1}\log(\eps/|u_0|)$. We therefore define the \textbf{entry time} $T_1$ and the \textbf{exit time} $T_2$ of $B(\eps)$ by}
\begin{align}
T_1(v_0,w_0) &:= \max\!\left(
\frac{\log(|v_0|/\eps)}{|\beta_2|},\;
\frac{\log(|w_0|/\eps)}{|\beta_3|}\right), \label{eq:T1}\\
T_2(u_0) &:= \frac{1}{\beta_1}\log\frac{\eps}{|u_0|}. \label{eq:T2}
\end{align}
The trajectory is in $B(\eps)$ for $T_1\le t\le T_2$ if $T_1<T_2$, and it does not reach $B(\eps)$ if $T_1\ge T_2$. (If $u_0=0$ the point is on the stable manifold, $T_2=\infty$, and the trajectory never leaves $B(\eps)$.)
$T_1$ depends only on the stable variables $(v_0,w_0)$;
$T_2$ depends only on the unstable variable $u_0$.
This separation is the in-surface/out-surface dichotomy of
Section~\ref{subsec:inout} at work, and it is what makes the proof work.
The transit time a trajectory spends in $B(\eps)$ is either zero or $T_2-T_1$; it can be expressed as $(T_2-T_1)^+$, where the superscript ``$+$'' means the larger of the quantity and zero.
\subsection*{{The admissible unstable interval}}

The condition $T_2>T_1$ reads $\frac1{\beta_1}\log(\eps/|u_0|)>T_1$, \ie, $|u_0|<u_0^*:=\eps\,e^{-\beta_1T_1}$. So, for given $(v_0,w_0)$, the trajectory reaches $B(\eps)$ if and only if $|u_0|<u_0^*$.
The transit time is $T_2 - T_1 = \frac{1}{\beta_1}\log\frac{\eps}{|u_0|} - T_1
= \frac{1}{\beta_1}\log\frac{u_0^*}{|u_0|}$.
These two facts --- the interval $|u_0|<u_0^*$ and the exact
transit formula --- are all that the transit-time analysis uses
(Lemma~\ref{lem:transit_exact}).
No integration of the transit time against a density of $\gamma$
is performed anywhere: Assumption~${\cG}$ controls the
total $\gamma$-mass of the entry sets, and the transit time is
recovered from the depth of penetration
(Section~\ref{sec:conditional}).

\subsection*{The V-Face: contributing $\eps^{\Dim_2}$}

On the V-Face $|v_0|=1$.
Since $|\beta_2| < |\beta_3|$, the $v$-contraction is slower,
so for all $|w_0| \le 1$ the entry time is determined by $v_0$:
\[
T_1 = \frac{\log(1/\eps)}{|\beta_2|},
\qquad
u_0^* = \eps^{1+\beta_1/|\beta_2|} = \eps^{\Dim_2}.
\]
The admissible set is exactly the rectangle $S_2(\eps)$ of
Eq.~\eqref{eq:S2_shape_area}, with
$\area(S_2(\eps)) = 8\eps^{\Dim_2}$.

{Under $\cA$ and $\cG$ this face carries all the flux: $\gamma(S_2(\eps))/\area(S_2(\eps))\to\lambda>0$ (Definition~\ref{assum:G1}).}
Through Corollary~\ref{thm:frequency} this face contributes to
$\Gamma_\eps$ at the exponent $\Dim_2$.

\subsection*{The W-Face: contributing $\eps^{\Dim_3}$}

On the W-Face, $|w_0|=1$.
The entry time is
$T_1 = \max\!\bigl(\frac{\log(|v_0|/\eps)}{|\beta_2|},\,
\frac{\log(1/\eps)}{|\beta_3|}\bigr)$.
Setting the two terms equal gives the threshold
\[
v_{\min} := \eps^{(|\beta_3|-|\beta_2|)/|\beta_3|}
= \eps^{1+\beta_2/|\beta_3|},
\]
where we used $\beta_2 < 0$ so $|\beta_2| = -\beta_2$.
Since $|\beta_3| > |\beta_2|$ the exponent is positive and
$v_{\min} \to 0$ as $\eps \to 0$.

\medskip
\noindent{\bf\BF {The outer region} ($v_{\min} \le |v_0| \le 1$)}:
$T_1$ is determined by $v_0$, giving $u_0^* =
\eps^{\Dim_2}/|v_0|^{\beta_1/|\beta_2|}$.
These points form the curved part of $\Shattwo(\eps)$ on the faces
$|w_0|=1$: they enter $B(\eps)$ through
$|v|=\eps$.
The part of this sliver with $|v_0|$ near $v_{\min}$ borders $S_3(\eps)$.
When $\beta_3$ is passive, that part lies in the region where
$\gamma$ vanishes, so it carries no flux --- but it does carry area, and
enough of it to dominate when $\Dim_3<\Dim_2$. The results at $q$ therefore
use the entry set $S_2(\eps)$, which excludes the sliver outright.

\medskip
\noindent{\bf\BF {The inner region} ($|v_0| \le v_{\min}$): the rectangle $S_3(\eps)$}:
Here $T_1 = \frac{\log(1/\eps)}{|\beta_3|}$ (independent of
$v_0$), so $u_0^* = \eps^{1+\beta_1/|\beta_3|}$.
The admissible set is exactly $S_3(\eps) = \{|u_0|<u_0^*,\,
|v_0|<v_{\min},\, |w_0|=1\}$,
with $\area(S_3(\eps)) = 8\eps^{\Dim_3}$
(Lemma~\ref{lem:core_areas}).
Note the exponent identity: the area
$\area(S_3(\eps)) = 2u_0^*\cdot 2v_{\min}\cdot 2$ has
$\eps$-exponent
$1+\beta_1/|\beta_3| + (|\beta_3|-|\beta_2|)/|\beta_3|
= 2 + (\beta_1+\beta_2)/|\beta_3| = \Dim_3$.
This entry set lies on the strong stable faces. It is a rectangle, and it is the whole arrival set through $|w|=\eps$ (Section~\ref{sec:theorem}), so no symbol $\widehat S_3$ is needed.

The active/passive dichotomy for $\beta_3$:
\begin{itemize}
\item \textbf{Passive} (Remark~\ref{rem:passive_vanishes}):
$\gamma$ vanishes near $(0,0,\pm1)$, so
$\gamma(S_3(\eps))=0$ for small $\eps$: this face contributes
nothing to the hitting rate $\Gamma_\eps$.
\item \textbf{Active}: the face would
contribute at the exponent $\Dim_3$; we do not expect this robustly
(Remark~\ref{rem:passive_justification}), and the case is covered
by Theorem~\ref{thm:several}.
\end{itemize}

\subsection*{Combining: $\Dim_3 < \Dim_2$ and the dominant term}

When $\beta_1+\beta_2>0$, Proposition~\ref{prop:ordering} with $i=2$
gives $\Dim_3 < \Dim_2$: the ordering proposition states that
$\Dim_{i+1} < \Dim_i$ if and only if $\beta_1+\cdots+\beta_i > 0$,
and the case $i=2$ is exactly $\beta_1+\beta_2 > 0 \Rightarrow \Dim_3 < \Dim_2$.
When $\beta_1+\beta_2 \le 0$ instead, $\Dim_3 \ge \Dim_2$, so $\Dim_2$ is
already the smaller of the two candidate dimensions and the PWD formula gives the
same answer whether or not $\beta_3$ is active.

When $\beta_1+\beta_2>0$ we have $\Dim_3<\Dim_2$, so $\eps^{\Dim_3}/\eps^{\Dim_2}\to\infty$ as $\eps\to0$: the areas on the W-Face (the entry set $S_3(\eps)$ and the sliver, both of order $\eps^{\Dim_3}$) are far larger than the area $8\eps^{\Dim_2}$ of $S_2(\eps)$, and $\area(\Up(\eps))\mathrel{\SIM}\eps^{\Dim_3}$ (Theorem~\ref{thm:up_geometric}). The flux behaves differently. If $\beta_3$ is passive, the W-Face receives no flux, so, under $\cG$, $\Gamma_\eps=\gamma(S_2(\eps))\mathrel{\SIM}\eps^{\Dim_2}$. Corollary~\ref{cor:PWD_shell} then gives $\PWD(q)=\Dim_2$, the larger candidate: $\mu(B(\eps))$ is the frequency of visits $\Gamma_\eps$ times a mean transit time that is bounded above and below.

\subsection*{What the derivation gives: back to
Corollaries~\ref{cor:1active} and~\ref{cor:lorenz}}

The two faces just analyzed are the two candidate dimensions of
Theorem~\ref{thm:general}: the V-Face contributes at the exponent $\Dim_2$
and is always active, while the W-Face contributes at $\Dim_3$ and enters
only if $\beta_3$ is active. This split between the two faces is the entry-set geometry on which
Corollary~\ref{cor:1active} rests; the chain that converts it into
$\mu(B(\eps)) \mathrel{\SIM} \eps^{\Pmin}$ --- under $\cA$, so that the V-Face
carries all the flux --- is assembled in
Corollary~\ref{cor:PWD_shell} (Section~\ref{sec:conditional}).
\noindent (The case of active $\beta_3$, which we do not
expect robustly --- Remark~\ref{rem:passive_justification} --- is
covered by Theorem~\ref{thm:several}.)

For the classical Lorenz origin $\beta_3$ is passive
(Proposition~\ref{prop:lorenz_passive}), so $\gamma$ vanishes near
$(0,0,\pm1)$ (Remark~\ref{rem:passive_vanishes}), the W-Face contributes
nothing to $\Gamma_\eps$, and the pointwise dimension is determined
entirely by the V-Face:
$\PWD(O) = \Dim_2  \approx 5.435$
(Corollary~\ref{cor:lorenz}), the value that
Fig.~\ref{fig:lorenz-3} originally suggested.
This value exceeds the phase-space dimension $N=3$, so $O$ is a cold
point. The formula uses only two of the three eigenvalues; $\beta_3$ is
absent because direction 3 is passive.

\section{The conditional transit time and the frequency of visits near $q$}
\label{sec:conditional}

\medskip\noindent
{\bf\BF Flux, occupation measure, and conditional transit time.}
For $x_0 \in \partial_{\rm in}B(1)$ (the \emph{in-surface} of the box:
the union of its stable faces, through which trajectories enter;
Section~\ref{subsec:inout}), let $T_\eps(x_0)$ be the time the
trajectory spends in $B(\eps)$ during that passage through
$B(1)$.  Integrating over entry points against the flux measure $\gamma$
gives the \textbf{occupation integral}: the total time per unit time that
trajectories spend in $B(\eps)$.  Lemma~\ref{lem:flux_residence} in
Section~\ref{sec:theorem} identifies it with the physical measure of the
small box:
\begin{equation}
\label{eq:avg_transit}
\int_{\partial_{\rm in}B(1)} T_\eps(x_0)\,d\gamma(x_0)
\;=\; \mu\bigl(B(\eps)\bigr).
\end{equation}
Here $\gamma$ is a flux measure, not a probability measure, so the
left-hand side is a total occupation rather than an average.
Thus the asymptotic scaling
$\mu(B(\eps)) \mathrel{\SIM} \eps^{\Dim_J}$, where $J$ is the active index at which the
candidate dimensions of Eq.~\eqref{eq:candidates_intro} attain their minimum, is
exactly the scaling law
for the probability of being in $B(\eps)$ that defines the pointwise
dimension.

A natural companion question is: given that a trajectory does
reach $B(\eps)$, how long does it stay in $B(\eps)$ on average?
With the hitting rate $\Gamma_\eps$ and the conditional average
transit time $\cT(\eps)$ defined below, Eq.~\eqref{eq:avg_transit} reads
\[
\mu\bigl(B(\eps)\bigr) = \Gamma_\eps\,\cT(\eps):
\]
the measure of the small box is the frequency of visits times the length
of a visit.
Both $\mu(B(\eps))$ and $\Gamma_\eps$ scale as $\eps^{\Dim_J}$, and we prove
(Theorem~\ref{thm:avg_transit_nd} and Proposition~\ref{thm:transit_shell}) that
$\cT(\eps)$ is bounded between positive constants independent of
$\eps$, and that for $K=1$, under the hypotheses of
Corollary~\ref{cor:1active}, it
converges as $\eps \to 0$ to $1/\beta_1$, the
reciprocal of the unstable exponent. For $K\ge2$ we prove only the
bounds. With several active exponents we prove the bounds when $\Pmin$ is attained at only one active index (Theorem~\ref{thm:several_duration}).
This result emerged from our collaboration with Claude
(see Acknowledgments).

The formula $\PWD(q) = \Dim_J$ describes how the total occupation
$\int T_\eps\,d\gamma \mathrel{\SIM} \eps^{\Dim_J}$ scales; by
Lemma~\ref{lem:flux_residence}, this scaling is equivalently the scaling of
$\mu(B(\eps))$.
We now show that the average transit time, conditioned on reaching $B(\eps)$, is bounded above and below by positive constants independent of $\eps$ (Theorem~\ref{thm:avg_transit_nd}); for $K=1$ the average transit time converges to $1/\beta_1$, and the transit time converges in distribution to an exponential law (Proposition~\ref{thm:transit_shell}).

Both statements come from a single formula, and it is worth
previewing the mechanism before the proofs. 
{For $K=1$, under $\cA$, a trajectory that enters $B(1)$ through an active face with unstable coordinate $u_0$ stays in $B(\eps)$ for the time $T_\eps=(1/\beta_1)\log\bigl(\eps^{\Dim_{K+1}}/|u_0|\bigr)$ (Lemma~\ref{lem:transit_exact}); here $\eps^{\Dim_{K+1}}$ is the largest $|u_0|$ for which it reaches $B(\eps)$ at all. So the transit time measures how close to the stable manifold the trajectory came in. Staying longer than $y$ requires $|u_0|<e^{-\beta_1y}\eps^{\Dim_{K+1}}$, which is exactly the condition for reaching the smaller box $B(\eps e^{-\beta_1y/\Dim_{K+1}})$. Because $\Gamma_\eps/\eps^{\Dim_{K+1}}$ has a positive limit (Eq.~\eqref{eq:frequency_sharp}; the relation $\mathrel{\SIM}$ alone would not do, since it ignores constant factors), the flux into the smaller box is, in the limit, $e^{-\beta_1y}$ times the flux into $B(\eps)$. The survival function is $e^{-\beta_1y}$: this survival function is the exponential law of Proposition~\ref{thm:transit_shell}.}

The same picture says why the conditional average stays bounded while the
hitting rate goes to zero. The occupation integral
$\int T_\eps\,d\gamma = \mu(B(\eps))$ and the hitting rate
$\Gamma_\eps$ run over the \emph{same} entry sets and carry the same
exponent $\Dim_{K+1}$, so their ratio $\cT(\eps)$ has exponent $0$. Put dynamically: a trajectory
can stay longer only by penetrating deeper, and depth is bought at a
\emph{logarithmic} rate in time but paid for at a \emph{power} rate in
measure. Visits deep enough to last appreciably longer are rare enough that
they do not lift the average.

\medskip\noindent{\bf\BF Definition.}
Recall the hitting rate $\Gamma_\eps = \gamma(\Up(\eps))$ of
Corollary~\ref{thm:frequency}: the $\gamma$-measure of the entry points
whose trajectories reach $B(\eps)$.  Equivalently
\[
\Gamma_\eps = \int_{\partial_{\rm in}B(1)}
\mathbf{1}[T_\eps(x_0)>0]\,d\gamma(x_0),
\]
where $\mathbf{1}[\,\cdot\,]$ is the \textbf{characteristic function}:
$\mathbf{1}[A] := 1$ when the statement $A$ holds and $0$ otherwise.
(Since $\gamma$ is not normalized to total mass one, $\Gamma_\eps$ is a
measure, not a probability.)
The {\bf\BF conditional average transit time} is:
\begin{equation}
\label{eq:conditional_avg}
\cT(\eps) = \frac{1}{\Gamma_\eps}
\int_{\Up(\eps)} T_\eps(x_0)\,d\gamma(x_0),
\end{equation}
a genuine average of $T_\eps$ over the entry points that reach
$B(\eps)$; equivalently, by Lemma~\ref{lem:flux_residence},
$\mu(B(\eps)) = \Gamma_\eps\,\cT(\eps)$.

\begin{rem}
For the Lorenz origin, $\beta_1 \approx 11.8277$, so $1/\beta_1$ $\approx 0.085$ time units per visit
(Proposition~\ref{thm:transit_shell} below).
The cold nature of $O$ is entirely due to the rarity of visits
($\Gamma_\eps \mathrel{\SIM} \eps^{5.435} \to 0$ rapidly), not their brevity
(average transit time $\approx 0.085$, independent of $\eps$). For round balls the limit is a different constant, about $0.16$ at the Lorenz origin (Section~\ref{subsec:lorenz_sims}).

{The limit $1/\beta_1$ also shows that stronger unstable expansion
produces shorter visits.  For a fixed active candidate $J$ and unchanged
active/passive geometry, a larger $\beta_1$ raises the exponent $\Dim_J$ as
well, so visits also become rarer: rarity and brevity reinforce each
other rather than competing.  What cancels in the conditional average is
the $\eps$-dependence --- the occupation mass $\mu(B(\eps))$ and the
entry frequency $\Gamma_\eps$ carry the same exponent, so the common
factor $\eps^{\Dim_J}$ divides out --- leaving a limit that is independent
of $\eps$ but still equal to $1/\beta_1$, and hence still decreasing
in $\beta_1$.}
\end{rem}

The paper~\cite{SaikiSanjuanYorke2018}, Fig.~9, discusses the
frequency of approaches of chaotic trajectories to periodic orbits
in an eight-dimensional ``Lorenz 1996 system''~\cite{lorenz_1996}.
The name records the year the model was presented, though
publication was delayed to 2006.
That paper suggests that rather than using the K-Y dimension of
the attractor, it is better to substitute the exponents of the
orbit for the Lyapunov exponents of the attractor.
This modified formula gives a better approximation to the frequency.

\subsection*{The transit-time law from ${\cG}$}

We now prove the transit-time law from Assumption~$\cG$.
The engine is that Corollary~\ref{thm:frequency}, applied at every
scale below $\eps$, already determines the $\gamma$-distribution of
the depth of penetration; the transit time is then read
off from the geometry of the visit.
Theorem~\ref{thm:avg_transit_nd} holds for every $K$; the limit in
Proposition~\ref{thm:transit_shell} is for $K=1$.

{\noindent For a trajectory $x(t)=(x_1(t),\dots,x_N(t))$ write $\|x(t)\|:=\max_j|x_j(t)|$, the sup norm of Section~\ref{subsec:inout} evaluated along the trajectory; for $N=3$ it is $\max\{|u(t)|,|v(t)|,|w(t)|\}$. So $\|x(t)\|\le\eps$ says that the point is in $B(\eps)$ at time $t$. For an entry point $x_0$ the \textbf{depth} is
\[
m(x_0):=\inf_t\|x(t)\|,\qquad t\text{ ranging over the passage through }B(1),
\]
the closest the trajectory comes to $q$ on that passage. The infimum is attained unless the trajectory converges to $q$; then $m(x_0)=0$.}
Thus $x_0\in \Up(m')$ iff $m(x_0)<m'$ (a trajectory reaches $B(m')$ only if it enters its interior; Definition~\ref{def:core}).

\begin{lem}[Transit time at depth $c\eps$; any dimension]
\label{lem:transit_depth}
For the linear flow of Assumption~$\cL$ with $K$ unstable and
$N-K$ stable directions, suppose the trajectory of an entry point
$x_0$ reaches minimum distance $c\eps$ from $q$ inside $B(\eps)$
--- \ie, $m(x_0) = c\,\eps$ --- with $0<c<1$. Then
\[
\kappa_s \;\le\; \frac{T_\eps(x_0)}{\log(1/c)} \;\le\; \kappa_w,
\qquad
\kappa_s := \frac{1}{\beta_1}+\frac{1}{|\beta_N|},
\quad
\kappa_w := \frac{1}{\beta_K}+\frac{1}{|\beta_{K+1}|}.
\]
\end{lem}

\begin{proof}

{Let $U(t):=\max_{i\le K}|x_i(t)|$ and $S(t):=\max_{j>K}|x_j(t)|$, so $\|x(t)\|=\max\{U(t),S(t)\}$. Each $|x_i(t)|=|x_{i,0}|e^{\beta_it}$, so $U$ increases and $S$ decreases, strictly: $S=1$ at $t=0$, and $U\equiv0$ would give $m(x_0)=0$. Let $T_1$ be the time at which $S=\eps$ (entry into $B(\eps)$) and $T_2$ the time at which $U=\eps$ (exit); so $T_\eps(x_0)=T_2-T_1$. At $T_1$, $S=\eps\ge U$; at $T_2$, $U=\eps\ge S$. So there is exactly one time $t^*\in[T_1,T_2]$ with $U(t^*)=S(t^*)$. Before $t^*$ the norm equals $S$ and falls; after $t^*$ it equals $U$ and rises. Hence the least value of the norm is $U(t^*)=S(t^*)=m(x_0)=c\eps$.

For $t\ge t^*$ each unstable coordinate is $|x_i(t)|=|x_i(t^*)|e^{\beta_i(t-t^*)}$ with $\beta_K\le\beta_i\le\beta_1$, hence
\[
U(t^*)\,e^{\beta_K(t-t^*)}\ \le\ U(t)\ \le\ U(t^*)\,e^{\beta_1(t-t^*)} .
\]
At $t=T_2$ this reads $c\eps\,e^{\beta_K(T_2-t^*)}\le\eps\le c\eps\,e^{\beta_1(T_2-t^*)}$, \ie, $\log(1/c)/\beta_1\le T_2-t^*\le\log(1/c)/\beta_K$. In the same way, for $t\le t^*$, $S(t^*)e^{|\beta_{K+1}|(t^*-t)}\le S(t)\le S(t^*)e^{|\beta_N|(t^*-t)}$, and $t=T_1$ gives $\log(1/c)/|\beta_N|\le t^*-T_1\le\log(1/c)/|\beta_{K+1}|$. Adding the two pairs of inequalities gives the bounds for $T_\eps=T_2-T_1$.}
\end{proof}

\noindent For $K=1$, $N=3$,
$\kappa_s = \frac{1}{\beta_1}+\frac{1}{|\beta_3|}$ and
$\kappa_w = \frac{1}{\beta_1}+\frac{1}{|\beta_2|}$.

\begin{theorem}[Average transit time; any dimension]
\label{thm:avg_transit_nd}
For the linear flow of Assumption~$\cL$ with $K$ unstable and
$N-K$ stable directions, suppose the up-stream masses obey
two-sided bounds: for some $P>0$ and $0<c_1\le c_2<\infty$,
\begin{equation}
\label{eq:freq_law_nd}
c_1 \;\le\; \frac{\gamma\bigl(\Up(m)\bigr)}{m^{P}} \;\le\; c_2
\qquad\text{for all small } m .
\end{equation}
Then $\cT(\eps)$ stays between two positive constants as $\eps\to0$.

\end{theorem}

\begin{proof}
We prove that
\[
\frac{c_1}{c_2}\,\frac{\kappa_s}{P} \;\le\; \liminf_{\eps\to0}\cT(\eps)
\;\le\; \limsup_{\eps\to0}\cT(\eps) \;\le\; \frac{c_2}{c_1}\,\frac{\kappa_w}{P},
\]
with $\kappa_s, \kappa_w$ as in Lemma~\ref{lem:transit_depth}. (If $\gamma(\Up(m))/m^P$ has a limit in $(0,\infty)$, then $c_2/c_1$ may be taken as close to $1$ as desired.) Fix $C\in(0,1)$ and divide $\Up(\eps)$ into the differences of
up-stream sets
\[
\cD_k := \Up(C^k\eps)\setminus\Up(C^{k+1}\eps),
\qquad k = 0, 1, 2, \ldots .
\]
The $\cD_k$ are disjoint, and their union is $\Up(\eps)$ minus $\bigcap_k\Up(C^k\eps)=\partial E_{K+1}$, the entry points whose trajectories converge to $q$; there $T_\eps=\infty$. By~\eqref{eq:freq_law_nd}, $\gamma(\partial E_{K+1})\le\gamma(\Up(C^k\eps))\le c_2C^{Pk}\eps^{P}\to0$ as $k\to\infty$, so $\gamma(\partial E_{K+1})=0$ and this set contributes to no integral below. Moreover, on $\cD_k$ the minimum distance to $q$ lies in
$[C^{k+1}\eps,\,C^k\eps)$, so by Lemma~\ref{lem:transit_depth}
every point of $\cD_k$ has transit time between
$\kappa_s\,k\log(1/C)$ and $\kappa_w\,(k+1)\log(1/C)$.

{By the flux--transit identity (Lemma~\ref{lem:flux_residence}), and since $T_\eps=0$ outside $\Up(\eps)$, $\mu(B(\eps))=\sum_{k\ge0}\int_{\cD_k}T_\eps\,d\gamma$. So $\mu(B(\eps))$ lies between $\kappa_s\log\frac1C\sum_kk\,\gamma(\cD_k)$ and $\kappa_w\log\frac1C\sum_k(k+1)\,\gamma(\cD_k)$. The set $\Up(C^j\eps)$ is the union of $\cD_j,\cD_{j+1},\dots$ and a set of $\gamma$-measure $0$, so $\gamma(\Up(C^j\eps))=\sum_{k\ge j}\gamma(\cD_k)$. The set $\cD_k$ lies in exactly the $k+1$ sets $\Up(C^j\eps)$, $j=0,\dots,k$. Adding over $j$ therefore counts $\gamma(\cD_k)$ exactly $k+1$ times, or $k$ times if the sum starts at $j=1$:
\[
\sum_{j\ge0}\gamma(\Up(C^j\eps))=\sum_{k\ge0}(k+1)\,\gamma(\cD_k),
\qquad
\sum_{j\ge1}\gamma(\Up(C^j\eps))=\sum_{k\ge0}k\,\gamma(\cD_k).
\]} By
the bounds~\eqref{eq:freq_law_nd}, for all
small $\eps$ these tails satisfy
$c_1C^{Pk}\eps^P \le \gamma(\Up(C^k\eps)) \le
c_2C^{Pk}\eps^P$ uniformly in $k$, so the tail sums
are geometric:
\[
\kappa_s\log\tfrac1C\,c_1\,\frac{C^{P}}{1-C^{P}}\,
\eps^P
\;\le\;
\mu(B(\eps)) = \sum_{k\ge0}\int_{\cD_k} T_\eps\,d\gamma
\;\le\;
\kappa_w\log\tfrac1C\,c_2\,\frac{1}{1-C^{P}}\,\eps^P.
\]
Dividing by $\Gamma_\eps$, which lies between $c_1\eps^P$ and $c_2\eps^P$,
\[
\frac{c_1}{c_2}\,\kappa_s\,\frac{C^{P}\log(1/C)}{1-C^{P}}
\;\le\; \liminf\cT \;\le\; \limsup\cT \;\le\;
\frac{c_2}{c_1}\,\kappa_w\,\frac{\log(1/C)}{1-C^{P}},
\]
for every $C\in(0,1)$; letting $C\to1$, both outer factors tend
to $1/P$. (With $C=e^{-x}$, $\log(1/C)/(1-C^{P})=x/(1-e^{-Px})\to1/P$ as $x\to0$, and $C^{P}\to1$.)
\end{proof}

\noindent Recall the conditional average transit time
$\cT(\eps)$ of Eq.~\eqref{eq:conditional_avg},
and let $\Pmin$
and $2^N\lambda = \lim \Gamma_\eps/\eps^{\Pmin}$ be as in
Eq.~\eqref{eq:frequency_sharp}, the quantitative form proved with
Corollary~\ref{thm:frequency}.

\begin{corollary}[PWD in the 1-active case]
\label{cor:PWD_shell}
Assume $\cL$, ${\cA}$ (exactly one active
exponent) and ${\cG}$
(Assumption~\ref{assum:G}). Then
\[
\mu\bigl(B(\eps)\bigr) \mathrel{\SIM} \eps^{\,\Pmin}
\qquad (\eps\to0);
\]
equivalently, $\PWD(q) = \Pmin$.
\end{corollary}

\noindent This corollary is the 1-active case of Theorem~\ref{thm:general}, proved
from the frequency and the transit time; $\Pmin$ is the value $\Dim_J$ of
Eq.~\eqref{eq:PWD_choosing_J}.

\begin{proof}
By Lemma~\ref{lem:flux_residence},
$\mu(B(\eps)) = \Gamma_\eps\,\cT(\eps)$. The frequency
gives $\Gamma_\eps \mathrel{\SIM} \eps^{\Pmin}$
(Corollary~\ref{thm:frequency}); the conditional transit time
$\cT(\eps)$ is bounded between positive constants independent of
$\eps$ (Theorem~\ref{thm:avg_transit_nd}, applied with
$P = \Pmin$ via Eq.~\eqref{eq:frequency_sharp}). Since $\cT(\eps)$ lies between two positive constants for small $\eps$, $\log\mu(B(\eps))/\log\eps=\log\Gamma_\eps/\log\eps+\log\cT(\eps)/\log\eps$, and the last term tends to $0$; so $\mu(B(\eps))\mathrel{\SIM}\eps^{\Pmin}$, which by the definitions of $\mathrel{\SIM}$ and $\PWD$ is $\PWD(q)=\Pmin$. Under $\cA$ the only active index is $K+1$, so $\Pmin=\Dim_{K+1}$, and $K+1$ is the index $J$ of Theorem~\ref{thm:general}.
$\cA$ enters through Corollary~\ref{thm:frequency}, whose proof uses
$\Gamma_\eps=\gamma(S_{K+1}(\eps))$, the flux through the one active entry
set; if some $\beta_j$
with $j>K+1$ were also active, the sum
acquires the slivers of the deeper active faces, which need the
upper-bound hypothesis of Assumption~\ref{assum:GUp}; that case is Theorem~\ref{thm:several} below. Nothing in the argument is
three-dimensional: Lemma~\ref{lem:flux_residence},
Corollary~\ref{thm:frequency} and Theorem~\ref{thm:avg_transit_nd} are
each stated and proved for general $N$ and $K$. For the Lorenz origin
$K=1$ and $K+1=2$, recovering $\Pmin=\Dim_2\approx5.435$.
\end{proof}

{\medskip\noindent The limit law below is for $K=1$. We write $u$ for the one unstable coordinate $x_1$, and $P:=\Dim_{K+1}=1+\beta_1/|\beta_{K+1}|$.

\begin{definition}[Trimmed entry set; $K=1$]
\label{def:trimmed}
By the proof of Lemma~\ref{lem:core_areas}, for $K=1$
\[
S_{K+1}(\eps)=\bigl\{x_0\in\partial B(1):\ |x_{K+1,0}|=1,\ |u_0|<\eps^{P}\bigr\}:
\]
a point of the active faces $|x_{K+1,0}|=1$ has all its stable coordinates at most $\eps$ from the time $T_1=\log(1/\eps)/|\beta_{K+1}|$ on, and it reaches $B(\eps)$ exactly when $|u_0|e^{\beta_1T_1}<\eps$, \ie, $|u_0|<\eps^{P}$. For $\vartheta\in(0,1]$ the \textbf{$\vartheta$-trimmed entry set} is
\[
S_{K+1}^{(\vartheta)}(\eps):=\bigl\{x_0\in S_{K+1}(\eps):\ |u_0|<\vartheta\,\eps^{P}\bigr\}.
\]
Since $(\eps\vartheta^{1/P})^{P}=\vartheta\eps^{P}$,
\begin{equation}\label{eq:trim_is_entry}
S_{K+1}^{(\vartheta)}(\eps)=S_{K+1}\bigl(\eps\,\vartheta^{1/P}\bigr),
\end{equation}
an entry set at a smaller scale. In particular its area is $\vartheta\,2^{N}\eps^{P}$. Under Assumption~$\cA$ no other entry set is needed, since the passive faces carry no flux.
\end{definition}

\begin{lem}[Exact transit formula; $K=1$]
\label{lem:transit_exact}
Let $x_0$ be a point of the active faces $|x_{K+1,0}|=1$ whose trajectory reaches $B(\eps)$, with unstable coordinate $u_0\ne0$. Then
\[
T_\eps(x_0)=\frac1{\beta_1}\log\frac{\eps^{P}}{|u_0|}.
\]
Consequently, for $y\ge0$, $\{x_0\in S_{K+1}(\eps):T_\eps(x_0)>y\}=S_{K+1}^{(e^{-\beta_1y})}(\eps)$.
\end{lem}

\begin{proof}
The trajectory is in $B(\eps)$ from the time $T_1=\log(1/\eps)/|\beta_{K+1}|$, when its last stable coordinate reaches $\eps$, until the time $T_2$ with $|u_0|e^{\beta_1T_2}=\eps$, \ie, $T_2=\frac1{\beta_1}\log(\eps/|u_0|)$. So $T_\eps=T_2-T_1=\frac1{\beta_1}\log\bigl(\eps e^{-\beta_1T_1}/|u_0|\bigr)$, and $\eps e^{-\beta_1T_1}=\eps^{1+\beta_1/|\beta_{K+1}|}=\eps^{P}$. Hence $T_\eps>y$ iff $|u_0|<e^{-\beta_1y}\eps^{P}$. (For $u_0=0$ the trajectory converges to $q$ and $T_\eps=\infty$.)
\end{proof}

}

{Theorem~\ref{thm:avg_transit_nd} is what the exponent argument needs: $\cT(\eps)$ is bounded between positive constants, with no power of $\eps$. For $K=1$ the constant can be identified, and more is true: the transit time, conditioned on reaching $B(\eps)$, converges in distribution to an exponential law of rate $\beta_1$. Nothing in this paper uses the distribution, only the fact that the mean carries no power of $\eps$.

\begin{proposition}[The mean transit time when $K=1$]
\label{thm:transit_shell}
Assume $\cL$, $\cA$ and $\cG$, and $K=1$. Then $\cT(\eps)\to1/\beta_1$ as $\eps\to0$, the reciprocal of the unstable exponent, and for every $y\ge0$, $\gamma(\{T_\eps>y\})/\Gamma_\eps\to e^{-\beta_1y}$.
\end{proposition}}

{\begin{proof}
Write $P:=\Dim_{K+1}=\Pmin$. Fix $\eta$ with $0<\eta<2^N\lambda$. By Eq.~\eqref{eq:frequency_sharp} there is $\eps_\eta>0$ such that
\begin{equation}\label{eq:freq_eta}
(2^N\lambda-\eta)\,m^{P}\ \le\ \gamma\bigl(\Up(m)\bigr)\ \le\ (2^N\lambda+\eta)\,m^{P}\qquad\text{for every }m\le\eps_\eta .
\end{equation}
Let $\eps\le\eps_\eta$ and $y\ge0$. By the convention~\eqref{eq:gamma_active_faces}, $\gamma$ is carried by the active faces, and the part of $\Up(m)$ on the active faces is $S_{K+1}(m)$. So $\gamma(\Up(m))=\gamma(S_{K+1}(m))$ for $m\le\eps$, and $\gamma(A)=\gamma(A\cap S_{K+1}(\eps))$ for every $A\subset\Up(\eps)$. Since $\{T_\eps>y\}\subset\{T_\eps>0\}=\Up(\eps)$, Lemma~\ref{lem:transit_exact} and Eq.~\eqref{eq:trim_is_entry} give
\[
\gamma(\{T_\eps>y\})=\gamma\bigl(S_{K+1}^{(e^{-\beta_1y})}(\eps)\bigr)=\gamma\bigl(S_{K+1}(\eps e^{-\beta_1y/P})\bigr)=\gamma\bigl(\Up(\eps e^{-\beta_1y/P})\bigr).
\]
The scale $m=\eps e^{-\beta_1y/P}$ is at most $\eps_\eta$ and $m^{P}=\eps^{P}e^{-\beta_1y}$, so by \eqref{eq:freq_eta}, for every $y\ge0$,
\[
(2^N\lambda-\eta)\,\eps^{P}e^{-\beta_1y}\ \le\ \gamma(\{T_\eps>y\})\ \le\ (2^N\lambda+\eta)\,\eps^{P}e^{-\beta_1y}.
\]
For $y=0$ the middle term is $\Gamma_\eps$. Dividing, $\gamma(\{T_\eps>y\})/\Gamma_\eps$ lies between $\frac{2^N\lambda-\eta}{2^N\lambda+\eta}e^{-\beta_1y}$ and $\frac{2^N\lambda+\eta}{2^N\lambda-\eta}e^{-\beta_1y}$; these bounds are the exponential law. For the mean we use the formula $\int T\,d\gamma=\int_0^\infty\gamma(\{T>y\})\,dy$, valid for every measurable $T\ge0$: write $T(x_0)=\int_0^\infty\mathbf 1[T(x_0)>y]\,dy$ and exchange the two integrals (Fubini). With Lemma~\ref{lem:flux_residence} ($\mu(B(\eps))=\int T_\eps\,d\gamma$) and $\int_0^\infty e^{-\beta_1y}dy=1/\beta_1$,
\[
\frac{(2^N\lambda-\eta)\,\eps^{P}}{\beta_1}\ \le\ \mu(B(\eps))\ \le\ \frac{(2^N\lambda+\eta)\,\eps^{P}}{\beta_1}.
\]
Dividing by $\Gamma_\eps$, the mean $\cT(\eps)=\mu(B(\eps))/\Gamma_\eps$ lies between $\frac{2^N\lambda-\eta}{2^N\lambda+\eta}\cdot\frac1{\beta_1}$ and $\frac{2^N\lambda+\eta}{2^N\lambda-\eta}\cdot\frac1{\beta_1}$ for all $\eps\le\eps_\eta$. Since $\eta$ is arbitrary, $\cT(\eps)\to1/\beta_1$.
\end{proof}}

\section{A tunable solenoid and its cold spot}
\label{sec:solenoid}

{ For the Lorenz origin the flux hypothesis $\cG$ is proved in Appendix~\ref{app:G}, but the proof is long and rests on computer-assisted results. Here is a system in which the formula for the pointwise dimension of a fixed point is
proved directly, without the flux hypothesis, so the pointwise dimension is known exactly, and in which that dimension can be made as large as we like. For a $C^\infty$ version every hypothesis of
Theorem~\ref{thm:general}, including $\cG$, can also be verified. The tunable solenoid, like the Smale--Williams solenoid~\cite{smale1967,williams1974} (Fig.~\ref{fig:sw_vs_square} compares the two),
is a map of a solid torus into itself, a diffeomorphism onto its image (a smooth one-to-one map whose inverse is smooth), whose
attractor is a solenoid; it is uniformly hyperbolic because the base is
expanded and the fibers are contracted. We call the solenoid \emph{tunable} because its parameters can be
chosen independently, within the constraints stated below: the number of times the image winds around the torus (two in this
section; Appendix~\ref{app:solenoid_m} shows that it can be any integer $m\ge2$), the
radial factor $a_0$ at $q$, the height factor $b$, and how far the rectangles shrink
away from $q$. These quantities set $\PWD(q)$ and the Kaplan--Yorke dimension of the attractor
separately. This section has two tunable solenoids. The first is defined below, and Fig.~\ref{fig:solenoid}, in the Introduction, draws it with $\PWD(q)=20$. The second is defined in Section~\ref{sec:solenoid100}, and Fig.~\ref{fig:solenoid100}, in the Introduction, draws it with $\PWD(q)=100$.

\medskip\noindent{\bf\BF The map.} Let $T=S^1\times[-1,1]^2$ with
coordinates $(\theta,r,h)$ (in this section $T$ is the solid torus, not a time; $S^1$ is the circle of angles $\theta$ modulo $2\pi$, and we take $\theta$ in $[0,2\pi)$ or in $(-\pi,\pi]$, as convenient), and
\[
f(\theta,r,h)=\bigl(2\theta,\;a(\theta)\,r+c(\theta),\;b\,h+d(\theta)\bigr),
\]
with $0<b<1/2$ (so that two rectangles of height $2b$ fit
in $[-1,1]$ with room between them), and $a,c,d$ of class $C^1$ with
$0<a(\theta)\le a(0)=:a_0<1$ and $b<a_0$. The coordinate $r$ is the weak stable
direction and $h$ the strong one. The fixed point over $\theta=0$ is
$q=(0,r_q,h_q)$, with $r_q=c(0)/(1-a_0)$ and $h_q=d(0)/(1-b)$. The fiber $\{\theta\}\times[-1,1]^2$ is
mapped to a rectangle of half-length $a(\theta)$ in $r$ and
half-thickness $b$ in $h$. Over each $\theta'$ lie two rectangles, the images of
the fibers over the two preimages of $\theta'$. We require that (E)~for every
$\theta'$ these two rectangles are disjoint and lie in $(-1,1)^2$, so that $f$ is
an embedding of $T$ into its interior; and (Gap)~at $\theta'=0$ the strong
stable line of the fixed point $q$,
$\{\theta=0,\ r=r_q\}$, is at distance at least $g_{\rm gap}>0$ from every rectangle other
than the rectangle of $q$.

Fig.~\ref{fig:solenoid} shows the construction. At $\theta'=0$ the two rectangles
are stacked and span most of the width. As $\theta'$ goes once around, each
rectangle shrinks by a factor~$3$ toward its own end (the upper rectangle toward
the right, the lower toward the left), the two rectangles exchange
heights, and they grow back; so $f(T)$ is one solid torus wrapping twice
around $T$. (The image under $f$ of the part $\pi k\le\theta<\pi(k+1)$ of $T$, $k=0,1$, is a tube that goes once around; we call it the \emph{strand} $k$.) At $\theta'=0$ the other rectangle occupies
$|r|\le a_0$, while the rectangle of $q$ is shifted toward the wall $r=-1$ by
$\delta=(1-a_0^2)/2$. The shift is $\delta\,\psi(\theta)$, where $\psi$ is a
$C^1$ bump in the \emph{preimage} angle, equal to $1$ at $\theta=0$ and to
$0$ for $|\theta|\ge0.12\pi$; it therefore moves only the rectangle of $q$, near
$\theta'=0$, and both strands of $f(T)$ meet continuously there. Then
$r_q=-(1+a_0)/2$, halfway between the wall and the end $-a_0$ of the other
rectangle, which gives~(Gap) with $g_{\rm gap}=(1-a_0)/2$, which is $0.018$ for $a_0=2^{-1/19}$.

\medskip\noindent{\bf\BF The cross-section through $q$, and what can be tuned.} Figure~\ref{fig:solenoid_cross}(a) shows the cross-section $\theta=0$ of the image $f(T)$ for the map of Section~\ref{sec:solenoid100}. The image crosses this plane in two rectangles. The rectangle of $q$ has width $2a_0$ in $r$, and both rectangles have height $2b$ in $h$. Since $\beta_2=\ln a_0$ and $\beta_3=\ln b$ (see ``The fixed point and its exponents'' below), the width of the rectangle of $q$ is $2e^{\beta_2}$ and the height of each rectangle is $2e^{\beta_3}$: the cross-section displays the two contracting exponents of $q$. The expanding exponent, $\beta_1=\ln2$, is set by the number of rectangles, which is the number of times $f(T)$ winds around $T$. All three exponents can be chosen, and so can the sizes of the rectangles away from $q$; this freedom is why we call the map a \emph{tunable solenoid}. With $m$ windings (Appendix~\ref{app:solenoid_m}) the plane $\theta=0$ cuts $f(T)$ in $m$ rectangles and $\beta_1=\ln m$. Figure~\ref{fig:solenoid_cross}(b) sketches such a cross-section: many small rectangles, each of which can be adjusted. Together the rectangles set the dimension of the attractor, and more strands raise that dimension: the Kaplan--Yorke dimension of the attractor is about $1.92$ for the two-strand tunable solenoid of Fig.~\ref{fig:solenoid} and about $2.49$ for the ten-strand tunable solenoid of Appendix~\ref{app:solenoid_m}, while in both $\PWD(q)=20$, a value set by $a_0$ and $m$ alone.

\medskip\noindent{\bf\BF The construction in formulas.} Readers who want only the idea may skip this paragraph and the next; they are here so that the construction can be reproduced exactly. Here is the case
of Fig.~\ref{fig:solenoid}. Write a
preimage angle as $\theta=\pi(k+\tau)$ with $k\in\{0,1\}$ and $0\le\tau<1$.
Then $f$ maps it to the angle $2\pi\tau$, so as $\tau$ runs from $0$ to $1$
the two values of $k$ trace the two strands of $f(T)$ through one turn, and
at $\tau=1$ each strand continues as the other. Everything is built from one
easing curve,
\[
\chi(x)=\tfrac12-\tfrac12\cos\pi x\quad(0\le x\le1),\qquad \chi(x)=0\ \ (x<0),
\qquad \chi(x)=1\ \ (x>1),
\]
which rises from $0$ to $1$ with zero slope at both ends. Below, $\pm$ means
$+$ for $k=0$ and $-$ for $k=1$.
\begin{itemize}
\item \emph{Radial factor:} $a(\theta)=a_0\,s(\tau)$, where
$s(\tau)=1-\frac23\chi(\tau/0.3)$ for $\tau\le\frac12$ and
$s(\tau)=\frac13+\frac23\chi\bigl((\tau-0.7)/0.3\bigr)$ for $\tau\ge\frac12$.
Each rectangle shrinks from half-length $a_0$ to $a_0/3$ during the first $30\%$
of the turn, stays short until $70\%$, and grows back.
\item \emph{Radial center:} $c(\theta)=\pm\bigl(a_0-a(\theta)\bigr)-\delta\,\psi(\theta)$.
The strand with $k=0$ keeps its right end at $r=a_0$, and the strand with
$k=1$ its left end at $r=-a_0$, so shrinking moves them apart.
\item \emph{Height:} $d(\theta)=\pm\bigl(\frac12-\chi((\tau-0.35)/0.3)\bigr)$,
and $b=\frac14$. The rectangles exchange heights between $35\%$ and $65\%$ of the
turn, while they are short and radially apart.
\item \emph{The shift of the rectangle of $q$:}
$\psi(\theta)=\frac12\bigl(1+\cos(\pi\theta/w)\bigr)$ for $|\theta|<w=0.12\pi$
and $\psi=0$ otherwise, with $\delta=(1-a_0^2)/2$. The version without the
shift has $\delta=0$.
\end{itemize}
At $\tau=0$ both rectangles have half-length $a_0$: the rectangle of $q$ ($k=0$) is
centered at $r=-\delta$ and height $\frac12$, the other at $r=0$ and height
$-\frac12$. Hence $r_q=c(0)/(1-a_0)=-\delta/(1-a_0)$ and $h_q=d(0)/(1-b)=\frac23$.
With the shift, $r_q=-(1+a_0)/2$, and the strong stable line of $q$ misses
the other rectangle by $g_{\rm gap}=(1-a_0)/2$: this miss is (Gap). Without the shift, $r_q=0$ and the
line runs through the other rectangle, so (Gap) fails. Condition (E) holds because over every angle the two rectangles
are separated either in height (outside $35$--$65\%$ of the turn) or
radially (between $30\%$ and $70\%$, where they occupy $a_0/3\le r\le a_0$
and $-a_0\le r\le-a_0/3$, and $\psi=0$). The strands join continuously at
the two handovers, $\theta=0$ and $\theta=\pi$: there $a=a_0$,
$c=-\delta\psi$, and the heights agree.

\medskip\noindent{\bf\BF A $C^\infty$ version that is independent of $\theta$
near $q$.} The map just described is $C^1$ but not $C^2$, and it fails to be
$C^2$ at several angles, among them the angle of $q$, where it matters most. At the handover $\theta=0$ a rectangle
that was growing back toward one end continues as a rectangle shrinking toward
the other end, so the radial center behaves like $+C\tau^2$ on one side and
$-C\tau^2$ on the other. So the $C^2$ linearizing coordinates of
Assumption~$\cL$ cannot exist at $q$: in such coordinates $f$ would be
linear, hence $C^2$. The proof of Proposition~\ref{prop:solenoid} does not
mind, since it uses only Lipschitz bounds, but the hypotheses of the main
theorem do. Two changes repair the lack of smoothness. First, use an easing curve that is flat
to all orders at both ends; then at every junction all derivatives match,
and the map is $C^\infty$. Second, hold every rectangle still for a moment around
$\theta'=0$: the rectangles keep their full length, and the rectangle of $q$ keeps its
full shift, until $2\%$ of the turn has passed, and they are back in place
$2\%$ before the turn ends. Then $a$, $c$ and $d$ are constant within
$w_0=0.02\pi$ of the two handovers $\theta=0$ and $\theta=\pi$: at $\theta=0$, the fiber
of $q$, and equally at the other preimage of $\theta'=0$, $\theta=\pi$. So no point at which the map fails to be smooth
remains, and none maps to $\theta'=0$. Near $q$ the map is simply
\[
f(\theta,r,h)=\bigl(2\theta,\;a_0r+c(0),\;bh+d(0)\bigr).
\]
In coordinates centered at $q$, $(\theta,\,r-r_q,\,h-h_q)$, the map is exactly linear, $(2\theta,\,a_0(r-r_q),\,b(h-h_q))$: the linearizing coordinates that
the main theorem assumes are a translation, and there is nothing to prove.
Nothing at $\theta'=0$ changes, so $q$, the gap, the exponents and
$\PWD(q)=\Dim_2$ are as before, and (E) and (Gap) still hold, since the rectangles
move in the same windows of the turn. Only the average of $\ln s$ changes,
from $-0.724$ to $-0.716$, so the Kaplan--Yorke dimension changes
slightly: for $\PWD(q)=20$ it goes from $1.911$ to $1.922$. The figures, and the numbers given below, are for the $C^\infty$ version.

In formulas (this too may be skipped): replace $\chi$ by the standard easing
curve
\[
\chi_\infty(x)=\frac{\phi(x)}{\phi(x)+\phi(1-x)},\qquad
\phi(x)=e^{-1/x}\ \ (x>0),\qquad \phi(x)=0\ \ (x\le0),
\]
which is $C^\infty$ and has all its derivatives equal to $0$ at $x=0$ and
$x=1$; let the shrinking run from $2\%$ to $30\%$ of the turn and the growing
from $70\%$ to $98\%$, \ie,
$s_\infty(\tau)=1-\frac23\chi_\infty\bigl((\tau-0.02)/0.28\bigr)$ for
$\tau\le\frac12$ and $s_\infty(\tau)=\frac13+\frac23\chi_\infty\bigl((\tau-0.7)/0.28\bigr)$
for $\tau\ge\frac12$; and replace $\psi$ by
$\psi_\infty(\theta)=1-\chi_\infty\bigl((|\theta|-w_0)/(w-w_0)\bigr)$, which equals
$1$ for $|\theta|\le w_0$ and $0$ for $|\theta|\ge w$. The height $d$ is
already constant outside $35$--$65\%$ of the turn.

\medskip\noindent{\bf\BF Rectangular cross-sections, and what can be
tuned.} Unlike the Smale--Williams solenoid~\cite{smale1967,williams1974}, whose torus and image have
circular cross-sections (Fig.~\ref{fig:sw_vs_square}), here both the torus $T$ and its image $f(T)$ have
rectangular cross-sections: $r$ is the radial coordinate of the torus, $h$
its height. Rectangular cross-sections make three quantities
independent. The height factor $b$ sets the height $2b$ of every rectangle, and
we keep it constant in $\theta$. The wrapping number is the number of
times $f(T)$ winds around $T$, here two. The radial factor $a(\theta)<1$ can be as close
to $1$ as we like at $q$, where $a(0)=a_0$, but away from $q$ it must shrink,
here to $a_0/3$ (any factor below $1/2$ would do), so that the strands of
$f(T)$ separate radially and can pass one another in height. $\PWD(q)$
depends only on $a_0$, while the Kaplan--Yorke dimension of the attractor depends
on the average of $\ln a$, which the shrinking away from $q$
dominates; for two strands the Kaplan--Yorke dimension does not depend on $b$ (the factor $b$ enters only when the first two exponents of the attractor have a positive sum, as for ten strands). So as $a_0\to1$, $\PWD(q)\to\infty$ while $\dim X$ barely moves:
it goes from $1.92$ at $\PWD(q)=20$ to $1.96$ at
$\PWD(q)=100$~($a_0=0.9930$; the second tunable solenoid, of Section~\ref{sec:solenoid100}, is a different map that also has $\PWD(q)=100$). These dimensions are Kaplan--Yorke values, computed from the exponents
$\ln 2$, $\ln a_0+\langle\ln s\rangle$ and $\ln b$ of $\mu$, where
$\langle\ln s\rangle=-0.716$ is the average of $\ln s$ over a turn; they equal
the dimension of $\mu$ if the Kaplan--Yorke conjecture holds for this map,
which we have not proved.

\medskip\noindent{\bf\BF The fixed point and its exponents.} The fixed point $q=(0,r_q,h_q)$ was defined with the map; it is the only fixed point. The derivative is $Df=\left(\begin{smallmatrix}2&0&0\\ a'(\theta)r+c'(\theta)&a(\theta)&0\\ d'(\theta)&0&b\end{smallmatrix}\right)$. $Df$ is block
lower-triangular with diagonal $(2,a(\theta),b)$, so the exponents of $q$
are $\beta_1=\ln 2$, $\beta_2=\ln a_0$, $\beta_3=\ln b$, and the candidate dimensions
are
\[
\Dim_2=1+\frac{\ln 2}{\ln(1/a_0)},\qquad
\Dim_3=2+\frac{\ln 2-\ln(1/a_0)}{\ln(1/b)} .
\]

{\medskip\noindent{\bf\BF Hyperbolicity and the physical measure.} We call $\theta$ the \emph{base} coordinate and the squares $\{\theta\}\times[-1,1]^2$ the \emph{fibers}. Let $F_\theta(r,h):=(a(\theta)r+c(\theta),\,bh+d(\theta))$ be the \emph{fiber map}, so that $f(\theta,x)=(2\theta,F_\theta(x))$ for $x=(r,h)$. The base map $\theta\mapsto2\theta$ doubles lengths, and every $F_\theta$ shrinks distances at least by the factor $a_0<1$. This combination of stretching and shrinking is uniform hyperbolicity, as defined in the Introduction. Two points of one fiber approach each other under iteration, so the fibers are the stable manifolds (the \emph{stable leaves}). The attractor is $X=\bigcap_{n\ge0}f^n(T)$. It is compact, it contains $q$, and $f(X)=X$: $f(X)\subset X$ because $f(f^n(T))=f^{n+1}(T)\subset f^n(T)$, and $X\subset f(X)$ because a point of $X$ lies in $f^{n+1}(T)$ for every $n$, so its one preimage lies in $f^n(T)$ for every $n$, \ie, in $X$. Volume contracts, since $\det Df=2ab<2b<1$.

The map has a physical measure $\mu$, which is constructed in Appendix~\ref{app:sol:measure}. We use two of its properties. (i)~$\mu$ is invariant, $\mu(f^{-1}(A))=\mu(A)$; since $f$ is one-to-one, also $\mu(f^n(A))=\mu(A)$ for $A\subset T$. (ii)~The projection of $\mu$ to the circle is Lebesgue measure divided by $2\pi$: the time average of a function of $\theta$ alone is its average along $\theta,2\theta,4\theta,\dots$, and for almost every $\theta$ these angles are uniformly distributed on the circle. Over an angle $\theta'$ the set $f^n(T)$ consists of $2^n$ disjoint rectangles, one for each angle $\theta$ with $2^n\theta=\theta'$; we call them the \emph{depth-$n$ pieces} over $\theta'$. By (i) and (ii), the depth-$n$ pieces over an arc $I$ that come from one arc $J$ of such angles, $|J|=2^{-n}|I|$, have total mass $\mu(J\times[-1,1]^2)=2^{-n}|I|/2\pi$: they carry the fraction $2^{-n}$ of the mass over $I$. The preimages $\theta'/2,\theta'/4,\dots$ of a small angle $\theta'$ are the \emph{branch of $q$}; the depth-$n$ piece they give has length at most $2a_0^n$ in $r$. The Lyapunov exponents of the attractor (Introduction) are $\ln2$, the average $\langle\ln a\rangle$ of $\ln a(\theta)$ over the circle, and $\ln b$; since $b<1/2$ its K-Y dimension is less than $3$.}

\medskip\noindent{\bf\BF Which direction is $\beta_3$, and why it is
passive.} The fiber over $\theta=0$ is invariant and the fiber map there is
diagonal, so at $q$ the two stable directions are coordinate axes:
$\beta_2=\ln a_0$ belongs to the radial coordinate $r$, and $\beta_3=\ln b$
to the height $h$. In the notation of Definition~\ref{defn:active_passive},
$E_2$ is the part of the fiber $\{\theta=0\}$ near $q$, and $E_3$, the points
that converge to $q$ at the fastest exponential rate, $\ln b$, is the height segment
$\{\theta=0,\ r=r_q\}$ through $q$. So $\beta_3$ is passive exactly when the
attractor intersects this segment only at $q$, and this single intersection is what we show.

{Let $p=(0,r_q,h)\in X$. Over $\theta'=0$ the set $f(T)$ is the union of the two rectangles, and by~(Gap) the other rectangle has no point with $r=r_q$. So $p$ is on the rectangle of $q$: $p=f(p_1)$ with $p_1$ in the fiber over $\theta=0$, and $p_1\in X$ because $f(X)=X$ and $f$ is one-to-one. Solving $a_0r_1+c(0)=r_q$ and $bh_1+d(0)=h$ with $r_q=a_0r_q+c(0)$, $h_q=bh_q+d(0)$ gives $p_1=\bigl(0,\,r_q,\,h_q+(h-h_q)/b\bigr)$: a point of the same segment, with its height offset multiplied by $1/b$. Repeating, $X$ has a point with offset $(h-h_q)/b^k$ for every $k$. Offsets are at most $2$ in absolute value because $X\subset T$; hence $h=h_q$ and $p=q$. By contrast $\beta_2$ is active. $X$ has points over every angle, so it has a point $x\neq q$ in the fiber over $\theta=0$ (on the other rectangle). The fiber map $F_0$ is one-to-one, fixes $q$, and maps $X\cap\{\theta=0\}$ into itself. So the points $F_0^n(x)$ are points of $X$ other than $q$, and they converge to $q$. For large $n$ they lie in $E_2$, and they are not in $E_3$ by what was just shown.}

Passivity is what makes $q$ cold. If layers of $X$ crossed the segment near
$q$, we would expect them to add mass of order $\eps^{\Dim_3}$, and $\Dim_3\approx2.47$ is far
below $\Dim_2=20$. Condition~(Gap) is a convenient sufficient condition, and
stronger than needed: passivity needs only that the segment miss the points
of $X$ on the other rectangles, not the rectangles themselves. The weaker condition holds even without the shift $\delta$. At mid-turn the two rectangles are shrunk toward
opposite ends, leaving $|r|<a_0/3$ empty. The other rectangle at $\theta'=0$ is
the image of the fiber over $\theta=\pi$ under $F_\pi(r,h)=(a_0r,\,bh-\frac12)$,
since $a(\pi)=a_0$ and $c(\pi)=0$, which multiplies $r$ by $a_0$. So at $\theta'=0$ the other rectangle
carries points of $X$ only where $|r|\ge a_0^2/3$, and the segment through $q$,
now at $r_q=0$, misses them by at least $a_0^2/3=0.31$ (the actual distance
is $0.33$); the computation described under ``How cold'' with $\delta=0$
again gives slope $20.00$, as Proposition~\ref{prop:solenoid} predicts,
since it assumes only that $\beta_3$ is passive. Figure~\ref{fig:annulus} shows the cold spot that results,
for $a_0=0.85$ and no shift, projected onto the annulus $(\theta,r)$.

\begin{figure*}[!tbp]
\centering
\includegraphics[width=0.95\textwidth]{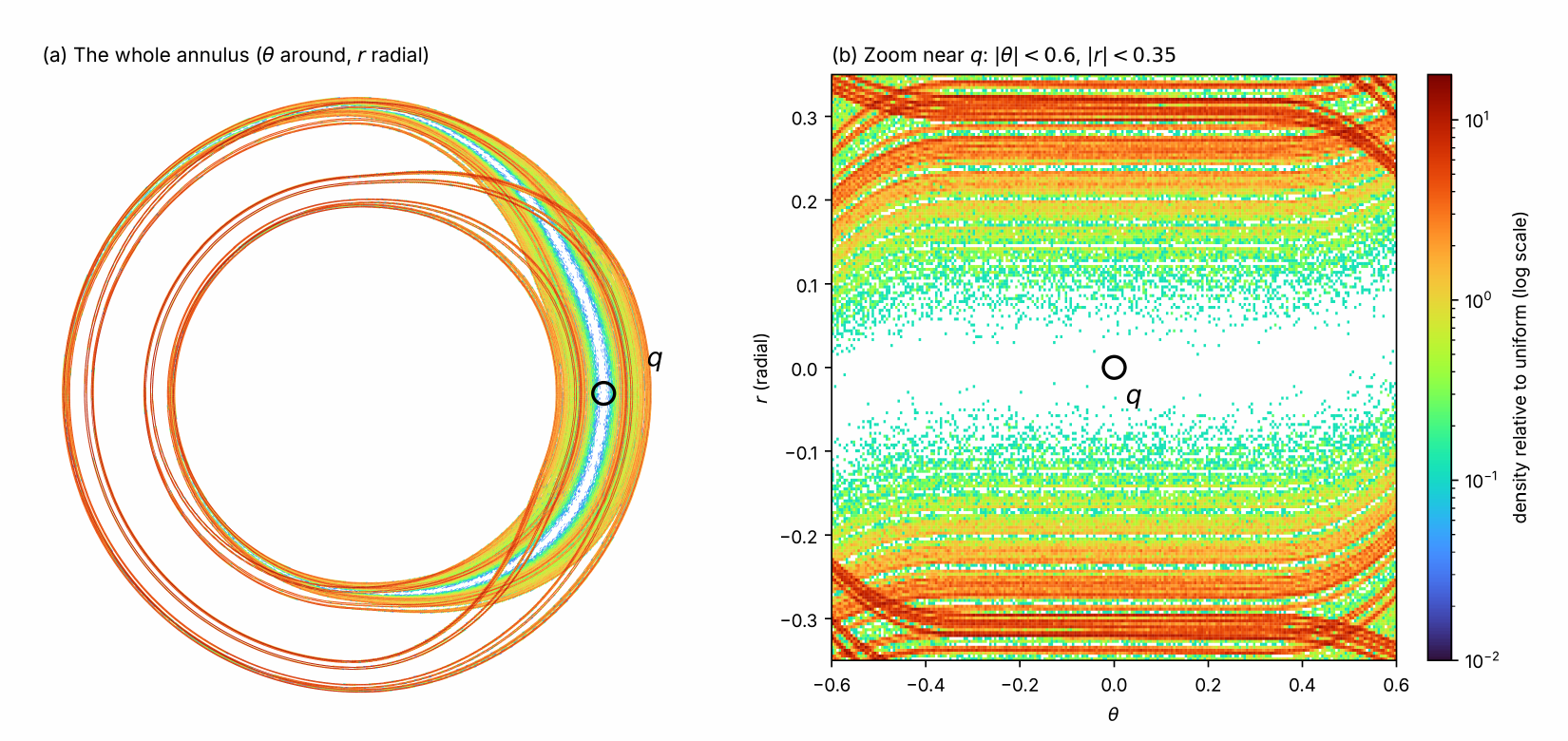}%
\caption[The cold spot of a tunable solenoid]{\label{fig:annulus}{\bf\BF The cold spot of a tunable
solenoid.} The physical measure of the solenoid ($C^\infty$ version) with $m=2$, $a_0=0.85$,
$b=1/4$ and no shift ($\delta=0$, so $q=(0,0,2/3)$), projected onto the
annulus $(\theta,r)$; the height $h$ is ignored. Color: density relative to
uniform, on a logarithmic scale. \panel{a}~The whole annulus; the circle marks $q$.
\panel{b}~Zoom near $q$. Here $\PWD(q)=1+\ln2/\ln(1/0.85)\approx5.27$ by
Proposition~\ref{prop:solenoid}, while the
attractor's Kaplan--Yorke dimension is about $1.79$. At $\theta=0$ the other layers stay at
radial distance about $0.29$ from $q$ (at least $a_0^2/3=0.24$), because at mid-turn the rectangles are
shrunk toward opposite ends and leave the middle empty; so $q$ also has
pointwise dimension $5.27$ in this projection, since the upper bound in
the proof uses only $\theta$ and $r$, and it sits in an empty lens
inside the attractor. The $6\times10^6$ points are drawn from the
physical measure up to an error below $10^{-8}$: $\theta$ uniform, and $(r,h)$ obtained by composing $120$
slice maps along backward branches chosen at random with equal probability; each slice map contracts by at least the factor $a_0$, so the result depends on the starting point by at most $2a_0^{120}<10^{-8}$.
A computed trajectory would not do, since in double precision
$\theta\mapsto2\theta$ discards one binary digit per step.}
\end{figure*}
For ten strands the shift is needed. The other rectangles at $\theta'=0$ are images of the fibers over the angles $2\pi j/10$, and the points of $X$ over those angles lie on rectangles that are only partly shrunk (at $10\%$ of the turn, $s=0.93$), so they spread over most of the width; without the shift the segment through $q$ intersects their pieces of $X$ at every level of refinement we computed. The  computation then gives $\mu(B(10^{-2}))\ge1\times10^{-8}$, and between $\eps=10^{-2}$ and $10^{-2.5}$ a slope of at most $4.5$: far from $20$. This slope is finite-scale evidence that without the shift the exponent is not $\Dim_2$, not a proof. (We do not claim that this supports the value $\Dim_3\approx2.73$.) (The bounds are loose there, because many pieces of $X$ lie in the box.)

The gap survives small perturbations: a $C^1$-small change of $f$ moves the
rectangles, $q$ and its strong stable manifold only slightly, so $\beta_3$ stays
passive; for perturbations that are not skew products (maps $(\theta,x)\mapsto(\phi(\theta),F_\theta(x))$, in which the new angle depends only on the old one) the passivity of $\beta_3$ needs an argument, which Appendix~\ref{app:sol:perturb} gives. The attractor has Kaplan--Yorke dimension $1.92<2$, so the count of
Section~\ref{sec:robust_dim}, in its form for maps, which says that two sets can intersect robustly only if their dimensions add up to at least the dimension of the space, predicts the same
conclusion, $\dim X+\dim E_3<3$. For ten strands (Appendix~\ref{app:solenoid_m}) the attractor has
Kaplan--Yorke dimension $2.49$, the count does not apply, and $\beta_3$ is passive because
of the gap.

\begin{proposition}
\label{prop:solenoid}
Assume (E), and that $\beta_3$ is passive at $q$: the strong stable
segment $\{\theta=0,\ r=r_q\}$ intersects $X$ only at $q$, as (Gap) guarantees.
Let $B(\eps)=\{|\theta|,|r-r_q|,|h-h_q|<\eps\}$, the box of half-side $\eps$ about $q$. Then $\mu(B(\eps))/\eps^{\Dim_2}$ stays between two positive constants as $\eps\to0$.
In particular $\PWD(q)=\Dim_2=1+\ln 2/\ln(1/a_0)$. (Boxes and Euclidean
balls give the same exponent, since the coordinates $(\theta,r,h)$ are
smooth near $q$ with nonsingular derivative.)
\end{proposition}

{\noindent\emph{Proof.} We use the properties (i) and (ii) of $\mu$ and the fiber maps $F_\varphi$ of the paragraph ``Hyperbolicity and the physical measure''.

\emph{Notation.} For $x=(r,h)$ put $|x|:=\max\{|r|,|h|\}$, and write $q$ also for the point $(r_q,h_q)$ of the fiber. Angles are taken in $(-\pi,\pi]$. For $|\theta|<\pi$ and $k\ge0$ put $\theta_k:=\theta/2^k$, so that $\theta_0=\theta$; for $k\ge1$ these are the preimages of $\theta$ along the branch of $q$. Let
\[
F^{(n)}_\theta:=F_{\theta_1}\circ F_{\theta_2}\circ\cdots\circ F_{\theta_n},\qquad\text{so that}\qquad f^n(\theta_n,x)=(\theta,F^{(n)}_\theta x),
\]
and for an arc $I\subset(-\pi,\pi)$ of length $|I|$ let $2^{-n}I:=\{\theta/2^n:\theta\in I\}$, an arc of length $2^{-n}|I|$, and
\[
X_n(I):=f^n\bigl(2^{-n}I\times[-1,1]^2\bigr)=\bigl\{(\theta,F^{(n)}_\theta x):\theta\in I,\ x\in[-1,1]^2\bigr\}.
\]
By (i) and (ii),
\begin{equation}\label{eq:sol_piece}
\mu\bigl(X_n(I)\bigr)=\mu\bigl(2^{-n}I\times[-1,1]^2\bigr)=\frac{|I|}{2\pi}\,2^{-n}.
\end{equation}
Since $\Dim_2-1=\ln2/\ln(1/a_0)$,
\begin{equation}\label{eq:sol_2n}
2^{-n}=(a_0^{\,n})^{\Dim_2-1}.
\end{equation}
Let $L>0$ be a common Lipschitz constant of $a$, $c$ and $d$ for the distance on the circle; so $|a(\varphi)-a(0)|\le L|\varphi|$ for $|\varphi|\le\pi$, and likewise for $c$ and $d$. Then $|F_\varphi(x)-F_\varphi(x')|\le a_0|x-x'|$, because $a(\varphi)\le a_0$ and $b<a_0$; and $|F_\varphi(x)-F_0(x)|\le2L|\varphi|$ for $x\in[-1,1]^2$.

\emph{Lower bound.} In $F^{(n)}_\theta$ replace the maps $F_{\theta_k}$ by $F_0$, one at a time. The $k$-th replacement changes the result by at most $a_0^{k-1}\cdot2L|\theta|2^{-k}$, so $|F^{(n)}_\theta x-F_0^nx|\le2L|\theta|$. Since $F_0(q)=q$, $|F_0^nx-q|\le a_0^n|x-q|\le2a_0^n$. So every point of $X_n(I)$ over $\theta$ has $|r-r_q|$ and $|h-h_q|$ at most $2L|\theta|+2a_0^n$. Let $\eps<1$. Take $I=\{|\theta|<\eps/(4L+1)\}$ and let $n$ be the least integer with $2a_0^n\le\eps/2$. Then $X_n(I)\subset B(\eps)$, and $a_0^n>a_0\eps/4$ because $n$ is the least. By \eqref{eq:sol_piece} and \eqref{eq:sol_2n},
\[
\mu(B(\eps))\ \ge\ \frac{\eps}{(4L+1)\pi}\,2^{-n}\ \ge\ \frac{(a_0/4)^{\Dim_2-1}}{(4L+1)\pi}\,\eps^{\Dim_2}.
\]

\emph{Upper bound.} Let $T':=\{(\varphi,x)\in T:|\varphi|\ge3\pi/4\}$, the part
of $T$ over the angles within $\pi/4$ of $\pi$, and $X':=X\cap f(T')$: the
points of $X$ with $|\theta|\le\pi/2$ whose preimage has the angle
$\theta/2+\pi$, \ie, the points of $X$ on the other rectangle. $X'$ is compact.
A point of $X'$ with $\theta=0$ and $r=r_q$ would be a point of $X$ on the
strong stable segment, hence $q$ by passivity; but $q$ lies on the rectangle of
$q$, which by (E) is disjoint from the other rectangle. So there are
$g'_{\rm gap}>0$ and $\theta_*\in(0,\pi/2]$ such that
\begin{equation}\label{eq:sol_gap}
|r-r_q|\ge g'_{\rm gap}\qquad\text{for every point of $X'$ with }|\theta|\le\theta_* .
\end{equation}
(Otherwise $X'$ would contain points $y_j$ whose angles tend to $0$ and whose
$r$-coordinates tend to $r_q$; as $X'$ is compact, a limit point of them would
be a point of $X'$ with $\theta=0$ and $r=r_q$. Under (Gap) one may take
$g'_{\rm gap}=g_{\rm gap}/2$.) Put $C_1:=2(1+2L)$ and
$\eps_0:=\min\{\theta_*,\ a_0/(2L),\ g'_{\rm gap}/C_1\}$. Let $\eps<\eps_0$ and $p=(\theta,r,h)\in X\cap B(\eps)$. Since $f(X)=X$ and $f$ is one-to-one, $p_k:=f^{-k}(p)$ is a point of $X$ for every $k$. Let $\rho_k$ be the distance from $r_q$ of the $r$-coordinate of $p_k$; so $\rho_0<\eps$. Suppose $p_{k-1}$ has the angle $\theta_{k-1}$ and $\rho_{k-1}<g'_{\rm gap}$. As $|\theta_{k-1}|\le|\theta|<\theta_*$, \eqref{eq:sol_gap} shows that $p_{k-1}\notin X'$, so $p_k\notin T'$. The angle of $p_k$ is $\theta_k$ or $\theta_k+\pi$, and $\theta_k+\pi$ is within $\pi/4$ of $\pi$; so it is $\theta_k$. Subtracting $r_q=a_0r_q+c(0)$ from the $r$-coordinate of $p_{k-1}=f(p_k)$,
\[
\rho_{k-1}\ \ge\ a(\theta_k)\rho_k-|a(\theta_k)-a_0|\,|r_q|-|c(\theta_k)-c(0)|\ \ge\ a(\theta_k)\rho_k-2L|\theta|2^{-k}.
\]
Solving for $\rho_k$ and repeating, $\rho_k\le(\rho_0+2L|\theta|)\big/\bigl(a(\theta_1)\cdots a(\theta_k)\bigr)$. Since $a(\theta_j)\ge a_0-L|\theta|2^{-j}$ and $|\theta|<a_0/(2L)$, the product is at least $a_0^k\bigl(1-\sum_jL|\theta|2^{-j}/a_0\bigr)\ge a_0^k/2$ (because $\prod_j(1-x_j)\ge1-\sum_jx_j$ when $0\le x_j\le1$). Hence
\[
\rho_k\le C_1\,\eps\,a_0^{-k}\qquad\text{as long as }\rho_0,\dots,\rho_{k-1}<g'_{\rm gap}.
\]
Let $n\ge1$ be the largest integer with $C_1\eps a_0^{-(n-1)}<g'_{\rm gap}$. By induction $p_k$ has the angle $\theta_k$ for every $k\le n$, so $p=f^n(p_n)\in X_n\bigl((-\eps,\eps)\bigr)$. Thus $X\cap B(\eps)\subset X_n((-\eps,\eps))$, and $a_0^n\le C_1\eps/g'_{\rm gap}$ because $n$ is the largest. Now $\mu(X)=1$: by~(i), $\mu(f^n(T))=\mu(T)=1$ for every $n$, and the sets $f^n(T)$ decrease to $X$. So \eqref{eq:sol_piece} and \eqref{eq:sol_2n} give
\[
\mu(B(\eps))\ \le\ \frac{\eps}{\pi}\,2^{-n}\ \le\ \frac1\pi\Bigl(\frac{C_1}{g'_{\rm gap}}\Bigr)^{\Dim_2-1}\eps^{\Dim_2}.
\]
Only the upper bound uses passivity, and it uses only the coordinates $\theta$ and $r$.\qed

}
Without passivity, layers of $X$ on other rectangles would cross the strong
stable segment near $q$, and we would expect them to add mass of order
$\eps^{\Dim_3}$, far more than $\eps^{\Dim_2}$; such mass would follow from
Theorem~\ref{thm:general} if $\beta_3$ were active and $\cG$ held with $\cJ=3$.

\medskip\noindent{\bf\BF The hypotheses of Theorem~\ref{thm:general}
also hold.} The proof needs neither the linearizing coordinates of
Assumption~$\cL$ nor the flux hypothesis~$\cG$. For the $C^\infty$ version
both hold, as Proposition~\ref{prop:solenoid_hyp} in Appendix~\ref{app:solenoid_proofs} verifies, so the solenoid
satisfies every hypothesis of Theorem~\ref{thm:general}, in the form for maps of Theorem~\ref{thm:gen}. The linearizing
coordinates are just coordinates centered at $q$, since the map is linear
near $q$. In this paper the flux measure $\gamma$ and the transverse flux $g$ are defined for flows (Section~\ref{sec:theorem}). For a map, Appendix~\ref{app:general} (Section~\ref{app:gen:maps}) defines them after turning the map into a flow (Section~\ref{sec:setup}), and it is in that sense that $\cG$ is verified in Appendix~\ref{app:sol:hyp}. And $\cG$ holds for a reason one can see: the base measure is
uniform in $\theta$ and the measures on the fibers vary continuously with
$\theta$, so the distribution function of the transverse flux has a positive, finite derivative at the
unstable coordinate $0$; near $0$ the transverse flux is even absolutely continuous, with
bounded density. This solenoid is one of the two examples in this paper in which
$\cG$ is proved rather than assumed; the other is the Lorenz origin (Appendix~\ref{app:G}).

\medskip\noindent{\bf\BF How cold.} For a target value $D$ choose
$a_0=2^{-1/(D-1)}$; $a_0=0.9642$ gives $D=20$ and $a_0=0.9930$
gives $D=100$, while the attractor's Kaplan--Yorke dimension stays below $2$. In
Fig.~\ref{fig:solenoid}, $\PWD(q)=20$ and the attractor has Kaplan--Yorke dimension
about $1.92$. Since $\mu$ is explicit, $\mu(B(\eps))$ can be computed
without simulating trajectories. For each of $41$ angles across the box,
the mass of the fiber inside the box is bracketed between lower and upper
bounds, by refining the pieces of $X$ until the mass not yet resolved is
below $0.1\%$ of the mass found; the integral over the angle is then a
$41$-point midpoint sum. The fiber masses are certified; the angular sum is
not.
Fig.~\ref{fig:solenoid_mu} shows the result. From $\eps=10^{-2}$
to $10^{-4}$ the computed $\mu(B(\eps))$ at $q$ falls from
$4.67\times10^{-22}$ to $5.22\times10^{-62}$, a slope of $19.98$,
and $\mu(B(\eps))/\eps^{20}$ stays between $4.4\times10^{18}$ and
$5.3\times10^{18}$, as the proposition predicts; the ratio is not constant, so the slope between two values of $\eps$ is not exactly $20$; at a
typical point the slope over $10^{-4}\le\eps\le10^{-1}$ is about
$1.74$,
below the Kaplan--Yorke value $1.92$; over this range the slope has
not settled, and we have not proved that the dimension of $\mu$ equals the
Kaplan--Yorke value. A direct simulation would see the depletion at $q$ but not its exponent:
at $\eps=0.1$ the box about $q$ has measure $4\times10^{-4}$, about six times
less than a box about a typical point, and at $\eps=0.03$ it has measure
$5\times10^{-12}$, so a trajectory of $10^9$ steps would almost certainly
never enter it.

\begin{figure}[!tbp]
\centering
\includegraphics[width=\columnwidth]{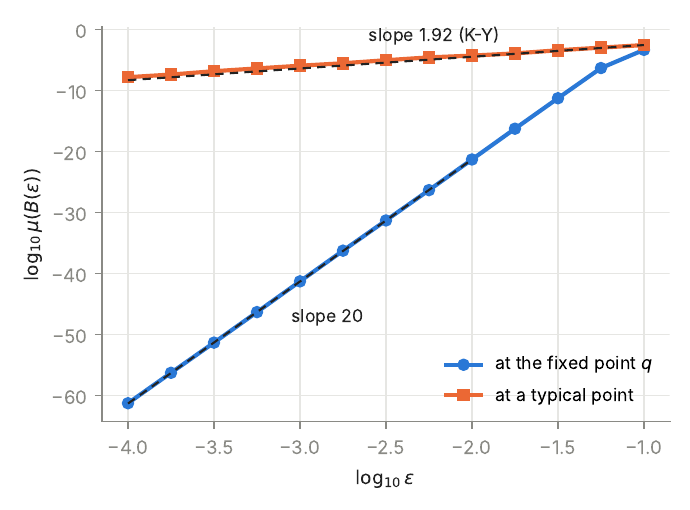}
\caption[$\mu(B(\eps))$ for the tunable solenoid with $\PWD(q)=20$]{\label{fig:solenoid_mu}{\bf\BF $\mu(B(\eps))$ for the tunable solenoid of
Fig.~\ref{fig:solenoid}.} Computed without sampling: the fiber masses are bracketed to $0.1\%$, and the
integral over the angle is a midpoint sum (see text). At $q$ the slope is $19.98$ for $\eps\le10^{-2}$, close to the value $20$ of
Proposition~\ref{prop:solenoid}; for larger $\eps$ the box also contains part
of the other rectangle. At a typical point the slope is about
$1.74$ over this
range, against the Kaplan--Yorke value $1.92$.}
\end{figure}

}

\subsection{A second tunable solenoid, with $\PWD(q)=100$}
\label{sec:solenoid100}

The solenoid above was built so that every hypothesis of Theorem~\ref{thm:general}, including the flux hypothesis, could be verified. If one asks only for the value of $\PWD(q)$, there is a shorter route: at a fixed point of a uniformly hyperbolic attractor with exactly one active exponent, the pointwise dimension is given by our formula with no hypothesis on the flux (Theorem~\ref{thm:uh-one} in Section~\ref{sec:uh_attractors}; Appendix~\ref{app:uh:example} verifies its hypotheses for the map below). Figure~\ref{fig:solenoid100} shows a second tunable solenoid, a different map from the first, designed so that the coldness of $q$ can be seen. The map has the same form as before, $f(\theta,r,h)=(2\theta,\ a(\theta)r+c(\theta),\ bh+d(\theta))$ on the solid torus $|r|\le1$, $|h|\le1$, now with $b=1/5$. Write $\theta=\pi(k+\tau)$ with $k\in\{0,1\}$ and $0\le\tau<1$. Let $\chi_\infty$ be the $C^\infty$ easing curve of Section~\ref{sec:solenoid} ($\chi_\infty(x)=0$ for $x\le0$ and $\chi_\infty(x)=1$ for $x\ge1$), and set $\chi_1:=\chi_\infty(\tau/0.3)$, $\chi_2:=\chi_\infty((\tau-0.35)/0.3)$, $\chi_3:=\chi_\infty((\tau-0.7)/0.3)$. With $\tfrac14\le a_0<1$, $r_q=-0.6$ and $c_q=(1-a_0)r_q$,
\begin{equation}\label{eq:solenoid100_map}
\begin{aligned}
k=0:&\quad a=a_0-(a_0-\tfrac14)\chi_1,\quad c=c_q-(0.7+c_q)\chi_1+1.4\,\chi_3,\quad d=-0.55\,(1-2\chi_2),\\
k=1:&\quad a=\tfrac14+(a_0-\tfrac14)\chi_3,\quad c=0.7-(0.7-c_q)\chi_3,\quad d=0.55\,(1-2\chi_2).
\end{aligned}
\end{equation}
These functions are $C^\infty$ on the circle. The map $f$ sends the solid torus into its interior and is one-to-one, because the two rectangles over each angle are disjoint: for $\tau\le0.35$ and for $\tau\ge0.65$ their centers are at the heights $0.55$ and $-0.55$, and each rectangle has half-thickness $b=0.2$; for $0.3\le\tau\le0.7$ they occupy $-0.95\le r\le-0.45$ and $0.45\le r\le0.95$. The fixed point is $q=(0,\,r_q,\,-0.6875)$, with the three exponents $\ln2>\ln a_0>\ln b$. The cross-section $\theta=0$ of the image consists of two rectangles. One is the image of the cross-section through $q$, squeezed in $r$ only by the factor $a_0$. The other is the image of the opposite cross-section, $\theta=\pi$; it is squeezed to a quarter of the width and lies on the outer side, at $0.45\le r\le0.95$, far from $r_q$. So a trajectory that has left the neighborhood of $\theta=0$ returns to it far from $q$. No point of the attractor other than $q$ lies on the strong stable manifold $\{\theta=0,\ r=r_q\}$ of $q$. The second rectangle does not reach the strong stable manifold. A point $(0,r_q,h)$ of the attractor on the first rectangle is the image of the point $(0,\,r_q,\,h_q+(h-h_q)/b)$ of the attractor, with $h_q=-0.6875$, as for the first solenoid. Repeating, the height offset $(h-h_q)/b^k$ would be at most $2$ for every $k$, so $h=h_q$. Hence $\ln b$ is passive, $\ln a_0$ is the only active exponent, and
\[
\PWD(q)\;=\;1+\frac{\ln 2}{\ln(1/a_0)} .
\]
For $a_0=2^{-1/99}\approx0.993$, $\PWD(q)$ is $100$, while the Kaplan--Yorke dimension of the attractor is about $1.60$; as $a_0$ varies over $\tfrac14\le a_0<1$, $\PWD(q)$ takes every value from $3/2$ upward.

{\medskip\noindent{\bf\BF The fixed point is cold for every $a_0>1/4$.} Let $\langle\ln a\rangle=\frac1{2\pi}\int_0^{2\pi}\ln a(\theta)\,d\theta$. The physical measure $\mu$ of this map has properties (i) and (ii) of Section~\ref{sec:solenoid}, for the same reasons, and its Lyapunov exponents are $\ln2$, $\langle\ln a\rangle$ and $\ln b$, as for the first tunable solenoid. Since $\tfrac14\le a(\theta)\le a_0$ for every $\theta$, and $a(\theta)=\tfrac14$ on $70\%$ of the circle, $\ln b<\ln\tfrac14\le\langle\ln a\rangle\le0.7\ln\tfrac14<-\ln2$. So the Kaplan--Yorke dimension of the attractor is
\[
D_{\rm KY}=1+\frac{\ln2}{|\langle\ln a\rangle|}.
\]
\begin{proposition}[$q$ is cold]
\label{prop:sol100_cold}
For the map of this section with $\tfrac14<a_0<1$, the upper pointwise dimension of $\mu$ is at most $D_{\rm KY}$ at $\mu$-almost every point, and $D_{\rm KY}<\PWD(q)$. So $q$ is a cold point. If $\PWD(q)>D_{\rm KY}+1$, then $q$ is very cold. The lower pointwise dimension of $\mu$ is at least $1$ at every point of the attractor; so if $\PWD(q)\le2$, \ie, if $a_0\le\tfrac12$, then $q$ is slightly cold.
\end{proposition}
Computed by quadrature from the formula for $a$ (not from a simulation), $D_{\rm KY}$ rises from $3/2$ at $a_0=\tfrac14$, where it equals $\PWD(q)$ and the Proposition says nothing, to $1.601$ at $a_0=2^{-1/99}$, and it stays below $1.602$ for every $a_0<1$. The condition $\PWD(q)>D_{\rm KY}+1$ for a very cold point holds for $a_0>0.642$, where $\PWD(q)=2.56$ and $D_{\rm KY}=1.56$ (by quadrature); without quadrature, the bound $D_{\rm KY}\le1+\ln2/(0.7\ln4)<1.715$ gives it for $a_0\ge0.668$. The solenoid of Fig.~\ref{fig:solenoid100}, with $\PWD(q)=100$, is very cold. For $\tfrac12<a_0\le0.642$ we do not know whether $q$ is slightly or very cold. The proof uses only the upper bound; we do not prove that $D_{\rm KY}$ is the pointwise dimension at typical points, which is the Kaplan--Yorke conjecture for this map.

\begin{proof}
Since $a(\theta)<a_0$ on an arc when $a_0>\tfrac14$, $\langle\ln a\rangle<\ln a_0$, and so $D_{\rm KY}<1+\ln2/\ln(1/a_0)=\PWD(q)$.

For the upper bound, let $\theta_j$ be the angle of $f^{-j}(x)$, $j\ge0$, for $x\in X$ ($f$ is one-to-one). Since the fiber maps contract, these angles determine $x$, and by (i) and (ii) the sequence $(\theta_j)$ has, under $\mu$, the distribution of the natural extension of $\theta\mapsto2\theta$ with Lebesgue measure, which is ergodic. So, by the Birkhoff ergodic theorem, $w_n:=\prod_{j=1}^na(\theta_j)$ satisfies $\frac1n\ln w_n\to\langle\ln a\rangle$ for $\mu$-almost every $x$. Fix such an $x$ and $n\ge1$. Let $J'$ be the arc of length $2^{-n}w_n$ centered at $\theta_n$, and $P=f^n(J'\times[-1,1]^2)$. Then $x\in P$, and $\mu(P)=\mu(J'\times[-1,1]^2)=2^{-n}w_n/2\pi$ by (i) and (ii). The angles of $P$ form the arc $2^nJ'$, of length $w_n$, centered at $\theta_0$. Over each of these angles $P$ is a rectangle. Its width in $r$ is $2\prod_{j=1}^na(\theta'_j)$, where the angles $\theta'_j$ of its branch satisfy $|\theta'_j-\theta_j|\le2^{-j}w_n$; if $L$ is a Lipschitz constant of $\ln a$, the width is at most $2e^{Lw_n}w_n\le4w_n$ for large $n$. Its height is $2b^n\le2w_n$, since $b<\tfrac14\le a$. As the angle moves across $2^nJ'$ the rectangle moves by at most $Cw_n$, with $C$ depending only on the derivatives of $a$, $c$ and $d$: the derivative of the $r$-coordinate of $f^n$ with respect to the initial angle is at most $\sum_{k=0}^{n-1}2^k\max|a'r+c'|<2^n\max|a'r+c'|$, and $J'$ has length $2^{-n}w_n$; the same holds for $h$. So $P$ lies in the ball about $x$ of radius $C'w_n$, with $C'$ independent of $n$, and
\[
\mu\bigl(B(x,C'w_n)\bigr)\ \ge\ \frac{2^{-n}w_n}{2\pi}.
\]
Since $w_{n+1}\ge w_n/4$ and $\frac1n\ln w_n\to\langle\ln a\rangle<0$, the last inequality gives $\limsup_{\eps\to0}\ln\mu(B(x,\eps))/\ln\eps\le(\ln2+|\langle\ln a\rangle|)/|\langle\ln a\rangle|=D_{\rm KY}$.

For the lower bound, every ball $B(x,\eps)$ lies in the set of points whose angle is within $C''\eps$ of the angle of $x$, with $C''$ depending only on the distance used. By (i) and (ii) the angle of a point is distributed under $\mu$ as $d\theta/2\pi$, so $\mu(B(x,\eps))\le C''\eps/\pi$, and $\liminf_{\eps\to0}\ln\mu(B(x,\eps))/\ln\eps\ge1$ at every point $x$ of the attractor. Hence $\PWD(q)$ exceeds the pointwise dimension at typical points by at most $\PWD(q)-1=\ln2/\ln(1/a_0)$, which is at most $1$ when $a_0\le\tfrac12$.
\end{proof}
}

\section{Uniformly hyperbolic attractors}
\label{sec:uh_attractors}

{For the tunable solenoids of Section~\ref{sec:solenoid} the formula was proved directly, without the flux hypothesis. Their attractors are uniformly hyperbolic, and for uniformly hyperbolic attractors of maps more is true. At a fixed point $q$ of a uniformly hyperbolic attractor of a map, if exactly one stable level is active, the pointwise dimension of $q$ is given by the formula, with no hypothesis on the measure near $q$ (Theorem~\ref{thm:uh-one}). With several active levels, the lower and upper pointwise dimensions lie between two bounds given by the fastest and the slowest exponential rates at which points of the attractor approach $q$ (Lemma~\ref{lem:uh-bounds}). Flows are not included: a uniformly hyperbolic attractor of a flow contains no steady state. For a periodic orbit of a flow one works with the first-return map $R$ of a small Poincar\'e section $\Sigma$ through a point $p$ of the orbit (the Poincar\'e return map). The measure $\mu$ of the flow induces a flux measure $\gamma_\Sigma$ on $\Sigma$, defined as in Eq.~\eqref{eq:flux_measure} with $\Sigma$ in the place of $\partial_{\rm in}B(1)$; it is invariant under $R$ near $p$, and the pointwise dimension of $\mu$ at $p$ is $1$ plus the pointwise dimension of $\gamma_\Sigma$ at $p$ (Corollary~\ref{cor:flow_point}). So the flow case is reduced to a fixed point of a map. We expect the proofs of Theorem~\ref{thm:uh-one} and Lemma~\ref{lem:uh-bounds} to apply to the pair $(R,\gamma_\Sigma)$, but we have not written that out.

$F$ is a $C^{2}$ diffeomorphism from an open set of $\R^{N}$ onto its image (or of a manifold). A
\emph{hyperbolic attractor} is a compact set $X$ with $F(X)=X$ such that: the tangent spaces over $X$ split
continuously and invariantly as $E^{s}\oplus E^{u}$ (\ie, $\R^{N}=E^{s}(x)\oplus E^{u}(x)$ for every $x\in X$, the two subspaces depend continuously on $x$, and $DF(x)$ maps $E^{s}(x)$ onto $E^{s}(F(x))$ and $E^{u}(x)$ onto $E^{u}(F(x))$), with $\|DF^{n}|E^{s}\|\le C\vartheta^{n}$ and
$\|DF^{-n}|E^{u}\|\le C\vartheta^{n}$ for some $\vartheta<1$ and all $n\ge0$; there is an open $U\supset X$, with compact closure in the domain of $F$, with
$F(\overline U)\subset U$ and $X=\bigcap_{n\ge0}F^{n}(U)$; and $F|X$ is topologically transitive (some point of $X$ has a forward orbit that is dense in $X$). Let
$K=\dim E^{u}\ge1$ and $N-K=\dim E^{s}\ge1$. (The dimension of $E^{u}(x)$ does not depend on $x$: it is locally constant by continuity, constant along orbits by invariance, and one orbit is dense.) Such a set is what we call a uniformly hyperbolic attractor. For $x\in X$ let $J^{u}(x):=|\det(DF(x)|E^{u}(x))|$, the factor by which $DF(x)$ multiplies $K$-dimensional volume on $E^{u}(x)$; the volumes on $E^{u}(x)$ and on $E^{u}(F(x))$ are those of the Euclidean metric.

\medskip\noindent{\bf\BF The fixed point.}
Let $q\in X$ be a fixed point. Its \emph{exponents} are the logarithms of the moduli of the eigenvalues of
$DF(q)$, counted with multiplicity: $\beta_1\ge\cdots\ge\beta_K>0>\beta_{K+1}\ge\cdots\ge\beta_N$. Here
$E^{u}(q)$ and $E^{s}(q)$ are the sums of the generalized eigenspaces for the moduli greater and less than $1$,
so $q$ is a saddle with exactly $K$ unstable exponents, and
\[
J^{u}(q)=e^{S_u},\qquad S_u:=\beta_1+\cdots+\beta_K>0 .
\]
($S_u$ is the total unstable exponent $\sigma_0$ of Section~\ref{sec:setup} and Appendix~\ref{app:gen:setting}; the constants called $\varsigma_0$ and $\varsigma_1$ in Appendix~\ref{app:uh} are different numbers.) 
Let $b_1>b_2>\cdots>b_L$ be the distinct values of the stable exponents $\beta_{K+1},\dots,\beta_N$; we call
them the \emph{levels}. So $b_1=\beta_{K+1}$ and $b_L=\beta_N$.

We write $d^{-}(q)$ and $d^{+}(q)$ for the lower and upper limits of $\log\mu(B(\eps,q))/\log\eps$ as
$\eps\to0$, where $B(\eps,q)$ is the Euclidean ball; $\PWD(q)$ exists when they are equal. If
$B'(\eps)$ is another family of sets with $B(\eps/C_0,q)\subset B'(\eps)\subset B(C_0\eps,q)$ for some
constant $C_0$, then $d^{\pm}(q)$ can be computed with $B'(\eps)$ instead: the logarithm of a constant
does not matter in the limit.

\medskip\noindent{\bf\BF The rates.} A point $x\ne q$ of $X$ whose forward orbit converges to $q$ does so at the exponential rate of one of the levels: $\frac1n\log|F^nx-q|\to b_j$ for some $j$ (Lemma~\ref{lem:uh-rates} in Appendix~\ref{app:uh}), and such points exist. We write $b_{\rm slow}$ and $b_{\rm fast}$ for the slowest and the fastest of the rates that occur. In the terms of Definition~\ref{defn:active_passive}, a level is active when some point of $X$ other than $q$ converges to $q$ at exactly that rate; so $b_{\rm slow}$ and $b_{\rm fast}$ are the weakest and the strongest active levels.

{\begin{theorem}[One active level]\label{thm:uh-one}
Let $X$ be a hyperbolic attractor of a $C^{2}$ diffeomorphism $F$, with SRB measure $\mu$, and let $q\in X$ be
a fixed point. If exactly one stable level of $q$ is active, then by the generic ordering (stated after Definition~\ref{defn:active_passive}) it is the weakest level, $\beta_{K+1}$, and $\PWD(q)$ exists and equals the candidate dimension of Eq.~\eqref{eq:candidates},
\[
\PWD(q)=\Dim_{K+1}=K+\frac{\beta_1+\cdots+\beta_K}{|\beta_{K+1}|}.
\]
This formula holds in particular if the strong stable manifold $W_2$ of $q$ (the points that converge to $q$ at one of the exponential rates $b_2,\dots,b_L$; Appendix~\ref{app:uh}) intersects $X$ only at $q$, or if $q$ has only one stable level, as when the stable bundle is one-dimensional; on a surface it gives
$\PWD(q)=1+\beta_1/|\beta_2|$.
\end{theorem}

Theorem~\ref{thm:uh-one} follows from a lemma that allows any number of active levels.

\begin{lem}[Several active levels]\label{lem:uh-bounds}
Let $X$, $F$, $\mu$ and $q$ be as in Theorem~\ref{thm:uh-one}. Then
\[
K+\frac{\beta_1+\cdots+\beta_K}{|b_{\rm fast}|}\ \le\ d^{-}(q)\ \le\ d^{+}(q)\ \le\ K+\frac{\beta_1+\cdots+\beta_K}{|b_{\rm slow}|}.
\]
\end{lem}

By the generic ordering the weakest level $b_1=\beta_{K+1}$ is active, so $b_{\rm slow}=\beta_{K+1}$ and the upper bound is $\Dim_{K+1}$, whatever the number of active levels.

\begin{corollary}[Periodic points]\label{cor:uh-per}
Let $q\in X$ have period $p$. Then Theorem~\ref{thm:uh-one} and Lemma~\ref{lem:uh-bounds} hold at $q$ with $F$
replaced by $F^{p}$. The exponents of $q$ for $F^{p}$ are $p$ times its exponents per iterate (the logarithms of the moduli of the eigenvalues of $DF^{p}(q)$, divided by $p$), so the ratios in the bounds and in the formula are the same for both.
\end{corollary}
}

The proofs are in Appendix~\ref{app:uh}. The second tunable solenoid of Section~\ref{sec:solenoid100} is an example: Appendix~\ref{app:uh:example} verifies the hypotheses of Theorem~\ref{thm:uh-one} for it, and the theorem gives $\PWD(q)=100$.}
\section{Several active exponents}
\label{sec:several}\label{subsec:several}

{Corollary~\ref{cor:PWD_shell} uses Assumption~$\cA$ in one place: under $\cA$ all the flux into $B(\eps)$ passes through the single entry set $S_{K+1}(\eps)$ (Corollary~\ref{thm:frequency}). When several stable exponents are active, a trajectory can start on the face of a deeper active exponent and arrive through the face of a weaker one. Such starting points form the slivers of Section~\ref{sec:theorem}, and Assumption~$\cG$ does not control the flux through them. One further hypothesis controls that flux, and with it we prove Theorem~\ref{thm:general} for flows whose exponents are real and distinct. Throughout this section we assume $\cL$ and $\cP$. By the generic ordering of Section~\ref{subsec:active_eigenvectors}, the active indices are $K+1,\dots,M$, where $M$ is the last active index; and $\cJ$ is an active index with $\Dim_\cJ=\Pmin$, as in Assumption~$\cG$.

For a stable index $l$ write $Y_l:=\operatorname{span}(e_1,\dots,e_{l-1})$, let $y_l(x):=(x_1,\dots,x_{l-1})$ be the coordinates of $x$ that are less stable than $x_l$, and define the \textbf{transverse flux at $l$},
\[
g_l(S):=\gamma\bigl(\{x\in\partial_{\rm in}B(1): y_l(x)\in S\}\bigr),\qquad S\subseteq Y_l .
\]
For $l=\cJ$ and $S\subseteq\operatorname{int}B_Y$ this measure is the transverse flux $g$ of Eq.~\eqref{eq:transverse_flux}, because the points of $\partial B(1)$ with $y_\cJ(x)\in S$ are the points of $S\times\partial E_\cJ$. A \textbf{centered box} in $Y_l$ is a set $R=\{y\in Y_l:|y_i|\le w_i\ \text{for}\ i<l\}$; the numbers $w_i>0$ are its \textbf{half-widths}.

\begin{assumption}[$\cG^{\rm UpBnd}$: no crowding at the active faces]
\label{assum:GUp}
For every active index $l$ there are constants $C_l,\eta_l>0$ such that
\[
g_l(R)\le C_l\operatorname{Leb}(R)
\]
for every centered box $R$ in $Y_l$ whose half-widths are all at most $\eta_l$.
\end{assumption}

Appendix~\ref{app:general} states Assumption~$\cG^{\rm UpBnd}$ with blocks in place of coordinates, for complex and repeated exponents and for maps. At each active index it asks less than Assumption~$\cG$ asks at $\cJ$ (an upper bound, and no limit), but it asks the bound for centered boxes of every shape, because the slivers have shapes outside the family $\delta\cdot A$ of Assumption~$\cG$. Under $\cA$ it is not needed (Corollary~\ref{cor:PWD_shell}).

\begin{lem}[No flux near the passive directions]
\label{lem:passive_boundary}
There is $r_0>0$ such that the set $G_0$ of points $x\in\partial_{\rm in}B(1)$ with $|x_i|<r_0$ for every $i\le M$ satisfies $\gamma(G_0)=0$.
\end{lem}

\begin{proof}
If $M=N$, every point of $\partial B(1)$ has $\max_{i\le N}|x_i|=1$, and $G_0$ is empty for $r_0=1$. Let $M<N$. The set $E_{M+1}$ consists of the points of $B(1)$ with $x_i=0$ for every $i\le M$. Since $\beta_{M+1}$ is passive, $E_{M+1}$ contains no point of $X$ other than $q$, and $q\notin\partial B(1)$. So the compact set $X\cap\partial B(1)$ and the closed set $E_{M+1}$ are disjoint, and the sup-norm distance $r_0$ between them is positive. A point $x$ of $\partial B(1)$ is at distance at most $\max_{i\le M}|x_i|$ from $E_{M+1}$ (set its first $M$ coordinates to zero), so no point of $X$ lies in $G_0$. Since $X$ is invariant, no trajectory through a point of $G_0$ intersects $X$. Hence the slab $\pi([-T,0],G_0)$ does not intersect $X=\operatorname{supp}\mu$, and $\gamma(G_0)=\mu(\pi([-T,0],G_0))/T=0$ by Eq.~\eqref{eq:flux_measure}.
\end{proof}

\begin{theorem}[Several active exponents]
\label{thm:several}
Let $q$ be a hyperbolic saddle steady state of a flow on $\R^N$ with $K$ unstable directions, $1\le K<N$, and exponents $\beta_1>\cdots>\beta_K>0>\beta_{K+1}>\cdots>\beta_N$ real and distinct. Assume $\cL$, $\cP$, $\cG$ and $\cG^{\rm UpBnd}$ (Assumptions~\ref{assum:L}, \ref{assum:P}, \ref{assum:G} and~\ref{assum:GUp}). Then
\[
\Gamma_\eps=\gamma\bigl(\Up(\eps)\bigr)\mathrel{\SIM}\eps^{\Pmin}
\qquad\text{and}\qquad
\mu\bigl(B(\eps)\bigr)\mathrel{\SIM}\eps^{\Pmin},
\]
\ie, $\PWD(q)=\Pmin=\min\{\Dim_i: i\ \text{active}\}$. More precisely, $\Gamma_\eps/\eps^{\Pmin}$ stays above a positive constant as $\eps\to0$, and for every $\eta>0$, $\Gamma_\eps\le\eps^{\Pmin-\eta}$ for all small $\eps$.
\end{theorem}

\begin{proof}
\emph{Lower bound.} Let $x\in\partial B(1)$ satisfy $|x_i|<\eps^{1+\beta_i/|\beta_\cJ|}$ for every $i<\cJ$. Then the sup norm of $x$ is attained at a coordinate $x_j$ with $j\ge\cJ$, so $x$ lies on a stable face, and $x\in\partial_{\rm in}B(1)$. Put $t_*:=\log(1/\eps)/|\beta_\cJ|$. A stable coordinate with $K<i<\cJ$ has $|x_i|<\eps^{1-|\beta_i|/|\beta_\cJ|}$, so $|x_i|e^{\beta_it}<\eps$ for $t\ge t_*$. A stable coordinate with $i\ge\cJ$ has $|x_i|\le1$ and $|\beta_i|\ge|\beta_\cJ|$, so $|x_i|e^{\beta_it}<\eps$ for $t>t_*$. An unstable coordinate has $|x_i|e^{\beta_it}<\eps$ for $t\le t_*$, and by continuity also for $t$ slightly larger than $t_*$. So at times slightly after $t_*$ the trajectory of $x$ is in the interior of $B(\eps)$; before that it has not left $B(1)$, because its unstable coordinates stay below $\eps$ up to $t_*$ and its stable coordinates decrease. Hence $x\in\Up(\eps)$. With $\delta':=(\eps/2)^{1+\beta_1/|\beta_\cJ|}$, the box $Q_{\delta'}$ of Eq.~\eqref{eq:tube_def} has half-widths $(\eps/2)^{1+\beta_i/|\beta_\cJ|}<\eps^{1+\beta_i/|\beta_\cJ|}$, so the tube $T_{\delta'}$ is contained in $\Up(\eps)$ and $\Gamma_\eps\ge g(Q_{\delta'})$. Assumption~$\cG$ with $A=B_Y$ gives $g(Q_{\delta'})/\operatorname{Leb}(Q_{\delta'})\to\Lambda$, and $\operatorname{Leb}(Q_{\delta'})=2^{\cJ-1}(\eps/2)^{\Pmin}$. These facts give the lower bound: $\liminf_{\eps\to0}\Gamma_\eps/\eps^{\Pmin}\ge2^{\cJ-1-\Pmin}\Lambda>0$.

\emph{Upper bound.} Lemma~\ref{lem:sharp_upper} below, whose proof does not use Theorem~\ref{thm:several}, gives a constant $C$ with $\Gamma_\eps\le C\eps^{\Pmin}\log(1/\eps)$ for all small $\eps$. Given $\eta>0$, $C\log(1/\eps)\le\eps^{-\eta}$ for all small $\eps$, so $\Gamma_\eps\le\eps^{\Pmin-\eta}$.

\emph{The pointwise dimension.} Write $P:=\Pmin$ and fix $\eta\in(0,P)$. By the two bounds there is $\eps_\eta>0$ with $m^{P+\eta}\le\Gamma_m\le m^{P-\eta}$ for $0<m\le\eps_\eta$. Let $\eps\le\eps_\eta$ and $\ell>0$. By Lemma~\ref{lem:transit_depth}, and since $x_0\in\Up(m')$ exactly when the depth $m(x_0)$ is less than $m'$,
\[
\Up\bigl(\eps e^{-\ell/\kappa_s}\bigr)\subseteq\{x_0:T_\eps(x_0)\ge\ell\},\qquad
\{x_0:T_\eps(x_0)>\ell\}\subseteq\Up\bigl(\eps e^{-\ell/\kappa_w}\bigr).
\]
Indeed, a point of $\Up(\eps e^{-\ell/\kappa_s})$ has depth $c\eps$ with $c<e^{-\ell/\kappa_s}$, so $T_\eps(x_0)\ge\kappa_s\log(1/c)>\ell$; and if $T_\eps(x_0)>\ell$, the trajectory reaches $B(\eps)$, its depth is $c\eps$ with $c<1$, and $\kappa_w\log(1/c)\ge T_\eps(x_0)>\ell$ gives $c<e^{-\ell/\kappa_w}$. (A trajectory with depth $0$ converges to $q$; then $T_\eps=\infty$ and the point lies in every $\Up(m')$.) By Lemma~\ref{lem:flux_residence} and Fubini's theorem, $\mu(B(\eps))=\int T_\eps\,d\gamma=\int_0^\infty\gamma(\{T_\eps>\ell\})\,d\ell=\int_0^\infty\gamma(\{T_\eps\ge\ell\})\,d\ell$. So
\[
\mu\bigl(B(\eps)\bigr)\le\int_0^\infty\bigl(\eps e^{-\ell/\kappa_w}\bigr)^{P-\eta}d\ell=\frac{\kappa_w}{P-\eta}\,\eps^{P-\eta},
\qquad
\mu\bigl(B(\eps)\bigr)\ge\int_0^\infty\bigl(\eps e^{-\ell/\kappa_s}\bigr)^{P+\eta}d\ell=\frac{\kappa_s}{P+\eta}\,\eps^{P+\eta}.
\]
Taking logarithms and dividing by $\log\eps<0$ shows that the $\liminf$ and the $\limsup$ of $\log\mu(B(\eps))/\log\eps$ as $\eps\to0$ lie in $[P-\eta,P+\eta]$. Since $\eta$ was arbitrary, the limit exists and equals $P$.
\end{proof}

\medskip\noindent{\bf\BF What the theorem does and does not give.} The upper bound is the only place where $\cG^{\rm UpBnd}$ is used, and the lower bound uses $\cG$ only through $\liminf>0$ for one box. Theorem~\ref{thm:several} gives $\Gamma_\eps$ only up to factors $\eps^{\pm\eta}$. Theorem~\ref{thm:several_duration} below removes these factors, and bounds the mean transit time, when $\Pmin$ is attained at only one active index. With exactly one active exponent, Corollary~\ref{cor:PWD_shell} gives more: the same value of $\PWD(q)$ without $\cG^{\rm UpBnd}$, two-sided bounds on $\Gamma_\eps$ and on the mean transit time with no condition on ties, and, for $K=1$, the limit $1/\beta_1$ of the mean transit time (Proposition~\ref{thm:transit_shell}). Theorem~\ref{thm:several} assumes that the exponents are real and distinct and that no passive exponent is weaker than an active one. Theorem~\ref{thm:gen} in Appendix~\ref{app:general} proves the same formula for maps and for complex and repeated exponents, under the same two flux hypotheses.}

{\medskip\noindent{\bf\BF The mean duration of a visit.} Theorem~\ref{thm:several} determines $\Gamma_\eps$ and $\mu(B(\eps))$ only up to factors $\eps^{\pm\eta}$, so that theorem leaves open whether the mean duration $\cT(\eps)=\mu(B(\eps))/\Gamma_\eps$ of a visit stays bounded. The next theorem shows that the mean duration stays bounded, and bounded away from $0$, unless two active exponents have the same, smallest, candidate dimension.

\begin{theorem}[Mean duration of a visit; several active exponents]
\label{thm:several_duration}
Assume the hypotheses of Theorem~\ref{thm:several}, and assume that $\Pmin$ is attained at only one active index. Then, as $\eps\to0$, each of the three quantities
\[
\frac{\Gamma_\eps}{\eps^{\Pmin}},\qquad\frac{\mu\bigl(B(\eps)\bigr)}{\eps^{\Pmin}},\qquad\cT(\eps)
\]
stays between two positive constants.
\end{theorem}

\noindent By Proposition~\ref{prop:ordering}, $\Pmin$ is attained at two active indices only when $\beta_1+\cdots+\beta_J=0$ for the index $J$ of that proposition and $J<M$; then $\Dim_J=\Dim_{J+1}=\Pmin$, and no third active index attains $\Pmin$. So the extra assumption excludes only exponents that satisfy one linear equation; presumably such a tie is an event of probability zero, and we do not need the tie case. The proof of Theorem~\ref{thm:several_duration} rests on two lemmas: the first extends Assumption~$\cG^{\rm UpBnd}$ from centered boxes to a larger family of sets, and the second bounds $\Gamma_\eps$ without the factor $\eps^{-\eta}$ of Theorem~\ref{thm:several}.

A set $D\subseteq Y_l$ is \textbf{descending} if $y\in D$ and $|y'_i|\le|y_i|$ for every $i<l$ imply $y'\in D$. Every centered box is descending, and so is every union of centered boxes.

\begin{lem}[Flux through a descending set]
\label{lem:descending}
Assume $\cG^{\rm UpBnd}$, let $l$ be an active index, and let $C_l$ and $\eta_l$ be as in Assumption~\ref{assum:GUp}. Let $D\subseteq Y_l$ be a descending Borel set such that every point of $D$ has $|y_i|\le\eta_l/2$ for every $i<l$. Then $g_l(D)\le4^{\,l-1}C_l\Leb(D)$.
\end{lem}

\begin{proof}
Put $n:=l-1$, the dimension of $Y_l$. For $k=(k_1,\dots,k_n)\in\mathbb Z^n$ let $c_k$ be the set of points $y$ with $2^{-k_i-1}<|y_i|\le2^{-k_i}$ for every $i$, and let $R_k$ be the centered box with half-widths $2^{-k_1},\dots,2^{-k_n}$. The sets $c_k$ are disjoint, every point with no zero coordinate lies in one of them, $c_k\subseteq R_k$, and $\Leb(R_k)=2^n\Leb(c_k)$.

Suppose that $c_k$ contains a point $y$ of $D$. A point $y'$ of $R_k$ has $|y'_i|\le2^{-k_i}<2|y_i|$ for every $i$, so $y'/2\in D$, because $D$ is descending; hence $R_k\subseteq2D:=\{2z:z\in D\}$. The half-widths of $R_k$ are less than $2|y_i|\le\eta_l$, so Assumption~$\cG^{\rm UpBnd}$ gives $g_l(R_k)\le C_l\Leb(R_k)$. Now sum over the $k$ for which $c_k$ meets $D$. These sets $c_k$ are disjoint subsets of $2D$, and $\Leb(2D)=2^n\Leb(D)$, so
\[
g_l\bigl(\{y\in D:\ y_i\ne0\ \text{for every } i\}\bigr)\le\sum_kg_l(R_k)\le2^nC_l\sum_k\Leb(c_k)\le2^nC_l\Leb(2D)=4^nC_l\Leb(D).
\]
For each $i$, the points of $D$ with $y_i=0$ lie, for every $m\ge1$, in the centered box with half-width $2^{-m}\eta_l/2$ in direction $i$ and $\eta_l/2$ in the other directions. The Lebesgue measure of that box tends to $0$ as $m\to\infty$, so by Assumption~$\cG^{\rm UpBnd}$ the points of $D$ with $y_i=0$ have $g_l$-measure $0$.
\end{proof}

\begin{lem}[The hitting rate without the factor $\eps^{-\eta}$]
\label{lem:sharp_upper}
Assume the hypotheses of Theorem~\ref{thm:several}. If $\Pmin$ is attained at only one active index, then $\Gamma_\eps/\eps^{\Pmin}$ stays bounded as $\eps\to0$. Otherwise $\Gamma_\eps/\bigl(\eps^{\Pmin}\log(1/\eps)\bigr)$ stays bounded.
\end{lem}

\noindent The proof of Theorem~\ref{thm:several} takes its upper bound from Lemma~\ref{lem:sharp_upper}.

\begin{proof}
Put $L:=\log(1/\eps)$ and $\sigma:=\beta_1+\cdots+\beta_K$, and, as in the proof of Proposition~\ref{prop:ordering}, $s_i:=\beta_1+\cdots+\beta_i$. Fix $\rho>0$ with $\rho\le\frac12$, $\rho\le r_0$ (Lemma~\ref{lem:passive_boundary}), and $\rho\le\eta_l/2$ for every active index $l$; and let $\eps<\rho$.

\emph{A partition of $\Up(\eps)$.} Let $x\in\Up(\eps)$. At some time $t\ge0$ the trajectory of $x$ is in the interior of $B(\eps)$, so $|x_i|e^{\beta_it}<\eps$ for every $i$; in particular every unstable coordinate of $x$ is less than $\eps$. The point $x$ lies on a stable face, so some stable coordinate has $|x_j|=1\ge\rho$. Let $l(x)$ be the smallest stable index $j$ with $|x_j|\ge\rho$, and let $U_l$ be the set of points $x\in\Up(\eps)$ with $l(x)=l$. Then $\Gamma_\eps=\sum_l\gamma(U_l)$, the sum running over the stable indices $l$.

\emph{Passive $l$.} Every active index is smaller than $l$, because the active indices are $K+1,\dots,M$. So every point of $U_l$ has $|x_i|<\rho\le r_0$ for every $i\le M$. In other words, $U_l\subseteq G_0$, and $\gamma(U_l)=0$ by Lemma~\ref{lem:passive_boundary}.

\emph{Active $l$: from flux to area.} Let $D_l$ be the set of points $y\in Y_l$ with $|y_j|<\rho$ for $K<j<l$ for which there is a time $t\ge0$ with $|y_i|e^{\beta_it}<\eps$ for every $i<l$ and $\rho\,e^{\beta_lt}<\eps$. If $x\in U_l$ and $t$ is as above, then $\rho\,e^{\beta_lt}\le|x_l|e^{\beta_lt}<\eps$; so $y_l(x)\in D_l$, and $\gamma(U_l)\le g_l(D_l)$. The set $D_l$ is open and descending, and its points have $|y_i|<\eps<\eta_l/2$ for $i\le K$ and $|y_j|<\rho\le\eta_l/2$ for $K<j<l$. Lemma~\ref{lem:descending} gives
\begin{equation}\label{eq:UL_bound}
\gamma(U_l)\le4^{\,l-1}C_l\Leb(D_l).
\end{equation}

\emph{The area of $D_l$.} Put $n:=l-K-1$, the number of stable coordinates of $Y_l$, and for $y\in Y_l$
\[
T(y):=\max\Bigl\{\frac{\log(\rho/\eps)}{|\beta_l|},\ \max_{K<j<l,\ y_j\ne0}\frac{\log(|y_j|/\eps)}{|\beta_j|}\Bigr\}.
\]
The conditions on the stable coordinates in the definition of $D_l$ hold exactly for $t>T(y)$, and $T(y)>0$. The unstable coordinates increase with $t$, so the conditions on them hold at some $t>T(y)$ exactly when $|y_i|e^{\beta_iT(y)}<\eps$ for every $i\le K$. Hence $D_l$ is the set of $y$ with $|y_j|<\rho$ for $K<j<l$ and $|y_i|<\eps e^{-\beta_iT(y)}$ for $i\le K$, and integrating out the unstable coordinates,
\[
\Leb(D_l)=(2\eps)^K\int_{(-\rho,\rho)^n}e^{-\sigma T(y)}\,dy
\]
(for $n=0$ the integral is to be read as $e^{-\sigma\log(\rho/\eps)/|\beta_l|}$). Let $\tau_0:=\log(\rho/\eps)/|\beta_l|$, the least value of $T$. Write $e^{-\sigma T(y)}=\sigma\int_{T(y)}^\infty e^{-\sigma\tau}d\tau$ and exchange the two integrals:
\[
\int_{(-\rho,\rho)^n}e^{-\sigma T(y)}\,dy=\sigma\int_{\tau_0}^\infty e^{-\sigma\tau}V(\tau)\,d\tau,
\]
where
\[
V(\tau):=\Leb\bigl\{y\in(-\rho,\rho)^n:T(y)\le\tau\bigr\}=\prod_{K<j<l}2\min\{\rho,\eps e^{|\beta_j|\tau}\},
\]
because for $\tau\ge\tau_0$ the inequality $T(y)\le\tau$ means $|y_j|\le\eps e^{|\beta_j|\tau}$ for every $K<j<l$. The function $V$ is nondecreasing, and $V(\tau)\le2^n\prod_{K<j<l}\min\{1,\eps e^{|\beta_j|\tau}\}$. With $c:=\log(1/\rho)/|\beta_l|$ we have $\tau_0=L/|\beta_l|-c$. Replace $\tau$ by $\tau-c$ and use $V(\tau-c)\le V(\tau)$; then put $\tau=L\theta$, so that $e^{-\sigma\tau}=\eps^{\sigma\theta}$ and $\min\{1,\eps e^{|\beta_j|\tau}\}=\eps^{\max\{0,1-|\beta_j|\theta\}}$. Substituting gives
\begin{equation}\label{eq:DL_integral}
\Leb(D_l)\le C'L\,\eps^{K}\int_{1/|\beta_l|}^\infty\eps^{\,h_l(\theta)}\,d\theta,
\qquad
h_l(\theta):=\sigma\theta+\sum_{K<j<l}\max\{0,\,1-|\beta_j|\theta\},
\end{equation}
with $C':=2^{K+n}\sigma e^{\sigma c}$.

\emph{The exponent function $h_l$.} The analysis of $h_l$ repeats the computation in the proof of Lemma~\ref{lem:areas_linear}, with $\sigma\theta$ in place of $m$. The function $h_l$ is continuous and piecewise linear, with breakpoints at the points $1/|\beta_i|$, $K<i<l$. Between $1/|\beta_{i+1}|$ and $1/|\beta_i|$ the terms with $j\le i$ are positive and the others vanish, so the slope there is $\sigma-|\beta_{K+1}|-\cdots-|\beta_i|=s_i$; beyond $1/|\beta_{K+1}|$ every term vanishes and the slope is $\sigma=s_K>0$. The slopes increase with $\theta$, since $s_i$ decreases with $i$ for $i\ge K$, so $h_l$ is convex. At the breakpoints and at the left end $\theta=1/|\beta_l|$ the terms with $j<i$ are $1-|\beta_j|/|\beta_i|$ and the others vanish, so
\[
K+h_l\bigl(1/|\beta_i|\bigr)=(i-1)+\frac{\sigma-|\beta_{K+1}|-\cdots-|\beta_{i-1}|}{|\beta_i|}=\Dim_i,\qquad K<i\le l .
\]
A convex piecewise-linear function whose last slope is positive attains its least value at a breakpoint or at the left end. So the least value of $K+h_l$ is $P_l:=\min\{\Dim_i:K<i\le l\}$. By the generic ordering every index $i$ with $K<i\le l$ is active, so $P_l\ge\Pmin$.

Let $A_l$ be the set on which $h_l$ takes its least value $h_l^*:=P_l-K$. The set $A_l$ is a point or a closed interval, and we write $\lambda_l$ for its length. $A_l$ is an interval only if some slope $s_i$ with $K<i<l$ is $0$. Then $s_i$ is the first of the sums $s_{K+1},s_{K+2},\dots$ that is not positive, so $i$ is the index $J$ of Proposition~\ref{prop:ordering}, and $\Dim_J=\Dim_{J+1}=\Pmin$ with $J+1\le l\le M$: two active indices attain $\Pmin$. Hence, when $\Pmin$ is attained at only one active index, $\lambda_l=0$ for every active $l$.

Let $s_\star>0$ be the least absolute value of the nonzero slopes of $h_l$. To the right of $A_l$ the graph of the convex function $h_l$ lies above the line through the right end of $A_l$ with the first positive slope, and to the left of $A_l$ above the line through its left end with the last negative slope. So $h_l(\theta)\ge h_l^*+s_\star\,\mathrm{dist}(\theta,A_l)$, and
\[
\int_{1/|\beta_l|}^\infty\eps^{\,h_l(\theta)}\,d\theta\le\eps^{\,h_l^*}\Bigl(\lambda_l+\int_{-\infty}^\infty e^{-Ls_\star|u|}\,du\Bigr)=\eps^{\,h_l^*}\Bigl(\lambda_l+\frac{2}{s_\star L}\Bigr).
\]
With \eqref{eq:DL_integral},
\[
\Leb(D_l)\le C'\eps^{P_l}\Bigl(\lambda_lL+\frac2{s_\star}\Bigr).
\]
The factor $L$ of \eqref{eq:DL_integral} has cancelled, except when the least value is taken on an interval.

\emph{The sum.} By \eqref{eq:UL_bound}, $\Gamma_\eps\le\sum_l4^{\,l-1}C_lC'\eps^{P_l}(\lambda_lL+2/s_\star)$, the sum running over the active indices $l$. Since $P_l\ge\Pmin$ and $\eps<1$, every $\eps^{P_l}$ is at most $\eps^{\Pmin}$. If $\Pmin$ is attained at only one active index, every $\lambda_l$ is $0$ and $\Gamma_\eps/\eps^{\Pmin}$ is at most a constant; otherwise $\Gamma_\eps/\eps^{\Pmin}$ is at most a constant times $1+\log(1/\eps)$.
\end{proof}

\begin{proof}[Proof of Theorem~\ref{thm:several_duration}]
By Theorem~\ref{thm:several}, $\Gamma_\eps/\eps^{\Pmin}$ stays above a positive constant for all small $\eps$, and by Lemma~\ref{lem:sharp_upper} the same ratio stays below a constant. These two inequalities are the two-sided bounds~\eqref{eq:freq_law_nd} with $P=\Pmin$, so by Theorem~\ref{thm:avg_transit_nd} the mean duration $\cT(\eps)$ stays between two positive constants. Finally $\mu(B(\eps))=\Gamma_\eps\,\cT(\eps)$, by Eq.~\eqref{eq:conditional_avg} and Lemma~\ref{lem:flux_residence}.
\end{proof}

}

\subsection{Skew products: several active exponents without the flux hypotheses}
\label{subsec:skew}

{ In the solenoid of Section~\ref{sec:solenoid} the formula was proved
without the flux hypothesis: the role that hypothesis plays elsewhere was
played by an explicit measure that could be examined. For a whole class of
maps, which we call skew product systems, the formula is a theorem whose
hypotheses (A) and (P) concern explicit measures
(Theorem~\ref{thm:affine}); they replace $\cG$ by conditions that can be
checked directly. For the solenoid only (P) is needed, and it reduces to
the passivity of $\beta_3$. Proposition~\ref{prop:three_card} below gives a tunable solenoid in which (A) is checked with $J^*=3$, so that $\beta_2$ and $\beta_3$ are both active.

\begin{defn}[Skew product system]
\label{defn:affine}
Let $m\ge2$ and $N\ge2$ be integers and $T=S^1\times[-1,1]^{N-1}$, with
coordinates $(\theta,y)$, $y=(y_2,\dots,y_N)$. A \textbf{skew product
system} is a map
\[
f(\theta,y)=\bigl(m\theta,\;F_\theta(y)\bigr),\qquad
F_\theta(y)=\Delta(\theta)\,y+c(\theta),\qquad
\Delta(\theta)=\operatorname{diag}\bigl(a_2(\theta),\dots,a_N(\theta)\bigr),
\]
with $a_i$ and $c$ of class $C^1$, $0<a_i(\theta)<1$, and such that (E) for every
$\theta'$ the $m$ sets $F_\theta([-1,1]^{N-1})$, $\theta$ ranging over the
preimages of $\theta'$, are pairwise disjoint and lie in $(-1,1)^{N-1}$.
\end{defn}

A \textbf{skew product} is a map of the form
$(\theta,y)\mapsto(g(\theta),F_\theta(y))$: the first coordinate moves by
itself, here under the expanding circle map $\theta\mapsto m\theta$, and each
fiber $\{\theta\}\times[-1,1]^{N-1}$ is carried into the fiber over
$m\theta$ by a map $F_\theta$ that depends on $\theta$. Here $F_\theta$ is
a linear map with diagonal matrix plus a shift, so each coordinate $y_i$ is
contracted by its own factor $a_i(\theta)$. The image $f(T)$ is a tube
winding $m$ times around inside $T$, so the attractor is a solenoid. The solenoid of Section~\ref{sec:solenoid} is the case $N=3$,
$y_2=r$, $y_3=h$, $a_2=a$, $a_3\equiv b$. Because (E) makes $f$ an
embedding and the fibers are uniformly contracted, $X=\bigcap_nf^n(T)$ is a
uniformly hyperbolic attractor: as in Section~\ref{sec:solenoid}, $Df$ is
lower triangular with diagonal $(m,a_2,\dots,a_N)$, so the fiber directions
are contracted by at most $\max_i\sup a_i<1$, and a cone about the
$\theta$-direction is invariant and expanded.

\medskip\noindent{\bf\BF Notation.} The fixed point over $\theta=0$ is
$q=(0,y_q)$ with $y_q=(I-\Delta(0))^{-1}c(0)$. Write $\lambda_i=a_i(0)$ and
assume $1>\lambda_2>\lambda_3>\cdots>\lambda_N>0$. The exponents of $q$ are
$\beta_1=\ln m$ and $\beta_i=\ln\lambda_i$, $i\ge2$, and the candidate dimensions are
$\Dim_J=(J-1)+(\beta_1+\cdots+\beta_{J-1})/|\beta_J|$, $2\le J\le N$. For
$2\le J\le N+1$ let $\pi_J(y)=(y_2,\dots,y_{J-1})$ keep the $J-2$ weakest
coordinates; $\pi_2$ maps to a point and $\pi_{N+1}$ is the identity. In this section $J^*$ is not the minimizing index of Lemma~\ref{lem:gen_ordering}: it is the index of the last active exponent (the index called $M$ after Definition~\ref{defn:active_passive}), and it is part of the hypotheses of Theorem~\ref{thm:affine}. For a measure $\rho$ on $[-1,1]^{N-1}$ we write $\pi_J\rho$ for its image under $\pi_J$, \ie, $(\pi_J\rho)(S)=\rho(\pi_J^{-1}S)$; a density of $\pi_J\rho$ is a density with respect to Lebesgue measure on $\R^{J-2}$.
We write $B(\eps)=\{(\theta,y):|\theta|<\eps,\ |y-y_q|_\infty<\eps\}$ for
the box about $q$. As in Section~\ref{sec:solenoid}, let $E_J$ be the set of points
$(0,y)$ of the invariant fiber over $0$ with $\pi_J(y)=\pi_J(y_q)$: the points
that tend to $q$ at the exponential rate $\beta_J=\ln\lambda_J$ or faster. Call $\beta_J$ \emph{passive} if $E_J$ intersects $X$ only at $q$, and \emph{active} otherwise. Definition~\ref{defn:active_passive} asks more of an active exponent: a point of $X$ in $E_J$ that is not in $E_{J+1}$ (for $J=N$: that is not $q$), \ie, a point tending to $q$ at exactly the exponential rate $\beta_J$. When linearizing coordinates exist and no passive level is weaker than an active one (the generic ordering stated after that definition), the two notions agree. In Theorem~\ref{thm:affine} they agree: step~(vi) of its proof (Appendix~\ref{app:skew}) gives such a point for every $J\le J^*$. As in
Proposition~\ref{prop:solenoid}, $f$ has a unique invariant probability
measure $\mu$ projecting to Lebesgue measure on $S^1$; it is the physical
measure, and its conditional measures satisfy
$\nu_{\theta'}=\frac1m\sum_j(F_{\theta_j})_*\nu_{\theta_j}$ over the preimages
$\theta_j$ of $\theta'$ (the construction of Appendix~\ref{app:sol:measure} carries over when the square $[-1,1]^2$ is replaced by the cube $[-1,1]^{N-1}$, the bound $a_0$ by $\bar a:=\max_i\sup_\theta a_i(\theta)<1$, and the factor $2\sqrt2$ by $2\sqrt{N-1}$; apart from this contraction it uses only (E)); we use the version of the conditional measures
constructed there, which is defined and weak$^*$ continuous at every
$\theta$, gives every depth-$n$ piece mass $m^{-n}$, and has support
$X\cap(\{\theta\}\times[-1,1]^{N-1})$. Here, as in Section~\ref{sec:solenoid}, the \emph{image boxes} over $\theta'$ are the $m$ sets $F_\theta([-1,1]^{N-1})$ of (E), and the \emph{depth-$n$ pieces} over $\theta'$ are the $m^n$ images of the cube along the backward branches of length $n$. The statement on the support holds for three reasons: the points of $X=\bigcap_nf^n(T)$ over $\theta$ are the points that lie in a depth-$n$ piece for every $n$; for each $n$ the measure $\nu_\theta$ is carried by the union of the depth-$n$ pieces, which is closed; and the piece that contains a given point of $X$ has mass $m^{-n}>0$ and diameter at most $2\sqrt{N-1}\,\bar a^{\,n}$. For $|\theta|<\pi$ the preimage of $\theta$ near $0$ is
$\theta/m$, the \emph{branch of $q$}; we call
\[
\rho_\theta=\frac1{m-1}\sum_{\text{other }j}(F_{\theta_j})_*\nu_{\theta_j}
\]
the \textbf{rest measure} over $\theta$: the part of $\nu_\theta$ that lies
on the image boxes other than the image box of the branch of $q$. Thus
$\nu_\theta=\frac1m(F_{\theta/m})_*\nu_{\theta/m}+(1-\frac1m)\rho_\theta$, at
every $\theta$, and the support of $\rho_\theta$ is the set of points of $X$
over $\theta$ that lie on the other image boxes (because $f(X)=X$ and $f$ is one-to-one, the points of $X$ on the image box of a preimage $\theta_j$ are the images under $F_{\theta_j}$ of the points of $X$ over $\theta_j$, and these form the support of $\nu_{\theta_j}$).

\begin{theorem}[Cold fixed points of solenoids]
\label{thm:affine}
Let $f$ be a skew product system, and let $2\le J^*\le N$. Suppose there are
$\theta_0>0$ and constants $C_A,c_A,r_A,g>0$ such that for $|\theta|\le\theta_0$:
\begin{enumerate}[\rm(A)]
\item if $J^*\ge3$: the measure $\pi_{J^*}\rho_\theta$ on $\R^{J^*-2}$ has a
density bounded above by $C_A$, and bounded below by $c_A$ on the
$r_A$-neighborhood of $\pi_{J^*}y_q$ in the maximum norm;
\item[\rm(P)] if $J^*<N$: every $y$ in the support of $\rho_\theta$ satisfies
$|\pi_{J^*+1}(y-y_q)|_\infty\ge g$.
\end{enumerate}
Then $\beta_2,\dots,\beta_{J^*}$ are active and $\beta_{J^*+1},\dots,\beta_N$
are passive. The candidate dimensions of the active exponents decrease,
\[
\Dim_2>\Dim_3>\cdots>\Dim_{J^*},
\]
and $\mu(B(\eps))/\eps^{\Dim_{J^*}}$ stays between two positive constants as $\eps\to0$, where $B(\eps)$ is the box about $q$. In particular
$\PWD(q)=\Dim_{J^*}=\min\{\Dim_J:\beta_J\ \text{active}\}$.
\end{theorem}

So the strongest active exponent decides the value. The reason is that hypothesis~(A) forces the sum $\beta_1+\cdots+\beta_{J^*-1}$ to be positive (step~(iv) of the proof in Appendix~\ref{app:skew}). In outline: near $q$ the map $f$ carries a copy of the mass, with weight $1/m$, closer to $q$, and it multiplies volumes in the coordinates kept by $\pi_{J^*}$ by about $\lambda_2\cdots\lambda_{J^*-1}$. So it multiplies densities by about $1/(m\lambda_2\cdots\lambda_{J^*-1})=e^{-(\beta_1+\cdots+\beta_{J^*-1})}$. If the sum were $\le0$, the copies made by $f$, $f^2$, $f^3$, \dots{} would add up to an unbounded density near $q$. Step~(iv) shows that (A) does not allow an unbounded density.

Hypothesis (P) says that near $q$ the other image boxes carry no mass close to
the set where the $J^*-1$ weakest coordinates agree with those of $q$; it is
the margin $g'_{\rm gap}$ of Eq.~\eqref{eq:sol_gap}, in the proof of
Proposition~\ref{prop:solenoid}, in general form, weaker than (Gap). It is
equivalent to the passivity of $\beta_{J^*+1}$: step (vi) of the proof derives
passivity from (P), and the compactness argument after Eq.~\eqref{eq:sol_gap} derives (P) from passivity (if no $g$ and $\theta_0$ served, there would be points $(\theta'_n,y_n)$ of $X$ on image boxes other than the image box of the branch of $q$, with $\theta'_n\to0$ and $|\pi_{J^*+1}(y_n-y_q)|_\infty\to0$; a subsequence lies on image boxes with one label and converges to a point $(0,y)$ of $X$ on another image box over $0$ with $\pi_{J^*+1}(y)=\pi_{J^*+1}(y_q)$, which is a point of $X\cap E_{J^*+1}$ other than $q$), and for $J^*=N$ it
holds automatically by (E). Hypothesis (A) says that the mass on the other
image boxes, seen in the $J^*-2$ weakest coordinates, is spread with a bounded
density, positive near $q$; it plays the part of Assumption~$\cG$, but it
concerns the explicit measures $\rho_\theta$ rather than a flux. For the
solenoid of Section~\ref{sec:solenoid}, $J^*=2$: (A) is empty, (P) is
the passivity of $\beta_3$, and the theorem gives Proposition~\ref{prop:solenoid}. The two
hypotheses pass down and up: integrating out coordinates, (A) for $J^*$
gives the same kind of bounds for $\pi_J\rho_\theta$, $J<J^*$; and (P) for $J^*$ gives (P) for every larger $J^*$, since $\pi_{J}$ keeps more
coordinates.
}

{\medskip\noindent{\bf\BF Lipschitz fiber maps.} The proof of Theorem~\ref{thm:affine} (Appendix~\ref{app:skew}) uses the affine form of the fiber maps $F_\theta$ only along the branch of $q$, for $|\theta|\le\theta_0$, and there it uses the coefficients $a_i$ and $c$ only through a Lipschitz constant. Everywhere else, except in step~(iv), it uses only (E), the continuity of $F_\theta$ in $\theta$, and the contraction of the fibers, which is all that the construction of the measures in Appendix~\ref{app:sol:measure} needs. So Theorem~\ref{thm:affine} holds, with the same proof, for maps $f(\theta,y)=(m\theta,F_\theta(y))$ such that $F_\theta(y)$ is Lipschitz in $(\theta,y)$, each $F_\theta$ is one-to-one and contracts the maximum norm by a factor at most $\bar a<1$, (E) holds, and, for $|\theta|\le\theta_0$, $F_\theta$ is affine and diagonal, as in Definition~\ref{defn:affine} with Lipschitz coefficients, on a box that contains the points of $X$ over $\theta$, provided that $\beta_1+\cdots+\beta_{J^*-1}>0$. For the maps of Definition~\ref{defn:affine}, step~(iv) proves this inequality from (A). Uniform hyperbolicity, which needs a differentiable map, is not claimed for such maps; the proof does not use it.

\medskip\noindent{\bf\BF An example in which $\beta_2$ and $\beta_3$ are both active.} Appendix~\ref{app:three_card} constructs a tunable solenoid that winds three times around $T$ ($m=3$, $N=3$, $y=(r,h)$). Over each angle the image $f(T)$ crosses the cross-section of $T$ in three rectangles, whose projections onto the radial axis overlap, so the vertical strong stable line of $q$ passes through a rectangle other than the rectangle of $q$ (Fig.~\ref{fig:three_card}(a)). The radial maps are piecewise linear, with slopes $2/3$ and $1/3$, and the rectangles are arranged so that the mass over every angle, projected along $h$ onto the radial axis, is exactly uniform (Fig.~\ref{fig:three_card}(b)); this uniformity is how hypothesis (A) is checked, with $J^*=3$. Near $q$ the map is linear, and the eigenvalues of $Df(q)$ are $3$, $2/3$ and $1/4$. So $\beta_1=\ln3$, $\beta_2=\ln(2/3)$ and $\beta_3=-\ln4$, and
\[
\Dim_2=1+\frac{\ln3}{\ln(3/2)}\approx3.71,\qquad
\Dim_3=2+\frac{\ln3+\ln(2/3)}{\ln4}=\frac52 .
\]

\begin{proposition}[Two active exponents]
\label{prop:three_card}
For the three-strand tunable solenoid of Appendix~\ref{app:three_card}, $\beta_2$ and $\beta_3$ are both active, and $q$ is \ACTIVE, with $\PWD(q)=\Dim_3=5/2$. In fact $\mu(B(\eps))/\eps^{5/2}$ stays between two positive constants as $\eps\to0$.
\end{proposition}

\begin{proof}
The map satisfies the conditions of the extension of Theorem~\ref{thm:affine} to Lipschitz fiber maps stated above, $\beta_1+\beta_2=\ln2>0$, and (A) holds with $J^*=N=3$, so (P) is not needed (Appendix~\ref{app:three_card} checks these conditions). Theorem~\ref{thm:affine} then gives the claims.
\end{proof}

Here the strongest exponent decides the value: $\Dim_3<\Dim_2$ because $\beta_1+\beta_2=\ln2>0$. The Kaplan--Yorke dimension of the attractor is about $2.28$ (Proposition~\ref{prop:three_card_cold} below), so $q$ is slightly cold. The map is Lipschitz but not differentiable: the radial maps have corners, and away from $q$ the corners move with $\theta$. So the example rests on the extension of Theorem~\ref{thm:affine} stated above, not on Theorem~\ref{thm:affine} as stated. We do not know a differentiable example in which two exponents are active and (A) can be checked; Appendix~\ref{app:three_card} explains why three strands cannot give one of this kind.

{\medskip\noindent{\bf\BF The fixed point is slightly cold.} Write $x$ for the radial coordinate of Appendix~\ref{app:three_card}, and let $s(\theta,x)\in\{1/3,2/3\}$ be the slope at $x$ of the radial map that $f$ applies over the angle $\theta$. Let
\[
\lambda=\frac1{2\pi}\int_0^{2\pi}\!\!\int_0^1\ln s(\theta,x)\,dx\,d\theta=\ln\tfrac23-\bar\varphi\ln2,
\]
where $\bar\varphi$ is the fraction of the pairs $(\theta,x)$ with $s(\theta,x)=1/3$. Since $s$ does not depend on $h$ and the radial projection of every fiber measure is uniform (Appendix~\ref{app:three_card}), $\lambda=\int\ln s\,d\mu$ is the Lyapunov exponent of $\mu$ in the radial direction, and the exponents of $\mu$ are $\ln3$, $\lambda$ and $-\ln4$. By quadrature from the formulas of Appendix~\ref{app:three_card} (not from a simulation), $\bar\varphi=0.4427$ and $\lambda=-0.7123$. So the Kaplan--Yorke dimension of the attractor is
\[
D_{\rm KY}=2+\frac{\ln3+\lambda}{\ln4}\approx2.279 .
\]
\begin{proposition}[$q$ is slightly cold]
\label{prop:three_card_cold}
For the three-strand tunable solenoid, the upper pointwise dimension of $\mu$ is at most $D_{\rm KY}$ at $\mu$-almost every point, and $D_{\rm KY}<5/2=\PWD(q)$. So $q$ is a cold point. The lower pointwise dimension of $\mu$ is at least $2$ at every point, so $q$ is slightly cold.
\end{proposition}
As for Proposition~\ref{prop:sol100_cold}, the proof uses only the upper bound; that $D_{\rm KY}$ is the pointwise dimension at typical points is not proved. The fixed point is slightly cold, not very cold: the projection of $\mu$ to the coordinates $(\theta,x)$ is $d\theta\,dx/2\pi$, because the radial projection of every fiber measure is uniform, so $\mu(B(p,\eps))\le C\eps^2$ for every point $p$, with $C$ independent of $p$ and $\eps$, and the pointwise dimension at typical points lies between $2$ and $D_{\rm KY}\approx2.279$, less than $1$ below $\PWD(q)=5/2$.

\begin{proof}
$D_{\rm KY}<5/2$ means $\lambda<\ln\tfrac23$, \ie, $\bar\varphi>0$, and $\bar\varphi>0$ because for $|\theta|<0.12\pi$ the rectangle $L$ over $\theta$ is the image of a fiber under a radial map that has slope $1/3$ on an interval of length $3/5$ (Appendix~\ref{app:three_card}, step (iii)).

For the upper bound we follow the proof of Proposition~\ref{prop:sol100_cold}, with $\theta\mapsto3\theta$ in place of $\theta\mapsto2\theta$, and with one change, because the radial maps are linear only between finitely many corners, say at most $K$ over each angle, which depend Lipschitz-continuously on the angle. Let $(\theta_j,x_j)$ be the angle and radial coordinate of $f^{-j}(x)$, and $w_n=\prod_{j=1}^ns(\theta_j,x_j)$. As there, $\mu$ is ergodic, and $\frac1n\ln w_n\to\int\ln s\,d\mu=\lambda$ for $\mu$-almost every $x$. Let $\eps_n=4^{-n}$ and $\eta_n=\eps_n/w_n\le(3/4)^n$. Let $J'$ be the arc of length $3^{-n}\eps_n$ centered at $\theta_n$, $I\subset[0,1]$ an interval of length $\eta_n$ that contains $x_n$, and $P$ the image under $f^n$ of the points with angle in $J'$ and radial coordinate in $I$. Since the radial projection of every fiber measure is uniform, $\mu(P)=3^{-n}\eps_n\eta_n/2\pi$.

Call $x$ \emph{bad at step} $(n,j)$, $1\le j\le n$, if $x_j$ lies within $\delta_n=2(3/4)^n$ of a corner of the radial map over $\theta_j$. By invariance, and since the radial projection of every fiber measure is uniform, the set of such $x$ has measure at most $2K\delta_n$. The sum over $j\le n$ and $n\ge1$ of these measures is finite, so by the Borel--Cantelli lemma $\mu$-almost every $x$ is bad at no step $(n,j)$ once $n$ is large. For such $x$ and $n$ the images of $I$ along the branch stay between two corners at every step: at step $j$ the image has length at most $\eta_n$, and for angles in $J'$ the angles of the branch differ from $\theta_j$ by at most $\eps_n$, which moves the corners and the images by at most a constant times $\eps_n$, less than $(3/4)^n$ for large $n$. So over every angle of $3^nJ'$ the radial image of $I$ is an interval of length $\eta_nw_n=\eps_n$ (the slopes, and hence their product, do not change between corners). As in the proof of Proposition~\ref{prop:sol100_cold}, these intervals move by at most a constant times $\eps_n$ as the angle moves across $3^nJ'$, and the heights of the points of $P$ lie in an interval of length at most a constant times $4^{-n}=\eps_n$. So $P$ lies in a ball $B(x,C'\eps_n)$, and
\[
\mu\bigl(B(x,C'\eps_n)\bigr)\ \ge\ \frac{3^{-n}\eps_n\eta_n}{2\pi}=\frac{3^{-n}\,16^{-n}}{2\pi\,w_n}.
\]
Dividing the logarithm by $\ln\eps_n=-n\ln4$ and letting $n\to\infty$ gives $\limsup_{\eps\to0}\ln\mu(B(x,\eps))/\ln\eps\le(\ln3+2\ln4+\lambda)/\ln4=D_{\rm KY}$.
\end{proof}
}

\begin{figure*}[!tbp]
\centering
\includegraphics[width=0.95\textwidth]{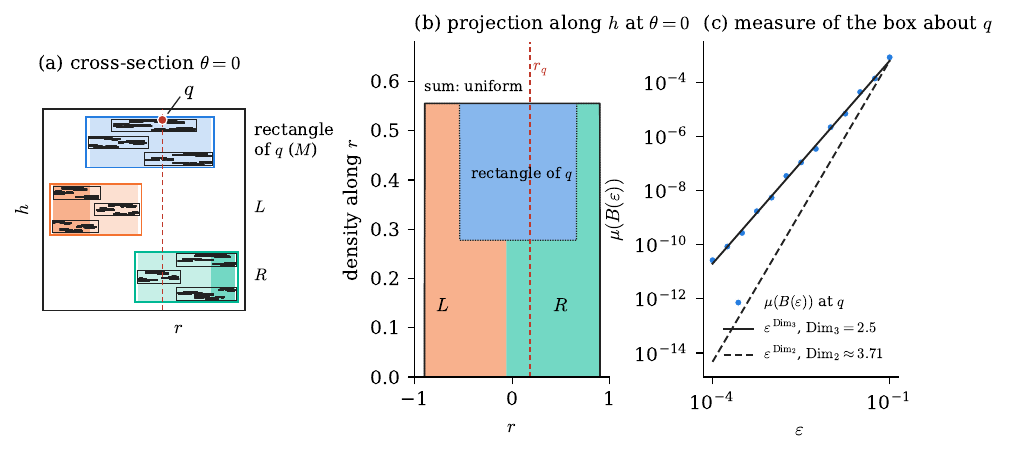}
\caption[A tunable solenoid in which $\beta_2$ and $\beta_3$ are both active]{\label{fig:three_card}{\bf\BF A tunable solenoid in which $\beta_2$ and $\beta_3$ are both active} (Proposition~\ref{prop:three_card}). \panel{a}~The cross-section $\theta=0$. The square is the cross-section of $T$; the three colored rectangles are where the image $f(T)$ crosses it, and the thin black rectangles inside them are the nine depth-two pieces; dots are points of the attractor. Shading shows where the mass lies: dark where the radial map of the rectangle has slope $1/3$, light where it has slope $2/3$. Red dot: $q$, on the top rectangle ($M$, blue). Dashed red: the vertical strong stable line of $q$, which passes through the bottom rectangle ($R$); so this line contains points of the attractor other than $q$, and $\beta_3$ is active. \panel{b}~The mass over $\theta=0$ projected along $h$ onto $r$, stacked by rectangle: the total density is exactly uniform. The dotted line is the top of the density of the mass on the two rectangles other than the rectangle of $q$ (the rest measure $\rho_0$); that density is positive at $r_q$ because of rectangle $R$, which is hypothesis (A). \panel{c}~$\mu(B(\eps))$ at $q$, computed numerically from the fiber measures (dots), with lines of slope $\Dim_3=5/2$ (solid) and $\Dim_2\approx3.71$ (dashed).}
\end{figure*}
}

\begin{figure}[!tbp]
\centering
\includegraphics[width=0.9\textwidth]{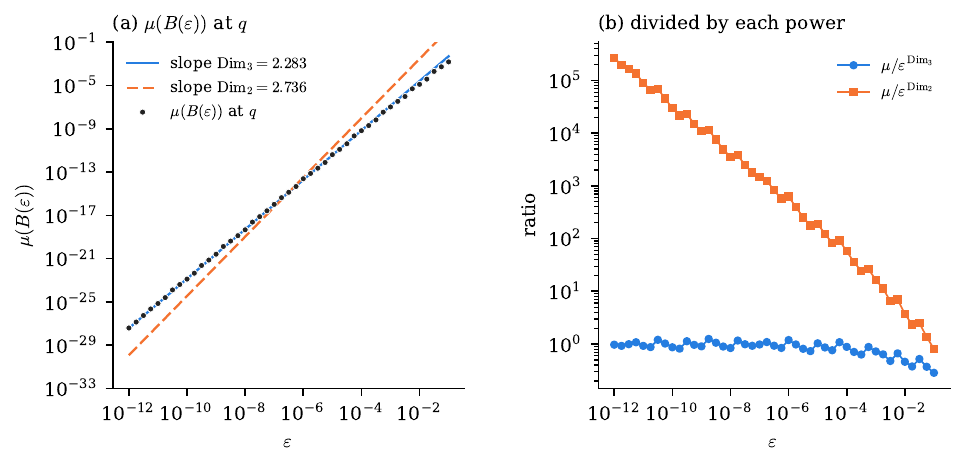}
\caption[A smooth tunable solenoid with four strands (numerical)]{\label{fig:smooth4}{\bf\BF A smooth tunable solenoid with four strands (numerical).} {\panel{a}~$\mu(B(\eps,q))$, computed without sampling, with lines of slope $\Dim_3\approx2.283$ and $\Dim_2\approx2.736$. \panel{b}~$\mu(B(\eps,q))$ divided by $\eps^{\Dim_3}$ and by $\eps^{\Dim_2}$: only the first ratio stays bounded.}}
\end{figure}

{{\bf\BF A smooth example, numerically.} The map of Proposition~\ref{prop:three_card} is Lipschitz but not differentiable, and Appendix~\ref{app:three_card} explains why three strands cannot give a differentiable example of that kind. With four strands a $C^\infty$ example appears to exist, although we have not proved it. Let $f(\theta,r,h)=\bigl(4\theta,\ a(s)\,r+c(s),\ h/8+d(s)\bigr)$ with $s=4\theta/2\pi$. Over each angle the four image rectangles sit on an ellipse, $(c,d)=(0.5\cos\alpha,\,0.8\sin\alpha)$, and move a quarter of the way around it during each quarter turn of $\theta'$, while the width factor $a$ shrinks from $0.45$ to $0.30$ and grows back. Near $\theta'=0$ the rectangles are held still, and the rectangle of $q$, at the top of the ellipse, is shifted in $r$ by $0.0825$, so that the strong stable line $r=r_q$ of $q$ passes through mass of the other rectangles. All the fiber maps are affine with $C^\infty$ coefficients, so $f$ is a skew product of the kind treated in Theorem~\ref{thm:affine}. At $q$ the exponents are $\ln4$, $\ln0.45$ and $\ln(1/8)$, so $\Dim_2\approx2.736$ and $\Dim_3\approx2.283$. Figure~\ref{fig:smooth4} shows $\mu(B(\eps,q))$ from $\eps=10^{-1}$ down to $10^{-12}$, computed without sampling as in Fig.~\ref{fig:rect_mu}: the box is pulled back through every branch of $f$, and the pieces that are not resolved give a bracket of $\pm1.4\%$. The slope for $10^{-12}\le\eps\le10^{-4}$ is $2.278$, close to $\Dim_3$ and far from $\Dim_2$, and $\mu(B(\eps,q))/\eps^{\Dim_3}$ stays between $0.73$ and $1.25$. So $\beta_3$ appears to be active and $\PWD(q)=\Dim_3$. A proof would need hypothesis (A): the rest measure projected onto $r$ appears to have density about $1.3$ to $1.4$ near $r_q$, but it is rough, and we cannot prove that its density is bounded and positive there.}

\subsection{Rectangle maps: several active exponents in a piecewise affine family}
\label{subsec:rect}

{In the skew products of Section~\ref{subsec:skew} the measure on the image boxes over a base point depends on the base point, so hypothesis (A) has to be checked over every base point near $q$. In the family of this section that measure is the same over every base point. Hypothesis (A) then concerns one explicit measure, and examples with any number of active exponents can be written down and checked exactly, including one in which the strongest contracting exponent is passive. The maps generalize the baker's maps of Ref.~\cite{Farmer1983}: each of finitely many boxes of a cube is stretched over the whole cube in some directions and squeezed in the others. The maps are discontinuous across the boundaries between the boxes, and nothing in this section needs continuity. The proofs are in Appendix~\ref{app:rect}.

\begin{defn}[Rectangle map]
\label{defn:rect}
Let $1\le K<N$ and $M=N-K$, let $Q=[0,1]^K$ and $Y=[0,1]^M$, and write the points of $Q\times Y$ as $(x,y)$ with $y=(y_{K+1},\dots,y_N)$. Cut $Q$ into finitely many boxes $R_1,\dots,R_m$ (products of intervals with disjoint interiors; a point on the boundary of two boxes is assigned to one of them), and let $p_j$ be the volume of $R_j$. For each $j$ let $T_j$ be an affine map of $R_j$ onto $Q$ whose linear part is diagonal, with every diagonal entry larger than $1$ in absolute value, and let $F_j(y)=\Lambda_jy+c_j$ with $\Lambda_j=\operatorname{diag}(\lambda_{j,K+1},\dots,\lambda_{j,N})$, $0<\lambda_{j,i}<1$, and $F_j(Y)\subset Y$. The box $F_j(Y)$ is called \textbf{image box}~$j$, and the image boxes are pairwise disjoint. The \textbf{rectangle map} is
\[
f(x,y)=\bigl(T_jx,\ F_jy\bigr)\qquad\text{for }x\in R_j .
\]
\end{defn}

So $f$ stretches the slab $R_j\times Y$ over the whole cube in the $K$ expanding coordinates and squeezes it into the thin slab $Q\times F_j(Y)$ in the $M$ contracting coordinates. Since the image boxes are disjoint, $f$ is one-to-one. For $K=M=1$ and two boxes, $f$ is a generalized baker's map~\cite{Farmer1983}.

\begin{proposition}[The natural measure]
\label{prop:rect_measure}
There is exactly one probability measure $\nu$ on $Y$ with $\nu=\sum_jp_j(F_j)_*\nu$, and $\mu=\operatorname{Leb}\times\nu$ is invariant under $f$. The set $X=Q\times\operatorname{supp}\nu$ attracts every orbit, and $\mu$ is the physical measure: for Lebesgue-almost every point of $Q\times Y$, the time averages of every continuous function $\varphi$ converge to $\int\varphi\,d\mu$.
\end{proposition}

So the measure in the contracting coordinates is the same measure $\nu$ over every base point, and along the expanding coordinates $\mu$ is Lebesgue measure. In $\R^N$, however, $\mu$ is singular: the image of the cube has volume $\sum_j\det\Lambda_j<1$ (disjoint image boxes cannot fill $Y$), so $\mu$ lives on a set of volume zero.

\medskip\noindent{\bf\BF The fixed point and the rest measure.} Let $q=(x_q,y_q)$ be a fixed point of $f$ with $x_q$ in the interior of its box, so that $f$ is affine near $q$. Write $p$ for the volume of that box, $G=F_q$ for its fiber map and $\lambda_i$ for the diagonal entries of $G$, assume that these diagonal entries are distinct, and order the contracting coordinates so that $1>\lambda_{K+1}>\lambda_{K+2}>\cdots>\lambda_N$. The exponents of $q$ are $\beta_1\ge\cdots\ge\beta_K>0$, the logarithms of the absolute values of the diagonal entries of the linear part of $T_q$, with $\beta_1+\cdots+\beta_K=\ln(1/p)$, and $\beta_i=\ln\lambda_i$ for $i>K$. The candidate dimensions $\Dim_J$ are those of Eq.~\eqref{eq:candidates}. The \textbf{rest measure} is the part of $\nu$ on the image boxes other than the image box of $q$, normalized:
\[
\rho=\frac1{1-p}\sum_{j\ne q}p_j\,(F_j)_*\nu .
\]
As in Section~\ref{subsec:skew}, for $K+1\le J\le N+1$ let $\pi_J(y)=(y_{K+1},\dots,y_{J-1})$ keep the $J-K-1$ weakest contracting coordinates; $\pi_{K+1}$ maps to a point and $\pi_{N+1}$ is the identity. The points $(x_q,y)$ with $\pi_J(y)=\pi_J(y_q)$ are the points of the fiber of $q$ that tend to $q$ at the exponential rate $\beta_J=\ln\lambda_J$ or faster. Let $J^*$ be the largest $J\le N$ such that the support of $\rho$ contains a point $y$ with $\pi_J(y)=\pi_J(y_q)$; since $\pi_{K+1}$ maps to a point, $J^*\ge K+1$.

\begin{theorem}[Rectangle maps]
\label{thm:rect}
Let $f$ be a rectangle map and $q$ a fixed point as above. Suppose that
\begin{enumerate}[\rm(A)]
\item if $J^*\ge K+2$: the measure $\pi_{J^*}\rho$ on $\R^{J^*-K-1}$ has a density bounded above, and bounded below by a positive constant on the part of a neighborhood of $\pi_{J^*}(y_q)$ that lies in the unit cube.
\end{enumerate}
Then $\beta_{K+1},\dots,\beta_{J^*}$ are active and $\beta_{J^*+1},\dots,\beta_N$ are passive. The candidate dimensions of the active exponents decrease,
\[
\Dim_{K+1}>\Dim_{K+2}>\cdots>\Dim_{J^*},
\]
and $\mu(B(\eps))/\eps^{\Dim_{J^*}}$ stays between two positive constants as $\eps\to0$, where $B(\eps)$ is the box of half-side $\eps$ about $q$. In particular $\PWD(q)=\Dim_{J^*}=\min\{\Dim_J:\beta_J\ \text{active}\}$, and $q$ is \ACTIVE.
\end{theorem}

So the strongest active exponent decides the value. Hypothesis~(A) rules out both a tie and a minimum at an active exponent weaker than $\beta_{J^*}$, for the following reason. The map $G$ carries a copy of $\nu$, with weight $p$, onto the image box of $q$, and it multiplies volumes in the coordinates kept by $\pi_{J^*}$ by a factor $\alpha$ with $\ln(\alpha/p)=\beta_1+\cdots+\beta_{J^*-1}$. So each application of $G$ multiplies densities by $p/\alpha$. If the sum $\beta_1+\cdots+\beta_{J^*-1}$ were $\le0$, then $p/\alpha\ge1$, and the pieces of $\nu$ that $G,G^2,G^3,\dots$ carry toward $q$ would add up to an unbounded density near $q$. Step~5 of the proof shows that (A) does not allow an unbounded density.

Theorem~\ref{thm:rect} is the analog of Theorem~\ref{thm:affine} for this family, with hypothesis (A) asked of the single measure $\rho$. Hypothesis (P) of Theorem~\ref{thm:affine} is not needed: the support of $\rho$ is compact and, by the choice of $J^*$, contains no point $y$ with $\pi_{J^*+1}(y)=\pi_{J^*+1}(y_q)$, so it keeps a positive distance from the set of such points. Every power $f^n$ is again a rectangle map, with the same natural measure: its boxes are the sets of base points that visit given boxes in a given order during $n$ steps, and its image boxes are disjoint because $f$ is one-to-one. A periodic point of $f$ of period $n$ is a fixed point of $f^n$. So Theorem~\ref{thm:rect} applies at the periodic point if its base point is interior to its box for $f^n$, its contraction factors are distinct, and hypothesis~(A) holds for $f^n$ there, with the contracting coordinates ordered for the point. For the layered maps defined below, (A) holds at every such periodic point, because $f^n$ is again layered (its layers are the sequences of $n$ layers of $f$). In general (A) has to be checked, as the next example shows.

\medskip\noindent{\bf\BF Without hypothesis (A) the conclusion can be false.} Let $K=1$ and $N=3$, let the base map be $x\mapsto3x$ mod $1$ on the strips $[0,\frac13)$, $[\frac13,\frac23)$, $[\frac23,1]$, and write $y=(r,h)$. Let
\[
F_j(r,h)=\Bigl(\frac r4+c_j,\ \frac h8+d_j\Bigr),\qquad (c_1,c_2,c_3)=\Bigl(\frac38,\frac38,\frac7{10}\Bigr),\quad (d_1,d_2,d_3)=\Bigl(0,\frac38,\frac34\Bigr).
\]
The image boxes are disjoint: their ranges in $h$ are $[0,\frac18]$, $[\frac38,\frac12]$ and $[\frac34,\frac78]$. The fixed point $q=(\frac12,\frac12,\frac37)$ of the middle strip has the exponents $\beta_1=\ln3$, $\beta_2=-\ln4$ and $\beta_3=-\ln8$, so
\[
\Dim_2=1+\frac{\ln3}{\ln4}\approx1.79,\qquad \Dim_3=2+\frac{\ln3-\ln4}{\ln8}\approx1.86 .
\]
Both $\beta_2$ and $\beta_3$ are active. The attractor contains the point $(\frac12,\frac12,0)$ over the fixed point $(\frac12,0)$ of $F_1$; it lies on the line through $q$ in the direction of $h$, so it approaches $q$ at the exponential rate $\beta_3$. The attractor also contains the point over the fixed point of $F_3$, where $r=\frac{14}{15}\ne\frac12$; it approaches $q$ at the exponential rate $\beta_2$. But
\[
\PWD(q)=1+\frac{\ln3+\frac12\ln\frac32}{\ln8}\approx1.63,
\]
which is smaller than both candidate dimensions.

To see the value, take $\eps=8^{-k}$, where $k$ is even, and ignore constant factors. A point $(r,h)$ of the attractor has $|h-\frac37|\le\eps$ when the last $k$ strips visited are all the middle strip, which happens for a fraction $3^{-k}$ of the points. Then $|r-\frac12|$ is at most about $4^{-k}$. To make $|r-\frac12|$ as small as $\eps=4^{-3k/2}$, the $k/2$ strips visited just before must be the first or the second strip, because both have the same map $r\mapsto\frac r4+\frac38$, which contracts toward $r=\frac12$. This condition has probability $(\frac23)^{k/2}$. With one more factor $\eps$ for the coordinate $x$, $\mu(B(\eps))$ is of order $\eps\,3^{-k}(\frac23)^{k/2}$, and the formula follows.

Hypothesis~(A) fails here, because the projection of $\nu$ to $r$ has no bounded density: it gives the interval of radius $4^{-n}$ about $r=\frac12$ at least the mass $(\frac23)^n$. The example is exceptional, since two of its branches have exactly the same map in the coordinate $r$. Conjecture~\ref{conj:main} is about almost every attractor and allows such exceptions.

\medskip\noindent{\bf\BF Layered image boxes.} Hypothesis (A) can be checked exactly when the image boxes are arranged in layers. We say that the image boxes are \textbf{layered} if their projections onto the first $M-1$ contracting coordinates $(y_{K+1},\dots,y_{N-1})$ fall into $L\ge2$ groups, the \emph{layers}, each of which tiles $[0,1]^{M-1}$ (the projections of the image boxes of one layer have disjoint interiors and cover $[0,1]^{M-1}$), and if there are weights $a_1,\dots,a_L>0$ with $a_1+\cdots+a_L=1$ such that
\[
p_j=a_\ell\prod_{K<i<N}\lambda_{j,i}\qquad\text{for every image box $j$ of layer $\ell$.}
\]
Image boxes whose projections overlap are then separated in the last coordinate $y_N$, since the image boxes are disjoint.

\begin{proposition}[Layered image boxes]
\label{prop:rect_layered}
Let the image boxes be layered, and let the last coordinate $y_N$ be the most contracted one on every image box ($\lambda_{j,N}<\lambda_{j,i}$ for $K<i<N$). Then the projection of $\nu$ onto $(y_{K+1},\dots,y_{N-1})$ is Lebesgue measure on $[0,1]^{M-1}$. Let $q$ be a fixed point as above, on an image box of layer $\ell_q$. Then (A) holds with $J^*=N$, all $M$ contracting exponents of $q$ are active, and
\[
\PWD(q)=\Dim_N=(N-1)+\frac{\ln(1/a_{\ell_q})}{|\beta_N|} .
\]
\end{proposition}

In layered examples the strongest exponent therefore always decides the value, because $\beta_1+\cdots+\beta_{N-1}=\ln(1/a_{\ell_q})>0$ (Lemma~\ref{lem:gen_ordering}). In an example in which a stronger exponent is active while an intermediate $\Dim_J$ is the minimum, hypothesis~(A) must fail, by Theorem~\ref{thm:rect}.

\begin{proposition}[Cold fixed points of layered rectangle maps]
\label{prop:rect_cold}
In Proposition~\ref{prop:rect_layered}, suppose also that every image box contracts $y_N$ by the same factor $b$, and let $H_a=-\sum_\ell a_\ell\ln a_\ell$. Then at $\mu$-almost every point the pointwise dimension of $\mu$ exists and equals the Kaplan--Yorke dimension of $\mu$, which is
\[
D_{\rm KY}=(N-1)+\frac{H_a}{\ln(1/b)}.
\]
 So $q$ is cold if and only if $\ln(1/a_{\ell_q})>H_a$. A cold $q$ is very cold if $\ln(1/a_{\ell_q})-H_a>\ln(1/b)$, and slightly cold otherwise.
\end{proposition}

So for these maps the K-Y formula for the pointwise dimension of $\mu$ at typical points is proved. The proof (Appendix~\ref{app:rect:layered}) is short because the projection of $\mu$ onto all the coordinates except $y_N$ is Lebesgue measure.

\medskip\noindent{\bf\BF Examples.} In the examples $K=1$: the base is the interval $[0,1]$, cut into strips, and every strip is stretched onto $[0,1]$ by an increasing affine map.

\begin{example}[Two active exponents]
\label{ex:rect_five}
Let $N=3$, with contracting coordinates $(r,h)$, and five strips $[s_j,s_j+p_j)$ (the last one closed), on which
\[
f(x,r,h)=\Bigl(\frac{x-s_j}{p_j},\ \lambda_jr+c_j,\ \frac h8+d_j\Bigr),
\]
with the data
\begin{center}\small
\begin{tabular}{lccccc}
\hline
image box & layer & $\lambda_j$ & $c_j$ & $d_j$ & strip\\
\hline
$P$ & 1 & 0.20 & 0 & 0.55 & $[0,\,0.05)$\\
$L$ & 2 & 0.35 & 0 & 0.30 & $[0.05,\,0.3125)$\\
$B_q$ & 1 & 0.60 & 0.20 & 0.85 & $[0.3125,\,0.4625)$\\
$R$ & 2 & 0.65 & 0.35 & 0.05 & $[0.4625,\,0.95)$\\
$Q$ & 1 & 0.20 & 0.80 & 0.55 & $[0.95,\,1]$\\
\hline
\end{tabular}
\end{center}
The image boxes $P$, $B_q$, $Q$ tile $[0,1]$ in $r$ and form layer~1, with $a_1=1/4$; the image boxes $L$, $R$ form layer~2, with $a_2=3/4$; and $p_j=a_\ell\lambda_j$ (Fig.~\ref{fig:rect_map}). The fixed point $q=(25/68,\,1/2,\,34/35)$ lies on $B_q$, with exponents $\beta_1=\ln(20/3)$, $\beta_2=\ln0.6$ and $\beta_3=\ln(1/8)$, so that
\[
\Dim_2=1+\frac{\ln(20/3)}{\ln(5/3)}\approx4.71,\qquad \Dim_3=2+\frac{\ln4}{\ln8}=\frac83 .
\]
By Proposition~\ref{prop:rect_layered}, $\beta_2$ and $\beta_3$ are both active and $\PWD(q)=\Dim_3=8/3$. By Proposition~\ref{prop:rect_cold}, the pointwise dimension at typical points is $D_{\rm KY}=2+H_a/\ln8\approx2.27$, so $q$ is slightly cold. Figure~\ref{fig:rect_mu}(a) shows $\mu(B(\eps,q))$, computed numerically without sampling, down to $\eps=10^{-12}$.
\end{example}

\begin{figure*}[!tbp]
\centering
\includegraphics[width=0.92\textwidth]{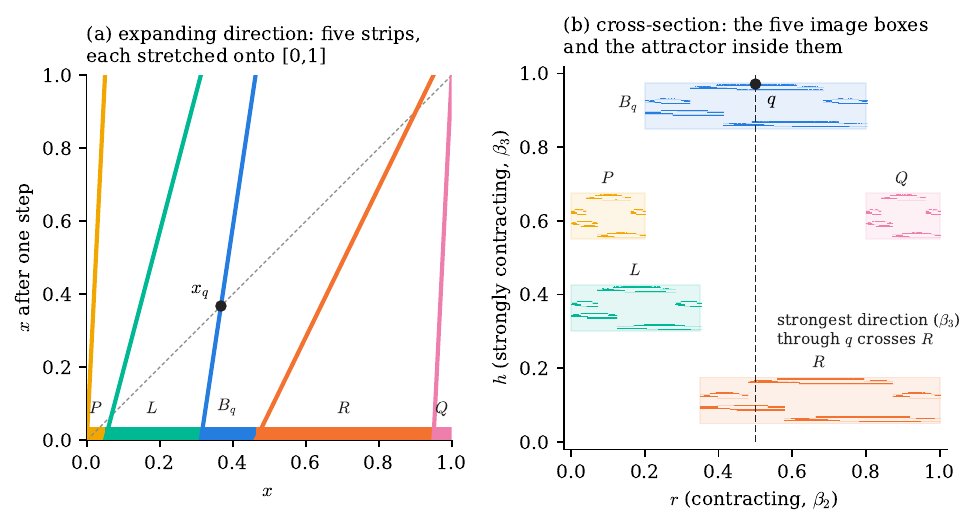}
\caption[A rectangle map with two active exponents]{\label{fig:rect_map}{\bf\BF A rectangle map with two active exponents} {(Example~\ref{ex:rect_five}). \panel{a}~The expanding coordinate: each of the five strips is stretched onto $[0,1]$; $x_q$ is the fixed point of the strip $B_q$. \panel{b}~The cross-section: the five image boxes, with points of the attractor inside them. Dashed: the line through $q$ in the strongest contracting direction, the direction of $\beta_3$. It crosses the image box $R$, which contains points of the attractor on this line (Lemma~\ref{lem:rect_uniform}), so $\beta_3$ is active.}}
\end{figure*}

\begin{example}[Three active exponents]
\label{ex:rect_nine}
With $N=4$, contracting coordinates $(r,s,h)$, nine strips and nine image boxes, two layers of weights $1/4$ and $3/4$ that tile the square of $(r,s)$, and $h$ contracted by $1/16$ on every image box, there is a rectangle map whose fixed point $q$ has $\beta_1=\ln(1/0.075)$, $\beta_2=\ln0.6$, $\beta_3=\ln0.5$ and $\beta_4=\ln(1/16)$ (Appendix~\ref{app:rect:examples}, Fig.~\ref{fig:rect_nine}). Then $\Dim_2\approx6.07$, $\Dim_3=5$ and $\Dim_4=7/2$. By Proposition~\ref{prop:rect_layered}, $\beta_2$, $\beta_3$ and $\beta_4$ are all active and $\PWD(q)=\Dim_4=7/2$. By Proposition~\ref{prop:rect_cold}, the pointwise dimension at typical points is $D_{\rm KY}=3+H_a/\ln16\approx3.20$, so $q$ is slightly cold. Figure~\ref{fig:rect_mu}(b) shows $\mu(B(\eps,q))$, computed in the same way.
\end{example}

\begin{figure*}[!tbp]
\centering
\includegraphics[width=0.95\textwidth]{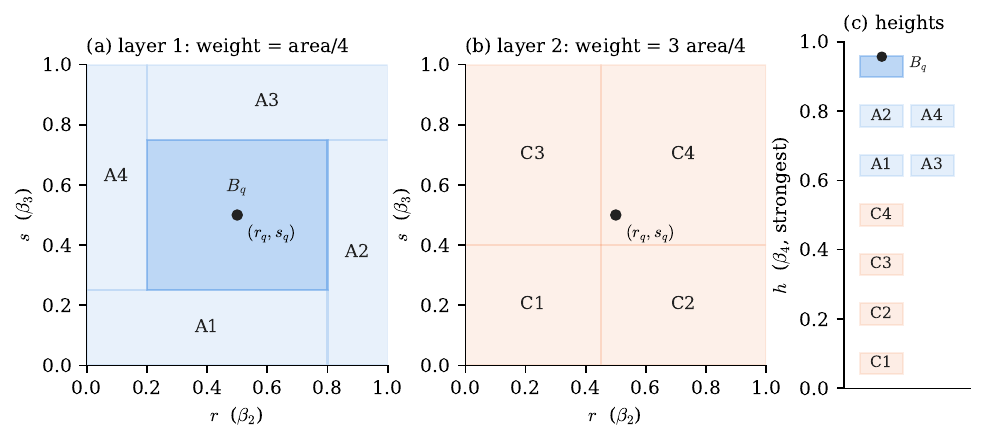}
\caption[The image boxes of a rectangle map with three active exponents]{\label{fig:rect_nine}{\bf\BF The image boxes of Example~\ref{ex:rect_nine}}{, in which $\beta_2$, $\beta_3$ and $\beta_4$ are all active. \textbf{(a), (b):}~The two layers of image boxes in $(r,s)$; each tiles the square. The point $(r_q,s_q)$ lies in $B_q$ and in $C_4$. \panel{c}~The heights of the image boxes; $q$ is on the top image box.}}
\end{figure*}

\begin{figure*}[!tbp]
\centering
\includegraphics[width=0.95\textwidth]{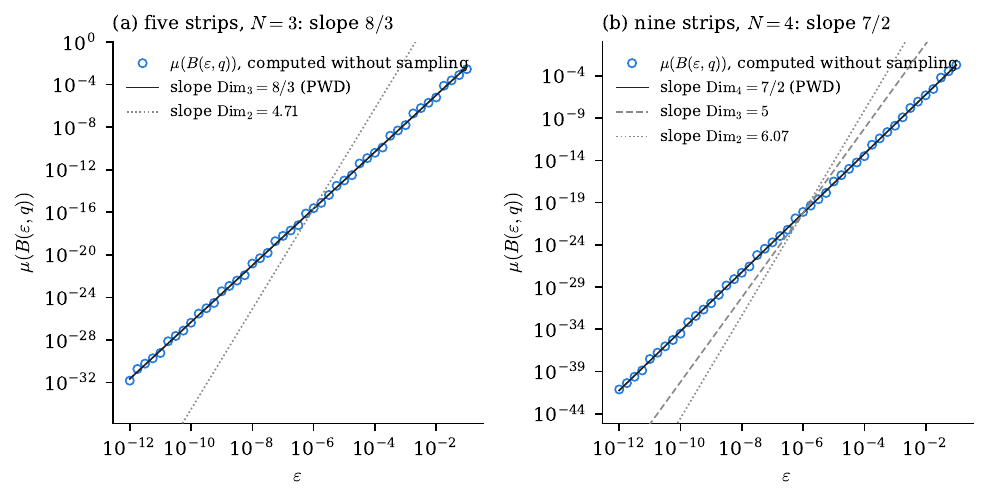}
\caption[$\mu(B(\eps,q))$ for two rectangle maps]{\label{fig:rect_mu}{\bf\BF $\mu(B(\eps,q))$ for the rectangle maps of Examples~\ref{ex:rect_five} and~\ref{ex:rect_nine}} {(circles), computed numerically without sampling: the ball is pulled back through every branch of the map and the masses of the pieces are added. \panel{a}~Example~\ref{ex:rect_five}, with the line of slope $\Dim_3=8/3=\PWD(q)$ and, for comparison, slope $\Dim_2\approx4.71$. \panel{b}~Example~\ref{ex:rect_nine}, with the line of slope $\Dim_4=7/2=\PWD(q)$ and, for comparison, slopes $\Dim_3=5$ and $\Dim_2\approx6.07$. The fitted slopes for $\eps\le10^{-3}$ are $2.667$ and $3.500$.}}
\end{figure*}

\begin{example}[The strongest exponent is passive]
\label{ex:rect_beta4}
Add a middle coordinate $s$ to Example~\ref{ex:rect_five}:
\[
f(x,r,s,h)=\Bigl(\frac{x-s_j}{p_j},\ \lambda_jr+c_j,\ \lambda^s_js+c^s_j,\ \frac h{16}+d'_j\Bigr),
\]
with the strips, weights and $r$-maps of Example~\ref{ex:rect_five}. In $s$, the image boxes $P$, $B_q$, $Q$ have $\lambda^s=0.5$ and $c^s=0.25$, the image box $L$ has $\lambda^s=0.2$ and $c^s=0.8$, and the image box $R$ has $\lambda^s=0.2$ and $c^s=0$. The heights are $d'_j=0.22,\,0.42,\,0.82,\,0.02,\,0.62$ for $P,L,B_q,R,Q$, so every image box has its own height and the image boxes are disjoint. The fixed point $q=(25/68,\,1/2,\,1/2,\,0.8747)$ has $\beta_1=\ln(20/3)$, $\beta_2=\ln0.6$, $\beta_3=\ln0.5$ and $\beta_4=\ln(1/16)$, so
\[
\Dim_2\approx4.71,\qquad\Dim_3=4,\qquad\Dim_4=\frac{13}4 .
\]
The line through $q$ in the strongest direction, $r=s=1/2$, meets no other image box: $L$, $P$ and $Q$ miss $r=1/2$, and $R$ misses $s=1/2$. But $R$ crosses the plane $r=1/2$ (Fig.~\ref{fig:rect_beta4}(a)). So $J^*=3$. The image boxes are layered in $r$ alone, as in Example~\ref{ex:rect_five}, so the projection of $\nu$ onto $r$ is Lebesgue measure (Lemma~\ref{lem:rect_uniform}), and the density of $\pi_3\rho$ lies between $(1-a_1)/(1-p)\approx0.88$ and $1/(1-p)$; this bound is (A). By Theorem~\ref{thm:rect}, $\beta_2$ and $\beta_3$ are active, $\beta_4$ is passive, and
\[
\PWD(q)=\min\{\Dim_2,\Dim_3\}=\Dim_3=4,
\]
although $\Dim_4=3.25$ is smaller. Computed numerically without sampling, $\mu(B(\eps))/\eps^4$ stays between $9.7$ and $29.3$ for $10^{-12}\le\eps\le0.1$ (Fig.~\ref{fig:rect_beta4}(b)).
\end{example}

\begin{figure*}[!tbp]
\centering
\includegraphics[width=0.92\textwidth]{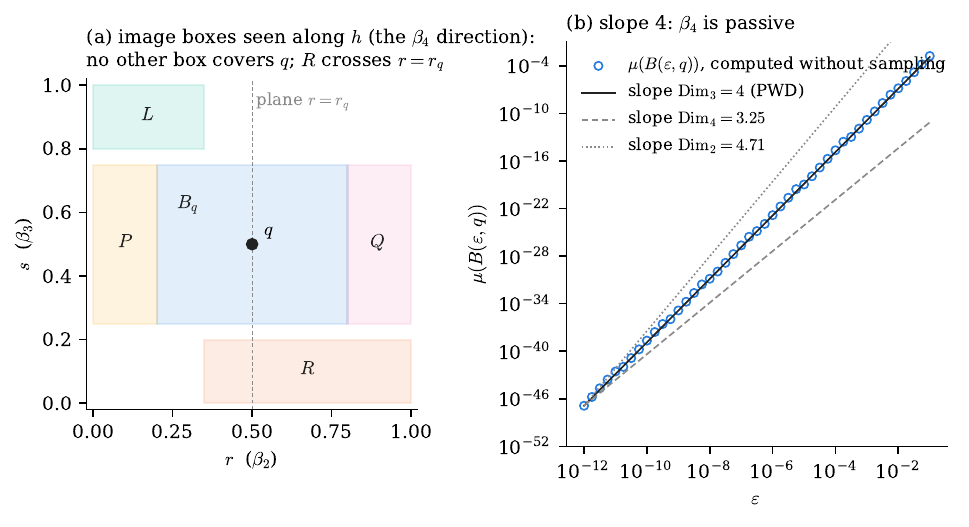}
\caption[A rectangle map whose strongest exponent is passive]{\label{fig:rect_beta4}{\bf\BF A rectangle map whose strongest exponent is passive} {(Example~\ref{ex:rect_beta4}). \panel{a}~The image boxes seen along $h$, the direction of $\beta_4$: no image box other than $B_q$ contains the point $(r_q,s_q)$, so $\beta_4$ is passive; but $R$ crosses the plane $r=r_q$ and contains points of the attractor on it (Lemma~\ref{lem:rect_uniform}), so $\beta_3$ is active. \panel{b}~$\mu(B(\eps,q))$, computed numerically without sampling (circles), with lines of slope $\Dim_3=4=\PWD(q)$, $\Dim_4=3.25$ and $\Dim_2\approx4.71$.}}
\end{figure*}

\medskip\noindent{\bf\BF Strips mapped into the interval.} If the strips are stretched only \emph{into} $[0,1]$, not onto it, the measure over a base point depends on the base point, as for the skew products. For $K=1$ and affine maps with diagonal linear parts, Appendix~\ref{app:rect:into} proves that the measure estimate of Theorem~\ref{thm:rect} still holds if (i) the base map has an invariant density that is bounded above and below near $x_q$ and continuous at $x_q$, and (ii) (A) holds for the rest measures over all base points near $x_q$, with the same $J^*$ and the same constants, and their supports keep a fixed distance from the points $y$ with $\pi_{J^*+1}(y)=\pi_{J^*+1}(y_q)$ (automatic when $J^*=N$) (Theorem~\ref{thm:rect_into}). Condition (i) holds when every slope exceeds $2$ in absolute value, $x_q$ is interior to every range, and no end of a range is eventually mapped onto $x_q$ (Lemma~\ref{lem:rect_h}). Condition (ii) can be checked exactly when the weights are layered over every base point, for instance when every range is one interval of a fixed partition; Appendix~\ref{app:rect:into} gives such an example in which Lebesgue measure is not invariant and $\PWD(q)=\Dim_3=8/3$ is proved; $\beta_2$ and $\beta_3$ are active there, so $q$ is \ACTIVE. When the ranges overlap without forming a partition, condition~(ii) can fail. For the map of Fig.~\ref{fig:rect_general}, Appendix~\ref{app:rect:into} proves that (i) holds, that (ii) fails, that $\beta_2$ and $\beta_3$ are both active, that the lower and the upper pointwise dimensions at $q$ lie between $2.40$ and $2.99$, and that $q$ is cold. The value $\Dim_3=8/3$ of $\PWD(q)$ is numerical for this map: $\mu(B(\eps))/\eps^{8/3}$ stays between $1.3$ and $5.0$ for $10^{-9}\le\eps\le0.1$. For every choice of ranges, with $N=3$ and condition (i) alone, we prove that the lower pointwise dimension at $q$ is at least $1+\beta_1/|\beta_3|$ and the upper pointwise dimension at $q$ is at most $\Dim_2$.

\begin{figure*}[!tbp]
\centering
\includegraphics[width=0.92\textwidth]{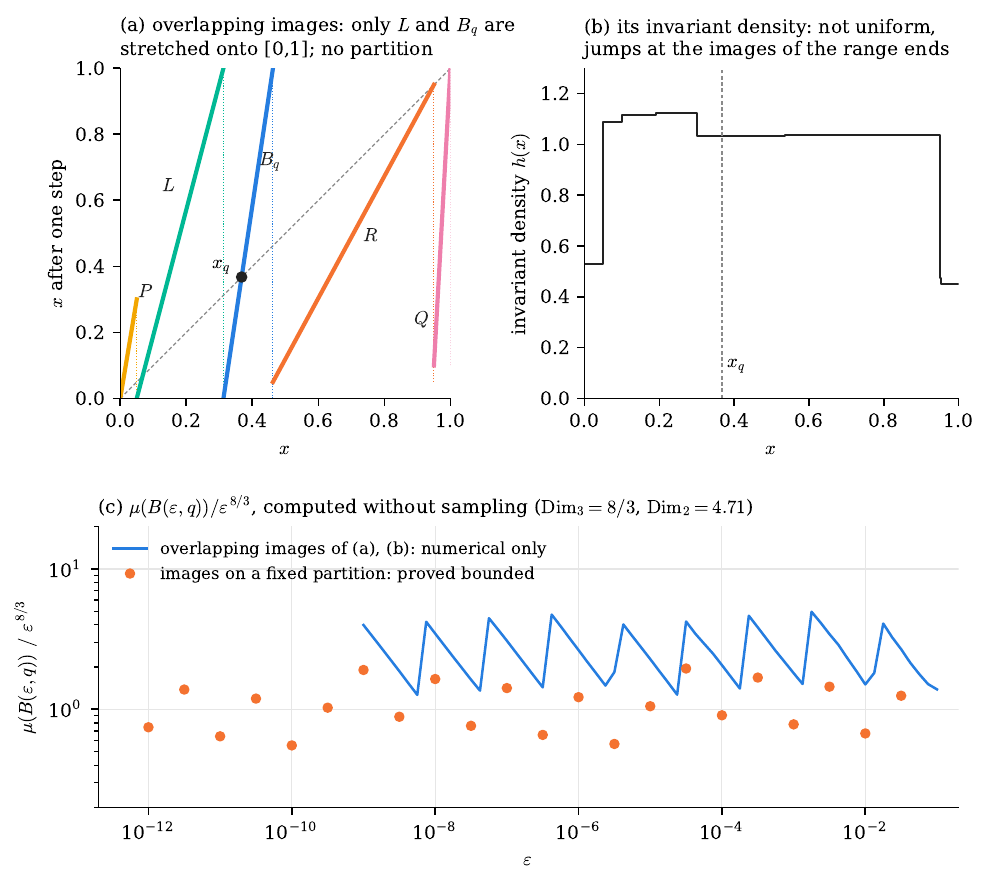}
\caption[Strips mapped into the interval]{\label{fig:rect_general}{\bf\BF Strips mapped into the interval}{\ (Appendix~\ref{app:rect:into}). \panel{a}~A base map whose images overlap and form no partition: only $L$ and $B_q$ are stretched onto $[0,1]$. \panel{b}~Its invariant density, which jumps at the images of the ends of the ranges. \panel{c}~$\mu(B(\eps,q))/\eps^{8/3}$, computed numerically without sampling, for this map (line; here the value $\PWD(q)=8/3$ is numerical, and we prove only $2.40\le\PWD(q)\le2.99$, if $\PWD(q)$ exists) and for the map with images on a partition (dots; $\PWD(q)=8/3$ is proved).}}
\end{figure*}
}

\section{The K-Y formula: history and status}
\label{sec:L}
\medskip\noindent {\bf\BF Prior work.}
Foundational work by Young, Ledrappier--Young and Barreira--Pesin--Schmeling established that,
for broad classes of hyperbolic systems, invariant measures are exact-dimensional: almost every point of an ergodic system has the same
pointwise dimension, determined by entropy and Lyapunov exponents
\cite{Young1982,ledrappieryoung1985a,ledrappieryoung1985b,barreiraPesinSchmeling1999}. Multifractal analysis revealed
a spectrum of exceptional local scaling exponents
\cite{Halsey1986,PesinWeiss1997}. A fuller account of what has been proved for almost every point is in Section~\ref{sec:ae}.

For maps in $\R^2$ Grebogi, Ott, and Yorke introduced a formula for the local dimension at a periodic point, algebraically identical to our candidate \(\Dim_2\) for maps~\cite{grebogi1987,grebogi1988}. Their argument is heuristic, not rigorous. For higher dimensions they proposed the K-Y dimension computed from the exponents of the periodic orbit~\cite{grebogi1988}, \ie, the smallest candidate; at the Lorenz origin the smallest candidate is $\Dim_3\approx2.401$, not $\PWD(O)\approx5.435$.  Gratrix and
Elgin applied this approach to the Lorenz attractor
\cite{Gratrix2004}. They computed pointwise dimensions for prime
periodic orbits of the Poincar\'e return map and showed that their
variation along the section forms a self-similar structure from which
multifractal information can be recovered. In the case of one
unstable and one stable eigenvalue, their local-dimension formula is
exactly our candidate \(\Dim_2\), \(1+\beta_1/|\beta_2|\).

In a higher-dimensional setting, Saiki, Sanju\'an, and Yorke
computed Lyapunov dimensions of periodic orbits of the
eight-dimensional Lorenz 1996 flow and measured how closely typical
trajectories approach them~\cite{SaikiSanjuanYorke2018}.

For Lorenz-like and singular-hyperbolic flows, Galatolo and Pacifico~\cite{galatoloPacifico2010} and Ara\'ujo, Galatolo and Pacifico~\cite{AGP2014} proved a logarithm law. Let $x_0$ be a point at which the pointwise dimension $d$ of the physical measure exists and which the flow reaches from a Poincar\'e section (a \emph{regular} point, in their terms). Then the time a typical trajectory needs to come within $r$ of $x_0$ grows like $r^{-(d-1)}$ as $r\to0$. A steady state is not a regular point. There we expect the exponent $d$ itself: a visit to $B(\eps)$ lasts a time that does not shrink with $\eps$, while a visit to a small ball about a regular point lasts a time proportional to its radius.

For the origin $O$ of the classical Lorenz system the statement can be proved: for $\mu$-almost every starting point, the time $\tau_r$ that the trajectory needs to come within $r$ of $O$ satisfies $\tau_r\SIM r^{-\PWD(O)}$ as $r\to0$. The proof combines two published theorems. Galatolo~\cite[Theorem~3.2]{Galatolo2010hitting} considers a Lipschitz map $F$ with fast decay of correlations: for Lipschitz functions $\varphi$ and $\psi$, $\int\varphi\,(\psi\circ F^n)\,d\mu$ tends to $\int\varphi\,d\mu\int\psi\,d\mu$ faster than every power of $1/n$. Let $f\ge0$ be a Lipschitz function for which $\mu(\{f\le r\})\SIM r^{d}$. Galatolo proves that a typical trajectory needs $\SIM r^{-d}$ iterates to reach the set $\{f\le r\}$. We apply the theorem to the time-one map of the flow and to the distance $f$ from $O$. Then $d=\PWD(O)$ (Corollary~\ref{cor:lorenz}). The correlations decay exponentially, by a theorem of Ara\'ujo and Melbourne~\cite[Theorem~1.1 and Remark~3.4]{AraujoMelbourne2016}. The time-one map does not miss a short visit to the ball of radius $r$: since the flow does not move $O$, a trajectory that comes within $r$ of $O$ is still within $Cr$ of $O$ at the next integer time, where the constant $C$ does not depend on $r$.

For the Lorenz system the exponent $\beta_1/|\beta_2|$ goes back to Yorke and Yorke~\cite{yorkeyorke1979}. They studied Lorenz's one-dimensional map of the successive maxima $M_n$ of $\zz(t)$, for $\rho$ from $21$ up to the value $\rho_1\approx24.06$ at which chaos becomes sustained. Near its peak, at $M=M_0$, they fitted the map by $Z_{\max}-A|M-M_0|^{\beta}$ and argued that $\beta=|\beta_2|/\beta_1$ (their fitted values run from $0.285$ to $0.310$; the ratio is $0.251$ at $\rho=24$). Below $\rho_1$ the chaos is transient: it ends when a maximum falls in a short interval around $M_0$, namely the maxima whose successor lies within a distance proportional to $\rho_1-\rho$ of the largest possible maximum $Z_{\max}$. Assuming that the limiting density of the maxima is finite and nonzero at $M_0$, they derived that the probability of such a maximum is proportional to $(\rho_1-\rho)^{1/\beta}$, so that the mean lifetime of the chaos is proportional to $(\rho_1-\rho)^{-1/\beta}$. In other words, the probability that a maximum lies within $\delta$ of $Z_{\max}$ is about $\delta^{1/\beta}$.

In a study of extreme values, Holland, Vitolo, Rabassa, Sterk and Broer~\cite{HollandVitolo2012} use the same fact at $\rho=28$: the invariant density of the one-dimensional Lorenz map $f$ vanishes at the two ends of its interval, and the measure of the $\eps$-neighborhood of an end is about $\eps^{1/\beta}\approx\eps^{4.4}$ (their Eq.~(57)), where $f'(x)\approx|x|^{\beta-1}$ near the discontinuity of $f$. For the Lorenz map $\beta=|\beta_2|/\beta_1$~\cite{HollandMelbourne2007}, and the ends of the interval are the images of the discontinuity, \ie, the points where the two branches of $W^u(O)$ first return to the Poincar\'e section. So $1/\beta=\beta_1/|\beta_2|=\Dim_2-1$: this value is the one-dimensional form of the exponent that Theorem~\ref{thm:wu_pwd} gives along $W^u(O)$, the remaining $1$ being the direction of the flow. Neither paper discusses what the one-dimensional findings imply for the measure of small balls in $\R^3$.

The present work addresses a different exceptional set: a hyperbolic
saddle steady state of the flow. In particular, we determine the
pointwise dimension at the Lorenz steady state \(O\), where the return
map is singular and where more than one stable eigendirection is
present. Our main additions are the family of candidate dimensions
\[
    \Dim_i=(i-1)+
    \frac{\beta_1+\cdots+\beta_{i-1}}{|\beta_i|},
\]
the distinction between active and passive stable exponents, and a
geometric criterion selecting the candidate dimensions that can contribute to
the physical measure near the steady state.

For an attractor with Lyapunov exponents
$\beta_1 \ge \cdots \ge \beta_N$, the Lyapunov (K-Y)
dimension is defined as~\cite{kaplan1979,frederickson1983}:
\begin{equation}
\label{eq:L}
\LD := K_L + \frac{\beta_1+\cdots+\beta_{K_L}}{|\beta_{K_L+1}|},
\end{equation}
where $K_L$ is the largest index for which
$\beta_1 + \cdots + \beta_{K_L} \ge 0$.
For the Lorenz attractor, $K_L=2$ and $\LD \approx 2.06$.
If the formula~\eqref{eq:L} were to give a value larger than the
phase-space dimension $N$, one instead sets $K_L = N$, so that
$\LD \le N$ always.
It could be useful to explore the interpretation of cases where
the unconstrained formula would exceed $N$.

\medskip\noindent{\bf\BF Origins of the formula.}
The formula was first stated in~\cite{kaplan1979}, a conference proceedings paper, with evidence from simulations only. The 1983 paper~\cite{frederickson1983} revisited it in a peer-reviewed journal, where a skeptical referee slowed publication although we claimed only a conjecture. Its Section~2, titled ``Heuristics'', gives the box-covering argument: evolve an $\eps$-cover of the attractor forward until each box becomes a parallelepiped, and cover each parallelepiped efficiently by small cubes. Each choice of stable direction gives a candidate, in our notation $\Dim_{j+1}$, and Lemma~1 of~\cite{frederickson1983} shows that $\LD$ is the smallest candidate.

\medskip\noindent
{\bf\BF Current status: still a conjecture.}
The K-Y formula remains unproved in general. Douady and Oesterl\'e~\cite{DouadyOesterle1980} and Hunt~\cite{Hunt1996box} proved upper bounds by Lyapunov-type dimensions, for the Hausdorff and the box-counting dimension of a compact invariant set. Young~\cite{Young1982} proved the formula for surface diffeomorphisms with an SRB physical measure; $N=2$ is the only dimension in which it is established for a general class of systems. Ledrappier and Young~\cite{ledrappieryoung1985b} proved a related formula in higher dimensions for the dimension of the physical measure, which is a different object from the fractal dimension of the attractor as a set. For $N\ge3$ the equality $\dim_{\rm cap}=\LD$ is open, where $\dim_{\rm cap}$ is the capacity (box-counting) dimension of the attractor. The 1983 paper itself reports that Lai-Sang Young persuaded the authors that exceptional orbits could make the fractal dimension exceed $\LD$~\cite{frederickson1983}, and one of the present authors is skeptical that the formula is correct in general.

\medskip\noindent{\bf\BF What the present paper adds.}
Our formula is algebraically identical to the K-Y
expression, but the quantities to which it is applied must be
distinguished. The K-Y dimension uses the global Lyapunov
exponents of an invariant measure and gives approximately \(2.06\)
for the Lorenz attractor. Our formula uses the local eigenvalue real
parts at the steady state \(O\) and gives
$\PWD(O)=1+\beta_1/|\beta_2|\approx5.435$
(Eq.~\eqref{eq:PWD_formula_intro}).

The use of the same algebraic expression for local pointwise
dimensions is not entirely new (see ``Prior work'' above). Our contribution is to treat the singular
steady state of the flow and to explain what happens when several
stable eigendirections give competing candidate dimensions.

Pure local geometry produces the candidate dimensions
\[
    \Dim_i=(i-1)+
    \frac{\beta_1+\cdots+\beta_{i-1}}{|\beta_i|}.
\]
The physical measure then selects among them through the
active/passive geometry of the stable filtration. For the Lorenz
origin, the strong stable exponent \(\beta_3\) is passive, so the
formally smaller candidate \(\Dim_3\) does not contribute and
\(\operatorname{PWD}(O)=\Dim_2\). This selection mechanism has no
counterpart in the one-stable-direction formula used for periodic
orbits on a two-dimensional section.

\section{Results from simulations}
\label{sec:numerics}

This section reports simulations: as defined in the Introduction, numerical computations that are not rigorous.

{A trajectory computed in finite precision must eventually repeat a
state, and from then on it is periodic. Modeling the map on the
representable states as a random assignment gives an expected recurrence
length of order $\sqrt{M}$ for $M$ states, so double precision on $[0,1]$,
where $M\approx10^{16}$, gives loops after some $10^{8}$ iterates --- and
sooner where the invariant density is concentrated, since states visited
more often collide sooner. What matters for choosing a run length, though,
is not this mean but the tail below it: the chance of a repeat within $n$
steps is about $1-e^{-n^{2}/2M}$, which is already appreciable a decade
below the mean, and the effective $M$ --- reduced by concentration by an
amount one cannot know in advance --- may be smaller still. Runs of
$10^{7}$ and longer therefore need care.

How soon depends on the system, because $M$ counts the representable states
within $10^{-16}$ of the attractor and so grows with the attractor's
dimension. An attractor of dimension one
is the worst case here; the H\'enon and Lorenz attractors, of dimension about
$1.26$ and $2.06$, give a far larger $M$ and correspondingly longer
recurrence. Trapping is in any case easy to detect: run two copies from the
same initial point, one advancing twice per step, and compare $p_n$ with
$p_{2n}$. We use either quadruple precision or
double precision with random noise of magnitude $10^{-16}$ added at each
iterate. We have made many runs of each kind. Comparing a
quadruple-precision run against a double-precision run with noise, the two
trajectories separate from one another in just the way two
quadruple-precision runs from slightly different initial conditions do:
the added noise does nothing that rounding was not already doing.}

\subsection{The Lorenz origin and its unstable manifold}
\label{subsec:lorenz_sims}
\begin{figure}[!tbp]
\centering
\includegraphics[width=\textwidth]{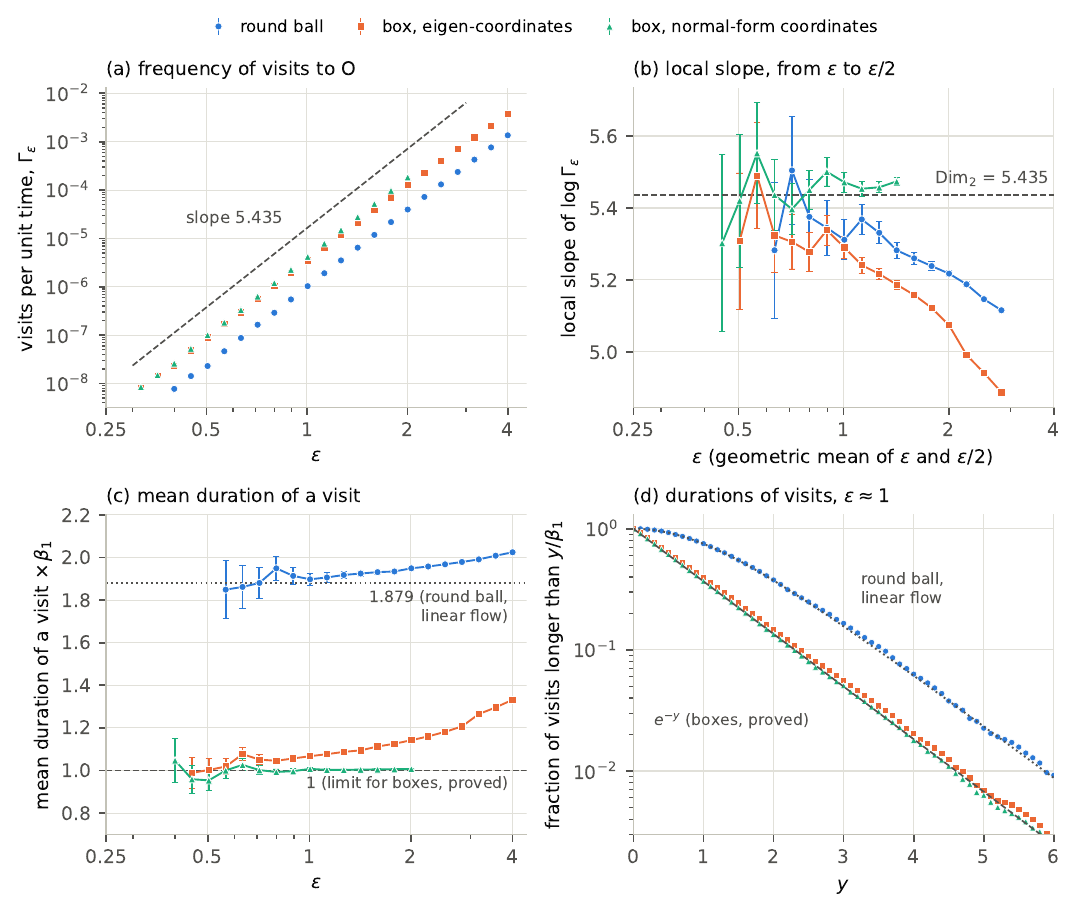}
\caption[Visits to the Lorenz origin, from simulations]{\label{fig:lorenz_visits}{\bf\BF Visits to the Lorenz origin, from simulations.} Four trajectories of $10^{9}$ time units each ($\rho=28$), and three neighborhoods of $O$ of size $\eps$: the round ball (circles), the box in the eigen-coordinates of $DF(O)$ (squares) and the box in second-order normal-form coordinates (triangles). \panel{a}~The frequency $\Gamma_\eps$ of visits; the dashed line has slope $\Dim_2\approx5.435$ and is placed by hand. \panel{b}~Local slopes of $\log\Gamma_\eps$ between $\eps$ and $\eps/2$, with binomial standard errors. \panel{c}~The mean duration of a visit, in units of $1/\beta_1\approx0.0845$; dashed, the limit $1/\beta_1$ for boxes (Proposition~\ref{thm:transit_shell}); dotted, $1.879/\beta_1$, the limit for round balls in the linear flow. \panel{d}~The fraction of visits that last longer than $y/\beta_1$, for $\eps\approx1$; dashed, $e^{-y}$; dotted, the round ball in the linear flow.}
\end{figure}

\begin{figure}[!tbp]
\centering
\includegraphics[width=\textwidth]{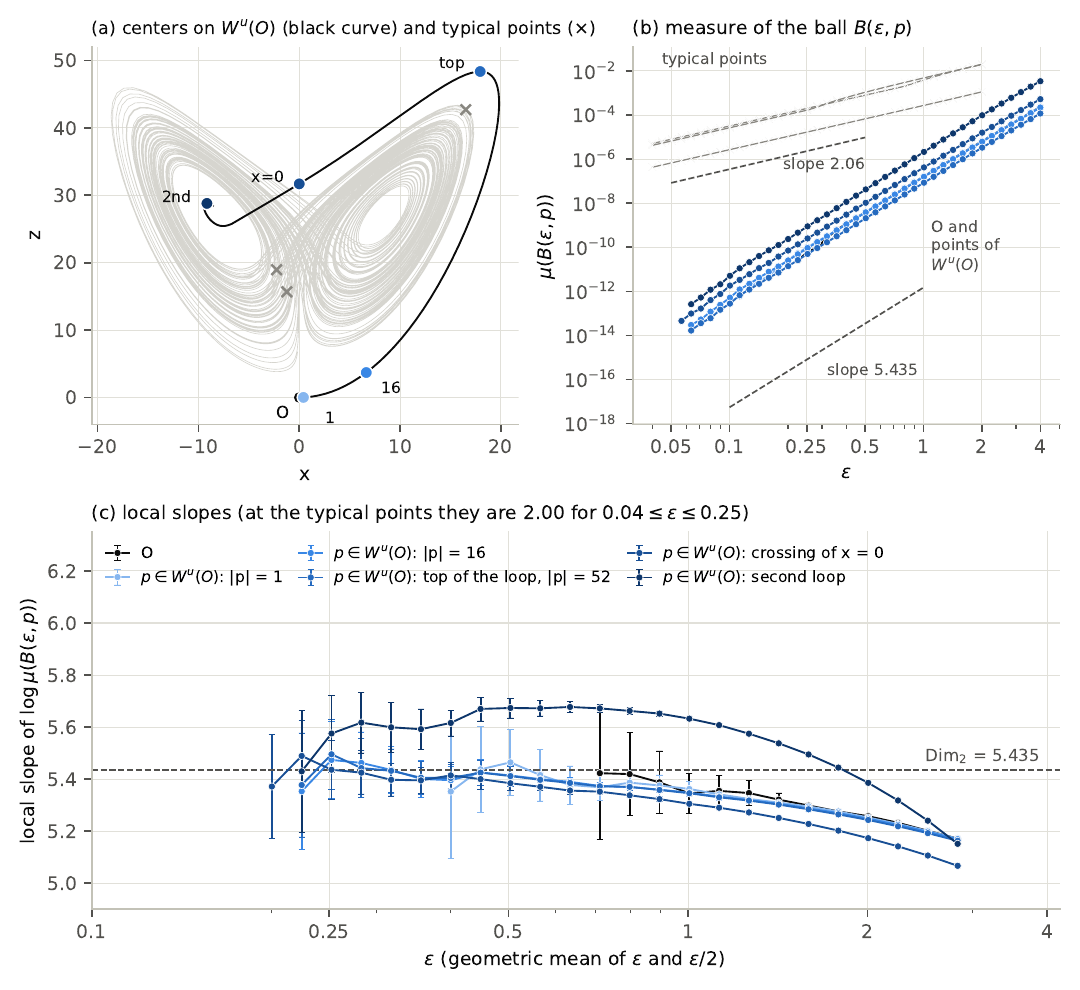}
\caption[The pointwise dimension along $W^u(O)$, from simulations]{\label{fig:lorenz_wu}{\bf\BF The pointwise dimension along $W^u(O)$, from simulations.} The same four trajectories as in Fig.~\ref{fig:lorenz_visits}. \panel{a}~The branch of $W^u(O)$ that leaves $O$ with $x>0$ (black), over a stretch of trajectory (gray), in the $(x,z)$ plane, with five of the centers $p$ (dots) and the three typical points ($\times$). \panel{b}~$\mu(B(\eps,p))$ at $O$ (black), at the five centers on $W^u(O)$ (blue, darker farther along $W^u(O)$) and at the typical points (gray); dashed lines of slopes $5.435$ and $2.06$, placed by hand. \panel{c}~Local slopes of $\log\mu(B(\eps,p))$ between $\eps$ and $\eps/2$, with standard errors from the spread among the runs and the two branches.}
\end{figure}

{Corollaries~\ref{cor:lorenz} and~\ref{thm:frequency}, Proposition~\ref{thm:transit_shell} and Theorem~\ref{thm:wu_pwd} are proved for the Lorenz origin. Here we test them by simulation.

{\bf\BF The computation.} We integrated the Lorenz equations ($\sigma=10$, $\rho=28$, $b=8/3$) by the fourth-order Runge--Kutta method, with time step $0.01$, and $0.001$ near $O$ (where $|x|<3$ or $\max(|u|,|w|,|z|)<3$, in the coordinates defined below), in four runs of $10^{9}$ time units from different initial points. Between two steps the trajectory is taken to be the cubic curve through the two points with the two velocities, and the time spent in each ball $B(\eps,p)$ is computed for that curve, for the radii $\eps=4\cdot10^{-j/20}$, $j=0,\dots,40$. Counting only the points at the steps would not do far out on $W^u(O)$: a step there moves up to $3.9$ units, and every trajectory that follows $W^u(O)$ leaves the region of small steps at nearly the same place, so all of them would be sampled at nearly the same points of $W^u(O)$ and balls smaller than a step would be missed. Each visit to a neighborhood of $O$ is followed from entry to exit, with the two times interpolated between steps. We used three neighborhoods of size $\eps$: the round ball; the box $\max(|u|,|w|,|z|)<\eps$, where $x=u\,v_1+w\,v_3+z\,e_3$ and $v_1$, $v_3$, $e_3$ are unit eigenvectors of $DF(O)$; and the same box in coordinates $(U,W,Z)$ that agree with $(u,w,z)$ up to quadratic terms and in which the flow is linear up to terms of third order (a second-order normal form; for example $U=u-0.1082\,uz-0.0114\,wz$). This last box differs from the box $B(\eps)$ of Section~\ref{subsec:inout} only by terms of third order in the change of coordinates. The errors quoted are one standard error, from the binomial statistics of the visits or, for $\mu(B(\eps,p))$, from the spread among the runs and the two branches of $W^u(O)$.

{\bf\BF Visits to $O$.} Figure~\ref{fig:lorenz_visits} shows the frequency $\Gamma_\eps$ of visits to $O$ and their mean duration. For the box in normal-form coordinates the local slope of $\log\Gamma_\eps$ against $\log\eps$, taken between $\eps$ and $\eps/2$, is already close to $5.435$ for $\eps\le2$: it is $5.47\pm0.01$ between $\eps=2$ and $1$, and $5.40\pm0.07$ between $1$ and $1/2$. The mean duration of a visit is within $0.8\%$ of $1/\beta_1$ for $1\le\eps\le2$, and within one standard error of it for $1/2\le\eps<1$. The durations follow the exponential law of Proposition~\ref{thm:transit_shell}: the fraction of visits that last longer than $y/\beta_1$ is $e^{-y}$ (Fig.~\ref{fig:lorenz_visits}(d)). For the box in eigen-coordinates and for round balls the flow is not linear in the coordinates used, and the local slopes approach $5.435$ slowly from below: for the eigen-box they rise from $4.89$ at $\eps\approx2.8$ to $5.29\pm0.03$ at $\eps\approx1.0$, and for round balls from $5.12$ to $5.31\pm0.06$. For round balls a fit of the local slopes by $d+c\,\eps$, made as for the points of $W^u(O)$ below, gives $d=5.46\pm0.04$. For the eigen-box the mean duration decreases toward $1/\beta_1$: it is $1.33/\beta_1$ at $\eps=4$ and $1.07/\beta_1$ at $\eps=1$. For round balls it decreases to a different constant, $1.879/\beta_1\approx0.159$ (it is $0.160$ at $\eps=1$), and the durations are not exponential. That constant comes from the linear flow $\dot u=\beta_1u$, $\dot z=\beta_2z$ in the plane $w=0$, near which the trajectories that come close to $O$ lie: if the trajectories $u\,z^{\beta_1/|\beta_2|}=K$ are evenly spread in $K$, the mean time they spend in the disc $u^2+z^2<\eps^2$ is $1.879/\beta_1$. So the limit $1/\beta_1$ is a property of boxes, whose boundary splits into entry faces and exit faces, while the exponent of $\Gamma_\eps$ does not depend on the shape of the neighborhood.

{\bf\BF Points of $W^u(O)$.} We centered balls at twelve points $p$ of the branch of $W^u(O)$ that leaves $O$ with $x>0$: at distances $0.5$, $1$, $2$, $4$, $8$, $16$ and $32$ from $O$, at the top of its first loop ($|p|=52$), halfway down from there, where it crosses $x=0$, and at two points of its second loop, near $C_-$; and at the mirror images of these points on the other branch (Fig.~\ref{fig:lorenz_wu}(a)). From $O$ out to the top of the first loop the local slopes of $\log\mu(B(\eps,p))$ are within $0.03$ of those at $O$ for $\eps\ge1$, where the errors at $O$ are at most $0.08$ (Fig.~\ref{fig:lorenz_wu}(c)); at $\eps\approx2$, for example, they are between $5.24$ and $5.26$, and $5.26$ at $O$. As $\eps$ decreases they go on rising: at $\eps\approx0.5$ they are between $5.38$ and $5.46$. At the last two points of the first loop the local slopes are lower at the larger $\eps$ ($5.07$ at $\eps\approx2.8$ where $W^u(O)$ crosses $x=0$), but they approach the same values as $\eps$ decreases. A fit of the local slopes by $d+c\,\eps$, over the disjoint intervals from $\eps$ to $\eps/2$ with $\eps\approx4,2,1,\dots$, gives $d$ between $5.436$ and $5.453$ at the ten points of the first loop, with standard errors from $0.002$ to $0.027$; these errors are statistical and do not include the error of the extrapolation. At the two points of the second loop the local slopes first rise above $5.435$: at one point to $5.82$ (at $\eps\approx1.4$ and $1.0$), and at the other to $5.67$ (at $\eps\approx0.7$ and $0.5$). At the first point they then fall back, to $5.38\pm0.04$ at $\eps\approx0.5$; at the second they are still $5.59\pm0.08$ at $\eps\approx0.36$, where our statistics give out. Theorem~\ref{thm:wu_pwd} concerns the limit $\eps\to0$ and says nothing about how soon it is reached. At three typical points of the attractor the local slopes are near $2$, far below $5.435$ (Fig.~\ref{fig:lorenz_wu}(b)): between $\eps=0.25$ and $\eps=0.04$ they are $2.00$ at all three, and at larger $\eps$ they are between $2.0$ and $2.7$; the pointwise dimension there, about $2.06$, is a limit as $\eps\to0$.

{{\bf\BF $\mu(B(\eps,O))$ for very small $\eps$.} Sampling stops near $\eps=0.2$: since $\mu(B(\eps,O))$ falls like $\eps^{5.4}$, $1.2\times10^{10}$ time units of trajectory spend only about $0.1$ time units in $B(0.16,O)$. Figure~\ref{fig:lorenz_ratio} therefore computes $\mu(B(\eps,O))$, for round balls, as the product of a measured flux and a computed passage time. The $\zz$-axis lies in the stable manifold of $O$, and every trajectory that comes within $\eps\le4$ of $O$ has just crossed the plane $\zz=8$ downward, close to the $\zz$-axis. Let $d$ be the offset of the crossing point from the stable manifold, measured along the unit vector perpendicular to the stable direction of the linearized flow along the $\zz$-axis. (1)~Flux (measured): the number of crossings per unit time with $|d|<\delta$, divided by $2\delta$, is a constant $G$; long trajectories give the same $G$, within its statistical error of $0.08\%$, for every $\delta$ from $0.18$ down to $3\times10^{-7}$, the smallest offsets with enough crossings. (2)~Passage (computed): for each $d$ on a logarithmic grid, $100$ points per decade from $1$ down to $10^{-90}$, the Lorenz equations, with all their nonlinear terms, are integrated by the fourth-order Runge--Kutta method (step $5\times10^{-4}$) from the crossing point until the trajectory leaves the ball of radius $4.5$ about $O$, and the time $\tau(d,\eps)$ it spends in $B(\eps,O)$ is computed as above. Then $\mu(B(\eps,O))=G\int\tau(d,\eps)\,dd$, the integral running over both signs of $d$; no constant is fitted. Double precision suffices down to $d=10^{-90}$: near the $\zz$-axis, $\xx$ and $\yy$ are small and are never added to numbers of order $1$, so they keep their relative accuracy. For $\eps$ below about $0.4$ the computation uses that the flux density stays constant at offsets smaller than those we can sample; this constancy is the content of Assumption~$\cG$, which Appendix~\ref{app:G} proves for the Lorenz origin. Checks: for $1.26\le\eps\le4$, where the long trajectories have standard errors of at most $0.3\%$, the two agree to within $0.1\%$, and at smaller $\eps$ to within one standard error; the planes $\zz=2$ and $\zz=4$ in place of $\zz=8$ give the same $\mu(B(\eps,O))$ to within $0.1\%$, although $G$ differs by a factor of $230$ between the planes; halving the step changes the passage integral by $3\times10^{-9}$ (relative), and doubling the grid by $4\times10^{-4}$. The local slope of $\log\mu(B(\eps,O))$ against $\log\eps$, between $\eps$ and $\eps/1.58$, is $5.14$ at $\eps=4$, $5.36$ at $\eps=1$ and $5.427$ at $\eps=0.1$, and then lies between $5.434$ and $5.437$ for every $\eps$ down to $10^{-12}$; the least-squares slope for $10^{-12}\le\eps\le10^{-2}$ is $5.4354$, equal to $\Dim_2$ to the digits shown. The slow rise of the local slope at $\eps$ of order $1$ is the one seen above for round balls.}
}

\subsection{\texorpdfstring{The H\'enon map, where cold points cannot be seen in simulations}{The Henon map, where cold points cannot be seen in simulations}}
\label{subsec:henon}

{\bf\BF Three cold points.} Recall that the coldness of a point $p$ of an attractor $X$ is $\Delta(p)=\PWD(p)-\dim X$, where $\dim X$ is the pointwise dimension at typical points. We apply it to a fixed point $q$, or to a point on the unstable manifold of $q$ (recall that points on the unstable manifold of $q$ are expected to have the same PWD as $q$; Theorem~\ref{thm:wu_pwd} proves the equality for the Lorenz origin). The Lorenz origin $O$ has $\Delta\approx3.4$ at $\rho=28$ and $\Delta\approx13.2$ at $\rho=190$. The H\'enon map
\begin{equation}
\label{eq:henon_map}
H(x,y)=(1-a x^2+y,\; b x),
\qquad a=1.4,\quad b=0.3,
\end{equation}
has a fixed point $q_H$ in its attractor with $\Delta\approx0.094$ (below). All of our discussion of the H\'enon map is based on simulations. When we simulate the H\'enon map, we see a chaotic attractor. There is no proof that this chaotic attractor exists~\cite{galias2015henon}. In all three cases $\Delta>0$, so the relative density of $q$ compared with a typical point $p$,
\[
\rat(\eps)=\mu(B(\eps,q))/\mu(B(\eps,p))\SIM\eps^{\Delta},
\]
goes to $0$ as $\eps\to0$. The three cases differ in how fast the relative density goes to $0$. This section gives the simulations; Section~\ref{subsec:cold_extreme} asks how small a low-density region would have to be to be recognized as low density.

{\bf\BF Lorenz: mild efforts show a drastic reduction.} For Lorenz the relative density $\rat(\eps)$ drops quickly as the origin is approached: it falls by a factor of $20$ when $\eps$ is replaced by $0.4\,\eps$ ($\rho=28$) or by $0.8\,\eps$ ($\rho=190$). Simulations of modest length plainly show the ``depletion'' (of trajectory points). In Fig.~\ref{fig:lorenz-1}(b) ($\rho=190$, $10^9$ points on a $300\times300$ grid), about a quarter of the region inside the black curve consists of bins that no trajectory has visited. At $\rho=28$ (Fig.~\ref{fig:lorenz-1}(a)) all such bins lie very close to or on the unstable manifold of $O$.

{\bf\BF H\'enon: huge efforts show no reduction.} For the H\'enon map we follow trajectories for $10^{11}$ iterates in all. For each trajectory point $p$ we determine a lower bound $n(p)$ for the number of trajectory points in the disk of radius $R=0.000014$ centered at $p$. This value of $R$ was chosen because it was about the smallest value that we can use. The minimum (over all $p$) of $n(p)$ is $2567$ points; we call this number the \textbf{floor}. Our method examines only about one third of the area of each disk, so $n(p)$ is an undercount of the number of points in the disk. Averaged over all trajectory points, $n(p)$ is $\bar n\approx50{,}664$, and the floor is about $\bar n/20$. Where Lorenz shows empty bins, H\'enon shows a nonzero floor. The floor describes the computed sample and does not constrain regions that were not visited. Our extensive calculations do not rule out much lower density regions, but there is no indication that much longer runs would give significantly different results (see ``Longer runs find no emptier regions'' below).

\begin{figure}
\centering
\includegraphics[width=0.7\textwidth]{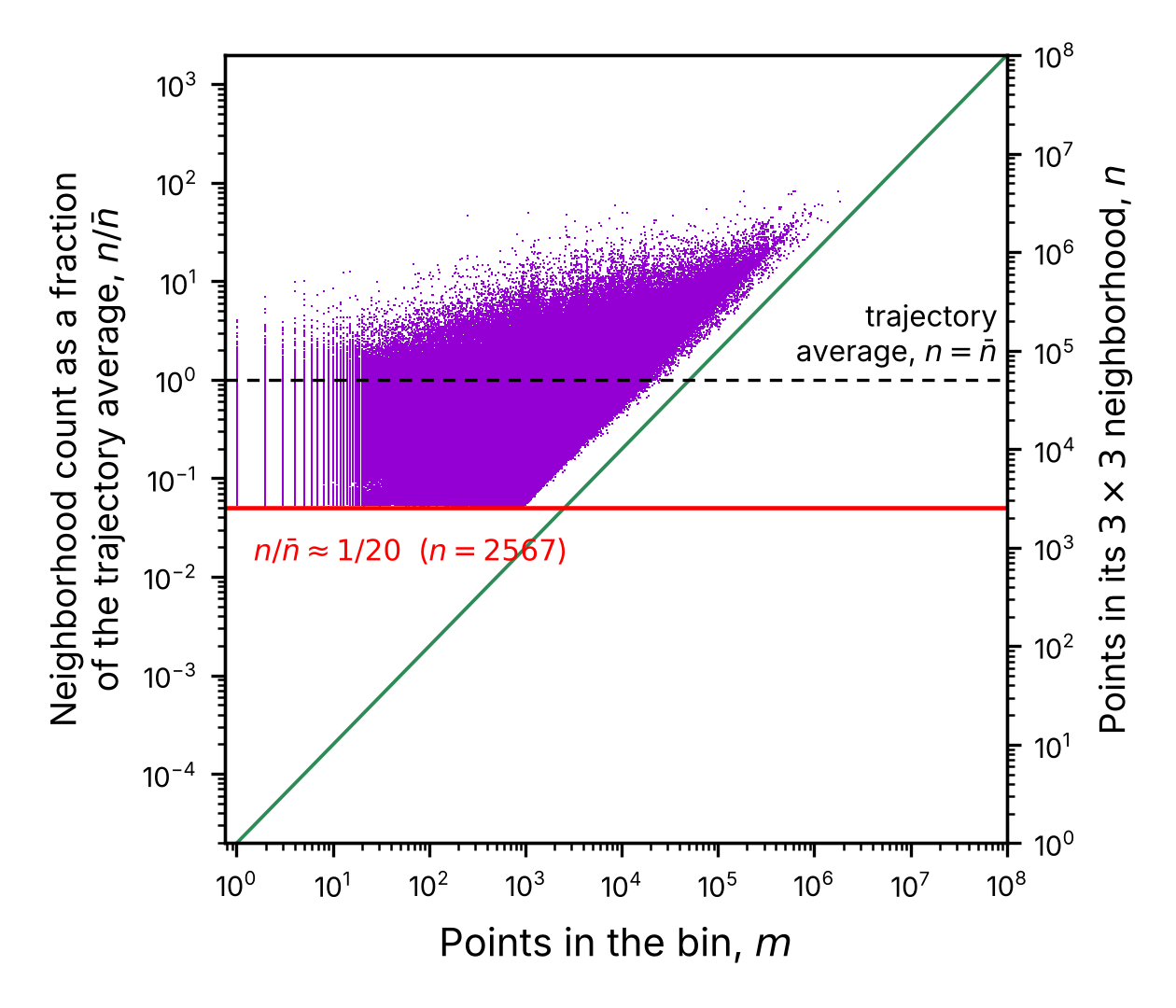}
\caption[The H\'enon attractor appears to have no cold regions]{{\bf\BF Unlike Lorenz, the H\'enon attractor gives the {\it appearance} of having no cold regions.} We cover the H\'enon attractor with a grid of squares that we call bins. For each bin visited at least once we plot a dot at $(m,n/\bar n)$: $m$ is the number of trajectory points in the bin, $n$ is the number in its neighborhood, the $3\times3$ block of bins centered on it, and $\bar n\approx50{,}664$ is the trajectory average of $n$ (right axis: $n$ itself). The square $[-1.5,1.5]^2$ is divided into $600{,}000\times600{,}000$ bins and $10^{11}$ iterates, from four trajectories computed as described in ``How trajectories are computed'' (Section~\ref{subsec:henon}), are binned. All plotted points must lie above the green diagonal, since $m\le n$ always: a bin is one of its own nine. {\bf\BF Red line:} Every visited bin, no matter how few points it contains, has at least $2567$ points in its neighborhood, about $\bar n/20$ (the floor): no dot lies below the red line. Dashed line: $n=\bar n$. A depleted region large enough for the bins to resolve would appear as dots well below the others.}
\label{fig:henon-map-histogram-stat}
\end{figure}

\begin{figure}
    \centering
    \includegraphics[width=0.99\linewidth]{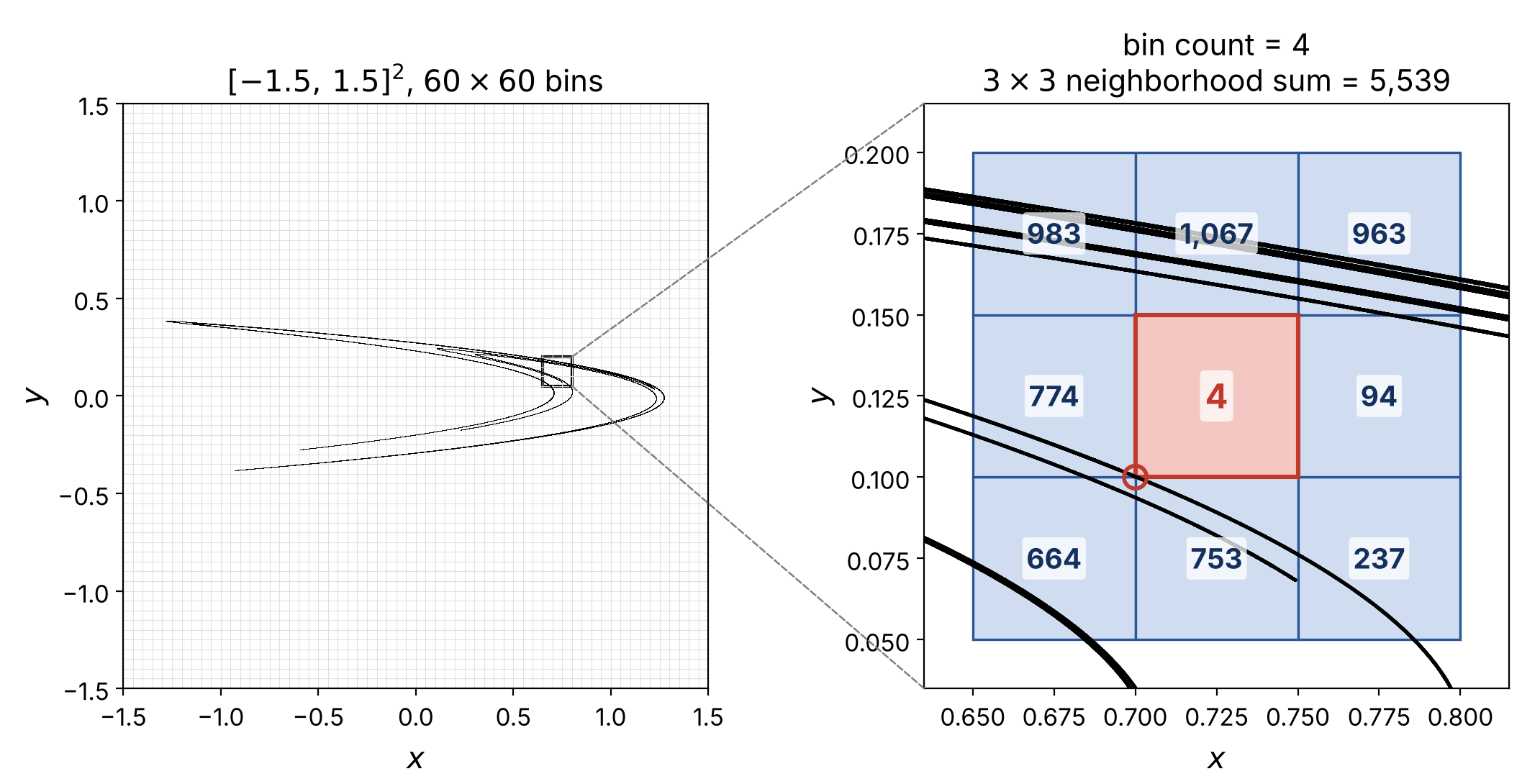}
    \caption[Simplified grid for the H\'enon map]{{\bf\BF Simplified grid for the H\'enon map.} Here a grid of
    $60\times60$ is used to illustrate ideas. The grid on which
    Fig.~\ref{fig:henon-map-histogram-stat} is based uses
    $600{,}000\times600{,}000$. The small box in the left panel is a
    $3\times3$ `neighborhood' of a bin shown on the right. It illustrates how
    a bin can have very few points because only its corner intersects the
    attractor while its neighborhood has a more robust intersection of the
    attractor. Counts are from a run of $10^5$ iterates; the orbit is
    drawn from $2\times10^6$ iterates so that the arcs are legible.}
    \label{fig:henon-grid}
\end{figure}

{\bf\BF How $n(p)$ is computed.} We cover the attractor with a grid of square bins of side $L=5\times10^{-6}$, about $100{,}000$ times narrower than the bins of Fig.~\ref{fig:lorenz-1}(b). Each point $p$ lies in a bin, and the $3\times3$ neighborhood of that bin (Fig.~\ref{fig:henon-grid}) lies inside the disk of radius $R=2\sqrt2\,L$ centered at $p$, covering about a third of the disk's area. We count the trajectory points in those nine bins and call that count $n(p)$. Figures~\ref{fig:henon-map-histogram-stat} and~\ref{fig:henon-grid} give the details. A bin that the attractor only grazes at a corner can hold a single point although the region around the bin is not sparse; the neighborhood count does not have that problem.


{\bf\BF Longer runs find no emptier regions.} We repeated the count with shorter runs. The smallest neighborhood count is $7$ for $10^9$ iterates, $50$ for $3\times10^9$, $215$ for $10^{10}$, $719$ for $3\times10^{10}$ and $2567$ for $10^{11}$. As a fraction of the run, the smallest count rises: $0.7$, $1.7$, $2.1$, $2.4$ and $2.6$ times $10^{-8}$. The shorter the run, the more fluctuations pull the smallest count down. The trajectory average $\bar n$ stays at $5.1\times10^{-7}$ of the run throughout. A low-density region found only by a longer run would pull the fraction down; it never does. The bins visited for the first time late in a run lie next to well-visited bins: the $11{,}981$ bins first visited between $3\times10^{10}$ and $10^{11}$ iterates all have at least $2{,}661$ points in their neighborhoods. Longer runs only fill in the edges of regions already seen.

{\bf\BF How large the fluctuations are.} The neighborhood counts of two of our trajectories differ from those of the other two by about $\sqrt n$, as Poisson counts would (the mean of $(n_A-n_B)^2/n$ is $1.00$ over $68{,}414$ neighborhoods with $1500\le n<3000$).

{\bf\BF The cold fixed point does not stand out.} Many saddle periodic points of the H\'enon attractor are cold (Fig.~\ref{fig:henon-lpwd}). The coldest we found is the fixed point $q_H=(0.6313545,\,0.1894063)$, whose pointwise dimension is expected to be $\Dim_2=1+\beta_1/|\beta_2|\approx1.3521$ (Section~\ref{subsec:cold_extreme}). The K-Y dimension of the attractor is $\dim X\approx1.2583$, so $\Delta\approx0.094$. Yet at the resolution of Fig.~\ref{fig:henon-map-histogram-stat}, with $10^{11}$ iterates, the same count for $q_H$ is $n(q_H)=16{,}209$, about a third of $\bar n$, and $18\%$ of the trajectory points $p$ have smaller $n(p)$: $q_H$ does not stand out. The radius $R$ is too big. Suppose that from radius $R$ on, the relative density $\rat(\eps)$ at $q_H$ fell at the predicted rate $\eps^{\Delta}$. For $\rat(\eps)$ to fall by a factor of $20$, the radius would have to shrink by the factor $20^{-1/\Delta}\approx10^{-14}$, to about $2\times10^{-19}$. The disk of that radius about $q_H$ would receive one trajectory point for every $6\times10^{18}$ points in the disk of radius $R$. Our run gives $n(q_H)=16{,}209$, so detecting any points in the smaller disk would take a run more than $10^{14}$ times longer.

{\bf\BF The most depleted regions we know of lie along the unstable manifold of $q_H$.} We think of the fixed point as the cause of the low density, but its unstable manifold plays a major role, as the unvisited bins along the unstable manifold of $O$ show for Lorenz (Fig.~\ref{fig:lorenz-1}(a)). With our $10^{11}$ iterates, disks about the fixed point can be probed down to a radius of about $10^{-7}$; that $10^{-7}$-neighborhood of the fixed point contains only $42$ points, while the neighborhood of a segment of its unstable manifold can be probed down to $10^{-15}$ and still holds about $60{,}000$ points there. Under the assumption that gives $\PWD(q_H)=\Dim_2$ for the H\'enon fixed point, every point of the unstable manifold of $q_H$ has the same pointwise dimension as $q_H$, just as for the Lorenz origin (Theorem~\ref{thm:wu_pwd}; for a map of the plane such as $H$, see the paragraph ``Maps of the plane'' after Theorem~\ref{thm:wu_pwd}, which needs also a density condition; our data support it, since the trajectory points near the segment are spread uniformly along it, as the next paragraph says). The segment gives an accurate estimate of $\PWD(q_H)$, as we now explain. The estimate does not assume the formula $\PWD(q_H)=\Dim_2$, so it tests the formula.

{\bf\BF From the segment to the fixed point.} The eigenvalues of $DH(q_H)$ have absolute values $1.924$ and $0.1559$, so the exponents of $q_H$ are $\beta_1=\ln1.924\approx0.654$ and $\beta_2=\ln0.1559\approx-1.858$. Take a small square centered at $q_H$, of half-side $\eps$, with sides along the two eigenvectors. Each iterate of $H$ stretches the square along the unstable manifold by the factor $e^{\beta_1}$ and squeezes it toward the unstable manifold by the factor $e^{\beta_2}$. After $n$ iterates the square has become a thin strip along the unstable manifold, of half-length $\eps\,e^{\beta_1n}$ and half-width $\eps\,e^{\beta_2n}$. Stop when the half-length has a fixed size, say $\ell$. Then $n\approx\ln(1/\eps)/\beta_1$, and the half-width is, up to a constant factor,
\[
\delta=\eps\,e^{-|\beta_2|n}=\eps^{\,1+|\beta_2|/\beta_1}=\eps^{\,1/\gamma},\qquad \gamma=\frac{\beta_1}{\beta_1+|\beta_2|}\approx0.2604 .
\]
So the strip is the set of points within about $\delta$ of a segment of the unstable manifold centered at $q_H$. The map $H$ is one-to-one and $\mu$ is invariant, so the strip has the same measure as the square. If $\mu(B(\eps,q_H))\SIM\eps^{D}$ with $D=\PWD(q_H)$, then the measure of the points within $\delta$ of the segment is $\SIM\delta^{\gamma D}$. In the simulation the number of points within distance $\delta$ of the segment falls like $\delta^{0.3524}$ over the eleven decades from $10^{-15}$ to $10^{-4}$. So
\[
\PWD(q_H)\approx\frac{0.3524}{\gamma}\approx1.353,
\]
in agreement with the predicted value $\Dim_2=1.3521$. The argument uses only that $\mu$ is invariant and that the segment contains $q_H$ in its interior. It needs no density condition. (For $D=\Dim_2=1+\beta_1/|\beta_2|$ we have $\gamma D=\beta_1/|\beta_2|=D-1$; so the formula predicts the exponent $0.3521$ for the segment. For any other value of $D$ the exponent $\gamma D$ is different from $D-1$.)

A distance $\delta$ from the segment corresponds to a radius of about $\delta^{\gamma}$ about $q_H$: the distance $10^{-15}$ corresponds to a radius of about $10^{-4}$. The disks about $q_H$ with radii from $10^{-6}$ to $10^{-3}$ give the estimate $1.348$ for $\PWD(q_H)$. That estimate is less accurate, because the small disks hold few points: $921$ at the radius $10^{-6}$, compared with about $60{,}000$ points within $10^{-15}$ of the segment.

The reason we can probe so much closer to the segment than to the fixed point is the dimension of the segment: a fixed point is zero-dimensional, and a curve is one-dimensional. If every point of a curve has pointwise dimension $D$, and the trajectory points near the curve are spread evenly along it, the number of trajectory points in a disk of radius $\eps$ about one of its points falls like $\eps^{D}$, while the number within distance $\delta$ of a segment of the curve falls only like $\delta^{D-1}$: the curve itself accounts for one dimension. For $D\approx1.35$, shrinking the distance by a factor of $10$ costs a factor of $22$ in points for the disk, but only $2.2$ for the segment. The segment above has length $0.2$ and is centered at $q_H$. Segments centered at $q_H$ with lengths from $0.02$ to $1.0$ give exponents between $0.3521$ and $0.3524$, compared with the formula value $\Dim_2-1=0.3521$; divided by $\gamma$ they give estimates of $\PWD(q_H)$ between $1.3521$ and $1.3533$. The trajectory points near the segment are spread uniformly along it, with no extra hole at $q_H$, and all of them lie on one side of the unstable manifold of $q_H$. For a segment of the unstable manifold through a typical point, $1$ plus the exponent estimates the pointwise dimension at typical points; the median over $100$ such segments is about $1.27$, close to $\dim X\approx1.258$.

{\bf\BF The depletion near a segment of the unstable manifold.} For comparison we take the $100$ segments through typical points near $q_H$ used above, each of the same length as the segment through $q_H$. At $\delta=10^{-4}$ the segment through $q_H$ holds about as many points as the median of these segments. At $\delta=10^{-12}$ it holds about a fifth as many, and only one of the $100$ holds fewer; at $\delta=10^{-15}$ it holds about a tenth as many, and none holds fewer. The depletion caused by the cold fixed point becomes detectable at distances of about $10^{-12}$ from its unstable manifold.

{\bf\BF How trajectories are computed.} Due to finite precision, a computed trajectory can fall into a long periodic loop~\cite{grebogi1988roundoff}; in double precision a H\'enon trajectory does so after about $10^{10}$ iterates, and trajectories from different starting points merge. We therefore iterate $H$ in quadruple precision (double-double arithmetic), with about $32$ significant digits, and we checked that our trajectories have not fallen into a loop: we record about one state in a million, and no recorded state occurs twice, either within one trajectory or in two of them. A run that contains a repeated point is discarded. Figure~\ref{fig:henon-map-histogram-stat} combines four such trajectories of $2.5\times10^{10}$ iterates each, from different starting points; the counts near the unstable manifold use $100$ trajectories of $10^{9}$ iterates. The unstable manifold of $q_H$ is computed from its power series at $q_H$, accurate far below $10^{-15}$.

\subsection{How small would a low-density region have to be to be recognized as low density?}
\label{subsec:cold_extreme}

{\bf\BF The coldest point of the H\'enon attractor.}  For a two-dimensional $C^2$ invertible map with one unstable and one stable
exponent, the candidate
\[
    P=1+\frac{\beta_1}{|\beta_2|}
\]
is the known expression for the pointwise dimension of a saddle periodic point
\cite{grebogi1988} (see ``Prior work''). The argument of Ref.~\cite{grebogi1988} for this expression is heuristic, not rigorous. Here we use this two-dimensional
formula to ask a different question, about what simulations can show: whether saddle
periodic points produce visibly depleted neighborhoods in the H\'enon
attractor.

\begin{figure}
\centering
\includegraphics[width=0.99\textwidth]{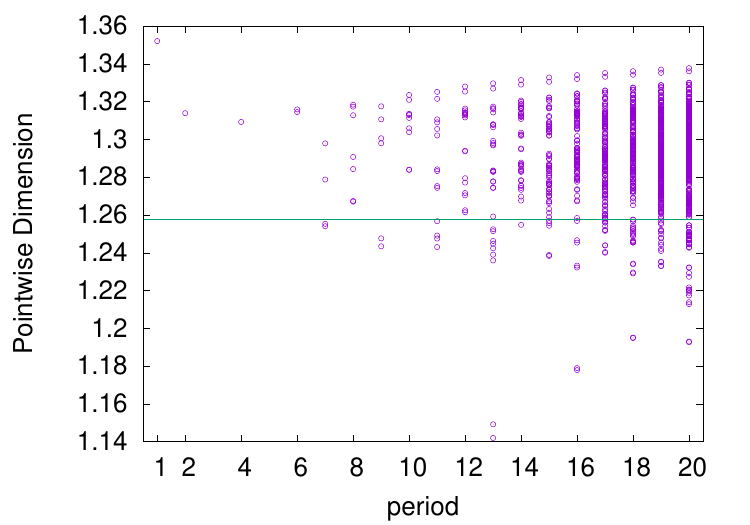}
\caption[PWD of periodic saddle orbits of the H\'enon map]{{\bf\BF PWD of periodic saddle orbits in the H\'{e}non
map ($a=1.4$, $b=0.3$), for periods 1 through 20.}
The higher the dot, the higher the PWD of that orbit, and the colder the orbit.
The coldest is the fixed point, period $1$, the dot in the upper left.
Green horizontal line: K-Y dimension of the attractor.}
\label{fig:henon-lpwd}
\end{figure}

Many saddle periodic points of the
H\'enon attractor are cold, but not all; cold points are above the green horizontal line (the K-Y dimension of the attractor) in Fig.~\ref{fig:henon-lpwd}. The coldest periodic point we found is the fixed point that is in the attractor, $q_H=(0.6313545,\;0.1894063)$. Its $\PWD$ is expected to be $\Dim_2=1.3520909$.
Some periodic points have a pointwise dimension smaller than
the average attractor dimension --- these would be \emph{hot}
spots, a topic not addressed in this paper. The lowest dot in Fig.~\ref{fig:henon-lpwd}, at about $1.142$, belongs to an orbit of period $13$, well below the K-Y dimension of the attractor ($\approx1.258$). We have checked numerically that this orbit lies in the attractor; the membership is a numerical observation, not a proved statement.
For the H\'{e}non map with $a=1.4$, $b=0.3$, and all
unstable periodic orbits up to period 20 that we found, the candidate PWD
values $P = 1 + \beta_1/|\beta_2|$
remain close to the K-Y
dimension of the attractor ($\approx 1.26$) and do not exceed it
by a large margin (Fig.~\ref{fig:henon-lpwd}). The periodic orbits
were found by the method of Biham and Wenzel~\cite{BihamWenzel1989}, which
assigns to each periodic sequence of signs at most one orbit and finds it
when it exists; for these parameter values Biham and Wenzel obtained all
orbits up to period $28$. The method is not proved to find every orbit, so
our list is likely, but not certainly, complete. Galias~\cite{Galias2001}
used interval methods to find, rigorously, all periodic orbits of the
H\'enon map up to period $30$ in a trapping region; comparing the number of
orbits of each period with his would settle completeness, but we have not
made that comparison. The
search can nonetheless be summarized simply. The H\'enon Jacobian has
determinant $-b$ at every point, so along a period-$n$ orbit the two
exponents per iterate satisfy $\beta_1+\beta_2=\log b$, and
\[
\Dim_2=1+\frac{\beta_1}{|\log b|+\beta_1},
\]
which increases with $\beta_1$. The coldest periodic orbit is therefore the
most strongly expanding one, and among the orbits we found the most strongly expanding orbit is the fixed point, where $\Dim_2=1.3521$ against a K-Y dimension of
$1.2583$, an excess $\Delta\approx0.0938$. The fixed point  lies on the attractor. The eigenvalues of $DH(q_H)$ are
$\lambda_u=-1.9237389$ and $\lambda_s=0.1559463$, so the exponents of $q_H$ are
$\beta_1=\log|\lambda_u|=0.6542706$ and
$\beta_2=\log|\lambda_s|=-1.8582434$, and
\begin{equation}
\label{eq:henonP}
\Dim_2=1+\frac{\beta_1}{|\beta_2|}=1.3520909 .
\end{equation}

{\bf\BF How fast a cold point empties as $\eps$ shrinks.} Let $q$ be a cold steady state or fixed point of an attractor $X$ with invariant measure $\mu$, let $p$ be a typical point of $X$,
so that \begin{align*}
\mu(B(\eps,q))&\SIM\eps^{\PWD(q)}\quad\text{and}
\\
\mu(B(\eps,p))&\SIM\eps^{\dim X}.
\end{align*}
Recall that the coldness of $q$ is
\begin{equation}
\label{eq:Delta}
\Delta=\PWD(q)-\dim X>0,
\end{equation}
where $\dim X$ is the pointwise dimension at typical points $p$. Note: $\Delta>0$ since $q$ is cold.

Write $q_L$ for the Lorenz steady state $O$.
At $q_L$ (Lorenz, $\rho=28$), $\Delta\approx5.435-2.06\approx3.4$. At $q_H$ (H\'enon), the K-Y dimension of the attractor is $\dim X\approx1.2583$, so $\Delta\approx0.094$, about $36$ times smaller. 
The relative density of $q$ compared with a typical point $p$ is the ratio $\rat(\eps)=\frac{\mu(B(\eps,q))}{\mu(B(\eps,p))}\SIM\eps^{\Delta}$, so $\rat(\eps)$ tends to $0$ as $\eps\to 0$.
The bigger $\Delta$ is, the faster $\rat(\eps)$ goes to zero.

{\bf\BF Choose $r<1$ so that $\rat(r\eps)\approx\frac{1}{20}\rat(\eps)$.}
(See ``Why we use a factor of 20'' below.)
Notice that
$\rat(r\eps)\approx r^{\Delta}\rat(\eps)$,
so
$r^{\Delta}\approx\frac{1}{20}$.

For Lorenz, $r\approx0.4$ (since $2.5^{3.4}\approx22$).

For H\'enon, $r\approx10^{-14}$ (since $10^{14\times0.094}\approx21$).

\begin{figure}[!tbp]
\centering
\includegraphics[width=0.8\textwidth]{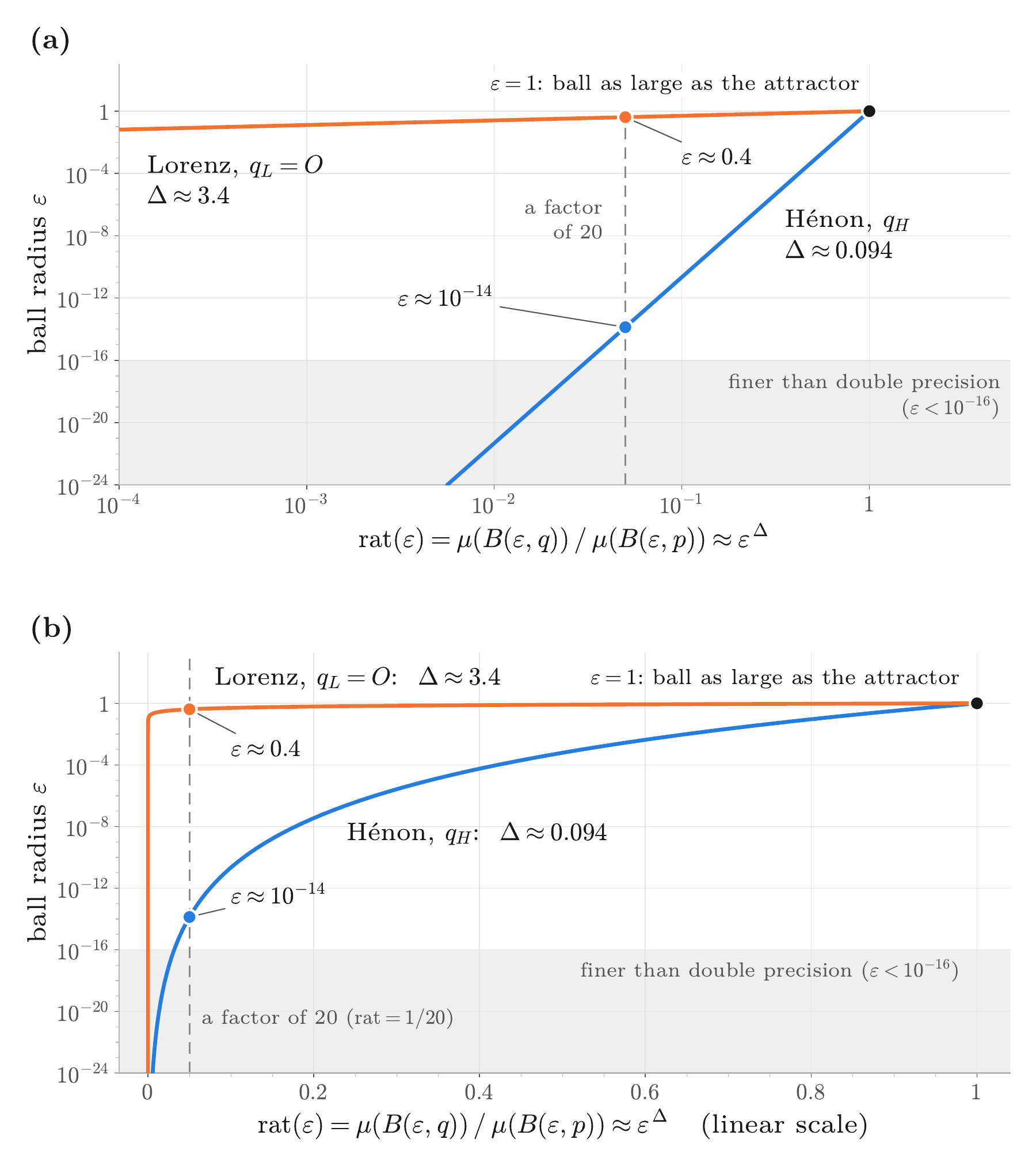}
\caption[How fast a cold point empties as $\eps$ shrinks: Lorenz and H\'enon]{\label{fig:rat}{\bf\BF How fast a cold point empties as $\eps$ shrinks: Lorenz and H\'enon.} The radius $\eps$ as a function of $\rat(\eps)=\mu(B(\eps,q))/\mu(B(\eps,p))\approx\eps^{\Delta}$, with $\rat$ on a logarithmic scale in (a) and a linear scale in (b). As $\rat$ decreases, the H\'enon curve (blue) shows that $\eps$ must decrease very rapidly, whereas for Lorenz (orange) $\rat$ can be decreased a great deal while $\eps$ decreases only slightly. Dots and dashed line: a factor of $20$, $\rat=1/20$. Gray: $\eps<10^{-16}$, finer than double precision.}
\end{figure}

Figure~\ref{fig:rat} shows the two cases. As $\rat$ decreases, the H\'enon curve shows that $\eps$ must decrease very rapidly, whereas for Lorenz $\rat$ can be decreased a great deal while $\eps$ decreases only slightly.

{\medskip\noindent{\bf\BF Why we use a factor of 20.}   The floor of Fig.~\ref{fig:henon-map-histogram-stat} is about $1/20$ of the trajectory average, so a neighborhood depleted by a factor of $20$ would be about as sparse as the sparsest neighborhoods that the simulation found. Readers can repeat the estimates with any factor $F$ they prefer. Bins as large as the attractor show no depletion, so, in units in which the attractor has size of order one, and if $\rat(\eps)\SIM\eps^{\Delta}$ holds down to the bin size, a depletion by the factor $F$ needs bins with
\begin{equation}
\label{eq:detect}
\eps \;\le\; F^{-1/\Delta}.
\end{equation}
 This bound is the computation of $r$ above, started from $\eps=1$: shrinking a ball of size of order one by the factor $r=\eps$ deepens its deficit by $r^{\Delta}$, and $r^{\Delta}\le\;$$1/F$ is Eq.~\eqref{eq:detect}.

At the Lorenz origin, with $F=20$, Eq.~\eqref{eq:detect} allows bins as large as about $0.4$, which is why the depletion near the cold points is plainly visible in
Fig.~\ref{fig:lorenz-1}(a) on a grid of only $300\times300$.

For the H\'enon map Eq.~\eqref{eq:detect} requires bins of about $10^{-14}$ (Fig.~\ref{fig:rat}). The grid of
Fig.~\ref{fig:henon-map-histogram-stat} has $600{,}000$ bins on a side, so its
bins are about $5\times10^{-6}$ across, more than eight orders of magnitude too coarse.}

{\bf\BF In a simulation, how many points ``$M$'' are needed in $B(\eps,q)$ for each point in $B(r\eps,q)$?} The answer is
$M=\mu(B(\eps,q))/\mu(B(r\eps,q))\approx r^{-\PWD(q)}$, since the number of points of a long trajectory that fall in a ball is proportional to the ball's measure.

For Lorenz, $q_L$, $r\approx0.4$, so $M=r^{-\PWD(q_L)}\approx125$.

For H\'enon, $q_H$, $r\approx10^{-14}$, so $M=r^{-\PWD(q_H)}\approx6\times10^{18}$.

The values of $r$ and $M$ above are order-of-magnitude estimates.

\medskip\noindent{\bf\BF Cold points and extreme events.} Some examples for which our results are proved are very cold, including the Lorenz origin. In contrast, the H\'enon fixed point is slightly cold by our definition: $\Delta\approx0.094<1$. Visits close to a cold point are extreme events. Near a very cold point such as the Lorenz origin, simulations show the depletion at once. Near the slightly cold H\'enon fixed point, the depletion is out of reach of simulations (at $q_H$, $r\approx10^{-14}$ and $M\approx6\times10^{18}$), and it appears only within about $10^{-12}$ of the unstable manifold of $q_H$, where the segment holds about a fifth as many points as the median of $100$ segments of the same length through typical points (Section~\ref{subsec:henon}). The formula predicts both before any computation is run.

\subsection{An eight-dimensional example: Lorenz 1996}
\label{sec:lorenz96}

{
The Lorenz 1996 system~\cite{lorenz_1996} with $N=8$ and $F=8$,
\[
\dot x_i=(x_{i+1}-x_{i-2})\,x_{i-1}-x_i+F,\qquad i=1,\dots,8\ \ (\text{indices mod }8),
\]
has a chaotic attractor $X$ of K-Y dimension $5.38$
\cite{SaikiSanjuanYorke2018} (our estimate of $\dim X$) and a steady state $x^*=(8,\dots,8)$. Its
exponents are four unstable ones, $7,7,4.66,4.66$, and four stable ones,
$\beta_5=-1$, $\beta_6=\beta_7=-6.66$ and $\beta_8=-17$. So $K=4$, and the
candidate dimensions are
\[
\Dim_5\approx27.3,\qquad \Dim_6=\Dim_7\approx8.35,\qquad \Dim_8\approx7.53 .
\]
Figure~\ref{fig:l96_candidates}, in the Introduction, shows these candidate dimensions. The dimension rule~\eqref{eq:dimrule} (Section~\ref{sec:robust_dim}, a heuristic) suggests that $\beta_J$ cannot be robustly active when $J>\dim X$, here for $J=6,7,8$, which leaves $\beta_5$ as the
only exponent we expect to be active. For this system we can prove that $\beta_6$, $\beta_7$ and $\beta_8$ are passive.

\begin{proposition}[Only $\beta_5$ can be active at $x^*$]
\label{prop:l96_passive}
Consider the Lorenz 1996 system with $N=8$ and $F=8$. Let $W^{ss}(x^*)$ be the strong stable manifold of $x^*$, which consists of $x^*$ and the points that approach $x^*$ at one of the exponential rates $\beta_6$, $\beta_7$, $\beta_8$. Except for $x^*$, the attractor $X$, and more generally every bounded invariant set, lies inside the sphere $\|x\|=\|x^*\|$, while $W^{ss}(x^*)$ lies outside the sphere. Hence $\beta_6$, $\beta_7$ and $\beta_8$ are passive.
\end{proposition}

\noindent The proof is in Appendix~\ref{app:passive:l96}. Its idea is that $E(x)=\frac12\bigl(\|x\|^2-\|x^*\|^2\bigr)$ is negative inside the sphere and positive outside, and that $e^tE$ decreases along every trajectory other than $x^*$. On $W^{ss}(x^*)$ the product $e^tE$ tends to $0$ as $t\to\infty$, so $E>0$; on a bounded invariant set the product tends to $0$ as $t\to-\infty$, so $E<0$ (in both cases except at $x^*$).

\medskip\noindent{\bf\BF The prediction.} Suppose that $x^*\in X$. Then some other point of $X$ tends to $x^*$, by the argument that shows in Section~\ref{subsec:active_eigenvectors} that at least one stable exponent is active; that argument uses only the stable and unstable manifolds of $x^*$. The exponential rate at which the point tends to $x^*$ is one of the stable exponents, and by Proposition~\ref{prop:l96_passive} the rate is $\beta_5$. So $\beta_5$ is active, and Eq.~\eqref{eq:conj_intro} predicts
$\PWD(x^*)=\Dim_5\approx27.3$, five times the dimension of the attractor.
Whether $x^*$ lies in $X$ we do not know. The value is a prediction of Conjecture~\ref{conj:main}. It does not follow from our theorems, even if $x^*\in X$. Six of the eight eigenvalues at $x^*$ are complex, so the theorem to use would be Theorem~\ref{thm:gen}, for complex eigenvalues. Its hypothesis (L1) asks for coordinates near $x^*$ in which the flow is exactly linear. Sternberg's theorem does not give such coordinates here, because the eigenvalue $-17$ is $17$ times the eigenvalue $-1$, so the non-resonance condition~\eqref{eq:sternberg} fails. We have not verified (L1) or Assumption~$\cG$ at $x^*$.

If $x^*\in X$ and the prediction is correct, a typical trajectory spends a fraction of time of order
$\eps^{27.3}$ within distance $\eps$ of $x^*$, and it enters that
neighborhood at a rate with the same exponent; so after a time $\tau$ its
closest approach to $x^*$ should be of order $\tau^{-1/27.3}$.
Figures~\ref{fig:l96_fraction} and~\ref{fig:l96_closest} show long runs.
In Fig.~\ref{fig:l96_fraction} the fraction of time within $\eps$ of $x^*$
stays within a factor $2.5$ of a line of the predicted slope $27.3$, placed by hand, for
$5.5\lesssim\eps\lesssim8.5$: almost five decades in the
fraction, but only a factor $1.55$ in $\eps$, and at distances that are a
sizable part of the attractor's extent (the fraction is close to $1$ by $\eps\approx23$), probably outside the region where the linearization at
$x^*$ applies. A least-squares line through the points with
$5.5\le\eps\le8.5$ has slope about $25.4$. In Fig.~\ref{fig:l96_closest} the closest approach in runs of
length up to $\tau\approx8\times10^{8}$ decreases roughly like
$\tau^{-1/25}$; over the range shown, this line and $\tau^{-1/27.3}$ differ
by less than the scatter between runs. Neither figure measures
$\PWD(x^*)$ or decides whether $x^*\in X$; both are consistent with the
prediction. They also support the assumption $x^*\in X$, which we cannot prove: the closest approach keeps decreasing, with no sign of leveling off, as it would if $x^*$ were at a positive distance from $X$. They also show how hard the question is: $15$ trajectories followed to $\tau\approx8\times10^{8}$ come no closer to $x^*$ than about $4.5$.

\begin{figure}[!tbp]
\centering
\includegraphics[width=0.6\textwidth]{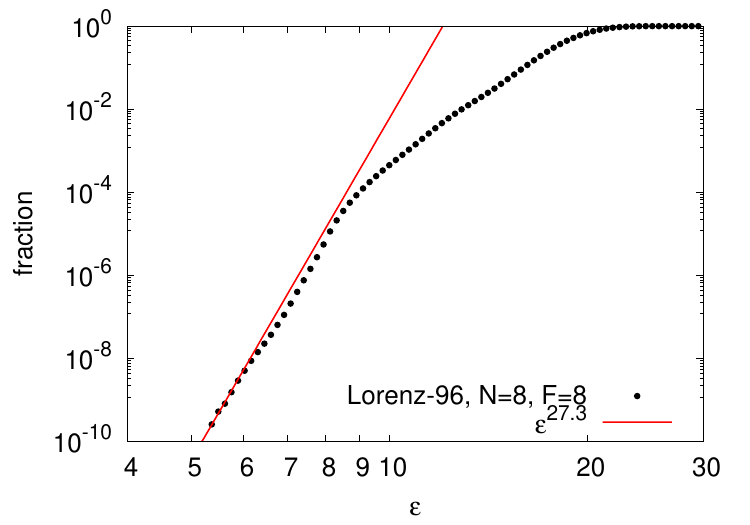}
\caption[Lorenz 1996: fraction of time within $\eps$ of the steady state]{\label{fig:l96_fraction}{\bf\BF Lorenz 1996 ($N=8$, $F=8$):} the fraction
of time a trajectory spends within Euclidean distance $\eps$ of the steady state
$x^*=(8,\dots,8)$ (dots), and a line of the predicted slope $27.3=\Dim_5$
(red), placed by hand, not fitted. One run of length $T=10^9$ after a
transient of $10^3$, fourth-order Runge--Kutta with step $0.01$ ($10^{11}$ steps), sampled
at every step. The lowest points rest on very few close passes: a fraction
of $5\times10^{-10}$ is about $50$ of the $10^{11}$ steps, made in three passes.}

\end{figure}

\begin{figure}[!tbp]
\centering
\includegraphics[width=0.6\textwidth]{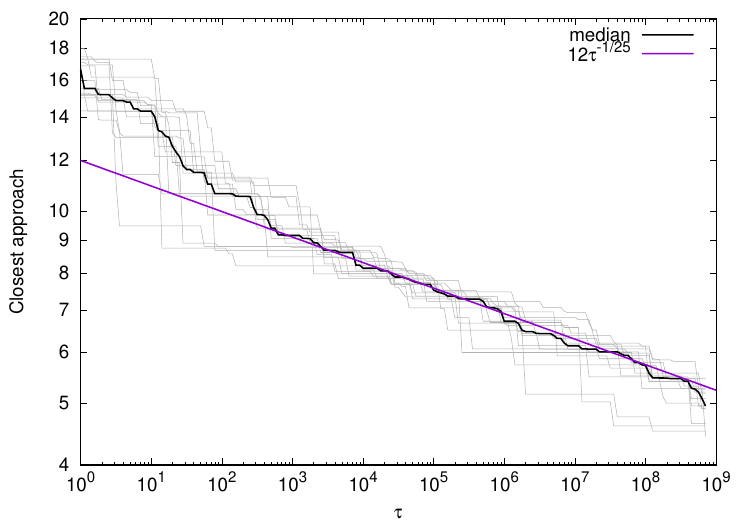}
\caption[Lorenz 1996: closest approach to the steady state]{\label{fig:l96_closest}{\bf\BF Lorenz 1996:} the closest approach to
$x^*$ up to time $\tau$ in $15$ runs (gray) and their median at each time (black),
with the line $12\,\tau^{-1/25}$ (purple); fourth-order Runge--Kutta
with step $0.01$, Euclidean distance checked at every step. The prediction
$\PWD(x^*)=27.3$ corresponds to the exponent $-1/27.3$.}
\end{figure}}

\section{Discussion}
\label{sec:discussion}

\subsection*{How we arrived at the statement of the result}
For two years we investigated cold points in a variety of dynamical systems before we arrived at a conjecture
for the formula, and for much of that time we looked in the wrong direction. Arriving at the conjecture required our
investigation of the Lorenz system. The turning point was the simulation of Fig.~\ref{fig:lorenz-3}: the fraction of time a typical Lorenz
trajectory spends within $\eps$ of $O$ scaled as $\eps^{5.435}$. The K-Y
expression evaluated with all three exponents of $O$ gives $2.401$, far from
$5.435$; but $5.435$ turned out to be $1+\beta_1/|\beta_2|$, the K-Y
expression that leaves out the most strongly contracting exponent $\beta_3$.
Asking why $\beta_3$ does not enter is what led us to distinguish between
active and passive exponents. The simulation did not start this work, and it
does not prove the formula; it told us which way to look.
A second simulation came later and motivated Assumption~$\cG$: on a Poincar\'e section of the Lorenz attractor,
the fraction of crossings within a distance $d$ of $W^s(O)$ grows in proportion to $d$
(Figs.~\ref{fig:lorenz-poincare} and~\ref{fig:poincare_cdf}). Both studies are motivation: the proofs do not use them.

We describe how the questions addressed in this paper arose, what we found, and how that relates to the literature. 
Students often do not realize how frequently researchers answer questions they themselves have posed and that it can take a long effort to formulate the question correctly. 
Now that AIs are quite good at answering well-formulated problems, being able to work with AIs and formulate questions for the AIs to attempt to solve is an especially valuable skill. The research papers that AIs have been trained on rarely put much emphasis on how a problem is chosen, how it is found. Here, we describe our process for creating the questions addressed in this paper.
One source of questions is trying to explain what simulations show. Each picture can be viewed as a puzzle: why are we seeing what we see? The key example we started with is the Lorenz system, though we expect our result to apply to generic chaotic differential equations and maps.  

We study $\PWD(q)$ for a saddle steady state $q$ of
\begin{equation}
\label{eq:ODE}
\frac{d}{dt}x(t) = F(x(t)), \quad F(q) = 0,
\end{equation}
where $F$ is {$C^\infty$}.

{\bf A note on ``almost every'' claims and counterexamples.}
When a statement claims that a formula almost always holds, a single
example where it fails is not a counterexample: a supposed counterexample
must be shown to be robust. For example, the claim that the K-Y dimension
formula holds for almost every chaotic attractor cannot be falsified by a
single example. It is easy to construct isolated examples where the
formula fails~\cite{kaplan1984lyapunov}, but so far all known failures
are fragile. Gr\"oger and Hunt~\cite{grogerHunt2013} analyze a family of
examples (coupled skinny baker's maps) and make precise the sense in
which such failures are non-generic.

We have derived an explicit formula for the PWD of a hyperbolic
saddle steady state or fixed point in terms of local eigenvalues and the
active/passive geometry of the stable manifold. What is proved, and under which hypotheses, is listed in the Introduction under ``What we prove'' and ``What we do not prove''.

Cold points are cold because they are rarely visited, not because
trajectories leave quickly once they arrive (Theorem~\ref{thm:avg_transit_nd}).

The algebraic coincidence between the PWD formula and the
K-Y formula is discussed in Section~\ref{sec:L}.
The formula for $\PWD(q)$ at a saddle steady state is a theorem under the hypotheses of Section~\ref{sec:theorem} (Theorem~\ref{thm:general}), with every hypothesis verified at the Lorenz origin (Corollary~\ref{cor:lorenz}); the global K-Y formula
remains a conjecture that may fail in phase-space dimensions three and
above.

The proofs in this paper assume Assumption~$\cG$ (proved at the Lorenz origin, Appendix~\ref{app:G}),
which
{requires the transverse flux $g$ of
Eq.~\eqref{eq:transverse_flux} to have a positive limiting ratio to
Lebesgue measure on the anisotropically shrinking boxes at $\partial E_\cJ$:
\[
\Lambda \;=\; \lim_{\delta\to0}
\frac{g(\delta\!\cdot\!A)}{\operatorname{Leb}(\delta\!\cdot\!A)}
\quad\text{for every box } A\subseteq B_Y .
\]}

\section{Dimension counting}%
\label{sec:robust_dim}

{This section gives a heuristic dimension count.
Only the dimension rule~\eqref{eq:dimrule} is used elsewhere, in Section~\ref{sec:lorenz96}, and there as a heuristic.

\medskip\noindent{\bf\BF Dimension counting.} Two sets in an
$M$-dimensional space can intersect robustly --- in a way that survives
small perturbations of either set --- only if the sum of their dimensions
is at least $M$. (Two smooth curves in the plane cross robustly, with dimensions summing to exactly $M$.) We apply this dimension count on $\partial B(1)$, which has dimension
$M=N-1$. Write $\dim X$ for the dimension of the attractor $X$, by which we mean the dimension of its physical measure $\mu$ (see below). Since the
flow is transverse to $\partial B(1)$, the flux measure $\gamma$ has
dimension $\dim X-1$, and $\partial E_k$ has dimension $N-k$. A robust
intersection of $\partial E_k$ with the set where $\gamma$ lives is
therefore possible only if
\begin{equation}\label{eq:dimrule}
  (N-k)+(\dim X-1)\;\ge\;N-1,
  \qquad\text{\ie,}\qquad k\mathrel{\le}\dim X .
\end{equation}
We call~\eqref{eq:dimrule} the \textbf{dimension rule}: $\beta_k$ is active only if $k\le\dim X$. It is a rule for flows, and it is a heuristic, not part of our theorems. We believe it is a very reliable heuristic for almost every flow.
So we can expect the exponent $\beta_k$ to be robustly active only when
$k\le\dim X$, and the largest such index is the integer part of $\dim X$. For the
Lorenz attractor $\dim X\approx2.06$, so only $k=2$ qualifies: $\beta_2$ can be
robustly active and $\beta_3$ cannot; and Proposition~\ref{prop:lorenz_passive} proves that $\beta_3$ is in fact passive for the classical parameter values.

Dimension counting says only when an intersection \emph{can} be robust; it
does not say that the two sets come near each other at all. Nearness is what the assumption $q\in X$ supplies: it puts $\gamma$ near
$\partial E_{K+1}$, and the deeper boundaries are nested inside it,
$\partial E_k\subset\partial E_{K+1}$ for $k>K+1$. The count then bounds
how deep into that nest the flux can reach robustly.

The dimension here is the Hausdorff dimension of the measure: the smallest
dimension of a set of positive measure. When $\mu$ is exact-dimensional,
this dimension equals the information dimension, the pointwise dimension at
$\mu$-typical points; by the K-Y conjecture this dimension is then the
Lyapunov dimension.
The dimension count itself concerns the Hausdorff dimensions of sets; using $\dim X$, the dimension of the measure, in place of the Hausdorff dimension of the set $X$, which can be larger, is part of the heuristic.

\medskip\noindent{\bf\BF Two consequences of the count.} First, the
attractor of a dissipative flow has dimension $\dim X<N$, so the condition
$k\le\dim X$ always fails for $k=N$: the most strongly contracting direction
$\beta_N$ is never robustly active. Second, the assumption $q\in X$ makes
$\beta_{K+1}$ active, and this activity can be robust only if $K+1\le\dim X$. A saddle
can therefore lie robustly in a chaotic attractor only when it has at most $\dim X-1$ unstable directions. In three dimensions, where $\dim X<3$, this
excludes a saddle with two unstable directions and one stable direction:
its stable manifold intersects $\partial B(1)$ in just two points, and a flux
of dimension $\dim X-1<2$ misses them after almost every small perturbation.
The Lorenz origin, with $K=1$ and $\dim X\approx2.06$, satisfies $K+1\le\dim X$,
though only just. Like the rest of this section, these arguments are heuristics:
they make Assumption~$\cA$ plausible but do not replace it.

}

{\section{Pointwise dimension at almost every point: what has been proved}
\label{sec:ae}
This paper is about the pointwise dimension at special points; here we list, for reference, what is proved about typical points. A measure $\mu$ is \emph{exact dimensional} if $\PWD(x)$ exists and has the same value at $\mu$-almost every $x$; this value is then the dimension of $\mu$~\cite{Young1982}. Young~\cite{Young1982} proved that an ergodic invariant measure of a $C^{1+\alpha}$ diffeomorphism of a surface with Lyapunov exponents $\lambda_1>0>\lambda_2$ is exact dimensional, with $\PWD(x)=h\,(1/\lambda_1+1/|\lambda_2|)$, where $h$ is the entropy of $\mu$; for an SRB measure $h=\lambda_1$~\cite{ledrappieryoung1985a}, and the value is $1+\lambda_1/|\lambda_2|$, the K-Y formula~\cite{kaplan1979}. In any dimension every hyperbolic invariant measure of a $C^{1+\alpha}$ diffeomorphism, one whose Lyapunov exponents are all different from zero, is exact dimensional~\cite{ledrappieryoung1985b,Ledrappier1987,Eckmann1985,barreiraPesinSchmeling1999}; whether the value is given by the K-Y formula is the Kaplan--Yorke conjecture~\cite{frederickson1983}, which is not known in general. With a zero exponent exact dimensionality can fail~\cite{LedrappierMisiurewicz1985,KalininSadovskaya2002}. For a flow the direction of the flow adds $1$~\cite{BarreiraRaduWolf2004,CabyGianfelice2025}, and the physical measure of the geometric Lorenz flow is exact dimensional~\cite{steinberger2000,galatoloPacifico2010}; we have not checked which hypotheses of these papers have been verified for the Lorenz equations themselves. Every statement above is about $\mu$-almost every point. None says anything about a fixed point, a periodic orbit or the unstable manifold of a steady state, the subject of this paper (Theorems~\ref{thm:general} and~\ref{thm:wu_pwd}); for periodic points of maps of the plane a formula was proposed by Grebogi, Ott and Yorke~\cite{grebogi1988}. General references are the books of Pesin~\cite{Pesin1997} and Barreira~\cite{Barreira2008}.

}
\section*{Acknowledgments}

We thank Ellen Yorke and Miguel Sanju\'an for many valuable discussions. We thank Sebastian van Strien for helpful correspondence clarifying the $C^2$ linearization condition at hyperbolic fixed points and for directing us to the theorems of Sternberg~\cite{Sternberg1957,Sternberg1958}. We thank Warwick Tucker and Fabian Immler: our proof at the Lorenz origin builds on their computer-assisted proofs of the Lorenz attractor~\cite{tucker2002focm,Immler2018}, and we used the data they made public~\cite{TuckerData,ImmlerData}. The main dimension formula of this paper was
obtained only after two years of investigation of cold points conducted before we began using an AI;
thereafter Claude (beginning with the model Opus 4.6 and continuing through Fable 5.2) collaborated with the authors throughout, helping prove results,
drafting text, and keeping the papers of this project consistent with one
another. Given a proposition we wanted, Claude would often draft a
proof, sometimes without our assistance --- for example, for the average
time trajectories spend in $B(\eps)$. Our earlier work on cold points, over several years, rested on simulations by the authors, with Fortran programs written by Y.~Saiki. OpenAI's ChatGPT reviewed a draft of this work. The review found errors, which we have corrected, and suggested ways to shorten our proofs for the Lorenz origin. We have verified every result of Claude and of ChatGPT used here, and the authors
take full responsibility for the correctness of all results.

\bibliographystyle{abbrv}
\bibliography{main-fuzzy}

\appendix
{\bigskip
\begin{center}
{\Large\bfseries Appendices}
\end{center}
\medskip
 One of our aims has been to make the proofs detailed enough to be read by a mathematics graduate student, though we have surely missed that goal in some places.
}

\clearpage
\section{Entry-set areas: the active face in any dimension}%
\label{app:areas}
{\bf\BF What this appendix does.}

{It proves Theorem~\ref{thm:up_geometric}: the area of the up-stream set $\Up(\eps)$, the set of starting points on $\partial B(1)$ whose trajectories reach $B(\eps)$ before leaving $B(1)$, has $\eps$-exponent $\Pallmin$. Lemma~\ref{lem:core_areas} (Section~\ref{sec:theorem}) gave the exact area $2^N\eps^{\Dim_J}$ of each entry set $S_J(\eps)$, the points that start on the face $J$ and arrive through the face $J$ of $B(\eps)$. What is left is the slivers: points that start on one stable face and arrive through another. Lemma~\ref{lem:areas_linear} finds the $\eps$-exponent of the area of all the points of one face that reach $B(\eps)$, slivers included, in any dimension. The rest of the appendix makes the face $|v_0|=1$ explicit for $N=3$, $K=1$. Everything rests on one fact: in the linearized coordinates $|x_j(t)|=|x_{j,0}|e^{\beta_jt}$, so the times at which a trajectory enters and leaves $B(\eps)$ are explicit logarithms. The computation is carried out in the geometry of Section~\ref{subsec:linearization}.}

Recall from Section~\ref{sec:theorem} the arrival sets of
$\partial B(1)$ (Fig.~\ref{fig:cube_uv}): trajectories from
$\Shattwo(\eps)$ (blue in the figures) enter $B(\eps)$ through $|v|=\eps$, those from $S_3(\eps)$ (red)
through $|w|=\eps$.

One remark is needed here: the rescaling of coordinates fixed in Section~\ref{subsec:linearization} does not disturb any of this geometry, since $B(1)$ is the unit box in the rescaled coordinates, in which the flow is again diagonal with the same exponents. At $N=3$, $K=1$ the formula reads $8\eps^{\Dim_2}$ and $8\eps^{\Dim_3}$ (Lemma~\ref{lem:core_areas}).

\medskip\noindent{\bf\BF Every stable face, in any dimension.}
Lemma~\ref{lem:core_areas} treated the entry sets, where the entry time is
constant and the area is exact. A whole stable face needs one more idea
--- a change of variable turning the entry time into a maximum of linear
functions --- after which the exponent for every face follows from a single
convex minimization. We state it for the linear flow; the nonlinear case is
Corollary~\ref{cor:areas_nonlinear} below.

\begin{lem}[Area reaching $B(\eps)$ from any stable face; linear flow]
\label{lem:areas_linear}
Write $\Face_{j_0}(\eps)$ for the part of $\Up(\eps)$ lying on the
outer face $|x_{j_0}|=1$, whatever face of $B(\eps)$ its points arrive
through. Thus $\Face_{j_0}(\eps) \supset S_{j_0}(\eps)$, with equality for
$j_0=K+1$ but not in general: the difference is the slivers.
Let $\dot x_i = \beta_i x_i$ on $\R^N$ with
\[
\beta_1 > \cdots > \beta_K > 0 > \beta_{K+1} > \cdots > \beta_N
\]
real and distinct, let $B(1)$ be the unit box, and put
$\sigma := \beta_1+\cdots+\beta_K > 0$. Fix a stable index $j_0$. Then
\begin{equation}
\label{eq:area_general_face}
\area\bigl(\Face_{j_0}(\eps)\bigr) \;\mathrel{\SIM}\;
\eps^{\,\min\{\Dim_i \,:\, K+1 \le i \le j_0\}}
\qquad (\eps\to0),
\end{equation}
and for $j_0 = K+1$ it is the exact equality
$\area(\Face_{K+1}(\eps)) = \area(S_{K+1}(\eps)) = 2^{N}\eps^{\Dim_{K+1}}$ of
Lemma~\ref{lem:core_areas}, since a point of the weak stable face can only
arrive through the weak stable face.
Consequently, summing over the $2(N-K)$ stable faces,
\[
\area\bigl(\Up(\eps)\bigr) \;\mathrel{\SIM}\; \eps^{\,\Pallmin},
\qquad \Pallmin = \min_{K+1\le i\le N} \Dim_i .
\]
\end{lem}

\begin{proof}
Work on the face $x_{j_0}=1$; the opposite face is symmetric and
contributes the same. A point $x_0$ of that face has all stable
coordinates below $\eps$ from time
\[
T_1(x_0) \;=\; \max_{j\ \text{stable}}
\frac{\log(|x_{j,0}|/\eps)}{|\beta_j|}
\]
onwards, and it reaches $B(\eps)$ if and only if every unstable coordinate
is still at most $\eps$ then, \ie, $|x_{i,0}| \le \eps\,e^{-\beta_iT_1}$
for $i \le K$. Integrating those $K$ intervals out, and using that the two faces $x_{j_0}=\pm1$ contribute equally,
\begin{equation}
\label{eq:area_integral}
\tfrac12\,\area\bigl(\Face_{j_0}(\eps)\bigr)
= 2^{K}\eps^{K}\int e^{-\sigma T_1}\!\!
\prod_{j\ \text{stable},\, j\ne j_0}\! dx_j ,
\end{equation}
the integral over $[-1,1]^{N-K-1}$.

Substitute $|x_j| = \eps^{s_j}$ with $s_j \ge 0$, so that
$dx_j = \eps^{s_j}\log(1/\eps)\,ds_j$, and set $a_j := \sigma/|\beta_j|$.
Since $|x_{j_0,0}|=1$ contributes the term $a_{j_0}$,
\[
\sigma T_1 = \log(1/\eps)\,\max_j a_j(1-s_j),
\qquad\text{so}\qquad
e^{-\sigma T_1} = \eps^{\,M(s)}, \quad M(s) := \max_j a_j(1-s_j),
\]
and \eqref{eq:area_integral} becomes, up to a factor
$\log^{N-K-1}(1/\eps)$ and a constant,
\[
\eps^{K}\int \eps^{\,\Phi(s)}\,ds ,
\qquad
\Phi(s) := M(s) + \!\!\sum_{j \ne j_0}\! s_j ,
\]
with $\Phi$ convex and piecewise linear; the integral is over all $s$ with $s_j\ge0$, \ie, over $[0,\infty)^{N-K-1}$. Let $\Phi_0:=\min\Phi$; the minimum is attained, since $\Phi$ is continuous and $\Phi(s)\ge\sum_js_j$ (because $M(s)\ge a_{j_0}>0$). We show that $I(\eps):=\int\eps^{\Phi(s)}ds$ has $\eps$-exponent $\Phi_0$, \ie, $\log I(\eps)/\log\eps\to\Phi_0$. \emph{From above.} On the cube $[0,\Phi_0+1]^{N-K-1}$ the integrand is at most $\eps^{\Phi_0}$. Outside it some $s_j$ exceeds $\Phi_0+1$ and the integrand is at most $\eps^{\sum_is_i}$; since $\int_{\Phi_0+1}^\infty\eps^{s}ds=\eps^{\Phi_0+1}/\log(1/\eps)$ and $\int_0^\infty\eps^{s}ds=1/\log(1/\eps)$, that part is at most $(N-K-1)\,\eps^{\Phi_0+1}$ for small $\eps$. So $I(\eps)\le C\eps^{\Phi_0}$. \emph{From below.} Let $s^*$ be a minimizer and $\eta>0$. If $0\le s_j-s^*_j\le\eta$ for all $j$, then $M(s)\le M(s^*)$, because $M$ does not increase when an $s_j$ increases, and $\sum_js_j\le\sum_js^*_j+(N-K-1)\eta$; so $\Phi(s)\le\Phi_0+(N-K-1)\eta$. Hence $I(\eps)\ge\eta^{N-K-1}\eps^{\Phi_0+(N-K-1)\eta}$. Taking logarithms and dividing by $\log\eps$, the limit points of $\log I(\eps)/\log\eps$ lie between $\Phi_0$ and $\Phi_0+(N-K-1)\eta$ for every $\eta>0$, so the limit is $\Phi_0$. The factor $\log^{N-K-1}(1/\eps)$ has $\eps$-exponent $0$. Therefore $\area(\Face_{j_0}(\eps))\mathrel{\SIM}\eps^{\,K+\min\Phi}$.

It remains to compute $\min\Phi$. We claim that
\[
\min\Phi = \min_{m \ge a_{j_0}} f(m),
\qquad
f(m) := m + \!\!\sum_{j\ne j_0}\!\max\Bigl(0,\,1-\frac{m}{a_j}\Bigr).
\]
(In this proof $m$ is a real variable and $f$ a function of it; they are not the depth $m(x_0)$ of Section~\ref{sec:conditional} or a map.)
Indeed, for any $s$ let $m:=M(s)$. Then $m\ge a_{j_0}$ (the term $j=j_0$, where $s_{j_0}=0$), and $a_j(1-s_j)\le m$ gives $s_j\ge\max(0,1-m/a_j)$; so $\Phi(s)\ge f(m)$. Conversely, for any $m\ge a_{j_0}$ the point with $s_j:=\max(0,1-m/a_j)$ has $M(s)\le m$, so $\Phi(s)\le f(m)$.
The exponents being distinct, $a_{K+1} > a_{K+2} > \cdots > a_N$, so
$f$ is piecewise linear with breakpoints at $a_{K+1},\dots,a_{j_0}$ and
\[
f'(m) = 1 - \frac{1}{\sigma}\!\!\sum_{j\,:\,a_j>m}\!\!|\beta_j| ,
\]
which increases with $m$: $f$ is convex, and its minimum is attained at a
breakpoint. At $m=a_i$ the surviving terms are those with $j<i$, whence
\[
K + f(a_i) = (i-1) + \frac{\sigma - \bigl(|\beta_{K+1}|+\cdots+|\beta_{i-1}|\bigr)}{|\beta_i|}
= (i-1) + \frac{\beta_1+\cdots+\beta_{i-1}}{|\beta_i|} = \Dim_i .
\]
Minimizing over the breakpoints $K+1 \le i \le j_0$ gives
\eqref{eq:area_general_face}. Finally $\Up(\eps)$ is the disjoint union of
the $\Face_{j}(\eps)$ over the stable faces --- every entry point lies on
exactly one face of $B(1)$, and no entry point lies on an unstable face,
where the flow exits --- so its area is their sum and the smallest exponent
prevails, which is $\Pallmin$. (If $A_i(\eps)\mathrel{\SIM}\eps^{p_i}$ for $i=1,\dots,n$, then $\max_iA_i\le\sum_iA_i\le n\max_iA_i$, and $\log\max_iA_i/\log\eps=\min_i\bigl(\log A_i/\log\eps\bigr)\to\min_ip_i$.)
\end{proof}

\medskip\noindent
The derivative has a reading worth recording: on the face $j_0$ the
minimum moves away from $i=j_0$ exactly when
$|\beta_{K+1}|+\cdots+|\beta_{j_0-1}|$ exceeds the total expansion
$\sigma$. In words, a face inherits a shallower exponent when the
contraction of the directions weaker than its own outweighs the expansion.
For $N=3$, $K=1$, $j_0=3$ this condition is the dichotomy $\beta_1+\beta_2>0$ versus
$\beta_1+\beta_2<0$. When $\beta_1+\beta_2=0$, we have $\Dim_2=\Dim_3$, and the area is of order $\eps^{\Dim_2}\log(1/\eps)$. The logarithm does not change the exponent.

\begin{corollary}[The nonlinear case]
\label{cor:areas_nonlinear}
Let $q$ be a saddle steady state of a $C^\infty$ flow whose exponents at $q$
are real, distinct and nonzero, and which satisfies the non-resonance
condition~\eqref{eq:sternberg} --- \ie, Assumption~$\cL$. Then
the conclusions of Lemma~\ref{lem:areas_linear} hold for the flow itself.
\end{corollary}

\begin{proof}

{By Sternberg's theorem there is a $C^\infty$ change of coordinates near $q$ in which the flow is exactly the linear flow $\dot x_i=\beta_ix_i$ (one says the flow is $C^\infty$-conjugate to its linearization); this conjugacy is what Assumption~$\cL$ asks. The box $B(1)$, the target $B(\eps)$, the sets $\Face_{j_0}(\eps)$ and the area on $\partial B(1)$ are all defined in these coordinates, so Lemma~\ref{lem:areas_linear} applies as it stands.} 
\end{proof}

\medskip\noindent
Lemma~\ref{lem:areas_linear} with Corollary~\ref{cor:areas_nonlinear} is a
proof of Theorem~\ref{thm:up_geometric} in every dimension, for real
distinct exponents. 

\medskip\noindent
 The rest of this appendix makes the face $|v_0|=1$ explicit for $N=3$, $K=1$; the face $|w_0|=1$ is covered by Lemma~\ref{lem:areas_linear}.

Throughout we work with $\beta_1 > 0 > \beta_2 > 
\beta_3$.

We use
the entry and exit times
\[
T_1(v_0,w_0) := \max\!\left(\frac{\log(|v_0|/\eps)}{|\beta_2|},\,
\frac{\log(|w_0|/\eps)}{|\beta_3|}\right), \qquad
T_2(u_0) := \frac{1}{\beta_1}\log\frac{\eps}{|u_0|}.
\]
A trajectory from $(u_0,v_0,w_0)$ reaches $B(\eps)$ iff
$T_2 > T_1$, i.e.\ $|u_0| < u_0^* := \eps\,e^{-\beta_1 T_1}$.

\subsection*{{The $|v_0|=1$ face: the rectangle $S_2(\eps)$}}

Trajectories on this face enter $B(\eps)$ through $|v|=\eps$.
We are on the faces $|v_0| = 1$, where the remaining coordinates
range over $|u_0|\le1$ and $|w_0|\le1$.
We claim that $T_1 = \log(1/\eps)/|\beta_2|$ for \emph{every}
point on this face, regardless of $w_0$.

To see why, compare the two terms in $T_1$.
For $|w_0| \le 1$:
\[
\frac{\log(|w_0|/\eps)}{|\beta_3|}
= \frac{\log|w_0| + \log(1/\eps)}{|\beta_3|}
\le \frac{\log(1/\eps)}{|\beta_3|}
< \frac{\log(1/\eps)}{|\beta_2|},
\]
where the first inequality uses $\log|w_0| \le 0$, and the
second uses $|\beta_3| > |\beta_2|$.
So the $v_0$-term always dominates: $T_1 = \log(1/\eps)/|\beta_2|$.
In words: the entry time is set by whichever stable coordinate is
\emph{last} to shrink to $\eps$, and on these faces the last coordinate is always the weak one. The strong coordinate starts no larger ($|w_0|\le1$) and contracts
strictly faster ($|\beta_3|>|\beta_2|$), so it has already passed $\eps$ by
the time the weak coordinate gets there. Those two facts are all that is used,
and they are the reason the weak stable face is the one that governs the
answer.

This pair of facts is the key simplification of the $|v_0|=1$ face: $T_1$ is the
same for every entry point, regardless of $w_0$.
The admissible unstable coordinate is therefore
\[
u_0^* = \eps\,e^{-\beta_1 T_1}
= \eps \cdot \eps^{\beta_1/|\beta_2|}
= \eps^{1+\beta_1/|\beta_2|}
= \eps^{\Dim_2}.
\]
A point $(u_0, \pm 1, w_0)$ on the $|v_0|=1$ face reaches $B(\eps)$
iff $|u_0| < \eps^{\Dim_2}$, with $w_0 \in [-1,1]$ unrestricted.
The admissible set on the face $v_0 = +1$ is therefore the
rectangle
\[
\bigl\{(u_0, 1, w_0) : |u_0| < \eps^{\Dim_2},\; |w_0| \le 1\bigr\},
\]
which has width $2\eps^{\Dim_2}$ in the $u_0$-direction and
width $2$ in the $w_0$-direction, giving area $4\eps^{\Dim_2}$.
The same area holds on $v_0 = -1$.
Therefore:
\begin{equation}
\label{eq:blue_area}
\boxed{\area(S_2(\eps)) = 8\,\eps^{\Dim_2}.}
\end{equation}
This formula is exact, not just a leading-order estimate: the region
$S_2(\eps) = \Shattwo(\eps)\big|_{|v_0|=1}$, the part of $\Shattwo(\eps)$ that is
on the faces $|v_0|=1$, is the rectangle centered at $(0,\pm 1, 0)$:
\begin{equation}
\label{eq:BLUE_rect}
S_2(\eps)
= \bigl\{(u_0, v_0, w_0) :
|u_0| < \eps^{\Dim_2},\;
v_0 = \pm 1,\;
|w_0| \le 1
\bigr\},
\end{equation}
in agreement with Eq.~\eqref{eq:S2_shape_area}.
It has half-widths $\eps^{\Dim_2}$ in the $u$-direction,
$0$ in the $v$-direction (it lies on the face $|v_0|=1$),
and $1$ in the $w$-direction.

\providecommand{\FPop}{\mathsf{P}}%
\providecommand{\Leb}{\mathrm{Leb}}
\providecommand{\appG}{Appendix~\ref{app:G}}

\clearpage

\clearpage
\section{\texorpdfstring{Assumption $\cG$ for the classical Lorenz system}{Assumption G for the classical Lorenz system}}
\label{app:G}
\begingroup%
\noindent
{\bf\BF What this appendix does.}
We prove Assumption~$\cG$ at the origin $O$ of the classical Lorenz system,
$\sigma=10$, $\rho=28$, $b=8/3$ (Theorem~\ref{thm:G:lorenz-G}). The other
hypotheses used at $O$, Assumptions~$\cL$ and~$\cA$, are proved in
Section~\ref{sec:theorem} (Remark~\ref{rem:L_lorenz} and
Proposition~\ref{prop:lorenz_passive}). The proof below uses published theorems
about the return map of the Lorenz flow, listed in
Section~\ref{app:G:reading}. The rest is done by hand, with calculus and a few
standard facts of measure theory; no computation of ours is used. The general
results of the paper assume $\cG$ and do not depend on this appendix. The
results for the Lorenz origin (Corollary~\ref{cor:lorenz}, and
Theorem~\ref{thm:wu_pwd} applied to $W^u(O)$) do.

\medskip\noindent{\bf\BF The idea.}
Assumption~$\cG$ is a statement about the trajectories that enter the box
$B(1)$ close to the stable manifold of $O$, \ie, with a small unstable
coordinate $u_0$. We must show that they enter with $u_0$ in a short interval
of length $\delta$ at a rate close to $\Lambda\delta$, where the constant
$\Lambda$ is the same on both sides of $u_0=0$. We follow
these trajectories backward from $B(1)$ to a surface $\Sigma_0$ on which the
return map of the flow is well understood. The surface $\Sigma_0$ is divided
into curves, the stable leaves, and each leaf has a number $x$, its
\emph{label}. The leaf with label $0$ consists of points that fall into $O$.
The proof has four steps.
\begin{enumerate}
\item[1.] A trajectory that crosses $\Sigma_0$ on the leaf with label $x$ enters
  $B(1)$ with unstable coordinate $u_0=\kappa x+o(|x|)$. The number $\kappa>0$ is the same for all points of the leaf
  (Lemma~\ref{lem:G:entry}).
\item[2.] The crossings of $\Sigma_0$, sorted by their labels, have a density $h(x)$,
  and $h$ is continuous with $h(0)>0$ (Lemma~\ref{lem:G:cont}).
\item[3.] The trajectories of the attractor cross the leaves with labels in a set $E$
  at the rate $c_0\int_Eh(x)\,dx$, where $c_0$ is the rate of all crossings (Lemma~\ref{lem:G:project}).
\item[4.] So $u_0$ lies in an interval of length $\delta$ near $0$ when $x$ lies in an
  interval of length about $\delta/\kappa$ near $0$, and such trajectories enter at the rate
  $c_0\,h(0)\,\delta/\kappa$, up to an error that is small compared with $\delta$.
\end{enumerate}
Hence $\Lambda=c_0h(0)/\kappa$. 

\medskip\noindent{\bf\BF Two sections, two interval maps.}
Tucker's section, the square $\Sigma$ in the plane $\zz=27$, and his interval
map are pictured in Section~\ref{sec:theorem} (Figs.~\ref{fig:G:sigma}
and~\ref{fig:G:f}). In this appendix the section is a different one,
$\Sigma_0$, and the letters $f$, $h$, $\pi$ belong to $\Sigma_0$. The two
interval maps have the same features, so the pictures are a good guide to what
follows. Nothing below is deduced from the pictures.

\subsection{The published facts that we use}
\label{app:G:reading}\label{app:G:tucker}

We write $\phi^{t}$ for the time-$t$ map of the flow and $X$ for the attractor.
The vector field at a point $p$ is written $\vec F(p)$. A surface is
\emph{transverse} to the flow if $\vec F$ is nowhere tangent to it. A function is
$C^{1+\alpha}$, $0<\alpha\le1$, if it has a derivative $D$ and
$|D(p)-D(p')|\le C|p-p'|^{\alpha}$ for a constant $C$.

Facts (B1)--(B4) are taken from the paper of Bahsoun, Melbourne and
Ruziboev~\cite{BMR2020}. That paper treats a class of flows, the geometric Lorenz
attractors, and notes that the classical Lorenz attractor belongs to that
class~\cite[Remark~2.2]{BMR2020}. Tucker's computer-assisted
theorem~\cite{tucker2002focm}, whose computational part Immler has formally
verified~\cite{Immler2018}, is what puts the classical system in the class.

\begin{enumerate}
\item[(B1)] \emph{The section and the return map}~\cite[\S2.1]{BMR2020}.
  There is a compact rectangular piece $\Sigma_0$ of a smooth surface,
  transverse to the flow and not containing $O$, with the following property.
  The points of $\Sigma_0$ that lie on the local stable manifold of $O$ form an
  arc $\Gamma$. The trajectory of a point of $\Gamma$ tends to $O$ and does not
  return to $\Sigma_0$. The trajectory of every other point $z\in\Sigma_0$
  returns to $\Sigma_0$; we write $\tau(z)>0$ for the time of the first return
  and $F(z)=\phi^{\tau(z)}(z)$ for the point of return.
\item[(B2)] \emph{Leaves and labels}~\cite[Prop.~3.1, Lemma~3.3(i)]{BMR2020}.
  $\Sigma_0$ has $C^{1+\alpha}$ coordinates $(x,s)$, with
  $x\in I:=[-\frac12,\frac12]$ and $s\in[0,1]$, in which $\Gamma=\{x=0\}$ and
  \[
     F(x,s)=\bigl(f(x),G(x,s)\bigr)\qquad(x\ne0).
  \]
  The segment $\{x\}\times[0,1]$ is a \emph{stable leaf}, $x$ is its
  \emph{label}, and $\pi(x,s):=x$. So the label of the next crossing depends
  only on the label of the present crossing, not on the position $s$ along the
  leaf: $\pi\circ F=f\circ\pi$.
\item[(B3)] \emph{The interval map}~\cite[Prop.~2.1, Prop.~4.1, \S4]{BMR2020}.
  $f$ is increasing and has a continuous derivative on $[-\frac12,0)$ and on $(0,\frac12]$, and there are $c>0$
  and $\theta>1$ with
  \begin{equation}
  \label{eq:G:expand}
     (f^{n})'(x)\ge c\,\theta^{n}\qquad\text{whenever none of }x,f(x),\dots,f^{n-1}(x)\text{ is }0 .
  \end{equation}
  There is exactly one $f$-invariant probability measure on $I$ that has a
  density. We write $h$ for its density, which is bounded. Moreover, for every
  Lipschitz function $\psi$ on $I$,
  \begin{equation}
  \label{eq:G:converge}
     \operatorname*{ess\,sup}_{I}\,\Bigl|\FPop^{n}\psi-h\!\int_I\psi\,dx\Bigr|\;\longrightarrow\;0\qquad(n\to\infty),
     \qquad \FPop\psi(z):=\sum_{x\ne0,\ f(x)=z}\frac{\psi(x)}{f'(x)} .
  \end{equation}
  $\FPop$ is the \emph{transfer operator} of $f$: if points are distributed on $I$ with density $\psi$, their images under
  $f$ are distributed with density $\FPop\psi$. In particular $\FPop h=h$ almost everywhere.
  (In~\cite{BMR2020} the convergence is proved, exponentially fast, in a space of functions introduced by Keller~\cite{Keller1985},
  which contains the Lipschitz functions and whose norm bounds the essential supremum.)
\item[(B4)] \emph{The return time}~\cite[Lemma~3.3(iii)]{BMR2020}.
  $\tau$ is continuous on $\Sigma_0\setminus\Gamma$, and for a constant $C_\tau$
  \begin{equation}
  \label{eq:G:roof}
     \Bigl|\,\tau(x,s)-\frac1{\beta_1}\log\frac1{|x|}\,\Bigr|\le C_\tau\qquad(x\ne0).
  \end{equation}
  The reason is that a trajectory with a small label passes close to $O$, where
  it moves slowly. Since $\tau$ is continuous and positive and tends to
  $\infty$ at $\Gamma$, it is bounded below by a positive constant.
\item[(B5)] \emph{Strong stable directions} (Ara\'ujo and
  Melbourne~\cite[Prop.~3.2 and Thm.~4.2]{AraujoMelbourne2017}; \cite[\S2.1]{BMR2020}).
  There is a neighborhood of $X$ that contains $\Sigma_0$ and that $\phi^{t}$, $t\ge0$, maps into itself. Through each point $p$ of the neighborhood there is a line $E^{s}(p)$,
  depending continuously on $p$, such that the
  derivative of $\phi^{t}$ carries $E^{s}(p)$ to $E^{s}(\phi^{t}(p))$ and
  contracts it exponentially fast. At $O$ this line is the
  $\beta_3$-eigendirection. The leaves of (B2) come from these lines. At a point
  $p\in\Sigma_0$ the vector $\vec F(p)$ is not in $E^{s}(p)$, and the tangent to
  the leaf through $p$ is the intersection of the tangent plane of $\Sigma_0$ with
  the plane spanned by $E^{s}(p)$ and $\vec F(p)$. We write $E^{cs}(p)$ for the
  plane spanned by $E^{s}(p)$ and $\vec F(p)$. The derivative of $\phi^{t}$
  carries $E^{cs}(p)$ to $E^{cs}(\phi^{t}(p))$, because it carries $\vec F(p)$ to $\vec F(\phi^{t}(p))$.
\item[(B6)] \emph{The physical measure} (Ara\'ujo, Pacifico, Pujals and
  Viana~\cite[Thms~B and~C, Cor.~4]{APPV2009}). $X$ contains $O$ and carries
  exactly one physical measure $\mu$. The measure $\mu$ is ergodic (every set that is invariant
  under the flow has measure $0$ or $1$), and its support is $X$. There is an open set $\mathcal W\supset X$ such that Lebesgue-almost every point $p$ of $\mathcal W$ is
  \emph{typical}: for every continuous function $\psi$ on $\R^3$ with compact support,
  $\frac1t\int_0^{t}\psi(\phi^{r}(p))\,dr\to\int\psi\,d\mu$ as $t\to\infty$. So
  Assumption~$\cP$ holds, and $\mu(W^{s}(O))=0$ (see the discussion after Assumption~$\cP$).
\end{enumerate}

\subsection{Step 1: from the label to the entry coordinate}
\label{app:G:step1}

\noindent{\bf\BF Coordinates near $O$.}
Let $(u,v,w)$ be the $C^{2}$ linearizing coordinates of Assumption~$\cL$: $u$
is the unstable coordinate, $v$ is the $\beta_2$-coordinate, and $w$ is the
$\beta_3$-coordinate. Before any rescaling, put
$\mathcal B_d:=\{|u|\le d,\ |v|\le d,\ |w|\le d\}$. Fix $d_0>0$ so small that
the coordinates are defined on a neighborhood of $\mathcal B_{d_0}$ and
$\mathcal B_{d_0}\cap\Sigma_0=\emptyset$. As long as a trajectory stays in
$\mathcal B_{d_0}$,
\[
   \phi^{t}(u,v,w)=(ue^{\beta_1t},\ ve^{\beta_2t},\ we^{\beta_3t}) :
\]
$|u|$ increases, and $|v|$ and $|w|$ decrease. Later we choose a much smaller
$d$, and $B(1)$ will be the box $\mathcal B_d$ with coordinates divided by $d$. Put
\[
   r_2:=\frac{|\beta_2|}{\beta_1}\approx0.2255,\qquad
   r_3:=\frac{|\beta_3|}{\beta_1}\approx1.9300 .
\]
In this appendix $C$ denotes a constant that does not depend on the points
considered; its value may change from line to line.

\medskip\noindent{\bf\BF Trajectories with a small label.}
Each point of $\Gamma$ tends to $O$. Since $\Gamma$ is a compact piece of the local stable manifold of $O$, there is one
time $T_1$ from which on the trajectories of all points of $\Gamma$ stay inside $\mathcal B_{d_0/2}$. By
continuity there is $x_1>0$ such that, for every $(x,s)$ with $|x|\le x_1$, the
point $\phi^{T_1}(x,s)$ lies in $\mathcal B_{d_0/2}$ too; by (B4) we may also
assume that $\tau>T_1$ there. Write
\[
   \phi^{T_1}(x,s)=\bigl(U(x,s),V(x,s),W(x,s)\bigr),\qquad |x|\le x_1 .
\]
The functions $U,V,W$ have continuous derivatives. For $x\ne0$ the trajectory
then stays in $\mathcal B_{d_0}$ until $|u|=d_0$. That exit happens at the time
$\frac1{\beta_1}\log\frac{d_0}{|U|}$ after $T_1$, and at the exit
\begin{equation}
\label{eq:G:exit}
   |u|=d_0,\qquad v=V_{\rm e}:=V\Bigl(\frac{|U|}{d_0}\Bigr)^{r_2},\qquad
   w=W_{\rm e}:=W\Bigl(\frac{|U|}{d_0}\Bigr)^{r_3} .
\end{equation}
So when $|U|$ is small the trajectory leaves $\mathcal B_{d_0}$ near one of the two points
$e_{\pm}:=(\pm d_0,0,0)$, which lie on the unstable manifold of $O$.

\begin{lem}[one constant for the whole leaf]
\label{lem:G:leaf}
\leavevmode
\begin{enumerate}[\rm(a)]
\item There is a continuous function $k(s)$, nowhere $0$, with
  $U(x,s)=k(s)\,x+o(|x|)$ uniformly in $s$ as $x\to0$. After changing the sign of $u$ if necessary, $k>0$.
\item After changing the sign of $v$ if necessary, there is a number $c_*>0$ with
  \begin{equation}
  \label{eq:G:A}
     V(0,s)\,k(s)^{r_2}=c_*\qquad\text{for every }s\in[0,1].
  \end{equation}
\end{enumerate}
\end{lem}

Part (b) is the main point of the proof. Two points of one leaf have the same
future, and the exit formula~\eqref{eq:G:exit} shows what the trajectory
remembers when it leaves the neighborhood of $O$: the number
$V|U|^{r_2}$, and the much smaller number $W|U|^{r_3}$. So
$V|U|^{r_2}$ must be nearly the same at all points of a leaf, and in the limit $x\to0$ exactly the same.

\begin{proof}
(a) A point of $\mathcal B_{d_0}$ that tends to $O$ without leaving
$\mathcal B_{d_0}$ has $u=0$, since otherwise $|u|$ would grow. So $U(0,s)=0$
for all $s$. Put $k(s):=\partial_xU(0,s)$. Because $U$ has continuous
derivatives, $U(x,s)=k(s)x+o(|x|)$ uniformly in $s$. Suppose that $k(s)=0$ for some
$s$. Since also $\partial_sU(0,s)=0$, both tangent vectors $\partial_x$ and
$\partial_s$ of the surface $\phi^{T_1}(\Sigma_0)$ at the point
$p=(0,V(0,s),W(0,s))$ have $u$-component $0$. So the tangent plane of the
surface at $p$ is the plane $\{du=0\}$. That plane contains the vector field
$\vec F(p)=(0,\beta_2v,\beta_3w)$. So the surface is not transverse to the flow
at $p$, although $\Sigma_0$ is transverse to the flow and the flow carries
transverse surfaces to transverse surfaces: a contradiction. So $k$ is nowhere $0$, and
since $[0,1]$ is connected, $k$ has one sign.

(b) \emph{The strong stable line at $e_\pm$.} We claim that $E^{s}(e_{\pm})$
does not lie in the $(u,v)$-plane. The backward trajectory
$\phi^{-t}(e_\pm)=(\pm d_0e^{-\beta_1t},0,0)$ stays in $\mathcal B_{d_0}$ and tends to $O$, and $E^{s}$ at
$\phi^{-t}(e_\pm)$ is the image of $E^{s}(e_\pm)$ under the diagonal matrix with entries
$e^{-\beta_1t},e^{-\beta_2t},e^{-\beta_3t}$. The diagonal matrix maps the $(u,v)$-plane into itself. So if
$E^{s}(e_\pm)$ were in the $(u,v)$-plane, then $E^{s}(\phi^{-t}(e_\pm))$ would be in the $(u,v)$-plane for all $t\ge0$, and so
would its limit $E^{s}(O)$ (continuity, (B5)). But $E^{s}(O)$ is the $w$-axis, a contradiction.

The vector field at $e_\pm$ points along the $u$-axis. So the plane
$E^{cs}(e_\pm)$ intersects the face $\{u=\pm d_0\}$ in a line that is not
parallel to the $v$-axis: on that line $|dv|\le C|dw|$. By continuity the same
bound, with a larger $C$, holds at every point of the face near $e_{\pm}$.

\emph{Along one leaf.} Fix $x\ne0$ small and let $s$ run from $0$ to $1$. The exit
points~\eqref{eq:G:exit} trace a curve on the face $\{u=\pm d_0\}$, near $e_+$ or near $e_-$. By (B5) the
tangent of the curve at each point $p$ lies in $E^{cs}(p)$. So
$|\partial_sV_{\rm e}|\le C|\partial_sW_{\rm e}|$. To bound the right side, use that $U$ and $W$ have bounded derivatives
and that $C^{-1}|x|\le|U|\le C|x|$ by (a):
\[
   |\partial_sW_{\rm e}|\;\le\;|\partial_sW|\Bigl(\frac{|U|}{d_0}\Bigr)^{r_3}
   +r_3\,|W|\,\frac{|\partial_sU|}{|U|}\Bigl(\frac{|U|}{d_0}\Bigr)^{r_3}\;\le\;C|x|^{r_3-1}.
\]
So $V_{\rm e}$ varies by at most $C|x|^{r_3-1}$ along the leaf. Divide by
$(|x|/d_0)^{r_2}$: the function
\[
   s\;\longmapsto\;V(x,s)\Bigl(\frac{|U(x,s)|}{|x|}\Bigr)^{r_2}
\]
varies by at most $C|x|^{\,r_3-1-r_2}$. The exponent is positive: $r_3-1-r_2=(|\beta_3|-\beta_1-|\beta_2|)/\beta_1$, and $|\beta_3|-\beta_1=11>\frac83=|\beta_2|$. So as
$x\to0$ the variation tends to $0$. By (a) the function tends to $V(0,s)k(s)^{r_2}$, which
therefore does not depend on $s$. Call its value $c_*$.

\emph{$c_*\ne0$.} If $c_*=0$, then $V(0,s)=0$ for all $s$, and the arc
$\phi^{T_1}(\Gamma)$ lies in the $w$-axis. On the $w$-axis the vector field points along the axis. So the tangent of the
arc would be parallel to $\vec F$, although the arc lies in the surface
$\phi^{T_1}(\Sigma_0)$, which is transverse to the flow: a contradiction.
\end{proof}

\begin{lem}[the entry coordinate]
\label{lem:G:entry}
There is $x_2\in(0,x_1]$ such that the following holds for every
sufficiently small $d>0$ and every $(x,s)$ with $0<|x|\le x_2$. Put
\begin{equation}
\label{eq:G:u0}
   u_0(x,s):=\frac{U(x,s)}d\Bigl(\frac{V(x,s)}d\Bigr)^{1/r_2},\qquad
   \kappa:=d^{-1-1/r_2}c_*^{1/r_2}>0 .
\end{equation}
Follow the trajectory of $(x,s)$ from the time $T_1$ until it leaves $\mathcal B_{d_0}$.
If $|u_0|\le1$, it enters the small box $\mathcal B_d$ exactly once, through the face $\{v=d\}$, at a point with
$u/d=u_0(x,s)$ and $|w|/d<1$. If $|u_0|>1$, it does not visit $\mathcal B_d$. Moreover $|u_0(x,s)|\ge\frac\kappa4|x|$, and
\begin{equation}
\label{eq:G:kappa}
   u_0(x,s)=\kappa\,x+o(|x|)\quad\text{uniformly in $s$ as }x\to0 .
\end{equation}
\end{lem}

\begin{proof}
By Lemma~\ref{lem:G:leaf}, $V(0,s)=c_*\,k(s)^{-r_2}$ is bounded below by a
positive constant. So we can choose $x_2$ and $V_0>0$ such that for $|x|\le x_2$ we have
$V(x,s)\ge V_0$, $V(x,s)^{1/r_2}\ge\frac12V(0,s)^{1/r_2}$ and $|U(x,s)|\ge\frac12k(s)|x|$. Let $d<V_0$.
At the time $T_1$ we have $v=V>d$, so the trajectory is outside $\mathcal B_d$, and it stays outside as long as $v>d$. By the formula for the flow,
$v=d$ happens at the time $t=\frac1{|\beta_2|}\log\frac Vd$ after $T_1$. At that time
$e^{\beta_1t}=(V/d)^{1/r_2}$ and $e^{\beta_3t}=(d/V)^{r_3/r_2}$, so
\[
   \frac ud=\frac Ud\Bigl(\frac Vd\Bigr)^{1/r_2}=u_0,\qquad
   \frac{|w|}d=\frac{|W|}V\Bigl(\frac dV\Bigr)^{r_3/r_2-1}\le\frac{d_0}{V_0}\Bigl(\frac d{V_0}\Bigr)^{r_3/r_2-1} .
\]
Since $r_3>r_2$, the bound for $|w|/d$ is less than $1$ once $d$ is small. So if
$|u_0|\le1$, the trajectory enters $\mathcal B_d$ at that time. Afterward $|u|$ increases and $|v|,|w|$ decrease; so the trajectory leaves
$\mathcal B_d$ when $|u|=d$ and does not come back before it leaves $\mathcal B_{d_0}$. If $|u_0|>1$, then $|u|$ exceeds
$d$ before $v$ has decreased to $d$, and the trajectory misses $\mathcal B_d$.

Finally, $U(x,s)=k(s)x+o(|x|)$ and $V(x,s)\to V(0,s)$ uniformly in $s$, so
\[
   u_0(x,s)=d^{-1-1/r_2}\,k(s)\,V(0,s)^{1/r_2}\,x+o(|x|) ,
\]
and $k(s)V(0,s)^{1/r_2}=\bigl(k(s)^{r_2}V(0,s)\bigr)^{1/r_2}=c_*^{1/r_2}$ by
Eq.~\eqref{eq:G:A}. This equation is~\eqref{eq:G:kappa}. With the lower bounds for $|U|$ and $V$ chosen above, the same computation gives $|u_0|\ge\frac\kappa4|x|$.
\end{proof}

\medskip\noindent{\bf\BF No other visits near $O$.}
A trajectory that starts on $\Sigma_0$ could also come close to $O$ at some
other time before its return. The next lemma excludes such visits.

\begin{lem}
\label{lem:G:local}
There is $d_2>0$ such that, for every $z=(x,s)\in\Sigma_0\setminus\Gamma$, the part of the trajectory
from $z$ to $F(z)$ visits $\mathcal B_{d_2}$ only if $|x|\le x_2$, and then only
between the time $T_1$ and its exit from $\mathcal B_{d_0}$.
\end{lem}

\begin{proof}
There are three kinds of trajectory pieces to consider.
\begin{enumerate}
\item[(i)] The pieces $\phi^{t}(z)$ with $0\le t\le T_1$, for all $z\in\Sigma_0$.
\item[(ii)] The pieces from $z$ to $F(z)$ with $|x|\ge x_2$. Their durations $\tau(z)$ are bounded, by Eq.~\eqref{eq:G:roof}.
\item[(iii)] The pieces with $0<|x|\le x_2$, from the exit from $\mathcal B_{d_0}$ to the return $F(z)$. Their
  durations are bounded as well: the time from $z$ to the exit is
  $T_1+\frac1{\beta_1}\log\frac{d_0}{|U|}\ge\frac1{\beta_1}\log\frac1{|x|}-C$, since $|U|\le C|x|$, and by
  Eq.~\eqref{eq:G:roof} the time from $z$ to $F(z)$ is at most $\frac1{\beta_1}\log\frac1{|x|}+C_\tau$.
\end{enumerate}
So all these pieces lie in one set $\{\phi^{t}(p):p\in Q,\ 0\le t\le C\}$, where $Q$
is the union of $\Sigma_0$ and the two exit faces $\{|u|=d_0\}$ of $\mathcal B_{d_0}$.
The set is compact, because $Q$ is compact. It does not contain $O$: the trajectory of a point $p\ne O$ never reaches the steady state $O$ in finite
time. So the set has a positive distance from $O$, and any box $\mathcal B_{d_2}$ inside that distance will do.
\end{proof}

\subsection{Step 2: the density $h$ is continuous, and $h(0)>0$}
\label{app:G:step2}

The derivative of $f$ is infinite at $0$, for the following reason. Two points on leaves with small labels $x\ne x'$ of the same sign leave the neighborhood of $O$ at
distances of order $\bigl||x|^{r_2}-|x'|^{r_2}\bigr|$, by Eq.~\eqref{eq:G:exit}, and $|x|^{r_2}$ has an infinite derivative at $0$.

\begin{lem}[$f'=\infty$ at $0$]
\label{lem:G:pvar}
There are positive constants $c'$ and $C'$ with $c'|x|^{r_2-1}\le f'(x)\le C'|x|^{r_2-1}$ for all small $x\ne0$. In
particular $f'(x)\to\infty$ as $x\to0$.
\end{lem}

\begin{proof}
Let $p(x)=(\pm d_0,V_{\rm e},W_{\rm e})$ be the exit point~\eqref{eq:G:exit} of the
trajectory that starts at $(x,0)$, the end point $s=0$ of the leaf with label $x$. Let $L(p)$ be the label of the
point at which the trajectory of a point $p$ of the exit face next crosses $\Sigma_0$. Then
$f(x)=L(p(x))$, and by the chain rule
\begin{equation}
\label{eq:G:chain}
   f'(x)=\partial_vL\;\partial_xV_{\rm e}+\partial_wL\;\partial_xW_{\rm e} .
\end{equation}

\emph{The exit point.} By Lemma~\ref{lem:G:leaf}(a), $U=k(0)x+o(|x|)$ and
$\partial_xU\to k(0)$. Differentiating Eq.~\eqref{eq:G:exit}, and using Eq.~\eqref{eq:G:A}, we get
\[
   |\partial_xV_{\rm e}|=r_2\,c_*\,d_0^{-r_2}\,|x|^{r_2-1}\bigl(1+\varepsilon(x)\bigr)\ \text{ with }\varepsilon(x)\to0,\qquad
   |\partial_xW_{\rm e}|\le C|x|^{r_3-1} .
\]

\emph{The derivative of $L$.} We show that, for small $x$, $|\partial_wL|\le C$ and
$|\partial_vL|\ge m$ at $p(x)$, with a constant $m>0$. The trajectory of $p(x)$ reaches $\Sigma_0$ after a time
$t\in[0,C]$ (part (iii) of the proof of Lemma~\ref{lem:G:local}). To differentiate $L$ at $p$, apply three linear maps in succession: the
derivative of $\phi^{t}$; the projection along the vector field onto the tangent
plane of $\Sigma_0$; and the derivative of the label $\pi$. All three depend
continuously on $p$ and $t$. The pairs $(p,t)$ to consider for $x\to0$ accumulate only at pairs $(e,t)$ with $e\in\{e_+,e_-\}$, $0\le t\le C$ and
$\phi^{t}(e)\in\Sigma_0$, which form a compact set. So it is enough to see that at such a pair the composed linear map is not $0$ on the
$v$-direction. The kernel of the derivative of $\pi$ is the tangent of the leaf, \ie, the intersection of $E^{cs}$ with the tangent plane of $\Sigma_0$ (B5). The
flow carries $E^{cs}(e)$ to $E^{cs}(\phi^{t}(e))$, so the kernel of the composed map, on the tangent
plane of the exit face at $e$, is the intersection of $E^{cs}(e)$ with that plane. By the proof of
Lemma~\ref{lem:G:leaf}(b), that intersection is not the $v$-direction.

\emph{Conclusion.} In Eq.~\eqref{eq:G:chain} the first term has absolute value between two positive
multiples of $|x|^{r_2-1}$, and the second is at most $C|x|^{r_3-1}$, which is much
smaller, because $r_3>r_2$. Since $f'>0$, the lemma follows.
\end{proof}

\begin{lem}[$h$ is continuous and $h(0)>0$]
\label{lem:G:cont}\label{lem:G:pos}\label{prop:G:bv}
The density $h$ has a continuous version, with $h(\pm\frac12)=0$. For the continuous version, $\FPop h=h$ holds at every point of $I$, and $h(0)>0$.
\end{lem}

\begin{proof}
Let $C_0$ be the set of continuous functions on $I$ that vanish at the two ends $\pm\frac12$.

\emph{$\FPop$ maps $C_0$ into $C_0$.} Let $\psi\in C_0$. The interval map $f$ has two increasing branches,
one on $[-\frac12,0)$ and one on $(0,\frac12]$, and $\FPop\psi$ is a sum of two contributions, one from each
branch. The contribution of the left branch at $z=f(x)$ is
$\psi(x)/f'(x)$. As $x$ runs from $-\frac12$ to $0$, $z$ runs over the interval from $f(-\frac12)$ to
$\lim_{x\uparrow0}f(x)$. At its left end the contribution is $0$, because
$\psi(-\frac12)=0$. At its right end the contribution tends to $0$, because $1/f'(x)\to0$ as $x\to0$
(Lemma~\ref{lem:G:pvar}). So the contribution, set equal to $0$ outside that interval, is a continuous function
on $I$. The right branch is treated in the same way. Finally, $\FPop\psi(\frac12)=0$: since the
branches are strictly increasing with values in $I$, only $x=\frac12$ could satisfy $f(x)=\frac12$, and $\psi(\frac12)=0$. Likewise $\FPop\psi(-\frac12)=0$.

\emph{$h$ is continuous.} Choose a Lipschitz function $\psi\ge0$ in $C_0$ with $\int_I\psi\,dx=1$. By
the preceding paragraph all functions $\FPop^{n}\psi$ are in $C_0$. By
Eq.~\eqref{eq:G:converge} they converge to $h$ in the essential supremum. For continuous functions the essential supremum is the supremum. So
the functions $\FPop^{n}\psi$ form a uniform Cauchy sequence, and their limit is
a continuous function in $C_0$ that equals $h$ almost everywhere. We take this limit as $h$. Then
$h\ge0$, and $\FPop h=h$ holds almost everywhere, hence everywhere, since both sides are continuous.

\emph{$h(0)>0$.} Let $D$ be the set of all points $x$ such that $x=0$ or $f^{n}(x)=0$ for some $n\ge1$. We claim that
$D$ is dense in $I$. Suppose that an open interval $J\subset I$ contains no point of $D$. Then none of the intervals
$J,f(J),f^{2}(J),\dots$ contains the point $0$, so each $f^{n}$ is
differentiable on $J$, and by Eq.~\eqref{eq:G:expand} the interval $f^{n}(J)$ has length at least
$c\,\theta^{n}|J|$, which tends to $\infty$. But $f^{n}(J)\subset I$ has length at most
$1$, a contradiction.

Now suppose that $h(0)=0$. At $z=0$ the equation $\FPop h=h$ reads
$0=\sum_{f(x)=0}h(x)/f'(x)$. All terms are $\ge0$ and $1/f'(x)>0$, so $h(x)=0$ at every $x$ with
$f(x)=0$. Repeating the argument at those points $x$, and so on, we find that $h=0$ on $D$. Since $D$ is dense and $h$ is
continuous, $h=0$ everywhere, which contradicts $\int_Ih\,dx=1$.
\end{proof}

\begin{rem}[why the unstable manifold of $O$ is cold, seen on $\Sigma_0$]
\label{rem:G:ends}
One of the two branches of $W^{u}(O)$ leaves $\mathcal B_{d_0}$ at $e_-$, and it next crosses $\Sigma_0$ on the leaf with label
$a:=\lim_{x\uparrow0}f(x)$. Suppose that the labels slightly smaller than $a$ are not values of the right branch of $f$; in the computation of
Fig.~\ref{fig:G:f}(b), for Tucker's section, the right branch stays below $0.99\,a$. Then a label $z<a$ close to $a$ is $f(x)$ for exactly one $x$, which is
negative and close to $0$. By Lemma~\ref{lem:G:pvar}, $a-z$ is of order $|x|^{r_2}$, and
$h(z)=h(x)/f'(x)$ is of order $|x|^{1-r_2}$. So $h(z)$ is of order $(a-z)^{1/r_2-1}$, where $1/r_2-1=\beta_1/|\beta_2|-1\approx3.44$. So the labels
within $\delta$ of $a$ have probability of order $\delta^{1/r_2}=\delta^{\Dim_2-1}$. With one more power of $\delta$ for the direction of the flow
we get $\delta^{\Dim_2}$, in agreement with Theorem~\ref{thm:wu_pwd}. Nothing here uses this remark.
\end{rem}

\subsection{Step 3: the physical measure and the density $h$}
\label{app:G:step5}

Let $\nu:=\gamma_{\Sigma_0}$ be the flux measure of the cross-section $\Sigma_0$
(Lemma~\ref{lem:flux_section}): $\nu(S)$ is the number of crossings of $S\subset\Sigma_0$ per unit time by a typical trajectory. The lemma applies, because return
times to $\Sigma_0$ are bounded below (B4).
Put $c_0:=\nu(\Sigma_0)$, the rate of all crossings; $c_0<\infty$. Since $\Gamma\subset W^{s}(O)$ and $\mu(W^{s}(O))=0$, $\nu(\Gamma)=0$.

\begin{lem}[the crossings, sorted by label, have the density $h$]
\label{lem:G:project}
$0<c_0<\infty$, and for every Borel set $E\subset I$
\begin{equation}
\label{eq:G:project}
   \nu\bigl(\{(x,s):x\in E\}\bigr)=c_0\int_Eh(x)\,dx .
\end{equation}
\end{lem}

\begin{proof}
Write $m(E):=\nu(\pi^{-1}(E))$ for the left side of Eq.~\eqref{eq:G:project}. The plan is to show that $m$ is an invariant
measure for $f$, that $h\,dx\le C_1m$ for a constant $C_1$, and that $m$ is
ergodic. These three facts together force $m=c_0h\,dx$.

\emph{(i) $m$ is $f$-invariant.} By Lemma~\ref{lem:flux_section}(c), $\nu(F(S))=\nu(S)$ for every Borel set $S\subset\Sigma_0\setminus\Gamma$. Let
$B\subset\Sigma_0$ be a Borel set and $S=F^{-1}(B)$. Then $F(S)\subset B$, so $\nu(F^{-1}(B))\le\nu(B)$. The same holds for the complement of
$B$, and the two inequalities add up to an equality, because $\nu(\Sigma_0\setminus\Gamma)=\nu(\Sigma_0)$; so $\nu(F^{-1}(B))=\nu(B)$. With $B=\pi^{-1}(E)$
and $\pi\circ F=f\circ\pi$ we get $m(f^{-1}(E))=m(E)$.

\emph{(ii) A trajectory that is typical in two senses.} The measure $h\,dx$ is
the only $f$-invariant probability measure with a density (B3). Hence it is ergodic: if
an $f$-invariant set $E$ had $0<\int_Eh\,dx<1$, then $h\mathbf 1_E/\!\int_Eh\,dx$ would be the density of a second one. By the Birkhoff
ergodic theorem~\cite{walters}, almost every label $x$ with respect to $h\,dx$ is
\emph{typical for $f$}: $\frac1n\sum_{j<n}\chi(f^{j}(x))\to\int\chi h\,dx$ for all
continuous $\chi$ and also for $\chi(x)=\log\frac1{|x|}$, which is integrable because $h$ is
bounded. We claim that some point $z=(x,s)$ of $\Sigma_0\setminus\Gamma$ has a trajectory that is typical for the flow (B6)
and a label $x$ that is typical for $f$. Take a point $z_0\in\Gamma$. Its trajectory tends to $O\in\mathcal W$, so $\phi^{t_*}(z_0)\in\mathcal W$
for some $t_*$. By continuity there are a neighborhood $N$ of $z_0$ in $\Sigma_0$ and $b_0>0$ with $\phi^{t}(N)\subset\mathcal W$ for
$|t-t_*|<b_0$. The points $\phi^{t}(z)$ with $z\in N$ and $|t-t_*|<b_0$ fill a set of positive volume in which almost every point is typical for the flow (B6). A
point is typical exactly when all points of its trajectory are typical. So by Fubini's theorem, in the coordinates $(t,z)$, almost every
point $z\in N$ is typical for the flow. On the other hand, $h>0$ near $0$ (Lemma~\ref{lem:G:pos}), so Lebesgue-almost every label near $0$
is typical for $f$; by Fubini's theorem in the coordinates $(x,s)$, almost every $z\in N$ close to $\Gamma$ has such a label. So
almost every $z\in N$ close to $\Gamma$ will do.

\emph{(iii) $h\,dx\le C_1m$.} Let $z$ be the point found in (ii), $x$ its label, and $t_n$ the time of its $n$-th return to $\Sigma_0$. The labels of the successive
crossings are $x,f(x),f^{2}(x),\dots$. By Eq.~\eqref{eq:G:roof}, $t_n\le\sum_{j<n}\bigl(C_\tau+\frac1{\beta_1}\log\frac1{|f^{j}(x)|}\bigr)$, and since $x$ is
typical for $f$, the right side is at most $C_1n$ for all large $n$, for a constant $C_1$.
Let $\chi\ge0$ be a continuous function on $I$, let $b>0$ be smaller than the least return time, and define $\Psi$ by
$\Psi(\phi^{t}(y))=\chi(\pi(y))$ for $y\in\Sigma_0$ and $0\le t\le b$, and $\Psi=0$ elsewhere. Every crossing of $\Sigma_0$ contributes $b$
times the value of $\chi$ at its label to the integral of $\Psi$ along the trajectory. So
\[
   \frac1{t_n}\int_0^{t_n}\Psi(\phi^{t}(z))\,dt\;\ge\;\frac b{C_1n}\sum_{j<n}\chi(f^{j}(x))\;\longrightarrow\;\frac b{C_1}\int_I\chi\,h\,dx .
\]
The function $\Psi$ is not continuous, but it is the limit of a decreasing sequence of continuous
functions $\Psi_i$ with compact support, because $\Psi\ge0$ and $\Psi$ is continuous on the compact set
$\{\phi^{t}(y):y\in\Sigma_0,0\le t\le b\}$ and $0$ outside that set. Since the trajectory of $z$ is typical, the $\limsup$ of the left side is at most
$\int\Psi_i\,d\mu$ for every $i$, hence at most $\int\Psi\,d\mu$, which is $b\int\chi\,dm$ by Lemma~\ref{lem:flux_section}(b). So
$\int\chi\,h\,dx\le C_1\int\chi\,dm$ for every continuous $\chi\ge0$, \ie, $h\,dx\le C_1m$. In particular $c_0=m(I)>0$.

\emph{(iv) $m$ is ergodic.} Let $E\subset I$ satisfy $f^{-1}(E)=E$, and let $B:=\pi^{-1}(E)$, so $F^{-1}(B)=B$. Hence a trajectory that crosses $\Sigma_0$ once in $B$
crosses $\Sigma_0$ only in $B$. The union of all such trajectories is invariant under the flow, so its $\mu$-measure is $0$ or $1$ (B6). If it is $0$, then $\nu(B)=0$. If it is $1$, then the
trajectories that cross $\Sigma_0$ outside $B$ have $\mu$-measure $0$, and $\nu(\Sigma_0\setminus B)=0$ (Lemma~\ref{lem:flux_section}). So $m(E)=0$ or $m(I\setminus E)=0$.

\emph{(v) Conclusion.} The probability measure $\bar m:=m/c_0$ is invariant and ergodic. Let $E\subset I$ be a Borel set. By the Birkhoff ergodic theorem the averages
$\frac1n\sum_{j<n}\mathbf 1_E(f^{j}(x))$ converge to $\bar m(E)$ for $\bar m$-almost every $x$, hence by (iii) for almost every $x$ with respect to $h\,dx$. Integrate with respect to
$h\,dx$. Since $h\,dx$ is $f$-invariant, the integral of each average is $\int_Eh\,dx$. So $\int_Eh\,dx=\bar m(E)$, which is Eq.~\eqref{eq:G:project}.
\end{proof}

\subsection{Step 4: Assumption $\cG$}
\label{app:G:step4}

\begin{theorem}[Assumption~$\cG$ for the classical Lorenz system]
\label{thm:G:lorenz-G}
Assumption~$\cG$ holds at the origin of the classical Lorenz system.
\end{theorem}

\begin{proof}
Fix $d>0$ so small that Lemma~\ref{lem:G:entry} holds for $d$ and $d\le d_2$, with $d_2$ from Lemma~\ref{lem:G:local}. Divide the coordinates $(u,v,w)$ by $d$: the box
$\mathcal B_d$ becomes the unit box $B(1)$. (Assumption~$\cG$ does not depend on the choice of $d$: the linear flow carries the flux through the faces of one box, near the stable manifold, to
the flux through the faces of a smaller box, and it multiplies $u_0$ by a constant, which changes $\Lambda$ by a constant factor and nothing else.) Since
$\beta_2$ is the only active stable exponent (Proposition~\ref{prop:lorenz_passive}), the index in Assumption~$\cG$ is $\cJ=2$, and $g(S)$ is the
flux through the points of $\partial_{\rm in}B(1)$ whose unstable coordinate lies in $S\subset(-1,1)$.

\emph{Every entry comes from a small label.} Since $\mu$ is ergodic and $\nu(\Sigma_0)>0$, $\mu$-almost every trajectory crosses $\Sigma_0$ infinitely often in the
past and in the future. So for $\gamma$-almost every entry point $p\in\partial_{\rm in}B(1)$ there is a last crossing $z=(x,s)$ of $\Sigma_0$ before $p$, and $z\notin\Gamma$, because $\mu(W^{s}(O))=0$. By
Lemma~\ref{lem:G:local}, $|x|\le x_2$, and by Lemma~\ref{lem:G:entry} the point $p$ is the only entry into $B(1)$ between $z$ and $F(z)$, it
lies on the face $\{v=1\}$, and its unstable coordinate is $u_0(x,s)$. Conversely, every $(x,s)$ with $0<|x|\le x_2$ and
$|u_0(x,s)|\le1$ leads to exactly one such entry. The map $z\mapsto p$ is a restriction of the first-return map of the cross-section
$\Sigma_0\cup\partial_{\rm in}B(1)$, and first-return maps preserve the flux measure (Lemma~\ref{lem:flux_section}(c)). Hence, for every Borel set $S\subset(-1,1)$,
\begin{equation}
\label{eq:G:gnu}
   g(S)=\nu\bigl(\{(x,s):0<|x|\le x_2,\ u_0(x,s)\in S\}\bigr).
\end{equation}

\emph{The limit.} Let $A\subseteq[-1,1]$ be an interval with end points $a_1<a_2$. With one unstable direction, $\delta\!\cdot\!A=\delta A$. Let $0<\varepsilon<\frac12(a_2-a_1)$. By
Eq.~\eqref{eq:G:kappa}, $|u_0(x,s)-\kappa x|<\varepsilon\delta$ whenever $|x|\le4\delta/\kappa$, once $\delta$ is small. If $u_0(x,s)\in\delta A$, then
$|u_0|\le\delta$, so $|x|\le4\delta/\kappa$ by Lemma~\ref{lem:G:entry}, and therefore
$\kappa x\in[\delta(a_1-\varepsilon),\delta(a_2+\varepsilon)]$. Conversely, if $\kappa x\in[\delta(a_1+\varepsilon),\delta(a_2-\varepsilon)]$, then
$u_0(x,s)\in\delta A$. So by Eqs.~\eqref{eq:G:gnu} and~\eqref{eq:G:project}, $g(\delta A)$ lies between the integrals of $c_0h$ over two intervals of labels near $0$, of
lengths $\frac\delta\kappa(a_2-a_1-2\varepsilon)$ and $\frac\delta\kappa(a_2-a_1+2\varepsilon)$. Divide by $\Leb(\delta A)=\delta(a_2-a_1)$ and let $\delta\to0$. Since $h$ is continuous
at $0$, the lower and the upper limits of $g(\delta A)/\Leb(\delta A)$ lie between
\[
   \frac{c_0h(0)}\kappa\Bigl(1-\frac{2\varepsilon}{a_2-a_1}\Bigr)\qquad\text{and}\qquad\frac{c_0h(0)}\kappa\Bigl(1+\frac{2\varepsilon}{a_2-a_1}\Bigr) .
\]
Now let $\varepsilon\to0$. The limit exists and equals $\Lambda:=c_0h(0)/\kappa$, which is positive and finite and does not depend on $A$.
\end{proof}

\noindent The theorem does not say how fast the ratio in Eq.~\eqref{eq:G_boxes} converges. The rate depends on
how fast $h(x)$ approaches $h(0)$ as $x\to0$, which we do not know.

\subsection{What is proved and what is cited}
\label{app:G:assumed}

\emph{Cited:} facts (B1)--(B6), checked against the statements in the papers cited, not line by line. All of them rest on Tucker's
computer-assisted proof that the classical Lorenz system has a chaotic attractor with these properties~\cite{tucker2002focm}. The facts about the return map, (B1)--(B4),
refer to one and the same section, that of~\cite{BMR2020}.
We also use the Birkhoff ergodic theorem~\cite{walters}.

\emph{Proved here:} everything else, by hand: the constant $\kappa$ common to all points of a leaf (Lemmas~\ref{lem:G:leaf} and~\ref{lem:G:entry}), the
continuity of $h$ and $h(0)>0$ (Lemma~\ref{lem:G:cont}), the relation between the physical measure and $h$ (Lemma~\ref{lem:G:project}), and
Theorem~\ref{thm:G:lorenz-G}.
\endgroup

\section{The tunable solenoid with $m$ strands}
\label{app:solenoid_m}

{Section~\ref{sec:solenoid} takes the image to wrap twice around the
torus. The map, the conditions~(E) and (Gap), the passivity argument under (Gap) and Proposition~\ref{prop:solenoid} do not depend on this double wrapping. Two remarks of that section do: for more than two strands passivity can fail without the shift $\delta$, and the Kaplan--Yorke dimension can exceed $2$. For any integer $m\ge2$ the map is
\[
f(\theta,r,h)=\bigl(m\theta,\;a(\theta)\,r+c(\theta),\;b\,h+d(\theta)\bigr),
\]
with $0<b<1/m$, so that $m$ rectangles of height $2b$ fit in $[-1,1]$ with room
between them, and with $a,c,d$ as in Section~\ref{sec:solenoid}. Over each
$\theta'$ lie $m$ rectangles, the images of the fibers over the $m$ preimages of
$\theta'$; condition~(E) asks that these $m$ rectangles be disjoint and lie in
$(-1,1)^2$, and (Gap) is unchanged. With those two exceptions, everything in
Section~\ref{sec:solenoid} then holds with $2$ replaced by $m$. The exponents
of $q$ are $\beta_1=\ln m$, $\beta_2=\ln a_0$, $\beta_3=\ln b$, and
\[
\Dim_2=1+\frac{\ln m}{\ln(1/a_0)},\qquad
\Dim_3=2+\frac{\ln m-\ln(1/a_0)}{\ln(1/b)} .
\]
Volume contracts, since $m\,a\,b<m\,b<1$. Over an arc $I$ of angles, the depth-$n$ pieces that come from one arc of preimage angles have total mass $m^{-n}|I|/2\pi$,
and the attractor's exponents are $\ln m$, $-\langle\ln(1/a)\rangle$ and
$\ln b$; since $b<1/m$, its Kaplan--Yorke dimension is less than $3$.
Proposition~\ref{prop:solenoid} holds with $2$ replaced by $m$, giving
$\PWD(q)=\Dim_2=1+\ln m/\ln(1/a_0)$. In its proof, besides replacing $2$ by $m$
(so $\theta_k=\theta/m^{k}$, and each $X_n(I)$ has mass $|I|\,m^{-n}/2\pi$),
the preimages of $\theta_{k-1}$ other than $\theta_k$ are the angles
$\theta_k+2\pi j/m$, $j=1,\dots,m-1$; $T'$ is the part of $T$ over the angles
within $\pi/(2m)$ of one of the angles $2\pi j/m$, $j=1,\dots,m-1$; and ``the
other rectangle'' becomes ``the other rectangles''. For a target value $D$ one
takes $a_0=m^{-1/(D-1)}$. In the $C^\infty$ version the rectangles are held still
within $w_0=0.04\pi/m$ of every handover $\theta=2\pi k/m$.}

\medskip\noindent{\bf\BF The ten-strand construction.} The ten-strand case uses the same $\chi$, $s$ and $\psi$, with
$\theta=2\pi(k+\tau)/m$, $w=0.24\pi/m$ and $b=1/20$. The rectangles sit at the \emph{levels}, the
heights $z_j=1-(2j-1)/m$, $j=1,\dots,m$, and the rectangle of $q$ starts at level
$1$. A rectangle that starts the turn at an odd level keeps its right end at
$a_0$, one at an even level its left end at $-a_0$, and between $35\%$ and
$65\%$ of the turn each rectangle moves to the next level of a single $m$-cycle:
from an odd level $j$ to $j+2$ (from $m-1$ to $m$), from an even level $j$ to
$j-2$ (from $2$ to $1$). 

\begin{figure*}[!tbp]
\centering
\includegraphics[width=0.95\textwidth]{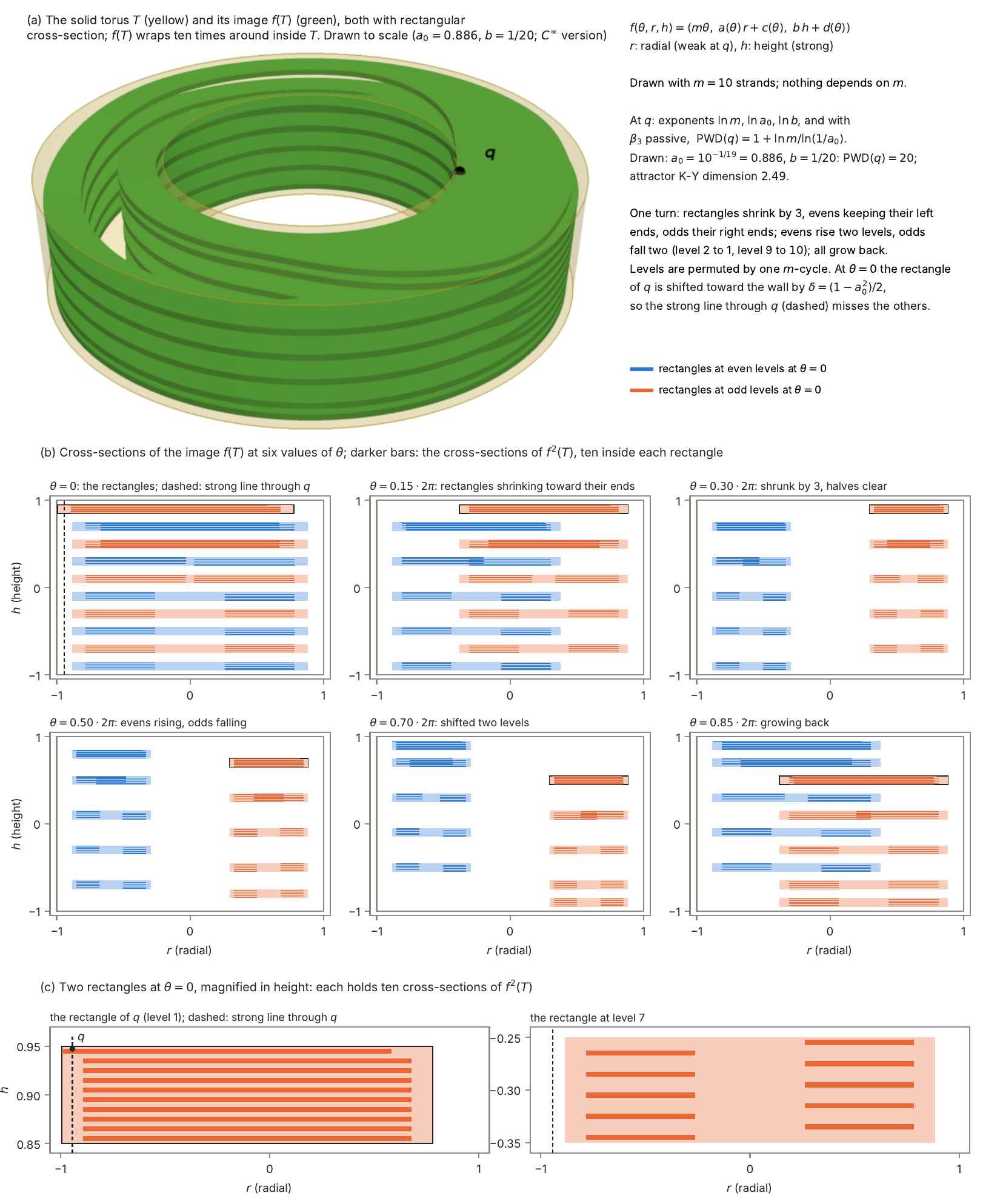}
\caption[The tunable solenoid with ten strands]{\label{fig:solenoid10}{\bf\BF The tunable solenoid ($C^\infty$ version) with $m=10$ strands,
$a_0=10^{-1/19}$, $b=1/20$.} As in Fig.~\ref{fig:solenoid}, the torus and
its image have rectangular cross-sections. \panel{a}~The solid torus and its image, a tube
wrapping ten times around inside it, drawn to scale. \panel{b}~Cross-sections of
the image during one turn of $\theta$. The strong stable line of $q$
(dashed) misses every other rectangle, by $0.057$. The darker bars inside each rectangle are the cross-sections of $f^2(T)$: each rectangle of $f(T)$ over $\theta$ contains ten of them, the images of the ten rectangles over the preimage angle of $\theta$ that carries it. \panel{c}~Two rectangles at $\theta=0$, magnified in height. In the rectangle of $q$, the dashed line passes through the piece that contains $q$ and misses the other nine by $0.051$. The ten pieces in the rectangle at level~$7$ repeat, scaled down, the picture at $\theta=0.30\cdot2\pi$.}
\end{figure*}

\medskip\noindent{\bf\BF Ten strands.} Nothing here depends on $m=2$.
Fig.~\ref{fig:solenoid10} shows a construction with $m=10$: at $\theta'=0$
the rectangles are stacked at ten levels, all centered at $r=0$ except the rectangle of
$q$, which is shifted toward the wall by $\delta=(1-a_0^2)/2$; during one
turn they shrink by a factor $3$ toward opposite ends (those at even levels to the
left, those at odd levels to the right), the two groups move two levels in opposite
directions with the end rectangles changing groups, and the rectangles grow back. The
levels are permuted by one $10$-cycle. With $a_0=10^{-1/19}$ and $b=1/20$,
$\PWD(q)=20$ while the attractor's K-Y dimension is $2.49$. The values of
$a_0=m^{-1/(D-1)}$ for other targets $D$ are
\begin{center}
\begin{tabular}{c|cc}\toprule
$a_0$ & $D=20$ & $D=100$\\\midrule
$m=2$ & $0.9642$ & $0.9930$\\
$m=10$ & $0.8859$ & $0.9770$\\
$m=52$ & $0.8122$ & $0.9609$\\\bottomrule
\end{tabular}
\end{center}
The gap in (Gap) is $(1-a_0)/2$. For a fixed target $D$, more strands give a smaller $a_0$ and so
a wider gap, but require thinner rectangles, $b<1/m$.

The ten-strand case also shows that the count of
Section~\ref{sec:robust_dim} is not needed for passivity: here passivity follows from (Gap), which is proved.
Here $\dim X+\dim E_3\approx3.49>3$, if the dimension of $\mu$ is its Kaplan--Yorke value, yet the strong stable line of $q$
misses every other rectangle by $0.057$; so $\beta_3$ is passive, robustly, and
Proposition~\ref{prop:solenoid} gives $\PWD(q)=\Dim_2=20$, against about $2.49$
at typical points.

\clearpage
\section{The tunable solenoid: uniform hyperbolicity, the physical measure, perturbations, and the flux hypotheses}
\label{app:solenoid_proofs}

This appendix completes Section~\ref{sec:solenoid} and Appendix~\ref{app:solenoid_m}, for any number $m\ge2$ of strands. We use their notation: the fiber map $F_\theta$, the rectangles over an angle, the conditions (E) and (Gap), the gap $g_{\rm gap}$, and the fixed point $q=(0,r_q,h_q)$ with its strong stable segment $\{\theta=0,\ r=r_q\}$. Here $\Leb$ is Lebesgue measure on the circle $S^1$ of angles, normalized to total mass $1$, and $|\theta|$ is the distance from $\theta$ to $0$ on the circle. Let $L$ be a common Lipschitz constant of $a,c,d$ for the distance on the circle: $|a(\vartheta)-a(\vartheta')|\le L\,|\vartheta-\vartheta'|$, and likewise for $c$ and $d$. For an angle with $|\theta|<\pi$, taken in $(-\pi,\pi)$, put $\theta_k:=\theta/m^k$, $k\ge0$. Then $m\theta_k=\theta_{k-1}$ and $|\theta_k|=|\theta|/m^k$, so $\theta_1,\theta_2,\dots$ is a backward orbit of $\theta$ under the base map. We call it the \emph{branch of $q$}: for $\theta=0$ it is the backward orbit $0,0,\dots$ of the angle of $q$. The rectangle over $\theta_{k-1}$ that is the image of the fiber over $\theta_k$ is the \emph{rectangle of the branch of $q$} over $\theta_{k-1}$; over the angle $0$ it is the rectangle of $q$.

\subsection{Uniform hyperbolicity}
\label{app:sol:uh}

Assume (E) and (Gap). Then $f$ embeds $T$ in its interior, $X=\bigcap_nf^n(T)$ is a uniformly hyperbolic attractor whose stable leaves are the fibers, the physical measure projects to Lebesgue measure on $S^1$ (Appendix~\ref{app:sol:measure}), and $q\in X$ has exponents $\ln m$, $\ln a_0$, $\ln b$. Indeed, $f$ is injective because by (E) different preimages of an angle go to disjoint rectangles and each fiber map is injective; $f(T)$ lies in the interior because the rectangles lie in $(-1,1)^2$. The derivative is
\[
Df=\begin{pmatrix} m&0&0\\ a'(\theta)r+c'(\theta)&a(\theta)&0\\ d'(\theta)&0&b\end{pmatrix},
\]
lower triangular with diagonal $(m,a(\theta),b)$, so it is invertible. Write a tangent vector as $v=(v_\theta,v_{\rm fib})$ with $v_{\rm fib}=(v_r,v_h)$, and use the maximum norm for $v_{\rm fib}$. A vector with $v_\theta=0$ is mapped to a vector with $v_\theta=0$, and its length is multiplied by at most $a_0<1$, because $a(\theta)\le a_0$ and $b<a_0$: the fiber directions are invariant and contracted. Let $c_F:=\sup_T|\partial_\theta F_\theta|$ and choose $c_{\rm cone}\ge c_F/(m-a_0)$. If $|v_{\rm fib}|\le c_{\rm cone}|v_\theta|$, then $v'=Df\,v$ has $|v'_\theta|=m|v_\theta|$ and $|v'_{\rm fib}|\le c_F|v_\theta|+a_0|v_{\rm fib}|\le(c_F+a_0c_{\rm cone})|v_\theta|\le c_{\rm cone}|v'_\theta|$. So the cone $\{v:|v_{\rm fib}|\le c_{\rm cone}|v_\theta|\}$ is mapped into itself, and the $\theta$-component of each of its vectors is multiplied by $m$. A contracted invariant family of directions together with an expanded invariant family of cones is what uniform hyperbolicity means (the definition is recalled in Section~\ref{sec:uh_attractors}; for the cone criterion see~\cite{katokhasselblatt}). Since $f$ is injective and the sets $f^n(T)$ decrease, $f(X)=\bigcap_nf^{n+1}(T)=X$; hence every point of $X$ is the image of exactly one point of $T$, and that point lies in $X$. The fixed point $q$ lies in every $f^n(T)$, hence in $X$. The matrix $Df(q)$ has diagonal $(m,a_0,b)$, so the exponents of $q$ are $\ln m$, $\ln a_0$, $\ln b$.

\subsection{The physical measure}
\label{app:sol:measure}

Write $\vartheta\mapsto m\vartheta$ for the base map.

\emph{Existence.} Put $\mu_0:=\Leb\times\delta_{(0,0)}$. The projection of $f^k_*\mu_0$ to $S^1$ is $\Leb$ for every $k$, because $\vartheta\mapsto m\vartheta$ preserves $\Leb$. Let $\mu_n:=\frac1n\sum_{k<n}f^k_*\mu_0$. The probability measures on the compact space $T$ form a compact set in the weak$^*$ topology, so a subsequence of $(\mu_n)$ converges weak$^*$ to a probability measure. Every such limit is invariant (the Krylov--Bogolyubov argument): for a continuous function $\varphi$, $\int\varphi\circ f\,d\mu_n-\int\varphi\,d\mu_n=\frac1n\bigl(\int\varphi\circ f^{n}\,d\mu_0-\int\varphi\,d\mu_0\bigr)\to0$, and $\varphi\circ f$ is continuous. And it projects to $\Leb$, because every $\mu_n$ does.

\emph{The averaging identity.} Let $\mu'$ be any invariant probability measure that projects to $\Leb$. By the disintegration theorem (for a probability measure on the product of two compact metric spaces) there are Borel probability measures $\nu'_\theta$ on $[-1,1]^2$, defined for $\Leb$-almost every $\theta$, such that $\theta\mapsto\nu'_\theta(S)$ is measurable for every Borel set $S\subseteq[-1,1]^2$ and $\mu'(A)=\int_{S^1}\nu'_\theta(A_\theta)\,d\Leb(\theta)$, with $A_\theta:=\{x:(\theta,x)\in A\}$, for every Borel set $A\subseteq T$; they are unique up to a $\Leb$-null set of angles. They are the \emph{conditional measures} of $\mu'$ on the fibers. Let $I\subset S^1$ be an arc short enough that its preimage
consists of $m$ arcs $I_1,\dots,I_m$, each mapped bijectively onto $I$, and
let $S\subseteq[-1,1]^2$ be Borel. For $\theta'\in I$ write $\theta_j\in I_j$
for its preimages. Since the base map stretches each $I_j$ by the factor $m$,
\[
\mu'(I\times S)=\mu'\bigl(f^{-1}(I\times S)\bigr)
=\sum_j\int_{I_j}\nu'_\theta\bigl(F_\theta^{-1}S\bigr)\,d\Leb(\theta)
=\int_I\frac1m\sum_j\nu'_{\theta_j}\bigl(F_{\theta_j}^{-1}S\bigr)\,d\Leb(\theta').
\]
Also $\mu'(I\times S)=\int_I\nu'_{\theta'}(S)\,d\Leb(\theta')$. Two integrable functions that have the same integral over every short arc are equal almost everywhere (Lebesgue's differentiation theorem); so for each $S$ the two integrands agree for almost every $\theta'$. Apply the argument for the countably many rectangles $S$ with rational corners. Outside one null set of angles the two measures then agree on all these rectangles; the rectangles are closed under intersection and generate the Borel sets, so the two measures are equal:
\[
\nu'_{\theta'}=\frac1m\sum_j(F_{\theta_j})_*\nu'_{\theta_j}
\qquad\text{for $\Leb$-almost every $\theta'$.}
\]

\emph{Iterating.} Let $Z$ be the null set where this identity fails. To
iterate it $n$ times at $\theta$ we need it at every angle of every backward branch of $\theta$ of length less than $n$ (a \emph{backward branch of length $n$} of $\theta$ is a sequence $\vartheta_1,\dots,\vartheta_n$ with $m\vartheta_1=\theta$ and $m\vartheta_{i+1}=\vartheta_i$; there are $m^n$ of them), \ie, $\theta\notin m^kZ$ for $k<n$, where $m^kZ$ denotes the image of $Z$ under the $k$-th iterate of the base map; and each set
$m^kZ$ is null, because the base map is locally Lipschitz. So for $\theta$
outside the null set $\bigcup_km^kZ$,
\[
\nu'_\theta=m^{-n}\sum_w(F_w)_*\nu'_{\vartheta_w},
\]
the sum over the $m^n$ backward branches $w$ of length $n$, where the branch
$w$ passes through $\vartheta_1,\dots,\vartheta_n=\vartheta_w$ and
$F_w=F_{\vartheta_1}\circ\cdots\circ F_{\vartheta_n}$.

\emph{The pieces.} The branch $w$ carries $\nu'_{\vartheta_w}$ into the
\emph{depth-$n$ piece} $F_w([-1,1]^2)$, a rectangle of side at most $2a_0^n$
in $r$ and $2b^n$ in $h$. The $m^n$ pieces are disjoint: two branches first
differ at some step, where (E) puts them on disjoint rectangles, and the fiber
maps after that step are injective. So each piece has $\nu'_\theta$-mass
exactly $m^{-n}$. Pieces of different depths are nested or disjoint, and
they shrink to points, so these masses determine $\nu'_\theta$. (Let $\varphi$ be continuous on $[-1,1]^2$, and let $\omega_\varphi(\delta)$ be its largest variation on a set of diameter $\delta$. With one point $x_w$ chosen in each depth-$n$ piece, $\bigl|\int\varphi\,d\nu'_\theta-m^{-n}\sum_w\varphi(x_w)\bigr|\le\omega_\varphi(2\sqrt2\,a_0^n)\to0$; so the integral of every continuous function is determined by the pieces.) Hence $\mu'$
is unique; we call it $\mu$.

\emph{A version defined at every angle.} For every $\theta$ and $n$ let
$\nu^{(n)}_\theta=m^{-n}\sum_w\delta_{x_w(\theta)}$, where $x_w(\theta)$ is the
image of the center $(0,0)$ under $F_w$. The $m^{n+1}$ points at depth $n+1$
come in groups of $m$, each group lying in the depth-$n$ piece that contains
its parent, of diameter at most $2\sqrt2\,a_0^n$. 
{So for every Lipschitz function $\varphi$ on $[-1,1]^2$, with Lipschitz constant $\operatorname{Lip}(\varphi)$,
\[
\Bigl|\int\varphi\,d\nu^{(n+1)}_\theta-\int\varphi\,d\nu^{(n)}_\theta\Bigr|
\le2\sqrt2\,a_0^n\operatorname{Lip}(\varphi)\qquad\text{for every }\theta .
\]
Since $\sum_na_0^n<\infty$, the numbers $\int\varphi\,d\nu^{(n)}_\theta$ converge as $n\to\infty$, uniformly in $\theta$. The same is true for every continuous $\varphi$: such a function is a uniform limit of Lipschitz functions (polynomials, for instance), and replacing $\varphi$ by a function $\tilde\varphi$ changes every integral by at most $\sup|\varphi-\tilde\varphi|$. The limit is linear in $\varphi$, it is nonnegative when $\varphi\ge0$, and it is $1$ for $\varphi=1$. By the Riesz representation theorem there is a unique Borel probability measure $\nu_\theta$ on $[-1,1]^2$ with $\int\varphi\,d\nu^{(n)}_\theta\to\int\varphi\,d\nu_\theta$ for every continuous $\varphi$; \ie, $\nu^{(n)}_\theta\to\nu_\theta$ weak$^*$, and for each $\varphi$ the convergence is uniform in $\theta$.

For $k\ge n$, $\nu^{(k)}_\theta$ gives each depth-$n$ piece mass $m^{-n}$. The $m^n$ pieces are compact and pairwise disjoint, hence a positive distance $\delta$ apart. Let $U$ be their union. The continuous function $\min\{1,\,j\operatorname{dist}(x,U)\}$ vanishes on $U$, so its integral is $0$ for every $\nu^{(k)}_\theta$, $k\ge n$, hence for $\nu_\theta$; letting $j\to\infty$ gives $\nu_\theta(U)=1$. For a piece $Q$ the continuous function $\max\{0,\,1-\operatorname{dist}(x,Q)/\delta\}$ equals $1$ on $Q$ and $0$ on the other pieces, so its integral is $m^{-n}$ for every $\nu^{(k)}_\theta$, $k\ge n$, hence for $\nu_\theta$. So $\nu_\theta$ gives each depth-$n$ piece mass $m^{-n}$, at every $\theta$.} By the previous
paragraph $\nu_\theta=\nu'_\theta$ for almost every $\theta$. Taking limits in
$\nu^{(n+1)}_{\theta'}=\frac1m\sum_j(F_{\theta_j})_*\nu^{(n)}_{\theta_j}$, and
using that push-forward by a continuous map is weak$^*$ continuous, the
averaging identity holds at every $\theta'$. For each $n$ and each continuous $\varphi$, the function $\theta\mapsto\int\varphi\,d\nu^{(n)}_\theta=m^{-n}\sum_w\varphi(x_w(\theta))$ is continuous on the circle: the set of the $m^n$ points $x_w(\theta)$ moves continuously with $\theta$ (going once around the circle permutes the branches). A uniform limit of continuous functions is continuous, so $\theta\mapsto\int\varphi\,d\nu_\theta$ is continuous for every continuous $\varphi$: $\theta\mapsto\nu_\theta$ is weak$^*$ continuous. From now on $\nu_\theta$
denotes this version, and every statement about it holds at every $\theta$.

\emph{The support of $\mu$ is $X$.} Since $f$ is injective and $\mu$ is
invariant, $\mu(f^n(T))=\mu(f^{-n}(f^n(T)))=\mu(T)=1$ for every $n$, so
$\mu(X)=1$, and $\operatorname{supp}\mu\subseteq X$ because $X$ is closed.
Conversely, let $x\in X$ lie over $\theta$, and let $U$ be a neighborhood of
$x$. For every $n$, $x$ lies in a depth-$n$ piece over $\theta$, of diameter at
most $2\sqrt2\,a_0^n$, and the piece along the same branch over a nearby
angle $\theta''$ is close to it, since the branch moves continuously. So for
$n$ large and $\theta''$ in a small arc $I$ about $\theta$ that piece lies in
$U$, and $\mu(U)\ge m^{-n}\Leb(I)>0$. Hence $\operatorname{supp}\mu=X$: the two
definitions of the attractor, as the support of $\mu$ and as
$\bigcap_nf^n(T)$, agree here.

\emph{Ergodic and physical.} We use three standard facts (see~\cite{walters}): $\Leb$ is ergodic for $\vartheta\mapsto m\vartheta$; an invariant probability measure that is absolutely continuous with respect to an ergodic invariant probability measure is equal to it; and an invariant probability measure is ergodic if it cannot be written as $t\mu_1+(1-t)\mu_2$ with $0<t<1$ and two different invariant probability measures $\mu_1,\mu_2$. Suppose $\mu=t\mu_1+(1-t)\mu_2$ with $0<t<1$ and $\mu_1,\mu_2$ invariant. Then $\mu_1\le\mu/t$, so the projection of $\mu_1$ to $S^1$ is invariant under the base map and absolutely continuous with respect to $\Leb$; hence it is $\Leb$, and $\mu_1=\mu$ by the uniqueness proved above. Likewise $\mu_2=\mu$. So $\mu$ is ergodic. Choose a countable set $\mathcal F$ of continuous functions on $T$, dense in the uniform norm. By Birkhoff's theorem the set $G$ of
points whose time averages equal the $\mu$-averages for every $\varphi\in\mathcal F$ has $\mu(G)=1$; since $\mu$ projects to $\Leb$, the fibers that intersect $G$ have
full $\Leb$-measure. Two points of one fiber stay in one fiber, and their
$n$-th iterates are within $2\sqrt2\,a_0^n$ of each other; by uniform continuity they have the same time averages for every $\varphi\in\mathcal F$, hence for every continuous $\varphi$, because $\mathcal F$ is dense in the uniform norm. So every point of a fiber that
intersects $G$ is typical, and by Fubini Lebesgue-almost every point of $T$ is: $\mu$
is the physical measure, which is Assumption~$\cP$.

We write $Q_n(\theta)$ for the depth-$n$ piece along the branch of $q$,
through $\theta_1,\dots,\theta_n$; thus $\nu_\theta(Q_n(\theta))=m^{-n}$ for
every $\theta$.

\subsection{Passivity survives small perturbations}
\label{app:sol:perturb}

{Under (E) and (Gap), $\beta_3$ stays passive for every map $\tilde f\colon T\to T$ that is $C^1$-close to $f$, not only for skew products. Such a map is injective and maps $T$ into its interior (the embeddings of a compact set form an open set in the $C^1$ topology). It has a fixed point $\tilde q$ near $q$, with exponents near $\ln m$, $\ln a_0$, $\ln b$, and we put $\tilde X:=\bigcap_n\tilde f^n(T)$. Fix $\varrho$ with $b<\varrho<a_0$ and a small $\rho>0$. The points near $\tilde q$ whose forward orbits converge to $\tilde q$ faster than $\varrho^n$ form a $C^1$ arc $\tilde W$ through $\tilde q$, the local strong stable manifold of $\tilde q$ (the strong stable manifold theorem; see~\cite{katokhasselblatt}). It is the graph of a $C^1$ map $h\mapsto(\theta,r)$ over the interval $|h-h(\tilde q)|\le\rho$; it satisfies $\tilde f(\tilde W)\subset\tilde W$ and $\bigcap_j\tilde f^j(\tilde W)=\{\tilde q\}$; and as $\tilde f\to f$ in the $C^1$ topology it converges uniformly to the corresponding arc of $f$, which is the segment $W:=\{\theta=0,\ r=r_q,\ |h-h_q|\le\rho\}$. A point of $\tilde X$ other than $\tilde q$ that converges to $\tilde q$ at the exponential rate of the strongest contraction has iterates in $\tilde X\cap\tilde W\setminus\{\tilde q\}$. So passivity of $\beta_3$ for $\tilde f$ is the statement $\tilde X\cap\tilde W=\{\tilde q\}$.

\emph{Step 1: for $f$, a fundamental domain of $W$ does not intersect $f^{k_0}(T)$.} Let $D:=\{(0,r_q,h):\ b\rho\le|h-h_q|\le\rho\}$, the closure of $W\setminus f(W)$, and choose $k_0$ with $b^{1-k_0}\rho>2$. Let $x=(0,r_q,h)\in f^k(T)$ with $k\ge1$. Then $x$ lies on a rectangle over $\theta'=0$, and by (Gap) on the rectangle of $q$; so $x=f(y)$ with $y=(0,r_q,h_q+(h-h_q)/b)$, as in the passivity argument of Section~\ref{sec:solenoid}, and $y\in f^{k-1}(T)$ because $f$ is injective. Repeating, $x=f^k(z)$ with $z=(0,r_q,h_q+(h-h_q)/b^k)\in T$, so $|h-h_q|\le2b^k$. For $x\in D$ and $k=k_0$ this inequality is false, since $|h-h_q|\ge b\rho>2b^{k_0}$. Hence the compact sets $D$ and $f^{k_0}(T)$ are disjoint; let $3d>0$ be the distance between them.

\emph{Step 2: the same for $\tilde f$.} If $\tilde f$ is close enough to $f$, then $|\tilde f^{k_0}(x)-f^{k_0}(x)|<d$ for every $x\in T$ (by induction on the number of iterates, since $f$ is uniformly continuous), so every point of $\tilde f^{k_0}(T)$ is within $d$ of $f^{k_0}(T)$. Let $\tilde D$ be the closure of $\tilde W\setminus\tilde f(\tilde W)$. It consists of the two end pieces of the arc $\tilde W$ beyond the images of its endpoints, and these are close to the corresponding pieces of $W$ (the local strong stable manifold depends continuously on the map in the $C^1$ topology~\cite{HPS1977}, \cite[Section~6.2]{katokhasselblatt}); so, again for $\tilde f$ close enough to $f$, every point of $\tilde D$ is within $d$ of $D$. Hence $\tilde D$ does not intersect $\tilde f^{k_0}(T)$.

\emph{Step 3.} Let $p\in\tilde X\cap\tilde W$ with $p\ne\tilde q$. The sets $\tilde f^j(\tilde W)$ decrease to $\{\tilde q\}$, so there is a largest $j\ge0$ with $p\in\tilde f^j(\tilde W)$; then $p=\tilde f^j(x)$ with $x\in\tilde W\setminus\tilde f(\tilde W)\subset\tilde D$. But $p\in\tilde X\subset\tilde f^{\,j+k_0}(T)$, so $p=\tilde f^j(\tilde f^{k_0}(z))$ for some $z\in T$, and $x=\tilde f^{k_0}(z)$ because $\tilde f^j$ is injective. So $x\in\tilde D\cap\tilde f^{k_0}(T)$, which contradicts Step~2. Therefore $\tilde X\cap\tilde W=\{\tilde q\}$: $\beta_3$ is passive for $\tilde f$.

}

\subsection{The flux hypotheses}
\label{app:sol:hyp}

The proof of Proposition~\ref{prop:solenoid} uses neither linearizing
coordinates nor the flux hypothesis $\cG$. For the $C^\infty$ version of the
construction both are available, so the solenoid also satisfies every
hypothesis of Theorem~\ref{thm:gen}, the form of Theorem~\ref{thm:general} for maps (Appendix~\ref{app:general}). We verify them,
although the direct proof does not need them, because here one can see why
$\cG$ holds: the base measure is uniform in $\theta$, and the fiber measures
vary continuously with $\theta$.

\begin{proposition}
\label{prop:solenoid_hyp}
Take the $C^\infty$ version of the construction, which is independent of
$\theta$ for $|\theta|<w_0$, with the shift, so that (Gap) holds. Then $q$ satisfies Assumptions $\cL$, $\cP$, $\cG$ and
$\cG^{\rm UpBnd}$ (Assumptions~\ref{assum:L}, \ref{assum:P}, \ref{assum:G}
and~\ref{assum:GUp}, in the forms that Appendix~\ref{app:general} gives them for maps), with $\beta_2$ the only active exponent, provided the
cube $B(1)$ is small and its size lies outside a countable set. So
Theorem~\ref{thm:gen} applies, and gives $\PWD(q)=\Dim_2$
again. Moreover, the transverse flux is absolutely continuous on a
neighborhood of $0$, with bounded density.
\end{proposition}

\noindent\emph{Proof.} \emph{(a) Linearizing coordinates.} For
$|\theta|<w_0$ the map is $f(\theta,r,h)=\bigl(m\theta,\,a_0r+c(0),\,bh+d(0)\bigr)$,
and $c(0)=(1-a_0)r_q$, $d(0)=(1-b)h_q$. So in the coordinates
$(u,R,H)=(\theta,\,r-r_q,\,h-h_q)$, a translation, $f$ acts on
$\{|u|<w_0\}$ as the linear map $Df(q)\colon(u,R,H)\mapsto(mu,\,a_0R,\,bH)$,
with $q$ at the origin. So (L1) holds, and the exponents of (L2) are
$\beta_1=\ln m>0>\beta_2=\ln a_0>\beta_3=\ln b$; no non-resonance condition
is needed, since the coordinates are explicit. In these coordinates
$E_2=\{u=0\}$ is the fiber $\theta=0$, and $E_3=\{u=0,\ R=0\}$ is the segment
$\{\theta=0,\ r=r_q\}$ of Section~\ref{sec:solenoid}. So $\beta_3$ is passive by the passivity argument of Section~\ref{sec:solenoid}, and
$\beta_2$ is active (Definition~\ref{defn:active_passive}): $X$ has points on every rectangle (each depth-$1$ piece has $\nu_0$-mass $1/m$), so there is a point $p\ne q$ of $X$ on the fiber $\theta=0$, for instance on another rectangle. The points $F_0^n(p)$ lie in $X$ on that fiber, differ from $q$ because $F_0$ is injective, and tend to $q$; they lie in $E_2$, and not in $E_3$, because $E_3\cap X=\{q\}$. The minimizing active block is
$\cJ=2$, and $Y_\cJ$ is the unstable line, with $s_1=1+\beta_1/|\beta_2|=\Dim_2$.
Assumption $\cP$ holds by Appendix~\ref{app:sol:measure}, and $\mu$ has no atoms, since it projects
to $\Leb$.

\emph{(b) The fiber measures vary continuously.} 
{By Appendix~\ref{app:sol:measure} (``A version defined at every angle''), the conditional measures have a version $\nu_\theta$, defined at every $\theta$, that satisfies the averaging identity at every $\theta$, gives each depth-$n$ piece mass $m^{-n}$, and is weak$^*$ continuous in $\theta$; here $\nu^{(n)}_\theta=m^{-n}\sum_w\delta_{x_w(\theta)}$, the sum over the $m^n$ backward branches $w$ of length $n$, where $x_w(\theta)$ is the image of the center $(0,0)$ under the composite of the fiber maps along $w$.}

\emph{(c) The flux in these coordinates.} In parts (c)--(f), $\Leb$ is ordinary Lebesgue measure (length) on the $y$-axis, as in Assumption~$\cG$; it is not the measure of total mass $1$ on the circle used in Appendix~\ref{app:sol:measure}. Fix $\eta>0$, let $B(1)$ be the
cube $\{|u|,|R|,|H|\le\eta\}$, and rescale, writing $(y,R,H)$ for
$(u,R,H)/\eta$, so that $B(1)$ is the unit cube and $f$ still acts on it as
$Df(q)$. We require three things of $\eta$.
(1)~$\eta<w_0$ and $B(1)$ lies in the interior of $T$ (for $m=2$, where $h_q=\frac23$, this inclusion
needs $\eta<\frac13$).
(2)~$\eta<g_{\rm gap}$. For image angles $|\theta'|<0.04\pi$ every rectangle is as at
$\theta'=0$, because every rectangle is held still near each handover; so, by
(Gap), $B(1)$ intersects no rectangle other than the rectangle of $q$.
(3)~$\nu_0$ gives no mass to the eight segments $|R|=1$, $|R|=a_0$, $|H|=1$,
$|H|=b$ of the fiber $\theta=0$. Only countably many $\eta$ fail (3): for each
of the four families, the segments belonging to different $\eta$ are
disjoint, and a finite measure charges at most countably many disjoint sets.
Excluding them is legitimate, since (L1) asks only for some chart and any
cube inside it may be used.

By (2), every point of $f(T)\cap B(1)$ lies on the rectangle of $q$, so its
preimage is its image under $Df(q)^{-1}$; the last iterate of an orbit
before it enters $B(1)$ therefore lies in $\{|u|<w_0\}$, as
Section~\ref{app:gen:maps} requires. That section uses invertibility only
to get $\mu(f^nA)=\mu(A)$; here $f$ is injective on $T$, so
$f^{-n}(f^nA)=A$ and the equality holds. Since $q$, $B(1)$ and $X$ lie in the
interior of $T$, it does not matter that $f$ is defined only on $T$.

Write $\hat\nu_y$ for the image of $\nu_{\eta y}$ under the fixed affine map
$(r,h)\mapsto\bigl((r-r_q)/\eta,\,(h-h_q)/\eta\bigr)$; by (b),
$y\mapsto\hat\nu_y$ is weak$^*$ continuous. Since the base measure is
$d\theta/2\pi$, near $q$ we have $d\mu=\frac{\eta}{2\pi}\,dy\,d\hat\nu_y$.

Recall from Section~\ref{app:gen:maps}: the in-surface $\partial_{\rm in}B(1)$ consists of the stable faces $|R|=1$ and $|H|=1$ of the unit cube; the layer is $\Lambda_1=\{\pi(s,x_0):x_0\in\partial_{\rm in}B(1),\ 0\le s<1\}$, where $\pi(s,\cdot)$ is the linear flow; and $\gamma(S')=\mu\{\pi(s,x_0):x_0\in S',\ 0\le s<1\}$ for $S'\subset\partial_{\rm in}B(1)$. By \eqref{eq:transverse_flux}, with $Y_2$ the $y$-axis, $g_2(S)=\gamma\{x_0\in\partial_{\rm in}B(1):\ y(x_0)\in S\}$. So $g_2(S)$ is the $\mu$-measure of the set of points of $\Lambda_1$ whose crossing point $x_0$ has unstable coordinate in $S$. From here on $(R,H)$ are the rescaled coordinates. For $(R,H)\in\Omega$ both quotients in the formula for $\sigma$ below are nonnegative, because $|R|,|H|\le1$, and one of them is less than $1$, because $|R|>a_0$ or $|H|>b$. The linear flow is $(y,R,H)\mapsto(m^ty,\,a_0^tR,\,b^tH)$, and its time-one
map is $Df(q)$. Let $\Omega:=[-1,1]^2\setminus\bigl([-a_0,a_0]\times[-b,b]\bigr)$.
Following the flow backward from a point $(y,R,H)$ with $|y|\le1$ and
$(R,H)\in\Omega$, the point crosses a stable face of $B(1)$ after time
\[
\sigma(R,H)=\min\Bigl\{\frac{\ln(1/|R|)}{\ln(1/a_0)},\
\frac{\ln(1/|H|)}{\ln(1/b)}\Bigr\}\in[0,1),
\]
at a crossing point with unstable coordinate $y\,m^{-\sigma(R,H)}$, so it lies
in the layer $\Lambda_1$ of Section~\ref{app:gen:maps}. Conversely, a
point of $\Lambda_1$ whose crossing point has unstable coordinate in
$[-1/m,1/m]$ is of this form: it lies at flow time $s<1$ after a point of a
stable face, so its unstable coordinate is less than $1$ in modulus and its
$(R,H)$ lies in $\Omega$, with $\sigma(R,H)=s$. So for $S\subset[-1/m,1/m]$ that set is $\{(y,R,H):\ |y|\le1,\ (R,H)\in\Omega,\ y\,m^{-\sigma(R,H)}\in S\}$, and integrating $d\mu=\frac{\eta}{2\pi}\,dy\,d\hat\nu_y$ over it gives
\[
g_2(S)=\frac{\eta}{2\pi}\int_{-1}^{1}\hat\nu_y\bigl(\{(R,H)\in\Omega:\
y\,m^{-\sigma(R,H)}\in S\}\bigr)\,dy .
\]

\emph{(d) $\cG$.} Let $0<\xi\le1/m$. The points with crossing coordinate in
$[0,\xi]$ are those with $0\le y\le\xi\,m^{\sigma(R,H)}$, and
$\xi\,m^{\sigma}<\xi m\le1$. Substituting $y=\xi t$,
\[
\frac{g_2([0,\xi])}{\xi}=\frac{\eta}{2\pi}\int_0^m\hat\nu_{\xi t}(\Omega_t)\,dt,
\qquad \Omega_t:=\Omega\cap\{m^{\sigma}\ge t\}.
\]
As $\xi\to0$, $\hat\nu_{\xi t}\to\hat\nu_0$ for each $t$. The boundary of
$\Omega_t$ lies in the eight segments of (c) and the level set
$\{m^\sigma=t\}$; level sets for different $t$ are disjoint, so
$\hat\nu_0(\partial\Omega_t)=0$ for all but countably many $t$, and for those
$t$, $\hat\nu_{\xi t}(\Omega_t)\to\hat\nu_0(\Omega_t)$ (the portmanteau theorem: if measures converge weak$^*$, their values on a Borel set converge whenever the boundary of the set has measure $0$ for the limit). By dominated
convergence and the layer-cake formula,
\[
\frac{g_2([0,\xi])}{\xi}\;\longrightarrow\;\frac{\eta}{2\pi}\int_0^m\hat\nu_0(\Omega_t)\,dt
=\frac{\eta}{2\pi}\int_\Omega m^{\sigma(R,H)}\,d\hat\nu_0(R,H)=:\Lambda .
\]
The same argument gives $g_2([-\xi,0])/\xi\to\Lambda$. Hence
$\Phi(x):=g_2([0,x])$ for $x\ge0$ and $\Phi(x):=-g_2([x,0])$ for $x<0$
satisfies $\Phi(x)=\Lambda x+o(x)$; an atom of $g_2$ at a point $x$ near $0$
has mass $o(|x|)$, since $g_2(\{x\})\le\Phi(x)-\Phi(x')=\Lambda(x-x')+o(|x|)$
for $x'$ between $x/2$ and $x$, and $x'$ may be taken close to $x$; and for every interval $A\subset(-1,1)$ with endpoints
$\alpha_1<\alpha_2$, open or closed, $D_\eps A=\eps^{\Dim_2}A$ lies in $[-1/m,1/m]$ once
$\eps$ is small, and (the flux $g_2$ of an interval with endpoints $x_1<x_2$ in $[-1/m,1/m]$ equals $\Phi(x_2)-\Phi(x_1)$ up to the masses of the atoms at $x_1$ and $x_2$, which are $o(|x_1|)$ and $o(|x_2|)$, and $g_2(\{0\})=0$ because $\Phi(x)\to0$ as $x\downarrow0$; with $x_i=\eps^{\Dim_2}\alpha_i$ we get)
\[
\frac{g_2(D_\eps A)}{\Leb(D_\eps A)}
=\frac{\Lambda\,\eps^{\Dim_2}(\alpha_2-\alpha_1)+o(\eps^{\Dim_2})}{\eps^{\Dim_2}(\alpha_2-\alpha_1)}
\;\longrightarrow\;\Lambda .
\]
$\Lambda$ is finite, since $m^\sigma<m$. It is positive: since $1\le m^\sigma$,
$\Lambda\ge\frac{\eta}{2\pi}\hat\nu_0(\Omega)$, and $\hat\nu_0(\Omega)>0$.
Indeed, the averaging identity of Appendix~\ref{app:sol:measure} at $\theta'=0$ reads
$\nu_0=\frac1m(F_0)_*\nu_0+(1-\frac1m)\rho_0$, where $\rho_0$, carried by the
other rectangles, puts no mass in the rescaled square $[-1,1]^2$ because $\eta<g_{\rm gap}$ and (Gap); and in
these coordinates $F_0(R,H)=(a_0R,bH)$ maps $[-1,1]^2$ onto
$[-a_0,a_0]\times[-b,b]$. So
$\hat\nu_0([-a_0,a_0]\times[-b,b])=\frac1m\hat\nu_0([-1,1]^2)$ and
$\hat\nu_0(\Omega)=(1-\frac1m)\hat\nu_0([-1,1]^2)>0$, the last because $q$,
the center of the square, lies in the support of $\nu_0$: the pieces
$Q_n(0)$ contain $q$, have mass $m^{-n}>0$, and shrink to $q$. We have proved Assumption~$\cG$.

\emph{(e) $\cG^{\rm UpBnd}$.} The only active block is $2$, with $Y_2$ the
unstable line. Since $\hat\nu_{\xi t}(\Omega_t)\le1$, the formula in (d) gives
$g_2([0,\xi])\le\frac{\eta m}{2\pi}\xi$, and likewise $g_2([-\xi,0])$, so
$g_2([-\xi,\xi])\le\frac{\eta m}{2\pi}\,\Leb([-\xi,\xi])$ for $\xi\le1/m$.

\emph{(f) Absolute continuity near $0$.} Label the backward branches by
sequences $\omega=(\omega_1,\omega_2,\dots)\in\{0,\dots,m-1\}^{\mathbb N}$,
where $\omega_k$ chooses the preimage at step $k$: with real lifts, the $k$-th angle along the branch is
$\vartheta_k(\theta)=(\theta+2\pi n_k)/m^k$, $n_k=\sum_{i\le k}\omega_im^{i-1}$,
so $|\vartheta_k(\theta)-\vartheta_k(\theta')|=|\theta-\theta'|/m^k$, and let $x_\omega(\theta)$ be the point of $X$ over
$\theta$ with this backward branch: the limit of $x_{\omega_1\cdots\omega_n}(\theta)$,
which exists because the depth-$n$ pieces are nested and shrink to points.
By (b), $\nu_\theta$ is the image of the uniform product measure $\mathbb P$ on such
sequences under $\omega\mapsto x_\omega(\theta)$, and $x_\omega(\theta)$ is
continuous in $(\theta,\omega)$. It is also Lipschitz in $\theta$, uniformly
in $\omega$, in the maximum norm. Write $\vartheta,\vartheta'$ for the first
angles $\vartheta_1(\theta),\vartheta_1(\theta')$ along $\omega$, so that
$|\vartheta-\vartheta'|=|\theta-\theta'|/m$. Each fiber map moves by at most
$2L|\vartheta-\vartheta'|$ when its angle changes, and contracts distances by
at least $a_0$. So the Lipschitz constants $C_n$ of the depth-$n$
approximations satisfy $C_n\le(2L+a_0C_{n-1})/m$ with $C_0=0$, and
$C_x:=2L/(m-a_0)$ bounds them all and their limit. In the rescaled
coordinates of (c) the map $y\mapsto(R,H)(x_\omega(\eta y))$ has the same
Lipschitz constant, since $\theta$ and $(r,h)$ are both divided by $\eta$.

{For a real number $R$ put $\tilde\sigma_R:=\min\bigl\{1,\ \max\{0,\ \ln(1/|R|)/\ln(1/a_0)\}\bigr\}$, so that $\tilde\sigma_R=1$ for $|R|\le a_0$ (also for $R=0$) and $\tilde\sigma_R=0$ for $|R|\ge1$; define $\tilde\sigma_H$ in the same way with $b$ in place of $a_0$, and let $\tilde\sigma:=\min\{\tilde\sigma_R,\tilde\sigma_H\}$. This function is defined on the whole $(R,H)$-plane. We need the whole plane, because most of the points $x_\omega(\eta y)$ lie outside the square $[-1,1]^2$. The function $\tilde\sigma$ has three properties. (1)~$0\le\tilde\sigma\le1$. (2)~On $\Omega$, $\tilde\sigma=\sigma$: there $|R|,|H|\le1$ and $\sigma<1$, so neither cut-off acts. (3)~It is Lipschitz in the maximum norm, with constant $C_\sigma:=\max\{1/(a_0\ln(1/a_0)),\,1/(b\ln(1/b))\}$: the function $\tilde\sigma_R$ is constant for $|R|\le a_0$ and for $|R|\ge1$, and in between its derivative has modulus $1/(|R|\ln(1/a_0))\le1/(a_0\ln(1/a_0))$; likewise $\tilde\sigma_H$. Put $\phi_\omega(y):=y\,m^{-\tilde\sigma(x_\omega(\eta y))}$, where $\tilde\sigma$ is evaluated at the rescaled coordinates $(R,H)$ of the point $x_\omega(\eta y)$; when that point lies in $\Omega$, $\phi_\omega(y)$ is its crossing coordinate.} Since $0\le\tilde\sigma\le1$ and $|m^{-s}-m^{-t}|\le(\ln m)|s-t|$
for $s,t\ge0$, for $-c_*\le y_1<y_2\le c_*$
\begin{align*}
\phi_\omega(y_2)-\phi_\omega(y_1)
&=(y_2-y_1)\,m^{-\tilde\sigma(y_2)}+y_1\bigl(m^{-\tilde\sigma(y_2)}-m^{-\tilde\sigma(y_1)}\bigr)\\
&\ge\Bigl(\frac1m-c_*(\ln m)\,C_\sigma C_x\Bigr)(y_2-y_1)
\ge\frac{y_2-y_1}{2m},
\end{align*}
where $\tilde\sigma(y)$ stands for $\tilde\sigma(x_\omega(\eta y))$ and
$c_*:=\min\{1,\,1/(2m\ln m\,C_\sigma C_x)\}$. So each $\phi_\omega$ is increasing
on $[-c_*,c_*]$ with an inverse of Lipschitz constant $2m$, and
$\Leb(\phi_\omega^{-1}(S)\cap[-c_*,c_*])\le2m\,\Leb(S)$ for every Borel set $S$.
Now let $S\subseteq[-c_*/m,c_*/m]$ be Borel. A point whose crossing coordinate
lies in $S$ has $|y|<c_*$, since $m^\sigma<m$. So, by (c) and Fubini,
\[
g_2(S)=\frac{\eta}{2\pi}\int\mathbb P(d\omega)\,
\Leb\bigl\{y\in[-c_*,c_*]:\ x_\omega(\eta y)\in\Omega,\ \phi_\omega(y)\in S\bigr\}
\le\frac{\eta}{2\pi}\cdot2m\,\Leb(S)=\frac{\eta m}{\pi}\,\Leb(S).
\]
So on $[-c_*/m,c_*/m]$ the transverse flux is absolutely continuous, with
density at most $\eta m/\pi$.
The proof is complete. \qquad$\square$

\smallskip\noindent The flux density $\Lambda$ has a plain meaning. It is
the base density $\eta/2\pi$ times the $\hat\nu_0$-mass of the layer
$\Omega$, each point weighted by $m^\sigma$: a point that crossed a time
$\sigma$ ago has had its unstable coordinate stretched by $m^\sigma$ since
then, so the crossing points are $m^\sigma$ times denser near $y=0$. The
proposition takes the $C^\infty$ version for the reason given after the
construction: the $C^1$ version is not $C^2$ at $q$.
\clearpage
\section{Uniformly hyperbolic attractors: the proofs}
\label{app:uh}

{The notation of Section~\ref{sec:uh_attractors} and of this appendix is its own: in particular $W$, $W_j$, $G$, $\Delta$, $\nu$, $\rho_c$, $m$, $M$, $L$, $\kappa$, $r$, $d$ and the levels $b_j$ are as defined there and here, not as in the other sections.

Let $d$ be the distance of a Riemannian metric on a neighborhood of $X$ that is adapted to $X$ (Ref.~\cite{bowen1975}, Lemma~3.1) (\emph{adapted} means that, for the norm of this metric, the constant $C$ in the two bounds above can be taken equal to $1$: $\|DF|E^{s}\|\le\vartheta$ and $\|DF^{-1}|E^{u}\|\le\vartheta$ on $X$ for some $\vartheta<1$). Near $X$ it is comparable to the Euclidean distance: the ratio $d(x,y)/|x-y|$ is bounded above and below. For $x\in X$ and small $r>0$ let
\[
W^{u}_{r}(x)=\{y:\ d(F^{-n}y,F^{-n}x)\le r\ \text{for all }n\ge0\},\qquad
W^{s}_{r}(x)=\{y:\ d(F^{n}y,F^{n}x)\le r\ \text{for all }n\ge0\}.
\]
By definition $F^{-1}W^{u}_{r}(x)\subset W^{u}_{r}(F^{-1}x)$, and $y\in W^{u}_{r}(x)$ if and only if
$x\in W^{u}_{r}(y)$. We use five standard facts. (The cited theorems are stated for diffeomorphisms of compact manifolds; their proofs concern only a neighborhood of $X$.)
\begin{enumerate}
\item[(H1)] \emph{SRB measure} (Ref.~\cite{young2002}, Thm.~1; Ref.~\cite{bowen1975}, Thms.~4.1, 4.12; the support is $X$ because $\mu$ is the equilibrium state of $-\log J^{u}$, see Ref.~\cite{ClimenhagaPesinZelerowicz2019}, Thm.~4.11). There is a unique invariant probability measure $\mu$ such
that for Lebesgue-almost every $x\in U$ the time averages of every continuous function along the orbit of $x$
converge to its $\mu$-integral. It is ergodic and its support is $X$.
\item[(H2)] \emph{Invariant manifolds and product structure} (Ref.~\cite{bowen1975}, Theorem~3.2 and the canonical coordinates of~3.3). For every sufficiently small $r>0$ and every
$x\in X$ the sets $W^{s}_{r}(x)$ and $W^{u}_{r}(x)$ are embedded $C^{2}$ disks through $x$, tangent at $x$ to
$E^{s}(x)$ and $E^{u}(x)$, depending continuously on $x$ in the $C^{1}$ topology, and $W^{u}_{r}(x)\subset X$
(if $y\in W^{u}_{r}(x)$, every $F^{-n}y$ is within distance $r$ of the point $F^{-n}x$ of $X$, hence in $U$ when $r$ is small; so $y=F^{n}(F^{-n}y)\in F^{n}(U)$ for every $n$, \ie, $y\in X$). Continuity in the $C^{1}$ topology means: for $x\in X$ near a point $x_0\in X$ there are $C^{1}$ embeddings $\iota_x$ of the closed unit ball of $\R^{K}$ onto $W^{u}_{r}(x)$ such that $\iota_x$ and its derivative converge uniformly to $\iota_{x_0}$ and its derivative as $x\to x_0$; likewise for $W^{s}_{r}$, with $N-K$ in place of $K$.
If $x,x'\in X$ are close enough, $W^{u}_{r}(x)$ intersects $W^{s}_{r}(x')$ in exactly one point; it lies
in $X$ and depends continuously on $(x,x')$. We fix $r$ so small that these statements hold for $r$ and for $2r$. If $y\in W^{u}_{r}(x)$ then $W^{u}_{r}(x)\subset W^{u}_{2r}(y)$, so $W^{u}_{r}(x)$ is tangent to $E^{u}(y)$ at each of its points $y$.
\item[(H3)] \emph{Densities along unstable manifolds.} Let $S\subset X$ be compact, let $Y$ be an open ball of some norm on $\R^{K}$, and let
$(c,y)\mapsto\phi_c(y)$ be a continuous injective map of $S\times\overline Y$ into $X$ such that each $\phi_c$ is a $C^{1}$ embedding of $\overline Y$ into $W^{u}_{r}(c)$ and $D\phi_c(y)$ is continuous in $(c,y)$.
The sets $V_c:=\phi_c(Y)$ are called \emph{plaques}; they are pairwise disjoint and their union is a Borel set. Then there
are a finite Borel measure $\nu$ on $S$, the \emph{transverse measure}, and a Borel function $\rho_c(x)$ with
$0<R_-\le\rho_c(x)\le R_+<\infty$, such that
\[
\mu(E)=\int_S\int_{V_c}1_E\,\rho_c\,dm_c\,d\nu(c)\qquad\text{for Borel }E\subset\textstyle\bigcup_cV_c ,
\]
where $m_c$ is the $K$-dimensional volume on $V_c$ for the Euclidean metric of $\R^{N}$ (the metric used for $J^{u}$). In words: on each plaque $\mu$ has a density with respect
to the volume of the plaque, bounded above and below, and $\nu$ says how much of $\mu$ lies on which plaques.
This decomposition follows from Ref.~\cite{young2002}, Thm.~1 and Def.~2.1 and Ref.~\cite{ledrappieryoung1985a}, Cor.~6.1.4; since we know no place where it is stated in this form, the short derivation is given after this list.
\item[(H4)] \emph{H\"older continuity} (Ref.~\cite{bowen1975}, Lemma~4.6). The function $\log J^{u}$ is H\"older continuous on $X$:
$|\log J^{u}(x)-\log J^{u}(x')|\le H|x-x'|^{\alpha}$ for some $H$ and $\alpha>0$.
\item[(H5)] \emph{Strong stable manifolds of a contracting fixed point} (a consequence of the Hadamard--Perron theorem, Ref.~\cite{katokhasselblatt}, Thm.~6.2.8). Let $G$ be a $C^{1}$ map
of a neighborhood of $0$ in $\R^{k}$ into $\R^{k}$ with $G(0)=0$, such that $\Lambda=DG(0)$ is invertible and all its
eigenvalues have modulus less than $1$. Let $0<\varrho<1$ be a number that is not the modulus of an
eigenvalue of $\Lambda$, and let $E^{<\varrho}$ be the sum of the generalized eigenspaces of the eigenvalues of modulus less
than $\varrho$. Then there is a compact neighborhood $W'$ of $0$ with $G(W')\subset W'$ such that
\[
\{z\in W':\ \sup_{n\ge0}\varrho^{-n}|G^{n}z|<\infty\}
\]
is a closed $C^{1}$ embedded disk through $0$, the graph of a $C^{1}$ map over the part of $E^{<\varrho}$ in $W'$, tangent to $E^{<\varrho}$ at $0$ (it is $\{0\}$ if $E^{<\varrho}=\{0\}$).
\end{enumerate}

\noindent\emph{Derivation of (H3).} In this paragraph $C$ and $\vartheta<1$ are constants, not necessarily those above; and distances, balls and diameters \emph{along} an unstable manifold are measured inside that manifold. The unstable manifold of $x\in X$ is $W^{u}(x):=\bigcup_{n\ge0}F^{n}W^{u}_{r}(F^{-n}x)$. For $y\in W^{u}(x)$ put
\[
\Theta(x,y):=\prod_{i\ge1}\frac{J^{u}(F^{-i}x)}{J^{u}(F^{-i}y)} .
\]
If $F^{-n}y\in W^{u}_{r}(F^{-n}x)$ then $|F^{-i}y-F^{-i}x|\le Cr\vartheta^{i-n}$ for $i\ge n$ (Ref.~\cite{bowen1975}, Theorem~3.2), so the product converges by (H4). For $x$, $y$, $c$ on one unstable manifold, $\Theta(x,y)=\Theta(x,c)\,\Theta(c,y)$; and
$e^{-\varsigma_1}\le\Theta(c,y)\le e^{\varsigma_1}$ for $y\in W^{u}_{r}(c)$, with $\varsigma_1=H\sum_{i\ge1}(Cr\vartheta^{i})^{\alpha}$.

\emph{Terms used.} A partition $\mathcal P$ of $X$ into Borel sets (a set of $\mu$-measure zero may be left out) is \emph{measurable} if there are countably many Borel sets $A_1,A_2,\dots$, each a union of elements of $\mathcal P$, such that two points lie in the same element exactly when they lie in the same sets $A_i$. For such a partition $\mu$ has \emph{conditional measures}: probability measures $\mu_x$, defined for almost every $x$, with $\mu_x$ carried by the element $\mathcal P(x)$ and $\mu_x=\mu_{x'}$ when $\mathcal P(x)=\mathcal P(x')$, such that $x\mapsto\mu_x(E)$ is measurable and $\mu(E)=\int\mu_x(E)\,d\mu(x)$ for every Borel set $E$. They are unique up to a set of measure zero (Rokhlin's theorem~\cite{rokhlin1949}). The partition is \emph{subordinate to the unstable manifolds} if for almost every $x$ the element $\mathcal P(x)$ lies in $W^{u}(x)$ and contains a neighborhood of $x$ in $W^{u}(x)$. \emph{Pesin's entropy formula} says that the entropy of $\mu$ equals $\int\log J^{u}\,d\mu$; we use it only as the hypothesis of the theorem quoted in~(1).

(1) Let $\mathcal P$ be the measurable partition subordinate to the unstable manifolds constructed in Ref.~\cite{ledrappieryoung1985a}, Lemma~3.1.1; we write $\mathcal P(x)$ for its element through $x$. It is \emph{increasing}: every element of $F\mathcal P$ is a union of elements of $\mathcal P$. The measure $\mu$ is ergodic by (H1) and satisfies Pesin's entropy formula (Ref.~\cite{young2002}, Thm.~1), so by Ref.~\cite{ledrappieryoung1985a}, Cor.~6.1.4, its conditional measures on the elements of $\mathcal P$ have densities $\rho$ with respect to the volume of the unstable manifold, with $\rho(y)/\rho(x)=\Theta(x,y)$.

(2) The conditional measures of $\mu$ on the elements of $F^{n}\mathcal P$ are the images under $F^{n}$ of those on $\mathcal P$: the images satisfy the defining formula for $F^{n}\mathcal P$, because $\mu(E)=\mu(F^{-n}E)$, and conditional measures are unique. If a measure on $\mathcal P(F^{-n}x)$ has the density $\rho$ with respect to the volume, its image under $F^{n}$ has at $y$ the density $\rho(F^{-n}y)\big/\prod_{k=1}^{n}J^{u}(F^{-k}y)$, because along the unstable manifold $F^{n}$ multiplies the volume at $F^{-n}y$ by $\prod_{k=1}^{n}J^{u}(F^{-k}y)$ (chain rule; the tangent spaces are the spaces $E^{u}$). So the ratio of the new densities at $y$ and at $x$ is $\Theta(F^{-n}x,F^{-n}y)\prod_{k=1}^{n}J^{u}(F^{-k}x)/J^{u}(F^{-k}y)=\Theta(x,y)$: the densities on the elements of $F^{n}\mathcal P$ have the same ratios.

(3) For almost every $x$ the element $\mathcal P(x)$ contains the ball of some radius $t(x)>0$ about $x$ along its unstable manifold; this property is what \emph{subordinate} means. Choose $t_0>0$ such that $\{t\ge t_0\}$ has positive measure (these sets are measurable for the completion of $\mu$: they are projections of Borel sets, so they are analytic, and analytic sets are universally measurable~\cite{kechris1995}). By the ergodic theorem for $F^{-1}$, which has the same invariant sets as $F$, for almost every $x$ there are infinitely many $n\ge0$ with $t(F^{-n}x)\ge t_0$. Since $F^{-n}$ contracts distances along unstable manifolds by at least the factor $C\vartheta^{n}$, for such $n$ the element of $F^{n}\mathcal P$ through $x$ contains the ball of radius $C^{-1}\vartheta^{-n}t_0$ about $x$ along its unstable manifold. Every plaque lies in a disk $W^{u}_{r}(c)$, so the diameters of the plaques along their unstable manifolds are bounded by one constant. Hence, for almost every $x$ in the union $\mathcal V$ of the plaques, the plaque of $x$ lies in one element of $F^{n}\mathcal P$ for some $n$.

(4) Let $\mathcal V_n$ be the union of the plaques that lie in one element of $F^{n}\mathcal P$. The plaques are pairwise disjoint and open in their unstable manifolds, and an unstable manifold is a countable union of compact disks; so an element of $F^{n}\mathcal P$ contains at most countably many plaques. Therefore on $\mathcal V_n$ the conditional measure of $\mu$ on a plaque is the normalized restriction of the conditional measure on the element of $F^{n}\mathcal P$ that contains it. In detail: for $x\in\mathcal V_n$ write $\mu_x$ for the conditional measure on the element of $F^{n}\mathcal P$ through $x$, and $V(x)$ for the plaque through $x$. Then $\mu_x(V(x))>0$, because $\mu_x$ has a positive density and $V(x)$ is a nonempty open subset of the unstable manifold. For a Borel set $B$ put $g_B(x):=\mu_x(B\cap V(x))/\mu_x(V(x))$; it has the same value at all points of one plaque. The part of $\mathcal V_n$ in one element of $F^{n}\mathcal P$ is a countable disjoint union of plaques $V$, so for $x$ in that element $\int_{\mathcal V_n}g_B\,d\mu_x=\sum_{V}\mu_x(V)\,\mu_x(B\cap V)/\mu_x(V)=\mu_x(B\cap\mathcal V_n)$, and integrating over $x$ gives $\int_{\mathcal V_n}g_B\,d\mu=\mu(B\cap\mathcal V_n)$. The same holds with any measurable union of plaques of $\mathcal V_n$ in the place of $\mathcal V_n$. By the uniqueness of conditional measures, $B\mapsto g_B(x)$ is the conditional measure of $\mu$ restricted to $\mathcal V_n$ on the plaque of $x$. Its density with respect to the volume of the plaque is proportional to $\Theta(x,\cdot)$, hence to $\Theta(c,\cdot)$, since $\Theta(x,y)=\Theta(x,c)\,\Theta(c,y)$. Because $\mathcal P$ is increasing, $\mathcal V_n\subset\mathcal V_{n+1}$, and by (3) the sets $\mathcal V_n$ increase to $\mathcal V$ up to a set of measure zero.

(5) Let $\pi(x)$ be the $c$ with $x\in V_c$. The map $\pi:\mathcal V\to S$ is Borel: it is the first component of the inverse of the continuous injective map $(c,y)\mapsto\phi_c(y)$ on $S\times Y$, which is a countable union of compact sets. Put $\rho_c:=\Theta(c,\cdot)$ on $V_c$ and $d\nu(c):=\bigl(\int_{V_c}\Theta(c,\cdot)\,dm_c\bigr)^{-1}d(\pi_*\mu|_{\mathcal V})(c)$. By (4), for almost every plaque the conditional measure of $\mu|_{\mathcal V}$ on $V_c$ has the density $\Theta(c,\cdot)\big/\int_{V_c}\Theta(c,\cdot)\,dm_c$ with respect to $m_c$. So, by the formula that defines conditional measures, $\mu(E)=\int_S\bigl(\int_{V_c}1_E\,\Theta(c,\cdot)\,dm_c\big/\int_{V_c}\Theta(c,\cdot)\,dm_c\bigr)\,d(\pi_*\mu|_{\mathcal V})(c)$ for Borel $E\subset\mathcal V$; this equality is the formula of (H3), with $R_\pm=e^{\pm\varsigma_1}$. The Jacobian of $\phi_c$ is continuous and positive on the compact set $S\times\overline Y$, so the volumes $m_c(V_c)$ are bounded below and $\nu$ is finite. \qed

\medskip\noindent{\bf\BF Rates.}
The stable manifold of $q$ is mapped into itself by $F$, and $F$ contracts it. Step~1 of the proof below
provides a compact neighborhood $W$ of $q$ in $W^{s}_{r}(q)$ with $F(W)\subset W$ and
$\bigcap_nF^{n}(W)=\{q\}$; we write $G=F|W$. For $1\le j\le L$ choose $\varrho_j$ with
$e^{b_j}<\varrho_j<e^{b_{j-1}}$ (and $e^{b_1}<\varrho_1<1$), and let
\[
W_j:=\{z\in W:\ \sup_{n\ge0}\varrho_j^{-n}|F^{n}z-q|<\infty\},\qquad W_{L+1}:=\{q\}.
\]
The sets $W_j$ consist of the points of $W$ that approach $q$ at the exponential rate $b_j$ or faster. Whether the supremum is finite does not
change when finitely many terms are dropped, so $z\in W_j$ if and only if $F(z)\in W_j$. By (H5), applied with $\varrho=\varrho_j$ to $G$ written in the coordinate $z$ of Step~1 (in which $W$ is the ball $\{|z|_s\le\delta\}$ of $\R^{N-K}$ and $q=0$), there is a
neighborhood $W'_j$ of $q$ in $W$, with $F(W'_j)\subset W'_j$, in which the points of $W_j$ form a closed $C^{1}$ disk $D_j$
through $q$, tangent to the sum of the generalized eigenspaces of the levels $b_j,\dots,b_L$; and $F^{n_0}(W)\subset W'_j$ for some $n_0$, because $|G^{n}z|_s\le\gamma^{n}\delta$ on $W$ (Step~1),
so $W_j=\{z\in W:F^{n_0}z\in D_j\}$. Thus near $q$ the set $W_j$ is the strong stable manifold $D_j$ of the level $b_j$.
Also $W_1=W$ (shown in the proof of Lemma~\ref{lem:uh-rates}(a)), and the sets are nested,
$W=W_1\supset W_2\supset\cdots\supset W_{L+1}=\{q\}$. (When $F$
can be linearized near $q$, $W_j$ is near $q$ the set $E_J$ used in Definition~\ref{defn:active_passive}, for the blocks $J$ of the level $b_j$.) In the definition of $W_j$ and in Lemma~\ref{lem:uh-rates} the norm may be the Euclidean norm of $\R^{N}$ or the norm $|\cdot|_s$ of the coordinate $z$: the coordinate map is bi-Lipschitz, so only the constants change. By the lemma, $W_j$ consists of $q$ and of the points of $W$ whose exponential rate is one of $b_j,\dots,b_L$; so $W_j$ does not depend on the choice of $\varrho_j$.

\begin{lem}[Rates]\label{lem:uh-rates}
Let $1\le j\le L$ and $\kappa>0$.
\begin{enumerate}[\rm(a)]
\item There is $C_a$ such that $|F^{n}z-q|\le C_a\,e^{n(b_j+\kappa)}$ for all $z\in W_j$ and $n\ge0$.
\item For every compact set $Q'\subset W\setminus W_{j+1}$ there is $c_b>0$ such that
$|F^{n}z-q|\ge c_b\,e^{n(b_j-\kappa)}$ for all $z\in Q'$ and $n\ge0$.
\end{enumerate}
Consequently every $z\in W_j\setminus W_{j+1}$ has $\lim_{n\to\infty}\frac1n\log|F^{n}z-q|=b_j$: its
\emph{exponential rate} is exactly $b_j$.
\end{lem}

\noindent\textbf{The rates that occur.} Let $\mathcal C:=X\cap W$. For $c\in\mathcal C\setminus\{q\}$ let
$\ell(c)$ be the index with $c\in W_{\ell(c)}\setminus W_{\ell(c)+1}$, so that the exponential rate of $c$ is $b_{\ell(c)}$.
Step~5 shows $\mathcal C\ne\{q\}$. Let
\[
m:=\min_{c\in\mathcal C\setminus\{q\}}\ell(c),\qquad M:=\max_{c\in\mathcal C\setminus\{q\}}\ell(c),\qquad
b_{\rm slow}:=b_m,\quad b_{\rm fast}:=b_M .
\]
Every point of $X$ whose forward orbit converges to $q$ enters $W$ (if $F^{n}x\to q$, then for some $n_1$ all the points $F^{n}x$, $n\ge n_1$, are within $d$-distance $r$ of $q$, so $F^{n_1}x\in W^{s}_{r}(q)$ by the definition of that set; and the later points $F^{n}x$ lie in $W$ once they are close enough to $q$, because $W$ is a neighborhood of $q$ in $W^{s}_{r}(q)$), and $\ell$ does not change along an orbit;
so $b_{\rm slow}$ and $b_{\rm fast}$ are the slowest and the fastest exponential rates at which points of $X$ approach $q$,
and they do not depend on the choice of $W$. In the terms of Definition~\ref{defn:active_passive}, the level $b_j$ is
active when $\ell(c)=j$ for some $c\in\mathcal C\setminus\{q\}$, \ie, when some point of $X$ other than $q$ converges to $q$ at exactly the exponential rate $b_j$.
So $b_{\rm slow}$ and $b_{\rm fast}$ are the weakest and the strongest active levels.

\medskip\noindent{\bf\BF Proofs of Theorem~\ref{thm:uh-one} and Corollary~\ref{cor:uh-per}.}
\begin{proof}[Proof of Theorem~\ref{thm:uh-one}]
If exactly one level $b$ is active, $\ell(c)$ takes one value on $\mathcal C\setminus\{q\}$, so $m=M$ and
$b_{\rm slow}=b_{\rm fast}=b$, and Lemma~\ref{lem:uh-bounds} gives $\PWD(q)=K+S_u/|b|$. By the generic ordering the active level is the weakest, so $b=\beta_{K+1}$, and $K+(\beta_1+\cdots+\beta_K)/|\beta_{K+1}|$ is the candidate $\Dim_{K+1}$. 
\end{proof}

{\begin{proof}[Proof of Corollary~\ref{cor:uh-per}]
Put $\tilde F:=F^{p}$, so that $\tilde F(q)=q$. We run the proof of Lemma~\ref{lem:uh-bounds} below for the map $\tilde F$, keeping the measure $\mu$, the set $X$, the metric $d$ and the local manifolds $W^{u}_{r}(x)$, $W^{s}_{r}(x)$ of $F$. That proof uses only the following, and each item holds for $\tilde F$.
(1) $\mu$ and $X$ are invariant under the map, and $\mu$ has support $X$: true for $\tilde F$ because it is true for $F$.
(2) (H2) and (H3): they concern the sets $W^{u}_{r}(x)$, $W^{s}_{r}(x)$ of $F$ and the measure $\mu$, which we keep; nothing in them has to be replaced.
(3) The inclusions $F(W^{s}_{r}(x))\subset W^{s}_{r}(F(x))$ and $F^{-1}(W^{u}_{r}(x))\subset W^{u}_{r}(F^{-1}(x))$, which hold by the definition of these sets. Applied $p$ times they give the same inclusions for $\tilde F$; in particular $\tilde F$ maps $W^{s}_{r}(q)$ into itself and $\tilde F^{-1}$ maps $W^{u}_{r}(q)$ into itself.
(4) The factor by which the map multiplies volume on the spaces $E^{u}$, and (H4). For $\tilde F$ the factor is $\tilde J^{u}(x)=\prod_{i=0}^{p-1}J^{u}(F^{i}x)$, by the chain rule. Its logarithm is H\"older continuous on $X$, because $\log J^{u}$ is and the maps $F^{i}$ are Lipschitz; and $\tilde J^{u}(q)=e^{\tilde S_u}$, where $\tilde S_u$ is the sum of the unstable exponents of $q$ for $\tilde F$.
(5) (H5), which concerns an arbitrary $C^{1}$ map with a contracting fixed point.
Transitivity of $\tilde F$ is not needed: transitivity enters only through (H1) and (H3), which are used for $F$.
\end{proof}}

\medskip\noindent{\bf\BF Proof of Lemma~\ref{lem:uh-bounds}. Step 1: coordinates.}
By (H2), $W^{u}_{r}(q)$ and $W^{s}_{r}(q)$ are $C^{2}$ disks through $q$ with tangent spaces $E^{u}(q)$ and
$E^{s}(q)$, which span $\R^{N}$. So there are $C^{2}$ coordinates $x=(y,z)\in\R^{K}\times\R^{N-K}$ on a
neighborhood $\mathcal N$ of $q$, with $q=(0,0)$, in which $W^{u}_{r}(q)\cap\mathcal N\subset\{z=0\}$ and
$W^{s}_{r}(q)\cap\mathcal N\subset\{y=0\}$. (If, in linear coordinates $(y,z)$ adapted to $E^{u}(q)\oplus E^{s}(q)$, the two disks are the graphs $z=g_u(y)$ and $y=g_s(z)$, take the new coordinates $(y-g_s(z),\,z-g_u(y))$.) $F$ maps $W^{s}_{r}(q)$ into itself and $F^{-1}$ maps $W^{u}_{r}(q)$ into itself, so near $q$
\[
F(y,0)=(f_u(y),0),\qquad F(0,z)=(0,G(z)),
\]
and $DF(q)$ is block diagonal: $Df_u(0)$ has the unstable eigenvalues and $DG(0)$ the stable ones. Choose norms
$|\cdot|_u$ on $\R^{K}$ and $|\cdot|_s$ on $\R^{N-K}$ with $\|Df_u(0)^{-1}\|_u<1$ and $\|DG(0)\|_s<1$ (such norms exist because all eigenvalues of these two matrices have modulus less than $1$; in general, if all eigenvalues of a matrix $A$ have modulus less than $\varrho_0$, then $|v|':=\sum_{n\ge0}\varrho_0^{-n}|A^{n}v|$ is a norm with $|Av|'\le\varrho_0|v|'$, and the series converges because $\|A^{n}\|\le C\varrho_1^{n}$ for some $\varrho_1<\varrho_0$), and put
$|x|:=\max(|y|_u,|z|_s)$ and
\[
B(\eps):=\{x\in\mathcal N:\ |y|_u\le\eps,\ |z|_s\le\eps\}.
\]
From here on $|x|$ denotes this norm of the coordinates of $x$, not the Euclidean norm; the two are comparable near $q$. A point $c=(0,z)$ of $\{y=0\}$ is identified with its coordinate $z$, so that $|c|=|z|_s$. 
The coordinate map is bi-Lipschitz, so $d^{\pm}(q)$ may be computed with the boxes $B(\eps)$. Fix
$\gamma<1$ and $\delta_0>0$ such that $|G(z)|_s\le\gamma|z|_s$ for $|z|_s\le\delta_0$, and such that $\{(0,z):|z|_s\le\delta_0\}$ lies in $\mathcal N$ and in $W^{s}_{r}(q)$. For $0<\delta\le\delta_0$
let
\[
W=W(\delta):=\{(0,z):|z|_s\le\delta\},\qquad \mathcal C=\mathcal C_\delta:=X\cap W,\qquad
\mathcal C_s:=\{c\in\mathcal C:|c|\le s\}.
\]
Then $G(W)\subset W$, $|G^{n}z|_s\le\gamma^{n}\delta$ on $W$, and $\bigcap_nG^{n}(W)=\{q\}$. Since $F(X)=X$ and
$G$ is injective, $G(\mathcal C)=\mathcal C\cap G(W)$. The number $\delta$ is fixed in Step~2.

\medskip\noindent{\bf\BF Step 2: plaques.}
For $c\in\mathcal C$ we have $W^{s}_{r}(q)\subset W^{s}_{2r}(c)$, by the triangle inequality, as in the last sentence of (H2); so $W^{s}_{r}(q)$, which near $q$ is $\{y=0\}$, is tangent to $E^{s}(c)$ at $c$. Hence $E^{s}(c)$ is the tangent space of $\{y=0\}$, and $W^{u}_{r}(c)$, which is tangent to $E^{u}(c)$, is transverse to $\{y=0\}$. In the coordinates, $W^{u}_{r}(q)$ contains
$\{z=0,\ |y|_u\le2\eta_0\}$ for some $\eta_0>0$. Let $\mathcal N_1:=\{|y|_u\le\eta_0,\ |z|_s\le\zeta_0\}$, for some $\zeta_0>0$, be a box inside $\mathcal N$.
The rest of $W^{u}_{r}(q)$, outside $\{z=0,|y|_u<2\eta_0\}$, is compact and disjoint from $\mathcal N_1$, so it is at a positive distance from $\mathcal N_1$.
Hence, by (H2) (continuity of $W^{u}_{r}(x)$ in $x$, in the $C^{1}$ topology), for $x\in X$ near $q$ the set $W^{u}_{r}(x)\cap\mathcal N_1$ is a single graph over $\{|y|_u\le\eta_0\}$, of slope at most $\frac12$. In detail, with the embeddings $\iota_x$ of (H2) and the projection $\pi_y(y,z):=y$: the map $\pi_y\circ\iota_q$ is a $C^{1}$ diffeomorphism of the set $\iota_q^{-1}(\{z=0,\ |y|_u\le2\eta_0\})$ onto $\{|y|_u\le2\eta_0\}$, and the $z$-coordinate of $\iota_q$ vanishes on that set. For $x$ near $q$ the maps $\iota_x$ are $C^{1}$-close to $\iota_q$; so, by the inverse function theorem with bounds that are uniform in $x$, $\pi_y\circ\iota_x$ is a diffeomorphism of a slightly smaller set onto a set that contains $\{|y|_u\le\eta_0\}$, and the image of that set under $\iota_x$ is a graph $z=\psi(y)$ with $|\psi|_s$ and $\|D\psi\|$ small. The image under $\iota_x$ of the rest of the ball is close to the rest of $W^{u}_{r}(q)$, hence outside $\mathcal N_1$.
So there are $\delta\le\delta_0$ and $\eta\le\eta_0$ such that for every $c\in\mathcal C=\mathcal C_\delta$ the
set
\[
V_c:=W^{u}_{r}(c)\cap\{x\in\mathcal N_1:|y|_u<\eta\}
\]
is a graph $\{(y,\psi_c(y)):|y|_u<\eta\}$, with $\psi_c(0)=c$, with $(c,y)\mapsto(\psi_c(y),D\psi_c(y))$
continuous, and with
\begin{equation}\label{eq:uh-slope}
\|D\psi_c(y)\|\le\tfrac12\qquad(c\in\mathcal C,\ |y|_u<\eta),
\end{equation}
the norm being the operator norm from $|\cdot|_u$ to $|\cdot|_s$. (For $c=q$, $\psi_q\equiv0$; the bound
follows for $c$ near $q$ by continuity.) We also take $\delta$ and $\eta$ so small that $F^{-1}$ maps $\{|y|_u\le\eta,\ |z|_s\le\delta+\eta/2\}$ into $\mathcal N_1$, and that the properties (P1)--(P3)
below hold.
\begin{enumerate}
\item[(P1)] \emph{Distinct plaques are disjoint, and the plaques cover $X$ near $q$.} If $x\in V_c\cap V_{c'}$
then $c$ and $c'$ both lie in $W^{u}_{r}(x)\cap W^{s}_{r}(q)$, so $c'\in W^{u}_{2r}(c)\cap W^{s}_{2r}(c)$, which is $\{c\}$ by (H2) with $2r$ in place of $r$; so $c=c'$. And there is $\eps_0>0$ such that every $x\in X\cap B(\eps_0)$ lies on a
plaque: by (H2) $W^{u}_{r}(x)$ intersects $W^{s}_{r}(q)$ in a point $c\in X$, which is near $q$ because the intersection point depends continuously on $x$ and equals $q$ for $x=q$; so
$c\in\mathcal C$; then $x\in W^{u}_{r}(c)$ and $|y(x)|_u<\eta$, so $x\in V_c$.
\item[(P2)] \emph{Backward invariance.} For $c\in\mathcal C$, $F^{-1}(V_{G(c)})\subset V_c$, and
$|y(F^{-1}x)|_u\le\gamma'|y(x)|_u$ for $x\in V_{G(c)}$, with a constant $\gamma'<1$. Indeed
$F^{-1}V_{G(c)}\subset F^{-1}W^{u}_{r}(G(c))\subset W^{u}_{r}(c)$. By~\eqref{eq:uh-slope}, $V_{G(c)}$ lies in $\{|y|_u\le\eta,\ |z|_s\le\delta+\eta/2\}$, so $F^{-1}V_{G(c)}$ lies in $\mathcal N_1$, where the coordinates are defined. The $y$-coordinate of $F^{-1}(y,\psi_{G(c)}(y))$
is a $C^{1}$ function $\chi(y)$ with $\chi(0)=0$, because $F^{-1}(G(c))=c$ has $y=0$. Its derivative at a point is
$\partial_y(\pi_yF^{-1})+\partial_z(\pi_yF^{-1})\,D\psi_{G(c)}$, and at $(y,z)=(0,0)$ the two partial
derivatives are $Df_u(0)^{-1}$ and $0$. By continuity and~\eqref{eq:uh-slope}, $\|D\chi\|_u\le\gamma'<1$ when $\delta$
and $\eta$ are small. So $|\chi(y)|_u\le\gamma'|y|_u<\eta$, and $F^{-1}V_{G(c)}\subset W^{u}_{r}(c)\cap\{x\in\mathcal N_1:|y|_u<\eta\}=V_c$.
\item[(P3)] \emph{Bounds.} Write $dm_c=J_c(y)\,dy$ on $V_c$, where $dy$ is Lebesgue measure on $\R^{K}$ and $J_c(y)$ is the factor by which the map $y\mapsto(y,\psi_c(y))$, followed by the passage from the coordinates $(y,z)$ back to the original Euclidean coordinates of $\R^{N}$, multiplies $K$-dimensional volume: $J_c(y)=\sqrt{\det(A^{\mathsf T}A)}$, where $A$ is the $N\times K$ matrix of the derivative of that composed map at $y$, of rank $K$. We also write $\rho_c(y)$ for $\rho_c(y,\psi_c(y))$. Then
$0<R_-\le\rho_c(y)\le R_+$ by (H3), and $J_c(y)$ is continuous and positive on $\mathcal C\times\{|y|_u\le\eta\}$ (after decreasing
$\eta$ slightly), so $0<j_-\le J_c(y)\le j_+$ for some constants.
\end{enumerate}
After decreasing $\eta$ slightly, the $\psi_c$ are defined for $|y|_u\le\eta$ with the same properties, and the closed plaques are pairwise disjoint by the argument of (P1). So (H3) applies with $S=\mathcal C$, $Y=\{|y|_u<\eta\}$ and $\phi_c(y)=(y,\psi_c(y))$: there is a finite Borel measure $\nu$ on $\mathcal C$ with
\begin{equation}\label{eq:uh-mu}
\mu(E)=\int_{\mathcal C}\int_{|y|_u<\eta}1_E(y,\psi_c(y))\,\rho_c(y)\,J_c(y)\,dy\,d\nu(c)
\end{equation}
for Borel sets $E$ in the union of the plaques. For a Borel set $A\subset\mathcal C$ write
$V(A):=\bigcup_{c\in A}V_c$; it is the image of $A\times\{|y|_u<\eta\}$ under the continuous injective map
$(c,y)\mapsto(y,\psi_c(y))$, hence a Borel set (after decreasing $\eta$ slightly, the map is continuous and one-to-one on the compact set $\mathcal C\times\{|y|_u\le\eta\}$, hence a homeomorphism onto its image, which is compact; a homeomorphism carries Borel sets to Borel sets).

\medskip\noindent{\bf\BF Step 3: the measure of a small box.}
Let $\omega\,\eps^{K}$ be the volume of $\{|y|_u\le\eps\}$. For $0<\eps\le\eps_1:=\min(\eps_0,\eta/2,\delta/2)$,
\begin{equation}\label{eq:uh-box}
R_-j_-\,\omega\,\eps^{K}\,\nu(\mathcal C_{\eps/2})\ \le\ \mu(B(\eps))\ \le\ R_+j_+\,\omega\,\eps^{K}\,\nu(\mathcal C_{3\eps/2}).
\end{equation}
\emph{Proof.} If $c\in\mathcal C_{\eps/2}$ and $|y|_u\le\eps$, then by~\eqref{eq:uh-slope}
$|\psi_c(y)|_s\le|c|+\frac12|y|_u\le\eps$, so $(y,\psi_c(y))\in B(\eps)$; with~\eqref{eq:uh-mu} and (P3) we get the lower bound. Conversely let $x=(y,\psi_c(y))\in X\cap B(\eps)$, on the plaque $V_c$ given by (P1). Then
$|c|=|\psi_c(0)|_s\le|\psi_c(y)|_s+\frac12|y|_u\le\frac32\eps$. So
$X\cap B(\eps)\subset\{(y,\psi_c(y)):c\in\mathcal C_{3\eps/2},\ |y|_u\le\eps\}$, and since $\mu(B(\eps))=\mu(X\cap B(\eps))$
the upper bound follows from~\eqref{eq:uh-mu} and (P3). \qed

\smallskip
So $\mu(B(\eps))$ is $\eps^{K}$ times the $\nu$-measure of the part of $X$ on the stable manifold within about
$\eps$ of $q$. The factor $\eps^{K}$ comes from the density of $\mu$ along the unstable manifolds.

\medskip\noindent{\bf\BF Step 4: $F$ multiplies the transverse measure by $e^{-S_u}$, up to bounded factors.}
\begin{lem}\label{lem:uh-scale}
There is $C_\nu\ge1$ such that for every Borel set $A\subset\mathcal C$ and every $n\ge0$,
\[
C_\nu^{-1}e^{-nS_u}\,\nu(A)\ \le\ \nu(G^{n}A)\ \le\ C_\nu\,e^{-nS_u}\,\nu(A).
\]
\end{lem}

\begin{proof}
$G^{n}$ is a continuous one-to-one map of the compact set $\mathcal C$ into itself, hence a homeomorphism onto its compact image; so $G^{n}A$ is a Borel subset of $\mathcal C$. By~\eqref{eq:uh-mu} and (P3), for every Borel $A'\subset\mathcal C$,
\begin{equation}\label{eq:uh-UA}
R_-j_-\,\omega\eta^{K}\,\nu(A')\ \le\ \mu(V(A'))\ \le\ R_+j_+\,\omega\eta^{K}\,\nu(A').
\end{equation}
By (P2) applied $n$ times, $F^{-n}V_{G^{n}c}\subset V_c$ for $c\in\mathcal C$. Hence
$F^{-n}V(G^{n}A)=\bigcup_{c\in A}F^{-n}V_{G^{n}c}$ is a Borel subset of $V(A)$ whose intersection with the
plaque $V_c$ is $F^{-n}V_{G^{n}c}$ if $c\in A$ and empty otherwise (the plaques are disjoint). Since $\mu$ is
invariant, by~\eqref{eq:uh-mu},
\[
\mu(V(G^{n}A))=\mu\bigl(F^{-n}V(G^{n}A)\bigr)=\int_A\Bigl(\int_{F^{-n}V_{G^{n}c}}\rho_c\,dm_c\Bigr)d\nu(c),
\]
and the inner integral lies between $R_-$ and $R_+$ times $m_c(F^{-n}V_{G^{n}c})$. The map $F^{n}$ carries
$F^{-n}V_{G^{n}c}$ diffeomorphically onto $V_{G^{n}c}$, inside unstable manifolds, whose tangent spaces are the spaces $E^{u}$ (see (H2)); and $m_c$ and $J^{u}$ are defined with the same Euclidean volume. The derivative of $F^{n}$ at $F^{-n}x$ is $DF(F^{-1}x)\cdots DF(F^{-n}x)$, and each factor maps a space $E^{u}$ onto the next one; so $F^{n}$ multiplies $K$-dimensional volume along the unstable manifold at $F^{-n}x$ by $\prod_{k=1}^{n}J^{u}(F^{-k}x)$, and $F^{-n}$ multiplies it at $x$ by the inverse of that number. So by the change of
variables formula
\[
m_c\bigl(F^{-n}V_{G^{n}c}\bigr)=\int_{V_{G^{n}c}}\ \prod_{k=1}^{n}J^{u}(F^{-k}x)^{-1}\,dm_{G^{n}c}(x).
\]
\emph{Bounded distortion.} Let $x\in V_{G^{n}c}$ and $1\le k\le n$. By (P2), $F^{-k}x$ lies on $V_{G^{n-k}c}$
and $|y(F^{-k}x)|_u\le\gamma'^{k}\eta$; by~\eqref{eq:uh-slope} its $z$-coordinate differs from $G^{n-k}c$ by at most
$\frac12\gamma'^{k}\eta$; and $|G^{n-k}c|_s\le\gamma^{n-k}\delta$. So $|F^{-k}x|\le\gamma'^{k}\eta+\gamma^{n-k}\delta$
in the coordinates. By (H4), and because the coordinate map is bi-Lipschitz, there are $H'$ and $\alpha>0$ with
$|\log J^{u}(x')-S_u|\le H'|x'|^{\alpha}$ for $x'\in X$ near $q$ (recall $\log J^{u}(q)=S_u$). Therefore
\[
\Bigl|\sum_{k=1}^{n}\log J^{u}(F^{-k}x)-nS_u\Bigr|\le H'\sum_{k=1}^{n}\bigl(\gamma'^{k\alpha}\eta^{\alpha}+\gamma^{(n-k)\alpha}\delta^{\alpha}\bigr)
\le \varsigma_0:=H'\Bigl(\frac{\eta^{\alpha}}{1-\gamma'^{\alpha}}+\frac{\delta^{\alpha}}{1-\gamma^{\alpha}}\Bigr),
\]
using $(s+t)^{\alpha}\le s^{\alpha}+t^{\alpha}$ (we may take $\alpha\le1$). So the product in the integral lies between
$e^{-\varsigma_0}e^{-nS_u}$ and $e^{\varsigma_0}e^{-nS_u}$, and $m_{G^{n}c}(V_{G^{n}c})$ lies between $j_-\omega\eta^{K}$ and
$j_+\omega\eta^{K}$. Altogether $\mu(V(G^{n}A))$ lies between $R_-e^{-\varsigma_0}j_-\omega\eta^{K}\,e^{-nS_u}\nu(A)$ and
$R_+e^{\varsigma_0}j_+\omega\eta^{K}\,e^{-nS_u}\nu(A)$. Combining these bounds with~\eqref{eq:uh-UA} for $A'=G^{n}A$ gives the lemma
with $C_\nu=e^{\varsigma_0}R_+j_+/(R_-j_-)$.
\end{proof}

This generalizes the rule for the solenoids, where each further step along the branch of $q$ costs a fixed factor: here the
factor is $e^{-S_u}=1/J^{u}(q)$, exact only up to the bounded factor $C_\nu$.

\medskip\noindent{\bf\BF Step 5: the fundamental domain.}
Let $\Delta:=W\setminus G(W)$. Since $\bigcap_nG^{n}(W)=\{q\}$ and $G$ is injective, every point of
$W\setminus\{q\}$ lies in $G^{n}(\Delta)$ for exactly one $n\ge0$; and since $G(\mathcal C)=\mathcal C\cap G(W)$,
\begin{equation}\label{eq:uh-decomp}
\mathcal C\setminus\{q\}=\bigsqcup_{n\ge0}G^{n}(\mathcal C\cap\Delta).
\end{equation}
The set $\mathcal C\cap\Delta$ plays the part of the solenoid's other rectangles. Three facts:
\begin{enumerate}[(i)]
\item $\nu(\mathcal C)>0$. By (P1), $X\cap B(\eps_0)\subset V(\mathcal C)$, and $\mu(B(\eps_0))>0$ because
$q\in X=\operatorname{supp}\mu$; now use~\eqref{eq:uh-UA}.
\item $\nu(\{q\})=0$, and $\mathcal C\ne\{q\}$. Indeed $q\in G^{n}\mathcal C$ for all $n$, so by
Lemma~\ref{lem:uh-scale} $\nu(\{q\})\le C_\nu\,e^{-nS_u}\nu(\mathcal C)\to0$; and then $\mathcal C=\{q\}$ would
contradict (i).
\item $Q:=\mathcal C\cap\overline{\Delta}$ is compact and does not contain $q$. Indeed $DG(0)$ is invertible, so by the inverse function theorem $G$ maps a neighborhood of $q$ in $W$ onto a neighborhood of $q$ in $W$; thus $q$ is an interior point of $G(W)$. And $\overline\Delta$ does not intersect the interior of $G(W)$, because $\Delta$ does not intersect $G(W)$.
\end{enumerate}

\medskip\noindent{\bf\BF Step 6: conclusion.}
By the definition of $m$ and $M$: every point of $\mathcal C$ lies in $W_m$, and no point of
$\mathcal C\setminus\{q\}$ lies in $W_{M+1}$. Let $0<\kappa<|b_m|$.

\smallskip\noindent\emph{Upper bound for $d^{+}(q)$.} By Lemma~\ref{lem:uh-rates}(a) with $j=m$, used with the norm $|\cdot|_s$ (see the remark before the lemma), $|G^{n}c|\le C_a e^{n(b_m+\kappa)}$ for $c\in\mathcal C$. Given $\eps\le\min(\eps_1,2C_a)$, let $n$ be the least integer $\ge0$
with $C_ae^{n(b_m+\kappa)}\le\eps/2$. Then $G^{n}\mathcal C\subset\mathcal C_{\eps/2}$, so by~\eqref{eq:uh-box} and
Lemma~\ref{lem:uh-scale}
\[
\mu(B(\eps))\ \ge\ R_-j_-\omega\,\eps^{K}\,\nu(G^{n}\mathcal C)\ \ge\ R_-j_-\omega C_\nu^{-1}\nu(\mathcal C)\;\eps^{K}e^{-nS_u}.
\]
Since $n\le\log(2C_a/\eps)/|b_m+\kappa|+1$, we get $e^{-nS_u}\ge e^{-S_u}(\eps/2C_a)^{S_u/|b_m+\kappa|}$, hence $\mu(B(\eps))\ge c_*\,\eps^{K+S_u/|b_m+\kappa|}$ with $c_*:=R_-j_-\omega C_\nu^{-1}\nu(\mathcal C)\,e^{-S_u}(2C_a)^{-S_u/|b_m+\kappa|}$, which is positive by (i). Taking logarithms and dividing by $\log\eps<0$, which reverses the inequality, $\log\mu(B(\eps))/\log\eps\le K+S_u/|b_m+\kappa|+\log c_*/\log\eps$. Therefore
$d^{+}(q)\le K+S_u/|b_m+\kappa|$, and letting $\kappa\to0$, $d^{+}(q)\le K+S_u/|b_m|$.

\smallskip\noindent\emph{Lower bound for $d^{-}(q)$.} The compact set $Q$ of (iii) lies in
$W\setminus W_{M+1}$. By Lemma~\ref{lem:uh-rates}(b) with $j=M$, $|G^{n}c|\ge c_be^{n(b_M-\kappa)}$ for $c\in Q$ and
$n\ge0$. Given $\eps\le\eps_1$, let $n'$ be the least integer $\ge0$ with $c_be^{n'(b_M-\kappa)}\le\frac32\eps$.
Let $c'\in\mathcal C_{3\eps/2}$, $c'\ne q$. By~\eqref{eq:uh-decomp}, $c'=G^{n}c$ with $c\in\mathcal C\cap\Delta\subset Q$,
and $c_be^{n(b_M-\kappa)}\le|c'|\le\frac32\eps$, so $n\ge n'$ and $c'\in G^{n'}\mathcal C$. Thus
$\mathcal C_{3\eps/2}\subset\{q\}\cup G^{n'}\mathcal C$, and by~\eqref{eq:uh-box}, (ii) and Lemma~\ref{lem:uh-scale},
\[
\mu(B(\eps))\ \le\ R_+j_+\omega\,\eps^{K}\,\nu(G^{n'}\mathcal C)\ \le\ R_+j_+\omega C_\nu\,\nu(\mathcal C)\;\eps^{K}e^{-n'S_u}.
\]
Since $n'\ge\log(2c_b/3\eps)/|b_M-\kappa|$, we get $e^{-n'S_u}\le(3\eps/2c_b)^{S_u/|b_M-\kappa|}$, hence
$\mu(B(\eps))\le C\,\eps^{K+S_u/|b_M-\kappa|}$. Therefore $d^{-}(q)\ge K+S_u/|b_M-\kappa|$, and letting
$\kappa\to0$, $d^{-}(q)\ge K+S_u/|b_M|$. \qed

\medskip\noindent{\bf\BF Proof of Lemma~\ref{lem:uh-rates}.}
We work in $W$ with the coordinate $z$, so $q=0$, $G$ is a $C^{2}$ map with $G(0)=0$, and the matrix $\Lambda:=DG(0)$ has the
stable eigenvalues. All orbits in $W$ converge to $0$ uniformly: $|G^{n}z|_s\le\gamma^{n}\delta$. The statements do not depend on the norm, since all norms on $\R^{N-K}$ are equivalent and the coordinate $z$ is bi-Lipschitz. They become weaker as $\kappa$ grows, so it is enough to treat small $\kappa$; we assume $\kappa<|b_1|$ and $e^{b_1+\kappa}\le\varrho_1$ (possible because $e^{b_1}<\varrho_1$).

(a) For $j=1$: choose a norm on $\R^{N-K}$ with $\|\Lambda\|\le e^{b_1+\kappa/2}$ (possible because the
spectral radius of $\Lambda$ is $e^{b_1}$). Since $DG$ is continuous, $|G(z)|\le e^{b_1+\kappa}|z|$ in that norm for
$|z|\le r_1$, some $r_1>0$. Every orbit is in $\{|z|\le r_1\}$ after a fixed number $n_1$ of steps;
this fact gives (a), and, because $e^{b_1+\kappa}\le\varrho_1$, it shows that $\sup_n\varrho_1^{-n}|G^{n}z|<\infty$ for all $z$, \ie, $W_1=W$. For $j\ge2$: the disk $D_j$ defined before Lemma~\ref{lem:uh-rates} is a $C^{1}$ disk through $0$, tangent to the sum $E_{\ge j}$ of the
generalized eigenspaces of the levels $b_j,\dots,b_L$, with $G(D_j)\subset D_j$, and every orbit in $W_j$ is in $D_j$ after $n_0$ steps. Near $0$ the disk $D_j$ is a graph $\{\zeta+w_j(\zeta)\}$ over a neighborhood of $0$ in $E_{\ge j}$, where $w_j$ is a $C^{1}$ map into the sum $E_{<j}$ of the generalized eigenspaces of the levels $b_1,\dots,b_{j-1}$, with $w_j(0)=0$ and $Dw_j(0)=0$ (every $C^{1}$ disk through $0$ that is tangent to $E_{\ge j}$ at $0$ is such a graph near $0$); we use $\zeta$ as a chart of $D_j$. In this chart $G|D_j$ is the map $g(\zeta):=$ the $E_{\ge j}$-component of $G(\zeta+w_j(\zeta))$, and $Dg(0)=\Lambda|E_{\ge j}$, because $Dw_j(0)=0$ and both $E_{\ge j}$ and $E_{<j}$ are invariant under $\Lambda$; its spectral radius is $e^{b_j}$. As for $j=1$, in a suitable norm $|g(\zeta)|\le e^{b_j+\kappa}|\zeta|$ for $|\zeta|\le r_1$, and every orbit in $W_j$ is in the part of $D_j$ with $|\zeta|\le r_1$ after a fixed number of steps, because the orbits in $W$ converge to $0$ uniformly. The chart is bi-Lipschitz; this property gives (a).

(b) Let $E'$ be the sum of the generalized eigenspaces of the levels $b_1,\dots,b_j$ and $E''=E_{\ge j+1}$ the sum of the levels $b_{j+1},\dots,b_L$; both are invariant under $\Lambda$, and $\R^{N-K}=E'\oplus E''$. Write $z=(\xi,\zeta)$
accordingly. If $j=L$ then $E''=\{0\}$, $W_{L+1}=\{0\}$ and $\xi=z$. If $j<L$, near $0$ the set $W_{j+1}$ is the disk $D_{j+1}$, the
graph $\{\xi=w(\zeta)\}$ of a $C^{1}$ map $w$ with $w(0)=0$ and $Dw(0)=0$; replacing $\xi$ by $\xi-w(\zeta)$, a $C^{1}$ change
of coordinates with derivative the identity at $0$, we may assume $W_{j+1}=\{\xi=0\}$ near $0$. In these
coordinates $G$ is $C^{1}$, $DG(0)=\Lambda$ is block diagonal with blocks $\Lambda'=\Lambda|E'$ and $\Lambda''=\Lambda|E''$, and
$G(\{\xi=0\})\subset\{\xi=0\}$. Write $G(\xi,\zeta)=(\Xi(\xi,\zeta),Z(\xi,\zeta))$. Then $\Xi(0,\zeta)=0$, so
\[
\Xi(\xi,\zeta)=\mathcal M(\xi,\zeta)\,\xi,\qquad \mathcal M(\xi,\zeta):=\int_0^1\partial_\xi\Xi(t\xi,\zeta)\,dt,
\]
with $\mathcal M$ continuous and $\mathcal M(0,0)=\Lambda'$. All eigenvalues of $\Lambda'$ have modulus at least $e^{b_j}$,
so there is a norm on $E'$ with $|\Lambda'\xi|\ge e^{b_j-\kappa/2}|\xi|$ (apply the fact on norms recalled in Step~1 to $\Lambda'^{-1}$, whose eigenvalues have modulus at most $e^{-b_j}$: there is a norm with $|\Lambda'^{-1}\xi|\le e^{-b_j+\kappa/2}|\xi|$). By continuity there is $r_2>0$ with
\[
|\Xi(\xi,\zeta)|\ \ge\ e^{b_j-\kappa}\,|\xi|\qquad\text{whenever }|(\xi,\zeta)|\le r_2 .
\]
Let $n_2$ be such that $G^{n_2}(W)$ lies in $\{|(\xi,\zeta)|\le r_2\}$ and in the neighborhood in which $W_{j+1}=\{\xi=0\}$. Since $z\in W_{j+1}$ if and only if
$G(z)\in W_{j+1}$, the compact set $G^{n_2}(Q')$ does not intersect $\{\xi=0\}$, so the $\xi$-coordinate of
its points has norm at least some $\xi_0>0$. For $z\in Q'$ and $n\ge n_2$ the $\xi$-coordinate of $G^{n}z$ therefore
has norm at least $\xi_0e^{(n-n_2)(b_j-\kappa)}$, and $|G^{n}z|$ is at least a constant times that. For $n<n_2$,
$|G^{n}z|$ is bounded below on $Q'$ because $G^{n}(Q')$ is compact and does not contain $0$. This lower bound gives (b).

The last statement of the lemma follows from (a) and (b) with $Q'=\{z\}$, letting $\kappa\to0$. \qed}

\subsection{Example: the second tunable solenoid, with $\PWD(q)=100$}
\label{app:uh:example}

{In this example we use the notation of Section~\ref{sec:solenoid}: $r$ and $h$ are coordinates and $b$ is a contraction factor, so the two stable levels of the fixed point are $\ln a_0$ and $\ln b$. The map is the second tunable solenoid of Section~\ref{sec:solenoid100}. For the convenience of the reader, we repeat its definition here; the formulas are the same as in Eq.~\eqref{eq:solenoid100_map}. On the solid torus $T=\{(\theta,r,h):\ \theta\in\R/2\pi\mathbb Z,\ |r|\le1,\ |h|\le1\}$ let
\[
f(\theta,r,h)=(2\theta,\ a(\theta)r+c(\theta),\ bh+d(\theta)),\qquad b=\tfrac15 .
\]
Write $\theta=\pi(k+\tau)$ with $k\in\{0,1\}$ and $0\le\tau<1$. Let $\chi_\infty$ be the $C^\infty$ easing curve of Section~\ref{sec:solenoid}, which is $0$ for $x\le0$ and $1$ for $x\ge1$, and set $\chi_1:=\chi_\infty(\tau/0.3)$, $\chi_2:=\chi_\infty((\tau-0.35)/0.3)$, $\chi_3:=\chi_\infty((\tau-0.7)/0.3)$. Fix $\tfrac14\le a_0<1$, $r_q=-0.6$ and $c_q=(1-a_0)r_q$, and let
\begin{align*}
k=0:&\quad a=a_0-(a_0-\tfrac14)\chi_1,\quad c=c_q-(0.7+c_q)\chi_1+1.4\,\chi_3,\quad d=-0.55\,(1-2\chi_2),\\
k=1:&\quad a=\tfrac14+(a_0-\tfrac14)\chi_3,\quad c=0.7-(0.7-c_q)\chi_3,\quad d=0.55\,(1-2\chi_2).
\end{align*}
These formulas define the map drawn in Fig.~\ref{fig:solenoid100} and in the Letter~\cite{SY_letter}, with $a_0=2^{-1/99}$. We verify the hypotheses of Theorem~\ref{thm:uh-one}.

\emph{(i) $f$ is $C^\infty$.} The three steps act on disjoint intervals of $\tau$ and are flat at both ends, and the values of $(a,c,d)$ agree where the two half-circles join: $(\tfrac14,\,0.7,\,0.55)$ at $\theta=\pi$ and $(a_0,\,c_q,\,-0.55)$ at $\theta=0$. So $a$, $c$, $d$ are $C^\infty$ functions on the circle.

\emph{(ii) $f$ maps $T$ into its interior.} $|a r+c|\le a+|c|\le\max(0.95,\ 0.6+0.4a_0)<1$, and $|bh+d|\le0.75$. For the first bound: on each interval of $\tau$ on which one of the three steps acts, $a$ and $c$ are affine functions of that step, so $a+|c|$ is a convex function of it and is at most its larger value at the two ends; these values are $0.95$ and $0.6+0.4a_0$.

\emph{(iii) $f$ is one-to-one.} Two points with the same image have the same $\theta$, or angles $\theta$ and $\theta+\pi$. For the same $\theta$ the map of the cross-section is affine and invertible. The images of the cross-sections at $\theta$ and $\theta+\pi$ are disjoint: for $0.35\le\tau\le0.65$ they occupy $-0.95\le r\le-0.45$ and $0.45\le r\le0.95$, and for all other $\tau$ they occupy $-0.75\le h\le-0.35$ and $0.35\le h\le0.75$.

\emph{(iv) The attractor.} The formulas define $f$ on a neighborhood of $T$, where it is still one-to-one, since the two images in (iii) are $0.9$ apart in $r$ or $0.7$ apart in $h$. $Df$ is lower triangular with diagonal $(2,a(\theta),b)$, and $b<a(\theta)\le a_0$. By (ii) and (iii), $f$ satisfies condition (E) of Section~\ref{sec:solenoid}, with $m=2$. So, as shown in Appendix~\ref{app:sol:uh}, the directions of the cross-sections are contracted by at most $a_0$, and the cone $\{|v_r|,|v_h|\le\varkappa|v_\theta|\}$ is mapped into itself, with the $\theta$-component doubled, once $\varkappa\ge\sup(|a'|+|c'|+|d'|)/(2-a_0)$; the supremum is finite because $a$, $c$, $d$ are $C^{1}$ on the circle. In the definition of Section~\ref{sec:uh_attractors} take for $U$ the interior of $T$: by (ii), $f(\overline U)=f(T)\subset U$, and $\bigcap_nf^{n}(U)=\bigcap_nf^{n}(T)=X$ because $f^{n+1}(T)\subset f^{n}(U)\subset f^{n}(T)$. The bundle $E^{s}$ consists of the directions of the cross-sections, which $Df$ maps to themselves, and $E^{u}$ is the invariant line field inside the cones. So $X$ is a uniformly hyperbolic attractor with $K=1$, once transitivity is shown. The measure constructed in Appendix~\ref{app:sol:measure} projects to Lebesgue measure in $\theta$, is ergodic and has support $X$. So $f$ is transitive on $X$: by ergodicity almost every orbit enters every set of positive measure, and every open set that intersects $X$ has positive measure. That measure is physical (the paragraph ``Ergodic and physical'' of that proof), so it is the measure $\mu$ of (H1), which is unique.

\emph{(v) The fixed point.} $q=(0,\,r_q,\,-0.6875)$ is fixed, with the three exponents $\ln2>\ln a_0>\ln b$. Its local stable manifold is the cross-section $\theta=0$, and its strong stable manifold $W_2$ lies in the segment $\{\theta=0,\ r=r_q\}$. The part of $X$ in the cross-section $\theta=0$ lies in two rectangles: the image of the cross-section $\theta=\pi$, which occupies $0.45\le r\le0.95$ and so does not intersect that segment, and the image of the cross-section $\theta=0$. A point of $X$ in the latter with $r=r_q$ is the image of a point of $X$ in the cross-section $\theta=0$ with $r=r_q$, because $r\mapsto a_0r+c_q$ fixes $r_q$; repeating the argument, the point lies in the $n$-th image of the cross-section $\theta=0$ for every $n$, and these images shrink to $q$. So $X\cap W_2=\{q\}$: the level $\ln b$ is passive, $\ln a_0$ is the only active level, and by Theorem~\ref{thm:uh-one}
\[
\PWD(q)=\Dim_2=1+\frac{\ln2}{\ln(1/a_0)},
\]
which is $100$ for $a_0=2^{-1/99}$ and $20$ for $a_0=2^{-1/19}$. There is a second proof. The strong stable segment is at distance $1.05$ in $r$ from the other rectangle over $\theta=0$, so $f$ also satisfies condition (Gap) of Section~\ref{sec:solenoid}, and Proposition~\ref{prop:solenoid} gives $\PWD(q)=\Dim_2$ for this map without using (H1)--(H5).

\emph{(vi) The dimension of the attractor.} For $a_0=2^{-1/99}$ the Lyapunov exponents of the SRB measure are $\ln2$, the mean of $\ln a(\theta)$ over the circle, which is about $-1.153$, and $\ln b\approx-1.609$. So the Kaplan--Yorke dimension of the attractor is about $1+0.693/1.153\approx1.60$, while $\PWD(q)=100$.

A simulation for the same construction with $a_0=2^{-1/2}$ and $a_0=2^{-1/4}$, where the formula gives $3$ and $5$, computed $\mu(B(\eps,q))$ at $301$ values of $\eps$ evenly spaced in $\log\eps$ from $10^{-2}$ to $10^{-5}$ and gave the slopes $3.001$ and $5.000$. Fits over single decades of $\eps$ give $2.98$ to $3.01$ and $4.996$ to $5.003$, because $\mu(B(\eps,q))/\eps^{\PWD(q)}$ is not constant: it takes the same value at $\eps$ and $a_0\eps$, and over one such period it varies by about $\pm18\%$ and $\pm14\%$. Values of $\eps$ spaced by powers of $a_0$ would hide this variation and give the slopes $3$ and $5$ exactly.}

\section{Skew products: proof of Theorem~\ref{thm:affine}}
\label{app:skew}

{\begin{proof}
Use the notation of the proof of Proposition~\ref{prop:solenoid}: $L$ is a common Lipschitz constant of the functions $a_i$ and of the components of $c$ (for the distance $|\theta|$ on the circle), $\theta_k=\theta/m^k$, and $\kappa>0$ is such that
$\kappa\lambda_i^k\le\prod_{l=1}^k a_i(\theta_l)\le\kappa^{-1}\lambda_i^k$ for
$|\theta|\le\theta_0$ and all $i,k$ (shrink $\theta_0$ if necessary). Let
$G_0=\mathrm{id}$ and $G_k=F_{\theta_1}\circ\cdots\circ F_{\theta_k}$, and for
$t>0$ let
\[
\mathcal Q_k(t)=\{y:\ |y_i-y_{q,i}|<t\,\lambda_i^{-k},\ i=2,\dots,N\},
\]
a box about $y_q$ that is longest in the strongest directions.

\smallskip\noindent\emph{(i) Decomposition.} Iterating
$\nu_\theta=\frac1m(F_{\theta_1})_*\nu_{\theta_1}+(1-\frac1m)\rho_\theta$
along the branch of $q$,
\[
\nu_\theta(S)=\sum_{k\ge0}\Bigl(1-\frac1m\Bigr)m^{-k}\,
\rho_{\theta_k}\bigl(G_k^{-1}S\bigr)
\]
for every Borel $S$, since the remainder after $n$ steps has mass $m^{-n}$.

\smallskip\noindent\emph{(ii) The maps $G_k$.} As in the proof of
Proposition~\ref{prop:solenoid}, applied coordinate by coordinate,
$G_k(y)-y_q=\Delta_k(y-y_q)+e_k$ with $\Delta_k=\Delta(\theta_1)\cdots\Delta(\theta_k)$ diagonal,
$\kappa\lambda_i^k\le(\Delta_k)_{ii}\le\kappa^{-1}\lambda_i^k$, and
$|e_k|_\infty\le2L|\theta|/(m-1)$. Here $e_k=G_k(y_q)-y_q$: since
$F_{\theta_l}(y)-y_q=\Delta(\theta_l)(y-y_q)+(\Delta(\theta_l)-\Delta(0))y_q+c(\theta_l)-c(0)$
and $|y_{q,i}|\le1$, each step adds at most $2L|\theta_l|$ and the later steps
do not enlarge it, so $|e_k|_\infty\le2L\sum_l|\theta_l|\le2L|\theta|/(m-1)$.
The constant $\kappa$ exists because
$a_i(\theta_l)=\lambda_i\bigl(1+O(m^{-l})\bigr)$ and $\prod_l(1+O(m^{-l}))$
converges; the upper bound $\kappa^{-1}\lambda_i^k$ is needed because
$a_i\le\lambda_i$ is not assumed. Let $B^y_\eps=\{|y-y_q|_\infty<\eps\}$.
Then $G_k^{-1}B^y_\eps\subseteq \mathcal Q_k(C_1\eps)$ when $|\theta|<\eps$, with
$C_1=(1+2L/(m-1))/\kappa$; and $G_k^{-1}B^y_\eps\supseteq \mathcal Q_k(c_1\eps)$ when
$|\theta|\le c_0\eps$, with $c_0=\min\{1,(m-1)/(4L)\}$ and $c_1=\kappa/2$. Indeed, by the formula for $G_k$, for each $i$, $|y_i-y_{q,i}|\le\bigl(|G_k(y)_i-y_{q,i}|+|e_k|_\infty\bigr)/(\Delta_k)_{ii}$ and $|G_k(y)_i-y_{q,i}|\le(\Delta_k)_{ii}\,|y_i-y_{q,i}|+|e_k|_\infty$. If $|G_k(y)-y_q|_\infty<\eps$ and $|\theta|<\eps$, the first inequality gives $|y_i-y_{q,i}|<\bigl(\eps+2L\eps/(m-1)\bigr)/(\kappa\lambda_i^k)=C_1\eps\lambda_i^{-k}$. If $|y_i-y_{q,i}|<c_1\eps\lambda_i^{-k}$ for all $i$ and $|\theta|\le c_0\eps$, the second gives $|G_k(y)_i-y_{q,i}|<\kappa^{-1}\lambda_i^k\cdot\tfrac\kappa2\,\eps\lambda_i^{-k}+2Lc_0\eps/(m-1)\le\eps$.

{%
\smallskip\noindent\emph{(iii) One term.} Let $\ell_i=t\lambda_i^{-k}$ be the
half-sides of $\mathcal Q_k(t)$; they increase with $i$. Let $|\theta'|\le\theta_0$. The points of $\mathcal Q_k(t)$ lie over the box $\prod_{i<J^*}(y_{q,i}-\ell_i,\,y_{q,i}+\ell_i)$ of $\R^{J^*-2}$, whose volume is $\prod_{i<J^*}2\ell_i$. (For $J^*=2$ the products over $i<J^*$ are empty and equal $1$, and (a) and (c) hold with $C_A=c_A=1$.)
\begin{enumerate}[(a)]
\item $\rho_{\theta'}(\mathcal Q_k(t))\le C_A\prod_{i<J^*}2\ell_i$, by the upper bound in (A).
\item $\rho_{\theta'}(\mathcal Q_k(t))=0$ if $\ell_{J^*}<g$: every point of $\mathcal Q_k(t)$ has $|y_i-y_{q,i}|<\ell_i\le\ell_{J^*}<g$ for all $i\le J^*$, while by (P) every point of the support of $\rho_{\theta'}$ has $|y_i-y_{q,i}|\ge g$ for some $i\le J^*$. When $J^*=N$ the same holds with $g$ replaced by a number $g_0>0$ such that, for $|\theta'|\le\theta_0$, every image box over $\theta'$ other than the image box of the branch of $q$ is at distance at least $g_0$ from $y_q$ in the maximum norm. Such a $g_0$ exists after shrinking $\theta_0$: over $\theta'=0$ the image boxes are disjoint compact sets by (E), $y_q$ lies on the image box of the branch of $q$, and the image boxes move continuously with $\theta'$.
\item $\rho_{\theta'}(\mathcal Q_k(t))\ge c_A\prod_{i<J^*}2\ell_i$ if $\ell_i\ge2$ for all $i\ge J^*$ and $\ell_i\le r_A$ for all $i<J^*$. Indeed, $\mathcal Q_k(t)$ then contains every point of $[-1,1]^{N-1}$ that lies over the box, and the lower bound in (A) holds on the box.
\end{enumerate}

\smallskip\noindent\emph{(iv) (A) forces $\beta_1+\cdots+\beta_{J^*-1}>0$.} Let $s$ be this sum and $\alpha=\lambda_2\cdots\lambda_{J^*-1}$. Then $s=\ln(m\alpha)$, so we have to show that $m\alpha>1$. If $J^*=2$, then $\alpha=1$ and the claim is $m>1$, which is true. So let $J^*\ge3$, and suppose that $m\alpha\le1$. We derive a contradiction.

Put $\pi=\pi_{J^*}$ and $d=J^*-2$. Since $F_\theta$ is affine with a diagonal matrix, the $d$ coordinates that $\pi$ keeps are mapped by themselves: $\pi F_\theta=\bar F_\theta\pi$, where $\bar F_\theta$ is an affine map of $\R^{d}$ that multiplies volumes by $a_2(\theta)\cdots a_{J^*-1}(\theta)<1$. Write $\bar\nu_\theta=\pi\nu_\theta$ and $\bar\rho_\theta=\pi\rho_\theta$. We look at the angles $\vartheta_l=2\pi/m^l$, $l=1,2,\dots$, which tend to $0$. The map $\theta\mapsto m\theta$ carries $\vartheta_{l+1}$ to $\vartheta_l$, and it carries $\vartheta_1\ne0$ to $0$.

\emph{Claim 1: there is a constant $C_*$ such that $\bar\nu_{\vartheta_l}(S)\le C_*\operatorname{Leb}(S)$ for all large $l$ and every Borel set $S\subset[-1,1]^d$.} The measure $\rho_0$ contains the image of $\nu_{\vartheta_1}$ with weight $1/(m-1)$, and $\nu_{\vartheta_{l}}$ contains the image of $\nu_{\vartheta_{l+1}}$ with weight $1/m$. So
\[
\bar\rho_0\bigl(\bar F_{\vartheta_1}\bar F_{\vartheta_2}\cdots\bar F_{\vartheta_l}(S)\bigr)\;\ge\;\frac{1}{(m-1)\,m^{l-1}}\;\bar\nu_{\vartheta_l}(S).
\]
Choose $l_0$ with $\vartheta_{l_0}\le\theta_0$. By the choice of $\kappa$, the maps with indices from $l_0+1$ to $l$ together multiply volumes by at most $\kappa^{-d}\alpha^{l-l_0}$. The maps with indices up to $l_0$ do not increase volumes. The density of $\bar\rho_0$ is at most $C_A$, so the left side is at most $C_A\,\kappa^{-d}\alpha^{l-l_0}\operatorname{Leb}(S)$. Hence
\[
\bar\nu_{\vartheta_l}(S)\;\le\;C_*\,(m\alpha)^l\operatorname{Leb}(S),\qquad C_*=C_A\,\kappa^{-d}\alpha^{-l_0},
\]
and $(m\alpha)^l\le1$. (We used $(m-1)m^{l-1}\le m^l$.)

\emph{Claim 2: there is a constant $c>0$ with the following property. For every large $n$ there are a box $V_n\subset[-1,1]^d$ about $\pi(y_q)$ and a number $\delta_n>0$ such that $\bar\nu_\theta(V_n)\ge(n+1)\,c\,\operatorname{Leb}(V_n)$ for $|\theta|\le\delta_n$.} Let $V_n$ be the box about $\pi(y_q)$ of half-side $\frac12\kappa r_A\lambda_{J^*-1}^n$. It lies in $[-1,1]^d$ for large $n$. By (ii), the map $\bar G_k=\bar F_{\theta_1}\cdots\bar F_{\theta_k}$ carries the $r_A$-neighborhood of $\pi(y_q)$ onto a box with half-sides at least $\kappa\lambda_i^kr_A$, whose center is at distance at most $2L|\theta|/(m-1)$ from $\pi(y_q)$. Choose $\delta_n\le\theta_0$ so small that $2L\delta_n/(m-1)\le\frac12\kappa r_A\lambda_{J^*-1}^n$. Then for $|\theta|\le\delta_n$ and every $k\le n$ the image box contains $V_n$. On $V_n$ the image of $\bar\rho_{\theta_k}$ under $\bar G_k$ has density at least $c_A\kappa^{d}\alpha^{-k}$, because $\bar G_k$ multiplies volumes by at most $\kappa^{-d}\alpha^k$. So the $k$-th term of the sum in (i), projected by $\pi$, has density at least
\[
\Bigl(1-\frac1m\Bigr)m^{-k}\,c_A\,\kappa^{d}\alpha^{-k}\;\ge\;c:=\Bigl(1-\frac1m\Bigr)c_A\,\kappa^{d}
\]
on $V_n$, because $m\alpha\le1$. Adding the terms $k=0,1,\dots,n$ gives Claim~2.

The claims contradict each other: choose $n$ with $(n+1)c>C_*$, then $l$ so large that $\vartheta_l\le\delta_n$, and take $S=V_n$. So $m\alpha>1$, \ie, $s>0$.

The sums $\beta_1+\cdots+\beta_J$ decrease as $J$ grows from $1$ to $J^*-1$, so all of them are positive. By Lemma~\ref{lem:gen_ordering}(ii), $\Dim_2>\Dim_3>\cdots>\Dim_{J^*}$.

\smallskip\noindent\emph{(v) The two bounds.} \emph{Lower bound.} Let $k$ be the least integer with $c_1\eps\lambda_{J^*}^{-k}\ge2$; so $k\le\ln(2/(c_1\eps))/|\beta_{J^*}|+1$. The half-sides $\ell_i$ of $\mathcal Q_k(c_1\eps)$ satisfy $\ell_i\ge2$ for $i\ge J^*$. For $i<J^*$,
$\ell_i=\ell_{J^*}(\lambda_{J^*}/\lambda_i)^k\le(2/\lambda_{J^*})(\lambda_{J^*}/\lambda_i)^k\le r_A$
once $\eps$ is small. We keep only the term with this $k$ in (i). By (ii) and (iii)(c), for $|\theta|\le c_0\eps$,
\[
\nu_\theta(B^y_\eps)\;\ge\;\Bigl(1-\frac1m\Bigr)\,m^{-k}\,c_A
\prod_{i<J^*}2c_1\eps\,\lambda_i^{-k}
\;=\;c'\,\eps^{J^*-2}\,e^{-ks}
\;\ge\;c''\,\eps^{J^*-2+s/|\beta_{J^*}|}\;=\;c''\,\eps^{\Dim_{J^*}-1},
\]
because $s>0$ and $k$ is at most $\ln(1/\eps)/|\beta_{J^*}|$ plus a constant.
Integrating over $|\theta|\le c_0\eps$ shows that $\mu(B(\eps))/\eps^{\Dim_{J^*}}$ stays above a positive constant.

\emph{Upper bound.} For $|\theta|<\eps$, by (i) and
(ii), $\nu_\theta(B^y_\eps)\le\sum_km^{-k}\rho_{\theta_k}(\mathcal Q_k(C_1\eps))$. By (iii)(b) the $k$-th term is $0$ unless $C_1\eps\lambda_{J^*}^{-k}\ge g$, \ie, unless $k\ge k_0:=\ln(g/(C_1\eps))/|\beta_{J^*}|$, where $g$ is replaced by $g_0$ when $J^*=N$. By (iii)(a) the $k$-th term is at most
\[
m^{-k}\,C_A\prod_{i<J^*}2C_1\eps\,\lambda_i^{-k}\;=\;C'\,\eps^{J^*-2}\,e^{-ks}.
\]
By (iv) these bounds form a geometric series with ratio $e^{-s}<1$. The sum over $k\ge k_0$ is at most a constant times $C'\eps^{J^*-2}e^{-k_0s}$, which is a constant times $\eps^{J^*-2+s/|\beta_{J^*}|}=\eps^{\Dim_{J^*}-1}$. Integrating over $|\theta|<\eps$ shows that $\mu(B(\eps))/\eps^{\Dim_{J^*}}$ stays below a constant.

}
\smallskip\noindent\emph{(vi) Active and passive.} The fiber over $0$ is
invariant and $F_0$ is diagonal, so $E_J$ consists of the points
$(0,y)$ with $\pi_J(y)=\pi_J(y_q)$. For $J\le J^*$, by (A) the support
of $\pi_J\rho_0$, which is $\pi_J(\operatorname{supp}\rho_0)$, contains a
neighborhood of $\pi_J(y_q)$; so some $y\ne y_q$ in the support of
$\rho_0$, a subset of $X$, has $\pi_J(y)=\pi_J(y_q)$, and its forward images
$F_0^k(y)$ are points of $X\cap E_J$ other than $q$. The point $y$ can be chosen with $y_J\ne y_{q,J}$, so that $(0,y)$ is in $E_J$ but not in $E_{J+1}$ and tends to $q$ at exactly the exponential rate $\beta_J=\ln\lambda_J$, as Definition~\ref{defn:active_passive} asks. If $J<J^*$: let $w$ be the point of $\R^{J^*-2}$ that agrees with $\pi_{J^*}(y_q)$ except that its coordinate $y_J$ is larger by $r_A/2$. By (A) the density of $\pi_{J^*}\rho_0$ is positive near $w$, so $w$ is in the support of $\pi_{J^*}\rho_0$, which is $\pi_{J^*}(\operatorname{supp}\rho_0)$; take $y$ in the support of $\rho_0$ with $\pi_{J^*}(y)=w$. If $J=J^*<N$: the $y$ found above has $\pi_{J^*}(y)=\pi_{J^*}(y_q)$ and, by (P), $|\pi_{J^*+1}(y-y_q)|_\infty\ge g$; so $|y_{J^*}-y_{q,J^*}|\ge g$. If $J=J^*=N$: $y\ne y_q$, and all coordinates of $y$ and $y_q$ except the last agree. For $J>J^*$, let
$(0,y)\in X$ with $\pi_J(y)=\pi_J(y_q)$. By (P) the point is not on the other
image boxes, so $y=F_0(y')$ with $(0,y')\in X$ and, $F_0$ being diagonal and fixing
$y_q$, $\pi_J(y')=\pi_J(y_q)$. Repeating, $y\in F_0^k([-1,1]^{N-1})$ for every
$k$, whose diameter tends to $0$; so $y=y_q$.
\end{proof}
}

\subsection{A tunable solenoid in which \texorpdfstring{$\beta_2$ and $\beta_3$}{beta 2 and beta 3} are both active}
\label{app:three_card}

{This subsection defines the map of Proposition~\ref{prop:three_card} and proves the Proposition.

\medskip\noindent{\bf\BF The map.} The coordinates are $\theta\in S^1$, $r\in[-1,1]$ and $h\in[-1,1]$. All the mass lies in $|r|\le0.9$, and there we use the radial coordinate $x=(1+r/0.9)/2\in[0,1]$. The map is
\[
f(\theta,x,h)=\bigl(3\theta,\ \varphi_\theta(x),\ h/4+d(\theta)\bigr).
\]
Over the angle $\theta'$ lie three rectangles, the images of the cross-sections at the three preimages $\theta=(\theta'+2\pi j)/3$, $j=0,1,2$. Write $t=\theta'/2\pi\in[0,1)$. Rectangle $j$ has a \emph{role} ($L$, $M$ or $R$) and a \emph{level} (the height $d$ of its center), and all three rectangles share a \emph{configuration} $(m_1,r_1)$; all of these depend on $t$.

\emph{Radial maps.} Given $(m_1,r_1)$, put $l_1=2/3-m_1$ and $m_2=4/3-r_1$. The three radial maps are increasing and piecewise linear on $[0,1]$:
\begin{center}
\begin{tabular}{lll}
\toprule
role & image & slopes, from left to right (pieces of the image)\\
\midrule
$L$ & $[0,l_1]$ & $1/3$ onto $[0,m_1]$, then $2/3$ onto $[m_1,l_1]$\\
$M$ & $[m_1,m_2]$ & $2/3$ onto $[m_1,l_1]$, $1/3$ onto $[l_1,r_1]$, $2/3$ onto $[r_1,m_2]$\\
$R$ & $[r_1,1]$ & $2/3$ onto $[r_1,m_2]$, then $1/3$ onto $[m_2,1]$\\
\bottomrule
\end{tabular}
\end{center}
Each map carries $[0,1]$ onto its image (the lengths of the pieces, divided by the slopes, add up to $1$). For $0.9<|r|\le1$ each map continues with slope $1/3$; no mass lies there. The configuration must satisfy $0\le m_1\le1/3$, $1/3\le r_1\le2/3$ and $m_1+r_1\ge2/3$. These conditions define a convex set, so a straight path between two allowed configurations stays allowed.

\emph{The density identity.} A linear map of slope $s$ carries the uniform distribution to a density $1/s$ on its image. On the five intervals $[0,m_1]$, $[m_1,l_1]$, $[l_1,r_1]$, $[r_1,m_2]$, $[m_2,1]$ the densities that the three rectangles contribute are $3$; $3/2+3/2$; $3$; $3/2+3/2$; $3$. They add up to $3$ everywhere, for every allowed configuration. Since each rectangle carries one third of the mass, the three radial maps together carry the uniform distribution on $[0,1]$ to itself.

\emph{Two families of configurations.} In $F(p)$, $m_1=p$ and $r_1=2/3-p$, so the images $L=[0,2/3-p]$ and $R=[2/3-p,1]$ abut, and the map of $M$ is the single linear map $x\mapsto p+2x/3$. In $H=(1/5,3/5)$, $m_1+r_1>2/3$, so a gap $(l_1,r_1)=(7/15,3/5)$ separates $L$ from $R$, and $M$ alone covers it, with slope $1/3$.

\emph{Schedule over one turn.} The configuration and the levels move between the values in the table along the easing curve $\chi(s)=e^{-1/s}/(e^{-1/s}+e^{-1/(1-s)})$, which is flat to all orders at both ends. The levels are top $=2/3$, center $=0$ and bottom $=-2/3$, and every rectangle has height $1/2$.
\begin{center}
\small
\begin{tabular}{llll}
\toprule
$t$ & configuration & roles of rectangles 0, 1, 2 & levels of rectangles 0, 1, 2\\
\midrule
$0$--$0.06$ & $F(1/5)$, held still & $M,L,R$ & top, center, bottom\\
$0.06$--$0.16$ & $F(1/5)\to H$ & $M,L,R$ & top, center, bottom\\
$0.16$--$0.26$ & $H$ & $M,L,R$ & rectangles 1 and 2 exchange levels\\
$0.26$--$0.36$ & $H\to F(0)$ & $M,L,R$ & top, bottom, center\\
$0.36$ & $F(0)$: $M$ and $L$ coincide & $M\leftrightarrow L$: now $L,M,R$ & \\
$0.36$--$0.46$ & $F(0)\to H$ & $L,M,R$ & top, bottom, center\\
$0.46$--$0.56$ & $H$ & $L,M,R$ & rectangles 0 and 2 exchange levels\\
$0.56$--$0.68$ & $H\to F(1/3)$ & $L,M,R$ & center, bottom, top\\
$0.68$ & $F(1/3)$: $M$ and $R$ coincide & $M\leftrightarrow R$: now $L,R,M$ & \\
$0.68$--$0.88$ & $F(1/3)\to F(1/5)$ & $L,R,M$ & center, bottom, top\\
$0.88$--$1$ & $F(1/5)$, held still & $L,R,M$ & center, bottom, top\\
\bottomrule
\end{tabular}
\end{center}
Going once around the circle carries rectangle $j$ to rectangle $j+1$ (mod $3$), and the last row is the first row with the rectangles renamed in that way, so $f$ is continuous on the circle. Roles change only where the two maps involved are the same map: in $F(0)$ the maps of $M$ and $L$ are both $x\mapsto2x/3$, and in $F(1/3)$ the maps of $M$ and $R$ are both $x\mapsto1/3+2x/3$. Levels are exchanged only in $H$, between the rectangles $L$ and $R$, which the gap keeps apart in $r$. Figure~\ref{fig:three_card_turn} shows the rectangles over ten angles.

\begin{figure*}[!tbp]
\centering
\includegraphics[width=0.95\textwidth]{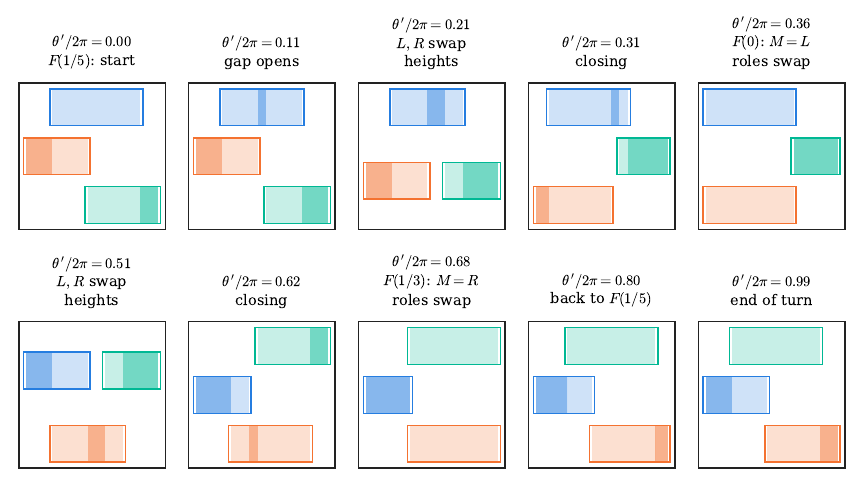}
\caption[The rectangles of the three-strand tunable solenoid over one turn]{\label{fig:three_card_turn}{\bf\BF The three rectangles of the map of Proposition~\ref{prop:three_card} over ten angles $\theta'$ in one turn.} Colors follow the rectangles $j=0$ (blue), $1$ (orange) and $2$ (aqua); shading as in Fig.~\ref{fig:three_card}(a). After one turn the picture returns with the rectangles renamed $j\to j+1$, as it must for a solenoid that winds three times around $T$.}
\end{figure*}

\emph{The fixed point.} For $|\theta'|<0.12\pi$ (\ie, $t<0.06$ or $t>0.94$) all three rectangles are held still in $F(1/5)$. The branch of $q$ is $(x,h)\mapsto(1/5+2x/3,\ h/4+2/3)$, so $q=(0,x_q,h_q)$ with $x_q=3/5$ and $h_q=8/9$ (\ie, $r_q=0.18$). Near $q$ the map is linear: $f(\theta,x,h)-q=\bigl(3\theta,\ \tfrac23(x-x_q),\ \tfrac14(h-h_q)\bigr)$, and the eigenvalues of $Df(q)$ are $3$, $2/3$ and $1/4$. Over $\theta'=0$ the rectangles are $L=[0,7/15]$ (center level), $M=[1/5,13/15]$ (top level, the rectangle of $q$) and $R=[7/15,1]$ (bottom level), so the vertical line $x=x_q$ runs through $R$.

\medskip\noindent{\bf\BF Proof of Proposition~\ref{prop:three_card}.}
\emph{(i) Condition (E).} Every rectangle has height $1/2$, and its level lies in $[-2/3,2/3]$, so the rectangles lie in $|h|\le11/12$; the radial maps carry $|r|\le1$ into $|r|\le0.9(1+1/27)<1$. Two rectangles at different fixed levels are at least $2/3-1/2=1/6$ apart in height. Levels move only while the configuration is $H$, and then the two rectangles that move are $L$ and $R$, while $M$ stays at least $1/6$ away in height. In $H$ the image of all of $|r|\le1$ under the map of $L$ ends at $x=l_1+1/54$, and under the map of $R$ it starts at $x=r_1-1/54$; since $r_1-l_1=2/15>1/27$, the rectangles $L$ and $R$ are disjoint. Within one rectangle the map is one-to-one because $\varphi_\theta$ is increasing.

\emph{(ii) The radial projection is uniform.} The construction of $\mu$ and of the fiber measures $\nu_\theta$ in Appendix~\ref{app:sol:measure} uses only (E), continuity in $\theta$, and contraction (here by at least the factor $2/3$); it gives $\nu_{\theta'}=\frac13\sum_j(F_{\theta_j})_*\nu_{\theta_j}$ at every angle. Because the new $x$ depends on $x$ but not on $h$, the projections $\lambda_\theta$ of $\nu_\theta$ onto the $x$-axis satisfy $\lambda_{\theta'}=\frac13\sum_j(\varphi_{\theta_j})_*\lambda_{\theta_j}$, and by the density identity the uniform distribution $U$ on $[0,1]$ satisfies the same equation. Iterating $n$ times over the $3^n$ backward branches $w$, with $\varphi_w$ the composition of the radial maps along $w$ and $\vartheta_w$ the angle at which $w$ starts,
\[
\Bigl|\int\psi\,d\lambda_\theta-\int\psi\,dU\Bigr|
\le3^{-n}\sum_w\Bigl|\int\psi\circ\varphi_w\,d\lambda_{\vartheta_w}
-\int\psi\circ\varphi_w\,dU\Bigr|
\le\tfrac{10}9\operatorname{Lip}(\psi)\,(2/3)^n
\]
for every Lipschitz function $\psi$, since $\varphi_w$ contracts by at least the factor $(2/3)^n$ and the fiber has length $10/9$ in $x$. Letting $n\to\infty$ gives $\lambda_\theta=U$ for every $\theta$.

\emph{(iii) Hypothesis (A).} For $|\theta|<0.12\pi$, by (ii), the rest measure $\rho_\theta$ projects to $\frac12\bigl((\varphi_L)_*U+(\varphi_R)_*U\bigr)$, with the maps of $L$ and $R$ in $F(1/5)$. The map of $L$ has slope $1/3$ onto $[0,1/5]$ and $2/3$ onto $[1/5,7/15]$; the map of $R$ has slope $2/3$ onto $[7/15,13/15]$ and $1/3$ onto $[13/15,1]$. Halving the densities $3$ and $3/2$, the projection of $\rho_\theta$ onto the $x$-axis has density $3/2$ on $[0,1/5]\cup[13/15,1]$ and $3/4$ on $[1/5,13/15]$, an interval that contains $x_q=3/5$. So (A) holds with $J^*=3$. Near $x_q$ only rectangle $R$ contributes.

\emph{(iv) The conditions near $\theta=0$, and the conclusion.} The extension of Theorem~\ref{thm:affine} stated before Proposition~\ref{prop:three_card} applies: $f$ is Lipschitz; each $F_\theta$ is one-to-one, because all its slopes are positive; each $F_\theta$ contracts the maximum norm by at least the factor $2/3$ (the radial slopes are at most $2/3$, and the height factor is $1/4$); (E) holds by (i); and for $|\theta|\le\theta_0=0.04\pi$ the map $F_\theta$ of the branch of $q$ is the linear map $(x,h)\mapsto(1/5+2x/3,\ h/4+2/3)$ on $0\le x\le1$, which contains the points of $X$. In the proof of Theorem~\ref{thm:affine} (Appendix~\ref{app:skew}) we get the following. In step~(ii), $G_k(y)-y_q=\operatorname{diag}\bigl((2/3)^k,4^{-k}\bigr)(y-y_q)$ exactly on $0\le x\le1$, which carries all the mass, so $e_k=0$ and $\kappa=1$. In step~(iii)(b), the rectangle of $q$ is at the top level, at least $1/6$ in height from the other two rectangles, so $g_0=1/6$ serves. In step~(vi), $F_0$ is diagonal on $0\le x\le1$, and the part of step~(vi) on passive exponents is empty because $J^*=N$. Hypothesis (A) holds with $J^*=3$ by (iii), and (P) is not needed since $J^*=N$. The extension also asks for $\beta_1+\beta_2>0$, and $\beta_1+\beta_2=\ln3+\ln\frac23=\ln2$. So $\beta_2$ and $\beta_3$ are active, and $\mu(B(\eps))$ lies between two positive constant multiples of $\eps^{\Dim_3}$, with $\Dim_3=5/2$. \qed

\medskip\noindent{\bf\BF Why three strands give no differentiable example.} With three strands and differentiable radial maps, the radial projection cannot be exactly uniform. The density that each rectangle contributes is then continuous on its image, so at a point inside $(0,1)$ where one image begins or ends, the total density keeps the value $3$ only if other images begin or end at the same point with matching densities. With three strands this requirement leaves only rigid arrangements, in which no rectangle can take the place of another; but going once around the circle must carry rectangle $j$ to rectangle $j+1$. A differentiable example would need another way to bound the projected density, and such projections can fail to have bounded densities, as Bernoulli convolutions show. With more strands a differentiable example may exist; the question is open.

\medskip\noindent{\bf\BF Simulations.} The density identity holds to rounding error at $2000$ angles, the map is continuous at the three angles where the strands join, and the smallest distance between two rectangles over any angle is $1/6$. Sampled fiber measures at four angles have radial densities within $2\%$ of uniform. The ratio $\mu(B(\eps))/\eps^{5/2}$, computed from the fiber measures, varies by less than a factor $2$ for $10^{-4}\le\eps\le0.1$, with the usual log-periodic wobble (Fig.~\ref{fig:three_card}(c)), and direct sampling of $\mu$ agrees with that computation. The attractor's Lyapunov exponents are $\beta_1=\ln3$, $\beta_2\approx-0.712$ (the average of the logarithm of the radial slope; $44\%$ of the mass is mapped with slope $1/3$; quadrature of the formula before Proposition~\ref{prop:three_card_cold} gives $44.27\%$) and $\beta_3=-\ln4$, so its Kaplan--Yorke dimension is $2+(\ln3-0.712)/\ln4\approx2.28$.
}
\clearpage
\section{Complex eigenvalues, repeated exponents, and maps}
\label{app:general}

The main text proves the formula $\PWD(q)=\Pmin$ for a flow whose exponents at $q$ are real and distinct (Corollary~\ref{cor:1active} and Theorem~\ref{thm:several}), and bounds the mean duration of a visit to $B(\eps)$ (Theorems~\ref{thm:avg_transit_nd} and~\ref{thm:several_duration}). This appendix proves the same results for complex eigenvalues, for repeated exponents and for maps. We use the definitions of the main text and restate only those that change. The three generalizations combine: the two indices of a complex pair have the same exponent, so Section~\ref{app:gen:repeated} applies to every complex pair, and for a map Sections~\ref{app:gen:complex} and~\ref{app:gen:repeated} apply unchanged.

\subsection{Blocks, rate levels, and the cube \texorpdfstring{$B(\eps)$}{B(eps)}}
\label{app:gen:setting}

We assume that $DF(q)$ is in real canonical form: a real diagonal entry for each real eigenvalue, and a $2\times2$ rotation--scaling block $\bigl(\begin{smallmatrix}a&\omega\\-\omega&a\end{smallmatrix}\bigr)$ for each complex conjugate pair $a\pm i\omega$; since $DF(q)$ is diagonalizable over the complex numbers, there are no other entries. The coordinates group into \textbf{blocks}: one coordinate for each real eigenvalue, two for each complex pair; $d_b\in\{1,2\}$ is the dimension of block $b$. The \textbf{block norm} $\rho_b(x)$ is $|x_j|$ for a real block with coordinate $x_j$, and the Euclidean norm of its two coordinates for a complex pair. Under $\dot x=DF(q)\,x$,
\begin{equation}
\label{eq:gen_block_norm}
\rho_b(t)=\rho_{b,0}\,e^{\beta_bt},
\end{equation}
where $\beta_b$ is the real part of the eigenvalue of block $b$. The \textbf{exponents} of $q$ are the numbers $\beta_b$ listed with multiplicity, a complex pair contributing its real part twice, as $\beta_1\ge\cdots\ge\beta_K>0>\beta_{K+1}\ge\cdots\ge\beta_N$, and the coordinates are numbered in the same order. Put $\sigma_0:=\beta_1+\cdots+\beta_K>0$. Stable blocks with the same exponent form one \textbf{rate level}. A stable block is identified with its first index: $\beta_J$ and $\Dim_J$ are the exponent and the candidate dimension of that index. When the exponents are real and distinct, every block is one coordinate and every level is one block, and everything below reduces to the main text.

The adapted norm is $\|x\|:=\max_b\rho_b(x)$, and $B(\eps):=\{x:\|x\|\le\eps\}$, a product of intervals and disks; the face of block $b$ is $F_b(\eps):=\{x\in B(\eps):\rho_b(x)=\eps\}$. With $\rho_b$ in place of $|x_j|$, the in-surface $\partial_{\rm in}B(1)$, entry points, the up-stream set $\Up(\eps)$ (Definition~\ref{def:Up}), the transit time $T_\eps$, the depth $m(x_0)$ and the notation $\SIM$ are those of the main text. For an entry point $x_0$ a stable block norm reaches $\eps$ at the time $t_1^{(b)}:=\log(\rho_b(x_0)/\eps)/|\beta_b|$ and an unstable one at $t_2^{(b)}:=\log(\eps/\rho_b(x_0))/\beta_b$; with $T_1:=\max_{b\ \mathrm{stable}}t_1^{(b)}$ and $T_2:=\min_{b\ \mathrm{unstable}}t_2^{(b)}$, $\Up(\eps)=\{T_1<T_2\}$ and $T_\eps=\max\{T_2-T_1,0\}$. If $m(x_0)=c\,\eps$ with $0<c<1$, then, as in Lemma~\ref{lem:transit_depth},
\begin{equation}
\label{eq:gen_kappa}
\kappa_s\;\le\;\frac{T_\eps(x_0)}{\log(1/c)}\;\le\;\kappa_w,
\qquad
\kappa_s:=\frac1{\beta_1}+\frac1{|\beta_N|},\quad
\kappa_w:=\frac1{\beta_K}+\frac1{|\beta_{K+1}|}.
\end{equation}

\subsection{Assumptions and candidate dimensions}
\label{app:gen:assumptions}

In this appendix Assumption~$\cL$ is replaced by the following, which allows maps and drops the requirement that the exponents be real and distinct. Let $q$ be a hyperbolic saddle steady state or fixed point of a $C^\infty$ dynamical system: a flow $\dot x=F(x)$ with $F(q)=0$, or an invertible map $x\mapsto F(x)$ (a diffeomorphism onto its image) with $F(q)=q$.
\begin{enumerate}[\rm(L1)]
\item There exist $C^2$ coordinates near $q$, defined on a neighborhood of $B(1)$, in which the system is exactly linear, with $DF(q)$ in real canonical form and $q$ at the origin.
\item The exponents of $q$, listed with multiplicity, satisfy $\beta_1\ge\cdots\ge\beta_K>0>\beta_{K+1}\ge\cdots\ge\beta_N$. For a flow $\beta_j:=\mathrm{Re}(\alpha_j)$, where the $\alpha_j$ are the eigenvalues of $DF(q)$; for a map $\beta_j:=\log|\lambda_j|$, where the $\lambda_j$ are the eigenvalues of $DF(q)$.
\end{enumerate}
Assumption~$\cP$ (Assumption~\ref{assum:P}) is unchanged, with time averages $\lim_{n\to\infty}\frac1n\sum_{k=0}^{n-1}f(F^k(x))$ for a map. The proofs use only that $\mu$ is invariant, that $q\in X$, and that $\mu(\{q\})=0$; hence $\mu(W^{s}(q))=\mu(W^{u}(q))=0$ (Section~\ref{sec:setup}). (L1) holds generically, for flows by Sternberg's theorem~\cite{Sternberg1957,Sternberg1958} and for maps by Belitskii's theorem~\cite{belitskii1973} (Section~\ref{subsec:linearization}). The non-resonance condition is $\alpha_j\neq\sum_km_k\alpha_k$ for flows and $\lambda_j\neq\prod_k\lambda_k^{m_k}$ for maps ($m_k\ge0$, $\sum_km_k\ge2$), taken over the complex eigenvalues. A complex pair can take part: $2a$ and $a\pm ib$ are resonant, since $2a=(a+ib)+(a-ib)$. A repeated eigenvalue is not by itself a resonance, since $\alpha_1=\alpha_2$ has order one.

The candidate dimensions $\Dim_i$ are those of Eq.~\eqref{eq:candidates}, the exponents counted with multiplicity. Proposition~\ref{prop:ordering} becomes:

\begin{lem}[Ordering of candidate dimensions]
\label{lem:gen_ordering}
For $K+1\le i\le N-1$:
\begin{enumerate}[\rm(i)]
\item if $|\beta_{i+1}|=|\beta_i|$ (two indices of one rate level, for instance a complex pair), then $\Dim_{i+1}=\Dim_i$;
\item if $|\beta_{i+1}|>|\beta_i|$ and $\beta_1+\cdots+\beta_i>0$, then $\Dim_{i+1}<\Dim_i$;
\item if $|\beta_{i+1}|>|\beta_i|$ and $\beta_1+\cdots+\beta_i\le0$, then $\Dim_{i+1}\ge\Dim_i$, with equality if and only if $\beta_1+\cdots+\beta_i=0$.
\end{enumerate}
Consequently, if $J^*$ is the smallest index for which $\beta_1+\cdots+\beta_{J^*}\le0$ (or $J^*=N$ if there is none), then $\Dim_{K+1}\ge\cdots\ge\Dim_{J^*}\le\Dim_{J^*+1}\le\cdots\le\Dim_N$, and $\min_{K+1\le i\le N}\Dim_i=\Dim_{J^*}$.
\end{lem}

\begin{proof}
As in the proof of Proposition~\ref{prop:ordering}, $\Dim_{i+1}-\Dim_i=s_i\bigl(1/|\beta_{i+1}|-1/|\beta_i|\bigr)$ with $s_i:=\beta_1+\cdots+\beta_i$, which gives (i)--(iii). For the last statement: $s_i>0$ for $i\le K$, and the $s_i$ decrease strictly for $i\ge K$; so $s_i>0$ for $i<J^*$ and $s_i\le0$ for $J^*\le i\le N-1$, and (i)--(iii) give the displayed inequalities.
\end{proof}

\subsection{The flux measure, activity, and the flux hypotheses}
\label{app:gen:flux}

For a flow the flux measure $\gamma$ on $\partial_{\rm in}B(1)$ is that of Eq.~\eqref{eq:flux_measure}; for a map it is defined in Section~\ref{app:gen:maps}. The hitting rate is $\Gamma_\eps:=\gamma(\Up(\eps))$, and $\cT(\eps)$ is the conditional average transit time of Eq.~\eqref{eq:conditional_avg}, the mean duration of a visit to $B(\eps)$. For a flow the flux--transit identity (Lemma~\ref{lem:flux_residence}) holds:
\begin{equation}
\label{eq:gen_flux_residence}
\int_{\partial_{\rm in}B(1)}T_\eps\,d\gamma=\mu\bigl(B(\eps)\bigr)=\Gamma_\eps\,\cT(\eps),
\end{equation}
and $\Gamma_\eps>0$, since $\mu(B(\eps))>0$.

\medskip\noindent\textbf{Activity by rate levels.}
For each stable index $i$ let $E_i$ be the set of points of $B(1)$ whose components vanish in every unstable block and in every stable block $b$ with $|\beta_b|<|\beta_i|$: the part of $B(1)$ spanned by the blocks that contract at least as fast as $\beta_i$. For distinct exponents this span is the set $E_i$ of Section~\ref{subsec:active_eigenvectors}; in general indices of one rate level have the same $E_i$ (Section~\ref{app:gen:repeated} explains why this sharing is forced). A stable block $J$ is \textbf{active} if some point of the attractor $X$ other than $q$ lies in $E_J$ but in no $E_{J'}$ with $|\beta_{J'}|>|\beta_J|$, \ie, converges to $q$ at exactly the exponential rate $\beta_J$; otherwise $J$ is \textbf{passive}. Blocks of one rate level are active or passive together, and we call the level active or passive accordingly. The generic ordering (after Definition~\ref{defn:active_passive}) is read for levels: if a level is active, so is every weaker stable level. So the active indices form an initial run $\Act:=\{K+1,\dots,M\}$, where $M$ is the last index of some level.

\begin{lem}[At least one stable exponent is active]
\label{lem:gen_weakest}
Under (L1), (L2) and Assumption~$\cP$, $E_{K+1}$ contains a point of $X$ other than $q$. Hence the weakest stable level is active.
\end{lem}

\begin{lem}[No flux near the passive directions]
\label{lem:gen_passive_boundary}
Under (L1), (L2) and Assumption~$\cP$ there is $r_0\in(0,1]$ such that
\begin{equation}
\label{eq:gen_passive_boundary}
\gamma\bigl(\{x\in\partial_{\rm in}B(1):\rho_b(x)<r_0\ \text{for every unstable and every active stable block } b\}\bigr)=0 .
\end{equation}
\end{lem}

\noindent For a flow with real, distinct exponents the lemma is the argument of Section~\ref{subsec:active_eigenvectors} and Lemma~\ref{lem:passive_boundary}; Section~\ref{app:gen:complex} gives the changes, and Section~\ref{app:gen:maps} the proofs for maps. (If every stable level is active, the set in~\eqref{eq:gen_passive_boundary} is empty for $r_0=1$.)

\medskip\noindent\textbf{Boxes, the transverse flux, and the flux hypotheses.}
Fix a stable block $l$, and let $Y_l$ be the set of blocks $b$ with $\beta_b>\beta_l$ (all unstable blocks, and the stable blocks weaker than $l$); write $y_l(x)$ for the components of $x$ in these blocks, and $B_Y$ for the set of $y$ with $\rho_b(y)\le1$ for $b\in Y_l$. For $b\in Y_l$ put $s_b:=1+\beta_b/|\beta_l|>0$, and let $D_\eps$ multiply block $b$ by $\eps^{s_b}$. A \textbf{box} in $Y_l$ is a product of intervals (real blocks) and disks (complex pairs); it is \textbf{centered}, with \textbf{widths} $w_b$, if it is $\{y:\rho_b(y)\le w_b\ \text{for}\ b\in Y_l\}$. Since $\sum_{b\in Y_l}d_bs_b=\Dim_l$,
\begin{equation}
\label{eq:gen_box_scaling}
\Leb(D_\eps A)=\eps^{\Dim_l}\,\Leb(A).
\end{equation}
The transverse flux at $l$ is $g_l(S):=\gamma(\{x\in\partial_{\rm in}B(1):y_l(x)\in S\})$, as in Eq.~\eqref{eq:transverse_flux}. Let $\cJ$ be an active stable block with $\Dim_\cJ=\Pmin:=\min\{\Dim_i:i\in\Act\}$. Assumptions~$\cG$ and~$\cG^{\rm UpBnd}$ (Assumptions~\ref{assum:G} and~\ref{assum:GUp}) are read with blocks in place of coordinates (there $D_\eps A$ is written $\delta\cdot A$ with $\delta:=\eps^{s_1}$):
{\addtolength{\leftmargini}{8mm}%
\begin{itemize}
\item[$\cG$:] there is $\Lambda\in(0,\infty)$ such that $g_\cJ(D_\eps A)/\Leb(D_\eps A)\to\Lambda$ as $\eps\to0$ for every box $A\subseteq\operatorname{int}B_Y$ in $Y_\cJ$ of positive volume;
\item[$\cG^{\rm UpBnd}$:] for every active stable block $l$ there are $C_l,\eta_l>0$ such that $g_l(R)\le C_l\,\Leb(R)$ for every centered box $R$ in $Y_l$ all of whose widths are at most $\eta_l$.
\end{itemize}}
The discussion of Section~\ref{sec:theorem} applies unchanged. Only the box $A=D_{1/2}B_Y$ of Assumption~$\cG$ is used, and only through the bounds $0<\liminf\le\limsup<\infty$ of the ratio. With one active level Assumption~$\cG^{\rm UpBnd}$ is not needed (Proposition~\ref{prop:gen_hitting}(c)).

\subsection{Results}
\label{app:gen:results}

\begin{theorem}[Pointwise dimension at a hyperbolic steady state or fixed point]
\label{thm:gen}
Let $q$ be a hyperbolic saddle steady state or fixed point of a $C^\infty$ flow or invertible map satisfying (L1), (L2), Assumptions~$\cP$, $\cG$ and $\cG^{\rm UpBnd}$, and let $M$ be the last active index. If some active index $i$ has $\beta_1+\cdots+\beta_i\le0$, let $\cJ$ be the first such index; otherwise let $\cJ:=M$. Then
\begin{gather*}
\Gamma_\eps\SIM\eps^{\Dim_\cJ}\qquad\text{and}\qquad\mu\bigl(B(\eps)\bigr)\SIM\eps^{\Dim_\cJ},\\
\text{\ie,}\qquad\PWD(q)=\Dim_\cJ=\min\{\Dim_i:K+1\le i\le M\}=\Pmin .
\end{gather*}
More precisely, $\Gamma_\eps/\eps^{\Pmin}$ stays above a positive constant as $\eps\to0$, and for every $\eta>0$, $\Gamma_\eps\le\eps^{\Pmin-\eta}$ for all small $\eps$. If only one stable level is active, Assumption~$\cG^{\rm UpBnd}$ is not needed.
\end{theorem}

\noindent Repeated exponents and vanishing partial sums $\beta_1+\cdots+\beta_i=0$ are allowed. For a flow with real, distinct exponents the result is Theorem~\ref{thm:several} and Corollary~\ref{cor:1active}.

\begin{theorem}[Mean duration of a visit]
\label{thm:gen_duration}
Assume the hypotheses of Theorem~\ref{thm:gen}, and that $\Pmin$ is attained at only one active rate level. If only one stable level is active, Assumption~$\cG^{\rm UpBnd}$ is not needed. Then, as $\eps\to0$, each of $\Gamma_\eps/\eps^{\Pmin}$ and $\mu(B(\eps))/\eps^{\Pmin}$ stays between two positive constants, and so does the mean duration of a visit to $B(\eps)$: for a flow, $\cT(\eps)$; for a map, the mean number $\cN(\eps)$ of iterates per visit, defined in Section~\ref{app:gen:maps}.
\end{theorem}

\noindent For a flow with real, distinct exponents the result is Theorem~\ref{thm:several_duration}. The hypothesis is stated for rate levels because the indices of one level always have the same candidate dimension (Lemma~\ref{lem:gen_ordering}(i)). It excludes only exponents with $\beta_1+\cdots+\beta_i=0$ for the last index $i$ of an active level whose next level is also active. Presumably such a tie is an event of probability zero, and we do not treat that case.

Two further results of the main text hold for flows in this generality, with the same proofs and the changes of Sections~\ref{app:gen:complex} and~\ref{app:gen:repeated}: Theorem~\ref{thm:avg_transit_nd} on the mean transit time, with $\kappa_s$ and $\kappa_w$ of~\eqref{eq:gen_kappa}, since its proof uses only~\eqref{eq:gen_kappa} and~\eqref{eq:gen_flux_residence}; and Theorem~\ref{thm:up_geometric} on the area of $\Up(\eps)$, which involves no measure, with $\Dim_{J^*}=\min_{K+1\le i\le N}\Dim_i$ of Lemma~\ref{lem:gen_ordering}.

\begin{conjecture}[Prevalence of the flux hypotheses]
\label{conj:gen}
For a prevalent set of $C^\infty$ flows, and of $C^\infty$ invertible maps, Assumptions~$\cG$ and~$\cG^{\rm UpBnd}$ hold at every hyperbolic saddle steady state or fixed point at which (L1), (L2) and Assumption~$\cP$ hold. We conjecture further that the perturbations in the definition of prevalence may be taken to be polynomial.
\end{conjecture}

\noindent For $\cG$ and flows the conjecture is Conjecture~\ref{conj:G}; prevalence~\cite{hunt1992prevalence,sauer1991embedology} is meant as in Section~\ref{sec:setup}. If the conjecture holds, Theorem~\ref{thm:gen} applies at every such saddle for a prevalent set of systems.

\subsection{The proofs}
\label{app:gen:proofs}

For a flow with real, distinct exponents, every result of Section~\ref{app:gen:results} is proved in the main text, from the following chain:
\begin{enumerate}[\rm(1)]
\item one entry and one exit (Section~\ref{subsec:inout}); the flux measure (Eq.~\eqref{eq:flux_measure} and Lemma~\ref{lem:flux_section}); the flux--transit identity (Lemma~\ref{lem:flux_residence});
\item the transit time at a given depth (Lemma~\ref{lem:transit_depth}), which gives Theorem~\ref{thm:avg_transit_nd};
\item at least one active exponent (Section~\ref{subsec:active_eigenvectors}), and no flux near the passive directions (Lemma~\ref{lem:passive_boundary});
\item the area of the entry sets (Lemma~\ref{lem:core_areas}), and the area of $\Up(\eps)$ (Lemma~\ref{lem:areas_linear} and Corollary~\ref{cor:areas_nonlinear}), which give Theorem~\ref{thm:up_geometric};
\item a lower bound for $\Gamma_\eps$ (the first step of the proof of Theorem~\ref{thm:several}) and an upper bound (Lemmas~\ref{lem:descending} and~\ref{lem:sharp_upper}): Proposition~\ref{prop:gen_hitting} below;
\item from the bounds on $\Gamma_\eps$ to $\mu(B(\eps))$: the last step of the proof of Theorem~\ref{thm:several}, and Theorem~\ref{thm:several_duration}.
\end{enumerate}
Here we state Proposition~\ref{prop:gen_hitting} for the general case and prove it, together with Theorems~\ref{thm:gen} and~\ref{thm:gen_duration}, from steps (1)--(6); one argument, Proposition~\ref{prop:gen_hitting}(c), is new. Sections~\ref{app:gen:complex}, \ref{app:gen:repeated} and~\ref{app:gen:maps} say how each step changes for complex eigenvalues, for repeated exponents and for maps. Until Section~\ref{app:gen:maps} the system is a flow satisfying (L1), (L2), Assumption~$\cP$, with the generic ordering.

\begin{proposition}[Hitting rate]
\label{prop:gen_hitting}
Let $\cJ$ be as in Assumption~$\cG$.
\begin{enumerate}[\rm(a)]
\item Under Assumption~$\cG$, $\liminf_{\eps\to0}\Gamma_\eps/\eps^{\Pmin}>0$.
\item Under Assumption~$\cG^{\rm UpBnd}$, $\Gamma_\eps/\eps^{\Pmin}$ stays bounded as $\eps\to0$ if $\Pmin$ is attained at only one active level; otherwise $\Gamma_\eps/\bigl(\eps^{\Pmin}\log(1/\eps)\bigr)$ stays bounded.
\item If only one stable level is active, then under Assumption~$\cG$ alone $\Gamma_\eps/\eps^{\Pmin}$ stays bounded.
\end{enumerate}
\end{proposition}

\begin{proof}
(a) Let $x\in\partial_{\rm in}B(1)$ satisfy $\rho_b(x)<\eps^{s_b}$ for every $b\in Y_\cJ$, and put $t_*:=\log(1/\eps)/|\beta_\cJ|$. A stable block $b\in Y_\cJ$ has $\rho_b(x)<\eps^{1-|\beta_b|/|\beta_\cJ|}$, so $t_1^{(b)}<t_*$; a stable block $c\notin Y_\cJ$ has $\rho_c(x)\le1$ and $|\beta_c|\ge|\beta_\cJ|$, so $t_1^{(c)}\le t_*$; and an unstable block has $\rho_b(x)<\eps^{1+\beta_b/|\beta_\cJ|}$, so $t_2^{(b)}>t_*$. Hence $T_1\le t_*<T_2$, and $x\in\Up(\eps)$. This argument is the first step of the proof of Theorem~\ref{thm:several}. With $A:=D_{1/2}B_Y$, a box in $\operatorname{int}B_Y$, the set $D_\eps A=D_{\eps/2}B_Y$ has widths $(\eps/2)^{s_b}<\eps^{s_b}$, so $\Gamma_\eps\ge g_\cJ(D_\eps A)$. By Assumption~$\cG$ and~\eqref{eq:gen_box_scaling}, $g_\cJ(D_\eps A)\ge\frac12\Lambda\,\Leb(A)\,\eps^{\Pmin}$ for all small $\eps$.

(b) For real, distinct exponents part (b) is Lemma~\ref{lem:sharp_upper}. The changes for complex eigenvalues are in Section~\ref{app:gen:complex}, and those for repeated exponents, including the case of a tie, in Section~\ref{app:gen:repeated}.

(c) Let the weakest level, which contains $\cJ$, be the only active level. Then $Y_\cJ$ consists of the unstable blocks. Let $r_0$ be as in Lemma~\ref{lem:gen_passive_boundary}, let $x\in\Up(\eps)$, and suppose that $x$ is not in the set of~\eqref{eq:gen_passive_boundary}. Some stable block norm of $x$ is $1$, so $T_1\ge\log(1/\eps)/|\beta_N|$, and $T_2>T_1$ gives $\rho_b(x)<\eps^{1+\beta_b/|\beta_N|}$ for every unstable block $b$; for small $\eps$ this bound is less than $r_0$. So some block $J$ of the active level has $\rho_J(x)\ge r_0$. Then $T_1\ge\log(r_0/\eps)/|\beta_\cJ|$, and $T_2>T_1$ gives, for every unstable block $b$,
\[
\rho_b(x)<\eps\,e^{-\beta_bT_1}\le\eps^{s_b}\,r_0^{-\beta_b/|\beta_\cJ|}\le(C_1\eps)^{s_b},
\]
where $C_1\ge1$ is a constant with $C_1^{s_b}\ge r_0^{-\beta_b/|\beta_\cJ|}$ for every unstable $b$. So $y_\cJ(x)\in D_{C_1\eps}B_Y=D_{2C_1\eps}A$ with $A:=D_{1/2}B_Y$, and by Lemma~\ref{lem:gen_passive_boundary}, Assumption~$\cG$ and~\eqref{eq:gen_box_scaling},
\[
\Gamma_\eps\le g_\cJ(D_{2C_1\eps}A)\le2\Lambda\,\Leb(A)\,(2C_1)^{\Pmin}\,\eps^{\Pmin}
\]
for all small $\eps$.
\end{proof}

\noindent Part~(c) replaces, for one active level, the convention~\eqref{eq:box_convention} that the box $B(1)$ is chosen so small that $\gamma$ is carried by the active faces: the points that enter on a passive face and still reach $B(\eps)$ are bounded by the same box at $\cJ$, with a larger constant.

\medskip\noindent\textbf{Proofs of Theorems~\ref{thm:gen} and~\ref{thm:gen_duration} for flows.}
By Proposition~\ref{prop:gen_hitting}, $\Gamma_\eps/\eps^{\Pmin}$ stays above a positive constant, and $\Gamma_\eps\le C\eps^{\Pmin}\log(1/\eps)$, hence $\Gamma_\eps\le\eps^{\Pmin-\eta}$ for every $\eta>0$ and all small $\eps$; with one active level, part~(c) gives this without Assumption~$\cG^{\rm UpBnd}$. The last step of the proof of Theorem~\ref{thm:several} (``The pointwise dimension''), which uses only these two bounds, \eqref{eq:gen_kappa} and the flux--transit identity~\eqref{eq:gen_flux_residence}, gives $\mu(B(\eps))\SIM\eps^{\Pmin}$. It remains to show that $\Pmin=\Dim_\cJ$ for the index $\cJ$ of Theorem~\ref{thm:gen}. Write $s_i:=\beta_1+\cdots+\beta_i$. If some active index has $s_i\le0$ and $\cJ$ is the first, then $s_i>0$ for $K+1\le i<\cJ$ and $s_i\le0$ for $\cJ\le i\le M$, so by Lemma~\ref{lem:gen_ordering} $\Dim_{K+1}\ge\cdots\ge\Dim_\cJ\le\Dim_{\cJ+1}\le\cdots\le\Dim_M$; otherwise the candidate dimensions do not increase from $K+1$ to $M$, and the minimum is $\Dim_M$. In both cases the block that contains the index $\cJ$ attains $\Pmin$, so it may serve as the block $\cJ$ of Assumption~$\cG$. For Theorem~\ref{thm:gen_duration}: under its hypotheses Proposition~\ref{prop:gen_hitting} gives $c_1\eps^{\Pmin}\le\Gamma_\eps\le c_2\eps^{\Pmin}$ for all small $\eps$, by~(a) and~(b), or by~(a) and~(c) when only one level is active. Theorem~\ref{thm:avg_transit_nd} then bounds $\cT(\eps)$, and $\mu(B(\eps))=\Gamma_\eps\,\cT(\eps)$ by~\eqref{eq:gen_flux_residence}. This argument is the proof of Theorem~\ref{thm:several_duration}.

\subsection{Complex eigenvalues: how all the proofs change}
\label{app:gen:complex}

Here $DF(q)$ may have complex pairs. The two indices of a pair have the same exponent; what that equality changes is treated in Section~\ref{app:gen:repeated}, which therefore applies to every complex pair. This section treats what the geometry of a pair changes. There are two changes, and they cover every step of Section~\ref{app:gen:proofs}.

\medskip\noindent\textbf{1. A coordinate becomes a block norm.}
The proofs of the main text use the coordinate $x_j$ of an eigen-direction only through $|x_j(t)|=|x_j(0)|\,e^{\beta_jt}$. For a complex pair the rotation moves a point within its block without changing the block norm, and~\eqref{eq:gen_block_norm} holds. So every one of those arguments holds with ``the coordinate $|x_j|$'' read as ``the block norm $\rho_b$'' and ``every index $j$'' read as ``every block $b$''. This substitution gives, with no other change:
\begin{itemize}
\item one entry and one exit (Section~\ref{subsec:inout}): each stable block norm decreases strictly along a trajectory in $B(1)$, and each unstable one increases strictly;
\item the flux measure (Eq.~\eqref{eq:flux_measure}): two inward crossings of $\partial B(1)$ by one trajectory are separated by at least a fixed positive time, by the argument there with ``the largest unstable coordinate'' read as ``the largest unstable block norm''. Lemma~\ref{lem:flux_section} applies to $\Sigma=\partial_{\rm in}B(1)$, because the face of a complex pair is a piece of the cylinder $\rho_b=1$, a $C^1$ hypersurface, and the flow crosses it transversally, since $\rho_b$ decreases at the exponential rate $|\beta_b|$ there;
\item the flux--transit identity (Lemma~\ref{lem:flux_residence}), with $W$ read as the set of points of $B(1)$ whose stable block norms all vanish, a subset of $W^{u}(q)$; the entry points with $T_\eps=\infty$ lie on $W^{s}(q)$ and carry no flux;
\item the transit time at a given depth (Lemma~\ref{lem:transit_depth}), with $U(t)$ and $S(t)$ the largest unstable and the largest stable block norm: each unstable block norm grows at an exponential rate between $\beta_K$ and $\beta_1$, and each stable one shrinks at an exponential rate between $|\beta_{K+1}|$ and $|\beta_N|$, which is all the proof uses; hence Theorem~\ref{thm:avg_transit_nd};
\item at least one active exponent (Section~\ref{subsec:active_eigenvectors}; Lemma~\ref{lem:gen_weakest}), and no flux near the passive directions (Lemma~\ref{lem:passive_boundary}; Lemma~\ref{lem:gen_passive_boundary}), where $E_{M+1}$ is the set of points of $B(1)$ whose unstable and active stable block norms vanish and the adapted distance from $x$ to $E_{M+1}$ is the largest of those block norms of $x$;
\item Proposition~\ref{prop:gen_hitting}(a) and~(c), and the proofs of Theorems~\ref{thm:gen} and~\ref{thm:gen_duration}, which are already written with block norms.
\end{itemize}

\medskip\noindent\textbf{2. An interval becomes a disk.}
Where the main text measures a set, the interval $\{|x_j|\le w\}$ of a coordinate, of length $2w$, becomes for a complex pair the disk $\{\rho_b\le w\}$, of area $\pi w^2$. So the Lebesgue measure of a centered box with widths $w_b$ is $\prod_bc_bw_b^{d_b}$, with $c_b=2$ for a real block and $c_b=\pi$ for a complex pair; on the face of a pair, area is arc length on the circle $\rho_b=1$ times Lebesgue measure in the other coordinates; and the scaling $D_\eps$ multiplies the area of a disk by $\eps^{2s_b}$, which is why a pair is counted twice in~\eqref{eq:gen_box_scaling}. In exponents a pair always counts as two indices with the same exponent, and the candidate dimensions are defined index by index, so every exponent computed in the main text comes out the same. The steps that measure sets change as follows.
\begin{itemize}
\item \emph{Entry sets} (Lemma~\ref{lem:core_areas}). For a stable block $J$, the entry set
\begin{align*}
S_J(\eps):=\bigl\{x\in F_J(1):\ &\rho_b(x)<\eps^{1+\beta_b/|\beta_J|}\ \text{for unstable } b,\\
&\rho_b(x)<\eps^{1-|\beta_b|/|\beta_J|}\ \text{for stable } b \text{ with } |\beta_b|<|\beta_J|\bigr\}
\end{align*}
is, up to a set of zero area, the set of points of $F_J(1)$ whose trajectories reach $B(\eps)$ through the face $F_J(\eps)$, and the proof there gives $\mathrm{Area}(S_J(\eps))=c_J\,\eps^{\Dim_J}$ exactly, for $0<\eps\le1$. Here $c_J>0$ is the product of the factors $c_b$ over the blocks $b\ne J$ and of the size of the face: $2$ for a real block $J$ (two pieces), $2\pi$ for a complex pair (a circle); $c_J=2^N$ when every eigenvalue is real.
\item \emph{The area of $\Up(\eps)$} (Lemma~\ref{lem:areas_linear}), which gives Theorem~\ref{thm:up_geometric}; the nonlinear case follows as in Corollary~\ref{cor:areas_nonlinear}. Fix a stable block $J$. A point $x_0\in F_J(1)$ reaches $B(\eps)$ exactly when $\rho_b(x_0)<\eps\,e^{-\beta_bT_1(x_0)}$ for every unstable block $b$; integrating out the unstable blocks gives $\prod_bc_b(\eps e^{-\beta_bT_1})^{d_b}$, a constant times $\eps^Ke^{-\sigma_0T_1}$, as in Eq.~\eqref{eq:area_integral}. On the stable blocks $b\ne J$ use polar coordinates in each complex pair, with the variable $\rho_b\in[0,1]$ and the measure $2\pi\rho_b\,d\rho_b$. The substitution $\rho_b=\eps^{s_b}$ turns $\rho_b^{\,d_b-1}d\rho_b$ into $\eps^{d_bs_b}\log(1/\eps)\,ds_b$, so the function $\Phi$ of the proof of Lemma~\ref{lem:areas_linear} becomes $\Phi(s):=\max_ba_b(1-s_b)+\sum_{b\ne J}d_bs_b$, $a_b:=\sigma_0/|\beta_b|$, over the stable blocks, with $s_J=0$, and the reduction to one variable gives $\min\Phi=\min_{m\ge a_J}f(m)$ with
\[
f(m):=m+\sum_{b\ne J}d_b\max\Bigl(0,\,1-\frac m{a_b}\Bigr).
\]
The slope $f'(m)=1-\sigma_0^{-1}\sum_{b:\,a_b>m}d_b|\beta_b|$ increases with $m$, so $f$ is convex, and at each breakpoint $a_i$, $i$ the first index of a block weaker than $J$, and at the left end $m=a_J$,
\[
K+f(a_i)=(i-1)+\frac{\sigma_0-\bigl(|\beta_{K+1}|+\cdots+|\beta_{i-1}|\bigr)}{|\beta_i|}=\Dim_i ,
\]
the sum running over indices. Hence the area of the part of $\Up(\eps)$ on $F_J(1)$ is $\SIM\eps^{\min\{\Dim_i:K<i,\ |\beta_i|\le|\beta_J|\}}$, and summing over the finitely many stable faces, which overlap in sets of zero area, gives Theorem~\ref{thm:up_geometric}.
\item \emph{Descending sets} (Lemma~\ref{lem:descending}). A set $D\subseteq Y_l$ is descending if $y\in D$ and $\rho_b(y')\le\rho_b(y)$ for every $b\in Y_l$ imply $y'\in D$. The lemma holds with $4^n$, $n:=\dim Y_l$, in place of $4^{l-1}$. In its proof the dyadic cells are products of the shells $\{2^{-k_b-1}<\rho_b\le2^{-k_b}\}$, one integer $k_b$ for each block $b\in Y_l$, and $R_k$ is the centered box with widths $2^{-k_b}$; still $\Leb(R_k)\le2^n\Leb(c_k)$, since a disk has $4/3$ times the area of the annulus that forms its outer half in radius.
\item \emph{The upper bound} (Lemma~\ref{lem:sharp_upper}; Proposition~\ref{prop:gen_hitting}(b)). The maximum defining $T(y)$ runs over the stable blocks $b\in Y_l$ with $\rho_b(y)\ne0$. Integrating out the unstable blocks gives a constant times $\eps^K\int e^{-\sigma_0T(y)}\,dy$, and $V(\tau)=\prod_bc_b\min\{\rho,\eps e^{|\beta_b|\tau}\}^{d_b}$ over the stable blocks $b\in Y_l$. The exponent function $h_l(\theta)=\sigma_0\theta+\sum_{K<j<l}\max\{0,1-|\beta_j|\theta\}$ is unchanged, the sum running over indices, a complex pair contributing two equal terms.
\end{itemize}

\subsection{Repeated exponents: how all the proofs change}
\label{app:gen:repeated}

Here two or more indices may have the same exponent: a repeated real eigenvalue, two eigenvalues with equal real parts (for a map, equal moduli), and always the two indices of a complex pair. The main text uses distinct exponents in three places, and the remedy is the same in all three: what was done for one index is done for a whole rate level.

\medskip\noindent\textbf{1. The sets $E_i$, activity, and the flux hypotheses are defined by rate levels.}
Defining these objects by rate levels is forced. For $\dot u=2u$, $\dot v=-v$, $\dot w=-w$, every orthonormal basis of the $(v,w)$-plane diagonalizes the system, so the linearizing chart can be rotated within a level, and ``the $w$-axis'' is not determined by the flow. What the flow does determine is the set of points that approach $q$ at the exponential rate $-1$ or faster, which is the whole $(v,w)$-plane, $E_2=E_3$. By~\eqref{eq:gen_block_norm}, a point $x\ne q$ of $E_{K+1}$ converges to $q$ at exactly the exponential rate of the weakest stable block in which $x$ has a nonzero component. So Section~\ref{app:gen:flux} defines $E_i$, activity and the generic ordering by levels; the active indices end with the last index $M$ of a level; and $Y_l$, $D_\eps$ and $g_l$, and with them Assumptions~$\cG$ and~$\cG^{\rm UpBnd}$, are the same for all blocks of one level. With these definitions the proofs of Lemmas~\ref{lem:gen_weakest} and~\ref{lem:gen_passive_boundary}, of Proposition~\ref{prop:gen_hitting}(a) and~(c), and of Theorems~\ref{thm:gen} and~\ref{thm:gen_duration} hold as written. The bounds~\eqref{eq:gen_kappa} do not change, since $\kappa_s$ and $\kappa_w$ use only $\beta_1$, $\beta_K$, $\beta_{K+1}$ and $\beta_N$.

\medskip\noindent\textbf{2. Blocks of one level share a breakpoint.}
In the area computations every block $b$ has its breakpoint at $a_b=\sigma_0/|\beta_b|$, and blocks of one level have the same one.
\begin{itemize}
\item \emph{Entry sets} (Lemma~\ref{lem:core_areas}). In $S_J(\eps)$ the blocks deeper than $J$ are unconstrained, and so are the other blocks of the level of $J$: such a block has norm at most $\eps$ at the time $\log(1/\eps)/|\beta_J|$ at which $\rho_J$ reaches $\eps$, with equality only where its norm is $1$, a set of zero area. The area is still $c_J\eps^{\Dim_J}$.
\item \emph{The area of $\Up(\eps)$} (Lemma~\ref{lem:areas_linear}). The function $f$ of Section~\ref{app:gen:complex} has one breakpoint for each stable level weaker than the level of $J$, and the blocks of the level of $J$, like the deeper blocks, contribute nothing for $m\ge a_J$. The value $K+f(a_i)=\Dim_i$ holds at the first index $i$ of each level.
\item \emph{The upper bound} (Lemma~\ref{lem:sharp_upper}). Let $l(x)$ be the weakest stable rate level that contains a block $b$ with $\rho_b(x)\ge\rho$, and let $U_l$ be the set of points $x\in\Up(\eps)$ with $l(x)=l$, $l$ running over the stable levels. If $l$ is passive, every active level is weaker than $l$, so $U_l$ lies in the set of~\eqref{eq:gen_passive_boundary} and $\gamma(U_l)=0$ ($\rho\le r_0$). If $l$ is active, the blocks of the level $l$ are not in $Y_l$, and they are left out of the set $D_l$: if $x\in U_l$, some block of the level $l$ has $\rho_b(x)\ge\rho$, so $\rho\,e^{\beta_lt}<\eps$ at a time $t$ at which the trajectory of $x$ is in the interior of $B(\eps)$, which is the condition of the proof in the main text. Then $\gamma(U_l)\le g_l(D_l)\le4^nC_l\Leb(D_l)$. In the exponent function
\[
h_l(\theta):=\sigma_0\theta+\sum_{K<j<i_l}\max\{0,\,1-|\beta_j|\theta\},
\]
$i_l$ is the first index of the level $l$. It has one breakpoint for each stable level weaker than $l$, at $1/|\beta_i|$, the indices of a level sharing it. Just to the left of the breakpoint of a level whose last index is $i$ the slope is $s_i:=\beta_1+\cdots+\beta_i$, and beyond the breakpoint of the weakest level it is $\sigma_0>0$; the slopes increase with $\theta$, so $h_l$ is convex. At the breakpoint of a level whose first index is $i$, and at the left end $\theta=1/|\beta_l|$ (where $i=i_l$), $K+h_l(1/|\beta_i|)=\Dim_i$. So the least value of $K+h_l$ is $P_l:=\min\{\Dim_i:K<i\le i_l\}\ge\Pmin$, since every level weaker than $l$ is active.
\end{itemize}

\medskip\noindent\textbf{3. Ties are between levels.}
The indices of one level have the same candidate dimension (Lemma~\ref{lem:gen_ordering}(i)); in particular the two indices of a complex pair always do. A hypothesis ``$\Pmin$ is attained at only one active index'' would therefore exclude every case in which the minimizing level has more than one index, and Theorem~\ref{thm:gen_duration} states it for levels instead. With that hypothesis the proof of Lemma~\ref{lem:sharp_upper} goes through: a slope $s_i=0$ of $h_l$ can occur only at the last index $i$ of a level weaker than $l$; then $i$ is the index $J^*$ of Lemma~\ref{lem:gen_ordering}, and by Lemma~\ref{lem:gen_ordering}(iii) the level of $i$ and the next level, both active, have $\Dim_i=\Dim_{i+1}=\Pmin$. So if $\Pmin$ is attained at only one active level, $h_l$ takes its least value at a single point for every active level $l$, and the rest of the proof gives the bounded ratio of Proposition~\ref{prop:gen_hitting}(b); otherwise it gives the factor $\log(1/\eps)$. In Theorem~\ref{thm:gen} the index $\cJ$ is an index, not a level; the block that contains it attains $\Pmin$ (Section~\ref{app:gen:proofs}).

\subsection{Maps: how all the proofs change}
\label{app:gen:maps}

Theorems~\ref{thm:gen} and~\ref{thm:gen_duration} hold for a map with the same formula, now with $\beta_j:=\log|\lambda_j|$. The proofs for flows use continuous time in two places: the transit time $T_\eps$, integrated against $\gamma$, and the flux--transit identity. The rest (the candidate dimensions, their ordering, Assumptions~$\cG$ and $\cG^{\rm UpBnd}$, Proposition~\ref{prop:gen_hitting}, and Sections~\ref{app:gen:complex} and~\ref{app:gen:repeated}) is geometry on $\partial B(1)$ with no time variable, and it transfers to maps once the flux measure has been redefined (below). Lemmas~\ref{lem:gen_weakest} and~\ref{lem:gen_passive_boundary} remain true but need new proofs, given at the end of this section, because for a map the point at which an orbit crosses $\partial B(1)$ is not a point of the orbit.

As (L2) requires, $F$ is invertible; the theorem is false without it. The map $x\mapsto Ax\pmod{\mathbb Z^2}$ of the two-dimensional torus with $A=\bigl(\begin{smallmatrix}3&1\\1&1\end{smallmatrix}\bigr)$ is two-to-one. Its eigenvalues are $2\pm\sqrt2$, so the origin is a saddle, and Lebesgue measure is invariant and ergodic, hence a physical measure with no atoms. In eigen-coordinates the map is linear near the origin and the flux measure is a constant multiple of length on the stable faces, so all the other hypotheses hold, with one active level. But $\mu(B(\eps))$ is a constant times $\eps^2$, so $\PWD(0)=2$, while $\Dim_2=1+\log(2+\sqrt2)/|\log(2-\sqrt2)|\approx3.30$.

\medskip\noindent\textbf{Linearizing coordinates; orbits on flow lines.}
Under the non-resonance condition of Section~\ref{app:gen:assumptions}, Belitskii's theorem~\cite{belitskii1973} gives $C^2$ coordinates in which $F$ acts as $DF(q)$. If some real eigenvalue is negative, replace $F$ by $F^2$: its real eigenvalues are $\lambda_j^2>0$, a rotation--scaling block remains one, the exponents become $2\beta_j$, and the candidate dimensions do not change, since they use only ratios of exponents. The measure $\mu$ is $F^2$-invariant and still gives no mass to $q$, which is all the proofs use. (For a periodic point of period $p$, apply the theorems to $F^p$, or to $F^{2p}$ if $D(F^p)(q)$ has a negative eigenvalue.) When $F$ has been replaced by an iterate, the flux measure below, and with it Assumptions~$\cG$ and $\cG^{\rm UpBnd}$, refer to that iterate. We therefore assume that all real eigenvalues are positive. We also rescale the coordinates so that $F$ acts as its linear part on the larger cube $B(\rho_1)$, $\rho_1:=e^{\max\{\beta_1,|\beta_N|\}}$. Then, for $z\in B(1)$, $F^{-1}(z)=DF(q)^{-1}z$, so each orbit that enters $B(1)$ has a well-defined last point before entering.

With all real eigenvalues positive and $DF(q)$ in real canonical form, the matrix $A:=\log DF(q)$ exists as a real block matrix (for a real entry $\lambda>0$ it is $\log\lambda$; for a block $\varrho\bigl(\begin{smallmatrix}\cos\omega&\sin\omega\\-\sin\omega&\cos\omega\end{smallmatrix}\bigr)$, $\varrho>0$, it is $\bigl(\begin{smallmatrix}\log\varrho&\omega\\-\omega&\log\varrho\end{smallmatrix}\bigr)$), and the linearized map is the time-one map of the linear flow $\dot x=Ax$, whose exponents are the $\beta_j$. In this section $\pi(t,x)$ denotes this linear flow, so $F(x)=\pi(1,x)$ on $B(\rho_1)$. Every orbit of the linearized map lies on a flow line, so $\Up(\eps)$, $T_1$, $T_2$, $T_\eps$ and the depth have the same meaning as before, computed along the flow line; an entering orbit is labeled by the point at which its flow line crosses $\partial_{\rm in}B(1)$.

\medskip\noindent\textbf{The flux measure.}
Let $\Lambda_1:=\{\pi(s,x_0):x_0\in\partial_{\rm in}B(1),\ 0\le s<1\}$, the layer swept out in unit time after crossing. (The letter $\Lambda_1$ is not related to the constant $\Lambda$ of Assumption~$\cG$.) Each time an orbit enters $B(1)$ it has exactly one point in $\Lambda_1$, its first point inside $B(1)$. Indeed, let $p\in B(1)$ with $F^{-1}(p)\notin B(1)$. The point $F^{-1}(p)=\pi(-1,p)$ has unstable block norms no larger than those of $p$, so its largest stable block norm exceeds $1$; along the flow line from $F^{-1}(p)$ to $p$ that norm decreases strictly to a value at most $1$, so there is exactly one $s\in[0,1)$ for which $x_0:=\pi(-s,p)$ lies in $\partial_{\rm in}B(1)$, and $p=\pi(s,x_0)$. A flow line crosses $\partial_{\rm in}B(1)$ only once, and $(s,x_0)\mapsto\pi(s,x_0)$ is one-to-one on $[0,\infty)\times\partial_{\rm in}B(1)$; so no other point of the orbit near this passage lies in $\Lambda_1$. For $S\subseteq\partial_{\rm in}B(1)$ put
\[
\gamma(S):=\mu\bigl(\{\pi(s,x_0):x_0\in S,\ 0\le s<1\}\bigr),
\]
the frequency, per iterate, with which orbits cross $S$. Equivalently, $\gamma$ is the push-forward of $\mu$ restricted to $\Lambda_1$ under $\pi(s,x_0)\mapsto x_0$.

\medskip\noindent\textbf{The transit count.}
The orbit with layer point $\pi(s,x_0)$ has later points $\pi(s+n,x_0)$, $n\ge0$, and $\pi(s+n,x_0)\in B(\eps)$ exactly when $T_1\le s+n\le T_2$, with $T_1$, $T_2$ the entry and exit times of the flow line of $x_0$. The \textbf{transit count}
\[
R(x_0,s):=\#\{n\ge0:T_1\le s+n\le T_2\}
\]
is the number of points of the orbit in $B(\eps)$ during the passage. A closed interval of length $L\ge0$ contains at least $L-1$ and at most $L+1$ integers, so $T_\eps-1\le R\le T_\eps+1$ when $T_1\le T_2$, and $R=0$ when $T_1>T_2$. The flux--transit identity for maps is
\begin{equation}
\label{eq:gen_flux_residence_maps}
\int_{\Lambda_1}R\,d\mu\;=\;\mu\bigl(B(\eps)\bigr).
\end{equation}

\begin{proof}[Proof of~\eqref{eq:gen_flux_residence_maps}] Let $z\in B(\eps)$ have a nonzero stable block norm. Its preimages are given by the linear map as long as they stay in $B(1)$, and their stable block norms grow geometrically; so there is a first $n\ge0$ with $F^{-n-1}(z)\notin B(1)$. Then $p:=F^{-n}(z)$ lies in $\Lambda_1$, and the pair $(n,p)$ is the only one with $p\in\Lambda_1$, $F^n(p)=z$ and $F(p),\dots,F^n(p)\in B(1)$. Hence, with $A_n:=\{p\in\Lambda_1:F(p),\dots,F^n(p)\in B(1),\ F^n(p)\in B(\eps)\}$, the points of $B(\eps)$ with a nonzero stable block norm form the disjoint union of the sets $F^n(A_n)$, $n\ge0$; the other points of $B(\eps)$ lie on $W^{u}(q)$, a $\mu$-null set. Since $F$ is one-to-one and $\mu$ is invariant, $\mu(F^n(A_n))=\mu(A_n)$, and
\[
\mu\bigl(B(\eps)\bigr)=\sum_{n\ge0}\mu(A_n)=\int_{\Lambda_1}\#\{n\ge0:p\in A_n\}\,d\mu(p).
\]
For $p=\pi(s,x_0)$ the number of such $n$ is $R(x_0,s)$.
\end{proof}

\medskip\noindent\textbf{What changes in the proofs.}
\emph{Visits are counted, not timed.} If $R(x_0,s)\ge1$, then $T_1(x_0)\le T_2(x_0)$, so the depth of $x_0$ is at most $\eps$ and $x_0\in\Up(2\eps)$; and then $R\le T_\eps(x_0)+1$. Since $T_\eps$ depends on $x_0$ alone and $\gamma$ is the push-forward of $\mu$ on $\Lambda_1$, \eqref{eq:gen_flux_residence_maps} gives
\[
\mu\bigl(B(\eps)\bigr)\le\int T_\eps\,d\gamma+\Gamma_{2\eps}.
\]
By~\eqref{eq:gen_kappa} a point with $T_\eps>\ell$ lies in $\Up(\eps e^{-\ell/\kappa_w})$, so $\int T_\eps\,d\gamma=\int_0^\infty\gamma(\{T_\eps>\ell\})\,d\ell\le\int_0^\infty\Gamma_{\eps e^{-\ell/\kappa_w}}\,d\ell$. With the upper bounds of Proposition~\ref{prop:gen_hitting}, which hold for maps, $\mu(B(\eps))\le\eps^{\Pmin-\eta}$ for every $\eta>0$ and all small $\eps$; under the hypotheses of Theorem~\ref{thm:gen_duration}, $\mu(B(\eps))\le C\eps^{\Pmin}$.

\emph{A grazing visit can be missed.} A flow line that only grazes $B(\eps)$ may carry no point of the orbit in $B(\eps)$. But $T_\eps\ge1$ forces an integer into $[T_1-s,T_2-s]$, for every $s$; and by~\eqref{eq:gen_kappa} every point of $\Up(\eps e^{-1/\kappa_s})$ has $T_\eps>1$. So, with $\eps':=\eps e^{-1/\kappa_s}$,
\[
\mu\bigl(B(\eps)\bigr)\;\ge\;V_\eps\;\ge\;\Gamma_{\eps'},\qquad
V_\eps:=\mu\bigl(\{\pi(s,x_0)\in\Lambda_1:R(x_0,s)\ge1\}\bigr).
\]
With the two bounds, Proposition~\ref{prop:gen_hitting} gives $\PWD(q)=\Pmin$, which proves Theorem~\ref{thm:gen} for maps.

\emph{The mean number of iterates per visit.} A \textbf{visit} to $B(\eps)$ is a passage of an orbit through $B(1)$ during which at least one point of the orbit lies in $B(\eps)$. Visits occur with frequency $V_\eps$ per iterate, and the \textbf{mean number of iterates per visit} is $\cN(\eps):=\mu(B(\eps))/V_\eps$. Since $R\ge1$ on visits, $\cN(\eps)\ge1$. Under the hypotheses of Theorem~\ref{thm:gen_duration}, Proposition~\ref{prop:gen_hitting} gives $c_1m^{\Pmin}\le\Gamma_m\le c_2m^{\Pmin}$ for all small $m$, so $V_\eps\ge\Gamma_{\eps'}\ge c_1e^{-\Pmin/\kappa_s}\eps^{\Pmin}$, and $\mu(B(\eps))\le c_2(\kappa_w/\Pmin+2^{\Pmin})\,\eps^{\Pmin}$ by the first step. Hence $\mu(B(\eps))/\eps^{\Pmin}$ and $\cN(\eps)$ stay between two positive constants, which proves Theorem~\ref{thm:gen_duration} for maps. We do not claim a limit for $\cN(\eps)$.

\medskip\noindent\textbf{Entry points are not orbit points.}
We prove Lemmas~\ref{lem:gen_weakest} and~\ref{lem:gen_passive_boundary} for maps. Write $\rho_{\rm st}(x)$ and $\rho_{\rm un}(x)$ for the largest stable and the largest unstable block norm of $x$. A point $p=\pi(s,x_0)$ of $\Lambda_1$ has $e^{-|\beta_N|}\le\rho_{\rm st}(p)\le1$ and $\rho_{\rm un}(p)\le e^{\beta_1}\rho_{\rm un}(x_0)$.

(a) \emph{$E_{K+1}$ contains a point of $X$ other than $q$} (Lemma~\ref{lem:gen_weakest}). For each $k\ge1$, $\mu(B(1/k))>0$ and $\mu(W^{u}(q))=0$, so there is a point $z_k\in X\cap B(1/k)$ with a nonzero stable block norm. By the proof of~\eqref{eq:gen_flux_residence_maps}, $z_k=F^n(p_k)$ with $p_k\in\Lambda_1\cap B(1)$ and $n\ge0$, and $p_k\in X$, because $F(X)=X$ and $F$ is one-to-one. The points $p_k$ and $z_k$ lie on one flow line, $p_k$ first, so $\rho_{\rm un}(p_k)\le\rho_{\rm un}(z_k)\le1/k$. The set of points of $X\cap B(1)$ with $\rho_{\rm st}\ge e^{-|\beta_N|}$ is compact, so a subsequence of $(p_k)$ converges to a point $p^*$ of it, and $\rho_{\rm un}(p^*)=0$. Thus $p^*\in X\cap E_{K+1}$ and $p^*\ne q$.

(b) \emph{No flux near the passive directions} (Lemma~\ref{lem:gen_passive_boundary}). Suppose that some stable level is passive, and let $M$ be the last active index. The set $Q:=\{x:e^{-|\beta_N|}\le\rho_{\rm st}(x)\le1,\ \rho_{\rm un}(x)\le e^{\beta_1}\}$ is compact and does not contain $q$, and the points of $E_{M+1}$ in $Q$ lie in $B(1)$. So the compact set $X\cap Q$ does not meet $E_{M+1}$, and its adapted distance $r_1$ from $E_{M+1}$ is positive (if $X\cap Q$ is empty, take $r_1:=1$). Put $r_0:=e^{-\beta_1}r_1$. If $x_0\in\partial_{\rm in}B(1)$ has $\rho_b(x_0)<r_0$ for every unstable and every active stable block $b$, then every point $\pi(s,x_0)$, $0\le s<1$, lies in $Q$ at adapted distance less than $r_1$ from $E_{M+1}$, so it is not in $X$. The part of $\Lambda_1$ over the set in~\eqref{eq:gen_passive_boundary} is therefore disjoint from $X=\operatorname{supp}\mu$, and~\eqref{eq:gen_passive_boundary} holds for the flux measure of this section.

\section{Rectangle maps: proofs and examples}
\label{app:rect}

{This appendix proves the results of Section~\ref{subsec:rect}, gives the data of Example~\ref{ex:rect_nine}, and treats strips mapped into the interval. Throughout, $f$ is a rectangle map (Definition~\ref{defn:rect}), $\bar\lambda=\max_{j,i}\lambda_{j,i}<1$, and for a word $w=j_1\cdots j_n$ of boxes we write $p_w=p_{j_1}\cdots p_{j_n}$ and $F_w=F_{j_n}\circ\cdots\circ F_{j_1}$.

\subsection{The natural measure}
\label{app:rect:measure}

\begin{proof}[Proof of Proposition~\ref{prop:rect_measure}]
For Borel sets $A\subset Q$ and $E\subset Y$,
\[
f^{-1}(A\times E)=\bigcup_j\bigl(R_j\cap T_j^{-1}A\bigr)\times F_j^{-1}(E),
\]
and $\operatorname{Leb}(R_j\cap T_j^{-1}A)=p_j\operatorname{Leb}(A)$, because $T_j$ maps $R_j$ affinely onto $Q$. So, for every probability measure $\eta$ on $Y$, $f_*(\operatorname{Leb}\times\eta)=\operatorname{Leb}\times P\eta$ with $P\eta=\sum_jp_j(F_j)_*\eta$. Each $F_j$ contracts the maximum norm by at least the factor $\bar\lambda$, so $P$ contracts the Wasserstein distance between probability measures on $Y$ by the factor $\bar\lambda$. Hence $P$ has exactly one fixed point $\nu$, $P^n\eta\to\nu$ for every $\eta$, and $\operatorname{Leb}\times\nu$ is invariant. Iterating $\nu=P\nu$ gives $\nu=\sum_{|w|=n}p_w(F_w)_*\nu$, and since the image boxes of $f^n$, the sets $F_w(Y)$, are disjoint ($f$ is one-to-one), $\nu(F_w(Y))=p_w>0$ for every word $w$.

\emph{Attraction.} The fiber point of $f^n(x,y)$ lies in the image box $F_w(Y)$ of the last $n$ boxes visited. That image box has diameter at most $\bar\lambda^n$ in the maximum norm and contains points of $\operatorname{supp}\nu$, since $\nu(F_w(Y))>0$. So the distance from $f^n(x,y)$ to $X=Q\times\operatorname{supp}\nu$ is at most $\bar\lambda^n$.

\emph{Physical measure.} The set of base points that visit the boxes $j_1,\dots,j_n$ in this order is a box of volume $p_w$. So, under Lebesgue measure, the sequence of boxes visited by $x$ is a sequence of independent choices, box $j$ with probability $p_j$; and under $\nu$ the sequence of image boxes that contain $y$ at depths $1,2,\dots$ is another such sequence, since $\nu(F_w(Y))=p_w$. The two sequences determine $x$ and $y$ (the boxes $R_w$ and the image boxes $F_w(Y)$ shrink to points), and under $\mu=\operatorname{Leb}\times\nu$ they are independent. So $(f,\mu)$ is isomorphic to a two-sided Bernoulli shift, and it is ergodic. By Birkhoff's theorem, for every continuous $\varphi$ the time averages converge to $\int\varphi\,d\mu$ at $\mu$-almost every point; by Fubini's theorem there is, for Lebesgue-almost every $x$, some $y_0$ for which the convergence holds at $(x,y_0)$. For any other $y$, the points $f^k(x,y)$ and $f^k(x,y_0)$ have the same base point and fiber points within $\bar\lambda^k$ of each other, so the averages agree.

\emph{Singularity.} Closed disjoint boxes cannot fill the connected set $Y$, so $\sigma=\sum_j\det\Lambda_j<1$; the set $f^n(Q\times Y)$ has volume $\sigma^n$, and $\mu$ is carried by $\bigcap_nf^n(Q\times Y)$, a set of volume zero.
\end{proof}

\subsection{Proof of Theorem~\ref{thm:rect}}
\label{app:rect:thm}

Write $S_\eps=\{y:|y-y_q|_\infty\le\eps\}$, $u_i(k)=\eps\lambda_i^{-k}$ for $K<i\le N$, and $s_J=\beta_1+\cdots+\beta_J$.

\emph{Step 0.} Since $\mu=\operatorname{Leb}\times\nu$ and $x_q$ is interior to its box, $\mu(B(\eps))=(2\eps)^K\nu(S_\eps)$ for small $\eps$.

\emph{Step 1.} Splitting the sum in $\nu=\sum_jp_j(F_j)_*\nu$ gives $\nu=p\,G_*\nu+(1-p)\rho$. Iterating $n$ times gives $\nu=(1-p)\sum_{k<n}p^k\,G^k_*\rho+p^n\,G^n_*\nu$, and since $p^n\to0$,
\[
\nu(S)=(1-p)\sum_{k\ge0}p^k\,\rho\bigl(G^{-k}S\bigr)\qquad\text{for every Borel set }S.
\]
The map $G$ fixes $y_q$ and multiplies $y_i-y_{q,i}$ by $\lambda_i$, so $G^{-k}S_\eps=\prod_{i}[y_{q,i}-u_i(k),\,y_{q,i}+u_i(k)]$, and $u_{K+1}(k)\le u_{K+2}(k)\le\cdots\le u_N(k)$.

\emph{Step 2: which exponents are active.} By Step~1, $\operatorname{supp}\nu=\{y_q\}\cup\bigcup_{k\ge0}G^k(\operatorname{supp}\rho)$; the union is closed because the sets $G^k(\operatorname{supp}\rho)$ shrink to $y_q$. A point of $X$ whose orbit tends to $q$ has a base orbit that tends to $x_q$; since the base map is affine and expanding near $x_q$, that base orbit is eventually equal to $x_q$. From then on the orbit is $(x_q,G^ny)$ with $y\in\operatorname{supp}\nu$, because $X=Q\times\operatorname{supp}\nu$, and $G^ny$ tends to $y_q$ at exactly the exponential rate $\beta_J=\ln\lambda_J$ when $y$ lies in
\[
D_J=\{y:\ \pi_J(y)=\pi_J(y_q),\ y_J\ne y_{q,J}\}.
\]
Since $G$ maps $D_J$ into itself, $\beta_J$ is active exactly when $\operatorname{supp}\rho$ meets $D_J$. The point $y_q$ is not in $\operatorname{supp}\rho$, which lies on the other image boxes. For $J=J^*$, the support of $\rho$ contains a point $y$ with $\pi_{J^*}(y)=\pi_{J^*}(y_q)$, and $y_{J^*}\ne y_{q,J^*}$, by the maximality of $J^*$ if $J^*<N$ and because $y\ne y_q$ if $J^*=N$; so $y\in D_{J^*}$. For $J>J^*$ the support of $\rho$ contains no point with $\pi_J(y)=\pi_J(y_q)$, so it misses $D_J$. For $K<J<J^*$, hypothesis (A) makes the support of $\pi_{J^*}\rho$, which is $\pi_{J^*}(\operatorname{supp}\rho)$, contain the part in the unit cube of a neighborhood of $\pi_{J^*}(y_q)$. That part contains a point that agrees with $\pi_{J^*}(y_q)$ in the coordinates before $J$ and differs from it in coordinate $J$ (which $\pi_{J^*}$ keeps; if $y_{q,J}$ is an end of $[0,1]$, move into the cube), and any point of $\operatorname{supp}\rho$ over it lies in $D_J$.

\emph{Step 3: upper bound.} The support of $\rho$ is compact and contains no point $y$ with $\pi_{J^*+1}(y)=\pi_{J^*+1}(y_q)$ (Step~2), so there is $g>0$ with $\max_{K<i\le J^*}|y_i-y_{q,i}|\ge g$ on it. Hence $\rho(G^{-k}S_\eps)=0$ unless $u_{J^*}(k)\ge g$, and in any case, by (A),
\[
\rho\bigl(G^{-k}S_\eps\bigr)\le\pi_{J^*}\rho\Bigl(\prod_{K<i<J^*}[y_{q,i}\pm u_i(k)]\Bigr)\le C\prod_{K<i<J^*}\min\bigl(2u_i(k),1\bigr).
\]

\emph{Step 4: lower bound.} If $u_{J^*}(k)\ge1$, then $u_i(k)\ge1$ for every $i\ge J^*$, and $G^{-k}S_\eps$ contains every $y\in Y$ with $|y_i-y_{q,i}|\le u_i(k)$ for $K<i<J^*$. So, by (A), $\rho(G^{-k}S_\eps)\ge c\prod_{K<i<J^*}\min(u_i(k),\delta)$, where $c$ bounds the density of $\pi_{J^*}\rho$ from below on the part in the unit cube of the $\delta$-neighborhood of $\pi_{J^*}(y_q)$; for $\delta\le1/2$, at least half of each interval $[y_{q,i}-\min(u_i(k),\delta),\,y_{q,i}+\min(u_i(k),\delta)]$ lies in $[0,1]$.

{%
\emph{Step 5: (A) forces $s_{J^*-1}>0$.} Let $\alpha=\prod_{K<i<J^*}\lambda_i$, the factor by which $G$ multiplies volumes in the coordinates kept by $\pi_{J^*}$ ($\alpha=1$ if $J^*=K+1$). Then $s_{J^*-1}=\ln\frac1p+\sum_{K<i<J^*}\ln\lambda_i=\ln\frac\alpha p$, so we have to show that $p<\alpha$. If $J^*=K+1$, the claim is $p<1$, which is true. So let $J^*\ge K+2$.

\emph{The measure $\pi_{J^*}\nu$ has a bounded density.} Choose a box $j\ne q$; there is one, because $p<1$. Let $E$ be a Borel set in the unit cube of the coordinates kept by $\pi_{J^*}$. In these coordinates $F_j$ is an affine map, which carries $E$ to a set $E_j$ of volume $\alpha_j\operatorname{Leb}(E)$, $\alpha_j=\prod_{K<i<J^*}\lambda_{j,i}$. Since $p_j(F_j)_*\nu\le(1-p)\rho$, and the density of $\pi_{J^*}\rho$ is at most a constant $C$ by (A),
\[
\pi_{J^*}\nu(E)\ \le\ \frac{1-p}{p_j}\,\pi_{J^*}\rho(E_j)\ \le\ \frac{1-p}{p_j}\,C\alpha_j\operatorname{Leb}(E).
\]
So $\pi_{J^*}\nu$ has a bounded density. Call the density $H_\nu$, and let $H_\rho$ be the density of $\pi_{J^*}\rho$.

\emph{The contradiction.} Write $\bar G$ for the action of $G$ on the coordinates kept by $\pi_{J^*}$. The identity $\nu=p\,G_*\nu+(1-p)\rho$ says that for almost every $z$ in the unit cube
\[
H_\nu(\bar Gz)=\frac p\alpha\,H_\nu(z)+(1-p)\,H_\rho(\bar Gz).
\]
Suppose that $p\ge\alpha$. Then $H_\nu(\bar Gz)\ge H_\nu(z)+(1-p)H_\rho(\bar Gz)$. By (A) there are $c>0$ and a box $V$ centered at $\pi_{J^*}(y_q)$ such that $H_\rho\ge c$ on the part $V'$ of $V$ in the unit cube, and $\bar G$ maps $V'$ into itself. Applying the inequality $n$ times we get $H_\nu(\bar G^nz)\ge n(1-p)c$ for almost every $z\in V'$. Since $n$ is arbitrary, $H_\nu$ is not bounded, a contradiction. So $p<\alpha$, \ie, $s_{J^*-1}>0$.

Since $s_J$ decreases in $J$ for $J\ge K$, we have $s_J>0$ for $K\le J<J^*$, and Lemma~\ref{lem:gen_ordering}(ii) gives $\Dim_{K+1}>\Dim_{K+2}>\cdots>\Dim_{J^*}$.

\emph{Step 6: the estimate.} \emph{Upper bound.} By Step~3 the $k$-th term of the sum in Step~1 is $0$ unless $u_{J^*}(k)=\eps\lambda_{J^*}^{-k}\ge g$, \ie, unless $k\ge k_0:=\ln(g/\eps)/|\beta_{J^*}|$, and
\[
p^k\rho\bigl(G^{-k}S_\eps\bigr)\ \le\ p^k\,C\prod_{K<i<J^*}2\eps\lambda_i^{-k}\ =\ C'\,\eps^{J^*-1-K}\Bigl(\frac p\alpha\Bigr)^k .
\]
By Step~5 these bounds form a geometric series with ratio $p/\alpha=e^{-s_{J^*-1}}<1$. The sum over $k\ge k_0$ is at most a constant times its first term, so
\[
\nu(S_\eps)\ \le\ C''\,\eps^{J^*-1-K}\,e^{-s_{J^*-1}k_0}\ =\ C'''\,\eps^{\,J^*-1-K+s_{J^*-1}/|\beta_{J^*}|}\ =\ C'''\,\eps^{\Dim_{J^*}-K}.
\]
\emph{Lower bound.} Keep only the term with $k=k_1$, the least integer with $u_{J^*}(k_1)\ge1$; so $k_1\le\ln(1/\eps)/|\beta_{J^*}|+1$. For $i<J^*$ we have $u_i(k_1)=u_{J^*}(k_1)(\lambda_{J^*}/\lambda_i)^{k_1}\to0$ as $\eps\to0$, so for small $\eps$ the minima in Step~4 are $u_i(k_1)$, and
\[
\nu(S_\eps)\ \ge\ (1-p)\,p^{k_1}\,c\prod_{K<i<J^*}\eps\lambda_i^{-k_1}\ =\ (1-p)\,c\,\eps^{J^*-1-K}e^{-s_{J^*-1}k_1}\ \ge\ c'\,\eps^{\Dim_{J^*}-K}.
\]
Step~0 finishes the proof.
\hfill$\square$

}

\subsection{Layered image boxes}
\label{app:rect:layered}

\begin{lem}[Uniform projection]
\label{lem:rect_uniform}
Suppose that, in some set of contracting coordinates, the projections of the image boxes fall into layers, each of which tiles the unit cube of those coordinates, and that $p_j=a_\ell\prod\lambda_{j,i}$ for every image box $j$ of layer $\ell$, the product taken over those coordinates, with $\sum_\ell a_\ell=1$. Then the projection of $\nu$ onto those coordinates is Lebesgue measure.
\end{lem}

\begin{proof}
Let $\pi$ be the projection and $\varphi_j$ the part of $F_j$ that acts on those coordinates, an affine map with diagonal linear part; since $F_j$ is diagonal, $\pi F_j=\varphi_j\pi$. The projection $m=\pi_*\nu$ satisfies $m=\sum_jp_j(\varphi_j)_*m$, and, as in Appendix~\ref{app:rect:measure}, this equation has exactly one solution among probability measures. Lebesgue measure solves it: $(\varphi_j)_*\operatorname{Leb}$ has density $1/\prod\lambda_{j,i}$ on the projection of image box $j$, so $\sum_jp_j(\varphi_j)_*\operatorname{Leb}$ has density $\sum_\ell a_\ell\sum_{j\in\ell}\mathbf 1_{\pi F_j(Y)}=\sum_\ell a_\ell=1$ almost everywhere, because each layer tiles.
\end{proof}

\begin{proof}[Proof of Proposition~\ref{prop:rect_layered}]
Lemma~\ref{lem:rect_uniform}, with the coordinates $y_{K+1},\dots,y_{N-1}$, gives the first claim. Write $\pi=\pi_N$. Then $\operatorname{Leb}=\pi_*\nu=p\,\pi_*(G_*\nu)+(1-p)\,\pi_*\rho$, and $\pi_*(G_*\nu)$ is Lebesgue measure carried affinely onto the projection of the image box of $q$, with density $1/\prod_{K<i<N}\lambda_i$ there; since $p/\prod_{K<i<N}\lambda_i=a_{\ell_q}$, the measure $\pi_*\rho$ has the density
\[
\frac{1-a_{\ell_q}\mathbf 1_{\pi G(Y)}}{1-p},
\]
which lies between $(1-a_{\ell_q})/(1-p)>0$ and $1/(1-p)$ (here $a_{\ell_q}<1$ because there are at least two layers). So the support of $\rho$ contains a point $y$ with $\pi_N(y)=\pi_N(y_q)$, $J^*=N$, and (A) holds. By Theorem~\ref{thm:rect} all $M$ contracting exponents are active and $\PWD(q)=\min_{K<J\le N}\Dim_J$. Finally
\[
s_{N-1}=\ln\frac1p+\sum_{K<i<N}\ln\lambda_i=\ln\frac{\prod_{K<i<N}\lambda_i}{p}=\ln\frac1{a_{\ell_q}}>0,
\]
and $s_J$ decreases in $J$, so $s_J>0$ for $J\le N-1$, and by Lemma~\ref{lem:gen_ordering}(ii) the $\Dim_J$ decrease in $J$; the minimum is $\Dim_N=(N-1)+s_{N-1}/|\beta_N|$.
\end{proof}

\begin{proof}[Proof of Proposition~\ref{prop:rect_cold}]
\emph{The exponents of $\mu$.} Let $H_p=-\sum_jp_j\ln p_j$ and $\chi_i=\sum_jp_j\ln\lambda_{j,i}<0$ for $K<i<N$. The expanding exponents of $\mu$ add up to $\int\ln|\det DT|\,d\mu=\sum_jp_j\ln(1/p_j)=H_p$, the contracting exponents are $\chi_{K+1},\dots,\chi_{N-1}$ and $\ln b$, and $\ln b<\chi_i$ because $b<\lambda_{j,i}$ on every image box. Since the image boxes of layer $\ell$ tile, $\sum_{j\in\ell}\prod_{K<i<N}\lambda_{j,i}=1$, so $\sum_{j\in\ell}p_j=a_\ell$ and
\[
H_p+\sum_{K<i<N}\chi_i=\sum_jp_j\ln\frac{\prod_{K<i<N}\lambda_{j,i}}{p_j}=\sum_\ell\Bigl(\sum_{j\in\ell}p_j\Bigr)\ln\frac1{a_\ell}=H_a\ge0 .
\]
List the exponents of $\mu$ in decreasing order. Their partial sums first increase and then decrease, and the sum of the first $N-1$ exponents is $H_a\ge0$. So none of the first $N-1$ partial sums is negative. The sum of all $N$ exponents, $H_a+\ln b$, is negative, for the following reason. Over almost every point of the projection there is one image box of each layer, and these $L$ image boxes have disjoint closed $y_N$-ranges of length $b$, so $Lb<1$, while $H_a\le\ln L$. Hence $H_a<\ln(1/b)$. So the Kaplan--Yorke dimension is $(N-1)+H_a/\ln(1/b)$.

{%
\emph{The density over one piece.} Let $\ell(j)$ be the layer of the image box $j$, and let $y$ be a point of the support of $\nu$. Since the image boxes are disjoint, $y$ determines an infinite sequence $j_1,j_2,\dots$ such that, for every $n$, $y\in F_w(Y)$ for the word $w=j_n\cdots j_2j_1$. The letter $j_1$ is the last box visited, so it is the last letter of $w$, and $F_w=F_{j_1}\circ F_{j_2}\circ\cdots\circ F_{j_n}$. Let $\lambda_{w,i}=\lambda_{j_1,i}\cdots\lambda_{j_n,i}$, and put
\[
A_n(y)=a_{\ell(j_1)}\,a_{\ell(j_2)}\cdots a_{\ell(j_n)} .
\]
The restriction of $\nu$ to $F_w(Y)$ is $p_w(F_w)_*\nu$. By Lemma~\ref{lem:rect_uniform} its projection onto $(y_{K+1},\dots,y_{N-1})$ has a constant density on the projection of $F_w(Y)$. The constant is $p_w/\prod_{K<i<N}\lambda_{w,i}=A_n(y)$, because $p_j=a_{\ell(j)}\prod_{K<i<N}\lambda_{j,i}$. Under $\nu$ the letters $j_1,j_2,\dots$ are independent, and each is $j$ with probability $p_j$ (Appendix~\ref{app:rect:measure}). So the layers $\ell(j_1),\ell(j_2),\dots$ are independent too, and each is $\ell$ with probability $\sum_{j\in\ell}p_j=a_\ell$. By the law of large numbers, for $\nu$-almost every $y$,
\begin{equation}
\label{eq:rect_layer_lln}
\frac1n\ln A_n(y)\;\to\;\sum_\ell a_\ell\ln a_\ell=-H_a\qquad(n\to\infty).
\end{equation}
Let $z=(x,y)$ be a point of $X$ for which Eq.~\eqref{eq:rect_layer_lln} holds; $\mu$-almost every point is of this kind. We bound the measure of the box of half-side $\eps$ about $z$, from below and from above. For each $\eps$ we choose a number $n$ such that $n/\ln(1/\eps)\to1/\ln(1/b)$ as $\eps\to0$.

\emph{Upper bound for the dimension.} Choose $n$ with $b^n\le\eps<b^{n-1}$. The box $F_w(Y)$ contains $y$, and its height in $y_N$ is $b^n\le\eps$. Its other sides exceed $\eps$ once $\eps$ is small, because every $\lambda_{j,i}$ with $i<N$ is larger than $b$. So the box of half-side $\eps$ about $z$ contains a part of $Q\times F_w(Y)$ that has $\mu$-measure at least $\eps^{K}\cdot\eps^{M-1}A_n(y)=\eps^{N-1}A_n(y)$. This box lies in the ball $B(z,\sqrt N\,\eps)$. Take logarithms and divide by $\ln\eps<0$. By Eq.~\eqref{eq:rect_layer_lln}, the upper pointwise dimension at $z$ is at most $(N-1)+H_a/\ln(1/b)=D_{\rm KY}$.

\emph{Lower bound for the dimension.} The image boxes are disjoint compact sets. Let $g_0>0$ be the smallest distance between two of them in the maximum norm. Let $n$ be the largest integer with $g_0b^{n-1}>\eps$. We claim that every point $y'$ of the support of $\nu$ with $|y-y'|_\infty\le\eps$ lies in $F_w(Y)$, for the same word $w$ of length $n$ as $y$. Suppose not. Then the sequences of $y$ and $y'$ differ for the first time at some letter $k\le n$. So $y=F_v(u)$ and $y'=F_v(u')$, where $v=j_{k-1}\cdots j_1$ and $u$, $u'$ lie in different image boxes. Hence $|u-u'|_\infty\ge g_0$. The map $F_v$ multiplies distances in every coordinate by at least $b^{k-1}$. So $|y-y'|_\infty\ge g_0b^{k-1}\ge g_0b^{n-1}>\eps$, a contradiction. By the claim, the box of half-side $\eps$ about $z$ has $\mu$-measure at most $(2\eps)^K\cdot(2\eps)^{M-1}A_n(y)=(2\eps)^{N-1}A_n(y)$. The ball $B(z,\eps)$ lies in this box. By Eq.~\eqref{eq:rect_layer_lln}, the lower pointwise dimension at $z$ is at least $(N-1)+H_a/\ln(1/b)=D_{\rm KY}$.

\emph{Coldness.} By Proposition~\ref{prop:rect_layered}, with $|\beta_N|=\ln(1/b)$, $\PWD(q)-D_{\rm KY}=\bigl(\ln(1/a_{\ell_q})-H_a\bigr)/\ln(1/b)$. This difference is positive exactly when $\ln(1/a_{\ell_q})>H_a$, and it exceeds $1$ exactly when $\ln(1/a_{\ell_q})-H_a>\ln(1/b)$.

}
\end{proof}

\subsection{The examples}
\label{app:rect:examples}

\emph{Example~\ref{ex:rect_five}.} The strip $[s_j,s_j+p_j)$ has length $p_j=a_\ell\lambda_j$: $0.05$, $0.2625$, $0.15$, $0.4875$, $0.05$, which add up to $1$. In $r$ the image boxes $P,B_q,Q$ cover $[0,0.2]$, $[0.2,0.8]$, $[0.8,1]$ and the image boxes $L,R$ cover $[0,0.35]$, $[0.35,1]$. In $h$ each image box has height $1/8$, from $d_j$ to $d_j+1/8$; the image boxes $P$ and $Q$, at the same height, are disjoint in $r$, and the others have their own heights. The fixed point of the strip $B_q$ is $x_q=0.3125/0.85=25/68$, and $r_q=0.2/0.4=1/2$, $h_q=0.85\cdot8/7=34/35$. The line $r=1/2$ crosses $R$ (Fig.~\ref{fig:rect_map}(b)). With $a=(1/4,3/4)$, $H_a\approx0.5623$, so $D_{\rm KY}\approx2+0.5623/2.0794\approx2.270$, which is the value given by the attractor's Lyapunov exponents $1.286$, $-0.723$ and $-2.079$.

\emph{Example~\ref{ex:rect_nine}.} Coordinates $(x,r,s,h)$, with
\[
f(x,r,s,h)=\Bigl(\frac{x-s_j}{p_j},\ \lambda^r_jr+c^r_j,\ \lambda^s_js+c^s_j,\ \frac h{16}+d_j\Bigr)
\]
on nine strips taken in the order of the table, and heights $d_j=i/7+0.04$, $i=0,\dots,6$:
\begin{center}\small
\begin{tabular}{lccccccc}
\hline
image box & layer & $\lambda^r$ & $\lambda^s$ & $c^r$ & $c^s$ & height $i$ & $p_j$\\
\hline
$C_1$ & 2 & 0.45 & 0.40 & 0 & 0 & 0 & 0.135\\
$A_1$ & 1 & 0.80 & 0.25 & 0 & 0 & 4 & 0.05\\
$C_2$ & 2 & 0.55 & 0.40 & 0.45 & 0 & 1 & 0.165\\
$A_2$ & 1 & 0.20 & 0.75 & 0.80 & 0 & 5 & 0.0375\\
$B_q$ & 1 & 0.60 & 0.50 & 0.20 & 0.25 & 6 & 0.075\\
$C_3$ & 2 & 0.45 & 0.60 & 0 & 0.40 & 2 & 0.2025\\
$A_3$ & 1 & 0.80 & 0.25 & 0.20 & 0.75 & 4 & 0.05\\
$C_4$ & 2 & 0.55 & 0.60 & 0.45 & 0.40 & 3 & 0.2475\\
$A_4$ & 1 & 0.20 & 0.75 & 0 & 0.25 & 5 & 0.0375\\
\hline
\end{tabular}
\end{center}
Layer~1 ($a_1=1/4$) is the central image box $B_q$ with four image boxes around it, and layer~2 ($a_2=3/4$) is a $2\times2$ grid; each tiles the square of $(r,s)$, and $p_j=a_\ell\lambda^r_j\lambda^s_j$ (Fig.~\ref{fig:rect_nine}). Image boxes at the same height are disjoint in $(r,s)$. The fixed point is $q=(0.3875/0.925,\,1/2,\,1/2,\,0.957)\approx(0.419,\,0.5,\,0.5,\,0.957)$, with $\beta_1=\ln(1/0.075)\approx2.590$, $\beta_2=\ln0.6$, $\beta_3=\ln0.5$ and $\beta_4=\ln(1/16)$, so $\Dim_2=1+\beta_1/|\beta_2|\approx6.07$, $\Dim_3=2+\ln8/\ln2=5$ and $\Dim_4=3+\ln4/\ln16=7/2$. The point $(r_q,s_q)$ lies in $B_q$ and in $C_4$, so the line through $q$ in the direction of $h$ crosses $C_4$. Computed numerically without sampling, $\mu(B(\eps))/\eps^{7/2}$ stays between $3.0$ and $11.5$ for $10^{-12}\le\eps\le0.1$.

\emph{How $\mu(B(\eps))$ is computed.} By Step~0, $\mu(B(\eps))=(2\eps)^K\nu(S_\eps)$, and $\nu(S_\eps)$ is computed from $\nu=\sum_jp_j(F_j)_*\nu$ by pulling the box $S_\eps$ back through every branch. A pulled-back box that covers the whole range of the last coordinate has mass equal to the product of its other sides, by Lemma~\ref{lem:rect_uniform}; the remaining boxes are pulled back further, and the mass left unresolved gives a bracket. No orbit is sampled.

\subsection{Strips mapped into the interval}
\label{app:rect:into}

Let $K=1$, and let the base map $T$ be affine on each of finitely many intervals $I_j$, $T(x)=\sigma_jx+t_j$ with $|\sigma_j|>1$, with range $T(I_j)$ any subinterval of $[0,1]$; the fiber maps $F_j$ are as in Definition~\ref{defn:rect}, and the image boxes are pairwise disjoint. By Lasota and Yorke~\cite{lasotayorke1973}, $T$ has an absolutely continuous invariant probability measure, whose density $h$ has bounded variation and so is bounded above. Suppose $h$ is unique. The invariant measure of $f$ that projects to $h\,dx$ is $\mu=\int h(x)\,\nu_x\,dx$, where now the measure in the fiber depends on the base point:
\[
\nu_x=\sum_{j:\,x\in T(I_j)}w_j(x)\,(F_j)_*\nu_{T_j^{-1}x},\qquad w_j(x)=\frac{h(T_j^{-1}x)}{|\sigma_j|\,h(x)} ;
\]
the weights add up to $1$ because $h$ is invariant, and the family $\{\nu_x\}$ is the unique fixed point of this recursion, which contracts the largest Wasserstein distance over $x$. This $\mu$ is the physical measure. For a piecewise expanding map of the interval, Lebesgue-almost every point is typical for one of the finitely many ergodic absolutely continuous invariant measures~\cite{boyarskygora1997}; since $h$ is unique, Lebesgue-almost every base point is typical for $h\,dx$, and points on one fiber approach one another, as in Proposition~\ref{prop:rect_measure}. Let $q=(x_q,y_q)$ be a fixed point with $x_q$ interior to its interval $I_q$, let $p=1/|\sigma_q|$ and $G=F_q$, and order the contracting coordinates as in Section~\ref{subsec:rect}. For $x$ near $x_q$ let $\rho_x$ be the part of $\nu_x$ on the image boxes other than the image box of $q$, normalized, so that $\nu_x=w_q(x)\,G_*\nu_{T_q^{-1}x}+(1-w_q(x))\,\rho_x$.

\begin{theorem}[Strips mapped into the interval]
\label{thm:rect_into}
Suppose that, on a neighborhood $U$ of $x_q$, (i) $h$ is bounded above and below by positive constants and is continuous at $x_q$; and (ii) for every $x\in U$ the rest measure $\rho_x$ satisfies (A) of Theorem~\ref{thm:rect}, with the same $J^*$ and the same constants, and its support stays a fixed distance $g>0$ from the points $y$ with $\pi_{J^*+1}(y)=\pi_{J^*+1}(y_q)$. Then the conclusions of Theorem~\ref{thm:rect} on the size of $\mu(B(\eps))$ hold: $\Dim_2>\Dim_3>\cdots>\Dim_{J^*}$, and $\mu(B(\eps))$ lies between two positive multiples of $\eps^{\Dim_{J^*}}$, so $\PWD(q)=\Dim_{J^*}$.
\end{theorem}

\begin{proof}
Let $x\in U$ and $x_k=T_q^{-k}x$, which tends to $x_q$ and stays in $U$. Iterating the splitting of $\nu_x$ along these points gives
\[
\nu_x(S)=\sum_{k\ge0}W_k\,\bigl(1-w_q(x_k)\bigr)\,\rho_{x_k}\bigl(G^{-k}S\bigr),\qquad W_k=\prod_{i<k}w_q(x_i)=\frac{h(x_k)}{h(x)}\,p^k,
\]
since the product telescopes. By (i), $W_k$ lies within constant factors of $p^k$, the weight of Step~1 of Appendix~\ref{app:rect:thm}, and $w_q(x_k)\to p<1$, so $1-w_q(x_k)$ stays away from $0$ (shrinking $U$ if necessary: $w_q(x)=p\,h(T_q^{-1}x)/h(x)$, and $h$ is continuous and positive at $x_q$). By (ii), Steps~3 and~4 of that proof hold for every $\rho_{x_k}$ with the same constants.

Step~5 of that proof, the inequality $p<\alpha$, needs a new argument, because now the measures $\nu_x$ depend on $x$. Let $J^*\ge3$, and suppose that $p\ge\alpha$. We may take $U$ to be an interval centered at $x_q$.

\emph{(a) For every $x\in U$ the measure $\pi_{J^*}\nu_x$ has no bounded density.} By (A) the density of $\pi_{J^*}\rho_{x_k}$ is at least $c>0$ on the part $V'$ in the unit cube of a box $V$ centered at $\pi_{J^*}(y_q)$. So the $k$-th term of the sum contributes to $\pi_{J^*}\nu_x$ a density of at least a constant times $p^k\alpha^{-k}\ge1$ on $\bar G^k(V')$. The sets $\bar G^k(V')$ decrease as $k$ grows. So on $\bar G^n(V')$ the first $n+1$ terms together give a density of at least a constant times $n+1$.

\emph{(b) For some $x_0\in U$ the measure $\pi_{J^*}\nu_{x_0}$ has a bounded density.} Since $h>0$ on $U$, the orbit of almost every point of $U$ returns to $U$ infinitely often (Poincar\'e's recurrence theorem). Take such a point $x_0\ne x_q$. The branch $T_q$ multiplies the distance to $x_q$ by $|\sigma_q|>1$, so the orbit cannot return to $U$ at arbitrarily late times by using the branch $T_q$ alone. So there is a time $n$ with $T^nx_0\in U$ such that some step before the time $n$ uses another branch. Let $i\le n$ be the time just after the last such step. From the time $i$ to the time $n$ only $T_q$ is used, so $T^ix_0$ is at least as close to $x_q$ as $T^nx_0$ is, and $T^ix_0\in U$. The trajectories that start over $x_0$ and arrive over $T^ix_0$ after these $i$ steps form a part of the rest measure over $T^ix_0$: $\rho_{T^ix_0}\ge c\,(F_w)_*\nu_{x_0}$, where $w$ is the word of the $i$ boxes visited and $c>0$. As in Step~5 of that proof, the upper bound in (A) for $\rho_{T^ix_0}$ gives a bounded density for $\pi_{J^*}\nu_{x_0}$.

Statements (a) and (b) contradict each other, so $p<\alpha$. Step~6 of that proof now applies with the weights $W_k$ in place of $p^k$, and $\nu_x(S_\eps)$ lies between two positive multiples of $\eps^{\Dim_{J^*}-1}$, uniformly for $x$ near $x_q$. Finally $\mu(B(\eps))=\int_{|x-x_q|\le\eps}h(x)\,\nu_x(S_\eps)\,dx$, and $h$ is bounded above and below there.
\end{proof}

\begin{lem}[The base density]
\label{lem:rect_h}
(a) If every slope exceeds $2$ in absolute value and $x_q$ is interior to every range, then $h$ is unique and bounded below by a positive constant near $x_q$. (b) The density $h$ is continuous at every point that is not of the form $T^n(e)$ with $e$ an end of a range and $n\ge0$.
\end{lem}

\begin{proof}
(a) Let $h$ be the density of an ergodic absolutely continuous invariant probability measure, and $I$ an interval on which $h\ge\eta>0$; one exists because $h$ has bounded variation. If an interval contains no whole interval $I_j$, it contains at most one end of the $I_j$, so one of its two parts, of at least half its length, lies in one $I_j$, and the image of that part is longer than the interval by the factor $|\sigma_j|/2>1$. Repeating, some image of $I$ contains a whole $I_j$ after finitely many steps, and then the next image contains $T(I_j)$, a neighborhood of $x_q$. Since $h(x)=\sum_{T_jz=x}h(z)/|\sigma_j|$, each step keeps $h$ bounded below on the image, by the previous bound divided by the largest slope; so $h$ is bounded below on a neighborhood of $x_q$. Two ergodic measures whose densities are positive on the same interval are not mutually singular, so they are equal.
(b) Let $E$ be the set of the points $T^n(e)$; then $T(E)\subset E$. Let $J(y)$ be the jump of $h$ at $y$, so that $\sum_y|J(y)|$ is at most the variation of $h$. If $y\notin E$, then $y$ is not an end of a range, every preimage $z$ of $y$ is interior to its interval and lies outside $E$, and near $y$ the invariance equation $h(y')=\sum_jh(T_j^{-1}y')/|\sigma_j|$ runs over the same branches $j$ for every $y'$, which gives $|J(y)|\le\sum_j|J(T_j^{-1}y)|/|\sigma_j|$. Every $z$ has one image, so adding over $y\notin E$ gives $\Sigma\le\Sigma/\min_j|\sigma_j|$ for $\Sigma=\sum_{y\notin E}|J(y)|$, and $\Sigma=0$.
\end{proof}

So condition (i) holds whenever every slope exceeds $2$, $x_q$ is interior to every range, and no end of a range is eventually mapped onto $x_q$. The slopes larger than $2$ are used to make every ergodic component contain a whole interval $I_j$; with slopes $\pm2$ the invariant density can vanish near $x_q$ although $x_q$ is interior to every range. For example, on the intervals $[0,0.2)$, $[0.2,0.4)$, $[0.4,0.6)$, $[0.6,1]$ let $T(x)=0.55-2x$, $0.15+2(x-0.2)$, $0.3+2(x-0.4)$, $0.2+2(x-0.6)$; the ranges $[0.15,0.55]$, $[0.15,0.55]$, $[0.3,0.7]$, $[0.2,1]$ all contain $1/2$ in their interiors, but $[0.15,0.25]$ is mapped onto itself by two branches of slope $\pm2$, and almost every orbit enters it (the map is Markov on the twenty intervals of length $0.05$), so normalized Lebesgue measure on $[0.15,0.25]$ is the only absolutely continuous invariant measure, and its density vanishes near the fixed point $1/2$ of the third branch (Fig.~\ref{fig:rect_slope2}).

\begin{figure}[!tbp]
\centering
\includegraphics[width=0.45\textwidth]{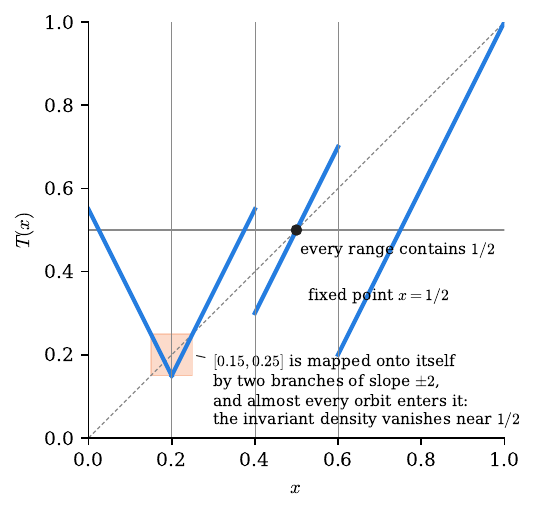}
\caption[With slopes $\pm2$ the invariant density can vanish at $x_q$]{\label{fig:rect_slope2}{\bf\BF With slopes $\pm2$ the invariant density can vanish at $x_q$.} {The base map of Appendix~\ref{app:rect:into} with four branches of slope $\pm2$. Every range contains $1/2$ in its interior, but the interval $[0.15,0.25]$ (shaded) is mapped onto itself by two branches and almost every orbit enters it, so the only absolutely continuous invariant measure is normalized Lebesgue measure on $[0.15,0.25]$, whose density vanishes near the fixed point $1/2$.}}
\end{figure}

\medskip\noindent{\bf\BF Condition (ii): layered weights.} Write $\pi$ for the projection onto the first $M-1$ contracting coordinates. If, for every $x$, the image boxes $j$ with $x\in T(I_j)$ fall into layers that tile $[0,1]^{M-1}$ under $\pi$, with $w_j(x)=a_\ell(x)\prod_{1<i<N}\lambda_{j,i}$ for $j$ in layer $\ell$, then $\pi_*\nu_x$ is Lebesgue measure for every $x$: the computation of Lemma~\ref{lem:rect_uniform} shows that the recursion for $\pi_*\nu_x$ keeps Lebesgue measure, and its fixed point is unique. If, moreover, the layers other than the layer of the image box of $q$ keep a total weight bounded below near $x_q$, then (ii) holds with $J^*=N$, as in the proof of Proposition~\ref{prop:rect_layered}, and Theorem~\ref{thm:rect_into} gives $\PWD(q)=\Dim_N$ when (i) holds. Condition (i) holds, for instance, when every range is exactly one interval $E_t$ of a fixed partition and every $I_j$ lies in one $E_u$: then $h$ is constant on each $E_t$, the weights are constant on each $E_t$, and the image boxes over $E_t$ need only be layered with these weights. Lebesgue measure need not be invariant.

\emph{An example with images on a partition.} Let $E_1=[0,1/2)$ and $E_2=[1/2,1]$, $N=3$, and seven strips, in this order: $A_1=[0,0.375)$, slope $4/3$, onto $E_1$; $L=[0.375,0.41875)$ and $R=[0.41875,0.5)$, onto $E_2$; $P=[0.5,0.525)$, $B_q=[0.525,0.6)$ and $Q=[0.6,0.625)$, onto $E_2$; and $A_2=[0.625,1]$, slope $4/3$, onto $E_1$, all increasing. The image boxes $P,L,B_q,R,Q$ are those of Example~\ref{ex:rect_five} in $r$; the image boxes $A_1$ and $A_2$ cover $[0,0.75]$ and $[0.75,1]$ in $r$; every image box has height $1/8$, at the levels $i/6+0.02$ with $i=3,1,0,2,5,2,4$ for $A_1,L,R,P,B_q,Q,A_2$. The base is a mixing Markov map, and its invariant density is $h=3/2$ on $E_1$ and $h=1/2$ on $E_2$, so Lebesgue measure is not invariant. Over $E_2$ the weights are $w_L=0.2625$, $w_R=0.4875$, $w_P=w_Q=0.05$ and $w_{B_q}=0.15$, those of Example~\ref{ex:rect_five}; over $E_1$ they are $w_{A_1}=3/4$ and $w_{A_2}=1/4$, one layer. The fixed point $q=(9/17,\,1/2,\,0.975)$ has the exponents of Example~\ref{ex:rect_five}, and $\PWD(q)=\Dim_3=8/3$, proved. The fixed point $q$ is also \ACTIVE. Every strip lies in one $E_u$ and is mapped onto one $E_t$, so the recursion for the measures $\nu_x$ keeps measures that are constant on $E_1$ and on $E_2$, and its fixed point, which is unique, is constant there: $\nu_x=\nu_{x_q}$ for every $x\in E_2$. Since $h$ is constant on $E_2$ too, near $q$ the attractor is the product of an interval and $\operatorname{supp}\nu_{x_q}$, and Step~2 of the proof of Theorem~\ref{thm:rect} applies unchanged, with $\rho_{x_q}$ in place of $\rho$: $\beta_2$ and $\beta_3$ are active, and $\PWD(q)=\Dim_3=\min\{\Dim_2,\Dim_3\}$. Computed numerically without sampling, $\mu(B(\eps))/\eps^{8/3}$ stays between $0.54$ and $2.2$ for $10^{-12}\le\eps\le0.03$ (Fig.~\ref{fig:rect_general}(c)).

{%
\medskip\noindent{\bf\BF Overlapping images: condition (ii) can fail.} In general the density $h$ has jumps at the points $T^n(e)$, so the weights $w_j(x)$ change with $x$ even where the covering strips do not, and the projection of $\nu_x$ is no longer exactly uniform. The projections are like the invariant measures of the fat baker's transformations of Alexander and Yorke~\cite{alexanderyorke1984}, with weights that depend on $x$. We study one example, the \emph{test map} of Fig.~\ref{fig:rect_general}(a). It has the strips and image boxes of Example~\ref{ex:rect_five}. The strips $L$ and $B_q$ are still stretched onto $[0,1]$, but $P$ is stretched onto $[0,0.3]$, $R$ onto $[0.05,0.95]$ and $Q$ onto $[0.1,1]$. Put $v_j=1/\sigma_j$ (length of the strip divided by length of its range):
\begin{center}\small
\begin{tabular}{lccccc}
\hline
strip & $P$ & $L$ & $B_q$ & $R$ & $Q$\\
\hline
$v_j$ & $1/6$ & $21/80$ & $3/20$ & $13/24$ & $1/18$\\
$\lambda_j$ (contraction in $r$) & $0.2$ & $0.35$ & $0.6$ & $0.65$ & $0.2$\\
image box in $r$ & $[0,0.2]$ & $[0,0.35]$ & $[0.2,0.8]$ & $[0.35,1]$ & $[0.8,1]$\\
\hline
\end{tabular}
\end{center}
For the test map we prove five statements.

\emph{(a) Condition (i) holds.} Lemma~\ref{lem:rect_h}(a) does not apply (strip $R$ has slope $24/13<2$, and the range of $P$ misses $x_q$), but its proof works with small changes. If an interval contains no whole strip, it meets at most two strips, which are neighbors. The sum of $v_j$ over two neighbors is at most $v_{B_q}+v_R<0.7$, so one of the two parts of the interval has an image that is longer than the interval by a factor of at least $1/0.7$. Repeating, some image contains a whole strip. After at most three more steps an image is all of $[0,1]$: the ranges of $L$ and $B_q$ are $[0,1]$, the ranges of $R$ and $Q$ contain $B_q$, and the range $[0,0.3]$ of $P$ contains the part $[0.05,0.3]$ of $L$, whose image contains $B_q$. As in the proof of the lemma, $h$ is unique, and $h$ is bounded below by a positive constant on $[0,1]$. Finally, $h$ is continuous at $x_q=25/68$ by Lemma~\ref{lem:rect_h}(b). Indeed, the denominators of the ends of the ranges, of the slopes $6,\frac{80}{21},\frac{20}3,\frac{24}{13},18$ and of the constants $t_j$ in $T(x)=\sigma_jx+t_j$ contain only the primes $2,3,5,7,13$. So the denominators of the points $T^n(e)$ contain only these primes, while $68=4\cdot17$.

\emph{Histories.} For $E\subset[0,1]$ let $m_x(E)=h(x)\,\nu_x(\{(r,h'):r\in E\})$, the distribution of $r$ over the base point $x$, with total mass $h(x)$; and let $\varphi_j(r)=\lambda_jr+c_j$. The recursion for $\nu_x$ becomes
\[
m_x=\sum_{j:\,x\in T(I_j)}v_j\,(\varphi_j)_*m_{T_j^{-1}x}.
\]
Iterating, we go back in time. A \emph{history} of $x$ is a sequence of strips $j_1,\dots,j_n$ such that $x$ is in the range of $j_1$, $x_1=T_{j_1}^{-1}x$ is in the range of $j_2$, $x_2=T_{j_2}^{-1}x_1$ is in the range of $j_3$, and so on. The history contributes to $m_x$ the mass $v_{j_1}\cdots v_{j_n}h(x_n)$, spread over the interval $\varphi_{j_1}\cdots\varphi_{j_n}([0,1])$ of length $\lambda_{j_1}\cdots\lambda_{j_n}$.

\emph{(b) A lower bound for the mass near every $r$.} Let $t=\ln(13/24)/\ln0.65\approx1.423$. We claim that there is $c>0$ such that $m_x([r-l,r+l])\ge c\,l^{t}$ for all $x\in[0.05,0.95]$, $r\in[0,1]$ and $0<l\le1$. Follow $r$ back in time through the image boxes $L$ and $R$, which cover $[0,0.35]$ and $[0.35,1]$. The strips chosen form a history of $x$, because the ranges of $L$ and $R$ contain $[0.05,0.95]$ and the strips $L$ and $R$ lie in $[0.05,0.95]$. Stop as soon as the interval of the history, which contains $r$, has length at most $l$. The mass of the interval is at least the product of the $v_j$ times the minimum of $h$. Now $v_R=0.65^{t}$ by the definition of $t$, and $v_L=0.2625>0.35^{t}\approx0.224$. So the product of the $v_j$ is at least the $t$-th power of the product of the $\lambda_j$, hence at least $(0.35\,l)^{t}$.

\emph{(c) $\beta_2$ and $\beta_3$ are active.} For $r=1/2$ the history in (b) starts with $R$, since $1/2>0.35$. So for all $x$ near $x_q$ the points of the image box $R$ with $|r-\frac12|\le l$ have $\nu_x$-measure at least a constant times $l^{t}$. Hence the attractor, which is closed, contains a point of the image box $R$ over $x_q$ with $r=\frac12=r_q$, and $\beta_3$ is active. With $r=0.9$ in place of $1/2$ we get a point of the attractor over $x_q$ with $r\ne r_q$, and $\beta_2$ is active.

\emph{(d) Condition (ii) fails.} We show that the projection to $r$ of the rest measure $\rho_x$, for $x$ near $x_q$, has no bounded density on any neighborhood of $r_q=1/2$. Take the history of (b) for $r=1/2$ and a small $l$; it starts with $R$, so it belongs to the rest measure. Continue it with $L$, and then with $n$ more steps, each of which is $P$ or $L$, in any order. Such a continuation is possible: the range of $L$ is $[0,1]$, the step $L$ leads from a base point in $[0.05,0.95]$ to a base point in $[0,0.3]$, and from a point of $[0,0.3]$ the steps $P$ and $L$ lead back into $[0,0.3]$, which is the range of $P$. Both $\varphi_P$ and $\varphi_L$ fix $r=0$ and contract by at least the factor $0.35$, so the last $n$ steps put their mass into $[0,0.35^{n}]$. The total weight of the $2^n$ choices is $(v_P+v_L)^n=(103/240)^n$. So an interval whose length is a constant times $0.35^{n}$, within $l$ of $1/2$, has mass at least a constant times $(103/240)^n$, with constants that do not depend on $n$. Since $103/240>0.35$, the ratio of mass to length tends to $\infty$ as $n\to\infty$.

\emph{(e) Bounds for the pointwise dimension at $q$.} We first show that $m_x(J)\le C|J|^{s}$ for every $x$ and every interval $J\subset[0,1]$, where $s\approx0.6547$ is the solution of
\[
\frac{v_P}{0.2^{\,s}}+\frac{v_L}{0.35^{\,s}}=1 .
\]
Apart from the ends of the image boxes, each $r\in[0,1]$ lies in exactly two image boxes: $P,L$ or $B_q,L$ or $B_q,R$ or $Q,R$, from left to right. The sum of $v_j\lambda_j^{-s}$ over the pair is $1$, $0.73$, $0.93$ or $0.88$, so it is at most $1$. Let $l=|J|$, and stop every history as soon as the product of its $\lambda_j$ is at most $l$; the product is then larger than $0.2\,l$. For a fixed $r$, consider the stopped histories whose interval contains $r$. By induction on the steps, the sum of $v_{j_1}\cdots v_{j_n}(\lambda_{j_1}\cdots\lambda_{j_n})^{-s}$ over them is at most $1$, so the sum of $v_{j_1}\cdots v_{j_n}$ is at most $l^{s}$. An interval that is longer than $0.2\,l$ and meets $J$ contains a point of a grid of spacing $0.1\,l$ that is within $l$ of $J$. There are fewer than $40$ such points, and we can choose the grid so that it contains none of the countably many ends of intervals. So $m_x(J)\le40\,l^{s}\max h$.

Now we follow the proof of Theorem~\ref{thm:rect_into}: $\nu_x(S_\eps)$ is a sum over $k$ of the terms $W_k(1-w_q(x_k))\rho_{x_k}(G^{-k}S_\eps)$ with $W_k$ of order $0.15^{k}$, and $G^{-k}S_\eps$ is the set of points with $|r-\frac12|\le\eps\,0.6^{-k}$ whose height is within $8^k\eps$ of the height of $q$. The other image boxes have a positive distance in height from $q$, so only the terms with $8^k\eps$ larger than some constant count, and when $8^k\eps\ge1$ the condition on the height holds everywhere. By (b) and the bound just proved, the projection of $\rho_{x_k}$ gives $|r-\frac12|\le l$ a mass between $c\,l^{t}$ and $C\,l^{s}$. Since $0.15/0.6^{s}<1$, the upper bounds form a geometric series, and the first term, with $k\approx\ln(1/\eps)/\ln8$, decides. For the lower bound we keep that term alone. Including the factor $\eps$ from the coordinate $x$, we get
\[
c'\,\eps^{D(t)}\le\mu\bigl(B(\eps)\bigr)\le C'\,\eps^{D(s)},\qquad D(z)=1+z+\frac{\ln(0.6^{z}/0.15)}{\ln8},\qquad D(s)\approx2.406,\quad D(t)\approx2.986 .
\]
So the lower pointwise dimension at $q$ is at least $2.40$ and the upper pointwise dimension at $q$ is at most $2.99$. A bounded density would give $z=1$ and $D(1)=8/3=\Dim_3$.

\emph{(f) $q$ is cold.} The $5^n$ image boxes of $f^n$ have height $8^{-n}$ and widths in $r$ whose sum is $(\sum_j\lambda_j)^n=2^n$. An interval of length $\lambda$ is covered by at most $8^n\lambda+1$ intervals of length $8^{-n}$. So the attractor is covered by at most $8^n\,(8^n2^n+5^n)\le2\cdot128^n=2\cdot8^{7n/3}$ cubes of side $8^{-n}$. Let $\eta>0$. The cubes of mass less than $8^{-(7/3+\eta)n}$ have total mass at most $2\cdot8^{-\eta n}$, and the sum over $n$ is finite. By the Borel--Cantelli lemma, $\mu$-almost every point lies in such a cube for only finitely many $n$. So at $\mu$-almost every point the upper pointwise dimension is at most $7/3\approx2.33$, which is less than the lower bound $2.40$ at $q$.

\emph{What is numerical.} For the test map the value $\PWD(q)=\Dim_3=8/3$ is numerical. The density $h$, computed as a step function, ranges from $0.45$ to $1.12$ (Fig.~\ref{fig:rect_general}(b)); the projected rest measure gives $[r_q-l,r_q+l]$ a mass between $0.91\cdot2l$ and $1.00\cdot2l$ for $10^{-5}\le l\le10^{-1}$, at $x_q$ and at $x_q\pm10^{-3}$; and $\mu(B(\eps))/\eps^{8/3}$ stays between $1.27$ and $4.96$ for $10^{-9}\le\eps\le0.1$ (Fig.~\ref{fig:rect_general}(c)). So on intervals centered at $r_q$, over the computed range, the rest measure behaves as if it had a bounded density, although by (d) it has none.

}

\medskip\noindent{\bf\BF What is proved for every choice of ranges.} Let $N=3$, assume (i), and let $y_q$ be interior to its image box. Then
\[
c\,\eps^{\Dim_2}\le\mu\bigl(B(\eps)\bigr)\le C\,\eps^{1+\beta_1/|\beta_3|},
\]
so the lower pointwise dimension at $q$ is at least $1+\beta_1/|\beta_3|$ and the upper pointwise dimension at $q$ is at most $\Dim_2$ ($1.91$ and $4.71$ for the test map, for which (e) above gives the better bounds $2.40$ and $2.99$). Lower bound: for $|x-x_q|\le\eps$ and $\lambda_2^k\le\eps$, the image box $G^k(Y)$ lies in $S_\eps$ and carries the weight $W_k\ge c\,p^k$. Upper bound: the other image boxes keep a distance $g>0$ from $y_q$, so the box pulled back $k$ times along the branch of $q$ meets the rest measures only once $\eps\lambda_3^{-k}\ge g$, and the weights $W_k$ from there on add up to at most a constant times $p^k$.

}

{%
\section{Proofs that stable exponents are passive: Lorenz and Lorenz 1996}
\label{app:passive}

This appendix proves Proposition~\ref{prop:lorenz_passive}, for the origin $O$ of the Lorenz system, and Proposition~\ref{prop:l96_passive}, for the steady state $x^*$ of the Lorenz 1996 system. Both proofs use the same idea. For each system there are a function, $M$ or $E$, that is $0$ at the steady state, and a number $c>0$, such that the product of $e^{ct}$ and the function changes in only one direction along every trajectory: $e^{ct}M$ never decreases, and $e^{ct}E$ never increases. On a trajectory that approaches the steady state faster than at the exponential rate $-c$, the product tends to $0$ as $t\to\infty$; on a trajectory in a bounded invariant set the function is bounded, so the product tends to $0$ as $t\to-\infty$. It follows that the function has opposite signs on the two kinds of trajectories, so the surface on which the function is $0$ separates the two kinds. Hence every stable exponent less than $-c$ is passive. For Lorenz $c=b=8/3$, and for Lorenz 1996 $c=1$. In both systems $-c$ is the weakest stable exponent, so only the weakest stable exponent can be active.

\subsection{The Lorenz origin}
\label{app:passive:lorenz}

\begin{proof}[Proof of Proposition~\ref{prop:lorenz_passive}]
Let $M$ be the height above the surface $\zz=\xx^2/20$:
\[
M(\xx,\yy,\zz):=\zz-\frac{\xx^{2}}{20}=\zz-\frac{\xx^{2}}{2\sigma}.
\]
Along a solution, $\dot\zz=\xx\yy-b\zz$ and $\frac{d}{dt}\frac{\xx^2}{2\sigma}=\frac{\xx\dot\xx}{\sigma}=\xx\yy-\xx^2$, so $\dot M=\xx^2-b\zz=-bM+\bigl(1-\frac b{2\sigma}\bigr)\xx^2$. Hence
\begin{equation}
\label{eq:Mdot}
\frac{d}{dt}\bigl(e^{bt}M\bigr)=\Bigl(1-\frac b{2\sigma}\Bigr)e^{bt}\xx^{2}=\frac{13}{15}\,e^{bt}\xx^{2}\ \ge\ 0 ,
\end{equation}
so $e^{bt}M$ never decreases along a solution. We also need the following fact: on a trajectory other than $O$, there is no time interval throughout which $M=0$. Indeed, if $M=0$ throughout an interval, then $\xx=0$ there by Eq.~\eqref{eq:Mdot}, so $\dot\xx=0$ gives $\yy=0$, and $M=0$ gives $\zz=0$. So the trajectory is $O$.

\smallskip\noindent\emph{$W^{ss}(O)$ lies below the surface.} Let $p\ne O$ be a point of $W^{ss}(O)$, and evaluate $M$ along the trajectory of $p$. As $t\to\infty$ the trajectory approaches $O$ at the exponential rate $\beta_3$. Since $\beta_1>0$ and $\beta_1+\beta_3=-(\sigma+1)=-11$, we have $\beta_3<-11<-b$. So $M$ decays faster than at the exponential rate $b$, \ie, $e^{bt}M\to0$ as $t\to\infty$. A function that never decreases and tends to $0$ as $t\to\infty$ is never positive, so $M\le0$ at all times. If $M$ were $0$ at some time, then $M$ would be $0$ at all later times, which the fact above excludes. So $M<0$ at all times.

\smallskip\noindent\emph{Bounded invariant sets lie above the surface.} Let $p\ne O$ be a point of a bounded invariant set. The trajectory of $p$ stays in the set for all time, backward as well as forward, so $M$ is bounded along the trajectory, and $e^{bt}M\to0$ as $t\to-\infty$. A function that never decreases and tends to $0$ as $t\to-\infty$ is never negative, so $M\ge0$ at all times. If $M$ were $0$ at some time, then $M$ would be $0$ at all earlier times, which the fact above excludes. So $M>0$ at all times.

\smallskip\noindent\emph{Conclusions.} An attractor is bounded and invariant. So if an attractor contains $O$, no point of the attractor other than $O$ lies in $W^{ss}(O)$, \ie, $\beta_3$ is passive. Since at least one stable exponent is active (Section~\ref{subsec:active_eigenvectors}), $\beta_2$ is active. For $\rho=28$ the attractor contains $O$, and these two facts are Assumption~$\cA$.

Finally, let $p\ne O$ be a point of $W^{ss}(O)$, and suppose that the trajectory of $p$ is bounded in backward time. A bounded solution of a differential equation can always be continued, so the solution exists for all time, and the solution tends to $O$ as $t\to\infty$. So the whole trajectory is a bounded invariant set, which lies above the surface. But the trajectory lies below the surface, a contradiction.
\end{proof}

\noindent Part of the proposition is known: Giacomini and Neukirch~\cite{GiacominiNeukirch1997} proved, with the same function $M$, that the attractor lies in the region $\zz\ge\xx^{2}/20$.

\subsection{The steady state of the Lorenz 1996 system}
\label{app:passive:l96}

\begin{proof}[Proof of Proposition~\ref{prop:l96_passive}]
Let $\|\cdot\|$ be the Euclidean norm and $E(x)=\frac12\bigl(\|x\|^2-\|x^*\|^2\bigr)$, so $E(x^*)=0$. In the sum $\sum_ix_i\dot x_i$ the terms of degree three cancel, so along a trajectory $\dot E=-\|x\|^2+8\sum_ix_i$. Since $\|x-x^*\|^2=\|x\|^2-16\sum_ix_i+\|x^*\|^2$, the equation becomes
\[
\dot E=-E-\tfrac12\|x-x^*\|^2,\qquad\text{\ie,}\qquad \frac{d}{dt}\bigl(e^{t}E\bigr)=-\tfrac12\,e^{t}\,\|x-x^*\|^2 .
\]
\noindent So $e^tE$ decreases strictly along every trajectory other than $x^*$ itself.

\smallskip\noindent\emph{$W^{ss}(x^*)$ lies outside the sphere.} A trajectory in $W^{ss}(x^*)$ other than $x^*$ approaches $x^*$ at one of the exponential rates $\beta_6$, $\beta_7$, $\beta_8$, all less than $-1$. Since $E(x^*)=0$, there is a constant $C$ with $|E(x)|\le C\|x-x^*\|$ for all $x$ near $x^*$. So $E$ decays faster than at the exponential rate $1$, \ie, $e^tE\to0$ as $t\to\infty$. A strictly decreasing function that tends to $0$ as $t\to\infty$ is positive, so $E>0$ at all times.

\smallskip\noindent\emph{Bounded invariant sets lie inside the sphere.} On a trajectory other than $x^*$ in a bounded invariant set, for example in $X$, $E$ is bounded for all time, backward as well as forward, so $e^tE\to0$ as $t\to-\infty$. A strictly decreasing function that tends to $0$ as $t\to-\infty$ is negative, so $E<0$ at all times. Hence no point of $X$ other than $x^*$ lies in $W^{ss}(x^*)$, \ie, $\beta_6$, $\beta_7$ and $\beta_8$ are passive.
\end{proof}
}

\end{document}